\documentclass[a4paper]{amsart}
\usepackage{fullpage}
\usepackage{amsmath,amssymb,mathtools,booktabs,tikz,pgfplots}
\usetikzlibrary{arrows.meta,calc,decorations.markings,positioning}
\pgfplotsset{compat=1.18}
\usepackage[T1]{fontenc}
\usepackage{lmodern}
\usepackage{microtype}
\usepackage{needspace}
\usepackage{tabularx,array}
\usepackage[hypertexnames=false]{hyperref}
\usepackage{doi}
\usepackage{float}
\usepackage{graphicx}

\definecolor{zfigink}{HTML}{283747}
\definecolor{zfigblue}{HTML}{315E7C}
\definecolor{zfigteal}{HTML}{26776F}
\definecolor{zfigrust}{HTML}{A75A40}
\definecolor{zfiggray}{HTML}{B0B9BE}
\definecolor{zfigochre}{HTML}{B4834C}
\definecolor{zfigviolet}{HTML}{81769D}
\tikzset{
	zfig/.style={font=\normalfont\small,text=zfigink,
		line cap=round,line join=round},
	zfigbox/.style={draw=zfigblue!70,fill=zfigblue!4,
		rounded corners=2pt,align=center,inner xsep=6pt,inner ysep=3pt,
		line width=.55pt},
	zfigarrow/.style={-{Stealth[length=2mm,width=1.5mm]},
		draw=zfigink!80,line width=.55pt},
	zfigaxis/.style={-{Stealth[length=1.7mm,width=1.3mm]},
		draw=zfigink!85,line width=.55pt},
	zfigguide/.style={draw=zfiggray,densely dashed,line width=.45pt},
	zfigcurve/.style={draw=zfigblue,line width=.95pt},
	zfigalt/.style={draw=zfigteal,line width=.95pt},
	zfigmark/.style={circle,fill=zfigblue,inner sep=0pt,minimum size=3.5pt},
	zfiglabel/.style={font=\normalfont\footnotesize,inner sep=2pt},
	zfigpanel/.style={font=\normalfont\footnotesize\bfseries,
		text=zfigink,inner sep=1pt},
	zfigstem/.style={draw=zfigblue!70,line width=.65pt}
}
\pgfplotsset{
	zfigplot/.style={
		axis lines=left,axis line style={draw=zfigink!85,line width=.55pt},
		tick style={draw=zfigink!80,line width=.45pt},
		tick label style={font=\normalfont\footnotesize,text=zfigink},
		label style={font=\normalfont\small,text=zfigink},
		grid=major,grid style={draw=zfiggray!45,line width=.4pt},
		major tick length=2.5pt,enlargelimits=false,
		legend cell align=left,
		legend style={draw=none,fill=none,font=\normalfont\footnotesize,
			text=zfigink,inner sep=2pt,column sep=5pt},
	}
}

\hypersetup{colorlinks=true,linkcolor=blue,citecolor=blue,urlcolor=blue}

\newtheorem{thm}{Theorem}[section]
\newtheorem{lem}[thm]{Lemma}
\newtheorem{prop}[thm]{Proposition}
\newtheorem{conj}[thm]{Conjecture}
\newtheorem{rem}[thm]{Remark}
\numberwithin{equation}{section}
\allowdisplaybreaks[1]
\title[Proof of the Zalcman conjecture]{Proof of the Zalcman conjecture}
\author{Teng Zhang}
\address{School of Mathematics and Statistics, Xi'an Jiaotong University,
	Xi'an 710049, P.R. China}
\date{December 4, 2026}

\begin{document}
	\begin{abstract}
		In the late 1960s, Zalcman proposed a strengthening of the
		celebrated Bieberbach conjecture, asserting that
		$|a_n^2-a_{2n-1}|\le (n-1)^2$ for every normalized univalent
		function $f(z)=z+\sum_{j=2}^{\infty}a_jz^j$ on the unit disk
		and every integer $n\ge 3$, with equality if and only if
		$f$ is a rotation of the Koebe function.
		In this paper, we prove the Zalcman conjecture.
	\end{abstract}
	\maketitle

	\section{Introduction}
	\label{sec:introduction}
	
	Let $\mathcal S$ denote the class of normalized univalent
	functions $f(z)=\sum_{j=1}^{\infty}a_jz^j$ with $a_1=1$
	on the unit disk $\mathbb D=\{z\in\mathbb C:|z|<1\}$.
	The Koebe function
	\[
	k(z)=\frac{z}{(1-z)^2}
	=\sum_{j=1}^{\infty}jz^j
	\]
	and its normalized rotations
	$k_\lambda(z)=z/(1-\lambda z)^2$, where $|\lambda|=1$,
	play a central role in the coefficient problems for $\mathcal S$.
	
	In 1916, Bieberbach~\cite{Bie16} proved that $|a_2|\le 2$
	and formulated his celebrated conjecture, which was eventually
	proved by de Branges in 1984~\cite{deB85} and is now known as
	\emph{de Branges' theorem}. 
	
	\begin{conj}[Bieberbach]\label{conj:bieberbach}
		For every $f\in\mathcal S$ and every integer $n\ge 2$,
		\begin{equation}\label{eq:bieberbach}
			|a_n|\le n,
		\end{equation}
		with equality if and only if $f=k_\lambda$ for some
		$|\lambda|=1$.
	\end{conj}
	
	For earlier progress on Conjecture~\ref{conj:bieberbach}, we refer to
	\cite{Low23,Lit25,Rob36,Baz51,GS55,Hay55,CS60,Mil65,Ped68,
		Oza69a,Oza69b,Fit72,PS72,Hor76,Hor78};
	see also \cite{Dur77,Koe07} for historical accounts and
	further references.
	
	In fact, de Branges~\cite{deB85} established two stronger
	forms of the Bieberbach conjecture, namely the Milin
	conjecture~\cite{Mil77} and the Robertson
	conjecture~\cite{Rob36}. Their relationship with
	Conjecture~\ref{conj:bieberbach} is given by
	\[
	\text{Milin conjecture}
	\Longrightarrow
	\text{Robertson conjecture}
	\Longrightarrow
	\text{Bieberbach conjecture}.
	\]
	De Branges' proof was subsequently simplified by FitzGerald
	and Pommerenke~\cite{FP85}. Weinstein~\cite{Wei91}
	gave an alternative proof using the addition theorem for
	Legendre polynomials instead of the Askey--Gasper inequality.
	For the relationship between these proofs, we refer to
	\cite{KS97,Koe07}.

	In the late 1960s, Zalcman proposed another strengthening
	of the Bieberbach conjecture. 
	The conjecture circulated orally for many years before
	appearing in the work of Brown and Tsao~\cite{BT86}.
	We state it in its usual form; see also
	Hayman and Lingham~\cite[Problem~6.127]{HL19}.
	
	\begin{conj}[Zalcman]\label{conj:zalcman}
		For every $f\in\mathcal S$ and every integer $n\ge 3$,
		\begin{equation}\label{eq:zalcman-conjecture}
			|a_n^2-a_{2n-1}|\le(n-1)^2,
		\end{equation}
		with equality if and only if $f=k_\lambda$ for some
		$|\lambda|=1$.
	\end{conj}
	\begin{rem}
		The inequality \eqref{eq:zalcman-conjecture} also holds
		for $n=2$ by Gronwall's area theorem~\cite{Gro14};
		see also \cite{BT86}.
		However, the equality characterization in
		Conjecture~\ref{conj:zalcman} does not extend to $n=2$.
		Indeed, $f(z)=z/(1-z^2)$ belongs to
		$\mathcal S$ and satisfies $|a_2^2-a_3|=1$,
		but is not a rotation of the Koebe function.
	\end{rem}
	\begin{rem}
		To see that Conjecture~\ref{conj:zalcman} implies
		Conjecture~\ref{conj:bieberbach}, we adopt a simplified
		version of the argument of Brown and Tsao~\cite{BT86}. Recall Littlewood's
		coefficient estimate~\cite{Lit25}, which ensures that
		$M:=\sup_{n\ge1}|a_n|/n<\infty$.
		Since $M\ge1$, \eqref{eq:zalcman-conjecture} gives
		\[
		|a_n|^2\le(n-1)^2+M(2n-1)
		=Mn^2-(M-1)(n-1)^2\le Mn^2.
		\]
		Dividing by $n^2$ and taking the supremum over $n\ge1$,
		we obtain $M^2\le M$, and hence $M=1$. 
	\end{rem}

	Conjecture~\ref{conj:zalcman} has been established for
	$n=3$ in \cite{Kru95}, for $n=4,5,6$ in \cite{Kru10,Kru12},
	and for all sufficiently large $n$ in \cite{CHT26}.
	It is also known to hold for several subclasses of
	$\mathcal S$, including starlike functions~\cite{BT86},
	typically real univalent functions~\cite{BT86,Ma99},
	close-to-convex functions for $n\ge4$~\cite{Ma88},
	and functions satisfying
	a certain condition~\cite{AP20}.
	For other related results and generalizations of
	Conjecture~\ref{conj:zalcman}, we refer to
	\cite{Ma99,EV18,AP20,AP22,AP24}.

	In this paper, we give a complete proof of
	Conjecture~\ref{conj:zalcman}.
	
	\subsection{Overview of the proof}
	
	For $3\le n\le6$ we use the results in \cite{Kru95,Kru10,Kru12}. Cheung, Hu, and Tang~\cite{CHT26}
	established Conjecture~\ref{conj:zalcman} for all sufficiently large $n$
	by comparing the coefficient deficits at $n$ and $2n-1$.
	Our approach also relies on a comparison of these deficits,
	but requires sharper quantitative estimates to treat the entire
	range $n\ge9$. The estimates below give
	explicit bounds on the index and deficit ranges used here.
	For $n=7,8$, we establish polynomial identities expressing
	$(n-1)^2-\operatorname{Re}(a_n^2-a_{2n-1})$
	as positive linear combinations of nonnegative polynomial
	expressions arising from classical coefficient inequalities.
	The identities are verified by exact integer arithmetic.
	Since the rotation $f(z)\mapsto\overline\lambda f(\lambda z)$,
	where $|\lambda|=1$, multiplies $a_n^2-a_{2n-1}$ by
	$\lambda^{2n-2}$, we obtain
	\begin{equation}\label{eq:overview-small-indices}
		|a_n^2-a_{2n-1}|\le(n-1)^2,\qquad n=7,8.
	\end{equation}
	The polynomial identities also show that equality in
	\eqref{eq:overview-small-indices} holds if and only if
	$f$ is a rotation of the Koebe function.
	
	We now describe the argument for $n\ge9$.
	The main idea is to derive quantitative stability estimates
	from the nonnegative remainders in classical coefficient
	inequalities and to use the stability estimates to control
	the relative phase of $a_n^2$ and $a_{2n-1}$.
	
	For $f\in\mathcal S$, put $D=n-|a_n|$.
	Whenever $a_n\ne0$, set $\omega=a_n/|a_n|$ and
	\[
	Y=2n-1-\operatorname{Re}
	(\overline{\omega}^{\,2}a_{2n-1}).
	\]
	By \eqref{eq:bieberbach}, both $D$ and $Y$ are nonnegative.
	We first derive necessary conditions for a nonextremal
	function to violate the strict inequality in
	Conjecture~\ref{conj:zalcman}.
	
	\begin{lem}\label{lem:overview-reduction}
		Let $f\in\mathcal S$ and $n\ge9$. Suppose that $D>0$
		and $|a_n^2-a_{2n-1}|\ge(n-1)^2$.
		Then $a_n\ne0$ and
		\begin{gather}
			0<D\le n-\sqrt{n^2-4n+2},\label{eq:overview-deficit-range}\\
			\frac{Y}{nD}\ge2\left(1-\frac1n\right)^2.\label{eq:overview-necessary}
		\end{gather}
		A more precise estimate is
		\begin{equation}\label{eq:overview-exact}
			2|a_n|^2Y
			\ge (n^2-|a_n|^2)(n^2+|a_n|^2-4n+2)
			+(2n-1)^2-|a_{2n-1}|^2.
		\end{equation}
	\end{lem}
	
The proof of Lemma~\ref{lem:overview-reduction} will be given in
Section~\ref{sec:deficit-reduction}, where we derive
\eqref{eq:overview-deficit-range}--\eqref{eq:overview-exact}
from de Branges' theorem~\eqref{eq:bieberbach}.
	In particular, \eqref{eq:overview-exact} is obtained
	by expanding $|a_n^2-a_{2n-1}|^2$ and using the definition
	of $Y$. By \eqref{eq:overview-necessary}, it suffices
	to establish a sufficiently sharp upper bound for
	$Y$ in terms of $D$. When
	\eqref{eq:overview-necessary} alone does not suffice,
	we use the additional information contained in
	\eqref{eq:overview-exact}.
	
	To relate $D$ to the square-root and logarithmic
	coefficients of $f$, write
	\[
	C(z)=\left(\frac{f(z)}z\right)^{1/2}
	=\sum_{j=0}^{\infty}c_jz^j,\qquad
	\log C(z)=\sum_{j=1}^{\infty}\frac{t_j}{j}z^j,
	\]
	where the branches are chosen so that $C(0)=c_0=1$ and $\log C(0)=0$.
	For every integer $j\ge1$, put
	\[
	A_j=\sum_{i=0}^{j-1}|c_i|^2,\qquad
	T_j=\sum_{i=1}^{j-1}\frac{j-i}{i}(1-|t_i|^2),
	\qquad
	L_j=\log\frac{j}{A_j}-\frac{T_j}{j}.
	\]
	The Milin inequality, proved by de Branges~\cite{deB85},
	gives $T_j\ge0$, whereas the second Lebedev--Milin
	inequality gives $L_j\ge0$ \cite{Mil77}; the coefficient form
	used here also appears in \cite[p.~138]{deB85}.
	Since $f(z)=zC(z)^2$, we have
	$a_j=\sum_{i=0}^{j-1}c_ic_{j-1-i}$.
	The Cauchy--Schwarz inequality therefore gives
	\begin{equation}\label{eq:overview-classical}
		|a_j|\le A_j\le j\exp(-T_j/j)\le j.
	\end{equation}
	
	The following lemma provides quantitative information
	on the nonnegative remainders in
	\eqref{eq:overview-classical}.
	
	\begin{lem}\label{lem:overview-stability}
		Let $f\in\mathcal S$ and suppose that $a_n\ne0$.
		Then
		\begin{equation}\label{eq:overview-deficit-identity}
			D=n-A_n+
			\frac12\sum_{j=0}^{n-1}
			|c_j-\omega\overline{c_{n-1-j}}|^2
		\end{equation}
		and
		\begin{equation}\label{eq:overview-milin-budget}
			0\le T_n+nL_n
			\le-n\log\left(1-\frac Dn\right).
		\end{equation}
		Moreover, for every integer $j\ge1$,
		\begin{equation}\label{eq:overview-increment}
			L_{j+1}-L_j
			=\frac{R_j}{j(j+1)}+q_j-1-\log q_j
			\ge0,
		\end{equation}
		where
		\[
		R_j=\sum_{i=0}^{j-1}
		\left|t_{j-i}
		-\frac{jc_j\overline{c_i}}{A_j}\right|^2,
		\qquad
		q_j=\frac{jA_{j+1}}{(j+1)A_j}.
		\]
	\end{lem}
	
	The proof of Lemma~\ref{lem:overview-stability} will be given in
	Section~\ref{sec:positive-radial-group}.
	
	Since $L_1=0$ and $q_j-1-\log q_j\ge0$,
	summing \eqref{eq:overview-increment} over
	$1\le j\le n-1$ and applying
	\eqref{eq:overview-milin-budget}, we obtain
	\begin{equation}\label{eq:overview-remainder-bound}
		\sum_{j=1}^{n-1}\frac{R_j}{j(j+1)}
		\le L_n
		\le-\log\left(1-\frac Dn\right).
	\end{equation}
	Thus \eqref{eq:overview-deficit-identity},
	\eqref{eq:overview-milin-budget}, and
	\eqref{eq:overview-remainder-bound} show that
	the single quantity $D$ controls the remainders
	in the Cauchy--Schwarz, Milin, and Lebedev--Milin
	inequalities.
	
	The coefficient identity
	$jc_j=\sum_{i=0}^{j-1}t_{j-i}c_i$
	shows that $R_j$ measures the error in the relation
	between the logarithmic coefficients and the products
	$c_j\overline{c_i}$.
	Combining \eqref{eq:overview-deficit-identity} and
	\eqref{eq:overview-remainder-bound} with a discrete
	spectral analysis, we obtain quantitative bounds for
	\begin{equation}\label{eq:overview-fitting}
		\min_{|\alpha|=|\lambda|=1}
		\sum_{j=0}^{n-1}|c_j-\alpha\lambda^j|^2.
	\end{equation}
	The bound for \eqref{eq:overview-fitting} provides
	control of the square-root coefficients relative to
	a geometric sequence and subsequently of the
	logarithmic coefficients relative to a rotation of
	the Koebe function.
	
	The next problem is to transfer the information
	at index $n$ to larger indices.
	Although $T_j\ge0$ for every $j\ge1$, the nonnegativity
	of the individual Milin sums does not provide a
	quantitative comparison between $T_n$ and $T_{2n-1}$.
	For this purpose, we use a common positive representation
	of the Milin sums, based on Weinstein's proof of the
	Bieberbach conjecture~\cite{Wei91,KS97,Gri98}.
	
	To relate the Milin sums to radial distortion, write
	$f(z)=k(z)e^{2G(z)}$, where
	\[
	G(z)=\log((1-z)C(z))
	=\sum_{j=1}^{\infty}g_jz^j,\qquad
	g_j=\frac{t_j-1}{j}.
	\]
	For $0<r<1$, put
	\[
	V(r)=\log\frac{k(r)}{|f(r)|},\qquad
	K(r)=\log\frac{k'(r)}{|f'(r)|},\qquad
	E(r)=\sum_{j=1}^{\infty}j|g_j|^2r^j.
	\]
	
	\begin{lem}\label{lem:overview-positive}
		Let $f\in\mathcal S$. There exist nonnegative measurable
		functions $b_k:[0,\infty)\to[0,\infty)$, $k\ge1$,
		independent of $m$, such that
		\begin{equation}\label{eq:overview-positive-representation}
			T_{m+1}=\sum_{k=1}^{m}\int_0^\infty
			b_k(t)\Lambda_{m,k}(e^{-t})\,dt,
			\qquad m\ge1,
		\end{equation}
		where $\Lambda_{m,k}(x)$ is the $k$th complex Fourier
		coefficient of $U_m(1-x+x\cos\theta)$ and $U_m$ is
		the Chebyshev polynomial of the second kind.
		Moreover, $\Lambda_{m,k}(x)\ge0$ for $0\le x\le1$.
		
		For every $0<r<1$, one has
		\begin{equation}\label{eq:overview-radial-identity}
			V(r)=E(r)+(1-r)^2
			\sum_{j=1}^{\infty}T_jr^{j-1},
		\end{equation}
		\begin{equation}\label{eq:overview-radial-comparison}
			V(r)\le K(r)\le2V(r),
		\end{equation}
		and
		\begin{equation}\label{eq:overview-radial-energy}
			K(r)\ge E(r)
			+\frac{(1-r)^3}{1+r}
			\sum_{j=1}^{\infty}jT_jr^{j-1}
			+r\left(\frac{1-r}{1+r}\right)^2E'(r).
		\end{equation}
	\end{lem}
	
	The proof of Lemma~\ref{lem:overview-positive} will be given in
	Section~\ref{sec:positive-radial-group}.
	
	In \eqref{eq:overview-positive-representation}, the same functions
	$b_k$ occur for every $m$ once $f$ is fixed.
	Consequently, a comparison between the kernels
	$\Lambda_{m,k}$ yields a comparison between Milin
	sums at different indices.
	By expanding the Chebyshev polynomials in terms of
	Legendre polynomials, we also obtain separate
	representations for the even and odd Milin sums.
	
	The Grunsky inequalities (see \cite[Section~4.3]{Dur83})
	give \eqref{eq:overview-radial-comparison}.
	The identities and inequalities
	\eqref{eq:overview-radial-identity}--
	\eqref{eq:overview-radial-energy} relate the
	logarithmic coefficient energy $E(r)$ and the
	weighted Milin sums to the function-value deficit
	$V(r)$ and the derivative deficit $K(r)$.
	In particular, an upper bound for $K(r)$ gives
	simultaneous upper bounds for $E(r)$ and the
	weighted Milin sum in
	\eqref{eq:overview-radial-energy}.
	Using differential inequalities derived from
	L\"owner theory~\cite{Low23,Dur83}, we obtain
	quantitative comparisons between the derivative
	deficits at different radii of the form
	$r=e^{-s/n}$, where $s>0$.
	
	To recover the Taylor coefficients from the
	logarithmic coefficients, we use
	$f(z)=k(z)e^{2G(z)}$, which gives
	\begin{equation}\label{eq:overview-exponential}
		\frac{a_j}{j}
		=\sum_{i=0}^{j-1}
		\left(1-\frac{i}{j}\right)[z^i]e^{2G(z)},
	\end{equation}
	where $[z^i]$ denotes the coefficient of $z^i$.
	The estimates derived from
	Lemmas~\ref{lem:overview-stability}
	and~\ref{lem:overview-positive} allow us to control
	the terms in the expansion of
	\eqref{eq:overview-exponential} at $j=n$ and $j=2n-1$.
	Unlike separate estimates for $|a_n|$ and $|a_{2n-1}|$,
	the expansion of \eqref{eq:overview-exponential}
	retains the relative phase of the two coefficients.
	
	The main part of the proof is devoted to establishing
	the following strict inequality.
	
	\begin{lem}\label{lem:overview-terminal}
		Let $f\in\mathcal S$ and $n\ge9$. Suppose that
		$0<D\le n-\sqrt{n^2-4n+2}$.
		Then
		\begin{equation}\label{eq:overview-terminal-comparison}
			2|a_n|^2Y
			<(n^2-|a_n|^2)(n^2+|a_n|^2-4n+2)
			+(2n-1)^2-|a_{2n-1}|^2.
		\end{equation}
	\end{lem}
	
	The proof of Lemma~\ref{lem:overview-terminal} will be given in
	Section~\ref{sec:verification-group}.
	
	By Lemma~\ref{lem:overview-reduction},
	a sufficient condition for
	\eqref{eq:overview-terminal-comparison} is
	\begin{equation}\label{eq:overview-simple-comparison}
		\frac{Y}{nD}<2\left(1-\frac1n\right)^2.
	\end{equation}
	We establish \eqref{eq:overview-simple-comparison}
	on a substantial part of the admissible range of
	$(n,D)$. On the remaining parameter regions, we
	retain additional terms on the right-hand side of
	\eqref{eq:overview-exact} or estimate
	$|a_n^2-a_{2n-1}|$ directly.
	
	The positive representation
	\eqref{eq:overview-positive-representation},
	the radial inequalities
	\eqref{eq:overview-radial-identity}--
	\eqref{eq:overview-radial-energy}, and the coefficient
	expansion \eqref{eq:overview-exponential}
	reduce the proof of Lemma~\ref{lem:overview-terminal}
	to finitely many explicit scalar and matrix inequalities.
	We verify the resulting inequalities by exact rational
	arithmetic and rigorous interval arithmetic.
	
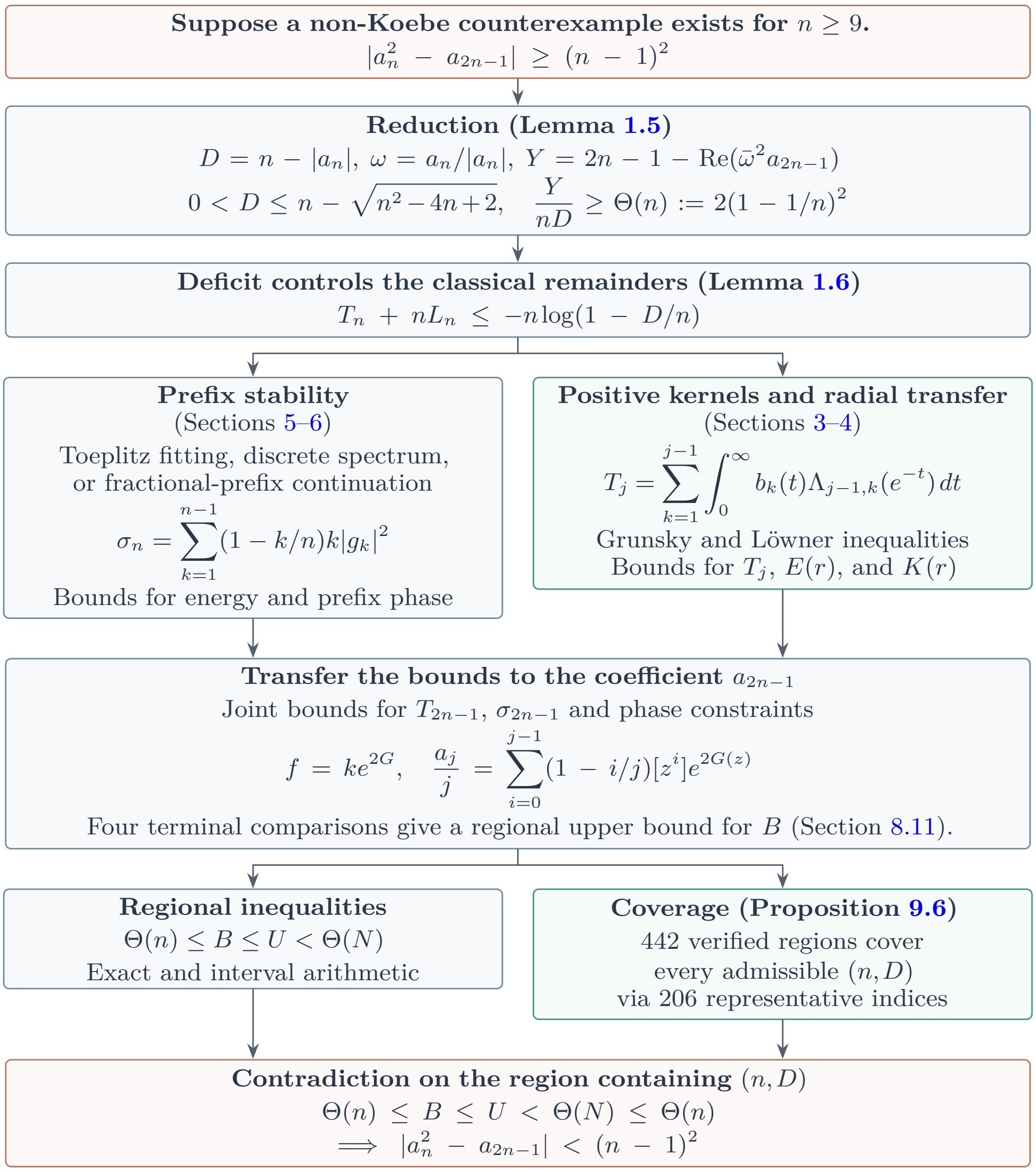
\begin{figure}[htbp]
		\centering
		\begingroup
		\mathsurround=0pt
		\thinmuskip=2mu \medmuskip=2.5mu plus 1mu minus 1mu
		\thickmuskip=3mu plus 1mu minus 1mu
		\begin{tikzpicture}[zfig,
			panel/.style={zfigbox,inner xsep=5pt,inner ysep=3pt},
			wide/.style={panel,text width=12.8cm},
			half/.style={panel,text width=6.05cm},
			flow/.style={zfigarrow},branch/.style={draw=zfigink!80,line width=.55pt}]
			\node[wide,draw=zfigrust!80,fill=zfigrust!4] (hyp) at (0,0)
			{\textbf{Suppose a non-Koebe counterexample exists for $n\ge9$.}\\[1pt]
				$|a_n^2-a_{2n-1}|\ge(n-1)^2$};
			\node[wide,below=3.4mm of hyp] (red)
			{\textbf{Reduction (Lemma~\ref{lem:overview-reduction})}\\[1pt]
				$D=n-|a_n|,\ \omega=a_n/|a_n|,\ Y=2n-1-\operatorname{Re}(\bar\omega^2a_{2n-1})$\\[1pt]
				$\displaystyle 0<D\le n-\sqrt{n^2-4n+2},\quad
				\frac{Y}{nD}\ge\Theta(n):=2(1-1/n)^2$};
			\node[wide,below=3.4mm of red] (budget)
			{\textbf{Deficit controls the classical remainders (Lemma~\ref{lem:overview-stability})}\\[1pt]
				$T_n+nL_n\le -n\log(1-D/n)$};
			\coordinate (split) at ([yshift=-2mm]budget.south);
			\node[half,anchor=north] (fit) at ([xshift=-3.4cm,yshift=-5mm]budget.south)
			{\textbf{Prefix stability}\\[-1pt]
				(Sections~\ref{sec:coefficient-group}--\ref{sec:general-fractional})\\[1pt]
				Toeplitz fitting, discrete spectrum,\\[-1pt]
				or fractional-prefix continuation\\[1pt]
				$\displaystyle \sigma_n=\sum_{k=1}^{n-1}(1-k/n)k|g_k|^2$\\[1pt]
				Bounds for energy and prefix phase};
			\node[half,anchor=north,draw=zfigteal!80,fill=zfigteal!4] (transfer) at ([xshift=3.4cm,yshift=-5mm]budget.south)
			{\textbf{Positive kernels and radial transfer}\\[-1pt]
				(Sections~\ref{sec:positive-radial-group}--\ref{sec:radial-details})\\[1pt]
				$\displaystyle T_j=\sum_{k=1}^{j-1}\int_0^\infty b_k(t)\Lambda_{j-1,k}(e^{-t})\,dt$\\[1pt]
				Grunsky and L\"owner inequalities\\[-1pt]
				Bounds for $T_j$, $E(r)$, and $K(r)$};
			\coordinate (joinbase) at (0,0 |- fit.south);
			\node[wide,anchor=north] (combine) at ([yshift=-5mm]joinbase)
			{\textbf{Transfer the bounds to the coefficient $a_{2n-1}$}\\[1pt]
				Joint bounds for $T_{2n-1}$, $\sigma_{2n-1}$ and phase constraints\\[1pt]
				$\displaystyle f=k e^{2G},\quad
				\frac{a_j}{j}=\sum_{i=0}^{j-1}(1-i/j)[z^i]e^{2G(z)}$\\[1pt]
				Four terminal comparisons give a regional upper bound for $B$
				(Section~\ref{sec:terminal-comparisons}).};
			\node[half,anchor=north] (upper) at ([xshift=-3.4cm,yshift=-5mm]combine.south)
			{\textbf{Regional inequalities}\\[1pt]
				$\Theta(n)\le B\le U<\Theta(N)$\\[1pt]
				Exact and interval arithmetic};
			\node[half,anchor=north,draw=zfigteal!80,fill=zfigteal!4] (cover) at ([xshift=3.4cm,yshift=-5mm]combine.south)
			{\textbf{Coverage (Proposition~\ref{prop:verified-regions})}\\[1pt]
				$442$ verified regions cover every admissible $(n,D)$\\[-1pt]
				via $206$ representative indices};
			\coordinate (endbase) at (0,0 |- cover.south);
			\node[wide,anchor=north,draw=zfigrust!80,fill=zfigrust!4] (contradiction) at ([yshift=-5mm]endbase)
			{\textbf{Contradiction on the region containing $(n,D)$}\\[1pt]
				$\Theta(n)\le B\le U<\Theta(N)\le\Theta(n)$\\[1pt]
				$\Longrightarrow\ |a_n^2-a_{2n-1}|<(n-1)^2$};
			\draw[flow] (hyp)--(red);
			\draw[flow] (red)--(budget);
			\draw[branch] (budget.south)--(split);
			\draw[flow] (split)-|(fit.north);
			\draw[flow] (split)-|(transfer.north);
			\draw[flow] (fit.south)--(fit.south |- combine.north);
			\draw[flow] (transfer.south)--(transfer.south |- combine.north);
			\draw[branch] (combine.south)--++(0,-2mm) coordinate (split2);
			\draw[flow] (split2)-|(upper.north);
			\draw[flow] (split2)-|(cover.north);
			\draw[flow] (upper.south)--(upper.south |- contradiction.north);
			\draw[flow] (cover.south)--(cover.south |- contradiction.north);
		\end{tikzpicture}
		\endgroup
		\caption{Proof strategy for $n\ge9$. Here $B$ denotes the comparison quantity appropriate to a region, $U$ its certified upper bound, and $N$ its lower index endpoint. The cases $3\le n\le6$ follow from known results, and $n=7,8$ follow from exact polynomial identities.}
		\label{fig:proof-roadmap}
	\end{figure}

	The verification is uniform on each parameter region,
	including the regions with no upper bound on $n$.
	Since the upper endpoint in
	\eqref{eq:overview-deficit-range} decreases with $n$
	and the right-hand side of
	\eqref{eq:overview-necessary} increases with $n$,
	the coverage of the admissible parameter range and
	the required strict comparisons can be established
	by finitely many endpoint checks.
	The finite verification therefore applies to
	all integers $n\ge9$.
	Figure~\ref{fig:proof-roadmap} summarizes the argument for $n\ge9$,
	from Lemma~\ref{lem:overview-reduction} to Proposition~\ref{prop:verified-regions}.

	\begin{proof}[Proof of Conjecture~\ref{conj:zalcman}]
		The cases $3\le n\le6$ follow from
		\cite{Kru95,Kru10,Kru12}, and the cases $n=7,8$,
		including the equality characterization, follow from
		\eqref{eq:overview-small-indices} and the corresponding
		polynomial identities.
		
		Suppose that $n\ge9$ and that $f$ is not a rotation of
		the Koebe function.
		By the equality characterization in
		Conjecture~\ref{conj:bieberbach}, proved by
		de Branges~\cite{deB85}, we have $D>0$.
		If $|a_n^2-a_{2n-1}|\ge(n-1)^2$, then
		Lemma~\ref{lem:overview-reduction} gives
		\eqref{eq:overview-deficit-range} and
		\eqref{eq:overview-exact}.
		Applying Lemma~\ref{lem:overview-terminal} under
		\eqref{eq:overview-deficit-range}, we obtain
		\eqref{eq:overview-terminal-comparison},
		which contradicts \eqref{eq:overview-exact}.
		Hence $|a_n^2-a_{2n-1}|<(n-1)^2$.
		
		Conversely, if $f=k_\lambda$ for some $|\lambda|=1$,
		then $a_j=j\lambda^{j-1}$, and hence
		$a_n^2-a_{2n-1}=(n-1)^2\lambda^{2n-2}$.
		Thus equality holds in \eqref{eq:zalcman-conjecture}.
	\end{proof}
	
	\subsection{Organization of the paper}
	
\subsection{Organization of the paper}

In Section~\ref{sec:classical-reduction}, we recall several classical
coefficient inequalities, prove Lemma~\ref{lem:overview-reduction},
and strengthen \eqref{eq:overview-necessary} by taking into account
the Milin sum $T_{2n-1}$.

Section~\ref{sec:positive-radial-group} contains the proofs of
Lemmas~\ref{lem:overview-stability} and~\ref{lem:overview-positive}.
The positive representations obtained in
Section~\ref{sec:positive-radial-group} are used in
Section~\ref{sec:radial-details} to compare the Milin sums at
different indices and the derivative deficits at different radii.

In Section~\ref{sec:coefficient-group}, we use coefficient fitting
and discrete spectral analysis to estimate the square-root and
logarithmic coefficients. For small indices, the required
logarithmic energy bounds are obtained in
Section~\ref{sec:general-fractional} by a continuation argument.

In Sections~\ref{sec:terminal-details} and~\ref{sec:terminal-group},
we combine the coefficient estimates with the radial inequalities
to control the relative phase of $a_n^2$ and $a_{2n-1}$.
This leads to four comparisons, each applicable to a different
range of the parameters $(n,D)$.

Finally, in Section~\ref{sec:verification-group}, we settle the
cases $n=7,8$ by proving Lemma~\ref{lem:seventh-eighth}, and complete
the proof of Lemma~\ref{lem:overview-terminal} by establishing
Proposition~\ref{prop:verified-regions}.

The appendices contain the proofs of two inequalities involving
the fourth coefficient, further estimates for the Weinstein
kernels, and the details of the arithmetic verification.
	
\subsection{Acknowledgments and AI tools disclosure.}
This work was supported by the China Scholarship Council.

ChatGPT was used for English-language editing and proofreading, and as an
exploratory tool for discussing possible approaches to selected parts of
the argument.  The mathematical arguments and proofs in the original manuscript were independently developed, simplified, verified, and written by the author.
	
	\section{Classical inequalities and the coefficient reduction}
	\label{sec:classical-reduction}
	
	\subsection{Classical inequalities and nonnegative expressions}
	\label{sec:finite-positive}
	
	Let $f\in\mathcal S$, and retain the notation $C$, $G$, $c_j$,
	$t_j$, and $g_j$ from Section~\ref{sec:introduction}.
	Since $f(z)/z$ has no zeros in $\mathbb D$, the function $C$
	is well defined. From $f(z)=zC(z)^2$, we obtain
	\begin{equation}\label{eq:square-root-convolution}
		a_n=\sum_{j=0}^{n-1}c_jc_{n-1-j}.
	\end{equation}
	We also have
	\begin{equation}\label{eq:relative-logarithm}
		G(z)=\log((1-z)C(z))
		=\sum_{j=1}^{\infty}g_jz^j,
		\qquad g_j=\frac{t_j-1}{j}.
	\end{equation}
	
	The functions
	\[
	B_0(\zeta)=\frac1{f(1/\zeta)},\qquad
	B_1(\zeta)=\frac{\zeta}{C(\zeta^{-2})}
	\]
	are univalent for $|\zeta|>1$. The univalence of $B_0$
	follows directly from that of $f$. To prove the univalence
	of $B_1$, suppose that $B_1(\zeta_1)=B_1(\zeta_2)$.
	Since $B_1(\zeta)^2=1/f(\zeta^{-2})$ and $f$ is univalent,
	we have $\zeta_1=\pm\zeta_2$. As $B_1$ is odd and has
	no zeros for $|\zeta|>1$, the case $\zeta_1=-\zeta_2$
	is impossible. Thus $\zeta_1=\zeta_2$.
	
	We recall the bilinear form of the Grunsky inequalities.
	
	\begin{lem}[{\cite[Section~4.3, pp.~122--124]{Dur83}}]
		\label{lem:finite-grunsky}
		Let $B(\zeta)=\zeta+b_0+\sum_{j=1}^{\infty}b_j\zeta^{-j}$
		be univalent for $|\zeta|>1$. Define the Grunsky
		coefficients $\mathcal G_{ij}$ by
		\begin{equation}\label{eq:grunsky-expansion}
			\mathcal G(z,w):=
			-\log\frac{B(1/z)-B(1/w)}{1/z-1/w}
			=\sum_{i,j=1}^{\infty}\mathcal G_{ij}z^iw^j.
		\end{equation}
		Then, for every pair of finitely supported complex
		sequences $x=(x_i)$ and $y=(y_j)$,
		\begin{equation}\label{eq:grunsky-bilinear}
			\left|\sum_{i,j=1}^{\infty}\mathcal G_{ij}x_iy_j\right|
			\le
			\left(\sum_{i=1}^{\infty}\frac{|x_i|^2}{i}\right)^{1/2}
			\left(\sum_{j=1}^{\infty}\frac{|y_j|^2}{j}\right)^{1/2}.
		\end{equation}
	\end{lem}
	
	We shall also use the inequality obtained by exponentiating
	the Grunsky kernel.
	
	\begin{lem}\label{lem:finite-exponential}
		Under the hypotheses of Lemma~\ref{lem:finite-grunsky},
		define $\mathcal E_{ij}$ by
		\begin{equation}\label{eq:grunsky-exponential}
			\mathcal E(z,w):=e^{\mathcal G(z,w)}-1
			=\sum_{i,j=1}^{\infty}\mathcal E_{ij}z^iw^j.
		\end{equation}
		Then, for every pair of finitely supported complex
		sequences $x$ and $y$,
		\begin{equation}\label{eq:grunsky-exponential-bound}
			\left|\sum_{i,j=1}^{\infty}\mathcal E_{ij}x_iy_j\right|
			\le
			\left(\sum_{i=1}^{\infty}|x_i|^2\right)^{1/2}
			\left(\sum_{j=1}^{\infty}|y_j|^2\right)^{1/2}.
		\end{equation}
	\end{lem}
	
	\begin{proof}
		Put $S(z,w)=-\log(1-zw)$. Since
		$S(z,w)=\sum_{j=1}^{\infty}(zw)^j/j$ and
		$\mathcal G(z,w)=\mathcal G(w,z)$,
		\eqref{eq:grunsky-bilinear} is equivalent to the
		positive semidefiniteness of the coefficient matrix of
		\begin{equation}\label{eq:grunsky-block-kernel}
			\begin{pmatrix}
				S(z,w)&\mathcal G(z,w)\\
				\overline{\mathcal G(\bar z,\bar w)}&S(z,w)
			\end{pmatrix}.
		\end{equation}
		
		For every integer $k\ge1$, take the $k$-fold tensor
		product of the coefficient matrix in
		\eqref{eq:grunsky-block-kernel}. Restrict the tensor
		product to the rows and columns whose block indices
		are all equal, and then collect the entries corresponding
		to equal total powers of $z$ and $w$. Both operations
		preserve positive semidefiniteness. It follows that
		the coefficient matrix of
		\[
		\begin{pmatrix}
			S(z,w)^k&\mathcal G(z,w)^k\\
			\overline{\mathcal G(\bar z,\bar w)^k}&S(z,w)^k
		\end{pmatrix}
		\]
		is positive semidefinite.
		
		Multiplying by $1/k!$ and summing over $k\ge1$,
		we conclude that the coefficient matrix of
		\[
		\begin{pmatrix}
			e^{S(z,w)}-1&e^{\mathcal G(z,w)}-1\\
			\overline{e^{\mathcal G(\bar z,\bar w)}-1}
			&e^{S(z,w)}-1
		\end{pmatrix}
		\]
		is positive semidefinite. For each fixed pair of powers
		of $z$ and $w$, only finitely many terms in the
		exponential series contribute to the corresponding
		coefficient.
		
		Since $e^{S(z,w)}-1=\sum_{j=1}^{\infty}(zw)^j$,
		the last assertion is equivalent to the positivity of
		the block matrix
		\[
		\begin{pmatrix}
			I&\mathcal E\\
			\mathcal E^*&I
		\end{pmatrix},
		\qquad \mathcal E=(\mathcal E_{ij}).
		\]
		Consequently, $\mathcal E$ is a contraction on
		$\ell^2$, which proves \eqref{eq:grunsky-exponential-bound}.
	\end{proof}
	
	For the kernel $\mathcal K=\mathcal G$, set $w_j=1/j$;
	for $\mathcal K=\mathcal E$, set $w_j=1$.
	For finitely supported complex sequences $x,y$ and
	an integer $h\ge1$, define
	\begin{align}
		\mathcal B_{\mathcal K}(x,y)
		&=
		\frac12\sum_{j=1}^{\infty}w_j(|x_j|^2+|y_j|^2)
		-\operatorname{Re}
		\sum_{i,j=1}^{\infty}\mathcal K_{ij}x_iy_j,
		\label{eq:finite-bilinear}\\
		\mathcal A_{\mathcal K,h}(x)
		&=
		\sum_{i=1}^{\infty}w_i|x_i|^2
		-\sum_{j=1}^{h}\frac1{w_j}
		\left|\sum_{i=1}^{\infty}\mathcal K_{ji}x_i\right|^2.
		\label{eq:finite-area}
	\end{align}
	The arithmetic--geometric mean inequality, together
	with \eqref{eq:grunsky-bilinear} and
	\eqref{eq:grunsky-exponential-bound}, gives
	$\mathcal B_{\mathcal K}(x,y)\ge0$.
	
	To prove that $\mathcal A_{\mathcal K,h}(x)\ge0$,
	take
	$y_j=w_j^{-1}\overline{\sum_{i=1}^{\infty}
		\mathcal K_{ji}x_i}$ for $1\le j\le h$, and $y_j=0$
	for $j>h$. Substituting $y$ into
	\eqref{eq:grunsky-bilinear} or
	\eqref{eq:grunsky-exponential-bound}, according to
	the choice of $\mathcal K$, gives
	\[
	\sum_{j=1}^{h}\frac1{w_j}
	\left|\sum_{i=1}^{\infty}\mathcal K_{ji}x_i\right|^2
	\le\sum_{i=1}^{\infty}w_i|x_i|^2.
	\]
	Thus both expressions in \eqref{eq:finite-bilinear}
	and \eqref{eq:finite-area} are nonnegative.
	In particular, their nonnegativity remains valid
	when the coordinates of $x$ and $y$ are polynomials
	in the coefficients $c_j$ and their conjugates.
	
	For use in the polynomial identities, we collect
	the nonnegative quantities supplied by the
	Bieberbach, Robertson, and Milin inequalities.
	
	\begin{lem}[{\cite{deB85}}]
		\label{lem:finite-classical-coefficients}
		For $f\in\mathcal S$ and every integer $k\ge1$,
		the quantities
		\[
		(k+1)^2-|a_{k+1}|^2,\qquad
		k+1-A_{k+1},\qquad T_{k+1}
		\]
		are nonnegative.
	\end{lem}
	
	The first two assertions follow from
	\eqref{eq:bieberbach} and \eqref{eq:overview-classical},
	respectively. The last assertion is the Milin
	inequality~\cite{Mil77,deB85}.
	
	We also recall the radial L\"owner equation
	and its Herglotz representation.
	
	\begin{lem}[{\cite[pp.~140 and 143]{deB85}}]
		\label{lem:finite-loewner}
		For every $f\in\mathcal S$, there exists a family
		$(f_s)_{s\ge0}$ in $\mathcal S$, with $f_0=f$,
		whose coefficients are locally absolutely continuous
		in $s$, such that, for almost every $s\ge0$,
		\begin{equation}\label{eq:normalized-loewner}
			\frac{\partial f_s(z)}{\partial s}
			=zf_s'(z)p_s(z)-f_s(z),
			\qquad
			p_s(z)=\int_{\mathbb T}
			\frac{1+\xi z}{1-\xi z}\,d\mu_s(\xi),
		\end{equation}
		where $\mathbb T=\{\xi\in\mathbb C:|\xi|=1\}$
		and $\mu_s$ is a probability measure on $\mathbb T$.
	\end{lem}
	
	Following the approach of Weinstein~\cite{Wei91},
	we derive a weighted logarithmic coefficient inequality
	from \eqref{eq:normalized-loewner} and the addition
	formula for Legendre polynomials.
	
	Let $P_k$ be the Legendre polynomial of degree $k$,
	normalized by $P_k(1)=1$. For $0\le j\le k$, put
	\[
	\beta_{kj}=
	\begin{cases}
		4^{-k}
		\displaystyle\binom{k+j}{(k+j)/2}
		\binom{k-j}{(k-j)/2},
		& k-j\text{ is even},\\
		0,& k-j\text{ is odd},
	\end{cases}
	\]
	and, for $1\le j\le k$, set
	$\eta_{kj}=\beta_{kj}+2\sum_{\ell=j+1}^{k}\beta_{k\ell}$.
	
	\begin{lem}\label{lem:finite-legendre}
		For every $f\in\mathcal S$ and every integer $k\ge1$,
		\begin{equation}\label{eq:legendre-nonnegative}
			\mathcal L_k(f):=
			\sum_{j=1}^{k}\frac{\eta_{kj}}{j}(1-|t_j|^2)
			\ge0.
		\end{equation}
		Equality holds if and only if $f$ is a rotation
		of the Koebe function.
	\end{lem}
	
	\begin{proof}
		Let $(f_s)_{s\ge0}$ and $(\mu_s)_{s\ge0}$ be as
		in Lemma~\ref{lem:finite-loewner}, and define
		the logarithmic coefficients $t_j(s)$ by
		\[
		\frac12\log\frac{f_s(z)}z
		=\sum_{j=1}^{\infty}\frac{t_j(s)}jz^j.
		\]
		In particular, $t_j(0)=t_j$.
		
		We first derive an identity valid for every real
		polynomial $P$ of degree $k$. Define $\beta_j(s)$
		and $\eta_j(s)$ by
		\begin{equation}\label{eq:polynomial-fourier}
			P(1-e^{-s}+e^{-s}\cos\theta)
			=\sum_{j=-k}^{k}\beta_j(s)e^{ij\theta},
			\qquad
			\eta_j(s)=\beta_j(s)+2\sum_{\ell=j+1}^{k}\beta_\ell(s).
		\end{equation}
		Since the expression on the left-hand side is real
		and even in $\theta$, we have
		$\beta_{-j}(s)=\beta_j(s)\in\mathbb R$.
		
		Direct differentiation gives
\[
(1+\zeta)\frac{\partial}{\partial s}
P\left(1-e^{-s}+\frac{e^{-s}}2(\zeta+\zeta^{-1})\right)
=(1-\zeta)\zeta\frac{\partial}{\partial\zeta}
P\left(1-e^{-s}+\frac{e^{-s}}2(\zeta+\zeta^{-1})\right).
\]
		Comparing the coefficients of $\zeta^{j+1}$ yields
		\[
		\beta_j'(s)+\beta_{j+1}'(s)
		=(j+1)\beta_{j+1}(s)-j\beta_j(s),
		\qquad 1\le j\le k,
		\]
		where $\beta_{k+1}(s)=0$. Summing over the indices
		from $j$ to $k$ and using \eqref{eq:polynomial-fourier},
		we obtain
		\begin{equation}\label{eq:legendre-weight-derivative}
			\eta_j'(s)=-j\beta_j(s),
			\qquad 1\le j\le k.
		\end{equation}
		
		For $\xi\in\mathbb T$, put
		$u_j=t_j(s)\bar\xi^j$ and
		$V_j=1+2\sum_{\ell=1}^{j}u_\ell$, with $V_0=1$.
		Comparing the logarithmic coefficients in
		\eqref{eq:normalized-loewner} gives
		\begin{equation}\label{eq:loewner-logarithmic-coefficients}
			\frac{t_j'(s)}j
			=\int_{\mathbb T}
			\xi^j(V_{j-1}+u_j)\,d\mu_s(\xi).
		\end{equation}
		Since $V_j=V_{j-1}+2u_j$, it follows from
		\eqref{eq:loewner-logarithmic-coefficients} that
		\begin{equation}\label{eq:loewner-square-derivative}
			\frac{(|t_j(s)|^2)'}j
			=\frac12\int_{\mathbb T}
			(|V_j|^2-|V_{j-1}|^2)\,d\mu_s(\xi).
		\end{equation}
		
		Set
		\[
		\mathcal H(s)=
		\sum_{j=1}^{k}\frac{\eta_j(s)}j(1-|t_j(s)|^2).
		\]
		By \eqref{eq:legendre-weight-derivative} and
		\eqref{eq:loewner-square-derivative},
	\[
	-\mathcal H'(s)
	=\sum_{j=1}^{k}\beta_j(s)(1-|t_j(s)|^2)
	+\frac12\sum_{j=1}^{k}\eta_j(s)
	\int_{\mathbb T}(|V_j|^2-|V_{j-1}|^2)\,d\mu_s(\xi).
	\]
		Using $\eta_j(s)-\eta_{j+1}(s)
		=\beta_j(s)+\beta_{j+1}(s)$,
		$\eta_{k+1}(s)=\beta_{k+1}(s)=0$, and $V_0=1$,
		summation by parts gives
		\[
		-\mathcal H'(s)
		=\sum_{j=1}^{k}\beta_j(s)
		\int_{\mathbb T}
		\left(\frac{|V_j|^2+|V_{j-1}|^2}{2}
		-|u_j|^2\right)d\mu_s(\xi).
		\]
		Since
		$(|V_j|^2+|V_{j-1}|^2)/2-|u_j|^2
		=|V_{j-1}+u_j|^2$, we obtain
		\begin{equation}\label{eq:finite-legendre-energy}
			-\mathcal H'(s)=
			\sum_{j=1}^{k}\beta_j(s)
			\int_{\mathbb T}|V_{j-1}+u_j|^2\,d\mu_s(\xi).
		\end{equation}
		
		We now take $P=P_k$ in \eqref{eq:polynomial-fourier}.
		The addition formula for Legendre polynomials
		\cite[Eq.~14.18.2]{Olv26} gives
		\begin{equation}\label{eq:legendre-addition-positive}
			\beta_j(s)=\frac{(k-j)!}{(k+j)!}
			\left[P_k^j\left(\sqrt{1-e^{-s}}\right)\right]^2
			\ge0,\qquad 0\le j\le k,
		\end{equation}
		where $P_k^j(x)=(-1)^j(1-x^2)^{j/2}P_k^{(j)}(x)$
		is the associated Legendre function.
		
		At $s=0$, the generating function
		\[
		\sum_{k=0}^{\infty}P_k(\cos\theta)z^k
		=(1-ze^{i\theta})^{-1/2}
		(1-ze^{-i\theta})^{-1/2}
		\]
		shows that $\beta_j(0)=\beta_{kj}$. Consequently,
		$\eta_j(0)=\eta_{kj}$ and
		$\mathcal H(0)=\mathcal L_k(f)$.
		
		For each fixed $j$, the coefficient $t_j(s)$ is a
		polynomial in the first $j+1$ Taylor coefficients of
		$f_s$. Hence \eqref{eq:bieberbach} implies that
		$t_j(s)$ is bounded uniformly in $s$. Moreover,
		\eqref{eq:polynomial-fourier} gives
		$\eta_j(s)\to0$ as $s\to\infty$ for every $j\ge1$.
		It follows that $\mathcal H(s)\to0$ as $s\to\infty$.
		Integrating \eqref{eq:finite-legendre-energy} over
		$[0,\infty)$, we obtain
		\begin{equation}\label{eq:legendre-integral-representation}
			\mathcal L_k(f)=
			\sum_{j=1}^{k}\int_0^\infty\beta_j(s)
			\int_{\mathbb T}|V_{j-1}+u_j|^2
			\,d\mu_s(\xi)\,ds\ge0,
		\end{equation}
		where the nonnegativity follows from
		\eqref{eq:legendre-addition-positive}.
		
		Suppose that equality holds in
		\eqref{eq:legendre-nonnegative}. By
		\eqref{eq:legendre-addition-positive},
		\[
		\beta_1(s)=
		\frac{e^{-s}}{k(k+1)}
		\left[P_k'\left(\sqrt{1-e^{-s}}\right)\right]^2>0
		\]
		except at finitely many values of $s$.
		The term corresponding to $j=1$ in
		\eqref{eq:legendre-integral-representation}
		therefore gives
		\[
		\int_{\mathbb T}|1+t_1(s)\bar\xi|^2
		\,d\mu_s(\xi)=0
		\]
		for almost every $s\ge0$. Since $\mu_s$ is a
		probability measure on $\mathbb T$, we have
		$|t_1(s)|=1$ for almost every $s\ge0$.
		The continuity of $t_1(s)$ at $s=0$ gives
		$|t_1|=1$, and hence $|a_2|=2$.
		The equality characterization in
		Conjecture~\ref{conj:bieberbach} implies that
		$f=k_\lambda$ for some $|\lambda|=1$.
		
		Conversely, if $f=k_\lambda$, then $t_j=\lambda^j$
		and every summand in \eqref{eq:legendre-nonnegative}
		vanishes.
	\end{proof}
	
	We next establish two inequalities involving the first
	and third coefficients of an exterior univalent function.
	The second inequality is a consequence of a result
	of Leung and Schober~\cite{LS86}.
	
	\begin{lem}[{\cite[Corollary~2.8]{LS86}}]
		\label{lem:finite-leung-schober}
		Let
		$B(\zeta)=\zeta+b_1\zeta^{-1}+b_2\zeta^{-2}
		+b_3\zeta^{-3}+\cdots$
		be univalent for $|\zeta|>1$. Then
		\begin{equation}\label{eq:leung-schober}
			\operatorname{Re}(b_3+itb_1)\le t
		\end{equation}
		for every real number $t\ge3$.
	\end{lem}
	
	\begin{lem}\label{lem:finite-exterior-support}
		Let
		$B(\zeta)=\zeta+b_0+b_1\zeta^{-1}
		+b_2\zeta^{-2}+b_3\zeta^{-3}+\cdots$
		be univalent for $|\zeta|>1$. Then, for every
		$g\in\mathbb C$ with $|g|\le1$,
		\begin{equation}\label{eq:exterior-support-upper}
			2(1-\operatorname{Re}(b_1\bar g))
			-\operatorname{Re}(b_3\bar g^2)\ge0
		\end{equation}
		and
		\begin{equation}\label{eq:exterior-support-lower}
			3(1-\operatorname{Re}(b_1\bar g))
			+\operatorname{Re}(b_3\bar g^2)\ge0.
		\end{equation}
	\end{lem}
	
	\begin{proof}
		First suppose that $g=1$. Expanding
		\eqref{eq:grunsky-expansion}, we obtain
		$\mathcal G_{22}=b_3+b_1^2/2$.
		Taking $x_2=y_2=1$ and all other coordinates
		equal to zero in \eqref{eq:grunsky-bilinear}
		gives $|\mathcal G_{22}|\le1/2$.
		Since $|b_1|\le1$ by the area theorem~\cite{Gro14},
		we have
		\[
		\operatorname{Re}b_3
		\le\frac{1-\operatorname{Re}(b_1^2)}2
		\le1-(\operatorname{Re}b_1)^2
		\le2(1-\operatorname{Re}b_1).
		\]
		This proves \eqref{eq:exterior-support-upper}
		for $g=1$.
		
		To prove \eqref{eq:exterior-support-lower}
		for $g=1$, take $t=3$ in \eqref{eq:leung-schober}
		for $B-b_0$. This gives
		\begin{equation}\label{eq:leung-schober-endpoint}
			\operatorname{Re}(b_3+3ib_1)\le3.
		\end{equation}
		The rotation
		$B(\zeta)\mapsto e^{-i\pi/4}B(e^{i\pi/4}\zeta)$
		changes $(b_1,b_3)$ to $(-ib_1,-b_3)$.
		Applying \eqref{eq:leung-schober-endpoint} to
		the rotated function yields
		$3\operatorname{Re}b_1-\operatorname{Re}b_3\le3$,
		which is \eqref{eq:exterior-support-lower}
		for $g=1$.
		
		For $|g|=1$, choose $|\lambda|=1$ such that
		$\lambda^2=g$. The rotation
		$B(\zeta)\mapsto\bar\lambda B(\lambda\zeta)$
		changes $(b_1,b_3)$ to
		$(b_1\bar g,b_3\bar g^2)$.
		The inequalities for $g=1$ therefore imply
		\eqref{eq:exterior-support-upper} and
		\eqref{eq:exterior-support-lower} for every $|g|=1$.
		Finally, the left-hand sides of
		\eqref{eq:exterior-support-upper} and
		\eqref{eq:exterior-support-lower} are harmonic
		functions of $g$. The minimum principle extends
		both inequalities to $|g|\le1$.
	\end{proof}
	
	For $p\in\{2,3\}$, put $s_2=-1$ and $s_3=1$.
	It follows from Lemma~\ref{lem:finite-exterior-support}
	that
	\begin{equation}\label{eq:finite-exterior-polynomial}
		p|b_1|^2(1-|b_1|^2)
		\left(1-\frac{\epsilon|b_1|^2}{2}\right)
		+s_p\operatorname{Re}(b_3\bar b_1^2)\ge0,
		\qquad \epsilon\in\{0,1\}.
	\end{equation}
	Indeed, for $b_1\ne0$, take $g=b_1/|b_1|$ in
	\eqref{eq:exterior-support-upper} and
	\eqref{eq:exterior-support-lower}, and multiply
	by $|b_1|^2$. The resulting inequality implies
	\eqref{eq:finite-exterior-polynomial}, since
	\[
	1-|b_1|
	\le(1-|b_1|^2)
	\left(1-\frac{\epsilon|b_1|^2}{2}\right),
	\qquad \epsilon\in\{0,1\},
	\]
	for $|b_1|\le1$. If $b_1=0$,
	\eqref{eq:finite-exterior-polynomial} holds
	with equality.
	
	The coefficient pairs used in the polynomial identities are
	\[
	(b_1,b_3)=
	\left([z^2]C^{-2},[z^4]C^{-2}\right)
	\quad\text{and}\quad
	(b_1,b_3)=\left(c_1,[z^2]C^{-1}\right).
	\]
	The first pair consists of the coefficients of
	$B_0$. The second pair consists of the coefficients
	of the rotated exterior function
	$-iB_1(i\zeta)$. We apply
	\eqref{eq:exterior-support-upper} and
	\eqref{eq:exterior-support-lower} with
	$g=b_1$, $c_1^2$, or $a_3/3$.
	The admissibility condition $|g|\le1$ follows
	from the area theorem for $B_0$ and $B_1$,
	and from \eqref{eq:bieberbach}.
	
	Finally, for complex numbers $x,y$ and $W$ with
	$|W|\le1$, we have
	\begin{equation}\label{eq:finite-disk}
		\frac12(|x|^2+|y|^2)-\operatorname{Re}(Wxy)\ge0.
	\end{equation}
	In the polynomial identities, we take
	$W=a_{j+1}/(j+1)$ or $W=a_2^2-a_3$.
	The bound $|W|\le1$ follows from
	\eqref{eq:bieberbach} in the first case and
	from the area theorem applied to $B_0$ in the second.

	\subsection{Reduction to coefficient deficits}
	\label{sec:deficit-reduction}
	
	Retain $D,\omega,Y$ from Section~\ref{sec:introduction}
	and put $\varepsilon_n=D/n$. For $n\ge9$, write
	\[
	D_{\max}(n)=n-\sqrt{n^2-4n+2},
	\qquad
	\Theta(n)=2\left(1-\frac1n\right)^2.
	\]
	Thus \eqref{eq:overview-deficit-range} and
	\eqref{eq:overview-necessary} can be written as
	$0<D\le D_{\max}(n)$ and $Y/(nD)\ge\Theta(n)$,
	respectively.
	
	\begin{proof}[Proof of Lemma~\ref{lem:overview-reduction}]
		By \eqref{eq:bieberbach}, we have
		$|a_{2n-1}|\le2n-1$. The hypothesis
		$|a_n^2-a_{2n-1}|\ge(n-1)^2$ therefore gives
		\[
		|a_n|^2
		\ge(n-1)^2-|a_{2n-1}|
		\ge n^2-4n+2>0.
		\]
		Consequently, $a_n\ne0$ and
		$D\le D_{\max}(n)$, proving
		\eqref{eq:overview-deficit-range}.
		Figure~\ref{fig:deficit-geometry} shows the phase-normalized Bieberbach disk
		and the portion not excluded by the strict Zalcman inequality.
		\begin{figure}[htbp]
			\centering
			\begin{tikzpicture}[zfig,x=.102cm,y=.102cm]
				\begin{scope}
					\clip (0,0) circle[radius=17];
					\fill[zfigrust!11] (-17,-17) rectangle (17,17);
					\fill[zfigteal!12] (65.61,0) circle[radius=64];
				\end{scope}
				\draw[zfigaxis] (-20,0)--(27,0) node[right] {$\operatorname{Re}$};
				\draw[zfigaxis] (0,-19)--(0,20) node[above] {$\operatorname{Im}$};
				\draw[zfigcurve] (0,0) circle[radius=17];
				\draw[zfigrust,line width=.95pt] plot coordinates {(3.79265,-16.57154) (3.66767,-16.09806) (3.54655,-15.62459) (3.42927,-15.15112) (3.31581,-14.67765) (3.20614,-14.20417) (3.10026,-13.73070) (2.99813,-13.25723) (2.89975,-12.78376) (2.80509,-12.31028) (2.71413,-11.83681) (2.62687,-11.36334) (2.54328,-10.88987) (2.46336,-10.41639) (2.38707,-9.94292) (2.31443,-9.46945) (2.24540,-8.99598) (2.17998,-8.52250) (2.11817,-8.04903) (2.05993,-7.57556) (2.00528,-7.10209) (1.95420,-6.62861) (1.90667,-6.15514) (1.86270,-5.68167) (1.82227,-5.20820) (1.78538,-4.73472) (1.75202,-4.26125) (1.72219,-3.78778) (1.69588,-3.31431) (1.67308,-2.84083) (1.65380,-2.36736) (1.63803,-1.89389) (1.62576,-1.42042) (1.61701,-0.94694) (1.61175,-0.47347) (1.61000,0.00000) (1.61175,0.47347) (1.61701,0.94694) (1.62576,1.42042) (1.63803,1.89389) (1.65380,2.36736) (1.67308,2.84083) (1.69588,3.31431) (1.72219,3.78778) (1.75202,4.26125) (1.78538,4.73472) (1.82227,5.20820) (1.86270,5.68167) (1.90667,6.15514) (1.95420,6.62861) (2.00528,7.10209) (2.05993,7.57556) (2.11817,8.04903) (2.17998,8.52250) (2.24540,8.99598) (2.31443,9.46945) (2.38707,9.94292) (2.46336,10.41639) (2.54328,10.88987) (2.62687,11.36334) (2.71413,11.83681) (2.80509,12.31028) (2.89975,12.78376) (2.99813,13.25723) (3.10026,13.73070) (3.20614,14.20417) (3.31581,14.67765) (3.42927,15.15112) (3.54655,15.62459) (3.66767,16.09806) (3.79265,16.57154)};
				\fill[zfigrust] (3.79265,16.57154) circle[radius=1.1pt] (3.79265,-16.57154) circle[radius=1.1pt];
				\draw[zfigguide] (9,8)--(9,-21) (17,0)--(17,-21);
				\node[zfigmark] at (9,8) {};
				\draw[zfigink!55,line width=.4pt] (9,8)--(14,17);
				\node[zfiglabel,anchor=south west] at (13.5,17) {$\bar\omega^{\,2}a_{2n-1}$};
				\node[zfiglabel,below left] at (0,0) {$0$};
				\node[zfiglabel,below,fill=white,inner sep=1pt] at (17,0) {$2n-1$};
				\draw[{Stealth[length=1.5mm]}-{Stealth[length=1.5mm]},zfigink,line width=.5pt]
				(9,-20.5)--node[below,zfiglabel] {$Y$} (17,-20.5);
				\begin{scope}[shift={(35,0)}]
					\draw[zfigcurve] (0,12)--(5,12);
					\node[zfiglabel,anchor=west,align=left] at (7,12) {Bieberbach boundary\\[-1pt] $|a_{2n-1}|=2n-1$};
					\filldraw[fill=zfigteal!12,draw=zfigteal!75] (0,-1.5) rectangle (5,2.5);
					\node[zfiglabel,anchor=west,align=left] at (7,.5) {$|a_n^2-a_{2n-1}|<(n-1)^2$};
					\filldraw[fill=zfigrust!11,draw=zfigrust!80] (0,-12.5) rectangle (5,-8.5);
					\node[zfiglabel,anchor=west,align=left] at (7,-10.5) {Potential violation\\[-1pt] $|a_n^2-a_{2n-1}|\ge(n-1)^2$};
				\end{scope}
			\end{tikzpicture}
			\caption{The coefficient geometry for $n=9$ and $D=0.9$. The red arc is part of the circle with centre $(n-D)^2$ and radius $(n-1)^2$.}
			\label{fig:deficit-geometry}
		\end{figure}
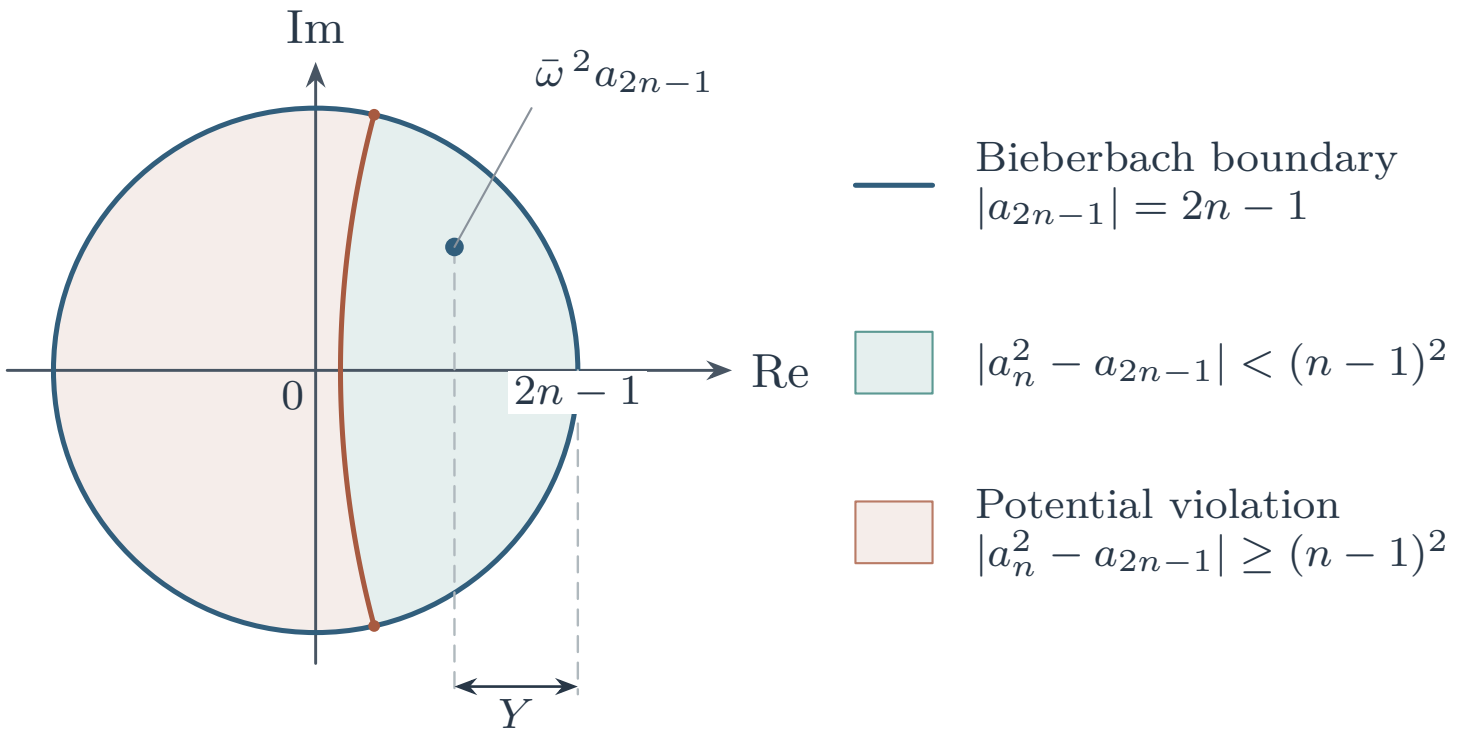

		Since $\omega=a_n/|a_n|$ and
		$\operatorname{Re}(\bar\omega^2a_{2n-1})=2n-1-Y$,
		the hypothesis also gives
		\[
		(n-1)^4
		\le |a_n|^4+|a_{2n-1}|^2
		-2|a_n|^2(2n-1-Y).
		\]
		Using $(n-1)^4=(n^2-2n+1)^2$ and rearranging
		the inequality, we obtain
		\eqref{eq:overview-exact}.
		
		To prove \eqref{eq:overview-necessary},
		put $x=|a_n|$. Since
		$(2n-1)^2-|a_{2n-1}|^2\ge0$ and
		$n^2-x^2=D(n+x)$, division of
		\eqref{eq:overview-exact} by $2nx^2D$ yields
		\begin{equation}\label{eq:deficit-ratio-bound}
			\frac{Y}{nD}
			\ge\frac{n+x}{2n}
			\left(1+\frac{n^2-4n+2}{x^2}\right).
		\end{equation}
		The derivative of the right-hand side of
		\eqref{eq:deficit-ratio-bound} with respect to $x$ is
		\[
		\frac1{2n}
		\left(1-\frac{(n^2-4n+2)(x+2n)}{x^3}\right)<0,
		\qquad 0<x\le n,
		\]
		where the inequality follows from
		$(x+2n)/x^3\ge3/n^2$ and
		$3(n^2-4n+2)>n^2$ for $n\ge9$.
		Evaluating the right-hand side of
		\eqref{eq:deficit-ratio-bound} at $x=n$, we obtain
		\[
		\frac{Y}{nD}
		\ge1+\frac{n^2-4n+2}{n^2}
		=2\left(1-\frac1n\right)^2
		=\Theta(n).
		\]
		This proves \eqref{eq:overview-necessary}.
	\end{proof}

	In deriving \eqref{eq:deficit-ratio-bound}, we discarded
	the nonnegative term $(2n-1)^2-|a_{2n-1}|^2$ in
	\eqref{eq:overview-exact}. The Milin sum $T_{2n-1}$
	provides a lower bound for this term and leads to
	a refinement of \eqref{eq:overview-necessary}.
	
	\begin{lem}\label{lem:target-deficit}
		Under the hypotheses of Lemma~\ref{lem:overview-reduction},
		put
		\begin{equation}\label{eq:corrected-target-deficit}
			Y_*=Y-\frac{(2n-1)^2}{2n^2}
			\left(1-e^{-2T_{2n-1}/(2n-1)}\right).
		\end{equation}
		Then $Y_*\le Y$ and
		\begin{equation}\label{eq:corrected-target-threshold}
			\frac{Y_*}{nD}\ge\Theta(n).
		\end{equation}
	\end{lem}
	
	\begin{proof}
		By \eqref{eq:overview-classical},
		\begin{equation}\label{eq:target-milin-remainder}
			(2n-1)^2-|a_{2n-1}|^2
			\ge(2n-1)^2
			\left(1-e^{-2T_{2n-1}/(2n-1)}\right)\ge0.
		\end{equation}
		Substituting \eqref{eq:target-milin-remainder}
		into \eqref{eq:overview-exact} and using
		$|a_n|\le n$, we obtain
		\[
		2|a_n|^2Y_*
		\ge(n^2-|a_n|^2)(n^2+|a_n|^2-4n+2).
		\]
		Since $n^2-|a_n|^2=D(n+|a_n|)$, division
		by $2nD|a_n|^2$ gives
		\[
		\frac{Y_*}{nD}
		\ge\frac{n+|a_n|}{2n}
		\left(1+\frac{n^2-4n+2}{|a_n|^2}\right)
		\ge\Theta(n),
		\]
		where the last inequality follows from the
		monotonicity of the right-hand side of
		\eqref{eq:deficit-ratio-bound}.
		Finally, $Y_*\le Y$ follows from
		\eqref{eq:corrected-target-deficit} and
		the Milin inequality $T_{2n-1}\ge0$.
	\end{proof}
	\section{Positive representations and radial estimates}
	\label{sec:positive-radial-group}
	
	\subsection{Logarithmic coefficients and positive representations}
	\label{sec:fnd-positive}
	
	Retain $A_j,T_j,L_j$ from Section~\ref{sec:introduction}
	and put $d_j=j-A_j$ for $j\ge1$. In particular,
	$A_1=1$ and $d_1=T_1=L_1=0$.
	For integers $j\ge2$ and $k\ge0$, let
	$w_{j,k}=(1-k/j)_+$, where $x_+=\max\{x,0\}$, and define
	\begin{equation}\label{eq:prefix-logarithmic-quantities}
		\mu_j=\sum_{k=1}^{j-1}w_{j,k}g_k,\qquad
		\sigma_j=\sum_{k=1}^{j-1}kw_{j,k}|g_k|^2,\qquad
		\Phi_j\left(\sum_{k=0}^{\infty}h_kz^k\right)
		=\sum_{k=0}^{j-1}w_{j,k}h_k.
	\end{equation}
	Since $g_k=(t_k-1)/k$, we have
	\begin{equation}\label{eq:relative-coefficient-identity}
		1-|t_k|^2+k^2|g_k|^2=-2k\operatorname{Re}g_k.
	\end{equation}
	Multiplying \eqref{eq:relative-coefficient-identity}
	by $w_{j,k}/k$ and summing over $1\le k\le j-1$,
	we obtain the first identity in
	\begin{equation}\label{eq:prefix-logarithmic-identities}
		-2\operatorname{Re}\mu_j=\sigma_j+\frac{T_j}{j},
		\qquad
		\frac{a_j}{j}=\Phi_j(e^{2G}).
	\end{equation}
	The second identity follows from
	\eqref{eq:overview-exponential}.
	
	We begin with the increment formula
	\eqref{eq:overview-increment}. Its proof does not
	require univalence, a fact that will allow us to
	apply the Lebedev--Milin inequality to complex
	perturbations of the logarithmic coefficients.
	
	\begin{lem}\label{lem:fnd-lm-increments}
		Let
		$C(z)=\exp(\sum_{k=1}^{\infty}t_kz^k/k)
		=\sum_{j=0}^{\infty}c_jz^j$
		be a formal power series, and define $A_j,T_j,L_j,R_j,q_j$
		as in Section~\ref{sec:introduction}.
		Then $q_j>0$, \eqref{eq:overview-increment} holds,
		and $L_j$ is nonnegative and nondecreasing.
		Moreover, for every $j\ge1$,
		\begin{equation}\label{eq:lm-increment-lower}
			L_{j+1}-L_j\ge v_j-\log(1+v_j),
			\qquad
			v_j=\frac{\sum_{k=1}^{j}|t_k|^2-j}{j(j+1)}.
		\end{equation}
	\end{lem}
	
	\begin{proof}
		Since $c_0=1$, we have $A_j\ge1$ and $q_j>0$.
		Comparing the coefficients in
		$zC'(z)=C(z)\sum_{k=1}^{\infty}t_kz^k$ gives
		\begin{equation}\label{eq:logarithmic-recurrence}
			jc_j=\sum_{i=0}^{j-1}t_{j-i}c_i.
		\end{equation}
		Expanding the square in the definition of $R_j$
		and using \eqref{eq:logarithmic-recurrence}, we obtain
		\begin{equation}\label{eq:lm-projection-remainder}
			R_j=\sum_{k=1}^{j}|t_k|^2
			-\frac{j^2|c_j|^2}{A_j}.
		\end{equation}
		In particular, $R_j$ is the squared norm of the
		component of $(t_{j-i})_{i=0}^{j-1}$ orthogonal
		to $(\overline{c_i})_{i=0}^{j-1}$.
		
		Since $A_{j+1}=A_j+|c_j|^2$,
		\eqref{eq:lm-projection-remainder} gives
		\begin{equation}\label{eq:lm-increment-decomposition}
			v_j=q_j-1+\frac{R_j}{j(j+1)}.
		\end{equation}
		On the other hand, the definitions of $T_j$ and $L_j$
		give
		\begin{align*}
			\frac{T_{j+1}}{j+1}-\frac{T_j}{j}
			&=
			\frac{1}{j(j+1)}
			\sum_{k=1}^{j}(1-|t_k|^2)=-v_j,\\
			L_{j+1}-L_j&=v_j-\log q_j.
		\end{align*}
		Substituting \eqref{eq:lm-increment-decomposition}
		into the last identity yields
		\[
		L_{j+1}-L_j
		=\frac{R_j}{j(j+1)}+q_j-1-\log q_j.
		\]
		Since $R_j\ge0$ and $q_j-1-\log q_j\ge0$,
		we obtain \eqref{eq:overview-increment}.
		Together with $L_1=0$, \eqref{eq:overview-increment}
		implies that $L_j$ is nonnegative and nondecreasing.
		
		Finally, \eqref{eq:lm-increment-decomposition}
		gives $0<q_j\le1+v_j$. Hence
		\[
		L_{j+1}-L_j
		=v_j-\log q_j
		\ge v_j-\log(1+v_j),
		\]
		which proves \eqref{eq:lm-increment-lower}.
	\end{proof}
	
	The inequality $L_j\ge0$ in
	Lemma~\ref{lem:fnd-lm-increments} is precisely
	the second Lebedev--Milin inequality
	\cite{Mil77}; see also \cite[p.~138]{deB85}.
	For $f\in\mathcal S$, the Milin inequality
	\cite{Mil77,deB85} gives $T_j\ge0$.
	Combining $T_j,L_j\ge0$ with the Cauchy--Schwarz
	inequality for the coefficient identity
	\eqref{eq:square-root-convolution} yields
	\eqref{eq:overview-classical}.
	
	\begin{proof}[Proof of Lemma~\ref{lem:overview-stability}]
		The increment formula \eqref{eq:overview-increment}
		follows from Lemma~\ref{lem:fnd-lm-increments}.
		By \eqref{eq:square-root-convolution} and
		$\omega=a_n/|a_n|$,
		\[
		\frac12\sum_{j=0}^{n-1}
		|c_j-\omega\overline{c_{n-1-j}}|^2
		=A_n-\operatorname{Re}(\overline\omega a_n)
		=A_n-|a_n|.
		\]
		Adding $n-A_n$ to both sides proves
		\eqref{eq:overview-deficit-identity}.
		Since $T_n,L_n\ge0$ and
		$A_n\ge|a_n|=n-D$ by \eqref{eq:overview-classical},
		we obtain
		\[
		0\le T_n+nL_n
		=n\log\frac{n}{A_n}
		\le-n\log\left(1-\frac Dn\right).
		\]
		Thus \eqref{eq:overview-milin-budget} holds.
	\end{proof}
	
	We next establish the positive representation
	\eqref{eq:overview-positive-representation}.
	The generating function of the kernels
	$\Lambda_{m,k}$ originates in Weinstein's proof
	of the Bieberbach conjecture~\cite{Wei91}.
	For the special-function identities associated
	with Weinstein's proof, see Grinshpan~\cite{Gri98}
	and Koepf and Schmersau~\cite{KS97}.
	
	\begin{lem}\label{lem:fnd-weinstein}
		For integers $k\ge0$ and $0\le x\le1$,
		\begin{equation}\label{eq:weinstein-generating}
			\sum_{m=k}^{\infty}\Lambda_{m,k}(x)z^m
			=
			\frac{\psi_x(z)^k}
			{(1-z)\sqrt{(1-z)^2+4xz}},
		\end{equation}
		where
		\[
		\psi_x(z)=
		\frac{\sqrt{(1-z)^2+4xz}-(1-z)}
		{\sqrt{(1-z)^2+4xz}+(1-z)}.
		\]
		The square root is normalized to have value $1$
		at $z=0$.
	\end{lem}
	
	\begin{proof}[Proof of Lemma~\ref{lem:fnd-weinstein}
		and \eqref{eq:overview-positive-representation}]
		Let $(f_s)_{s\ge0}$ and $(\mu_s)_{s\ge0}$ be as in
		Lemma~\ref{lem:finite-loewner}, and let $t_j(s)$ be
		the logarithmic coefficients of $f_s$.
		For every $k\ge1$, define
		\begin{equation}\label{eq:loewner-energy-density}
			b_k(s)=\int_{\mathbb T}
			\left|1+2\sum_{j=1}^{k-1}t_j(s)\overline\xi^{\,j}
			+t_k(s)\overline\xi^{\,k}\right|^2\,d\mu_s(\xi).
		\end{equation}
		By the local absolute continuity of $t_j(s)$ and
		the measurability of the Fourier moments of $\mu_s$,
		the function $b_k$ is measurable.
		Moreover, $b_k\ge0$ and $b_k$ is independent of $m$.
		Since each $t_j(s)$ is a polynomial in the first
		$j+1$ Taylor coefficients of $f_s$, the Bieberbach
		inequality \eqref{eq:bieberbach} implies that
		$b_k$ is bounded for every fixed $k$.
		
		The generating function of the Chebyshev polynomials
		of the second kind gives
		\begin{align}
			\sum_{m=0}^{\infty}
			U_m(1-x+x\cos\theta)z^m
			&=
			\frac{1}{(1-z)^2+2xz(1-\cos\theta)}
			\notag\\
			&=
			\frac{1+2\sum_{k=1}^{\infty}
				\psi_x(z)^k\cos(k\theta)}
			{(1-z)\sqrt{(1-z)^2+4xz}}.
			\label{eq:weinstein-fourier-expansion}
		\end{align}
		Comparing the $k$th complex Fourier coefficients
		in \eqref{eq:weinstein-fourier-expansion}
		proves \eqref{eq:weinstein-generating}.
		
		We now apply the energy identity
		\eqref{eq:finite-legendre-energy} with $P=U_m$.
		Since
		$U_m(\cos\theta)=\sum_{j=0}^{m}e^{i(m-2j)\theta}$,
		the corresponding weights at $s=0$ are
		$\eta_k(0)=m+1-k$ for $1\le k\le m$.
		Consequently, the function
		\[
		\mathcal H(s)=\sum_{k=1}^{m}
		\frac{\eta_k(s)}{k}(1-|t_k(s)|^2)
		\]
		satisfies $\mathcal H(0)=T_{m+1}$.
		
		For $k\ge1$, the coefficient
		$\Lambda_{m,k}(e^{-s})$ is a polynomial in $e^{-s}$
		with zero constant term. Hence
		$\eta_k(s)\to0$ as $s\to\infty$.
		Since $t_k(s)$ is bounded, we have
		$\mathcal H(s)\to0$ as $s\to\infty$.
		By \eqref{eq:finite-legendre-energy} and
		\eqref{eq:loewner-energy-density},
		\[
		-\mathcal H'(s)=
		\sum_{k=1}^{m}b_k(s)\Lambda_{m,k}(e^{-s}).
		\]
		Integrating over $[0,\infty)$ gives
		\[
		T_{m+1}
		=\sum_{k=1}^{m}\int_0^\infty
		b_k(s)\Lambda_{m,k}(e^{-s})\,ds,
		\]
		which is \eqref{eq:overview-positive-representation}.
		The integrals converge absolutely because $b_k$
		is bounded and
		$\Lambda_{m,k}(e^{-s})=O(e^{-s})$ as $s\to\infty$.
	\end{proof}
	
	The representation \eqref{eq:overview-positive-representation}
	can also be expressed in terms of the nonnegative
	quantities $\mathcal L_\ell(f)$ introduced in
	Lemma~\ref{lem:finite-legendre}.
	Set $\mathcal L_0(f)=0$.
	
	\begin{lem}\label{lem:fnd-legendre}
		For $j\ge1$, let
		\begin{equation}\label{eq:chebyshev-legendre-expansion}
			U_{j-1}(x)=\sum_{\ell=0}^{j-1}
			B_{j-1,\ell}P_\ell(x)
		\end{equation}
		be the expansion of $U_{j-1}$ in Legendre polynomials.
		Then $B_{j-1,\ell}=0$ if $j-1-\ell$ is odd, and
		\begin{equation}\label{eq:legendre-expansion-coefficients}
			B_{j-1,\ell}
			=\frac{2\ell+1}{2}
			\frac{\Gamma((j-\ell)/2)\Gamma((j+\ell+1)/2)}
			{\Gamma((j-\ell+1)/2)\Gamma((j+\ell+2)/2)}
		\end{equation}
		if $j-1-\ell$ is even.
		
		For every $f\in\mathcal S$,
		\begin{equation}\label{eq:legendre-milin-representation}
			T_j=\sum_{\ell=0}^{j-1}
			B_{j-1,\ell}\mathcal L_\ell(f).
		\end{equation}
		Moreover, if $1\le J\le n$ and $J\equiv n\pmod2$,
		then
		\begin{equation}\label{eq:legendre-parity-bound}
			\sum_{\substack{1\le j\le J\\j\equiv n\pmod2}}
			jT_j\le\frac{n(J+1)}2T_n.
		\end{equation}
	\end{lem}
	
	\begin{proof}
		By the orthogonality of Legendre polynomials,
		\begin{equation}\label{eq:legendre-coefficient-integral}
			B_{j-1,\ell}
			=\frac{2\ell+1}{2}\int_{-1}^{1}
			U_{j-1}(x)P_\ell(x)\,dx
			=\frac{2\ell+1}{2}\int_0^\pi
			\sin(j\theta)P_\ell(\cos\theta)\,d\theta.
		\end{equation}
		The parity of $U_{j-1}$ and $P_\ell$ implies that
		$B_{j-1,\ell}=0$ whenever $j-1-\ell$ is odd.
		
		The leading coefficients of $U_\ell$ and $P_\ell$
		give
		\[
		B_{\ell,\ell}=\frac{4^\ell}{\binom{2\ell}{\ell}}.
		\]
		Furthermore, the Legendre differential equation
		\[
		\frac{d}{d\theta}
		\left(\sin\theta\frac{d}{d\theta}
		P_\ell(\cos\theta)\right)
		+\ell(\ell+1)\sin\theta P_\ell(\cos\theta)=0
		\]
		gives, upon multiplication by
		$\cos((j+1)\theta)$ and integration by parts,
		\begin{equation}\label{eq:legendre-degree-recurrence}
			(j+1-\ell)(j+\ell+2)B_{j+1,\ell}
			=(j-\ell)(j+\ell+1)B_{j-1,\ell}.
		\end{equation}
		Indeed, use the identities
		\[
		2\sin\theta\cos((j+1)\theta)
		=\sin((j+2)\theta)-\sin(j\theta)
		\]
		and
		\[
		2\cos\theta\sin((j+1)\theta)
		=\sin((j+2)\theta)+\sin(j\theta)
		\]
		in the integral obtained from the differential equation.
		Formula \eqref{eq:legendre-expansion-coefficients}
		now follows from \eqref{eq:legendre-degree-recurrence},
		the value of $B_{\ell,\ell}$, and
		$\Gamma(x+1)=x\Gamma(x)$.
		In particular, $B_{j-1,\ell}\ge0$.
		
		The passage from the Fourier coefficients
		$\beta_k$ of a polynomial evaluated at $\cos\theta$
		to the weights
		$\eta_k=\beta_k+2\sum_{r=k+1}^{\deg P}\beta_r$
		is linear.
		For $U_{j-1}$, the corresponding weights are $j-k$.
		Applying this linear relation to
		\eqref{eq:chebyshev-legendre-expansion} gives
		\eqref{eq:legendre-milin-representation}.
		
		We also express $\mathcal L_\ell(f)$ using the
		functions $b_k$ defined in
		\eqref{eq:loewner-energy-density}.
		The spherical addition formula for Legendre polynomials,
		together with \eqref{eq:finite-legendre-energy}, gives
		\begin{equation}\label{eq:common-legendre-density}
			\mathcal L_\ell(f)=
			\sum_{k=1}^{\ell}\int_0^\infty
			b_k(s)\frac{(\ell-k)!}{(\ell+k)!}
			\left[P_\ell^k\left(\sqrt{1-e^{-s}}\right)\right]^2\,ds.
		\end{equation}
		Thus \eqref{eq:overview-positive-representation}
		and \eqref{eq:common-legendre-density} involve
		the same nonnegative functions $b_k$.
		
		It remains to prove \eqref{eq:legendre-parity-bound}.
		By \eqref{eq:legendre-degree-recurrence},
		\begin{equation}\label{eq:legendre-sum-identity}
			\sum_{\substack{1\le j\le J\\j\equiv J\pmod2}}
			jB_{j-1,\ell}
			=\frac{(J-\ell)(J+\ell+1)}2B_{J-1,\ell},
		\end{equation}
		where $B_{j-1,\ell}=0$ for $\ell\ge j$.
		Indeed, for $j\ge\ell+1$,
		\[
		(j-\ell)(j+\ell+1)B_{j-1,\ell}
		-(j-2-\ell)(j+\ell-1)B_{j-3,\ell}
		=2jB_{j-1,\ell},
		\]
		with the second term interpreted as zero when
		$j=\ell+1$. Summation over the relevant parity
		gives \eqref{eq:legendre-sum-identity}.
		
		For fixed $\ell$, the expression
		\[
		\frac{(J-\ell)(J+\ell+1)}{J+1}B_{J-1,\ell}
		\]
		is nondecreasing when $J$ increases by two.
		To see this, apply \eqref{eq:legendre-degree-recurrence}
		and use
		\[
		(J+1)(J+2-\ell)(J+\ell+3)
		-(J+3)(J+1-\ell)(J+\ell+2)
		=2\ell(\ell+1)\ge0.
		\]
		Since $J\le n$ and $J\equiv n\pmod2$, we obtain
		\[
		\frac{(J-\ell)(J+\ell+1)}{J+1}B_{J-1,\ell}
		\le
		\frac{(n-\ell)(n+\ell+1)}{n+1}B_{n-1,\ell}
		\le nB_{n-1,\ell}.
		\]
		Combining \eqref{eq:legendre-sum-identity} with
		the last inequality gives
		\[
		\sum_{\substack{1\le j\le J\\j\equiv n\pmod2}}
		jB_{j-1,\ell}
		\le\frac{n(J+1)}2B_{n-1,\ell}.
		\]
		Multiplying by $\mathcal L_\ell(f)\ge0$ and
		summing over $0\le\ell\le n-1$, we obtain
		\eqref{eq:legendre-parity-bound} by
		\eqref{eq:legendre-milin-representation}.
	\end{proof}
	
	We next derive a probabilistic representation of
	the kernels $\Lambda_{m,k}$ from Aomoto's identity
	for averaged characteristic polynomials associated
	with Selberg integrals~\cite{Aom87}.
	
	\begin{lem}\label{lem:fnd-jacobi-probability}
		For integers $0\le k\le m$ and $0\le y\le1$,
		\begin{equation}\label{eq:weinstein-kernel-bound}
			0\le y\Lambda_{m,k}(y^2)\le1.
		\end{equation}
		If $m-k$ is odd, then
		\begin{equation}\label{eq:weinstein-parity-bound}
			y\Lambda_{m,k}(y^2)
			\le1-y^{(m+1)^2-k^2}.
		\end{equation}
	\end{lem}
	
	\begin{proof}
		Put $p=m-k+1$ and let $(t_1,\ldots,t_p)$ be a
		random vector on $(0,1)^p$ with probability density
		proportional to
		\[
		\prod_{i=1}^{p}t_i^{k-1/2}
		\prod_{1\le i<j\le p}|t_i-t_j|.
		\]
		We shall prove that
		\begin{equation}\label{eq:fnd-probability}
			y\Lambda_{m,k}(y^2)
			=\mathbb P\bigl(
			\#\{i:t_i<y^2\}\text{ is odd}\bigr).
		\end{equation}
		
		For $0\le x\le1$, put
		$\Delta(x)=\mathbb E\prod_{i=1}^{p}
		\operatorname{sgn}(t_i-x)$.
		Since the distribution is absolutely continuous,
		\begin{equation}\label{eq:jacobi-sign-identity}
			\Delta(x)=
			1-2\mathbb P\bigl(\#\{i:t_i<x\}\text{ is odd}\bigr).
		\end{equation}
		Differentiating the integral defining $\Delta(x)$
		with respect to $x$ amounts to fixing one variable
		at $x$ and summing over all $p$ choices of that
		variable. By symmetry, all $p$ contributions are
		equal. For each of the remaining variables,
		the factor $|t_i-x|\operatorname{sgn}(t_i-x)$
		reduces to $t_i-x$.
		Consequently, $\Delta'(x)$ is a constant multiple
		of $x^{k-1/2}Q(x)$, where $Q$ is the monic polynomial
		of degree $p-1$ obtained by averaging
		$\prod_{i=1}^{p-1}(x-t_i)$ with respect to the
		probability density proportional to
		\[
		\prod_{i=1}^{p-1}t_i^{k-1/2}
		\prod_{1\le i<j\le p-1}|t_i-t_j|.
		\]
		
		Aomoto's identity~\cite{Aom87} identifies $Q$ as
		a constant multiple of the Jacobi polynomial
		$P_{p-1}^{(2k,1)}(1-2x)$.
		For completeness, in the present normalization
		the identity follows by integrating the derivative
		with respect to $t_i$ of
		$t_i(1-t_i)\prod_{j\ne i}(x-t_j)$ times the density,
		and summing over $1\le i\le p-1$.
		The boundary terms vanish at $t_i=0,1$
		and at $t_i=t_j$.
		Using
		\[
		\frac{s(1-s)(x-t)-t(1-t)(x-s)}{s-t}
		=(x-s)(x-t)+x(1-x),
		\]
		we obtain
		\[
		x(1-x)Q''(x)
		+[2k+1-(2k+3)x]Q'(x)
		+(p-1)(p+2k+1)Q(x)=0.
		\]
		The last equation is the Jacobi differential equation
		for $P_{p-1}^{(2k,1)}(1-2x)$.
		It follows that
		\begin{equation}\label{eq:jacobi-sign-derivative}
			\Delta'(x)
			=c\,x^{k-1/2}P_{m-k}^{(2k,1)}(1-2x)
		\end{equation}
		for some real constant $c$.
		
		On the other hand, expanding the first rational
		expression in \eqref{eq:weinstein-fourier-expansion}
		in powers of $x$ and comparing Fourier coefficients,
		we obtain
		\[
		\Lambda_{m,k}(x)=
		\sum_{j=k}^{m}(-1)^{j-k}
		\binom{2j}{j+k}
		\binom{m+j+1}{2j+1}x^j.
		\]
		Differentiation and the coefficient formula for
		Jacobi polynomials give
		\begin{equation}\label{eq:weinstein-jacobi-derivative}
			\frac{d}{dx}
			\left(1-2\sqrt{x}\Lambda_{m,k}(x)\right)
			=-(m+k+1)x^{k-1/2}
			P_{m-k}^{(2k,1)}(1-2x).
		\end{equation}
		More explicitly, after differentiation, the coefficient
		of $x^{j-1/2}$ on the left-hand side is
		\[
		-(-1)^{j-k}
		\frac{(m+j+1)!}{(m-j)!(j+k)!(j-k)!},
		\]
		which agrees with the coefficient on the right-hand
		side of \eqref{eq:weinstein-jacobi-derivative}.
		
		To determine $c$ in \eqref{eq:jacobi-sign-derivative},
		a change of variables $t_i=xu_i$ gives
		\begin{equation}\label{eq:jacobi-maximum-distribution}
			\mathbb P\left(\max_{1\le i\le p}t_i\le x\right)
			=x^{p(k+1/2)+p(p-1)/2}
			=x^{p(m+k+1)/2}.
		\end{equation}
		At $x=1$, the integral defining $\Delta'(x)$ differs
		from the derivative of the distribution function
		in \eqref{eq:jacobi-maximum-distribution} by the
		factor $2(-1)^p$. Hence
		\[
		\Delta'(1-)=(-1)^p p(m+k+1).
		\]
		Since $P_{p-1}^{(2k,1)}(-1)=(-1)^{p-1}p$,
		\eqref{eq:jacobi-sign-derivative} yields
		$c=-(m+k+1)$.
		Therefore \eqref{eq:jacobi-sign-derivative} and
		\eqref{eq:weinstein-jacobi-derivative} have the same
		right-hand side. Since
		$\Delta(0)=1$ and $\sqrt{x}\Lambda_{m,k}(x)\to0$
		as $x\downarrow0$, we obtain
		\[
		\Delta(x)=1-2\sqrt{x}\Lambda_{m,k}(x).
		\]
		Combining this identity with
		\eqref{eq:jacobi-sign-identity} and taking $x=y^2$
		proves \eqref{eq:fnd-probability}.
		Figure~\ref{fig:weinstein-kernel} illustrates the parity dependence
		in the probability representation \eqref{eq:fnd-probability}.
		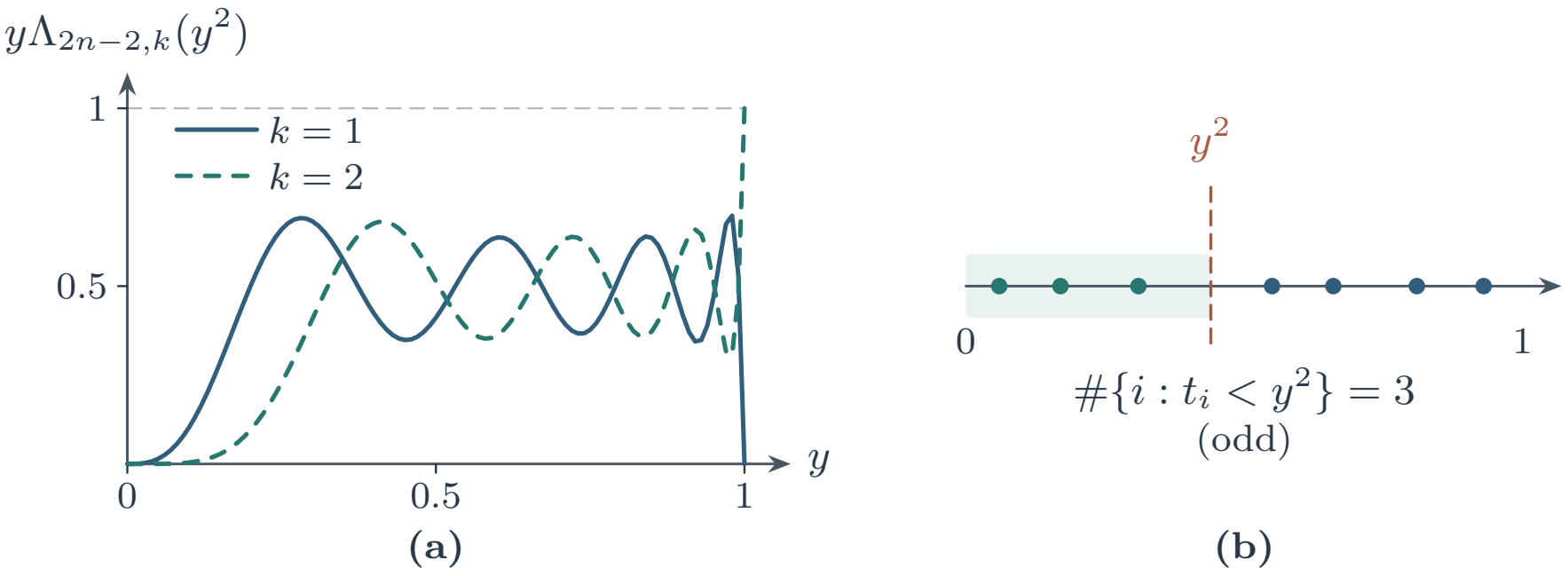
\begin{figure}[htbp]
			\centering
			\begin{tikzpicture}[zfig]
				\begin{scope}[x=4.6cm,y=2.65cm]
					\draw[zfigguide] (0,1)--(1,1);
					\draw[zfigaxis] (0,0)--(1.075,0) node[right] {$y$};
					\draw[zfigaxis] (0,0)--(0,1.10) node[above,align=center] {$y\Lambda_{2n-2,k}(y^2)$};
					\foreach \x/\lab in {0/0,.5/0.5,1/1}
					{\draw[zfigink,line width=.45pt] (\x,0)--++(0,-.025) node[below,zfiglabel] {$\lab$};}
					\foreach \y/\lab in {.5/0.5,1/1}
					{\draw[zfigink,line width=.45pt] (0,\y)--++(-.015,0) node[left,zfiglabel] {$\lab$};}
					\draw[zfigcurve] plot coordinates {(0.00000,0.000000) (0.01000,0.000120) (0.02000,0.000954) (0.03000,0.003195) (0.04000,0.007493) (0.05000,0.014432) (0.06000,0.024516) (0.07000,0.038150) (0.08000,0.055628) (0.09000,0.077121) (0.10000,0.102669) (0.11000,0.132181) (0.12000,0.165432) (0.13000,0.202068) (0.14000,0.241616) (0.15000,0.283491) (0.16000,0.327013) (0.17000,0.371424) (0.18000,0.415912) (0.19000,0.459625) (0.20000,0.501702) (0.21000,0.541297) (0.22000,0.577597) (0.23000,0.609856) (0.24000,0.637409) (0.25000,0.659699) (0.26000,0.676296) (0.27000,0.686906) (0.28000,0.691391) (0.29000,0.689773) (0.30000,0.682236) (0.31000,0.669127) (0.32000,0.650950) (0.33000,0.628352) (0.34000,0.602111) (0.35000,0.573112) (0.36000,0.542328) (0.37000,0.510785) (0.38000,0.479540) (0.39000,0.449641) (0.40000,0.422101) (0.41000,0.397857) (0.42000,0.377746) (0.43000,0.362467) (0.44000,0.352560) (0.45000,0.348379) (0.46000,0.350078) (0.47000,0.357597) (0.48000,0.370661) (0.49000,0.388778) (0.50000,0.411255) (0.51000,0.437212) (0.52000,0.465615) (0.53000,0.495303) (0.54000,0.525035) (0.55000,0.553534) (0.56000,0.579538) (0.57000,0.601854) (0.58000,0.619413) (0.59000,0.631322) (0.60000,0.636917) (0.61000,0.635801) (0.62000,0.627885) (0.63000,0.613406) (0.64000,0.592943) (0.65000,0.567408) (0.66000,0.538026) (0.67000,0.506297) (0.68000,0.473932) (0.69000,0.442786) (0.70000,0.414756) (0.71000,0.391684) (0.72000,0.375234) (0.73000,0.366773) (0.74000,0.367254) (0.75000,0.377099) (0.76000,0.396110) (0.77000,0.423404) (0.78000,0.457380) (0.79000,0.495741) (0.80000,0.535572) (0.81000,0.573482) (0.82000,0.605818) (0.83000,0.628958) (0.84000,0.639669) (0.85000,0.635522) (0.86000,0.615350) (0.87000,0.579701) (0.88000,0.531240) (0.89000,0.475022) (0.90000,0.418538) (0.91000,0.371391) (0.92000,0.344440) (0.93000,0.348169) (0.94000,0.390022) (0.95000,0.470340) (0.96000,0.576466) (0.97000,0.674516) (0.98000,0.698146) (0.99000,0.533586) (1.00000,0.000000)};
					\draw[zfigalt,dashed] plot coordinates {(0.00000,0.000000) (0.01000,0.000000) (0.02000,0.000001) (0.03000,0.000011) (0.04000,0.000047) (0.05000,0.000141) (0.06000,0.000346) (0.07000,0.000738) (0.08000,0.001417) (0.09000,0.002508) (0.10000,0.004164) (0.11000,0.006561) (0.12000,0.009893) (0.13000,0.014377) (0.14000,0.020235) (0.15000,0.027697) (0.16000,0.036989) (0.17000,0.048328) (0.18000,0.061906) (0.19000,0.077892) (0.20000,0.096412) (0.21000,0.117547) (0.22000,0.141326) (0.23000,0.167712) (0.24000,0.196606) (0.25000,0.227834) (0.26000,0.261151) (0.27000,0.296239) (0.28000,0.332709) (0.29000,0.370105) (0.30000,0.407911) (0.31000,0.445562) (0.32000,0.482454) (0.33000,0.517956) (0.34000,0.551430) (0.35000,0.582243) (0.36000,0.609787) (0.37000,0.633498) (0.38000,0.652874) (0.39000,0.667493) (0.40000,0.677034) (0.41000,0.681285) (0.42000,0.680164) (0.43000,0.673723) (0.44000,0.662160) (0.45000,0.645818) (0.46000,0.625186) (0.47000,0.600890) (0.48000,0.573686) (0.49000,0.544438) (0.50000,0.514099) (0.51000,0.483688) (0.52000,0.454256) (0.53000,0.426852) (0.54000,0.402489) (0.55000,0.382106) (0.56000,0.366527) (0.57000,0.356424) (0.58000,0.352284) (0.59000,0.354378) (0.60000,0.362731) (0.61000,0.377112) (0.62000,0.397020) (0.63000,0.421686) (0.64000,0.450090) (0.65000,0.480984) (0.66000,0.512937) (0.67000,0.544378) (0.68000,0.573671) (0.69000,0.599187) (0.70000,0.619390) (0.71000,0.632931) (0.72000,0.638738) (0.73000,0.636115) (0.74000,0.624820) (0.75000,0.605138) (0.76000,0.577929) (0.77000,0.544648) (0.78000,0.507328) (0.79000,0.468520) (0.80000,0.431179) (0.81000,0.398504) (0.82000,0.373710) (0.83000,0.359753) (0.84000,0.359004) (0.85000,0.372887) (0.86000,0.401509) (0.87000,0.443310) (0.88000,0.494789) (0.89000,0.550365) (0.90000,0.602474) (0.91000,0.642000) (0.92000,0.659212) (0.93000,0.645370) (0.94000,0.595247) (0.95000,0.510853) (0.96000,0.406696) (0.97000,0.317029) (0.98000,0.305561) (0.99000,0.478266) (1.00000,1.000000)};
					\draw[zfigcurve] (.08,.94)--(.21,.94) node[right,zfiglabel] {$k=1$};
					\draw[zfigalt,dashed] (.08,.81)--(.21,.81) node[right,zfiglabel] {$k=2$};
					\node[zfigpanel,anchor=north] at (.5,-.17) {(a)};
				\end{scope}
				\begin{scope}[shift={(6.25cm,0)},x=4.15cm,y=2.65cm]
					\fill[zfigteal!10,rounded corners=1pt] (0,.41) rectangle (.44,.59);
					\draw[zfigaxis] (0,.50)--(1.07,.50);
					\draw[zfigrust,line width=.65pt,densely dashed] (.44,.34)--(.44,.80)
					node[above] {$y^2$};
					\foreach \t in {.06,.17,.31} {\fill[zfigteal] (\t,.5) circle[radius=1.75pt];}
					\foreach \t in {.55,.66,.81,.93} {\fill[zfigblue] (\t,.5) circle[radius=1.75pt];}
					\node[zfiglabel,below] at (0,.41) {$0$};
					\node[zfiglabel,below] at (1,.41) {$1$};
					\node[align=center] at (.5,.14) {$\#\{i:t_i<y^2\}=3$\\[-1pt]\footnotesize (odd)};
					\node[zfigpanel,anchor=north] at (.5,-.17) {(b)};
				\end{scope}
			\end{tikzpicture}
			\caption{(a) The normalized Weinstein kernels for $n=5$ and $k=1,2$. (b) A schematic configuration of seven Jacobi variables for $n=5$, $k=2$.}
			\label{fig:weinstein-kernel}
		\end{figure}

		The probability representation
		\eqref{eq:fnd-probability} gives
		\eqref{eq:weinstein-kernel-bound}.
		If $m-k$ is odd, then $p$ is even.
		In this case, the event that all $p$ variables
		lie below $y^2$ is disjoint from the event in
		\eqref{eq:fnd-probability}.
		By \eqref{eq:jacobi-maximum-distribution},
		\[
		\mathbb P\left(\max_{1\le i\le p}t_i<y^2\right)
		=y^{p(m+k+1)}
		=y^{(m+1)^2-k^2}.
		\]
		Thus \eqref{eq:weinstein-parity-bound} follows.
	\end{proof}
	
	Taking $y=\sqrt{x}$ in
	\eqref{eq:weinstein-kernel-bound} gives
	$\Lambda_{m,k}(x)\ge0$ for $0<x\le1$.
	Continuity at $x=0$ establishes the nonnegativity
	of $\Lambda_{m,k}$ asserted in
	Lemma~\ref{lem:overview-positive}.

	\subsection{Radial inequalities from Grunsky positivity}
	\label{sec:fnd-radial}
	
	Retain $G$ from \eqref{eq:relative-logarithm}
	and $V(r),K(r),E(r)$ from
	Lemma~\ref{lem:overview-positive}.
	For $s>0$ and $0<r<1$, put
	\[
	r_s=e^{-s/n},\qquad
	\tau=\frac{1-r}{1+r},\qquad
	\tau_s=\frac{1-r_s}{1+r_s}.
	\]
	We shall use the following weighted sums:
	\begin{align}
		E_k(r)&=k|g_k|^2r^k,\qquad
		E(r)=\sum_{k=1}^{\infty}E_k(r),
		\label{eq:radial-E}\\
		M(r)&=(1-r)^2\sum_{j=1}^{\infty}T_jr^{j-1},
		\label{eq:radial-M}\\
		W(r)&=c(r)\sum_{j=1}^{\infty}jT_jr^{j-1},
		\qquad
		\widetilde W(r)=c(r)
		\sum_{j=1}^{\infty}(-1)^{j-1}jT_jr^{j-1},
		\label{eq:radial-W}
	\end{align}
	where $c(r)=(1-r)^3/(1+r)$.
	
	Since $T_j\ge0$, we have $M(r),W(r)\ge0$.
	Moreover, $W(r)+\widetilde W(r)$ and
	$W(r)-\widetilde W(r)$ are twice the corresponding
	sums restricted to odd and even indices, respectively.
	
	Summing the definition of $T_j$ gives
	\begin{equation}\label{eq:radial-M-logarithmic}
		M(r)=\sum_{k=1}^{\infty}
		\frac{1-|t_k|^2}{k}r^k.
	\end{equation}
	Indeed, for every $k\ge1$,
	\[
	(1-r)^2\sum_{j=k+1}^{\infty}(j-k)r^{j-1}=r^k.
	\]
	Combining \eqref{eq:radial-E},
	\eqref{eq:radial-M-logarithmic}, and
	\eqref{eq:relative-coefficient-identity}, we obtain
	\begin{equation}\label{eq:radial-deficit-decomposition}
		M(r)+E(r)
		=-2\operatorname{Re}G(r)
		=V(r),
	\end{equation}
	which proves \eqref{eq:overview-radial-identity}.
	
	Differentiating $f(z)=k(z)e^{2G(z)}$ gives
	\begin{equation}\label{eq:radial-derivative-identity}
		\frac{f'(\pm r)}{k'(\pm r)}
		=e^{2G(\pm r)}(1+X_\pm),
	\end{equation}
	where
	\begin{equation}\label{eq:radial-X}
		X_+=2\tau\sum_{k=1}^{\infty}kg_kr^k,
		\qquad
		X_-=2\tau^{-1}\sum_{k=1}^{\infty}kg_k(-r)^k.
	\end{equation}
	When the radius $r$ is fixed, we suppress the
	argument $r$ in the notation for the weighted sums.
	
	\begin{lem}\label{lem:fnd-grunsky-radial}
		For $f\in\mathcal S$ and $0<r<1$,
		\eqref{eq:overview-radial-comparison} holds.
		Moreover, if $0<s<r<1$, then
		\begin{equation}\label{eq:grunsky-two-point}
			|f(r)-f(s)|
			\le[k(r)-k(s)]
			\left(
			\frac{|f'(r)|}{k'(r)}
			\frac{|f'(s)|}{k'(s)}
			\right)^{1/2}.
		\end{equation}
	\end{lem}
	
	\begin{proof}
		We first prove \eqref{eq:grunsky-two-point}.
		Apply the Grunsky inequality
		\eqref{eq:grunsky-bilinear} to the exterior
		univalent function $B_0$ defined in
		Section~\ref{sec:finite-positive}.
		The coefficientwise real part of the kernel
		\[
		H(z,w)=
		\log\frac{B_0(1/z)-B_0(1/w)}
		{(1/z-1/w)(1-zw)}
		\]
		has a positive semidefinite coefficient matrix.
		Indeed, by \eqref{eq:grunsky-expansion},
		the kernel $H$ is the difference between
		$\sum_{j=1}^{\infty}(zw)^j/j$ and the Grunsky
		kernel of $B_0$. Positivity follows by taking
		$x=y$ with real coordinates in
		\eqref{eq:grunsky-bilinear}.
		
		For real $r,s\in(0,1)$, applying positivity to
		the difference of the evaluation vectors at $r$
		and $s$ gives
		\begin{equation}\label{eq:grunsky-two-point-positivity}
			2\operatorname{Re}H(r,s)
			\le\operatorname{Re}H(r,r)
			+\operatorname{Re}H(s,s).
		\end{equation}
		The evaluation is justified by first taking finite
		vectors and then passing to the limit, using local
		uniform convergence of the Grunsky series.
		
		Since $B_0(1/z)=1/f(z)$, we have
		\[
		H(r,s)=\log
		\frac{rs(f(r)-f(s))}
		{(r-s)(1-rs)f(r)f(s)}.
		\]
		At the diagonal,
		\[
		\operatorname{Re}H(r,r)
		=\log\frac{r^2|f'(r)|}{(1-r^2)|f(r)|^2}.
		\]
		Substitution into \eqref{eq:grunsky-two-point-positivity}
		gives
		\[
		|f(r)-f(s)|
		\le\frac{(r-s)(1-rs)}
		{\sqrt{(1-r^2)(1-s^2)}}
		\sqrt{|f'(r)f'(s)|}.
		\]
		For the Koebe function,
		\[
		k(r)-k(s)=
		\frac{(r-s)(1-rs)}
		{\sqrt{(1-r^2)(1-s^2)}}
		\sqrt{k'(r)k'(s)}.
		\]
		Hence \eqref{eq:grunsky-two-point} follows.
		
		To prove \eqref{eq:overview-radial-comparison},
		apply the Grunsky inequality to the odd exterior
		univalent function $B_1$ defined in
		Section~\ref{sec:finite-positive}.
		The oddness of $B_1$ implies that its Grunsky
		coefficients $\mathcal G_{ij}$ vanish whenever
		$i+j$ is odd. Consequently, the matrix
		$((-1)^j\mathcal G_{ij})$ is symmetric and satisfies
		the same contraction inequality
		\eqref{eq:grunsky-bilinear}.
		
		It follows that the coefficientwise real part of
		\[
		J(z,w)=
		\log\frac{B_1(1/z)+B_1(1/w)}
		{z^{-1}-z+w^{-1}-w}
		\]
		has a positive semidefinite coefficient matrix.
		Using $B_1(1/z)^2=1/f(z^2)$ and the oddness of $B_1$,
		we obtain
		\begin{align*}
			\operatorname{Re}J(\sqrt r,\sqrt r)
			&=\operatorname{Re}J(-\sqrt r,-\sqrt r)
			=\frac{V(r)}2,\\
			\operatorname{Re}J(\sqrt r,-\sqrt r)
			&=\log\frac{r^{3/2}|f'(r)|}
			{(1+r)|f(r)|^{3/2}}
			=\frac32V(r)-K(r).
		\end{align*}
		For the mixed value, the quotient defining $J$
		is evaluated by taking the limit as $w\to-z$.
		
		Positivity of the $2$-by-$2$ evaluation matrix
		therefore gives
		\[
		\left|\frac32V(r)-K(r)\right|
		\le\frac{V(r)}2.
		\]
		This is equivalent to
		$V(r)\le K(r)\le2V(r)$, as required.
	\end{proof}
	
	\begin{proof}[Proof of \eqref{eq:overview-radial-energy}]
		By \eqref{eq:radial-derivative-identity} and
		\eqref{eq:radial-X},
		\[
		\frac{f'(r)}{k'(r)}
		=e^{2G(r)}(1+2r\tau G'(r)).
		\]
		Taking logarithms of the moduli and using
		\eqref{eq:radial-deficit-decomposition}, we obtain
		\[
		K(r)=E(r)+M(r)
		-\log|1+2r\tau G'(r)|.
		\]
		The elementary inequality
		$\log|1+z|\le\operatorname{Re}z+|z|^2/2$
		and the differentiated identity
		$-2\operatorname{Re}G'=E'+M'$ give
		\begin{equation}\label{eq:radial-energy-intermediate}
			K(r)\ge E(r)+M(r)
			+r\tau(E'(r)+M'(r))
			-2r^2\tau^2|G'(r)|^2.
		\end{equation}
		
		By the Cauchy--Schwarz inequality,
		\begin{align*}
			|G'(r)|^2
			&=
			\left|\sum_{k=1}^{\infty}kg_kr^{k-1}\right|^2\\
			&\le
			\left(\sum_{k=1}^{\infty}k^2|g_k|^2r^{k-1}\right)
			\left(\sum_{k=1}^{\infty}r^{k-1}\right)
			=\frac{E'(r)}{1-r}.
		\end{align*}
		Moreover, differentiating \eqref{eq:radial-M} gives
		\[
		M(r)+r\tau M'(r)
		=\frac{(1-r)^3}{1+r}
		\sum_{j=1}^{\infty}jT_jr^{j-1}=W(r).
		\]
		Since
		\[
		r\tau-\frac{2r^2\tau^2}{1-r}=r\tau^2,
		\]
		substitution into \eqref{eq:radial-energy-intermediate}
		yields
		\[
		K(r)\ge E(r)+W(r)+r\tau^2E'(r),
		\]
		which is precisely \eqref{eq:overview-radial-energy}.
		The proof of Lemma~\ref{lem:overview-positive}
		is complete.
	\end{proof}

	\subsection{Transfer between radii}
	
	The representations
	\eqref{eq:overview-positive-representation} and
	\eqref{eq:common-legendre-density} express the
	Milin sums in terms of the same nonnegative functions
	$b_k$. Consequently, inequalities between the kernels
	at different radii can be integrated against the
	same positive measure.
	
	The following lemma reduces comparisons of integrals against a
	common positive measure to inequalities in finitely many nonnegative
	variables.
	
	\begin{lem}\label{lem:fnd-positive-discretization}
		Let $\mu$ be a finite positive measure and let
		$\varphi_0,\ldots,\varphi_d$ be nonnegative measurable functions with
		$\sum_{i=0}^d\varphi_i=1$. Suppose that $F$ is measurable and
		$\sum_{i=0}^d a_i\varphi_i\le F\le\sum_{i=0}^d b_i\varphi_i$
		pointwise, where $a_i,b_i\in\mathbb R$. Then
		\begin{equation}\label{eq:radial-positive-discretization}
			\sum_{i=0}^d a_i\int\varphi_i\,d\mu\le\int F\,d\mu
			\le\sum_{i=0}^d b_i\int\varphi_i\,d\mu.
		\end{equation}
		The conclusion also holds for the restriction of $\mu$ to any measurable
		set.
	\end{lem}
	
	\begin{proof}
		The integrands are bounded, since the nonnegative functions
		$\varphi_i$ sum to one. Integrating the pointwise inequalities gives
		\eqref{eq:radial-positive-discretization}. The restricted measure is
		also finite and positive, so the argument applies without modification.
	\end{proof}
	
	When several functions $F$ are integrated against the same measure,
	\eqref{eq:radial-positive-discretization} gives simultaneous linear
	inequalities in the common variables $\int\varphi_i\,d\mu$, $0\le i\le d$.
	
	We also need a differential inequality for the
	derivative deficit along a real radius.
	
	\begin{lem}\label{lem:radial-transfer-core}
		For $f\in\mathcal S$ and $x\ge0$, put
		\[
		B(x)=1-\frac{|f'(\tanh x)|}{k'(\tanh x)}.
		\]
		Then $B'\ge0$ and
		\begin{equation}\label{eq:radial-transfer-core}
			B''\le\left(4+\frac{12}{e^3-1}\right)B'.
		\end{equation}
		In particular, $B(x)$ is an increasing concave
		function of $\exp((4+12/(e^3-1))x)$.
	\end{lem}
	
	\begin{proof}
		For $r=\tanh x$, let $a_j(x)$ be the coefficients
		of the normalized Koebe transform
		\[
		\frac{f((z+r)/(1+rz))-f(r)}
		{(1-r^2)f'(r)}
		=z+\sum_{j=2}^{\infty}a_j(x)z^j.
		\]
		Direct differentiation gives
		\begin{equation}\label{eq:koebe-transform-differential}
			a_2'(x)=3a_3(x)-2a_2(x)^2-1,
			\qquad
			B'(x)=2(2-\operatorname{Re}a_2(x))(1-B(x)).
		\end{equation}
		Since the normalized Koebe transform belongs
		to $\mathcal S$, \eqref{eq:bieberbach} gives
		$|a_2(x)|\le2$. Thus $B'(x)\ge0$.
		
		For each fixed $x$, the L\"owner coefficient identities
		obtained from Lemma~\ref{lem:finite-loewner}
		give a family of probability measures $\nu_t$ on
		$\mathbb T$, $0<t<1$, such that
		\begin{equation}\label{eq:koebe-transform-loewner}
			a_2(x)=2\int_0^1\int_{\mathbb T}
			\xi\,d\nu_t(\xi)\,dt,\qquad
			a_3(x)=a_2(x)^2
			-2\int_0^1\int_{\mathbb T}
			t\xi^2\,d\nu_t(\xi)\,dt.
		\end{equation}
		For fixed $x$, start the chain in Lemma~\ref{lem:finite-loewner}
		at the normalized Koebe transform used above. Write
		$f_s(z)=z+A_2(s)z^2+A_3(s)z^3+\cdots$ and
		$m_j(s)=\int_{\mathbb T}\xi^j\,d\mu_s(\xi)$.
		Comparing coefficients in \eqref{eq:normalized-loewner} gives
		\[
		A_2'=A_2+2m_1,\qquad
		(A_3-A_2^2)'=2(A_3-A_2^2)+2m_2 .
		\]
		Multiply the equations by $e^{-s}$ and $e^{-2s}$, respectively,
		and integrate from $0$ to $\infty$. The boundary terms at infinity
		vanish since $|A_2(s)|\le2$ and $|A_3(s)|\le3$.
		With $t=e^{-s}$, let $\nu_t$ be the image of $\mu_{-\log t}$
		under $\xi\mapsto-\xi$. Its first moment changes sign and its
		second moment is unchanged, giving \eqref{eq:koebe-transform-loewner}.
		
		Put $\delta=2-\operatorname{Re}a_2(x)$.
		Using \eqref{eq:koebe-transform-differential}
		and \eqref{eq:koebe-transform-loewner}, together
		with $|\xi|=1$, we obtain
		\begin{equation}\label{eq:koebe-transform-deficit-derivative}
			\delta'
			=4\delta-\delta^2+(\operatorname{Im}a_2(x))^2
			-12\int_0^1\int_{\mathbb T}
			t(\operatorname{Im}\xi)^2\,d\nu_t(\xi)\,dt.
		\end{equation}
		
		Let $\kappa=3/(e^3-1)$, so that
		$\int_0^1(\kappa+3t)^{-1}\,dt=1$.
		The weighted Cauchy--Schwarz inequality and
		\eqref{eq:koebe-transform-loewner} yield
		\[
		(\operatorname{Im}a_2(x))^2
		\le4\int_0^1\int_{\mathbb T}
		(\kappa+3t)(\operatorname{Im}\xi)^2
		\,d\nu_t(\xi)\,dt.
		\]
		Since $(\operatorname{Im}\xi)^2
		=1-(\operatorname{Re}\xi)^2$,
		Jensen's inequality gives
		\[
		\int_0^1\int_{\mathbb T}
		(\operatorname{Im}\xi)^2\,d\nu_t(\xi)\,dt
		\le1-\frac{(\operatorname{Re}a_2(x))^2}{4}
		=\delta-\frac{\delta^2}{4}.
		\]
		Substituting the last two inequalities into
		\eqref{eq:koebe-transform-deficit-derivative},
		we obtain
		\[
		\delta'\le(4+4\kappa)\delta
		-(1+\kappa)\delta^2
		\le(4+4\kappa)\delta.
		\]
		Differentiating the second identity in
		\eqref{eq:koebe-transform-differential}, we conclude
		that
		\[
		B''=2\delta'(1-B)-2\delta B'
		\le(4+4\kappa)B'.
		\]
		Since $4+4\kappa=4+12/(e^3-1)$,
		this proves \eqref{eq:radial-transfer-core}.
		
		Finally, for $\lambda=4+12/(e^3-1)$,
		\eqref{eq:radial-transfer-core} gives
		\[
		\frac{d^2B}{d(e^{\lambda x})^2}
		=\frac{B''-\lambda B'}{\lambda^2e^{2\lambda x}}
		\le0.
		\]
		The concavity assertion follows.
	\end{proof}
	
	The concavity in Lemma~\ref{lem:radial-transfer-core}
	gives, for $0\le x_1<x_2<x_3$,
	\begin{equation}\label{eq:radial-transfer-secant}
		B(x_3)\le B(x_2)
		+\frac{e^{\lambda x_3}-e^{\lambda x_2}}
		{e^{\lambda x_2}-e^{\lambda x_1}}
		\bigl(B(x_2)-B(x_1)\bigr),
		\qquad
		\lambda=4+\frac{12}{e^3-1}.
	\end{equation}
	Since $B(0)=0$, taking $x_1=0$ in
	\eqref{eq:radial-transfer-secant} yields
	\begin{equation}\label{eq:radial-transfer-origin}
		B(x_3)\le
		\frac{e^{\lambda x_3}-1}{e^{\lambda x_2}-1}B(x_2),
		\qquad 0<x_2<x_3.
	\end{equation}
	Thus an upper bound for the derivative deficit
	at one radius gives an explicit upper bound at
	a larger radius. Combining
	\eqref{eq:radial-transfer-origin} with
	\eqref{eq:overview-radial-energy} allows us to
	control the weighted Milin sums and the logarithmic
	coefficient energy at different radii.
	
	\section{Radial kernels and transfer estimates}\label{sec:radial-details}
	
	We retain the notation of Sections~\ref{sec:fnd-positive} and
	\ref{sec:fnd-radial}. The purpose of this section is to compare
	weighted Milin sums and derivative deficits at different radii,
	with bounds uniform for $n\ge N$, where $N$ is a fixed lower bound.
	
	\subsection{Two comparisons for associated Legendre functions}
	\label{sec:fnd-legendre-comparisons}
	
	Let $J_k$ denote the Bessel function of the first kind. The following
	estimate compares normalized associated Legendre functions with Bessel
	functions, uniformly in the order $k$.
	
	\begin{lem}\label{lem:fnd-legendre-bessel}
		Let $l\ge1$, $0\le k\le l$, and $\theta\ge0$. Put $L=l+1/2$.
		Then
		\begin{equation}\label{eq:legendre-bessel-error}
			\left|\sqrt{\frac{(l-k)!}{(l+k)!}}\,|P_l^k(\cos\theta)|
			-|J_k(L\theta)|\right|
			\le\frac{\sqrt6}{12}L\theta^3+
			\frac{\sqrt5}{4}\theta^2+\frac{\theta}{4L}.
		\end{equation}
	\end{lem}
	
	\begin{proof}
		Let $A$ and $B$ be the real symmetric tridiagonal operators on
		$\ell^2(\mathbb Z)$ with zero diagonal and off-diagonal entries
		\[
		A_{j,j+1}=\frac12\sqrt{(L^2-(j+1/2)^2)_+},
		\qquad B_{j,j+1}=\frac L2.
		\]
		Both operators are bounded and self-adjoint. The restriction of $A$ to
		$\operatorname{span}\{e_{-l},\ldots,e_l\}$ is the angular-momentum matrix
		for rotations in the spherical harmonics of degree $l$. The corresponding
		matrix elements satisfy
		\begin{equation}\label{eq:legendre-rotation-elements}
			|(e^{i\theta A})_{k0}|=
			\sqrt{\frac{(l-k)!}{(l+k)!}}\,|P_l^k(\cos\theta)|,
			\qquad |(e^{i\theta B})_{k0}|=|J_k(L\theta)|.
		\end{equation}
		For the first identity, expand the zonal harmonic with its pole
		rotated through $\theta$ in the orthonormal basis $Y_l^j$. The
		addition theorem gives coefficients of modulus
		$\sqrt{4\pi/(2l+1)}\,|Y_l^j(\theta,0)|$.
		The normalization and the addition theorem are given in
		\cite[Eqs.~14.30.1 and~14.30.9]{Olv26}. For the second identity,
		Fourier transformation takes $B$ to multiplication by $L\cos x$.
		The $k$th Fourier coefficient of $e^{iL\theta\cos x}$ is
		$i^k J_k(L\theta)$ by the Jacobi--Anger expansion
		\cite[Section~10.12]{Olv26}.
		
		Put $u(t)=e^{itB}e_0$. Since
		$|A_{j,j+1}-B_{j,j+1}|\le(j+1/2)^2/(2L)$, the triangle inequality and
		$|u_j(t)|=|u_{-j}(t)|$ give
		\begin{equation}\label{eq:legendre-operator-error}
			\|(A-B)u(t)\|
			\le\frac1L\left(\sum_{j\in\mathbb Z}
			(j+1/2)^4|u_j(t)|^2\right)^{1/2}.
		\end{equation}
		By Parseval's identity applied to the first and second derivatives of
		$e^{iz\cos x}$,
		\[
		\sum_{j\in\mathbb Z} j^2J_j(z)^2=\frac{z^2}{2},\qquad
		\sum_{j\in\mathbb Z}j^4J_j(z)^2=\frac{3z^4}{8}+\frac{z^2}{2}
		\quad(z\in\mathbb R).
		\]
		The odd moments vanish. Using $\sum_{j\in\mathbb Z}J_j(z)^2=1$,
		we therefore obtain
		\[
		\sum_{j\in\mathbb Z}(j+1/2)^4|u_j(t)|^2
		=\frac38(Lt)^4+\frac54(Lt)^2+\frac1{16}.
		\]
		Taking square roots in \eqref{eq:legendre-operator-error} yields
		\[
		\|(A-B)u(t)\|\le
		\sqrt{\frac38}Lt^2+\frac{\sqrt5}{2}t+\frac1{4L}.
		\]
		By Duhamel's formula and unitarity,
		\[
		\|(e^{i\theta A}-e^{i\theta B})e_0\|
		\le\int_0^\theta\|(A-B)u(t)\|\,dt
		\le\frac{\sqrt6}{12}L\theta^3+\frac{\sqrt5}{4}\theta^2
		+\frac{\theta}{4L}.
		\]
		Combining the bound for $\|(e^{i\theta A}-e^{i\theta B})e_0\|$ with \eqref{eq:legendre-rotation-elements}
		proves \eqref{eq:legendre-bessel-error}.
	\end{proof}
	
	In the numerical application of \eqref{eq:legendre-bessel-error}, we use
	the rational upper bounds $\sqrt6/12<0.205$ and $\sqrt5/4<0.56$.
	
	\begin{lem}\label{lem:fnd-forbidden-degrees}
		Fix $k\ge1$ and $0\le x<1$. For $j\ge k$, put
		$u_j=\sqrt{(2j+1)(j-k)!/(j+k)!}\,|P_j^k(x)|$, and put $u_{k-1}=0$.
		Let $L>k$ be an integer and
		$a_L=\sqrt{(L^2-k^2)/(4L^2-1)}$. If $x>2a_L$, then, whenever
		$k\le j<j+d\le L$,
		\begin{equation}\label{eq:legendre-degree-growth}
			u_{j+d}\ge \mathrm e^{d\eta}u_j,\qquad
			\eta=\operatorname{arcosh}\frac{x}{2a_L}
			\ge\sqrt{\frac{k^2-1/4}{L^2-1/4}-(1-x^2)}.
		\end{equation}
	\end{lem}
	
	\begin{proof}
		Choose the sign of the normalized associated Legendre functions so
		that the coefficient at degree $k$ is positive. Until positivity has
		been established, let $u_j$ denote the signed value rather than its
		absolute value. The three-term recurrence is
		\begin{equation}\label{eq:associated-legendre-recurrence}
			xu_j=a_{j+1}u_{j+1}+a_ju_{j-1},\qquad
			a_j=\sqrt{\frac{j^2-k^2}{4j^2-1}},\quad j\ge k.
		\end{equation}
		The sequence $(a_j)_{j\ge k}$ is increasing. Since
		$x=2a_L\cosh\eta=a_L(e^\eta+e^{-\eta})$ and $u_{k-1}=0$,
		\eqref{eq:associated-legendre-recurrence} gives
		$u_{k+1}/u_k=x/a_{k+1}\ge e^\eta$. If $k<j<L$ and
		$u_j/u_{j-1}\ge e^\eta$, then
		\[
		\frac{u_{j+1}}{u_j}
		=\frac{x-a_j u_{j-1}/u_j}{a_{j+1}}
		\ge\frac{x-a_Le^{-\eta}}{a_L}=e^\eta.
		\]
		Induction proves that $u_j>0$ for $k\le j\le L$ and
		$u_{j+d}/u_j\ge e^{d\eta}$. Finally, the inequality
		$\operatorname{arcosh}t\ge\sqrt{t^2-1}/t$ for $t\ge1$ gives
		\[
		\eta\ge\frac{\sqrt{x^2-4a_L^2}}x
		\ge\sqrt{x^2-4a_L^2}
		=\sqrt{\frac{k^2-1/4}{L^2-1/4}-(1-x^2)}.
		\]
		This proves \eqref{eq:legendre-degree-growth}.
	\end{proof}
	
	For applications of \eqref{eq:legendre-degree-growth}, let $d$ be an
	even integer with $n\delta-2<d\le n\delta$, where $\delta>2/n$.
	Whenever $k\le j<j+d\le L$,
	\begin{equation}\label{eq:legendre-weighted-shift}
		e^{-s(j+1/2)/n}u_j^2
		\le e^{s\delta-2(n\delta-2)\eta}
		e^{-s(j+d+1/2)/n}u_{j+d}^2.
	\end{equation}
	The map $j\mapsto j+d$ is injective and preserves parity. Summing
	\eqref{eq:legendre-weighted-shift} over the desired degrees bounds the
	weighted mass below a degree cutoff by the total mass times the
	exponential factor in \eqref{eq:legendre-weighted-shift}. The routine
	\href{https://github.com/zhangteng2000/zalcman-verification/blob/cd956ec90597b37034a7f7c0fbf17b8cedae2c42/runtime/local_mass.py}{\texttt{local\_mass.py}} uses a lower bound for $\eta$ in that factor.
	
	\subsection{The radial kernels and their finite-dimensional envelopes}
	\label{sec:fnd-kernel-envelopes}
	
	We express the weighted Milin sums in \eqref{eq:radial-W} as integrals
	of explicit kernels against the common positive measure in
	\eqref{eq:overview-positive-representation}. We retain $c(r)$ and
	$\tau$ from Section~\ref{sec:fnd-radial}.
	For an integer $k\ge1$ and $0<y\le1$, set
	\[
	q_+=\frac{1-r}{\sqrt{(1-r)^2+4y^2r}},\qquad
	q_-=\frac{\sqrt{(1+r)^2-4y^2r}}{1+r},\qquad
	d_+=\frac{q_+}{2}(1+2kq_++q_+^2)
	\mathrm e^{-2k\operatorname{arctanh}q_+}.
	\]
	Define also
	$d_-=\tau^4(1+2kq_-+q_-^2)\mathrm e^{-2k\operatorname{arctanh}q_-}/(2q_-^3)$.
	The expressions at removable endpoints are defined by continuity.
	
	\begin{lem}\label{lem:fnd-physical-density}
		For the kernels in Lemma~\ref{lem:fnd-weinstein},
		\begin{equation}\label{eq:radial-density-identities}
			c(r)\sum_{j=1}^{\infty}j\Lambda_{j-1,k}(y^2)r^{j-1}=d_+,
			\qquad
			c(r)\sum_{j=1}^{\infty}(-1)^{j-1}j\Lambda_{j-1,k}(y^2)r^{j-1}
			=(-1)^k d_-.
		\end{equation}
		If $J=(1-y^2)/\sinh^2(\tfrac12\log(1/r))$, then
		\begin{equation}\label{eq:radial-density-ratio}
			0\le\frac{d_-}{d_+}
			\le\left(\frac{1-\tau^2J}{1+J}\right)^{3/2}
			\le(1+J)^{-3/2}.
		\end{equation}
		The first upper bound is attained for $k=1$. In particular, both
		$d_++(-1)^kd_-$ and $d_+-(-1)^kd_-$ are nonnegative.
	\end{lem}
	
	\begin{proof}
		Differentiate $z$ times the generating function in
		Lemma~\ref{lem:fnd-weinstein}. Evaluation at $z=r$ gives the first identity
		in \eqref{eq:radial-density-identities}, and evaluation at $z=-r$ gives
		the second. Put $w=\sqrt{1+J}$ and $v=\sqrt{1-\tau^2J}$, so that
		$q_+=\tau/v$, $q_-=\tau w$, and
		$(wv)^2-1=J[1-\tau^2(1+J)]\ge0$.
		For $k\ge1$ define the positive function
		\begin{equation}\label{eq:radial-hyperbolic-factor}
			\chi_k(a)=e^{-2ka}(\cosh(2a)+k\sinh(2a)),\qquad
			\chi_k'(a)=-2(k^2-1)e^{-2ka}\sinh(2a)\le0\quad(a\ge0).
		\end{equation}
		The identity
		\begin{equation}\label{eq:radial-density-factorization}
			e^{-2k\operatorname{arctanh}q}(1+2kq+q^2)
			=(1-q^2)\chi_k(\operatorname{arctanh}q)
		\end{equation}
		and $1-q_-^2=v^2(1-q_+^2)$ give
		\[
		\frac{d_-}{d_+}=\left(\frac vw\right)^3
		\frac{\chi_k(\operatorname{arctanh}q_-)}
		{\chi_k(\operatorname{arctanh}q_+)}
		\le\left(\frac vw\right)^3,
		\]
		because $q_-\ge q_+$ follows from $wv\ge1$.
		Since $v\le1$, we obtain both bounds in \eqref{eq:radial-density-ratio}.
		Equality in the first upper bound holds for $k=1$ because $\chi_1\equiv1$.
		The endpoint cases follow by continuity.
	\end{proof}
	
	For $z>1$, let $Q_l(z)=\frac12\int_{-1}^1P_l(t)/(z-t)\,dt$ be the
	Legendre function of the second kind. Write $K_\nu$ for the modified
	Bessel function of the second kind.
	
	\begin{lem}\label{lem:fnd-radial-legendre}
		If $\eta>0$, $r=\mathrm e^{-\eta}$, and $a=l+1/2$, then
		\begin{equation}\label{eq:radial-legendre-generating}
			\sum_{j=1}^{\infty}jB_{j-1,l}r^{j-1}
			=\frac{(2l+1)\mathrm e^\eta}{2}
			\left(-\frac{d}{d\eta}Q_l(\cosh\eta)\right).
		\end{equation}
		Moreover,
		\begin{equation}\label{eq:radial-legendre-bessel-bound}
			(1-\eta^2/12)aK_1(a\eta)-\frac\eta{24}K_0(a\eta)
			\le-\frac{d}{d\eta}Q_l(\cosh\eta)
			\le aK_1(a\eta)+\frac\eta6K_0(a\eta).
		\end{equation}
	\end{lem}
	
	\begin{proof}
		By \eqref{eq:legendre-coefficient-integral} and the Chebyshev
		generating function,
		\[
		\sum_{j=1}^{\infty} B_{j-1,l}r^j
		=\frac{2l+1}{2}\int_{-1}^{1}\frac{rP_l(t)}{1-2rt+r^2}\,dt
		=\frac{2l+1}{2}Q_l(\cosh\eta).
		\]
		Differentiating with respect to $\eta$ gives
		\eqref{eq:radial-legendre-generating}. The integral representation
		\[
		Q_l(\cosh\eta)
		=\int_0^{\mathrm e^{-\eta}}\frac{w^l\,dw}
		{\sqrt{1-2w\cosh\eta+w^2}}
		\]
		follows from the Legendre recurrence and the initial values at $l=0,1$.
		Substituting $w=e^{-t}$ and then $t=\sqrt{\eta^2+x^2}$ gives
		\begin{equation}\label{eq:radial-legendre-integral}
			Q_l(\cosh\eta)=\int_0^\infty \mathrm e^{-at}\frac{H(t,\eta)}{t}\,dx,
			\qquad
			H(t,\eta)=\left(\frac{\sinh((t+\eta)/2)}{(t+\eta)/2}
			\frac{\sinh((t-\eta)/2)}{(t-\eta)/2}\right)^{-1/2}.
		\end{equation}
		At fixed $x$, with $t=\sqrt{\eta^2+x^2}$, we claim that
		\begin{equation}\label{eq:radial-legendre-H-bounds}
			0\le1-H\le\frac{t^2+\eta^2}{24},\qquad
			0\le-\frac{dH}{d\eta}\le\frac{\eta H}{6}.
		\end{equation}
		For $z\ge0$, put $\psi(z)=\coth z-1/z$, with $\psi(0)=0$.
		The inequality $\sinh z\ge z$ gives $\psi'(z)\ge0$.
		The expansion
		$\psi(z)=2z\sum_{j=1}^{\infty}(z^2+\pi^2j^2)^{-1}$
		\cite[Eq.~4.36.3]{Olv26} may be differentiated termwise on compact
		real intervals, since the differentiated summands are bounded by
		$2/(\pi^2j^2)$. It gives
		$\psi'(z)\le1/3$, so $0\le\psi(z)\le z/3$.
		Integration of $\psi$ yields $0\le\log(\sinh z/z)\le z^2/6$.
		Hence $-\log H\le(t^2+\eta^2)/24$, proving the first bound in
		\eqref{eq:radial-legendre-H-bounds}. Since $dt/d\eta=\eta/t$,
		\[
		-\frac1H\frac{dH}{d\eta}
		=\frac14\left[
		\frac{\eta}{t}\left(\psi\left(\frac{t+\eta}{2}\right)
		+\psi\left(\frac{t-\eta}{2}\right)\right)
		+\psi\left(\frac{t+\eta}{2}\right)-\psi\left(\frac{t-\eta}{2}\right)
		\right].
		\]
		The bounds on $\psi$ and $\psi'$ show that the expression is between
		zero and $\eta/6$, proving the second bound.
		
		The integral in \eqref{eq:radial-legendre-integral} with $H$ replaced
		by $1$ is $K_0(a\eta)$, by the substitution $x=\eta\sinh u$
		and the integral representation in \cite[Eq.~10.32.9]{Olv26}.
		Differentiation in $\eta$ gives $-aK_1(a\eta)$.
		Differentiation under the integral sign is justified locally in $\eta>0$
		by exponential decay. By \eqref{eq:radial-legendre-H-bounds}, the loss
		in the derivative bound caused by the factor $1-H$ is at most
		\[
		\frac\eta{24}\int_0^\infty \mathrm e^{-at}
		(a/t^2+1/t^3)(t^2+\eta^2)\,dx
		=\frac{\eta^2}{12}aK_1(a\eta)+\frac\eta{24}K_0(a\eta).
		\]
		The equality follows by integrating
		$\partial_x(x\mathrm e^{-at}/t)$ over $(0,\infty)$.
		The term containing $-dH/d\eta$ is nonnegative and, by
		\eqref{eq:radial-legendre-H-bounds}, is at most $\eta K_0(a\eta)/6$.
		Combining the lower and upper estimates proves
		\eqref{eq:radial-legendre-bessel-bound}.
	\end{proof}
	
	For $s>0$ and $n\ge N$, use $r_s$ from Section~\ref{sec:fnd-radial}
	and put $v_l=(l+1/2)/n$.
	Define
	\begin{equation}\label{eq:bessel-weight-function}
		L(z)=\mathrm e^z zK_1(z)=\int_0^\infty \mathrm e^{-t}\sqrt{t(t+2z)}\,dt,
		\qquad L(0)=1.
	\end{equation}
	By \eqref{eq:bessel-weight-function}, $L$ is increasing and concave
	and $L'(0)=1$. Moreover,
	\begin{equation}\label{eq:bessel-weight-ratio}
		1\le\frac{L(sv)}{L(hv)}\le\sqrt{\frac sh},
		\qquad s\ge h>0,\quad v\ge0.
	\end{equation}
	The upper bound follows by comparing $t+2sv$ with $(s/h)(t+2hv)$
	inside the integral.
	To obtain an enclosure uniform for $n\ge N$, suppose $N\ge s/4$ and put
	$\beta=e(s/N)^2(1+\log(4N/s))$, and set
	\begin{equation}\label{eq:radial-legendre-relative-errors}
		\delta_-(N,s)=\mathrm e^{-s^2/(8N^2)}
		(1-s^2/(12N^2)-\beta/24),\qquad
		\delta_+(N,s)=\mathrm e^{s^2/(8N^2)}(1+\beta/6).
	\end{equation}
	Only positive values of $\delta_-$ are used. For $q\ge1$,
	$K_0(q)/(qK_1(q))\le1$. For $q\le1$, the integral definitions give
	$qK_1(q)\ge \mathrm e^{-q}$ and $K_0(q)\le1+\log(2/q)$.
	The function $n^{-2}(1+\log(4n/s))$ decreases for $n\ge N$ under the
	stated assumption. Also
	\[
	\mathrm e^{-\eta^2/8}\le
	\frac{2c(\mathrm e^{-\eta})\mathrm e^\eta}{\eta^3}
	=\frac{(\sinh(\eta/2)/(\eta/2))^3}{\cosh(\eta/2)}
	\le \mathrm e^{\eta^2/8}.
	\]
	Consequently, \eqref{eq:radial-legendre-bessel-bound} gives the relative
	error bounds \eqref{eq:radial-legendre-relative-errors}, uniformly in $l$
	and $n\ge N$.
	
	For $D>0$ and a fixed reference parameter $h>0$, assign to degree $l$ the
	nonnegative mass
	\begin{equation}\label{eq:spherical-reference-mass}
		m_l=\frac{(2l+1)h^2e^{-hv_l}\mathcal L_l(f)}{2nD}.
	\end{equation}
	Substituting the Legendre expansion of $T_j$ from
	Lemma~\ref{lem:fnd-legendre} into $2nW(r_s)/D$, the contribution of
	degree $l$ lies in
	\begin{equation}\label{eq:spherical-density-enclosure}
		m_l(s/h)^2\mathrm e^{-(s-h)v_l}L(sv_l)
		[\delta_-(N,s),\delta_+(N,s)].
	\end{equation}
	Since $B_{j-1,l}=0$ when $j-1-l$ is odd, restricting the sum of
	\eqref{eq:spherical-density-enclosure} to even or odd $l$ gives the
	contribution of odd or even $j$, respectively. The same enclosure
	holds for the restriction of the common driving measure to any
	measurable subset, by the nonnegative integral representation of
	$\mathcal L_l(f)$.

	The measures to which we apply Lemma~\ref{lem:fnd-positive-discretization}
	are finite. Indeed, \eqref{eq:overview-radial-energy} bounds the masses
	associated with $W(r)$ and $E(r)$. Taking $s=h$ in
	\eqref{eq:spherical-density-enclosure} and using
	$\delta_-(N,h)>0$ also bounds $\sum_{l=0}^{\infty}m_lL(hv_l)$.
	
	To apply \eqref{eq:radial-positive-discretization}, we use piecewise
	linear upper and lower bounds for the kernels. On an interval of length
	$d$, the error of linear interpolation of a twice differentiable
	function $F$ is at most $d^2\sup|F''|/8$. For
	$P(v)=\mathrm e^{-(s-h)v}$ and $L(sv)$, the first function is decreasing and convex
	and the second is increasing and concave. If $P_0,P_1,L_0,L_1$ are their
	endpoint values, the product of their chords differs from the chord of
	the product by at most $|P_1-P_0||L_1-L_0|/4$.
	The concave factor lies above its chord and at most
	$d(D_+-D_-)/4$ above it, where $D_+,D_-$ are upper and lower bounds for
	its derivative. Adjacent chord slopes give bounds for $D_-$ and $D_+$; at zero one
	uses $sL'(0)=s$, and at the final endpoint one uses zero as a lower bound.
	The chord estimates bound the factor $e^{-(s-h)v}L(sv)$ in
	\eqref{eq:spherical-density-enclosure} on every bounded mesh interval.
	On the unbounded interval we use the weighted mass $m_lL(hv_l)$ and
	\eqref{eq:bessel-weight-ratio}.
	
	For the energy measure, the mass at $x=k/n$ is
	$n(1+x)E_k(r_h)/D$. A diagonal energy weight $a+bx$ at radius $s$
	therefore has density
	$\mathrm e^{-(s-h)x}[b+(a-b)/(1+x)]$.
	Writing $d=s-h\ge0$, its second derivative in absolute value is at most
	\begin{equation}\label{eq:radial-energy-interpolation-error}
		\mathrm e^{-dx}\left[d^2\max\{|a|,|b|\}
		+2\left(d+\frac1{1+x}\right)\frac{|a-b|}{(1+x)^2}\right].
	\end{equation}
	Applying the interpolation error bound to
	\eqref{eq:radial-energy-interpolation-error} gives the upper and lower
	bounds for the energy kernel. The source constraints are $T_n/D$ on the matching spherical
	measure and $n\sigma_n/D$ on the energy measure, with $\sigma_n$ as in
	\eqref{eq:prefix-logarithmic-quantities}.
	The gamma quotient in Lemma~\ref{lem:fnd-legendre}, together with
	log-convexity of $\Gamma$, bounds their densities below by
	$2\mathrm e^{hv}/[h^2\sqrt{(1+1/(2N))^2-v^2}]$ on $v<1$ and
	$(1-x)\mathrm e^{hx}/(1+x)$ on $0\le x<1$, respectively.
	
	\subsubsection{Comparisons on a fixed part of the driving measure}
	
	We now restrict the driving measure to a set on which the small-angle
	or degree-growth estimate is uniform. At a driving point $(k,y)$,
	\eqref{eq:spherical-reference-mass} and the positive representation of
	$\mathcal L_l(f)$ give the density of $m_l$ as
	$h^2v_l\mathrm e^{-hv_l}|P_l^k(\sqrt{1-y^2})|^2(l-k)!/[D(l+k)!]$.
	The density of the full physical mass at radius $h$ is $nd_+/D$.
	For the odd physical mass it is $n(d_++(-1)^kd_-)/D$.
	
	Suppose first that $k$ is fixed and $q_+\in[q_0,q_1]\subset(0,1)$ at
	radius $h$. Put
	\[
	\theta_0=\frac h2\sqrt{q_1^{-2}-1},\qquad
	\theta_1=N\sinh(h/(2N))\sqrt{q_0^{-2}-1},\qquad
	\theta_2=
	\begin{cases}
		\theta_1/\sqrt{1-(\theta_1/N)^2},&\theta_1<N,\\
		\pi\theta_1/2,&\theta_1\ge N .
	\end{cases}
	\]
	Indeed, $y=\sinh(h/(2n))\sqrt{q_+^{-2}-1}$, so
	$\theta_0\le ny\le\theta_1$ by monotonicity of $\sinh u/u$.
	If $\theta_1<N$, integrate the derivative of $\arcsin$ up to $y$,
	using $y\le\theta_1/N$. Otherwise use
	$y\le\arcsin y\le\pi y/2$ on $[0,1]$.
	Thus $\theta_0\le n\arcsin y\le\theta_2$ in both cases.
	On a degree interval $\alpha\le v_l\le\beta$ with $\alpha>0$,
	Lemma~\ref{lem:fnd-legendre-bessel} therefore gives the error bound
	\begin{equation}\label{eq:small-angle-legendre-error}
		\epsilon_{\alpha,\beta}
		=\frac{0.205\beta\theta_2^3+0.56\theta_2^2+\theta_2/(4\alpha)}{N^2}.
	\end{equation}
	The constants $0.205$ and $0.56$ are the rational upper bounds in \eqref{eq:legendre-bessel-error}. An interval enclosure for
	$|J_k(z)|$ on $[\alpha\theta_0,\beta\theta_2]$, enlarged by
	$\epsilon_{\alpha,\beta}$ from \eqref{eq:small-angle-legendre-error}
	and intersected with $[0,1]$, encloses the modulus of the normalized
	associated Legendre function. Squaring both endpoints therefore
	encloses its squared modulus.
	
	For one parity of $l$, the number of degrees in any half-open interval
	$[\alpha,\beta)$ differs from $n(\beta-\alpha)/2$ by at most one.
	Multiplying the squared-modulus enclosure obtained from the Bessel estimate by the bounds for
	$v \mathrm e^{-hv}$ and for a nonnegative piecewise linear function $\varphi(v)$
	therefore bounds the sum of $m_l\varphi(v_l)$ over that interval.
	Divide by the positive density $nd_+/D$, or by
	$n(d_++(-1)^kd_-)/D$ in the odd case, and sum over the partition.
	After cancellation of $n$ and $D$, the coefficient is $h^2/(2d_+)$,
	or $h^2/[2(d_++(-1)^kd_-)]$, and the interval-length factor is
	$[(\beta-\alpha-2/N)_+,\beta-\alpha+2/N]$.
	This gives a two-sided bound for the mass in each small-angle interval.
	If the small-angle hypotheses fail, the lower bound is zero and the
	upper bound is $2/\delta_-(N,h)$ for the full mass or
	$1/\delta_-(N,h)$ for the odd-index mass. Both follow from
	\eqref{eq:spherical-density-enclosure} at $s=h$ and $L(hv)\ge1$.
	
	For the forbidden-degree comparison, consider a driving cell on which
	$k\ge1$ and $ny/k\le U$. Fix a degree cutoff $b$ and a shift
	$\delta>2/N$ for which
	$(1-1/(4k^2))/(b+\delta)^2-U^2>0$.
	Choose an even integer $d$ with $n\delta-2<d\le n\delta$.
	Let $p_l=\sqrt{(2l+1)(l-k)!/(l+k)!}\,P_l^k(\sqrt{1-y^2})$ be the
	normalized associated Legendre function. Lemma~\ref{lem:fnd-forbidden-degrees},
	applied up to degree $l+d$, and the monotonicity of $L$ give, for $v_l\le b$,
	\begin{equation}\label{eq:radial-forbidden-degree-ratio}
		\frac{\mathrm e^{-sv_l}p_l^2L(sv_l)}
		{\mathrm e^{-s(v_l+d/n)}p_{l+d}^2L(s(v_l+d/n))}
		\le
		\exp\left\{s\delta-2(\delta-2/N)k
		\sqrt{\frac{1-1/(4k^2)}{(b+\delta)^2}-U^2}\right\}.
	\end{equation}
	Since $l\mapsto l+d$ is injective and preserves parity, summing
	\eqref{eq:radial-forbidden-degree-ratio} and applying
	\eqref{eq:spherical-density-enclosure} bounds the mass below $b$ by the
	full mass multiplied by the exponential in
	\eqref{eq:radial-forbidden-degree-ratio} and the factor
	$\delta_+(N,s)/\delta_-(N,s)$.
	Only mesh functions whose entire support lies below $b$ are included on
	the left. The square root and shift hypotheses are checked on the whole
	driving cell, and the minimum of all admissible factors and the trivial
	bound one is used.
	
	\subsubsection{Comparisons between radii and at the target index}
	
	The ratio of the densities in \eqref{eq:radial-density-identities} can be evaluated without summing a series. If
	$r_s=\mathrm e^{-s/n}$, $r_h=\mathrm e^{-h/n}$, and $s\ge h$, put
	$t=\sinh(s/(2n))/\sinh(h/(2n))$, $q=q_+(r_h)$, $w=kq$, and
	$A=\sqrt{1+(t^2-1)q^2}$. Then $q_+(r_s)=tq/A$ and
	\begin{equation}\label{eq:radial-density-transfer}
		\frac{d_+(r_s)}{d_+(r_h)}
		=\frac tA\frac{1+2wt/A+q^2t^2/A^2}{1+2w+q^2}
		\exp\left(-2w\int_1^t\frac{dx}{\sqrt{1+(x^2-1)q^2}}\right).
	\end{equation}
	The integral decreases as $q$ increases. Its value at $q=0$ is $t-1$;
	otherwise it is
	$q^{-1}\log[(\sqrt{1+(t^2-1)q^2}+tq)/(1+q)]$.
	For $n\ge N$, monotonicity of $\sinh z/z$ and $\tanh z/z$ gives
	\begin{equation}\label{eq:radial-parameter-ratios}
		\frac sh\le t\le\frac sh\frac{\sinh(s/(2N))}{s/(2N)},\qquad
		\frac sh\left(1-\frac{s^2}{12N^2}\right)
		\le\frac{\tau_s}{\tau_h}\le\frac sh.
	\end{equation}
	In addition,
	\begin{equation}\label{eq:radial-density-monotonicity}
		\frac{d_+(r_s)}{\tau_s}\le\frac{d_+(r_h)}{\tau_h}.
	\end{equation}
	For this last assertion, the factor
	\[
	\frac{q_+(r_s)}{\tau_s}=\frac{\cosh(s/(2n))}
	{\sqrt{y^2+\sinh^2(s/(2n))}}
	\]
	decreases with $s$. The product in \eqref{eq:radial-density-factorization} decreases with
	$q$, because $\chi_k$ is nonincreasing by
	\eqref{eq:radial-hyperbolic-factor}. Since $q_+(r_s)$ increases with $s$,
	\eqref{eq:radial-density-monotonicity} follows from the definition of $d_+$.
	We use \eqref{eq:radial-density-monotonicity} together with
	\eqref{eq:radial-density-transfer} to bound the ratio on each driving cell.
	
	For odd $k$, the odd-index density $d_+-d_-$ vanishes at $y=1$.
	To bound ratios involving $d_+-d_-$, we remove the common zero before
	performing interval division. Put
	$b=\tau^2$, $x=k\tau$, $w=\sqrt{1+J}$, and $v=\sqrt{1-bJ}$.
	Suppose $b(1+J)<1$. With
	\[
	a=\frac{1-b(1+J)}{v^2(w+1/v)},\qquad
	c=\frac{a[2x+b(w+1/v)]}{1+2x/v+b/v^2},\qquad
	R=d_-/d_+,
	\]
	one has
	\begin{equation}\label{eq:radial-odd-cancellation}
		-\frac{\log R}{J}
		=-\frac{\log(1-bJ)}{2J}
		+\frac{3\log(1+J)}{2J}
		-\frac{\log(1+cJ)}J
		+\frac{2k}{J}
		[\operatorname{arctanh}(\tau w)-\operatorname{arctanh}(\tau/v)].
	\end{equation}
	Every quotient in \eqref{eq:radial-odd-cancellation} has a continuous
	extension to $J=0$. The term containing the difference of inverse
	hyperbolic tangents lies between $2xa$ and
	$2xa/[1-b(1+J)]$, and the first term lies between zero and
	$b/[2(1-bJ)]$. By \eqref{eq:radial-density-ratio},
	$-\log R/J\ge\log(1+J)/J$. Since
	$(1-R)/J=(1-e^{-J(-\log R/J)})/J$, the bounds in
	\eqref{eq:radial-odd-cancellation} give enclosures for $1+R$ and
	$(1-R)/J$, including their values at $J=0$. Thus the interval calculations
	need not divide by an interval containing the vanishing factor $J$.
	
	\begin{lem}\label{lem:fnd-exponential-target}
		Let $r=\mathrm e^{-h/n}$, and suppose $(2n-1)\sinh(h/(2n))\le h$.
		For $q=q_+(r)$ and every $a\ge0$, put $c=\cosh(a/2)$ and $t=\sinh(a/2)$.
		Then
		\begin{equation}\label{eq:target-kernel-upper-bound}
			\frac{\Lambda_{2n-2,k}(y^2)}{d_+(r)/\tau}
			\le\min\left\{
			\frac{2\mathrm e^{2k\operatorname{arctanh}q}}
			{\sqrt{1-q^2}(1+2kq+q^2)},\quad
			\frac{\mathrm e^{2h(c+t/q)-ka}}
			{2(qc+t)(1+2kq+q^2)}\right\}.
		\end{equation}
		The first expression increases with $q$, and the second decreases with $q$.
	\end{lem}
	
	\begin{proof}
		The first bound in \eqref{eq:target-kernel-upper-bound} follows from
		$y\Lambda_{2n-2,k}(y^2)\le1$ in Lemma~\ref{lem:fnd-jacobi-probability}
		and the definition of $d_+$. For the second bound, all Laurent coefficients of $U_{2n-2}(1-y^2+y^2\cos\theta)$ are nonnegative. Evaluate
		at the imaginary angle $i(2\operatorname{arctanh}q+a)$ and retain its
		$k$th term. If
		$\phi=2\operatorname{arsinh}(y\sinh(\operatorname{arctanh}q+a/2))$,
		this gives
		\[
		y\Lambda_{2n-2,k}(y^2)
		\le y\mathrm e^{-k(2\operatorname{arctanh}q+a)}
		\frac{\sinh((2n-1)\phi)}{\sinh\phi}.
		\]
		Here $(2n-1)\phi\le2h(c+t/q)$ and
		$\sinh\phi\ge2\sinh(h/(2n))(c+t/q)$.
		Substitution into the formula for $d_+$ gives the second bound in
		\eqref{eq:target-kernel-upper-bound}. By
		\eqref{eq:radial-density-factorization}, the first expression in
		\eqref{eq:target-kernel-upper-bound} equals
		$2/[(1-q^2)^{3/2}\chi_k(\operatorname{arctanh}q)]$ and increases with $q$.
		In the second expression the numerator is nonincreasing and the
		positive denominator is increasing with $q$.
	\end{proof}
	
	On a driving cell, one may use any of the bounds in
	Lemma~\ref{lem:fnd-exponential-target} and take their minimum before
	integration. In the odd channel they are divided by $1+(-1)^kR$.
	For odd $k$, the estimate
	$y\Lambda_{2n-2,k}(y^2)\le1-y^{(2n-1)^2-k^2}$ from
	Lemma~\ref{lem:fnd-jacobi-probability} cancels the same endpoint factor
	$J$. The resulting target-kernel ratio has a finite bound at $y=1$.
	
	\subsubsection{Function-value constraints}
	
	In the notation of Lemma~\ref{lem:fnd-physical-density}, the density
	of $M(r)$ in \eqref{eq:radial-M} is
	$m_+=q_+\mathrm e^{-2k\operatorname{arctanh}q_+}$.
	Thus
	$m_+/d_+=2/(1+2kq_++q_+^2)$.
	The alternating density has sign $(-1)^k$ and absolute ratio
	$R_m=(v/w)\exp[-2k(\operatorname{arctanh}(\tau w)
	-\operatorname{arctanh}(\tau/v))]$, where
	$w=\sqrt{1+J}$ and $v=\sqrt{1-\tau^2J}$ as in that lemma.
	Hence $R_m\le(1+J)^{-1/2}$ and $d_-/d_+\le R_m$.
	To prove $d_-/d_+\le R_m$, divide the two ratios and use
	$1+2k\tau w+\tau^2w^2\le w^2(1+2k\tau/v+\tau^2/v^2)$.
	It follows that the value-to-derivative density ratio in the subtractive
	parity is at most $m_+/d_+$, and in the additive parity is at most
	$[m_+/d_+]\min\{2,(1+(1+J)^{-1/2})/(1+d_-/d_+)\}$.
	For the subtractive parity, the inequality follows from
	$(1-R_m)/(1-d_-/d_+)\le1$. For the additive parity, the bound is obtained
	by comparing $(1+R_m)/(1+d_-/d_+)$ with its upper bounds. The quotients
	are taken after cancelling the common zero at $J=0$, as in
	\eqref{eq:radial-odd-cancellation}.
	
	Put $B(r)=1-\mathrm e^{-K(r)}$ and use the radial quantities
	\eqref{eq:radial-E}--\eqref{eq:radial-X}, suppressing $r$ at a fixed radius.
	Using \eqref{eq:overview-radial-comparison} and
	\eqref{eq:overview-radial-energy}, we obtain
	\begin{equation}\label{eq:radial-function-value-bounds}
		B\le2(M+E),\qquad W\le2M+E,\qquad
		W+\tau\sum_{k=1}^{\infty}kE_k\le2M+\frac32E.
	\end{equation}
	The first bound in \eqref{eq:radial-function-value-bounds} follows from
	$B\le K\le2V=2(M+E)$. The second follows from $E+W\le K\le2(M+E)$.
	To prove the third, use \eqref{eq:radial-X} and differentiate
	$V=M+E=-2\operatorname{Re}G$. We obtain
	\[
	V-\operatorname{Re}X_+=W+E+\tau\sum_{k=1}^{\infty}kE_k.
	\]
	Since $|X_+|^2\le E$ by Cauchy--Schwarz and
	$\log|1+X_+|\le\operatorname{Re}X_++|X_+|^2/2$,
	\[
	K=V-\log|1+X_+|\ge W+\frac E2+\tau\sum_{k=1}^{\infty}kE_k.
	\]
	Combining this lower bound with $K\le2(M+E)$ proves the third inequality.
	At $r=r_s$, use $n\tau_s\ge(s/2)(1-s^2/(12N^2))$ to make the coefficient
	of the weighted energy sum uniform for $n\ge N$.
	
	Finally let $r_a>r_b$, and set $t=k(r_b)/k(r_a)$.
	The two-point inequality in Lemma~\ref{lem:fnd-grunsky-radial} gives
	\begin{equation}\label{eq:radial-function-value-chord}
		1-\mathrm e^{-V(r_a)}
		\ge\frac{1-t}{2}[B(r_a)+B(r_b)]+t(1-\mathrm e^{-V(r_b)}).
	\end{equation}
	Indeed, the reverse triangle inequality and Lemma~\ref{lem:fnd-grunsky-radial}
	give
	\[
	e^{-V(r_a)}-t e^{-V(r_b)}
	\le(1-t)\sqrt{(1-B(r_a))(1-B(r_b))}
	\le(1-t)\left(1-\frac{B(r_a)+B(r_b)}2\right).
	\]
	Rearrangement proves \eqref{eq:radial-function-value-chord}.
	If $K(r_a),K(r_b)\le\varepsilon$, then
	$0\le V(r_a),V(r_b)\le\varepsilon$ and
	$1-e^{-V(r_b)}\ge(1-\varepsilon/2)V(r_b)$. Since
	$1-e^{-V(r_a)}\le V(r_a)$, \eqref{eq:radial-function-value-chord} gives
	\begin{equation}\label{eq:radial-function-value-linear-chord}
		V(r_a)\ge\frac{1-t}{2}\bigl(B(r_a)+B(r_b)\bigr)
		+t(1-\varepsilon/2)V(r_b).
	\end{equation}
	For $0<a<b$, the identity $k(r_s)=[4\sinh^2(s/(2n))]^{-1}$ gives
	$(a/b)^2(1-(b/(2N))^2)^2\le t\le(a/b)^2$ in the range $b<2N$ used here.
	Substituting $V=M+E$ into \eqref{eq:radial-function-value-linear-chord}
	gives a linear constraint on the common Milin and energy masses.
	
	\subsection{Propagation between radii}
	\label{sec:fnd-propagation}
	
	For real $x$, set $F(x)=f(\tanh x)$ and $U(x)=|F'(x)|$.
	Let $a_j(x)$ be the coefficients of the normalized Koebe transform
	of $f$ at $r=\tanh x$, that is,
	\[
	\frac{f((z+r)/(1+rz))-f(r)}{(1-r^2)f'(r)}
	=z+\sum_{j=2}^{\infty}a_j(x)z^j.
	\]
	Differentiation gives
	\begin{equation}\label{eq:radial-koebe-derivatives}
		a_2'=3a_3-2a_2^2-1,\qquad
		a_3'=4a_4-2a_2a_3-2a_2,\qquad
		\frac{U'}U=2\operatorname{Re}a_2,
	\end{equation}
	where $a_j=a_j(x)$ in \eqref{eq:radial-koebe-derivatives}.
	Consequently, the function $g(x)=16U(x)-U''(x)$ satisfies
	\begin{align}
		g&=\bigl[6(3-\operatorname{Re}a_3)-4(\operatorname{Im}a_2)^2\bigr]U,
		\label{eq:radial-forcing-value}\\
		g'&=6U\bigl[8\operatorname{Re}a_2-4\operatorname{Re}a_4
		-6\operatorname{Im}a_2\operatorname{Im}a_3
		+4\operatorname{Re}a_2(\operatorname{Im}a_2)^2\bigr].
		\label{eq:radial-forcing-derivative}
	\end{align}
	We use the following auxiliary coefficient inequalities for normalized
	univalent functions (their proofs are given in Appendix~\ref{sec:phase-appendix}):
	\begin{align*}
		s&=3-\operatorname{Re}a_3-(\operatorname{Im}a_2)^2\ge0,\\
		\bigl|8\operatorname{Re}a_2-4\operatorname{Re}a_4
		-6\operatorname{Im}a_2\operatorname{Im}a_3
		+4\operatorname{Re}a_2(\operatorname{Im}a_2)^2\bigr|
		&\le9s+3(\operatorname{Im}a_2)^2.
	\end{align*}
	Since the normalized Koebe transform belongs to $\mathcal S$,
	\eqref{eq:radial-forcing-value} and \eqref{eq:radial-forcing-derivative}
	then give
	\begin{equation}\label{eq:radial-forcing-bounds}
		g(x)\ge0,\qquad |g'(x)|\le9g(x),\qquad x\in\mathbb R.
	\end{equation}
	
	For $x\ge0$, let
	\[
	B(x)=1-e^{-4x}U(x),\qquad
	H(x)=e^{-4x}U(-x)-e^{-8x},\qquad A(x)=B(x)-H(x).
	\]
	Since $k(\tanh x)=(e^{4x}-1)/4$, the function $B(x)$ agrees with the
	normalized derivative deficit $B(r)=1-e^{-K(r)}$ at $r=\tanh x$.
	In particular,
	\begin{equation}\label{eq:two-radius-deficit}
		A(x)=1-\frac{|f'(r)|}{k'(r)}
		+\tau^4\left(1-\frac{|f'(-r)|}{k'(-r)}\right),
		\qquad \tau=\frac{1-r}{1+r}.
	\end{equation}
	
	\begin{lem}\label{lem:fnd-radial-concavity}
		Put $\lambda=4+12/(\mathrm e^3-1)$ and
		$T(x)=(\mathrm e^{5x}-1)/5+(\mathrm e^{-8x}-1)/8$.
		The function $B$ is nonnegative and nondecreasing on $[0,\infty)$,
		and is concave as a function of $e^{\lambda x}$.
		The maximum-derivative deficit
		$B_*(x)=1-\max_\theta |f'(\tanh x\,\mathrm e^{i\theta})|/k'(\tanh x)$
		is increasing and concave as a function of $\mathrm e^{4x}$.
		Put $d=(2-\operatorname{Re}a_2)/4$, where $a_2=a_2(0)$, and define
		\[
		G_\pm(x)=\frac18\int_0^x\mathrm e^{-4t}
		(1-\mathrm e^{-8(x-t)})g(\pm t)\,dt.
		\]
		Then $G_\pm$ are nonnegative and nondecreasing, and are concave as
		functions of $T(x)$. Moreover,
		\begin{equation}\label{eq:radial-convolution-decomposition}
			B=d(1-e^{-8x})+G_+,\qquad H=d(1-e^{-8x})-G_-,\qquad A=G_++G_-.
		\end{equation}
		The function $H(x)/(1-e^{-8x})$ is nonincreasing for $x>0$, and
		\begin{equation}\label{eq:negative-radius-transfer}
			H(x_2)\ge e^{-8(x_2-x_1)}H(x_1),\qquad 0\le x_1\le x_2.
		\end{equation}
	\end{lem}
	
	\begin{proof}
		Put $\delta=2-\operatorname{Re}a_2(x)$. By \eqref{eq:bieberbach}, $\delta\ge0$.
		From \eqref{eq:radial-koebe-derivatives} and the definition of $B$,
		\begin{equation}\label{eq:radial-B-derivative}
			B'=2\delta(1-B)\ge0.
		\end{equation}
		For each fixed $x$, the L\"owner coefficient identities obtained from
		Lemma~\ref{lem:finite-loewner} give probability measures $\nu_t$ on
		$\mathbb T$, $0<t<1$, for which
		\begin{equation}\label{eq:radial-loewner-first-coefficients}
			a_2(x)=2\int_0^1\int_{\mathbb T}\xi\,d\nu_t(\xi)\,dt,\qquad
			a_3(x)=a_2(x)^2-2\int_0^1\int_{\mathbb T}t\xi^2\,d\nu_t(\xi)\,dt.
		\end{equation}
		Indeed, write $a_j(s)$ for the coefficients of the normalized L\"owner
		chain of the Koebe transform, and set $b_j(t)=t^{j-1}a_j(-\log t)$.
		Taking $\nu_t$ to be the image of $\mu_{-\log t}$ under $\xi\mapsto-\xi$,
		comparison of coefficients gives $b_2'=2\int_{\mathbb T}\xi\,d\nu_t$
		and $b_3'=2b_2 b_2'-2t\int_{\mathbb T}\xi^2\,d\nu_t$.
		By \eqref{eq:bieberbach}, $b_2(0)=b_3(0)=0$; integration from zero to
		one proves \eqref{eq:radial-loewner-first-coefficients}.
		Combining \eqref{eq:radial-koebe-derivatives} and
		\eqref{eq:radial-loewner-first-coefficients}, we obtain
		\begin{equation}\label{eq:radial-e-derivative}
			\delta'=4\delta-\delta^2+(\operatorname{Im}a_2(x))^2
			-12\int_0^1\int_{\mathbb T}t(\operatorname{Im}\xi)^2\,d\nu_t(\xi)\,dt.
		\end{equation}
		Let $c=3/(\exp(3)-1)$.
		Since $\int_0^1(c+3t)^{-1}\,dt=1$, Cauchy--Schwarz gives
		\[
		(\operatorname{Im}a_2(x))^2
		\le4\int_0^1\int_{\mathbb T}(c+3t)(\operatorname{Im}\xi)^2
		\,d\nu_t(\xi)\,dt.
		\]
		Jensen's inequality and $|\xi|=1$ also give
		\[
		\int_0^1\int_{\mathbb T}(\operatorname{Im}\xi)^2\,d\nu_t(\xi)\,dt
		\le1-\frac{(\operatorname{Re}a_2(x))^2}{4}=\delta-\frac{\delta^2}{4}.
		\]
		Substituting both bounds into \eqref{eq:radial-e-derivative} yields
		$\delta'\le(4+4c)\delta$. Differentiating \eqref{eq:radial-B-derivative} gives
		$B''=2\delta'(1-B)-2\delta B'\le\lambda B'$, proving
		\eqref{eq:radial-transfer-core}. Thus $B$ is concave in $e^{\lambda x}$;
		its nonnegativity follows from $B(0)=0$ and $B'\ge0$.
		
		To treat $B_*$, fix $x>0$ and choose a direction at which $|f'|$ attains
		its maximum on $|z|=\tanh x$. Angular stationarity implies
		$\operatorname{Im}a_2(x)=0$ for the Koebe transform in that direction.
		For the corresponding directional deficit, \eqref{eq:radial-e-derivative}
		and \eqref{eq:radial-B-derivative} yield $B''\le4B'$ at the minimizing
		point. Any twice differentiable function touching $B_*$ from below at
		$x$ also touches a minimizing directional deficit from below there.
		Consequently, in the variable $e^{4x}$ every such test function has
		nonpositive second derivative. This implies concavity: if a chord
		were strictly above $B_*$ at an interior point, a sufficiently small
		strictly convex quadratic added to the chord and translated downwards
		would touch $B_*$ from below at an interior minimum, a contradiction.
		The minimum of the nondecreasing directional deficits is nondecreasing.
		Continuity gives the conclusion at $x=0$.
		
		Solving $U''-16U=-g$ with $U(0)=1$ and
		$U'(0)=2\operatorname{Re}a_2$ gives
		\[
		U(\pm x)=\cosh(4x)\pm\frac{\operatorname{Re}a_2}{2}\sinh(4x)
		-\frac14\int_0^x\sinh(4(x-t))g(\pm t)\,dt.
		\]
		Substitution into the definitions of $A,B,H$ proves
		\eqref{eq:radial-convolution-decomposition}. In addition,
		\[
		G_\pm'(x)=e^{-8x}\int_0^x e^{4t}g(\pm t)\,dt\ge0.
		\]
		By \eqref{eq:radial-forcing-bounds}, the function $e^{-9t}g(\pm t)$
		is nonincreasing on $[0,\infty)$. Hence
		\[
		\frac{G_\pm'(x)}{T'(x)}
		=\frac1{13}\frac{\int_0^x e^{13t}e^{-9t}g(\pm t)\,dt}
		{\int_0^x e^{13t}\,dt}
		\]
		is nonincreasing as well. This proves that $G_\pm$ are concave in $T(x)$.
		For fixed $t$, the ratio $(1-e^{-8(x-t)})/(1-e^{-8x})$ is nondecreasing
		for $x\ge t$. The integral formula for $G_-$ therefore shows that
		$G_-(x)/(1-e^{-8x})$ is nondecreasing. By
		\eqref{eq:radial-convolution-decomposition}, $H(x)/(1-e^{-8x})$ is
		nonincreasing. Finally, \eqref{eq:radial-koebe-derivatives} and
		\eqref{eq:bieberbach} imply $|U'|\le4U$, and so
		\[
		H'+8H=e^{-4x}\bigl(4U(-x)-U'(-x)\bigr)\ge0.
		\]
		Integrating $(e^{8x}H)'\ge0$ gives \eqref{eq:negative-radius-transfer}.
	\end{proof}
	
	\begin{lem}\label{lem:radial-concavity-secant}
		Let $T$ be a continuous strictly increasing real function on an interval,
		and suppose that $C$ is nondecreasing and concave as a function of $T$.
		Then, for $x_1<x_2<x_3$ in the interval,
		\begin{equation}\label{eq:radial-concavity-secant}
			C(x_3)\le C(x_2)+\frac{T(x_3)-T(x_2)}{T(x_2)-T(x_1)}
			\bigl(C(x_2)-C(x_1)\bigr).
		\end{equation}
		If the interval contains $0$ and $T(0)=C(0)=0$, then
		\begin{equation}\label{eq:radial-concavity-origin}
			C(x_3)\le\frac{T(x_3)}{T(x_2)}C(x_2),\qquad 0<x_2<x_3.
		\end{equation}
	\end{lem}
	
	\begin{proof}
		Since $C\circ T^{-1}$ is concave, its secant slopes satisfy
		\[
		\frac{C(x_3)-C(x_2)}{T(x_3)-T(x_2)}
		\le\frac{C(x_2)-C(x_1)}{T(x_2)-T(x_1)}.
		\]
		Multiplying by $T(x_3)-T(x_2)>0$ gives
		\eqref{eq:radial-concavity-secant}; taking $x_1=0$ gives
		\eqref{eq:radial-concavity-origin}.
		Figure~\ref{fig:radial-transfer} illustrates
		\eqref{eq:radial-concavity-secant} for the derivative deficit $B$
		in Lemma~\ref{lem:fnd-radial-concavity}.
		\begin{figure}[htbp]
			\centering
			\begin{tikzpicture}[zfig,x=1.43cm,y=3.15cm]
				\draw[zfigaxis] (0,0)--(5.9,0) node[right] {$u$};
				\draw[zfigaxis] (0,0)--(0,1.13) node[above] {$B(x)$};
				\node[zfiglabel,below left] at (0,0) {$0$};
				\draw[zfigguide] (0.80000,0) node[below,zfiglabel] {$u_1$} -- (0.80000,0.40787);
				\draw[zfigguide] (2.50000,0) node[below,zfiglabel] {$u_2$} -- (2.50000,0.68493);
				\draw[zfigguide] (5.00000,0) node[below,zfiglabel] {$u_3$} -- (5.00000,1.09238);
				\draw[zfigcurve] plot coordinates {(0.00000,0.000000) (0.05650,0.046520) (0.11300,0.088853) (0.16950,0.127552) (0.22600,0.163071) (0.28250,0.195796) (0.33900,0.226047) (0.39550,0.254100) (0.45200,0.280190) (0.50850,0.304518) (0.56500,0.327259) (0.62150,0.348566) (0.67800,0.368573) (0.73450,0.387395) (0.79100,0.405136) (0.84750,0.421888) (0.90400,0.437732) (0.96050,0.452741) (1.01700,0.466980) (1.07350,0.480506) (1.13000,0.493373) (1.18650,0.505628) (1.24300,0.517314) (1.29950,0.528470) (1.35600,0.539131) (1.41250,0.549330) (1.46900,0.559097) (1.52550,0.568458) (1.58200,0.577439) (1.63850,0.586062) (1.69500,0.594348) (1.75150,0.602317) (1.80800,0.609986) (1.86450,0.617373) (1.92100,0.624493) (1.97750,0.631359) (2.03400,0.637986) (2.09050,0.644385) (2.14700,0.650569) (2.20350,0.656548) (2.26000,0.662331) (2.31650,0.667929) (2.37300,0.673350) (2.42950,0.678603) (2.48600,0.683694) (2.54250,0.688632) (2.59900,0.693424) (2.65550,0.698075) (2.71200,0.702592) (2.76850,0.706980) (2.82500,0.711246) (2.88150,0.715393) (2.93800,0.719427) (2.99450,0.723353) (3.05100,0.727174) (3.10750,0.730896) (3.16400,0.734520) (3.22050,0.738053) (3.27700,0.741496) (3.33350,0.744853) (3.39000,0.748128) (3.44650,0.751323) (3.50300,0.754441) (3.55950,0.757485) (3.61600,0.760458) (3.67250,0.763361) (3.72900,0.766198) (3.78550,0.768971) (3.84200,0.771681) (3.89850,0.774332) (3.95500,0.776924) (4.01150,0.779460) (4.06800,0.781941) (4.12450,0.784370) (4.18100,0.786747) (4.23750,0.789075) (4.29400,0.791355) (4.35050,0.793589) (4.40700,0.795777) (4.46350,0.797921) (4.52000,0.800023) (4.57650,0.802084) (4.63300,0.804105) (4.68950,0.806087) (4.74600,0.808031) (4.80250,0.809938) (4.85900,0.811809) (4.91550,0.813646) (4.97200,0.815449) (5.02850,0.817219) (5.08500,0.818958) (5.14150,0.820665) (5.19800,0.822341) (5.25450,0.823989) (5.31100,0.825607) (5.36750,0.827198) (5.42400,0.828761) (5.48050,0.830297) (5.53700,0.831808) (5.59350,0.833293) (5.65000,0.834754)};
				\draw[zfigrust,line width=.95pt] (0.80000,0.40787)--(2.50000,0.68493);
				\draw[zfigrust,line width=.95pt,dashed] (2.50000,0.68493)--(5.00000,1.09238);
				\node[zfigmark] at (0.80000,0.40787) {};
				\node[zfigmark] at (2.50000,0.68493) {};
				\node[zfigmark] at (5.00000,0.81633) {};
				\draw[zfigrust,line width=.7pt,fill=white] (5.00000,1.09238) circle[radius=1.8pt];
				\draw[{Stealth[length=1.4mm]}-{Stealth[length=1.4mm]},zfigrust,line width=.5pt]
				(5.00000+.11,0.81633)--(5.00000+.11,1.09238);
				\node[zfiglabel,anchor=south east,text=zfigrust] at (5.00000,1.09238) {Secant extrapolation};
				\node[zfiglabel,anchor=north west] at (5.00000,0.81633) {$B(x_3)$};
				\node[zfiglabel,anchor=south east] at (0.80000,0.40787) {$B(x_1)$};
				\node[zfiglabel,anchor=north] at (2.50000,0.68493) {$B(x_2)$};
			\end{tikzpicture}
			\caption{The secant estimate for $f(z)=z$ in the coordinate $u=e^{\lambda x}-1$, where $\lambda=4+12/(e^3-1)$. Here $u_i=e^{\lambda x_i}-1$.}
			\label{fig:radial-transfer}
		\end{figure}
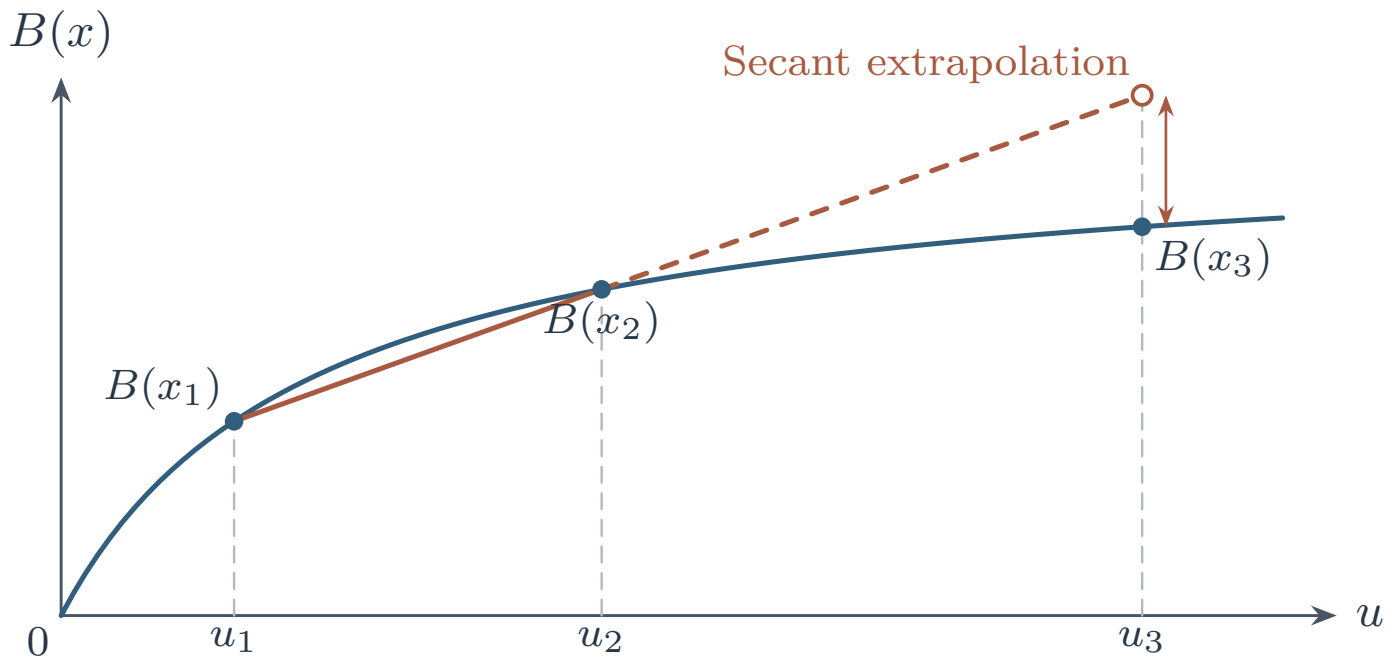
	\end{proof}
	
	We apply Lemma~\ref{lem:radial-concavity-secant} to $A,B,G_\pm$ and $B_*$,
	using the respective variables from Lemma~\ref{lem:fnd-radial-concavity}.
	In the exponential coordinates, the variable vanishing at zero is
	$e^{\lambda x}-1$ or $e^{4x}-1$.
	
	For $x_s=\operatorname{arctanh}(e^{-s/n})$,
	$e^{2x_s}=\coth(s/(2n))$. If $0<c<b$ and $n\ge N$, the inequalities
	$1\le z\coth z\le1+z^2$ give
	\begin{equation}\label{eq:radial-exponential-ratio}
		e^{\lambda(x_c-x_b)}
		\le\left[\frac bc\left(1+\frac{c^2}{4N^2}\right)\right]^{\lambda/2}.
	\end{equation}
	For the ratio of $e^{\lambda x}-1$ in \eqref{eq:radial-concavity-origin},
	use $1-e^{-\lambda x_b}\ge1-(b/(2N))^{\lambda/2}$ in addition to
	\eqref{eq:radial-exponential-ratio}. For the variable $T(x)$ in
	Lemma~\ref{lem:fnd-radial-concavity},
	$e^{5x}/5-13/40\le T(x)\le e^{5x}/5$, so
	\begin{equation}\label{eq:radial-T-ratio}
		\frac{T(x_c)}{T(x_b)}
		\le\frac{[(b/c)(1+(c/(2N))^2)]^{5/2}}
		{1-(13/8)(b/(2N))^{5/2}}.
	\end{equation}
	The bounds involving a denominator are used only when that denominator
	is strictly positive.
	
	\subsubsection{Retaining the derivative and forcing}
	
	Let $C$ denote either $B$ or $A$ in this paragraph, and set
	$F_C=C''+8C'$. By \eqref{eq:radial-convolution-decomposition},
	\begin{equation}\label{eq:radial-forcing-C}
		F_B(x)=e^{-4x}g(x),\qquad F_A(x)=e^{-4x}\bigl(g(x)+g(-x)\bigr).
	\end{equation}
	In particular, $C',F_C\ge0$, $0\le F_B\le F_A$, and
	\begin{equation}\label{eq:radial-forcing-C-derivative}
		-13F_C\le F_C'\le5F_C
	\end{equation}
	by \eqref{eq:radial-forcing-bounds}. For $C=B$,
	\eqref{eq:radial-transfer-core} also gives $F_B\le(8+\lambda)B'$.
	
	For $x>0$, integration of $C''+8C'=F_C$ from zero gives
	\[
	C'(x)\ge\int_0^x e^{-8(x-t)}F_C(t)\,dt
	\ge F_C(x)\frac{1-e^{-13x}}{13},
	\]
	where the second inequality follows from the upper derivative bound in
	\eqref{eq:radial-forcing-C-derivative}. Consequently,
	\begin{equation}\label{eq:radial-forcing-origin-bounds}
		F_C(x)\le\frac{13C'(x)}{1-e^{-13x}},\qquad
		C'(x)\le\frac{5C(x)}{1-(13/8)e^{-5x}}.
	\end{equation}
	For the second inequality, $C=A$ is concave in $T$ by
	Lemma~\ref{lem:fnd-radial-concavity}. The same holds for $C=B$ by
	\eqref{eq:radial-convolution-decomposition}, since
	$(1-e^{-8x})'/T'(x)=8/(e^{13x}-1)$ is decreasing. Concavity and
	$C(0)=T(0)=0$ give $C'\le C T'/T$. Now use $T'(x)\le e^{5x}$ and
	$T(x)\ge e^{5x}/5-13/40$ when $e^{5x}/5-13/40>0$. Concavity in
	$e^{\lambda x}-1$ also gives the sharper estimate
	\begin{equation}\label{eq:radial-B-slope-origin}
		B'(x)\le\frac{\lambda B(x)}{1-e^{-\lambda x}}.
	\end{equation}
	
	For $x_2=x_1+\Delta$, variation of constants yields
	\begin{align}
		C'(x_2)&=e^{-8\Delta}C'(x_1)
		+\int_0^\Delta e^{-8(\Delta-t)}F_C(x_1+t)\,dt,
		\label{eq:radial-forcing-slope-transfer}\\
		C(x_2)-C(x_1)&=\frac{1-e^{-8\Delta}}8C'(x_1)
		+\int_0^\Delta\frac{1-e^{-8(\Delta-t)}}8 F_C(x_1+t)\,dt.
		\label{eq:radial-forcing-value-transfer}
	\end{align}
	By \eqref{eq:radial-forcing-C-derivative}, for $0\le t\le\Delta$,
	\begin{align}
		e^{-13t}F_C(x_1)&\le F_C(x_1+t)\le e^{5t}F_C(x_1),
		\label{eq:radial-forcing-start}\\
		e^{-5(\Delta-t)}F_C(x_2)&\le F_C(x_1+t)\le e^{13(\Delta-t)}F_C(x_2).
		\label{eq:radial-forcing-end}
	\end{align}
	In particular, $e^{-13\Delta}F_C(x_1)\le F_C(x_2)\le e^{5\Delta}F_C(x_1)$.
	The kernels in \eqref{eq:radial-forcing-slope-transfer} and
	\eqref{eq:radial-forcing-value-transfer} are nonnegative. Substitution
	of \eqref{eq:radial-forcing-start} and \eqref{eq:radial-forcing-end}
	therefore gives upper and lower bounds for the slopes and the values,
	with coefficients given by integrals of exponentials.
	
	For $0<a<b$ and $n\ge N$, differentiating $x_s$ with respect to
	$\log s$ gives $dx_s/d\log s=-(s/n)/(2\sinh(s/n))$. Since
	$z/\sinh z$ is decreasing for $z>0$,
	\begin{equation}\label{eq:hyperbolic-distance-enclosure}
		\frac12\log\frac ba\frac{b/N}{\sinh(b/N)}
		\le x_a-x_b\le\frac12\log\frac ba.
	\end{equation}
	The integrals in \eqref{eq:radial-forcing-slope-transfer} and
	\eqref{eq:radial-forcing-value-transfer} can thus be bounded uniformly
	for $n\ge N$. The additional inequality $F_B\le F_A$ follows directly
	from \eqref{eq:radial-forcing-C}.
	
	\subsubsection{Propagation of a fixed output phase}
	
	\begin{lem}\label{lem:fnd-angular-derivative}
		For $h(x)=\sqrt{2U(x)}\operatorname{Im}a_2(x)$, one has
		\begin{equation}\label{eq:angular-forcing-bound}
			h(x)^2+\frac{27}{172}h'(x)^2\le g(x).
		\end{equation}
	\end{lem}
	
	\begin{proof}
		Fix $x$ and apply the L\"owner coefficient identities to the normalized
		Koebe transform. As in \eqref{eq:radial-loewner-first-coefficients},
		integrals are taken against $d\nu_t(\xi)\,dt$ on $(0,1)\times\mathbb T$.
		In the following computation write $b=\operatorname{Re}\xi$,
		$v=\operatorname{Im}\xi$ and $u=\int b$, where $\int$ denotes integration
		against this probability measure. By
		\eqref{eq:radial-koebe-derivatives} and
		\eqref{eq:radial-loewner-first-coefficients},
		\[
		h'=12\sqrt{2U}\int(u-tb)v,\qquad
		g-h^2=24U\left(\int(b-u)^2+\int(1-t)v^2\right).
		\]
		Decompose $(u-tb)v=u(1-t)v+t(u-b)v$. Cauchy--Schwarz on the direct sum
		of the two weighted $L^2$ spaces gives
		\begin{equation}\label{eq:angular-forcing-cauchy}
			\left|\int(u-tb)v\right|^2
			\le\left(\frac{u^2}{2}+\int t^2v^2\right)
			\left(\int(b-u)^2+\int(1-t)v^2\right).
		\end{equation}
		Indeed, $\int(1-t)=1/2$.
		For $|u|=2a-a^2$, $0\le a\le1$, we claim that
		$\int t^2b^2\ge4a^3/3-a^4$. For $u\ge0$, the pointwise minimum of
		$t^2b^2-2a^2b$ over $|b|\le1$ occurs at $b=\min(1,a^2/t^2)$.
		This minimizer has integral $2a-a^2=u$ and its integral of $t^2b^2$
		is $4a^3/3-a^4$. Integrating the pointwise inequality proves the claim,
		including for probability measures $\nu_t$; changing the sign of $b$
		handles $u<0$. Since $b^2+v^2=1$,
		\[
		6u^2+12\int t^2v^2\le4+24a^2-40a^3+18a^4\le\frac{172}{27}.
		\]
		The final inequality follows by differentiating the polynomial, whose
		maximum on $[0,1]$ is attained at $a=2/3$. Thus
		\eqref{eq:angular-forcing-cauchy} yields
		$|h'|^2\le(172/27)(g-h^2)$, proving \eqref{eq:angular-forcing-bound}.
	\end{proof}
	
	Fix $\gamma\in\mathbb T$. For $r=\tanh x$, write
	\begin{equation}\label{eq:fixed-phase-deficit}
		1-\operatorname{Re}\left(\frac{\overline\gamma f'(r)}{k'(r)}\right)
		=B(x)+w(x)^2,
		\qquad
		w(x)=\sqrt{\frac{|f'(r)|}{2k'(r)}}
		\left|\frac{f'(r)}{|f'(r)|}-\gamma\right|.
	\end{equation}
	The amplitude in $w$ is nonincreasing by \eqref{eq:radial-B-derivative}.
	Moreover, $d(\arg f'(\tanh x))/dx=2\operatorname{Im}a_2(x)$ by
	\eqref{eq:radial-koebe-derivatives}. It follows that
	\[
	w'\le\sqrt{2(1-B)}\,|\operatorname{Im}a_2(x)|\le2\sqrt{B'},
	\]
	where we used $|a_2(x)|\le2$ and \eqref{eq:radial-B-derivative} in the
	second inequality. At zeros of $w$ the inequality holds in the upper
	derivative sense and can be integrated by local absolute continuity.
	By \eqref{eq:radial-transfer-core},
	$B'(x+t)\le e^{\lambda t}B'(x)$ for $t\ge0$. Using
	\eqref{eq:radial-B-slope-origin}, we obtain
	\begin{equation}\label{eq:fixed-phase-transfer-w}
		w(x+\Delta)\le w(x)+
		\frac{4(e^{\lambda\Delta/2}-1)}{\sqrt{\lambda(1-e^{-\lambda x})}}
		\sqrt{B(x)},\qquad x>0.
	\end{equation}
	
	Let $0<c<b<2N$ and $n\ge N$. Put $R=b/c$, $Q=R^{\lambda/2}$,
	$z_0=[1-(b/(2N))^{\lambda/2}]^{-1}$ and
	$H_0=4\sqrt{z_0/\lambda}(\sqrt Q-1)$.
	Since $x_b\ge\frac12\log(2n/b)$ and
	$x_c-x_b\le\frac12\log R$ by \eqref{eq:hyperbolic-distance-enclosure},
	\eqref{eq:radial-concavity-origin} and \eqref{eq:fixed-phase-transfer-w}
	give $B(x_c)\le z_0Q B(x_b)$ and
	$w(x_c)\le w(x_b)+H_0\sqrt{B(x_b)}$. Therefore
	\[
	B(x_c)+w(x_c)^2
	\le\lambda_{\max}\begin{pmatrix}z_0Q+H_0^2&H_0\\H_0&1\end{pmatrix}
	\bigl(B(x_b)+w(x_b)^2\bigr).
	\]
	By the explicit formula for $k'$, one has
	$k'(r_c)/k'(r_b)\le R^3 e^{b/(2N)}$. Multiplying the quadratic-form
	bound by $k'(r_c)$ and using \eqref{eq:fixed-phase-deficit} gives
	\begin{equation}\label{eq:fixed-phase-all-transfer}
		\sum_{j=1}^{\infty}j\bigl[j-\operatorname{Re}(\overline\gamma a_j)\bigr]r_c^{j-1}
		\le\kappa_{\rm all}\sum_{j=1}^{\infty}j
		\bigl[j-\operatorname{Re}(\overline\gamma a_j)\bigr]r_b^{j-1},
	\end{equation}
	where
	\begin{equation}\label{eq:fixed-phase-all-multiplier}
		\kappa_{\rm all}=R^3e^{b/(2N)}\lambda_{\max}
		\begin{pmatrix}z_0Q+H_0^2&H_0\\H_0&1\end{pmatrix}.
	\end{equation}
	
	For the odd coefficient sum, put
	$\mathcal A_\pm(x)=\int_0^x\sinh(4(x-t))g(\pm t)\,dt/4$,
	$\mathcal A=\mathcal A_++\mathcal A_-$, and
	$w_\pm=\sqrt{U(\pm x)/2}|F'(\pm x)/U(\pm x)-\gamma|$.
	Solving $U''-16U=-g$ at the two points $\pm x$ and adding the solutions,
	we get $U(x)+U(-x)=2\cosh(4x)-\mathcal A(x)$. Expanding the two squares
	$w_\pm^2$ and using $r=\tanh x$, we obtain
	\begin{equation}\label{eq:fixed-phase-odd-deficit}
		2(1-r^2)\sum_{\substack{j\ge1\\j\ {\rm odd}}}
		j\bigl[j-\operatorname{Re}(\overline\gamma a_j)\bigr]r^{j-1}
		=\mathcal A+w_+^2+w_-^2.
	\end{equation}
	Set $c_*=\sqrt{172/27}$,
	$p=c_*/\sqrt{c_*^2+4}$, $p_*=c_*/\sqrt{c_*^2+81/4}$, and
	$\mu=9/2+2c_*^2/9$.
	The integral
	$I(x)=\int_0^x\sinh(4t)\mathrm e^{-9t}\,dt/4$
	satisfies $I(\infty)=1/65$ and $I(2)^{-1}<65.005$.
	By \eqref{eq:radial-forcing-bounds}, $g(\pm t)\ge e^{-9(x-t)}g(\pm x)$
	for $0\le t\le x$, and consequently
	$\mathcal A_\pm(x)\ge I(x)g(\pm x)$. Also
	$\mathcal A_\pm'(x)\ge4\mathcal A_\pm(x)$. For $x\ge2$,
	\eqref{eq:angular-forcing-bound} therefore implies
	\begin{equation}\label{eq:angular-phase-initial}
		|h(\pm x)|\le p_x\sqrt{65.005\mathcal A_\pm(x)},\qquad
		p_x=p+(1-p)\mathrm e^{-(2+c_*^2/2)(x-2)}.
	\end{equation}
	To prove the bound, normalize $|h(\pm t)|$ by
	$\sqrt{65.005\mathcal A_\pm(x)}\mathrm e^{-2(x-t)}$ on $[2,x]$.
	The normalized function lies in $[0,1]$ and has upper derivative at most
	$c_*\sqrt{1-z^2}-2z$. The function $c_*\sqrt{1-z^2}-2z$ is concave on $[0,1]$; its tangent
	at the zero $p$ has slope $-(2+c_*^2/2)$. Integrating the resulting linear
	differential inequality from $2$ to $x$ proves \eqref{eq:angular-phase-initial}.
	For $t\ge0$, use $g(\pm(x+t))\le65.005\mathcal A_\pm(x)e^{9t}$ and
	normalize $|h(\pm(x+t))|$ by $\sqrt{65.005\mathcal A_\pm(x)}e^{9t/2}$.
	The normalized function now has upper derivative at most
	$c_*\sqrt{1-z^2}-(9/2)z$, whose tangent at the zero $p_*$ has slope
	$-\mu$. Integration with the initial bound \eqref{eq:angular-phase-initial}
	gives
	\begin{equation}\label{eq:angular-phase-transfer}
		|h(\pm(x+t))|\le\sqrt{65.005\mathcal A_\pm(x)}\,
		\mathrm e^{9t/2}[p_*+(p_x-p_*)\mathrm e^{-\mu t}].
	\end{equation}
	The differential inequalities for absolute values hold almost everywhere.
	If $\mathcal A_\pm(x)=0$, \eqref{eq:radial-forcing-bounds} gives
	$g(\pm(x+t))=0$ for $t\ge0$, so the bound remains valid.
	
	Assume $n\ge N$, $0<c<b$ and $\frac12\log(2N/b)>2$. Put $x=x_b$ and
	$\Delta_0=\frac12\log(b/c)$. Set $t_0=\mathrm e^{-5\Delta_0/2}$ and
	\[
	S_0=\sqrt{65.005}\left[
	p_*\frac{1-t_0}{5/2}
	+(p_x-p_*)\frac{t_0-\mathrm e^{-\mu \Delta_0}}{\mu-5/2}\right],
	\qquad
	z_1=\left[1-\frac{13}{8}\left(\frac b{2N}\right)^{5/2}\right]^{-1}.
	\]
	The amplitude and phase derivatives of $w_\pm$ give
	$|w_\pm'|\le2w_\pm+|h(\pm x)|$, since $|U'|\le4U$.
	The corresponding convolution estimate for the odd coefficient sum is
	\begin{equation}\label{eq:fixed-phase-odd-transfer}
		\sum_{\substack{j\ge1\\ j\ {\rm odd}}}j
		\bigl[j-\operatorname{Re}(\overline\gamma a_j)\bigr]r_c^{j-1}
		\le\kappa_{\rm odd}\sum_{\substack{j\ge1\\ j\ {\rm odd}}}j
		\bigl[j-\operatorname{Re}(\overline\gamma a_j)\bigr]r_b^{j-1},
	\end{equation}
	where
	\begin{equation}\label{eq:fixed-phase-odd-multiplier}
		\kappa_{\rm odd}=(b/c)^{11/2}
		\lambda_{\max}\begin{pmatrix}z_1+S_0^2&S_0t_0\\S_0t_0&t_0^2\end{pmatrix}.
	\end{equation}
	To prove \eqref{eq:fixed-phase-odd-transfer}, note that $\mathcal A=\mathrm e^{4x}A$ and
	$\mathrm e^{4x}T(x)=13\mathrm e^{9x}I(x)$.
	The origin secant in Lemma~\ref{lem:fnd-radial-concavity} gives
	$\mathcal A(x+\Delta)/\mathcal A(x)
	\le\mathrm e^{9\Delta}I(x+\Delta)/I(x)\le z_1\mathrm e^{9\Delta}$.
	Moreover, integration of $|w_\pm'|\le2w_\pm+|h(\pm x)|$ with \eqref{eq:angular-phase-transfer} gives
	\[
	w_\pm(x+\Delta_0)\le e^{9\Delta_0/2}
	\left(t_0w_\pm(x)+S_0\sqrt{\mathcal A_\pm(x)}\right).
	\]
	Together with $\mathcal A(x+\Delta_0)\le z_1e^{9\Delta_0}\mathcal A(x)$
	and Cauchy--Schwarz applied to the two signs, the resulting quadratic
	form is bounded by the largest eigenvalue in \eqref{eq:fixed-phase-odd-multiplier}. In $p_x$ one may replace $x$ by its lower bound
	$\frac12\log(2N/b)>2$, since $p_x$ decreases with $x$.
	For the actual distance $\Delta=x_c-x_b\le\Delta_0$, the unfactored
	matrix entries are nondecreasing in $\Delta$: in particular the
	convolution integral $e^{9\Delta/2}S_0(\Delta)$ is nondecreasing. Thus
	one can use the matrix at $\Delta_0$. Finally,
	$(1-r_b^2)/(1-r_c^2)\le b/c$ and $e^{9\Delta_0}=(b/c)^{9/2}$.
	Substitution into \eqref{eq:fixed-phase-odd-deficit} gives
	\eqref{eq:fixed-phase-odd-transfer}.
	
	\subsection{Partial sums and finite prefix estimates}
	\label{sec:finite-prefix}
	
	We use the coefficients $B_{j-1,l}$ from
	Lemma~\ref{lem:fnd-legendre}. For $j>l$, put
	$H_l(j)=(j-l)(j+l+1)$ and
	$F_l(j)=\sum_{\substack{1\le i\le j\\ i\equiv j\pmod2}}iB_{i-1,l}$.
	We restrict $j$ to the parity $j\equiv l+1\pmod2$, for which $B_{j-1,l}>0$.
	
	\begin{lem}\label{lem:finite-prefix-distribution}
		If $l+1\le s\le n$ and $s\equiv n\equiv l+1\pmod2$, then
		\begin{equation}\label{eq:legendre-prefix-distribution}
			F_l(s)=\tfrac12H_l(s)B_{s-1,l},\qquad
			\frac{F_l(s)}{F_l(n)}
			\le\sqrt{\frac{H_l(s+1)}{H_l(n+1)}}.
		\end{equation}
	\end{lem}
	\begin{proof}
		The coefficient recurrence
		$B_{j+1,l}/B_{j-1,l}=H_l(j)/H_l(j+1)$ follows from the gamma quotient in
		Lemma~\ref{lem:fnd-legendre}. Summing the resulting telescoping
		differences gives $F_l(s)=H_l(s)B_{s-1,l}/2$.
		It also gives $F_l(j+2)/F_l(j)=H_l(j+2)/H_l(j+1)$.
		Since $\log H_l(x)=\log(x-l)+\log(x+l+1)$ is concave for $x>l$,
		\[
		\log\frac{F_l(s)}{F_l(n)}
		=\sum_{j=s+2,s+4,\ldots,n}\log\frac{H_l(j-1)}{H_l(j)}
		\le\frac12\sum_{j=s+2,s+4,\ldots,n}\log\frac{H_l(j-1)}{H_l(j+1)}
		=\frac12\log\frac{H_l(s+1)}{H_l(n+1)}.
		\]
		Exponentiation proves the ratio bound.
	\end{proof}
	
	The next estimate controls the Jacobi polynomial near $q=1$.
	For integers $j>k\ge1$, set $A=j^2-k^2$ and
	\[
	R(q)=\frac{q^k}{j-k}
	P_{j-k-1}^{(1,2k)}(2q-1),\qquad 0\le q\le1.
	\]
	
	\begin{lem}\label{lem:finite-prefix-disk}
		The polynomial $R$ satisfies
		\begin{equation}\label{eq:jacobi-disk-bound}
			|R(q)|\le1,\qquad R(q)\ge1-\frac{A-1}{2}(1-q).
		\end{equation}
	\end{lem}
	\begin{proof}
		Consider the space of harmonic polynomials on $\mathbb C^3$ that are
		homogeneous of degrees $j+k-1$ and $j-k-1$ in the holomorphic and
		antiholomorphic variables, respectively, restricted to the unit sphere.
		Its normalized reproducing kernel, with one argument equal to the
		first coordinate vector, is
		$\zeta^{2k}P_{j-k-1}^{(1,2k)}(2|\zeta|^2-1)/(j-k)$.
		Indeed, invariance under the stabilizer of that vector reduces the
		kernel to a polynomial in $\zeta$ and $\overline\zeta$. The induced
		measure in the coordinate disk is proportional to
		$(1-|\zeta|^2)\,d\zeta$. Orthogonality to the lower bidegrees identifies
		its radial polynomial as the indicated Jacobi polynomial, and its
		value at $\zeta=1$ fixes the normalization.
		
		Restrict both arguments to the real rotation group in the first two
		coordinates. Its unitary action on this finite-dimensional space
		shows that $R(\cos^2\theta)$ has a cosine expansion
		$\sum_{r=0}^{j-1}a_r\cos(2r\theta)$ with $a_r\ge0$ and
		$\sum a_r=1$: the coefficients are the squared norms of the
		orthogonal weight projections of the evaluation vector. Only even
		frequencies occur because the total degree is $2j-2$.
		The Jacobi derivative formula gives $R'(1)=(A-1)/2$. Differentiating the
		cosine expansion twice at $\theta=0$ gives
		$R'(1)=2\sum_{r=0}^{j-1}r^2a_r$. Both inequalities in \eqref{eq:jacobi-disk-bound} follow from
		$|\cos(2r\theta)|\le1$ and
		$1-\cos(2r\theta)=2\sin^2(r\theta)\le2r^2\sin^2\theta$.
	\end{proof}
	
	For a fixed driving index $k\ge1$, define
	$\mathcal J_j(q)=\sqrt q\,\Lambda_{j-1,k}(q)$ for $j>k$ and
	$\mathcal J_j(q)=0$ for $j\le k$. The endpoint variable is
	$T=(j^2-k^2)(1-q)=A(1-q)$; it is unrelated to the Milin sums $T_j$.
	The normalized endpoint function is
	\[
	F_{j,k}(T)=\frac{(1-2\mathcal J_j)'(1-T/A)}{A(-1)^{j-k}},
	\]
	where the prime in the numerator denotes differentiation with respect
	to $q$. By the Jacobi derivative formula established in the proof of
	Lemma~\ref{lem:fnd-jacobi-probability},
	$\sqrt q\,F_{j,k}(T)=R(q)$. By \eqref{eq:jacobi-disk-bound}, whenever $q\ge q_0>0$,
	$F_{j,k}(T)\le q_0^{-1/2}$ and $F_{j,k}(T)\ge1-q_0^{-1/2}T/2$.
	At $j=n$, for $n\ge300$, $k/n\le0.26$ and $0\le (n^2-k^2)(1-q)\le10$,
	we may take $q_0=1-10/(n^2-k^2)$, so $q_0^{-1/2}<1.0001$. For
	$j\le n$ we use the same lower bound on $q$ because the driving point
	$q$ is fixed.
	For $k<j\le n$ with $j\equiv n\pmod2$, the value at $q=1$ is
	$\mathcal J_j(1)=(1-(-1)^{n-k})/2$. Integrating the bound for $F_{j,k}$
	from $0$ to $(j^2-k^2)(1-q)$ therefore gives, when $n-k$ is odd,
	\begin{equation}\label{eq:jacobi-endpoint-upper}
		\mathcal J_j(q)\le1-\frac{(j^2-k^2)(1-q)}2
		+\frac{1.0001(j^2-k^2)^2(1-q)^2}{8}.
	\end{equation}
	For $j\le k$, use $\mathcal J_j=0$.
	For $0<T<0.8$, with $T=(n^2-k^2)(1-q)$ and $\eta=1.0001$, the two parities can be treated separately. If $n-k$ is odd, then
	$\mathcal J_n=1-\tfrac12\int_0^T F_{n,k}(s)\,ds\ge1-\eta T/2>0.59996$,
	whereas $\mathcal J_j\le1$ by Lemma~\ref{lem:fnd-jacobi-probability}.
	If $n-k$ is even, then
	$\mathcal J_n=\tfrac12\int_0^T F_{n,k}(s)\,ds
	\ge T/2-\eta T^2/8\ge T(1/2-\eta/10)$.
	For $j>k$ of the same parity as $n$, one has
	$\mathcal J_j\le\eta(j^2-k^2)(1-q)/2\le\eta T/2$; for $j\le k$, one has $\mathcal J_j=0$.
	For the first parity, $1/0.59996<1.70$; for the second,
	$\eta/[2(1/2-\eta/10)]<1.70$. Hence
	\begin{equation}\label{eq:jacobi-small-T}
		\mathcal J_j(q)\le1.70\mathcal J_n(q),\qquad j\le n,\quad j\equiv n\pmod2.
	\end{equation}
	The estimate \eqref{eq:jacobi-small-T} extends to $T=0$ by continuity.
	
	The high driving orders admit a different estimate. Put $d=1/4$ and
	$\varepsilon_N=\exp[-240(0.036-2/N)]$.
	
	\begin{lem}\label{lem:finite-prefix-high}
		Suppose $n\ge N\ge300$, $0<q<1$, and either $k\ge0.26n$ or
		$k\ge60$ and $k/(n\sqrt q)>0.36$. Assume $1\le k<n$ and $\mathcal J_n>0$ and, for
		$0\le x\le1$, define
		\begin{equation}\label{eq:jacobi-cumulative-mass}
			\mathcal F(x)=\frac1{n^2\mathcal J_n}
			\sum_{\substack{1\le j\le nx\\ j\equiv n\pmod2}}j\mathcal J_j.
		\end{equation}
		Then $\mathcal F(x)$ is at most the smaller of
		$(x+1/N)/2$ and
		\begin{equation}\label{eq:high-order-cumulative-bound}
			\frac{\varepsilon_N(x+1/N)}{2(1-d^2)}
			+\frac12\sqrt{
				\bigl((x+3/(2N))^2-d^2\bigr)_+
				\bigl((1+1/(2N))^2-d^2\bigr)}.
		\end{equation}
		At $x=1$ it is also at most
		$[1+1/N-d^2+\varepsilon_Nd^2/(1-d^2)]/2$.
	\end{lem}
	\begin{proof}
		Let $u_l=\sqrt{(2l+1)(l-k)!/(l+k)!}\,P_l^k(\sqrt{1-q})$,
		with a common sign chosen so that $u_k>0$.
		The recurrence \eqref{eq:associated-legendre-recurrence} applies with
		$x=\sqrt{1-q}$.
		If $k\ge0.26n$, there are no terms with $l\le n/4$.
		If $k<0.26n$ and $k/(n\sqrt q)>0.36$, then for $l\le0.286n$ one has $2a_l\le H$, where
		$H^2=1-(k^2-1/4)/(0.286n)^2$.
		The rational inequalities
		$1/0.286^2-1/0.36^2-1/(4\cdot60^2\cdot0.286^2)>9/2$ and
		$\sinh^2(0.52)<(9/2)(0.26)^2$ show that
		$\log(\sqrt{1-q}/H+\sqrt{(1-q)/H^2-1})\ge2k/n$.
		Induction from $u_{k-1}=0$ therefore gives this exponential growth
		factor at every step. Shift every index $l\le n/4$ by the largest even
		integer not exceeding $0.036n$. The shift is injective, preserves
		parity, and has length at least $0.036n-2$.
		It follows that the sum of $u_l^2$ below $n/4$ is at most
		$\varepsilon_N$ times the full sum below $n$.
		
		Integrating the nonnegative cosine expansion of $P_l(\cos\theta)$
		against $\sin(n\theta)$ on $[0,\pi]$ gives, for the matching parity,
		$(2l+1)/n\le B_{n-1,l}\le(2l+1)/[n(1-(l/n)^2)]$.
		Thus the fraction of the $\mathcal J_n$ mass with $l<n/4$ is at most
		$\varepsilon_N/(1-d^2)$.
		The partial-sum bound in Lemma~\ref{lem:fnd-legendre} gives
		$\mathcal F(x)\le(x+1/n)/2\le(x+1/N)/2$. The contribution from degrees
		$l<n/4$ is therefore at most $\varepsilon_N(x+1/N)/(2(1-d^2))$.
		For $l\ge n/4$, Lemma~\ref{lem:finite-prefix-distribution} gives
		$F_l(s)/(n^2B_{n-1,l})\le\sqrt{H_l(s+1)H_l(n)}/(2n^2)$.
		Use $s\le nx$, $H_l(s+1)\le(s+3/2)^2-l^2$, and
		$H_l(n)\le(n+1/2)^2-l^2$ to obtain the second term.
		The total-mass refinement follows directly from
		$F_l(n)/(n^2B_{n-1,l})=[1+1/n-(l/n)^2-l/n^2]/2$.
	\end{proof}
	
	For $b>0$, integration by parts gives
	\begin{equation}\label{eq:prefix-laplace-bound}
		\frac1{n^2\mathcal J_n}\sum_{\substack{1\le j\le n\\j\equiv n\pmod2}}
		j\mathcal J_j e^{-b(j-1)/n}
		=e^{b/n}\left(e^{-b}\mathcal F(1)+b\int_0^1e^{-bx}\mathcal F(x)\,dx\right).
	\end{equation}
	On each mesh interval the integral in \eqref{eq:prefix-laplace-bound}
	is bounded by the cumulative bound at its right endpoint multiplied
	by the integral of $be^{-bx}$. We may replace $e^{b/n}$ by $e^{b/N}$.
	The routines \href{https://github.com/zhangteng2000/zalcman-verification/blob/cd956ec90597b37034a7f7c0fbf17b8cedae2c42/runtime/matching.py#L78}{\texttt{matching.ev\_weights}} and
	\href{https://github.com/zhangteng2000/zalcman-verification/blob/cd956ec90597b37034a7f7c0fbf17b8cedae2c42/runtime/matching.py#L94}{\texttt{matching.ev\_laplace}} use this bound.
	
	For the remaining right-endpoint estimates, let
	$f_0(T)=J_1(2\sqrt T)/\sqrt T$, with $f_0(0)=1$. If $\alpha\ge k/A$,
	$\beta\ge1/A$, $\alpha\le1/16$, $\beta\le1/5000$ and $4\le T_0\le10$,
	then the normalized endpoint function $F_{j,k}$ satisfies
	\begin{equation}\label{eq:prefix-initial-bessel-bounds}
		|F_{j,k}-f_0|\le T_0(2\beta+\alpha^2),\qquad
		|F_{j,k}'-f_0'|\le(5+T_0)\beta+4\alpha^2,
		\qquad 0\le T\le T_0.
	\end{equation}
	The proof of \eqref{eq:prefix-initial-bessel-bounds} is given in
	Appendix~\ref{sec:finite-phase-windows}.
	The exact alternating series give
	$|f_0(10)|<0.0638$ and $|f_0(10)+10f_0'(10)|<0.22885$.
	On each interval $[r/100,(r+1)/100]$, $80\le r\le999$, enclose
	$J_0(2\sqrt T)$ by its alternating partial sums of orders $25$ and
	$26$ at the midpoint, enlarged by $0.005$.
	Combining the Bessel enclosures with \eqref{eq:prefix-initial-bessel-bounds} gives, for both endpoint parities,
	\begin{equation}\label{eq:jacobi-right-endpoint-lower}
		\mathcal J_n(q)>\frac5{18},\qquad n\ge300,\quad k/n\le0.26,
		\quad 0.8\le(n^2-k^2)(1-q)\le10.
	\end{equation}
	The rational comparisons in Lemma~\ref{lem:finite-prefix-high}, the
	Bessel bounds at $T=10$, and the $1840$ endpoint cells are checked by
	\href{https://github.com/zhangteng2000/zalcman-verification/blob/cd956ec90597b37034a7f7c0fbf17b8cedae2c42/checks/finite_phase_check_prefix.py}{\texttt{finite\_phase\_check\_prefix.py}}.
	
	For the interior estimates, use the Jacobi differential equation at
	$j=n$. In the rest of this subsection put
	\[
	A=n^2-k^2,\quad a=n^2-1/4,\quad b=(k^2-1/4)/a,\quad
	\Delta(q)=1-2\mathcal J_n(q),\quad U(q)=q(1-q)\Delta'(q),
	\]
	where $A,U$ refer only to the Jacobi calculation in this paragraph. The equation and its
	endpoint data, proved in Appendix~\ref{sec:finite-phase-windows}, are
	\begin{equation}\label{eq:prefix-jacobi-ode}
		U''+QU=0,\qquad Q(q)=\frac{a(q-b)}{q^2(1-q)},\qquad
		\Delta(1)=(-1)^{n-k},\quad U'(1)=-A\Delta(1).
	\end{equation}
	Write $B(q)=a(1-b/q)$, so that $Q=B/[q(1-q)]$. Integration of
	$\Delta'=-U''/B$ using the endpoint data in \eqref{eq:prefix-jacobi-ode}
	gives
	\begin{equation}\label{eq:prefix-integrated-energy}
		\Delta(q)=-\frac{U'(q)}{B(q)}
		+\int_q^1\frac{U'(s)B'(s)}{B(s)^2}\,ds.
	\end{equation}
	Indeed, $\Delta'=-U''/B$, $B(1)=A$, and $U'(1)=-A\Delta(1)$.
	The potential $Q$ is increasing on $(\max\{b,1/2\},1)$.
	To check this, the sign of $Q'$ is that of
	$2q^2-q+b(2-3q)$, which is positive on that interval.
	Thus $U'^2+QU^2$ increases there and is at most $A^2$.
	
	Set $q_*=1-10/A$ and suppose first that $k/n\le\kappa\le0.26$,
	$n\ge300$, and $q\le q_*$. Let $e,e'$ be the stored rational error budgets described after
	\eqref{eq:prefix-initial-bessel-bounds}, evaluated at $T_0=10$, and define $E$ by
	\[
	E=\left(0.22885+e+10e'+\frac{20(0.0638)+50}{A}\right)^2
	+10(0.0638+e)^2.
	\]
	The endpoint bounds at $T=10$ and \eqref{eq:prefix-initial-bessel-bounds} imply
	$U'(q_*)^2+Q(q_*)U(q_*)^2\le A^2E$.
	Write $\rho_*=A/B(q_*)$ and $\rho_{1/2}=A/B(1/2)$.
	Splitting the integral in \eqref{eq:prefix-integrated-energy} at $q_*$
	therefore gives, for $1/2\le q\le q_*$,
	\begin{equation}\label{eq:prefix-right-interior}
		|\Delta(q)|\le\sqrt E\left(\frac{2A}{B(q)}-1\right)+\rho_*-1.
	\end{equation}
	Here $|U'|\le A\sqrt E$ before $q_*$ and $|U'|\le A$ afterwards,
	and the integral of $B'/B^2$ is the difference of the reciprocal
	endpoint values. The proof of \eqref{eq:prefix-right-interior} also applies to the larger
	values of $\kappa$ used by \href{https://github.com/zhangteng2000/zalcman-verification/blob/cd956ec90597b37034a7f7c0fbf17b8cedae2c42/runtime/physical_source.py#L22}{\texttt{physical\_source.}\allowbreak\texttt{right\_floor}}, whenever its
	tested denominator $B(q)/A$ is positive.
	
	For $q\le1/2$, assume in addition that $n\sqrt q\ge8$ and
	$k/(n\sqrt q)\le s=0.36$. Let $dz/dq=\sqrt Q$, $W=Q^{1/4}U$,
	and $H=\log Q$. Differentiation gives
	$W_{zz}+(1+\mathcal R)W=0$, where
	$\mathcal R=(5Q'^2-4QQ'')/(16Q^3)$.
	For $\chi=b/q\le s^2$, the coefficients of $q^{-2}$,
	$[q(1-q)]^{-1}$ and $(1-q)^{-2}$ in $H'^2-4H''$ are
	$-3+6\chi/(1-\chi)+5\chi^2/(1-\chi)^2$,
	$-2+2\chi/(1-\chi)$ and $-3$.
	They are negative, with absolute values at most $3,2,3$.
	Consequently, at every point of the propagation interval,
	\[
	0< -\mathcal R
	\le\frac3{16a(1-s^2)}
	\left(\frac1q+\frac1{1-q}\right)
	\le\frac{3n^2}{16a(1-s^2)}
	\left(\frac1{64}+\frac1{10}\right)<\frac1{40}.
	\]
	The bounds $q\ge64/n^2$ and $b/q\le s^2$ persist as $q$ increases
	to $q_*$, while $1-q\ge10/A$. The last comparison also uses
	$n\ge300$ and $A\le n^2$.
	Moreover,
	\[
	\mathcal R'=
	\frac{3q(b-1)}{16a(q-b)^4(q-1)^2}
	\{(6b+2)q^2-(b^2+14b+1)q+2b^2+6b\}.
	\]
	Thus $p=1+\mathcal R$ lies in $[39/40,1]$ and is monotone on
	at most three consecutive intervals.
	For the oscillatory differential equation we use Sonin functions, as
	in the Jacobi polynomial estimates of Krasikov~\cite{Kra07}. Direct
	differentiation gives
	\[
	(W_z^2+pW^2)_z=p_zW^2,\qquad
	(W^2+W_z^2/p)_z=-p_zW_z^2/p^2.
	\]
	On each interval choose the expression that is nonincreasing in the
	direction of propagation. Its comparison with $W^2+W_z^2$ loses
	a factor of at most $40/39$.
	Comparison of the two Sonin functions with $W^2+W_z^2$ on a monotonicity
	interval therefore bounds the increase of $(W^2+W_z^2)^{1/2}$ by
	$\sqrt{40/39}$, in either direction.
	Its total amplification is therefore at most
	$(40/39)^{3/2}<25/24$.
	Put $\eta=Q'/(4Q^{3/2})$, so that
	$U'=Q^{1/4}(W_z-\eta W)$. The formulas for $Q$ give
	\[
	\begin{aligned}
		|\eta(q_*)|&\le\frac{\sqrt{\rho_*}}{4\sqrt{10}}
		+\frac{k^2\rho_*\sqrt{10\rho_*}}{4A^2q_*^2}<\frac1{12},\\
		|\eta(q)|&\le
		\frac{n(1/8+1/n)}{4\sqrt{n^2-1/4}\sqrt{1-s^2}}<\frac1{25}
		\qquad(q\le1/2).
	\end{aligned}
	\]
	Also $\rho_*<1001/1000$, $q_*>999/1000$, and
	\[
	\frac{Q(q)}{Q(q_*)}
	\le\frac{10\rho_*}{64(1-\kappa^2)(1-64/n^2)}
	<\left(\frac{13}{20}\right)^4.
	\]
	The estimates for $\eta(q_*),\eta(q),\rho_*$ and $Q(q)/Q(q_*)$ are
	uniform for $n\ge300$ and $\kappa\le13/50$;
	their upper bounds are attained by replacing $n$ by $300$ and
	$\kappa$ by $13/50$. All the displayed comparisons are rational
	after squaring the positive square roots.
	
	At $q_*$, conversion from $U'^2+QU^2$ to $W^2+W_z^2$
	costs at most $1+|\eta(q_*)|$ in norm. At $q$, conversion back
	costs $\sqrt{1+\eta(q)^2}$. Since $|\eta(q)|<1/25$, the factor $\sqrt{1+\eta(q)^2}$ is less than $1001/1000$.
	Combining the norm amplification bound $(40/39)^{3/2}<25/24$ with the
	change of variables from $U$ to $W$ and back gives
	\begin{equation}\label{eq:prefix-derivative-bound}
		\frac{|U'(q)|}{A}
		\le\frac{13}{12}\frac{25}{24}\frac{1001}{1000}\frac{13}{20}\sqrt E
		<\frac34\sqrt E\qquad(q\le1/2).
	\end{equation}
	
	Split \eqref{eq:prefix-integrated-energy} at $1/2$ and $q_*$,
	using \eqref{eq:prefix-derivative-bound}, $|U'|\le A\sqrt E$,
	and $|U'|\le A$ on the three successive intervals.
	Since $A/B(q)\le(1-s^2)^{-1}$ and $\rho_{1/2}\ge\rho_*\ge1$,
	this gives
	\[
	|\Delta(q)|\le\sqrt E\left\{
	\frac34\left(\frac2{1-s^2}-1\right)+\rho_{1/2}-1\right\}
	+\rho_*-1
	\le\sqrt E\rho_{1/2}+\rho_*-1.
	\]
	Here $\frac34(2/(1-s^2)-1)=1059/1088<1$.
	Together with \eqref{eq:prefix-right-interior}, this proves the single
	bound
	\begin{equation}\label{eq:prefix-uniform-interior}
		|\Delta(q)|\le\sqrt E(2\rho_{1/2}-1)+\rho_*-1
	\end{equation}
	for $1/2\le q\le q_*$ and for $q\le1/2$ satisfying $n\sqrt q\ge8$ and $k/(n\sqrt q)\le0.36$.
	
	For $n\ge N\ge300$, use the stored error budgets evaluated at $N$
	and $\kappa=0.08$ or $0.26$. Their parameters
	$\alpha=\kappa/[N(1-\kappa^2)]$ and
	$\beta=1/[N^2(1-\kappa^2)]$ bound the exact parameters for all
	such $n$. In the formula for $E$, replace $A$ by
	$A_N=N^2(1-\kappa^2)$. The remaining bounds are
	$\rho_{1/2}\le(1-\kappa^2)/(1-2\kappa^2)$ and
	$\rho_*\le[1-10\kappa^2N^2/(A_N(A_N-10))]^{-1}$.
	Evaluating the right-hand side of \eqref{eq:prefix-uniform-interior}
	with the bounds at $N$ gives an enclosure uniform for $n\ge N$. The routine \href{https://github.com/zhangteng2000/zalcman-verification/blob/cd956ec90597b37034a7f7c0fbf17b8cedae2c42/runtime/matching.py#L20}{\texttt{matching.auxiliary}} takes the
	resulting lower bound for $\mathcal J_n=(1-\Delta(q))/2$ and the minimum with one
	additional candidate. Taking the minimum preserves the validity of the lower bound.
	At $N=300$, both stored rational budgets give
	$E(2\rho_{1/2}-1)^2<4/25$ and $\rho_*-1<1/1000$.
	Thus \eqref{eq:prefix-uniform-interior} gives
	$|\Delta(q)|<401/1000<4/9$, and hence $\mathcal J_n>5/18$ in both interior ranges.
	
	If $n\sqrt q\le k$, then $\mathcal J_j\le \mathcal J_n$ for every $j\le n$.
	Indeed, the increment $\Lambda_{L,k}-\Lambda_{L-1,k}$ equals
	$p(q)=q^kP_{L-k}^{(2k,0)}(1-2q)$ and satisfies
	$(q(1-q)p')'+[L(L+1)-k^2/q]p=0$.
	Its leading term at zero is positive. While
	$qL(L+1)\le k^2$, the differential equation keeps $p'$ positive
	until a hypothetical first zero of $p$, which is therefore impossible.
	This applies to every $L<n$ under the stated hypothesis.
	For the remaining bounded-order region near $q=0$, the integer tables for
	\href{https://github.com/zhangteng2000/zalcman-verification/blob/cd956ec90597b37034a7f7c0fbf17b8cedae2c42/runtime/left-300-r2.json}{$N=300$}, \href{https://github.com/zhangteng2000/zalcman-verification/blob/cd956ec90597b37034a7f7c0fbf17b8cedae2c42/runtime/left-400-r2.json}{$N=400$}, \href{https://github.com/zhangteng2000/zalcman-verification/blob/cd956ec90597b37034a7f7c0fbf17b8cedae2c42/runtime/left-500-r2.json}{$N=500$}, and \href{https://github.com/zhangteng2000/zalcman-verification/blob/cd956ec90597b37034a7f7c0fbf17b8cedae2c42/runtime/left-600.json}{$N=600$} give $\mathcal J_j\le2.2\mathcal J_n$ for $300\le N<400$,
	$\mathcal J_j\le2.1\mathcal J_n$ for $400\le N<600$, and $\mathcal J_j\le2\mathcal J_n$ for $N\ge600$.
	
	Finally, set
	\[
	M_d=n^{-2}\sum_{\substack{1\le j\le n\\ j\equiv n\pmod2}}
	j(j/n)^d e^{-b(j-1)/n}.
	\]
	The elementary geometric bound is
	$M_0\le[2b^2(1-b/N)^2]^{-1}$ for $b<N$.
	For $d=2,4$, comparison with the integrals of
	$x^{d+1}e^{-bx}$ has error at most
	$3e^{b/N}\max_{x\ge0}(x^{d+1}e^{-bx})/N$.
	The same estimate applies to the tail beginning at $0.08$.
	The routine \href{https://github.com/zhangteng2000/zalcman-verification/blob/cd956ec90597b37034a7f7c0fbf17b8cedae2c42/runtime/matching.py#L114}{\texttt{matching.prefix}} uses the resulting bounds for
	$M_0,M_2,M_4$ and the tail beginning at $0.08$.
	For the odd endpoint parity, the numerator can additionally be bounded by
	\[
	(1+T(0.08)^2/2)M_0-TM_2/2+
	\frac{1.0001T^2M_4}{8(1-0.08^2)^2}.
	\]
	This follows from \eqref{eq:jacobi-endpoint-upper}, with the negative
	linear term evaluated at the lower endpoint of each $T$ interval.
	Define $p_b(N)$ to be an outward-rounded upper bound for the maximum of the regional bounds: the high-order Laplace bound \eqref{eq:prefix-laplace-bound}, the bounded-order left bound,
	the two interior ratios, the small-$T$ ratio, and the endpoint-cell
	ratios for the two parities. In the high-order region one may use the
	smaller of the mesh bound and
	$e^{b/N}\{\varepsilon_N(1/b+1/N)
	+(1/4+1/N+1/b)e^{-b/4}\}/2$.
	The explicit high-order bound follows by integrating the cumulative bound
	$\varepsilon_N(x+1/N)/2$ up to $1/4$ and
	$(x+1/N)/2$ thereafter, extending the larger bound to infinity.
	For the early cumulative mass one can remove the factor $(1-d^2)^{-1}$
	from Lemma~\ref{lem:finite-prefix-high}. The Fourier coefficient bounds
	in its proof give
	$F_l(s)\le(2l+1)(s+1)/2$ and
	$B_{n-1,l}\ge(2l+1)/n$.
	For $0<q<1$, let $u_l$ be the associated Legendre sequence constructed
	in the proof of Lemma~\ref{lem:finite-prefix-high}, and substitute the bounds for $F_l(s)$ and $B_{n-1,l}$ in the positive Legendre expansions of the numerator
	and denominator of $\mathcal F(s/n)$.
	They yield
	\begin{equation}\label{eq:high-order-early-mass}
		\mathcal F(s/n)\le\frac{s+1}{2n}
		\frac{\sum_{l<s,\,l\equiv n-1\ (2)}u_l^2}
		{\sum_{l<n,\,l\equiv n-1\ (2)}u_l^2}
		\le\frac{\varepsilon_N(s+1)}{2n},\qquad s\le n/4.
	\end{equation}
	The denominator is positive whenever $\mathcal J_n>0$; the common factor
	$\sqrt q$ cancels. The second inequality in \eqref{eq:high-order-early-mass} follows from the injective-shift estimate in Lemma~\ref{lem:finite-prefix-high}. The bound for general $x\le1/4$
	follows by choosing the largest admissible $s\le nx$.
	For each endpoint-cell numerator, use the smaller of the constant
	bound and the quadratic bound whenever the quadratic bound applies.
	This finite procedure is the definition of \href{https://github.com/zhangteng2000/zalcman-verification/blob/cd956ec90597b37034a7f7c0fbf17b8cedae2c42/runtime/matching.py#L114}{\texttt{matching.prefix}}.
	
	For the function-value estimates we also require a bound for the sum
	without the factor $j$. The constant in the next lemma is computed by
	\href{https://github.com/zhangteng2000/zalcman-verification/blob/cd956ec90597b37034a7f7c0fbf17b8cedae2c42/runtime/value_seed.py#L10}{\texttt{value\_seed.cost}}.
	Put $\ell_N=0.285-2/N$ and
	$\nu=120\sqrt{1-1/14400-(0.285/0.36)^2}$.
	Define
	\begin{equation}\label{eq:unweighted-prefix-constant}
		p_s^{(0)}(N)=\max\left\{
		\frac{3.6}{2s(1-s/N)},\,
		\left(1+\frac1\nu\right)\left(\frac1{4\ell_N}\right)^\nu
		+2e^{s/N}\left(\frac14+\frac1N+\frac1s\right)e^{-s/4}
		\right\}.
	\end{equation}
	
	\begin{lem}\label{lem:finite-prefix-value}
		If $n\ge N\ge300$, $1\le k<n$, $0<s<N$, and $0\le q\le1$, then
		\begin{equation}\label{eq:unweighted-prefix-bound}
			\frac1n\sum_{\substack{1\le j\le n\\ j\equiv n\pmod2}}
			\mathcal J_j(q)e^{-s(j-1)/n}
			\le p_s^{(0)}(N)\mathcal J_n(q).
		\end{equation}
	\end{lem}
	\begin{proof}
		Outside the high-order region of Lemma~\ref{lem:finite-prefix-high},
		the left-endpoint tables, \eqref{eq:jacobi-small-T},
		\eqref{eq:jacobi-right-endpoint-lower} and \eqref{eq:prefix-uniform-interior} give $\mathcal J_j\le3.6\mathcal J_n$.
		The geometric sum in either parity is at most
		$(1-e^{-2s/n})^{-1}\le n/[2s(1-s/n)]$.
		This gives the first term in \eqref{eq:unweighted-prefix-constant}.
		
		In the high-order region, let $\mathcal F$ be given by \eqref{eq:jacobi-cumulative-mass}. We claim that, for $0<x\le1/4$,
		$\mathcal F(x)\le x(x/\ell_N)^\nu$.
		The claim is immediate when $k\ge0.26n$, since this prefix is empty.
		Otherwise, use the associated Legendre sequence from that lemma and
		write $z=\sqrt{1-q}$ and
		$R=\sqrt{1-1/14400-(0.285/0.36)^2}$.
		For $k<h\le0.285n$,
		$z^2-4a_h^2\ge(kR/h)^2$.
		Set $r_h=z/(2a_h)+\sqrt{z^2/(4a_h^2)-1}$.
		The recurrence gives $u_h/u_{h-1}\ge r_h$ by induction: $a_hr_h$
		decreases with $h$, and $u_{k-1}=0$ starts the induction.
		Furthermore,
		$\log r_h=\operatorname{arctanh}(\sqrt{z^2-4a_h^2}/z)
		\ge kR/h$.
		
		For an integer $k<j\le n/4$, choose the largest even shift $m$ with
		$m\le0.285n-j$. Every $k\le l\le j-1$ then satisfies
		\[
		\frac{|u_l|}{|u_{l+m}|}
		\le\exp\left(-kR\sum_{h=l+1}^{l+m}\frac1h\right)
		\le\left(\frac{l+1}{l+m+1}\right)^{kR}
		\le\left(\frac{j}{0.285n-2}\right)^{kR}.
		\]
		The prefixes with $j\le k$ and the terms with $l<k$ are zero.
		Squaring and summing preserves parity
		and uses an injective shift. Since $2kR\ge\nu$, the partial-sum
		estimate in the proof of Lemma~\ref{lem:finite-prefix-high} gives
		$\mathcal F(j/n)\le[(j+1)/(2n)](j/(n\ell_N))^\nu
		\le(j/n)(j/(n\ell_N))^\nu$.
		Monotonicity on the complementary lattice intervals proves the claim.
		
		Integration by parts now bounds the unweighted early prefix by
		$\mathcal F(1/4)/(1/4)+\int_0^{1/4}\mathcal F(x)x^{-2}\,dx
		\le(1+1/\nu)(1/(4\ell_N))^\nu$; its exponential weight is at most one.
		For the remaining prefix, use $1/x\le4$ and $\mathcal F(x)\le(x+1/n)/2$, as proved in Lemma~\ref{lem:finite-prefix-high}.
		Extending the cumulative mass constantly past $1$ and dropping the
		nonpositive lower boundary term gives
		$4e^{s/n}\int_{1/4}^{\infty}e^{-sx}\,d\mathcal F(x)
		\le2e^{s/N}(1/4+1/N+1/s)e^{-s/4}$.
		The sum of the early and late bounds is the second term in \eqref{eq:unweighted-prefix-constant}. At points where $\mathcal J_n=0$,
		the asserted inequality follows by continuity from $0<q<1$.
	\end{proof}
	
	We now integrate the pointwise kernel comparisons against the common
	positive measure in \eqref{eq:overview-positive-representation}.
	
	\begin{lem}\label{lem:finite-prefix-weighted}
		For $f\in\mathcal S$, $n\ge N\ge300$, $0<b<N$, and $r=e^{-b/n}$,
		\begin{equation}\label{eq:weighted-prefix-bounds}
			\sum_{\substack{1\le j\le n\\ j\equiv n\pmod2}}jT_jr^{j-1}
			\le p_b(N)n^2T_n,\qquad
			\sum_{\substack{1\le j\le n\\ j\equiv n\pmod2}}T_jr^{j-1}
			\le p_b^{(0)}(N)nT_n.
		\end{equation}
	\end{lem}
	\begin{proof}
		For each driving point $(k,q)$, the regional bounds defining $p_b(N)$
		give $\sum_{1\le j\le n,\,j\equiv n\pmod2}j\mathcal J_jr^{j-1}\le p_b(N)n^2\mathcal J_n$.
		The regions are exhaustive: first separate the high-order region of
		Lemma~\ref{lem:finite-prefix-high}, then the bounded-order left region,
		and then the remaining right-end and interior intervals according to
		$T=(n^2-k^2)(1-q)$.
		Lemma~\ref{lem:finite-prefix-value} gives the unweighted comparison.
		For $0<q<1$, divide the pointwise weighted bound and
		\eqref{eq:unweighted-prefix-bound} by $\sqrt q$. By continuity the resulting
		kernel inequalities extend to $q=0,1$. Substituting $q=e^{-t}$ and
		integrating against $b_k(t)\,dt$, then summing over $1\le k\le n-1$,
		gives \eqref{eq:weighted-prefix-bounds} by
		\eqref{eq:overview-positive-representation}. All sums are finite and
		the integrands are nonnegative.
	\end{proof}
	
	\section{Coefficient fitting and finite expansions}\label{sec:coefficient-group}\label{sec:coefficient-details}

	\subsection{Fitting the square-root coefficients}
	\label{sec:fnd-prefix-fit}
	
	Applying Milin's coefficient estimate for odd univalent functions
	\cite[p.~898, Corollary]{Dur77} to the odd univalent function
	$zC(z^2)$ gives the following bound, since $c_j$ is its coefficient
	of $z^{2j+1}$:
	\begin{equation}\label{eq:fit-coefficient-bound}
		|c_j|^2<\mathrm e^{0.312}<1.367,\qquad j\ge1.
	\end{equation}
	Retain $D,\omega$ and $d_j$ from Sections~\ref{sec:deficit-reduction}
	and~\ref{sec:fnd-positive}. Throughout the coefficient fitting argument,
	assume $0<D<n$. Define $X=A_n-|a_n|$ and
	\begin{equation}\label{eq:fit-deficit-split}
		d_n+X=D,\qquad
		X=\frac12\sum_{i=0}^{n-1}|c_i-\omega\overline{c_{n-1-i}}|^2,
	\end{equation}
	where the identity follows from \eqref{eq:overview-deficit-identity}.
	In particular, $0\le X\le D$ by \eqref{eq:overview-classical}. Put
	\begin{equation}\label{eq:fit-errors}
		\Gamma_n=\sum_{0\le i<j<n}|t_{j-i}-c_j\overline{c_i}|^2,
		\qquad
		E_f=\min_{|\lambda|=|\alpha|=1}
		\sum_{i=0}^{n-1}|\lambda^ic_i-\alpha|^2.
	\end{equation}
	The minimum in \eqref{eq:fit-errors} is attained by compactness.
	Replacing $f(z)$ by $\bar\lambda f(\lambda z)$ for a minimizing
	$\lambda$, we may assume that the minimum is attained at $\lambda=1$.
	Put $v_i=\bar\alpha c_i-1$ for $0\le i<n$. Differentiation with
	respect to the arguments of $\alpha$ and $\lambda$ at the minimum gives
	\begin{equation}\label{eq:fit-stationarity}
		\sum_{i=0}^{n-1}\operatorname{Im}v_i
		=\sum_{i=0}^{n-1}i\operatorname{Im}v_i=0,
		\qquad
		\sum_{i=0}^{n-1}\operatorname{Re}v_i=-\frac{d_n+E_f}{2}.
	\end{equation}
	The real-part identity in \eqref{eq:fit-stationarity} follows by expanding
	$A_n=\sum_{i=0}^{n-1}|1+v_i|^2$ and using
	$E_f=\sum_{i=0}^{n-1}|v_i|^2$. Both errors in
	\eqref{eq:fit-errors}, as well as $D$ and $X$, are invariant under input
	rotation. In \eqref{eq:fit-deficit-split}, $\omega$ is evaluated at
	the chosen rotation.
	
	\begin{lem}\label{lem:fnd-prefix-basic}
		For $1\le j\le n$, one has
		\begin{equation}\label{eq:fit-prefix-bounds}
			\log\frac{j}{A_j}\le L_n+\sqrt{2jL_n},\qquad
			d_j\le D+2\sqrt{\min(j,n-j)X}.
		\end{equation}
		If $A_j\ge a_*j$ for $1\le j<n$, where $a_*>0$, then
		\begin{equation}\label{eq:fit-gram-bound}
			\Gamma_n\le n(n-1)L_n+
			\frac{1.367}{a_*}\sum_{j=1}^{n-1}\frac{d_j^2}{j}.
		\end{equation}
	\end{lem}
	
	\begin{proof}
		For the first inequality in \eqref{eq:fit-prefix-bounds}, put
		$\delta_j=(\sum_{k=1}^j|t_k|^2-j)/(j(j+1))$, the real increment
		in Lemma~\ref{lem:fnd-lm-increments}. Since
		$\delta-\log(1+\delta)\ge\delta^2/2$ for $-1<\delta\le0$,
		summing the increment inequality of Lemma~\ref{lem:fnd-lm-increments}
		gives $\sum_{i=1}^{n-1}(-\delta_i)_+^2\le2L_n$. The definition of
		$T_j$ gives $T_j/j=-\sum_{i=1}^{j-1}\delta_i$. Thus, by the
		Cauchy--Schwarz inequality and $L_j\le L_n$,
		\[
		\log\frac{j}{A_j}=L_j-\sum_{i=1}^{j-1}\delta_i
		\le L_n+\sqrt{2jL_n}.
		\]
		To prove the second inequality in \eqref{eq:fit-prefix-bounds},
		assume first that $1\le j\le n/2$. The summands in
		\eqref{eq:fit-deficit-split} are invariant under reflection
		$i\mapsto n-1-i$. The sum over $0\le i<j$ is therefore at most $X$.
		The triangle inequality gives
		\[
		\sqrt{A_n-A_{n-j}}\le\sqrt{A_j}+\sqrt X.
		\]
		Squaring and using $A_j\le j$ from \eqref{eq:overview-classical},
		we obtain
		\[
		d_j+d_{n-j}=d_n+A_n-A_{n-j}-A_j
		\le D+2\sqrt{jX}.
		\]
		Since $d_j,d_{n-j}\ge0$, interchanging $j$ and $n-j$
		proves the bound for $1\le j<n$. For $j=n$, use $d_n\le D$.
		
		For each $1\le j<n$, the identity
		$jc_j=\sum_{i=0}^{j-1}t_{j-i}c_i$ implies that the vector
		$(t_{j-i}-jc_j\overline{c_i}/A_j)_{i=0}^{j-1}$ is orthogonal to
		$(\overline{c_i})_{i=0}^{j-1}$. Hence, by the definition of $R_j$
		in Lemma~\ref{lem:overview-stability},
		\begin{equation}\label{eq:fit-gram-decomposition}
			\Gamma_n=\sum_{j=1}^{n-1}
			\left(R_j+\frac{d_j^2|c_j|^2}{A_j}\right).
		\end{equation}
		By \eqref{eq:overview-increment} and $L_1=0$,
		\[
		\sum_{j=1}^{n-1}R_j
		\le\sum_{j=1}^{n-1}j(j+1)(L_{j+1}-L_j)
		\le n(n-1)L_n.
		\]
		Substituting this bound, \eqref{eq:fit-coefficient-bound},
		and $A_j\ge a_*j$ into \eqref{eq:fit-gram-decomposition}
		proves \eqref{eq:fit-gram-bound}.
	\end{proof}
	
	\begin{lem}\label{lem:fnd-fitting-spectrum}
		For $n\ge4$, one has
		\begin{equation}\label{eq:fit-spectral-estimate}
			\left(\frac{2n}{3}-2\right)
			\left(E_f-\frac{(d_n+E_f)^2}{4n}\right)+\frac{nX}{6}
			\le\left(\sqrt{\Gamma_n}+\frac{E_f}{\sqrt2}\right)^2.
		\end{equation}
	\end{lem}
	
	\begin{proof}
		For a real vector $b=(b_i)_{i=0}^{n-1}$, define
		\[
		Q_\pm(b)=\sum_{h=1}^{n-1}\min_{a\in\mathbb R}
		\sum_{i=0}^{n-h-1}(b_{i+h}\pm b_i-a)^2.
		\]
		Subtracting the mean of $b$ does not change $Q_\pm(b)$, so we
		first assume $\sum_{i=0}^{n-1}b_i=0$. In the proof below,
		$\|b\|^2=\sum_{i=0}^{n-1}b_i^2$. Expanding the pair sums gives
		\[
		\sum_{0\le i<j<n}(b_j+b_i)^2=(n-2)\|b\|^2,
		\qquad
		\sum_{0\le i<j<n}(b_j-b_i)^2=n\|b\|^2.
		\]
		For $1\le h<n$, put $B_h=\sum_{i=0}^{h-1}b_i$ and
		$B_0=B_n=0$. If $b$ is symmetric under $i\mapsto n-1-i$,
		then $B_{n-h}=-B_h$. If $b$ is antisymmetric, then
		$B_{n-h}=B_h$. Minimizing over $a$ for each $h$ yields
		\begin{equation}\label{eq:fit-pair-forms}
			\begin{array}{ll}
				Q_+(b)=(n-2)\|b\|^2-2n\displaystyle\sum_{h=1}^{n-1}
				\frac{B_h^2}{h(n-h)},&Q_-(b)=n\|b\|^2
				\quad(b\text{ symmetric}),\\[4pt]
				Q_+(b)=(n-2)\|b\|^2,&Q_-(b)=n\|b\|^2-2n
				\displaystyle\sum_{h=1}^{n-1}\frac{B_h^2}{h(n-h)}
				\quad(b\text{ antisymmetric}).
			\end{array}
		\end{equation}
		Indeed, the sum of $b_{i+h}+b_i$ over $0\le i<n-h$ is
		$-B_h+B_{n-h}$, and the sum of $b_{i+h}-b_i$ is
		$-B_h-B_{n-h}$. In the nonzero case the correction from the
		minimization is $4\sum_{h=1}^{n-1}B_h^2/(n-h)$, which equals
		$2n\sum_{h=1}^{n-1}B_h^2/[h(n-h)]$ by reflection. The
		symmetric and antisymmetric parts are orthogonal for each of the
		quadratic forms $Q_+$ and $Q_-$, since both forms are invariant
		under reflection.
		
		Consider the discrete Dirichlet operator
		\[
		(\mathcal D B)_h=h(n-h)(2B_h-B_{h-1}-B_{h+1}),
		\qquad 1\le h<n,
		\]
		with $B_0=B_n=0$. In the inner product
		$\langle B,C\rangle_*=
		\sum_{h=1}^{n-1}B_h\overline{C_h}/[h(n-h)]$, summation
		by parts gives
		$\langle\mathcal D B,B\rangle_*=
		\sum_{i=0}^{n-1}|B_{i+1}-B_i|^2$.
		In particular, $\mathcal D$ is self-adjoint and positive definite.
		For $2\le j\le n$, the vectors obtained by evaluating
		$h(n-h)$ times polynomials of degree at most $j-2$ form a
		$\mathcal D$-invariant subspace of dimension $j-1$. Indeed,
		$2B_h-B_{h-1}-B_{h+1}$ lowers the degree of a polynomial by two,
		and multiplication by $h(n-h)$ restores the degree. On the
		one-dimensional quotient of consecutive subspaces, the leading
		coefficient is multiplied by $j(j-1)$. The argument applies for every $n\ge2$, and the spectrum is
		\begin{equation}\label{eq:fit-dirichlet-spectrum}
			j(j-1),\qquad j=2,\ldots,n.
		\end{equation}
		The eigenvector corresponding to $j(j-1)$ has reflection parity
		$(-1)^j$: reflection commutes with $\mathcal D$ and acts by
		$(-1)^j$ on the leading coefficient of the polynomial eigenvector.
		
		If $b$ is symmetric, $B$ is antisymmetric, so its smallest
		possible eigenvalue is $6$. Thus \eqref{eq:fit-pair-forms} gives
		$Q_+(b)\ge(2n/3-2)\|b\|^2$. If $b$ is antisymmetric and
		$\sum_{i=0}^{n-1}ib_i=0$, then
		$\sum_{h=1}^{n-1}B_h=0$. Hence $B$ is orthogonal in
		$\langle\cdot,\cdot\rangle_*$ to the eigenvector $h(n-h)$
		with eigenvalue $2$. Its smallest possible eigenvalue is now $12$,
		and $Q_-(b)\ge5n\|b\|^2/6$. If the corresponding subspace is
		zero, the inequality is immediate.
		
		Apply the four estimates for $Q_+$ and $Q_-$ to the symmetric
		and antisymmetric parts of $\operatorname{Re}v$ and
		$\operatorname{Im}v$. The condition on the affine component of
		$\operatorname{Im}v$ follows from \eqref{eq:fit-stationarity}.
		The sum of their squared norms, after subtracting the mean, is
		$E_f-(d_n+E_f)^2/(4n)$ by \eqref{eq:fit-stationarity}.
		The antisymmetric real part and the symmetric imaginary part
		have lower-bound coefficients $n-2$ and $n$, respectively,
		which exceed $2n/3-2$ by at least $n/3$. Their combined squared
		norm is
		\[
		\frac14\sum_{i=0}^{n-1}|v_i-\overline{v_{n-1-i}}|^2
		=\frac{A_n-\operatorname{Re}(\bar\alpha^2a_n)}2
		\ge\frac X2.
		\]
		We conclude that
		\begin{equation}\label{eq:fit-pair-lower}
			Q_+(\operatorname{Re}v)+Q_-(\operatorname{Im}v)
			\ge\left(\frac{2n}{3}-2\right)
			\left(E_f-\frac{(d_n+E_f)^2}{4n}\right)+\frac{nX}{6}.
		\end{equation}
		On the other hand,
		$c_j\overline{c_i}=1+v_j+\overline{v_i}+v_j\overline{v_i}$.
		The square root of the left-hand side of \eqref{eq:fit-pair-lower}
		is the distance of $(v_j+\overline{v_i})_{i<j}$ from the subspace
		of vectors constant on each diagonal $j-i$. Using $t_{j-i}-1$
		as a particular element of that subspace and applying the
		triangle inequality gives
		\[
		\sqrt{Q_+(\operatorname{Re}v)+Q_-(\operatorname{Im}v)}
		\le\sqrt{\Gamma_n}+
		\left(\sum_{0\le i<j<n}|v_jv_i|^2\right)^{1/2}
		\le\sqrt{\Gamma_n}+\frac{E_f}{\sqrt2}.
		\]
		Combining this upper bound with \eqref{eq:fit-pair-lower}
		proves \eqref{eq:fit-spectral-estimate}.
	\end{proof}
	
	\begin{lem}[A uniform initial fit]\label{lem:noncyclic-fit}
		Suppose that $n\ge145$, $0<D/n\le u\le7/500$, and
		$\Gamma_n\le gnD$, where $gu\le11/500$.
		If $X\ge z_0D$ for some $0\le z_0\le1$, then
		\begin{equation}\label{eq:fit-initial-bound}
			\frac{E_f}{D}\le\frac{5g}{2}+
			\frac{u(1-z_0+5g/2)^2}{[1+\sqrt{1-u(1-z_0+5g/2)}]^2}.
		\end{equation}
		The radicand is at least $931/1000$.
	\end{lem}
	
	\begin{proof}
		Put $p_i=|c_i|^2$, $a=A_n/n$, and $\eta=\Gamma_n/n^2$.
		By \eqref{eq:overview-classical} and \eqref{eq:fit-coefficient-bound},
		$A_h\le h$ and $p_i<1.367<7/5$. Let
		$P(z)=\sum_{i=0}^{n-1}c_i z^i$. Minimizing the distance in
		\eqref{eq:fit-errors} is equivalent to maximizing $|P(\lambda)|$
		over $|\lambda|=1$, and choosing $\alpha=P(\lambda)/|P(\lambda)|$.
		After the minimizing input rotation, use $P$ for the polynomial
		formed from the rotated coefficients and set
		$\mathbf c=(\bar\alpha c_i)_{i=0}^{n-1}=\rho\mathbf1+w$,
		where $\mathbf1$ is the all-ones vector,
		$\rho=|P(1)|/n>0$ and $\sum_{i=0}^{n-1}w_i=0$.
		By \eqref{eq:fit-stationarity}, $\sum_{i=0}^{n-1}i\operatorname{Im}w_i=0$.
		Put $V=\|w\|^2$ and $\nu=V/n$. Then $\rho^2=a-\nu$.
		
		We first establish a rough upper bound for $\nu$. Since each pair
		of indices $i,j$ is separated by $|i-j|$ cuts of the ordered set
		$\{0,\ldots,n-1\}$,
		\begin{align}
			\sum_{i,j=0}^{n-1}(n-|i-j|)p_ip_j
			&=nA_n^2-2\sum_{h=1}^{n-1}A_h(A_n-A_h)\notag\\
			&=\frac{n+1}{2}A_n^2+2\sum_{h=1}^{n-1}(A_h-A_n/2)^2
			\ge\frac n2A_n^2+\frac{A_n^3}{7}.
			\label{eq:fit-cut-bound}
		\end{align}
		For the inequality, use $A_h\le h$ and
		$A_h\ge A_n-1.367(n-h)$ to bound $(A_h-A_n/2)^2$
		from below by $(A_n/2-h)_+^2$ and
		$(A_n/2-1.367(n-h))_+^2$. The two positive supports are
		disjoint because $A_n\le n$. Applying
		$\sum_{j=1}^{\infty}(L-j)_+^2\ge L^3/3-L^2/2$ to the two sums,
		with the scaling factor $1.367$ in the second sum, gives
		\eqref{eq:fit-cut-bound}, since $(1+1/1.367)/12>1/7$.
		The summation inequality follows by the trapezoidal bound for
		the integral of the convex function $(L-x)_+^2$ on $[0,\infty)$.
		
		For each $1\le h<n$, the sum of the squared deviations of
		$c_{i+h}\overline{c_i}$ from their mean is no larger than
		$\sum_{i=0}^{n-h-1}|c_{i+h}\overline{c_i}-t_h|^2$.
		Multiplying by $n-h$, summing over $h$, and applying Parseval's
		identity to $|P|^2$, we obtain, with normalized circle measure,
		\begin{align*}
			\int_{\mathbb T}|P|^4
			&\ge A_n^2+\sum_{i,j=0}^{n-1}(n-|i-j|)p_ip_j
			-n\sum_{i=0}^{n-1}p_i^2-2(n-1)\Gamma_n.
		\end{align*}
		Since $\int_{\mathbb T}|P|^4\le A_n\max_{\mathbb T}|P|^2
		=A_n n^2\rho^2$ and $\sum_{i=0}^{n-1}p_i^2\le1.367 A_n$,
		\eqref{eq:fit-cut-bound} yields
		\begin{equation}\label{eq:fit-rough-variance}
			\nu\le \frac a2-\frac{a^2}{7}+\frac{7/5-a}{n}+\frac{2\eta}{a}
			\le\frac5{14}+\frac{207}{72500}+\frac{22}{493}<\frac{41}{100}.
		\end{equation}
		The numerical bound uses $493/500\le1-u\le a\le1$,
		$\eta\le gu\le11/500$, $n\ge145$, and the fact that
		$a/2-a^2/7$ is increasing on $[0,1]$.
		
		We now use the discrete spectral bound. In the real Hilbert space of
		Hermitian matrices with the Hilbert--Schmidt inner product, let $Q$
		be the orthogonal projection onto the orthogonal complement of the
		sum of the Hermitian Toeplitz subspace and the diagonal subspace.
		Put $L=\mathbf1w^*+w\mathbf1^*$. The bounds for the pair forms in
		the proof of Lemma~\ref{lem:fnd-fitting-spectrum} give
		\begin{equation}\label{eq:fit-toeplitz-projection}
			\|QL\|_{\mathrm{HS}}^2\ge(4n/3-4)V,
			\qquad \|L\|_{\mathrm{HS}}^2=2nV,
			\qquad \langle L,ww^*\rangle_{\mathrm{HS}}=0.
		\end{equation}
		Indeed, the squared norm of $QL$ is twice
		$Q_+(\operatorname{Re}w)+Q_-(\operatorname{Im}w)$, and
		$w$ has mean zero and the required affine orthogonality.
		The other identities follow from $\mathbf1^*w=0$.
		Furthermore, $\|Q(\mathbf c\mathbf c^*)\|_{\mathrm{HS}}^2\le2\Gamma_n$,
		by using $t_{j-i}$ for the Toeplitz entries below the diagonal and
		choosing the diagonal entries freely. Since $Q(\mathbf1\mathbf1^*)=0$,
		$Q(\mathbf c\mathbf c^*)=\rho QL+Q(ww^*)$.
		
		If $V>0$, project $Q(\mathbf c\mathbf c^*)=\rho QL+Q(ww^*)$ onto $QL/\|QL\|_{\mathrm{HS}}$.
		By the orthogonality in \eqref{eq:fit-toeplitz-projection},
		\[
		\frac{|\langle ww^*,QL\rangle_{\mathrm{HS}}|}{\|QL\|_{\mathrm{HS}}}
		\le V\sqrt{1-\frac{\|QL\|_{\mathrm{HS}}^2}{\|L\|_{\mathrm{HS}}^2}}.
		\]
		Here the squared norm of the component of $QL/\|QL\|_{\mathrm{HS}}$
		orthogonal to $L$ is $1-\|QL\|_{\mathrm{HS}}^2/\|L\|_{\mathrm{HS}}^2$,
		since $Q$ is an orthogonal projection. It follows that
		\[
		\rho\sqrt{(4n-12)V}\le\sqrt{6\Gamma_n}+\sqrt{1+6/n}\,V.
		\]
		The inequality is also valid when $V=0$. Squaring and using
		$\rho^2=a-\nu$ gives
		\begin{equation}\label{eq:fit-variance-quadratic}
			\left[4(1-3/n)a-2\sqrt{6(1+6/n)\eta}-(5-6/n)\nu\right]\nu
			\le6\eta.
		\end{equation}
		The first term in the bracket is at least
		$4(142/145)(493/500)>3.86$, and the second term is less than $3/4$.
		By \eqref{eq:fit-rough-variance}, the bracket is greater than $1$,
		so $V\le6gD$. Substituting $\nu\le6gu\le66/500$ into
		\eqref{eq:fit-variance-quadratic} makes the bracket greater than
		$12/5$. Hence
		\begin{equation}\label{eq:fit-variance-sharp}
			V\le\frac{5g}{2}D.
		\end{equation}
		Finally, $E_f=V+n(1-\rho)^2$ and
		$\rho=\sqrt{1-(d_n+V)/n}$. Rationalizing $1-\rho$ gives
		\[
		E_f=V+\frac{(d_n+V)^2/n}{[1+\sqrt{1-(d_n+V)/n}]^2}.
		\]
		Using $d_n\le(1-z_0)D$ from \eqref{eq:fit-deficit-split} and
		\eqref{eq:fit-variance-sharp} yields \eqref{eq:fit-initial-bound}.
		The radicand is at least $1-u-(5/2)gu\ge931/1000$.
	\end{proof}
	
	All \href{https://github.com/zhangteng2000/zalcman-verification/blob/cd956ec90597b37034a7f7c0fbf17b8cedae2c42/fitting/plain_uniform_receipt.json}{$333$ fitting parameter sets} have
	$n\ge145$ and $u\le7/500$. For $269$ sets, the initial bound $g\le10$
	and the corresponding upper endpoint $u$ give $gu<11/500$.
	For the other $64$ sets, the interval calculation on the $7903$
	initial cells gives $gu<0.021421<11/500$. Replacing a Gram bound by a
	smaller valid bound preserves the hypothesis $gu\le11/500$.
	
	The initial variance bounds in the \href{https://github.com/zhangteng2000/zalcman-verification/blob/cd956ec90597b37034a7f7c0fbf17b8cedae2c42/fitting/plain_uniform_receipt.json}{fitting certificates} may
	still be used. In the \href{https://github.com/zhangteng2000/zalcman-verification/blob/cd956ec90597b37034a7f7c0fbf17b8cedae2c42/runtime/base/prefix_fit.py#L27}{first formula}, the short-shift and half-shift
	bounds are at least $8g$ and $4g$, and the resulting variance bound
	is at least $(40+12\sqrt2)g$. In the \href{https://github.com/zhangteng2000/zalcman-verification/blob/cd956ec90597b37034a7f7c0fbf17b8cedae2c42/runtime/round2_circulant.py}{second formula}, the half-shift
	bound is at least $4g$, and the squared-norm and block-variance bounds
	are at least $5g/4$; both candidate variance bounds are at least
	$9g/2$.
	Both formulas use the increasing amplitude correction
	$V\mapsto V+(d_n+V)^2/[n(1+\sqrt{1-(d_n+V)/n})^2]$
	on its domain. Thus \eqref{eq:fit-variance-sharp} justifies using
	the stored upper bounds without a cyclic fitting argument.
	
	\subsubsection{The two quantitative updates}
	
	Suppose $n\ge N\ge4$ and $0<D\le\overline D<N$, and put
	$u=\overline D/N$. The parameters
	$z=X/D$ and $s=nL_n/(T_n+nL_n)$ belong to $[0,1]$;
	set $s=0$ if the denominator is zero. Fix a rectangle
	$[z_0,z_1]\times[s_0,s_1]$ containing $(z,s)$, and put
	\begin{equation}\label{eq:fit-cell-budgets}
		t=\frac{(1-s_0)(1-z_0)}{1-u},\qquad
		\ell=\frac{s_1(1-z_0)}{1-u}.
	\end{equation}
	By the definition of $L_n$ and \eqref{eq:fit-deficit-split},
	$T_n+nL_n=-n\log(1-d_n/n)$ and $d_n=(1-z)D$.
	The inequality $-\log(1-x)\le x/(1-x)$ for $0\le x<1$
	therefore gives $T_n\le tD$ and $nL_n\le\ell D$ with $t,\ell$ as in
	\eqref{eq:fit-cell-budgets}.
	
	To apply \eqref{eq:fit-gram-bound}, we need a positive lower bound
	for $A_j/j$ on $1\le j\le n$. For every $b>0$,
	\begin{equation}\label{eq:fit-prefix-uniform}
		\min\left\{\mathrm e^{-\ell u-\sqrt{2b\ell\overline D/\sqrt N}},\,
		1-\frac{\overline D}{b\sqrt N}
		-2\sqrt{\frac{z_1\overline D}{b\sqrt N}}\right\}
		\le\min_{1\le j\le n}\frac{A_j}{j}.
	\end{equation}
	For $j\le b\sqrt n$, use the logarithmic bound in
	\eqref{eq:fit-prefix-bounds}; for $j>b\sqrt n$, use its deficit
	bound and $X\le z_1D$. The maximum over finitely many choices of
	$b$ in \eqref{eq:fit-prefix-uniform}, together with the positive
	bound $\mathrm e^{-\ell u-\sqrt{2\ell\overline D}}$, supplies a valid $a_*$.
	The latter bound follows from the logarithmic inequality in
	\eqref{eq:fit-prefix-bounds} with $j\le n$.
	
	Suppose that $E_f\le eD$ for a nonnegative constant $e$.
	For $0<\eta<1$, put $h_\eta=1+1/(\eta N)$ and define
	\begin{align}
		S_\eta(e)={}&4\eta z_1+8\sqrt{z_1u\eta}+u(1+\log N)\notag\\
		&+h_\eta^2t(2u/\eta+6\sqrt{z_1u/\eta})
		+(1+h_\eta)\ell(u+2\sqrt{z_1u})\notag\\
		&+\frac2N(\sqrt u/\eta+2\sqrt{z_1/\eta})\sqrt e
		+\frac1N(u/\eta+2\sqrt{z_1u/\eta})e.
		\label{eq:fit-gram-update-terms}
	\end{align}
	Then the Gram error satisfies
	\begin{equation}\label{eq:fit-gram-update}
		\frac{\Gamma_n}{nD}\le\ell+\frac{1.367}{a_*}S_\eta(e).
	\end{equation}
	In the numerical certificates, the first term $\ell$ on the
	right-hand side of \eqref{eq:fit-gram-update} is replaced by the
	larger quantity $I\ell$, where
	$I=1+\ell u+\sqrt{2\ell u+\ell^2u^2}$. This replacement only weakens
	the estimate.
	
	We prove \eqref{eq:fit-gram-update} by splitting the sum in
	\eqref{eq:fit-gram-bound} at $J=\lceil\eta n\rceil$. For $j<J$,
	\eqref{eq:fit-prefix-bounds} gives
	$d_j^2/j\le D^2/j+4D\sqrt{X/j}+4X$.
	Write $H_m=\sum_{k=1}^m 1/k$ for the $m$th harmonic number.
	Since $J-1<\eta n$, $H_{n-1}\le1+\log n$, and
	$\sum_{j=1}^{J-1}j^{-1/2}\le2\sqrt{\eta n}$,
	\begin{equation}\label{eq:fit-gram-head}
		\frac1{nD}\sum_{j=1}^{J-1}\frac{d_j^2}{j}
		\le u(1+\log N)+8\sqrt{z_1u\eta}+4\eta z_1.
	\end{equation}
	Here we used the monotonicity of $(1+\log n)/n$ for $n\ge1$.
	
	For $J\le j<n$, use
	$d_j^2/j\le(D/j+2\sqrt{X/j})d_j$.
	If $j\not\equiv n\pmod2$, replace $j$ by $j+1$. The factor
	$D/j+2\sqrt{X/j}$ increases relative to its value at $j+1$
	by at most $h_\eta$, while
	$d_j\le d_{j+1}+(|c_j|^2-1)_+$.
	The total error introduced by this replacement is at most
	\begin{equation}\label{eq:fit-parity-move-cost}
		\left(\frac{D}{J}+2\sqrt{\frac XJ}\right)
		(2\sqrt{nE_f}+E_f),
	\end{equation}
	since $c_i=\alpha(1+v_i)$ implies
	$\sum_{i=0}^{n-1}(|c_i|^2-1)_+\le2\sqrt{nE_f}+E_f$.
	After division by $nD$, \eqref{eq:fit-parity-move-cost} is bounded
	by the last line of \eqref{eq:fit-gram-update-terms}.
	
	For the remaining indices, $d_j\le T_j+jL_n$ for $j\le n$,
	as follows from $A_j=j \mathrm e^{-T_j/j-L_j}$ and $L_j\le L_n$.
	For $a>0$, Abel summation and Lemma~\ref{lem:fnd-legendre} give
	\begin{equation}\label{eq:fit-abel-bound}
		\sum_{\substack{J\le j\le n\\j\equiv n\pmod2}}j^{-a}T_j
		\le\frac{nT_n}{2}(1+1/J)(1+1/a)J^{-a}.
	\end{equation}
	Indeed, the cumulative sum of $jT_j$ on the matching parity up to
	$x$ is at most $n(x+1)T_n/2$ for $x\ge1$, including $x>n$,
	when the cumulative sum is held constant. Integrate this bound
	against $(a+1)x^{-a-2}$ on $[J,\infty)$ and discard the
	nonpositive lower boundary contribution. Using \eqref{eq:fit-abel-bound}
	with $a=1,1/2$ and $1+1/J\le h_\eta$, we bound the contribution
	of the $T_j$ terms, after division by $nD$, by
	$h_\eta^2t(2u/\eta+6\sqrt{z_1u/\eta})$.
	The $jL_n$ terms contribute at most
	$(1+h_\eta)\ell(u+2\sqrt{z_1u})$, because
	$D+2\sqrt{jX}\le D+2\sqrt{nX}$. Each matching index is counted
	at most once directly and once after a shift. Combining the
	head bound \eqref{eq:fit-gram-head}, the moved-index cost
	\eqref{eq:fit-parity-move-cost}, and the tail estimates proves
	$(nD)^{-1}\sum_{j=1}^{n-1}d_j^2/j\le S_\eta(e)$.
	Now \eqref{eq:fit-gram-bound} proves \eqref{eq:fit-gram-update}.
	
	Conversely, if $\Gamma_n\le gnD$ and $E_f\le eD$, then
	\eqref{eq:fit-spectral-estimate} gives
	\begin{equation}\label{eq:fit-error-update}
		\frac{E_f}{D}\le
		\frac{(\sqrt g+e\sqrt{u/2})^2-z_0/6}{2/3-2/N}
		+\frac{(1-z_0+e)^2u}{4}.
	\end{equation}
	In deriving \eqref{eq:fit-error-update}, we first replace
	$2/3-2/n$ by $2/3-2/N$ in \eqref{eq:fit-spectral-estimate}
	after division by $n$. This weakens the inequality because, at
	the minimizing input rotation,
	\[
	E_f-\frac{(d_n+E_f)^2}{4n}
	=A_n-\frac1n\left|\sum_{i=0}^{n-1}c_i\right|^2\ge0.
	\]
	We then use $d_n\le(1-z_0)D$, $X\ge z_0D$, and $D/n\le u$.
	Thus \eqref{eq:fit-error-update} is valid even if the numerator
	of its first fraction is negative. A negative right-hand side
	excludes the rectangle. Also, by the same reflection identity as
	in the proof of \eqref{eq:fit-pair-lower},
	\begin{equation}\label{eq:fit-reflection-upper}
		X\le\frac12\sum_{i=0}^{n-1}|v_i-\overline{v_{n-1-i}}|^2\le2E_f,
	\end{equation}
	so a rectangle with $z_0>2e$ is impossible.
	
	The iteration starts with the bound
	\begin{equation}\label{eq:fit-initial-gram}
		\frac{\Gamma_n}{nD}\le I\ell+
		\frac{1.367}{a_*}
		\left(\sqrt{4z_1\log2}+\sqrt{u(1+\log N)}\right)^2.
	\end{equation}
	Indeed, Minkowski's inequality applied to the second inequality in
	\eqref{eq:fit-prefix-bounds} and the bound
	$\sum_{j=1}^{n-1}\min(j,n-j)/j\le n\log2$ give
	\eqref{eq:fit-initial-gram} by \eqref{eq:fit-gram-bound} and $I\ge1$.
	The sum bound follows by comparing the right-endpoint Riemann sum
	for the decreasing function $\min(1,(1-x)/x)$ with its integral
	$\log2$ over $[0,1]$.
	On the parameter ranges used in the certificates,
	Lemma~\ref{lem:noncyclic-fit} then supplies the initial bound for $E_f$.
	The iteration alternates \eqref{eq:fit-gram-update} and
	\eqref{eq:fit-error-update}, taking the minimum with the current
	valid upper bound at each step. No estimate produced by the iteration
	is required as an initial hypothesis.
	
	\subsection{Finite logarithmic energy}
	\label{sec:fnd-finite-energy}
	
	Retain the notation in \eqref{eq:prefix-logarithmic-quantities}.
	For $j\ge2$, define the quadratic form
	\begin{equation}\label{eq:finite-quadratic-form}
		Q_j=\sum_{k,l=1}^{j-1}
		\min\left\{\frac{kl}{j^2},w_{j,k}w_{j,l}\right\}g_kg_l.
	\end{equation}
	We first estimate the logarithmic coefficients in terms of the
	fitting error $E_f$ and the Lebedev--Milin remainder $L_n$.
	
	\begin{lem}\label{lem:fnd-correlation}
		For $1\le k<n$, set $C_k=\sum_{i=0}^{n-k-1}c_{i+k}\overline{c_i}$,
		and for $d\in\mathbb C^{n-1}$ put
		$\|d\|_w^2=\sum_{k=1}^{n-1}(1-k/n)|d_k|^2/k$. Then
		\begin{equation}\label{eq:fit-correlation-bound}
			\left\|\left(t_k-\frac{C_k}{(1-k/n)A_n}\right)_{k=1}^{n-1}\right\|_w
			\le\frac{2\sinh L_n}{\sqrt{L_n}},
		\end{equation}
		where the right-hand side is zero if $L_n=0$. For $0\le L_n<2$,
		the right-hand side may be replaced by
		$\sqrt{2L_n}+L_n/[2(1-\sqrt{L_n/2})]$.
		
		Suppose further that $0<D<n$, $E_f\le eD$, and $nL_n\le\ell D$.
		Evaluate $\sigma_n$ after an input rotation attaining the minimum
		in \eqref{eq:fit-errors}. Then, with $\varepsilon_n=D/n$,
		\begin{equation}\label{eq:fit-log-energy-bound}
			\sqrt{\frac{\sigma_n}{\varepsilon_n}}
			\le 2\sqrt\ell\,\frac{\sinh(\ell\varepsilon_n)}{\ell\varepsilon_n}
			+\frac{\sqrt{2e/3}+2e\sqrt{2\varepsilon_n H_{n-1}}}{1-\varepsilon_n}.
		\end{equation}
		The quotient $\sinh(\ell\varepsilon_n)/(\ell\varepsilon_n)$ has value
		one at zero. If $\ell\varepsilon_n<2$, the first term on the
		right-hand side of \eqref{eq:fit-log-energy-bound} may be replaced by
		$\sqrt{2\ell}+\ell\sqrt{\varepsilon_n}/[2(1-\sqrt{\ell\varepsilon_n/2})]$.
		For $\ell\varepsilon_n\le1/8$, it may be replaced by
		$\sqrt{2\ell}+(2/3)\ell\sqrt{\varepsilon_n}$.
	\end{lem}
	
	\begin{proof}
		Fix $d\in\mathbb C^{n-1}$ with $\|d\|_w=1$ and define $c_i(\zeta)$ by
		\[
		C(z)\exp\left(\zeta\sum_{k=1}^{n-1}\frac{d_k}{k}z^k\right)
		=\sum_{i=0}^{\infty}c_i(\zeta)z^i.
		\]
		The logarithmic coefficients of the perturbed series are $t_k+\zeta d_k$
		for $1\le k<n$. The formal-series Lebedev--Milin inequality in
		Lemma~\ref{lem:fnd-lm-increments}, followed by the Cauchy--Schwarz
		inequality, gives
		\[
		\frac{|\sum_{i=0}^{n-1}c_i(\zeta)\overline{c_i}|}{A_n}
		\le\exp\left(\frac{L_n+|\zeta|^2}{2}
		+\operatorname{Re}\left(\zeta\sum_{k=1}^{n-1}
		\frac{(1-k/n)\overline{t_k}d_k}{k}\right)\right).
		\]
		Indeed, expand the squares $|t_k+\zeta d_k|^2$ in the exponential
		bound for $\sum_{i=0}^{n-1}|c_i(\zeta)|^2$ and use
		$A_n=n \mathrm e^{-T_n/n-L_n}$ and $\|d\|_w=1$.
		Thus the entire function
		\[
		F(\zeta)=\exp\left(-\zeta\sum_{k=1}^{n-1}
		\frac{(1-k/n)\overline{t_k}d_k}{k}\right)
		\frac{\sum_{i=0}^{n-1}c_i(\zeta)\overline{c_i}}{A_n}
		\]
		satisfies $F(0)=1$ and $|F(\zeta)|\le \mathrm e^{(L_n+|\zeta|^2)/2}$.
		For $L_n>0$, the function $\mathrm e^{-L_n}F(\sqrt{L_n}\,\zeta)$ maps
		$\mathbb D$ into the closed unit disk, so the Schwarz--Pick lemma at
		zero gives $|F'(0)|\le2\sinh(L_n)/\sqrt{L_n}$.
		For $L_n=0$, apply Schwarz--Pick to $\mathrm e^{-R^2/2}F(R\zeta)$,
		then let $R\downarrow0$ to obtain $F'(0)=0$.
		Differentiating $F$ at zero yields
		\[
		F'(0)=\sum_{k=1}^{n-1}\frac{1-k/n}{k}d_k
		\left(\frac{\overline{C_k}}{(1-k/n)A_n}-\overline{t_k}\right).
		\]
		Taking the supremum over $\|d\|_w=1$ proves \eqref{eq:fit-correlation-bound}.
		
		For the stronger bound, assume $0<L_n<2$, rotate the variable so
		that $F'(0)\ge0$, and put $r=1-\sqrt{L_n/2}$. The inequality
		$r^2-1-2\log r\ge2(1-r)^2=L_n$ for $0<r<1$
		follows by differentiation. On $|\zeta|=1$, the growth bound for $F$
		gives $|r \mathrm e^{r\zeta-r^2}F(\zeta-r)|\le r \mathrm e^{(L_n+1-r^2)/2}\le1$.
		The function $r \mathrm e^{r\zeta-r^2}F(\zeta-r)$ takes the value $r$ at
		$\zeta=r$. Applying Schwarz--Pick at $r$ gives $r^2+rF'(0)\le1$.
		Consequently,
		\begin{equation}\label{eq:fit-correlation-refined}
			|F'(0)|\le\frac1r-r=\sqrt{2L_n}+
			\frac{L_n}{2(1-\sqrt{L_n/2})}.
		\end{equation}
		At $L_n=0$, the inequality follows from $F'(0)=0$.
		
		It remains to estimate $\sigma_n$ at the minimizing input rotation.
		For $1\le k<n$, put
		$B_k=\sum_{i=0}^{k-1}(v_i-n^{-1}\sum_{j=0}^{n-1}v_j)$.
		Expanding $C_k$ in terms of $v_i$ gives
		\begin{equation}\label{eq:fit-correlation-expansion}
			C_k-(1-k/n)A_n
			=-B_k+\overline{B_{n-k}}
			+\sum_{i=0}^{n-k-1}v_{i+k}\overline{v_i}-(1-k/n)E_f.
		\end{equation}
		The last two terms on the right-hand side have combined modulus
		at most $2E_f$ by Cauchy--Schwarz.
		For the linear term in \eqref{eq:fit-correlation-expansion},
		\eqref{eq:fit-dirichlet-spectrum} gives
		\begin{equation}\label{eq:fit-correlation-spectrum}
			\sum_{k=1}^{n-1}\frac{|-B_k+\overline{B_{n-k}}|^2}{k(n-k)}
			\le\frac{2E_f}{3}.
		\end{equation}
		In fact, the real difference uses only the antisymmetric part of
		$\operatorname{Re}B$, whose least possible eigenvalue is $6$.
		The imaginary sum uses only the symmetric part of
		$\operatorname{Im}B$. By \eqref{eq:fit-stationarity}, this part
		is orthogonal to the eigenvector with eigenvalue $2$, and the
		next possible eigenvalue is $12$. Each reflection sum or difference
		has squared norm at most four times the squared norm of the
		corresponding part of $B$. Summation by parts as in the proof of
		Lemma~\ref{lem:fnd-fitting-spectrum} therefore proves
		\eqref{eq:fit-correlation-spectrum}.
		
		Since $\sigma_n=\|(t_k-1)_{k=1}^{n-1}\|_w^2$,
		\eqref{eq:fit-correlation-bound}, \eqref{eq:fit-correlation-expansion},
		\eqref{eq:fit-correlation-spectrum}, and the triangle inequality give
		\[
		\sqrt{\sigma_n}\le\frac{2\sinh L_n}{\sqrt{L_n}}+
		\frac{\sqrt{2nE_f/3}+2E_f\sqrt{2H_{n-1}}}{A_n},
		\]
		where we used $\sum_{k=1}^{n-1}[k(1-k/n)]^{-1}=2H_{n-1}$.
		Substitute $A_n\ge n-D$, $E_f\le eD$, and $L_n\le\ell\varepsilon_n$
		and divide by $\sqrt{\varepsilon_n}$. The function
		$\sinh L/\sqrt L$ is increasing on $(0,\infty)$ by its power series,
		so we obtain \eqref{eq:fit-log-energy-bound}. The improved first term
		follows from \eqref{eq:fit-correlation-refined}, whose right-hand side
		is increasing in $L_n$. For $\ell\varepsilon_n\le1/8$, its denominator
		$2(1-\sqrt{\ell\varepsilon_n/2})$ is at least $3/2$.
	\end{proof}
	
	\begin{lem}\label{lem:fnd-finite-exponential}
		For a fixed integer $j\ge2$, define the vector $\mathbf u(\zeta)$
		with coordinates
		\begin{equation}\label{eq:finite-vector-expansion}
			u_i(\zeta)=\mathrm e^{-\zeta\mu_j}[z^i]\frac{\mathrm e^{\zeta G(z)}}{1-z},
			\qquad 0\le i<j,
		\end{equation}
		and put $F(\zeta)=\mathrm e^{-2\zeta\mu_j}\Phi_j(\mathrm e^{2\zeta G})$.
		Equip $\mathbb C^j$ with the norm
		$\|x\|^2=j^{-1}\sum_{i=0}^{j-1}|x_i|^2$. Then
		\begin{equation}\label{eq:finite-exponential-growth}
			\|\mathbf u(\zeta)\|\le \mathrm e^{|\zeta|^2\sigma_j/2},\qquad
			|F(\zeta)|\le \mathrm e^{|\zeta|^2\sigma_j}.
		\end{equation}
		Moreover, $F(0)=1$, $F'(0)=0$, and $[\zeta^2]F=-2Q_j$.
		For every integer $d\ge1$,
		\begin{equation}\label{eq:finite-exponential-coefficient-bound}
			\|[\zeta^d]\mathbf u\|\le(\mathrm e\sigma_j/d)^{d/2},\qquad
			|[\zeta^d]F|\le(2\mathrm e\sigma_j/d)^{d/2}.
		\end{equation}
	\end{lem}
	
	\begin{proof}
		Apply the formal-series Lebedev--Milin inequality in
		Lemma~\ref{lem:fnd-lm-increments} to $(1-z)^{-1}\mathrm e^{\zeta G(z)}$,
		whose logarithmic coefficients are $1+\zeta(t_k-1)$.
		Expanding their squared moduli in the Lebedev--Milin bound gives
		\[
		\frac1j\sum_{i=0}^{j-1}
		\left|[z^i]\frac{\mathrm e^{\zeta G(z)}}{1-z}\right|^2
		\le \mathrm e^{2\operatorname{Re}(\zeta\mu_j)+|\zeta|^2\sigma_j}.
		\]
		Multiplying by $|\mathrm e^{-\zeta\mu_j}|^2$ proves the vector bound in
		\eqref{eq:finite-exponential-growth}. The coefficient identity
		\begin{equation}\label{eq:finite-vector-convolution}
			F(\zeta)=\frac1j\sum_{i=0}^{j-1}u_i(\zeta)u_{j-1-i}(\zeta)
		\end{equation}
		follows from \eqref{eq:prefix-logarithmic-quantities} and the
		power series for $(1-z)^{-2}$. Applying the Cauchy--Schwarz inequality
		to \eqref{eq:finite-vector-convolution} proves the scalar bound in \eqref{eq:finite-exponential-growth}.
		
		Since $\Phi_j(G)=\mu_j$, differentiation at zero gives $F'(0)=0$ and
		\[
		[\zeta^2]F=2\Phi_j(G^2)-2\mu_j^2=-2Q_j.
		\]
		The last equality follows from \eqref{eq:finite-quadratic-form} and
		$w_{j,k+l}-w_{j,k}w_{j,l}=-\min\{kl/j^2,w_{j,k}w_{j,l}\}$
		for $1\le k,l<j$. Finally, apply Cauchy's coefficient estimate to
		\eqref{eq:finite-exponential-growth} on $|\zeta|=R$ and minimize over
		$R>0$, using $R^2=d/\sigma_j$ for $\mathbf u$ and
		$R^2=d/(2\sigma_j)$ for $F$. This gives
		\eqref{eq:finite-exponential-coefficient-bound} if $\sigma_j>0$.
		If $\sigma_j=0$, both functions are constant by
		\eqref{eq:finite-exponential-growth}, so the conclusion still holds.
	\end{proof}
	
	\begin{lem}\label{lem:fnd-finite-spectrum}
		Let $n\ge2$ and put
		\begin{equation}\label{eq:finite-first-coordinate}
			p=\frac{\sum_{k=1}^{n-1}(1-k/n)(t_k-1)}{\sqrt{(n^2-1)/6}}.
		\end{equation}
		For the vector $\mathbf u$ in \eqref{eq:finite-vector-expansion}
		with $j=n$, one has
		\begin{align}
			\sigma_n-2|Q_n|&\ge\tfrac23(\sigma_n-|p|^2),
			\label{eq:finite-spectrum-modulus}\\
			\sigma_n+2\operatorname{Re}Q_n
			&\ge\tfrac23(\sigma_n-(\operatorname{Im}p)^2),
			\label{eq:finite-spectrum-real}\\
			\|\mathbf u'(0)\|^2
			&\le\tfrac14(\sigma_n+2\operatorname{Re}Q_n)
			+\tfrac12(\operatorname{Im}p)^2.
			\label{eq:finite-spectrum-vector}
		\end{align}
	\end{lem}
	
	\begin{proof}
		By \eqref{eq:finite-vector-expansion},
		$u_i'(0)=\sum_{k=1}^{i}g_k-\mu_n$. Averaging over $0\le i<n$
		gives
		\[
		\|\mathbf u'(0)\|^2=\sum_{k,l=1}^{n-1}
		\left(\frac{\min(k,l)}n-\frac{kl}{n^2}\right)g_k\overline{g_l}.
		\]
		In the coordinates $\sqrt{k(n-k)/n}\,g_k$, whose squared norm is
		$\sigma_n$, the matrix of the Hermitian form is
		\begin{equation}\label{eq:finite-bridge-matrix}
			\left(\frac{\min(k,l)-kl/n}{\sqrt{k(n-k)l(n-l)}}\right)_{k,l=1}^{n-1}.
		\end{equation}
		The numerator is the Green matrix of the discrete operator
		$2B_k-B_{k-1}-B_{k+1}$ with $B_0=B_n=0$. This follows by taking
		second differences in $k$: the difference is zero for $k\ne l$
		and is one for $k=l$. Consequently, \eqref{eq:finite-bridge-matrix}
		is the inverse of the matrix of the Dirichlet operator from the
		proof of Lemma~\ref{lem:fnd-fitting-spectrum}, after conjugation
		by the diagonal weights defining its inner product. Its eigenvalues
		are therefore $1/[d(d-1)]$, $2\le d\le n$, by
		\eqref{eq:fit-dirichlet-spectrum}. Reflection of its second index
		$l\mapsto n-l$ gives the normalized matrix of the bilinear form
		$Q_n$ in \eqref{eq:finite-quadratic-form}.
		
		Both matrices have a common real orthonormal eigenbasis because
		reflection commutes with the Dirichlet operator. The reflection
		parity of the eigenvector with index $d$ is $(-1)^d$. Thus there
		are orthonormal coordinates $z_2,\ldots,z_n$ with
		\begin{equation}\label{eq:finite-simultaneous-diagonalization}
			\sigma_n=\sum_{d=2}^{n}|z_d|^2,\qquad
			\|\mathbf u'(0)\|^2=\sum_{d=2}^{n}\frac{|z_d|^2}{d(d-1)},\qquad
			Q_n=\sum_{d=2}^{n}\frac{(-1)^dz_d^2}{d(d-1)}.
		\end{equation}
		The normalized first eigenvector has coordinates
		$\sqrt{6k(n-k)/(n(n^2-1))}$, since the eigenvector of the weighted
		Dirichlet operator with eigenvalue $2$ is $k(n-k)$. Its coordinate
		in \eqref{eq:finite-simultaneous-diagonalization} is $z_2=p$.
		Figure~\ref{fig:discrete-spectrum} displays the eigenvalues in
		\eqref{eq:fit-dirichlet-spectrum} and
		\eqref{eq:finite-simultaneous-diagonalization}; the isolated first
		mode accounts for the separate term involving $p$.
		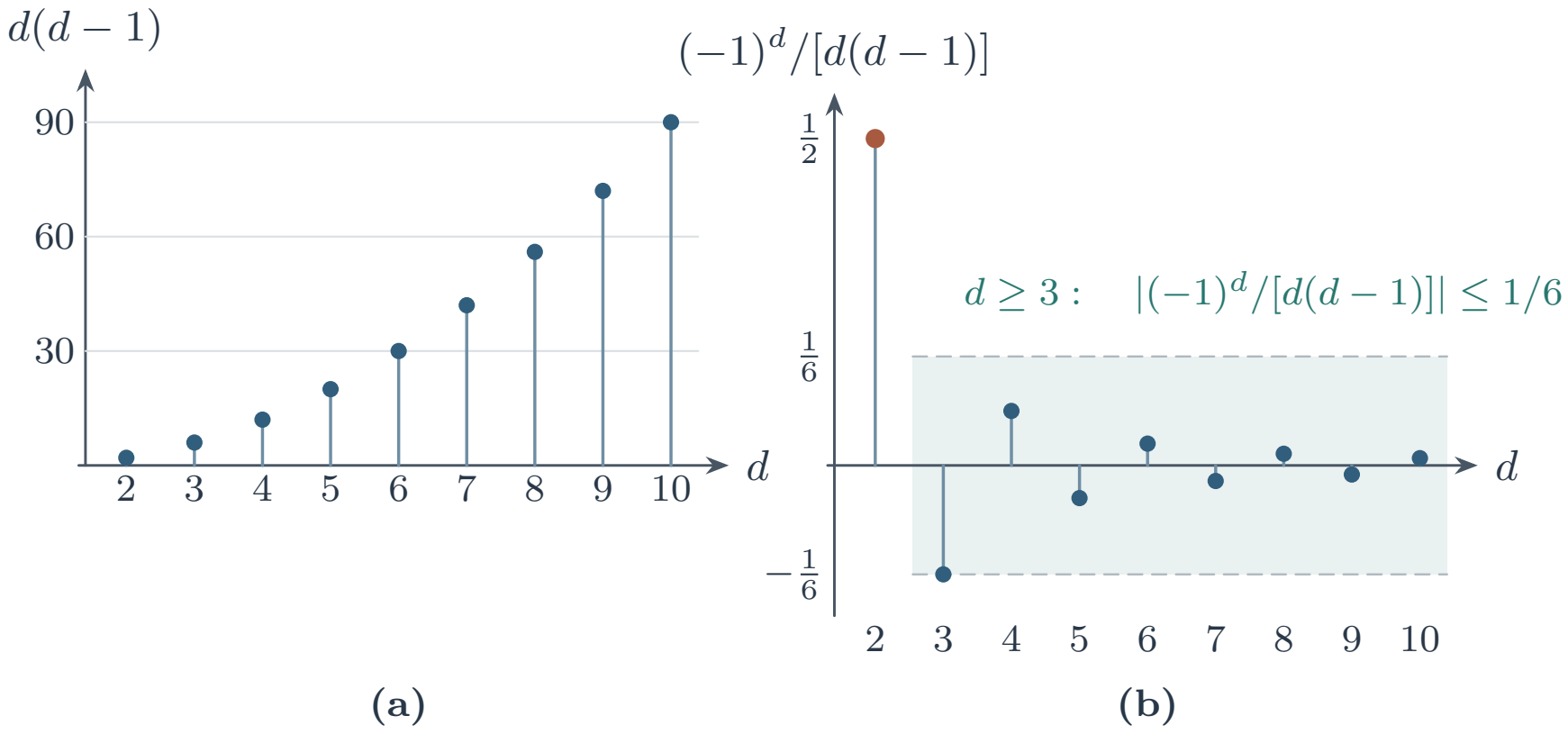
\begin{figure}[htbp]
			\centering
			\begin{tikzpicture}[zfig]
				\begin{scope}[x=.50cm,y=.028cm]
					\draw[zfigaxis] (1.3,0)--(10.85,0) node[right] {$d$};
					\draw[zfigaxis] (1.4,0)--(1.4,104) node[above] {$d(d-1)$};
					\foreach \v in {30,60,90} {
						\draw[zfiggray!45,line width=.4pt] (1.4,\v)--(10.4,\v);
						\node[zfiglabel,left] at (1.4,\v) {$\v$};}
					\foreach \d in {2,...,10} {
						\pgfmathsetmacro{\val}{\d*(\d-1)}
						\draw[zfigstem] (\d,0)--(\d,\val);
						\fill[zfigblue] (\d,\val) circle[radius=1.7pt];
						\node[zfiglabel,below] at (\d,0) {$\d$};}
					\node[zfigpanel,anchor=north] at (6,-56.57) {(a)};
				\end{scope}
				\begin{scope}[shift={(5.5cm,0)},x=.50cm,y=4.8cm]
					\fill[zfigteal!10] (2.55,-.1666667) rectangle (10.4,.1666667);
					\draw[zfigaxis] (1.3,0)--(10.85,0) node[right] {$d$};
					\draw[zfigaxis] (1.4,-.23)--(1.4,.57) node[above] {$(-1)^d/[d(d-1)]$};
					\draw[zfigguide] (2.55,.1666667)--(10.4,.1666667);
					\draw[zfigguide] (2.55,-.1666667)--(10.4,-.1666667);
					\node[zfiglabel,left] at (1.4,.5) {$\tfrac12$};
					\node[zfiglabel,left] at (1.4,.1666667) {$\tfrac16$};
					\node[zfiglabel,left] at (1.4,-.1666667) {$-\tfrac16$};
					\foreach \d in {2,...,10} {
						\pgfmathsetmacro{\val}{(-1)^\d/(\d*(\d-1))}
						\draw[zfigstem] (\d,0)--(\d,\val);
						\fill[zfigblue] (\d,\val) circle[radius=1.7pt];
						\node[zfiglabel,below] at (\d,-.23) {$\d$};}
					\fill[zfigrust] (2,.5) circle[radius=2pt];
					\node[zfiglabel,anchor=west,text=zfigteal] at (3.15,.265) {$d\ge3:\quad |(-1)^d/[d(d-1)]|\le1/6$};
					\node[zfigpanel,anchor=north] at (6,-.33) {(b)};
				\end{scope}
			\end{tikzpicture}
			\caption{(a) The spectrum of the weighted discrete Dirichlet operator. (b) The spectrum of the reflected inverse operator, with the modes $d\ge3$ in the shaded band. Both panels use $n=10$.}
			\label{fig:discrete-spectrum}
		\end{figure}
		
		For $d\ge3$, $1/[d(d-1)]\le1/6$, so
		$2|Q_n|\le |p|^2+\frac13(\sigma_n-|p|^2)$.
		This proves \eqref{eq:finite-spectrum-modulus}. Also,
		$\sigma_n+2\operatorname{Re}Q_n$ contributes $2(\operatorname{Re}p)^2$
		from $d=2$, and at least $2|z_d|^2/3$ from each $d\ge3$.
		This gives \eqref{eq:finite-spectrum-real}. For $d\ge3$,
		$1/[d(d-1)]\le\frac14(1-2/[d(d-1)])$, while for $d=2$
		\[
		\frac{|p|^2}{2}
		=\frac14(|p|^2+\operatorname{Re}p^2)
		+\frac12(\operatorname{Im}p)^2.
		\]
		Substitution into \eqref{eq:finite-simultaneous-diagonalization}
		proves \eqref{eq:finite-spectrum-vector}.
	\end{proof}

	\subsection{Logarithmic energy and phase bounds}
	
	For $S\ge0$, define
	\begin{equation}\label{eq:finite-remainder-functions}
		\mathcal R_2(S)=\sum_{d=2}^{\infty}(\mathrm eS/d)^{d/2},\qquad
		\mathcal R_3(S)=\sum_{d=3}^{\infty}(2\mathrm eS/d)^{d/2}.
	\end{equation}
	For $j=n$, \eqref{eq:finite-exponential-coefficient-bound} gives
	\begin{equation}\label{eq:finite-remainder-estimates}
		\|\mathbf u(1)-\mathbf u(0)-\mathbf u'(0)\|
		\le\mathcal R_2(\sigma_n),\qquad
		|F(1)-1+2Q_n|\le\mathcal R_3(\sigma_n).
	\end{equation}
	By \eqref{eq:prefix-logarithmic-identities},
	$a_n/n=\mathrm e^{2\mu_n}F(1)$ and
	$\log|F(1)|=\log(1-\varepsilon_n)+\sigma_n+T_n/n$.
	The bound $2|Q_n|\le\sigma_n$ follows from
	\eqref{eq:finite-simultaneous-diagonalization}. Hence
	\eqref{eq:finite-remainder-estimates} and
	$\log|1+z|\le\operatorname{Re}z+|z|^2/2$ give
	\begin{equation}\label{eq:finite-energy-phase-source}
		\sigma_n+2\operatorname{Re}Q_n
		\le-\log(1-\varepsilon_n)-\frac{T_n}{n}
		+\mathcal R_3(\sigma_n)+\frac{(\sigma_n+\mathcal R_3(\sigma_n))^2}{2}.
	\end{equation}
	
	We next bound the imaginary part of $p$ in
	\eqref{eq:finite-first-coordinate}. Assume $E_f\le eD$,
	$e\varepsilon_n/(1-\varepsilon_n)<1$, and
	$\sigma_n+\mathcal R_3(\sigma_n)<1$. At the minimizing input rotation,
	expansion of the coefficient convolution gives
	\[
	\bar\alpha^2a_n=A_n-E_f+\sum_{i=0}^{n-1}v_i v_{n-1-i}.
	\]
	The last sum has modulus at most $E_f$ by Cauchy--Schwarz.
	Since $E_f<|a_n|\le A_n$, the real main term $A_n-E_f$ is
	positive, and $|\arg(\bar\alpha^2a_n)|\le\arcsin(E_f/|a_n|)$:
	the distance of $\bar\alpha^2a_n$ from the positive real axis is
	at most $E_f$, and its real part must be positive because
	$E_f<|a_n|$. Likewise, by \eqref{eq:finite-remainder-estimates},
	$|\arg F(1)|\le\arcsin(\sigma_n+\mathcal R_3(\sigma_n))$.
	Since $a_n/n=\mathrm e^{2\mu_n}F(1)$, the distance of
	$\arg\alpha-\operatorname{Im}\mu_n$ from $\pi\mathbb Z$ is at most
	\begin{equation}\label{eq:finite-fitting-angle}
		\vartheta=\frac12\left[
		\arcsin\frac{e\varepsilon_n}{1-\varepsilon_n}
		+\arcsin(\sigma_n+\mathcal R_3(\sigma_n))\right].
	\end{equation}
	
	For $0\le i<n$, put $b_i=\sqrt{12/(n^2-1)}(i-(n-1)/2)$.
	This real affine vector has norm one in the normalized inner
	product of Lemma~\ref{lem:fnd-finite-exponential}, and is orthogonal
	to the constant vector. From \eqref{eq:finite-vector-expansion},
	$\langle\mathbf u'(0),b\rangle=p/\sqrt2$: indeed, the sum of $b_i$
	over $k\le i<n$ is $\sqrt{12/(n^2-1)}\,k(n-k)/2$.
	Also $u_i(1)=\mathrm e^{-\mu_n}c_i$, so \eqref{eq:fit-stationarity} implies
	\[
	\langle\mathbf u(1),b\rangle
	=\alpha \mathrm e^{-\mu_n}\frac1n\sum_{i=0}^{n-1}v_i b_i
	\in \alpha \mathrm e^{-\mu_n}\mathbb R.
	\]
	By Cauchy--Schwarz its modulus is at most
	$\mathrm e^{-\operatorname{Re}\mu_n}\sqrt{e\varepsilon_n}$.
	The angle estimate \eqref{eq:finite-fitting-angle} bounds the
	imaginary part of this scalar by its modulus times $\vartheta$.
	Using \eqref{eq:finite-remainder-estimates} and
	$\langle\mathbf u(0),b\rangle=0$, we obtain
	\begin{equation}\label{eq:finite-imaginary-coordinate}
		|\operatorname{Im}p|\le
		\sqrt{2e\varepsilon_n}\,\mathrm e^{-\operatorname{Re}\mu_n}\vartheta
		+\sqrt2\mathcal R_2(\sigma_n).
	\end{equation}
	Inequalities \eqref{eq:finite-spectrum-real},
	\eqref{eq:finite-energy-phase-source}, and
	\eqref{eq:finite-imaginary-coordinate} give a joint estimate
	for the finite logarithmic energy and the first spectral coordinate.
	
	\subsection{A coefficient estimate from Poisson variables}
	\label{sec:fnd-poisson}
	
	\begin{lem}\label{lem:fnd-poisson}
		Fix $0<r<1$, put $E=E(r)$ as in \eqref{eq:radial-E}, and let $j\ge2$.
		Define nonnegative $\alpha_j,\delta_j$ and positive $\beta_j$ by
		\[
		\alpha_j^2=\frac{r(r^{-j}-1)}{j^2(1-r)^2}-1,\qquad
		\beta_j=\frac{r^{-(j-1)/2}}{j(1-r)},\qquad
		\delta_j^2=\sum_{k=1}^{\infty}\frac{(w_{j,k}-r^k)^2r^{-k}}{k}.
		\]
		Then
		\begin{align}
			\left|\frac{a_j}{j}-\mathrm e^{2\mu_j}+2\mathrm e^{2G(r)}Q_j\right|
			&\le 2\alpha_j\sqrt{\mathrm e^E-1-E-E^2/2}\notag\\
			&\quad+\beta_j\left(2\sqrt{E(\mathrm e^E-1-E)}+\mathrm e^E-1-E\right)\notag\\
			&\quad+\frac43\delta_j^3E^{3/2}\mathrm e^{2\delta_j\sqrt E}.
			\label{eq:poisson-coefficient-estimate}
		\end{align}
	\end{lem}
	
	\begin{proof}
		Let $N_k$, $k\ge1$, be independent Poisson random variables of
		means $r^k/k$ and put $I=\sum_{k=1}^{\infty}kN_k$.
		Since $\sum_{k=1}^{\infty}r^k/k<\infty$, only finitely many $N_k$
		are nonzero almost surely. The probability generating function is
		\[
		\mathbb E[z^I]=\exp\left(\sum_{k=1}^{\infty}\frac{r^k}{k}(z^k-1)\right)
		=\frac{1-r}{1-rz},\qquad |z|\le1.
		\]
		In particular, $\pi_i:=\mathbb P(I=i)=(1-r)r^i$ for $i\ge0$.
		For $\zeta\in\mathbb C$, define
		\[
		L(\zeta)=\mathrm e^{-\zeta G(r)}\prod_{k=1}^{\infty}
		(1+\zeta(t_k-1))^{N_k}.
		\]
		By independence and the Poisson generating function,
		\begin{equation}\label{eq:poisson-covariance}
			\mathbb E[L(\zeta)\overline{L(\xi)}]=\mathrm e^{\zeta\bar\xi E}.
		\end{equation}
		Indeed, the linear terms in the exponent are
		$\zeta\sum_{k=1}^{\infty}(t_k-1)r^k/k=\zeta G(r)$
		and its conjugate counterpart, which cancel the prefactors; the
		remaining term is $\zeta\bar\xi\sum_{k=1}^{\infty}|t_k-1|^2r^k/k$.
		The calculation holds first for finitely many variables with the
		corresponding truncated centering term. Since $E<\infty$, the
		finite products form a Cauchy sequence in $L^2$, locally uniformly
		in $\zeta$, by the same covariance calculation. Their almost sure
		limit is $L$. Consequently \eqref{eq:poisson-covariance} implies
		that the Taylor coefficients of $L$ of distinct degrees are
		orthogonal in $L^2$, and the squared norm of the degree-$d$ coefficient
		is $E^d/d!$.
		
		Conditioning on $I=i$, we obtain
		\begin{equation}\label{eq:poisson-conditional-series}
			U_i(\zeta):=\mathbb E[L(\zeta)\mid I=i]
			=\mathrm e^{-\zeta G(r)}[z^i]\frac{\mathrm e^{\zeta G(z)}}{1-z}.
		\end{equation}
		To see this, the same generating-function calculation gives
		$\mathbb E[L(\zeta)z^I]=(1-r)\mathrm e^{-\zeta G(r)}\mathrm e^{\zeta G(rz)}/(1-rz)$;
		compare the coefficient of $z^i$ and divide by $\pi_i$.
		For a sequence $a=(a_i)_{i\ge0}$, set
		$\|a\|_\pi^2=\sum_{i=0}^{\infty}\pi_i|a_i|^2$.
		Write $U(1)=\mathbf1+U_1+U_2+R_3$, where $U_d$ denotes the
		vector of Taylor coefficients of degree $d$ of $U(\zeta)$.
		Conditional expectation is a contraction in $L^2$; orthogonality
		of the Taylor coefficients of $L$ in \eqref{eq:poisson-covariance}
		therefore gives
		\begin{equation}\label{eq:poisson-tail-norms}
			\|U_1\|_\pi\le\sqrt E,\quad
			\|U_2+R_3\|_\pi\le\sqrt{\mathrm e^E-1-E},\quad
			\|R_3\|_\pi\le\sqrt{\mathrm e^E-1-E-E^2/2}.
		\end{equation}
		Taking $\xi=0$ in \eqref{eq:poisson-covariance} gives
		$\mathbb E L(\zeta)=1$, so each nonconstant coefficient of $U$
		has zero $\pi$-mean.
		
		The functional $a\mapsto j^{-1}\sum_{i=0}^{j-1}a_i$ on sequences
		of zero $\pi$-mean has norm $\alpha_j$, since the squared norm
		of its representing vector after subtracting the constant vector
		is $j^{-2}\sum_{i=0}^{j-1}1/\pi_i-1=\alpha_j^2$.
		The bilinear form $(a,b)\mapsto j^{-1}\sum_{i=0}^{j-1}a_i b_{j-1-i}$
		has norm $\beta_j$, by Cauchy--Schwarz and the identity
		$\pi_i\pi_{j-1-i}=(1-r)^2r^{j-1}$. The squared norm formula for $\alpha_j$ also shows that $\alpha_j^2\ge0$.
		By \eqref{eq:poisson-conditional-series},
		\[
		\mathrm e^{-2\zeta G(r)}\Phi_j(\mathrm e^{2\zeta G})
		=\frac1j\sum_{i=0}^{j-1}U_i(\zeta)U_{j-1-i}(\zeta).
		\]
		At $\zeta=1$, the terms of total degree at least three consist of
		$2j^{-1}\sum_{i=0}^{j-1}(R_3)_i$ and the bilinear terms with one
		factor $U_1$ and one factor $U_2+R_3$, or both factors $U_2+R_3$.
		By \eqref{eq:poisson-tail-norms} and the two functional norms,
		their sum has modulus at most
		\[
		2\alpha_j\sqrt{\mathrm e^E-1-E-E^2/2}
		+\beta_j\left(2\sqrt{E(\mathrm e^E-1-E)}+\mathrm e^E-1-E\right).
		\]
		The terms of degrees zero, one and two sum to
		$1+2(\mu_j-G(r))+2(\mu_j-G(r))^2-2Q_j$, by
		\eqref{eq:finite-quadratic-form} and the coefficient calculation
		in Lemma~\ref{lem:fnd-finite-exponential}. Cauchy--Schwarz gives
		\[
		|\mu_j-G(r)|=\left|\sum_{k=1}^{\infty}(w_{j,k}-r^k)g_k\right|
		\le\delta_j\sqrt E.
		\]
		For every $z\in\mathbb C$,
		$|\mathrm e^{2z}-1-2z-2z^2|\le(4/3)|z|^3 \mathrm e^{2|z|}$.
		Thus the replacement of the quadratic polynomial in $\mu_j-G(r)$
		by $\mathrm e^{2(\mu_j-G(r))}$ costs at most
		$(4/3)\delta_j^3E^{3/2}\mathrm e^{2\delta_j\sqrt E}$.
		Finally multiply by $\mathrm e^{2G(r)}$, whose modulus is at most one
		by \eqref{eq:overview-radial-identity} and $T_j\ge0$, and use
		$\Phi_j(\mathrm e^{2G})=a_j/j$. This proves \eqref{eq:poisson-coefficient-estimate}.
	\end{proof}
	
	The Poisson representation also gives a weighted mean-square estimate
	for the square-root coefficients. By \eqref{eq:poisson-covariance},
	$\|L(1)-1\|_{L^2}^2=\mathrm e^E-1$. Conditioning on $I$ and using
	\eqref{eq:poisson-conditional-series} at $\zeta=1$ gives
	\begin{equation}\label{eq:poisson-geometric-variance}
		\sum_{i=0}^{\infty}(1-r)r^i|c_i-\mathrm e^{G(r)}|^2
		\le \mathrm e^{2\operatorname{Re}G(r)}(\mathrm e^E-1)\le E.
	\end{equation}
	The last bound follows from $-2\operatorname{Re}G(r)=V(r)\ge E(r)$
	by \eqref{eq:overview-radial-identity}, and $1-\mathrm e^{-E}\le E$.
	
	\subsubsection{An explicit finite-energy update}
	
	If $E_f\le eD$ and $\Gamma_n\le gnD$, then
	\begin{equation}\label{eq:finite-initial-energy}
		\sigma_n\le D\left(\sqrt g+\sqrt{2e}+e\sqrt{D/(2n)}\right)^2.
	\end{equation}
	Indeed, by the definition of $\sigma_n$,
	$n\sigma_n\le\sum_{0\le i<j<n}|t_{j-i}-1|^2$.
	In the identity
	$t_{j-i}-1=(t_{j-i}-c_j\overline{c_i})+v_j+\bar v_i+v_j\bar v_i$,
	the squared norms of the three terms,
	summed over $0\le i<j<n$, are bounded by $\Gamma_n$, $2nE_f$,
	and $E_f^2/2$, respectively. Applying the triangle inequality
	and dividing by $\sqrt n$ proves \eqref{eq:finite-initial-energy}.
	
	For the functions in \eqref{eq:finite-remainder-functions}, an
	explicit upper bound follows from the elementary series estimate
	\begin{equation}\label{eq:finite-tail-geometric}
		\sum_{j=d}^{\infty}(a\mathrm eS/j)^{j/2}
		\le\frac{(a\mathrm eS/d)^{d/2}}{1-\sqrt{a\mathrm eS/(d+1)}},
		\qquad a\mathrm eS<d+1,
	\end{equation}
	where $a>0$, $S\ge0$, and $d\ge1$ is an integer.
	For $S>0$, the ratio of successive terms is
	$\sqrt{a\mathrm eS/(j+1)}(j/(j+1))^{j/2}$, which is at most
	$\sqrt{a\mathrm eS/(d+1)}$ for $j\ge d$.
	The case $S=0$ is immediate. Taking $(a,d)=(1,2)$ and $(2,3)$ in
	\eqref{eq:finite-tail-geometric} bounds $\mathcal R_2(S)$ and
	$\mathcal R_3(S)$, respectively, whenever the denominator is positive.
	
	Suppose that $\sigma_n\le S$, $T_n/D\ge t$, and $E_f\le eD$.
	If $S=0$, no further estimate is needed. Otherwise, set
	$l=S+\mathcal R_3(S)$ and $p_0=e\varepsilon_n/(1-\varepsilon_n)$,
	and assume that $l,p_0<1$. Put
	\begin{equation}\label{eq:finite-update-constants}
		a=\frac12\left(\frac{p_0}{\sqrt{1-p_0^2}}+\frac{l}{\sqrt{1-l^2}}\right),
		\qquad
		c=\frac32\left(\frac{\mathcal R_3(S)}S+\frac{l^2}{2S}\right)
		+\frac{4\mathcal R_2(S)^2}{S}.
	\end{equation}
	If $c<1$, then
	\begin{equation}\label{eq:finite-energy-update}
		\frac{\sigma_n}{\varepsilon_n}
		\le\frac{\tfrac32\max\{0,(1-\varepsilon_n)^{-1}-t\}
			+4e\,\mathrm e^S(1-\varepsilon_n)^{-1}a^2}{1-c}.
	\end{equation}
	To prove \eqref{eq:finite-energy-update}, combine
	\eqref{eq:finite-spectrum-real}, \eqref{eq:finite-energy-phase-source},
	and \eqref{eq:finite-imaginary-coordinate} to get
	\begin{align*}
		\sigma_n\le{}&\frac32\left[-\log(1-\varepsilon_n)-\frac{T_n}{n}
		+\mathcal R_3(\sigma_n)+\frac{(\sigma_n+\mathcal R_3(\sigma_n))^2}2\right]\\
		&+4e\varepsilon_n \mathrm e^{-2\operatorname{Re}\mu_n}\vartheta^2
		+4\mathcal R_2(\sigma_n)^2,
	\end{align*}
	where $(x+y)^2\le2x^2+2y^2$ was used to bound
	$(\operatorname{Im}p)^2$. The inequality
	$\arcsin x\le x/\sqrt{1-x^2}$ for $0\le x<1$ and
	\eqref{eq:finite-fitting-angle} give $\vartheta\le a$.
	By \eqref{eq:finite-exponential-growth} and
	$|a_n|/n=\mathrm e^{2\operatorname{Re}\mu_n}|F(1)|$,
	$\mathrm e^{-2\operatorname{Re}\mu_n}\le \mathrm e^S/(1-\varepsilon_n)$.
	Also $-\log(1-\varepsilon_n)-T_n/n\le
	\varepsilon_n((1-\varepsilon_n)^{-1}-t)$.
	The remaining terms are bounded by $c\sigma_n$, since
	$\mathcal R_3(s)/s$, $(s+\mathcal R_3(s))^2/s$, and
	$\mathcal R_2(s)^2/s$ are nondecreasing for $s>0$ by their series
	with nonnegative coefficients. Subtracting $c\sigma_n$ and dividing
	by $(1-c)\varepsilon_n$ proves \eqref{eq:finite-energy-update}.
	
	The iteration starts with \eqref{eq:finite-initial-energy} or the
	bound in Lemma~\ref{lem:fnd-correlation}, when its hypotheses hold.
	Each application of \eqref{eq:finite-energy-update} uses an already
	established upper bound $S$ and replaces it by the smaller of $S$
	and the new upper bound. The conditions $l,p_0,c<1$ in
	\eqref{eq:finite-update-constants} and the denominator condition
	in \eqref{eq:finite-tail-geometric} are checked before using the
	corresponding formulas.
	
	\subsection{Finite coefficient estimates}
	\label{sec:finite-coefficient-estimates}
	
	Retain $G$ from \eqref{eq:relative-logarithm} and the notation in
	\eqref{eq:prefix-logarithmic-quantities}. For a trigonometric
	polynomial, extend $\Phi_j$ by integration against the normalized
	Fej\'er kernel; explicitly,
	\[
	\Phi_j(P)=\frac1{2\pi j}\int_{-\pi}^{\pi}
	P(\mathrm e^{\mathrm i t})\left|\sum_{k=0}^{j-1}\mathrm e^{\mathrm i kt}\right|^2dt,\qquad j\ge1.
	\]
	For analytic polynomials this agrees with
	\eqref{eq:prefix-logarithmic-quantities}; in particular,
	$\Phi_1(P)=[z^0]P$ in the analytic case.
	
	\subsubsection{Stationary rotation and the discrete quadratic form}
	
	For $1\le i<n$, write $w_i=w_{n,i}=1-i/n$ and $D_i=iw_i$.
	The rotation chosen in the following lemma minimizes $\sigma_n$,
	rather than $E_f$; no identification of the coefficients at two
	different rotations is intended.
	
	\begin{lem}\label{lem:stationary-hahn}
		Let $n\ge2$. An input rotation can be chosen so that
		\begin{equation}\label{eq:stationary-energy-rotation}
			\sum_{i=1}^{n-1}D_i\operatorname{Im}g_i=0.
		\end{equation}
		For this rotation, put $F=\Phi_n(\mathrm e^{2(G-\mu_n)})$ and let $F_2$
		be its homogeneous term of degree two in the coefficients of $G$.
		If $\rho=\sigma_n-\operatorname{Re}F_2$, then
		\begin{equation}\label{eq:stationary-energy-bounds}
			\frac\rho2\le\sigma_n\le\frac32\rho,\quad
			|F_2|\le\min\{\sigma_n,\rho/2\},\quad
			|\operatorname{Im}F_2|\le\min\{\sigma_n/3,\rho/\sqrt8\}.
		\end{equation}
		More precisely, there are orthonormal coordinates $z_0,\ldots,z_{n-2}$,
		with $z_0$ real, such that, for $\lambda_r=(-1)^r/((r+1)(r+2))$,
		\begin{equation}\label{eq:stationary-diagonalization}
			\begin{aligned}
				\sigma_n&=\sum_{r=0}^{n-2}|z_r|^2,\qquad
				F_2=-2\sum_{r=0}^{n-2}\lambda_r z_r^2,\\
				\rho&=\sum_{r=0}^{n-2}\left((1+2\lambda_r)(\operatorname{Re}z_r)^2
				+(1-2\lambda_r)(\operatorname{Im}z_r)^2\right).
			\end{aligned}
		\end{equation}
	\end{lem}
	
	\begin{proof}
		Under the input rotation $f(z)\mapsto \mathrm e^{-i\theta}f(\mathrm e^{i\theta}z)$,
		$t_k$ is replaced by $\mathrm e^{ik\theta}t_k$. Thus the function
		\[
		\theta\longmapsto\sum_{k=1}^{n-1}\frac{w_k}{k}|\mathrm e^{ik\theta}t_k-1|^2
		\]
		is the energy $\sigma_n$ at the rotated function. It attains a
		minimum, and its derivative is
		$2\sum_{k=1}^{n-1}w_k\operatorname{Im}(\mathrm e^{ik\theta}t_k)$.
		The derivative vanishes at the minimum, giving
		\eqref{eq:stationary-energy-rotation} since $kg_k=t_k-1$.
		By Lemma~\ref{lem:fnd-finite-exponential}, $F_2=-2Q_n$.
		Relabel the coordinates in \eqref{eq:finite-simultaneous-diagonalization}
		by $r=d-2$. Then $z_0=p$ is real by
		\eqref{eq:stationary-energy-rotation} and
		\eqref{eq:finite-first-coordinate}. Formula
		\eqref{eq:stationary-diagonalization} follows.
		
		For $r\ge1$, $|\lambda_r|\le1/6$. The weights of $\rho$
		for $r\ge1$ lie between $2/3$ and $4/3$, whereas the weight
		of the real coordinate $z_0$ is $2$. This gives
		$\rho/2\le\sigma_n\le3\rho/2$.
		Since $2|\lambda_r|\le1$, we have $|F_2|\le\sigma_n$.
		For $r\ge1$, $2|\lambda_r|\le(1-2|\lambda_r|)/2$, and for $r=0$
		we have $2\lambda_0z_0^2=z_0^2$. The triangle inequality in
		\eqref{eq:stationary-diagonalization} therefore gives $|F_2|\le\rho/2$.
		Finally, $\operatorname{Im}F_2=-4\sum_{r=1}^{n-2}\lambda_r
		\operatorname{Re}z_r\operatorname{Im}z_r$. Applying
		$2|ab|\le a^2+b^2$ first directly and then with weights
		$1+2\lambda_r$, $1-2\lambda_r$, and using
		$4|\lambda_r|/\sqrt{1-4\lambda_r^2}\le1/\sqrt2$, gives
		$|\operatorname{Im}F_2|\le\sigma_n/3$ and
		$|\operatorname{Im}F_2|\le\rho/\sqrt8$, respectively.
		This proves \eqref{eq:stationary-energy-bounds}.
	\end{proof}
	
	\subsection{Mixed quadratic terms and higher-order remainders}
	
	The matrix in \eqref{eq:finite-bridge-matrix} also gives an estimate
	for a mixed term involving the indices $n$ and $2n-1$.
	
	\begin{lem}\label{lem:terminal-mixed-block}
		For $n\ge2$, let $K$ be the $(n-1)$-by-$(n-1)$ matrix with entries
		\[
		K_{ij}=\frac{\min(i,j)-ij/n}
		{\sqrt{(2n-1)i(1-i/n)j(2n-1-j)}},\qquad 1\le i,j<n,
		\]
		and let $v_i=\sqrt{6i(n-i)/(n(n^2-1))}$ for $1\le i<n$. Then
		\begin{equation}\label{eq:terminal-mixed-norm}
			\|K^{\mathsf T}x\|^2\le\frac{n^2}{(2n-1)^2}
			\left(\frac{\|x\|^2}{36}+\frac{2|v^{\mathsf T}x|^2}{9}\right),
			\qquad x\in\mathbb C^{n-1},
		\end{equation}
		where the norm is the usual Euclidean norm.
	\end{lem}
	
	\begin{proof}
		Let $T$ denote the real symmetric matrix in
		\eqref{eq:finite-bridge-matrix}. Then $K$ factors as
		\[
		K=T\operatorname{diag}\left(\sqrt{\frac{n(n-j)}{(2n-1)(2n-1-j)}}\right)_{j=1}^{n-1}.
		\]
		Each entry of the diagonal factor is at most $n/(2n-1)$.
		For Hermitian matrices, $A\ge B$ means that $A-B$ is positive semidefinite.
		The spectral calculation in Lemma~\ref{lem:fnd-finite-spectrum}
		gives $T^2\le I/36+(2/9)vv^{\mathsf T}$ because $Tv=v/2$
		and the other eigenvalues of $T$ are at most $1/6$ in modulus.
		Hence $\|K^{\mathsf T}x\|^2\le n^2\|Tx\|^2/(2n-1)^2$,
		and the stated matrix inequality gives \eqref{eq:terminal-mixed-norm}.
	\end{proof}
	
	\begin{lem}\label{lem:rank-two-test}
		Let $F$ be a real symmetric positive definite matrix, let $a,p$
		be real vectors, and let $g\in\mathbb R$. Put
		$A=a^{\mathsf T}F^{-1}a$, $B=a^{\mathsf T}F^{-1}p$, and
		$C=p^{\mathsf T}F^{-1}p$. If $gA+2B+AC-B^2<1$, then
		$gaa^{\mathsf T}+ap^{\mathsf T}+pa^{\mathsf T}\prec F$.
	\end{lem}
	
	\begin{proof}
		After congruence by $F^{-1/2}$, the matrix
		$gaa^{\mathsf T}+ap^{\mathsf T}+pa^{\mathsf T}$ has rank at most two.
		Its two possibly nonzero eigenvalues, with zeros appended if its
		rank is smaller, have sum $gA+2B$ and product $B^2-AC$.
		Indeed, on the span of $F^{-1/2}a$ and $F^{-1/2}p$, this follows
		by computing the trace and the determinant in an orthonormal basis;
		the determinant is minus the Gram determinant of the two vectors.
		The Cauchy--Schwarz inequality gives $B^2-AC\le0$, so at most one
		of the eigenvalues is positive. If the eigenvalues are
		$\lambda_1,\lambda_2$, the hypothesis is precisely
		$(1-\lambda_1)(1-\lambda_2)>0$. Since at least one of the factors
		is positive, both are positive. Thus the congruent matrix is
		strictly less than the identity in the positive definite order.
		Congruence by $F^{1/2}$ proves the assertion.
	\end{proof}
	
	\subsubsection{Exact tensor norms and exponential remainders}
	
	\begin{lem}\label{lem:tensor-gram}
		Let $b_1,\ldots,b_d$ be real polynomials and
		$K(z,w)=\sum_{i=1}^d b_i(z)b_i(w)$. For a real linear functional
		$\ell$ on real polynomials, extended complex linearly, define the
		symmetric $p$-linear form
		\[
		T(x^{(1)},\ldots,x^{(p)})=
		\ell\left(\prod_{r=1}^p\sum_{i=1}^d x_i^{(r)}b_i\right).
		\]
		Then
		\begin{equation}\label{eq:tensor-gram-identity}
			\|T\|_{\mathrm{HS}}^2=(\ell_z\otimes\ell_w)K(z,w)^p,
			\qquad |T(x,\ldots,x)|\le\|T\|_{\mathrm{HS}}\|x\|^p.
		\end{equation}
		The inequality in \eqref{eq:tensor-gram-identity} remains valid if
		$\|T\|_{\mathrm{HS}}$ is replaced by the operator norm of any matrix
		obtained by grouping the tensor indices into row and column indices.
	\end{lem}
	
	\begin{proof}
		The tensor coefficient with indices $i_1,\ldots,i_p$ is
		$\ell(b_{i_1}\cdots b_{i_p})$, which is real. Squaring and summing
		over all indices gives the first identity in
		\eqref{eq:tensor-gram-identity}. The inequality follows from
		Cauchy--Schwarz applied to the coefficient tensor and
		$x^{\otimes p}$, whose Euclidean norm is $\|x\|^p$.
		For any grouping of the indices, apply the matrix operator norm
		bound to the tensor powers of $x$ corresponding to the row and
		column indices; the product of their norms is $\|x\|^p$.
	\end{proof}
	
	For the stationary rotation, take $b_i(z)=(z^i-w_i)/\sqrt{D_i}$,
	$1\le i<n$. The kernel of Lemma~\ref{lem:tensor-gram} is then
	\begin{equation}\label{eq:finite-tensor-kernel}
		K(z,w)=\sum_{i=1}^{n-1}\left(\frac{(zw)^i}{D_i}
		-\frac{z^i+w^i}{i}+\frac{w_i}{i}\right).
	\end{equation}
	Taking $\ell=\Phi_j$ in \eqref{eq:tensor-gram-identity} gives the
	norms of the scalar tensors in the coefficient expansion. For the
	mean square of the first $j$ cumulative coefficients, the
	appropriate functional on the two-variable kernel instead sends
	$z^rw^s$ to $w_{j,\max(r,s)}$. Indeed, for monomials $z^r$ and
	$w^s$, the product of their cumulative coefficients up to index $i$
	is $\mathbf1_{i\ge\max(r,s)}$. Averaging over $0\le i<j$
	gives the stated weight.
	
	\begin{lem}\label{lem:centered-exponential}
		For every $a\in\mathbb C$,
		\begin{equation}\label{eq:centered-exp-bound}
			|\Phi_n(\mathrm e^{a(G-\mu_n)})|\le \mathrm e^{|a|^2\sigma_n/4}.
		\end{equation}
		More generally, let $U(z)=\sum_{j=0}^{\infty}u_jz^j$ be an entire
		function with values in a finite-dimensional Hilbert space, and
		suppose that $\|U(z)\|^2\le \mathrm e^{b\sigma|z|^2}$ and $\|u_0\|=1$,
		where $b,\sigma\ge0$. For every integer $p>b\sigma$,
		\begin{equation}\label{eq:hilbert-exponential-tail}
			\left\|\sum_{j=p}^{\infty}u_j\right\|
			\le\frac{\sqrt{e^p-1}\,(b\sigma/p)^{p/2}}{\sqrt{1-b\sigma/p}}.
		\end{equation}
	\end{lem}
	
	\begin{proof}
		Inequality \eqref{eq:centered-exp-bound} follows directly from
		\eqref{eq:finite-exponential-growth} with $j=n$ and $\zeta=a/2$.
		For \eqref{eq:hilbert-exponential-tail}, assume first that
		$b\sigma>0$ and put $R=\sqrt{p/(b\sigma)}>1$.
		Integrating the squared norm on $|z|=R$ and applying Parseval's
		identity gives
		$\sum_{j=1}^{\infty}\|u_j\|^2R^{2j}\le e^p-1$, since $\|u_0\|=1$.
		The Cauchy--Schwarz inequality now gives
		\[
		\left\|\sum_{j=p}^{\infty}u_j\right\|
		\le\left(\sum_{j=p}^{\infty}\|u_j\|^2R^{2j}\right)^{1/2}
		\left(\sum_{j=p}^{\infty}R^{-2j}\right)^{1/2}
		\le\frac{\sqrt{e^p-1}\,R^{-p}}{\sqrt{1-R^{-2}}}.
		\]
		Substituting the value of $R$ proves \eqref{eq:hilbert-exponential-tail}.
		If $b\sigma=0$, then $U$ is constant by Liouville's theorem,
		so the tail vanishes.
	\end{proof}
	
	\begin{lem}\label{lem:one-high-index}
		For $n\ge2$, write $G-\mu_n=L+H$ modulo $z^{2n-1}$, where
		\[
		L=\sum_{k=1}^{n-1}g_k(z^k-w_{n,k}),\qquad
		H=\sum_{k=n}^{2n-2}g_kz^k.
		\]
		Then $\mathrm e^{2(G-\mu_n)}=\mathrm e^{2L}(1+2H)$ modulo $z^{2n-1}$.
		If $|L|\le A$ on $\overline{\mathbb D}$, then
		\begin{equation}\label{eq:one-high-index-remainder}
			\begin{aligned}
				&\left|\Phi_{2n-1}\left(\mathrm e^{2(G-\mu_n)}-1-2(G-\mu_n)-2(G-\mu_n)^2\right)\right|\\
				&\qquad\le \mathrm e^{2A}\left(\frac43 A\,\Phi_{2n-1}(|L|^2)
				+4\sqrt{\sigma_{2n-1}}\left(\sum_{k=n}^{2n-2}
				\frac{w_{2n-1,k}}{k}\Phi_{2n-1-k}(|L|^2)^2\right)^{1/2}\right).
			\end{aligned}
		\end{equation}
	\end{lem}
	
	\begin{proof}
		Since $H$ has no terms of degree less than $n$, $H^2$ has no terms
		of degree less than $2n$. Hence, modulo $z^{2n-1}$,
		$\mathrm e^{2(G-\mu_n)}=\mathrm e^{2L}(1+2H)$. The remainder after the quadratic
		term is therefore
		\begin{equation}\label{eq:one-high-index-decomposition}
			\mathrm e^{2L}-1-2L-2L^2+2H(\mathrm e^{2L}-1-2L).
		\end{equation}
		On the unit circle, the two exponential remainders satisfy
		$|\mathrm e^{2L}-1-2L-2L^2|\le(4/3)\mathrm e^{2A}|L|^3$ and
		$|\mathrm e^{2L}-1-2L|\le2\mathrm e^{2A}|L|^2$.
		Since the Fej\'er kernel is nonnegative, the first part of
		\eqref{eq:one-high-index-decomposition} contributes at most
		$(4/3)Ae^{2A}\Phi_{2n-1}(|L|^2)$.
		For analytic functions $P$ and $0\le k<2n-1$, the definition of
		$\Phi_j$ gives the exact identity
		\[
		\Phi_{2n-1}(z^kP)=w_{2n-1,k}\Phi_{2n-1-k}(P).
		\]
		Apply this with $P=\mathrm e^{2L}-1-2L$, and then use the nonnegativity
		of the Fej\'er kernel. The second part of
		\eqref{eq:one-high-index-decomposition} contributes at most
		$4\mathrm e^{2A}\sum_{k=n}^{2n-2}|g_k|w_{2n-1,k}\Phi_{2n-1-k}(|L|^2)$.
		The Cauchy--Schwarz inequality with weights $kw_{2n-1,k}$ bounds
		this sum, without the factor $4\mathrm e^{2A}$, by
		\[
		\sqrt{\sigma_{2n-1}}\left(\sum_{k=n}^{2n-2}
		\frac{w_{2n-1,k}}{k}\Phi_{2n-1-k}(|L|^2)^2\right)^{1/2}.
		\]
		Combining the two contributions proves \eqref{eq:one-high-index-remainder}.
	\end{proof}
	
	\section{Continuation through finite fractional prefixes}
	\label{sec:general-fractional}
	
	For small values of $n$, we estimate the minimum of the logarithmic
	energy over all input rotations by gradually increasing the length of
	the coefficient prefix. The minimizing rotation need not be the same
	at different prefix lengths.
	
	For an integer $j\ge2$ and $0\le v\le1$, define $\nu=\nu(v)$ by
	$\nu^{-1}=(1-v)/j+v/(j+1)$. Thus $j\le\nu\le j+1$ and
	$\nu-j=jv/(j+1-v)$. Extend the definitions of $A_j$, $w_{j,k}$, and
	$L_j$ to the fractional index $\nu$ by
	\begin{equation}\label{eq:fractional-definitions}
		A_\nu=A_j+(\nu-j)|c_j|^2,\qquad
		w_{\nu,k}=(1-k/\nu)_+,\qquad
		L_\nu=\log\frac{\nu}{A_\nu}
		-\sum_{k=1}^j\frac{w_{\nu,k}}k(1-|t_k|^2).
	\end{equation}
	The input rotation $f(z)\mapsto e^{-i\theta}f(e^{i\theta}z)$
	leaves $A_\nu$ and $L_\nu$ unchanged and replaces $t_k$ by
	$e^{ik\theta}t_k$. Accordingly, put
	\begin{equation}\label{eq:fractional-minimum-energy}
		\sigma_\nu(\theta)=\sum_{k=1}^j\frac{w_{\nu,k}}k
		|e^{ik\theta}t_k-1|^2,\qquad
		\widehat\sigma_\nu=\min_{0\le\theta\le2\pi}\sigma_\nu(\theta).
	\end{equation}
	The minimum exists by continuity. Whenever an input rotation has been
	fixed, we write $\sigma_\nu$ for the energy in that direction and use
	$t_k$ and $g_k$ for the logarithmic coefficients of the rotated function.
	At an integer index, \eqref{eq:fractional-definitions} and
	\eqref{eq:fractional-minimum-energy} agree with the integer definitions
	in Section~\ref{sec:fnd-positive}.
	
	In the usual notation $\log(f(z)/z)=2\sum_{k\ge1}\gamma_k z^k$,
	we have $t_k=k\gamma_k$. Milin's logarithmic coefficient estimate
	therefore takes the following form.
	
	\begin{lem}[{\cite[p.~898, Milin lemma]{Dur77}}]
		\label{lem:general-milin-constant}
		For $f\in\mathcal S$ and every integer $j\ge1$,
		\begin{equation}\label{eq:fractional-milin-bound}
			\sum_{k=1}^j\frac{|t_k|^2}{k}<H_j+0.312.
		\end{equation}
	\end{lem}
	
	The next lemma extends the increment identity
	\eqref{eq:overview-increment} to fractional indices.
	
	\begin{lem}\label{lem:general-fractional-identity}
		Suppose that $j+1\le n$. With the notation of
		Lemma~\ref{lem:fnd-lm-increments}, one has
		\begin{equation}\label{eq:fractional-increment}
			L_\nu=L_j+\frac{vR_j}{j(j+1)}
			+v(q_j-1)-\log(1+v(q_j-1))
		\end{equation}
		and
		\begin{equation}\label{eq:fractional-monotonicity}
			0\le L_j\le L_\nu\le L_{j+1}\le L_n.
		\end{equation}
		For a fixed input rotation, set
		$\mu_\nu=\sum_{k=1}^j w_{\nu,k}g_k$ and
		\begin{equation}\label{eq:fractional-centered-norm}
			H=\frac1\nu\left(
			\sum_{i=0}^{j-1}\left|[z^i]\frac{e^{G(z)-\mu_\nu}}{1-z}\right|^2
			+(\nu-j)\left|[z^j]\frac{e^{G(z)-\mu_\nu}}{1-z}\right|^2\right).
		\end{equation}
		Then
		\begin{equation}\label{eq:fractional-energy-identity}
			H=e^{\sigma_\nu-L_\nu}.
		\end{equation}
		At a minimizing rotation in \eqref{eq:fractional-minimum-energy},
		\begin{equation}\label{eq:fractional-stationarity}
			\sum_{k=1}^jkw_{\nu,k}\operatorname{Im}g_k=0.
		\end{equation}
	\end{lem}
	
	\begin{proof}
		The definition of $\nu$ gives
		$w_{\nu,k}=(1-v)w_{j,k}+vw_{j+1,k}$ for $1\le k\le j$.
		Since $A_{j+1}=A_j+|c_j|^2$, we have
		\begin{align*}
			\sum_{k=1}^j\frac{w_{\nu,k}}k(1-|t_k|^2)
			&=(1-v)\frac{T_j}{j}+v\frac{T_{j+1}}{j+1},\\
			\frac{A_\nu}{\nu}
			&=(1-v)\frac{A_j}{j}+v\frac{A_{j+1}}{j+1}
			=\frac{A_j}{j}(1+v(q_j-1)).
		\end{align*}
		By the definitions of $L_j$ and $q_j$, the increment formula
		\eqref{eq:overview-increment} is equivalent to
		$T_j/j-T_{j+1}/(j+1)=q_j-1+R_j/[j(j+1)]$.
		Substitution into \eqref{eq:fractional-definitions} proves
		\eqref{eq:fractional-increment}. Moreover,
		\[
		\frac{dL_\nu}{dv}=\frac{R_j}{j(j+1)}
		+\frac{v(q_j-1)^2}{1+v(q_j-1)}\ge0,
		\]
		since $R_j\ge0$ and $q_j>0$. At $v=0$ and $v=1$, the values of
		$L_\nu$ are $L_j$ and $L_{j+1}$, respectively. The monotonicity of
		$L_j$ in Lemma~\ref{lem:fnd-lm-increments} now gives
		\eqref{eq:fractional-monotonicity}. In particular, the proof of
		\eqref{eq:fractional-monotonicity} applies to any formal series $C$
		with constant coefficient one.
		
		By \eqref{eq:relative-logarithm}, $e^{G(z)}/(1-z)=C(z)$, so
		\eqref{eq:fractional-centered-norm} gives $H=e^{-2\operatorname{Re}\mu_\nu}A_\nu/\nu$.
		The identity $1-|t_k|^2+k^2|g_k|^2=-2k\operatorname{Re}g_k$ implies
		\[
		-2\operatorname{Re}\mu_\nu=\sigma_\nu+
		\sum_{k=1}^j\frac{w_{\nu,k}}k(1-|t_k|^2).
		\]
		Together with \eqref{eq:fractional-definitions}, this gives
		$\log H=\sigma_\nu-L_\nu$, proving
		\eqref{eq:fractional-energy-identity}.
		Finally, the derivative of $\sigma_\nu(\theta)$ in
		\eqref{eq:fractional-minimum-energy} is
		$2\sum_{k=1}^jw_{\nu,k}\operatorname{Im}(e^{ik\theta}t_k)$.
		At a minimum it vanishes. Since $t_k=1+kg_k$ in the minimizing
		direction, we obtain \eqref{eq:fractional-stationarity}.
	\end{proof}
	
	\begin{lem}[A uniform bound for the exponential remainder]
		\label{lem:general-fractional-gaussian}
		Let $g_1,\ldots,g_j\in\mathbb C$, set $G_j(z)=\sum_{k=1}^jg_kz^k$,
		and put $\mu_\nu=\sum_{k=1}^jw_{\nu,k}g_k$ and
		$\sigma_\nu=\sum_{k=1}^jkw_{\nu,k}|g_k|^2$. For $0\le i\le j$, define
		\[
		u_i(\zeta)=e^{-\zeta\mu_\nu}[z^i]\frac{e^{\zeta G_j(z)}}{1-z},
		\qquad \|\mathbf u\|_\nu^2=\frac1\nu\left(\sum_{i=0}^{j-1}|u_i|^2
		+(\nu-j)|u_j|^2\right),
		\]
		where $\mathbf u=(u_i)_{i=0}^j$ and the last coordinate is omitted
		when $\nu=j$.
		Then $\|\mathbf u(\zeta)\|_\nu^2\le e^{\sigma_\nu|\zeta|^2}$.
		The entire function $\mathcal H(\zeta)=\langle \mathbf u(\zeta),\mathbf u(\bar\zeta)\rangle_\nu$
		satisfies
		\begin{equation}\label{eq:fractional-entire-bound}
			\mathcal H(1)=H,\qquad \mathcal H(0)=1,\qquad \mathcal H'(0)=0,
			\qquad |\mathcal H(\zeta)|\le e^{\sigma_\nu|\zeta|^2},
		\end{equation}
		where $H$ is defined by \eqref{eq:fractional-centered-norm} with $G_j$
		in place of $G$. If $\mathcal H(\zeta)=\sum_{k=0}^\infty h_k\zeta^k$,
		then for $s>\sigma_\nu>0$ and every integer $m\ge1$,
		\begin{equation}\label{eq:fractional-tail-bound}
			\sum_{k=m}^\infty|h_k|
			\le\frac{e^s(\sigma_\nu/s)^{m/2}}{\sqrt{1-\sigma_\nu/s}}
			\le\frac{e^s(\sigma_\nu/s)^{m/2}}{1-\sqrt{\sigma_\nu/s}}.
		\end{equation}
		If $\sigma_\nu=0$, then $\mathcal H\equiv1$.
	\end{lem}
	
	\begin{proof}
		The normalized formal series $e^{\zeta G_j(z)}/(1-z)$ has logarithmic
		coefficients $1+\zeta k g_k$ for $1\le k\le j$. Applying
		$L_\nu\ge0$ from \eqref{eq:fractional-monotonicity} to this series gives
		\[
		\frac1\nu\left(\sum_{i=0}^{j-1}\left|[z^i]\frac{e^{\zeta G_j(z)}}{1-z}\right|^2
		+(\nu-j)\left|[z^j]\frac{e^{\zeta G_j(z)}}{1-z}\right|^2\right)
		\le \exp(2\operatorname{Re}(\zeta\mu_\nu)+|\zeta|^2\sigma_\nu).
		\]
		Multiplication by $|e^{-\zeta\mu_\nu}|^2$ proves the norm bound.
		The inner product is conjugate-linear in its second argument, so
		$\mathcal H$ is entire. The Cauchy--Schwarz inequality gives the
		last bound in \eqref{eq:fractional-entire-bound}.
		Clearly, $\mathcal H(1)=\|\mathbf u(1)\|_\nu^2=H$ and $u_i(0)=1$.
		Since $u_i'(0)=\sum_{k=1}^i g_k-\mu_\nu$, we have
		\[
		\frac1\nu\left(\sum_{i=0}^{j-1}u_i'(0)+(\nu-j)u_j'(0)\right)
		=\sum_{k=1}^j\frac{\nu-k}{\nu}g_k-\mu_\nu=0.
		\]
		Consequently, $\mathcal H(0)=1$ and $\mathcal H'(0)=0$.
		
		For $s>\sigma_\nu>0$, apply Parseval's identity on the circle
		$|\zeta|=\sqrt{s/\sigma_\nu}$. By \eqref{eq:fractional-entire-bound},
		$\sum_{k=0}^\infty |h_k|^2(s/\sigma_\nu)^k\le e^{2s}$.
		The Cauchy--Schwarz inequality and the geometric series give
		\[
		\sum_{k=m}^\infty|h_k|
		\le e^s\left(\sum_{k=m}^\infty(\sigma_\nu/s)^k\right)^{1/2}
		=\frac{e^s(\sigma_\nu/s)^{m/2}}{\sqrt{1-\sigma_\nu/s}}.
		\]
		The second inequality in \eqref{eq:fractional-tail-bound} follows from
		$\sqrt{1-x^2}\ge1-x$ for $0\le x<1$.
		If $\sigma_\nu=0$, then $\mathcal H$ is a bounded entire function with
		$\mathcal H(0)=1$, so $\mathcal H\equiv1$.
	\end{proof}
	
	For the basic continuation, we expand $H=\mathcal H(1)$ through
	degree six. Taking $m=7$ and $s=7/2$ in
	\eqref{eq:fractional-tail-bound} gives the uniform bound
	\begin{equation}\label{eq:fractional-basic-tail}
		\frac1{\sigma_\nu}\sum_{k=7}^\infty|h_k|
		\le\frac{e^{7/2}(2/7)^{7/2}\sigma_\nu^{5/2}}{\sqrt{1-2\sigma_\nu/7}},
		\qquad 0<\sigma_\nu\le\frac{63}{200}.
	\end{equation}
	The other continuation estimates retain the terms through degree
	$25$; \eqref{eq:fractional-tail-bound} also applies to the corresponding
	remainders.
	
	\subsection{Initial prefixes}
	
	Since $t_1=a_2/2$, we may choose an input rotation so that
	$t_1=a\in[0,1]$ by \eqref{eq:bieberbach}. Replacing $f(z)$ by
	$\overline{f(\bar z)}$, if necessary, we may also assume that
	$\operatorname{Im}t_2\ge0$. Both operations preserve $L_j$ and
	$\widehat\sigma_j$. In this subsection we use $a=t_1$ and retain
	$t_2,t_3,t_4$ for the other logarithmic coefficients. Comparing the
	coefficients in $C(z)=\exp(\sum_{k=1}^\infty t_kz^k/k)$ gives
	\begin{equation}\label{eq:initial-square-root-coefficients}
		c_1=a,\qquad c_2=\frac{a^2+t_2}{2},\qquad
		c_3=\frac{a^3}{6}+\frac{at_2}{2}+\frac{t_3}{3}.
	\end{equation}
	Thus $A_3-1=a^2+|c_2|^2$ and $A_4=1+a^2+|c_2|^2+|c_3|^2$.
	
	\begin{lem}\label{lem:general-short-start}
		Suppose that $t_1=a\in[0,1]$. Then
		\begin{equation}\label{eq:initial-length-three}
			L_3\ge L_2+\frac{a^2|t_2-1|^2}{6(1+a^2)},\qquad
			L_2=-\log\frac{1+a^2}{2}-\frac{1-a^2}{2}.
		\end{equation}
		If $A_3>1$, then
		\begin{equation}\label{eq:initial-length-four}
			L_4\ge L_3+\frac{|a^2-t_2\overline{c_2}|^2}{12(A_3-1)}
			+\frac{A_3-1}{12A_3}
			\left|t_3-\frac{a(c_2+t_2)}{A_3-1}\right|^2.
		\end{equation}
		Moreover,
		\begin{equation}\label{eq:initial-area-milin}
			|2a^2-t_2|^2+\frac89|t_3-3at_2+2a^3|^2\le1,
			\qquad 4a^2+|t_2|^2\le5.
		\end{equation}
	\end{lem}
	
	\begin{proof}
		For $j=2$, the definition of $R_j$ gives
		$R_2=a^2|t_2-1|^2/(1+a^2)$. The inequality
		$L_3-L_2\ge R_2/6$ in \eqref{eq:overview-increment} and the definition
		of $L_2$ prove \eqref{eq:initial-length-three}.
		
		For $j=3$, $R_3$ is the squared distance of $(a,t_2,t_3)$ from the
		complex line spanned by $(\overline{c_2},a,1)$. First project
		$(a,t_2)$ onto $(\overline{c_2},a)$, and then minimize over the common
		scalar multiple of the three coordinates. Since $A_3>1$, we obtain
		\[
		R_3=\frac{|a^2-t_2\overline{c_2}|^2}{A_3-1}
		+\frac{A_3-1}{A_3}\left|t_3-\frac{a(c_2+t_2)}{A_3-1}\right|^2.
		\]
		The inequality $L_4-L_3\ge R_3/12$ from
		\eqref{eq:overview-increment} gives \eqref{eq:initial-length-four}.
		
		Since $B_0(\zeta)=\zeta C(1/\zeta)^{-2}$, its Laurent expansion begins with
		\[
		B_0(\zeta)=\zeta-2a+(2a^2-t_2)\zeta^{-1}
		-\frac23(t_3-3at_2+2a^3)\zeta^{-2}+O(\zeta^{-3}).
		\]
		Gronwall's area theorem~\cite{Gro14} gives the first inequality in
		\eqref{eq:initial-area-milin}; the second follows from $T_3\ge0$.
	\end{proof}
	
	For $n=9,10$, the initial energy estimates also use the logarithmic
	coefficient $t_4$. We obtain the required bounds by restricting the
	projection defining $R_j$ to selected coordinates.
	
	\begin{lem}\label{lem:general-projected-start}
		If $n\ge6$, then
		\begin{align}
			L_n\ge{}&L_4+\frac{|a^2-t_3\overline{c_3}|^2
				+|a\overline{c_2}-t_2\overline{c_3}|^2
				+|at_2-t_3\overline{c_2}|^2}{20(A_4-1)}\notag\\
			&+\frac{|t_2\overline{c_2}-t_3\overline{c_3}|^2}
			{30(|c_2|^2+|c_3|^2)},
			\label{eq:initial-projected-gap}
		\end{align}
		where
		\begin{equation}\label{eq:initial-L4}
			L_4=\log\frac4{A_4}-\frac{13}{12}
			+\frac34a^2+\frac14|t_2|^2+\frac1{12}|t_3|^2.
		\end{equation}
		A quotient with zero denominator in \eqref{eq:initial-projected-gap}
		is interpreted as zero.
		If $A_4>1$, the right-hand side of \eqref{eq:initial-projected-gap}
		can be increased by
		\begin{equation}\label{eq:initial-fourth-disc}
			\frac{A_4-1}{20A_4}
			\left|t_4-\frac{ac_3+t_2c_2+at_3}{A_4-1}\right|^2.
		\end{equation}
		Furthermore,
		\begin{align}
			\left|t_4-\left(\frac83at_3+t_2^2-4a^2t_2+\frac43a^4\right)\right|^2
			&\le\frac43\left(1-|2a^2-t_2|^2
			-\frac89|t_3-3at_2+2a^3|^2\right),
			\label{eq:initial-fourth-area}\\
			|t_4|^2&\le4\left(\frac{77}{12}-4a^2
			-\frac32|t_2|^2-\frac23|t_3|^2\right).
			\label{eq:initial-fourth-milin}
		\end{align}
	\end{lem}
	
	\begin{proof}
		Formula \eqref{eq:initial-L4} follows directly from the definition of
		$L_4$. For a subset $I$ of $\{1,\ldots,j\}$, the squared distance of
		$(t_k)_{k\in I}$ from the line spanned by $(\overline{c_{j-k}})_{k\in I}$
		is at most $R_j$. By the identity for the squared norm of a two-vector
		exterior product, this gives
		\begin{equation}\label{eq:restricted-projection}
			R_j\ge
			\frac{\displaystyle\sum_{\substack{k,l\in I\\k<l}}
				|t_k\overline{c_{j-l}}-t_l\overline{c_{j-k}}|^2}
			{\displaystyle\sum_{k\in I}|c_{j-k}|^2}
		\end{equation}
		whenever the denominator is positive. If the denominator is zero,
		we retain the bound $R_j\ge0$.
		Taking $(j,I)=(4,\{1,2,3\})$ and $(5,\{2,3\})$ in
		\eqref{eq:restricted-projection}, and using
		$L_n\ge L_6\ge L_4+R_4/20+R_5/30$ from
		\eqref{eq:overview-increment}, proves \eqref{eq:initial-projected-gap}.
		
		To retain the dependence on $t_4$, complete the square in the fourth
		coordinate of the projection of $(a,t_2,t_3,t_4)$ onto
		$(\overline{c_3},\overline{c_2},a,1)$. For $A_4>1$, we obtain
		\[
		R_4=\frac{|a^2-t_3\overline{c_3}|^2
			+|a\overline{c_2}-t_2\overline{c_3}|^2
			+|at_2-t_3\overline{c_2}|^2}{A_4-1}
		+\frac{A_4-1}{A_4}\left|t_4-\frac{ac_3+t_2c_2+at_3}{A_4-1}\right|^2.
		\]
		Substituting the identity for $R_4$ into $L_n\ge L_4+R_4/20+R_5/30$
		adds precisely the term in \eqref{eq:initial-fourth-disc} to the
		right-hand side of \eqref{eq:initial-projected-gap}.
		
		Expanding $B_0(\zeta)=\zeta C(1/\zeta)^{-2}$ one degree further than
		in the proof of Lemma~\ref{lem:general-short-start}, we find that its
		coefficient of $\zeta^{-3}$ is
		$-t_4/2+4at_3/3+t_2^2/2-2a^2t_2+2a^4/3$.
		The area theorem, applied to the first three negative Laurent
		coefficients of $B_0$, gives \eqref{eq:initial-fourth-area}.
		The Milin inequality $T_5\ge0$ gives \eqref{eq:initial-fourth-milin}.
	\end{proof}
	
	We now explain how the inequalities in Lemmas~\ref{lem:general-short-start}
	and~\ref{lem:general-projected-start} give initial energy bounds.
	Suppose first that $a>0$ and $L_3\le\ell$. By
	\eqref{eq:fractional-minimum-energy} at $\nu=3$,
	$\widehat\sigma_3\le2(1-a)^2/3+|t_2-1|^2/6$.
	Using \eqref{eq:initial-length-three}, we obtain
	\begin{equation}\label{eq:initial-three-energy}
		\widehat\sigma_3\le\frac23(1-a)^2+(1+a^{-2})(\ell-L_2).
	\end{equation}
	Divide $[0,1]$ into $1000$ intervals of equal length.
	On an interval $[a_0,a_1]$, the formula for $L_2$ in
	\eqref{eq:initial-length-three} gives the lower bound
	$L_2\ge\sum_{h=2}^{11}[(1-a_1^2)/2]^h/h$.
	If the lower bound exceeds $\ell$, the interval contains no admissible
	coefficient. On every remaining interval with $a_0>0$, an upper bound
	in \eqref{eq:initial-three-energy} is obtained by replacing $a$ by
	$a_0$ in $(1-a)^2$ and $1+a^{-2}$ and using the stated lower bound for
	$L_2$. In the initial calculations used in the proof, every interval
	with $a_0=0$ is excluded by the lower bound for $L_2$.
	All comparisons involve rational numbers.
	
	For length four, \eqref{eq:initial-length-four} and the first inequality
	in \eqref{eq:initial-area-milin} give two closed discs for $t_3$.
	For length five, the strengthened bound \eqref{eq:initial-projected-gap}
	with \eqref{eq:initial-fourth-disc}, together with
	\eqref{eq:initial-fourth-area} and \eqref{eq:initial-fourth-milin},
	gives three closed discs for $t_4$. For each chosen $z\in\mathbb T$,
	we bound, respectively,
	\begin{align}
		&\frac34|a-z|^2+\frac14|t_2-z^2|^2+\frac1{12}|t_3-z^3|^2,
		\label{eq:initial-four-energy}\\
		&\frac45|a-z|^2+\frac3{10}|t_2-z^2|^2+\frac2{15}|t_3-z^3|^2
		+\frac1{20}|t_4-z^4|^2.
		\label{eq:initial-five-energy}
	\end{align}
	For fixed coefficients, the minima of \eqref{eq:initial-four-energy}
	and \eqref{eq:initial-five-energy} over $z\in\mathbb T$ are
	$\widehat\sigma_4$ and $\widehat\sigma_5$, respectively, by
	\eqref{eq:fractional-minimum-energy}. Taking the minimum of valid
	upper bounds at finitely many chosen points therefore gives an upper
	bound for the corresponding minimum energy.
	
	The admissible five real coordinates are contained in the closed box
	\begin{equation}\label{eq:initial-coefficient-box}
		\begin{gathered}
			0\le a\le1,\quad -1\le\operatorname{Re}t_2\le3,\quad
			0\le\operatorname{Im}t_2\le1,\\
			-4\le\operatorname{Re}t_3\le4,\quad
			-\frac32\le\operatorname{Im}t_3\le4.
		\end{gathered}
	\end{equation}
	Indeed, \eqref{eq:initial-area-milin} gives $|2a^2-t_2|\le1$ and
	$|t_3-3at_2+2a^3|\le3/\sqrt8$. Since $a\ge0$ and
	$\operatorname{Im}t_2\ge0$, the latter inequality gives
	$\operatorname{Im}t_3\ge-3/\sqrt8>-3/2$. Also, $T_4\ge0$ implies
	$|t_3|^2\le13$. Subdivision of \eqref{eq:initial-coefficient-box}
	therefore covers all admissible coefficient vectors.
	
	\subsection{Passing between the nodes}
	
	The next lemma compares the minimum energies at two fractional indices
	without requiring a common minimizing rotation.
	
	\begin{lem}\label{lem:general-node-transition}
		Suppose that $\widehat\sigma_j\le s_0$ and $0<v_1\le v_2\le1$.
		Then
		\begin{align}
			\widehat\sigma_{\nu(v_1)}
			&\le s_0\left(1+\frac{v_1(j-1)}{j+1}\right)
			+\frac{v_1(1+\sqrt{j(H_j+0.312)})^2}{j(j+1)},
			\label{eq:initial-node-transition}\\
			\widehat\sigma_{\nu(v_2)}&\le\frac{v_2}{v_1}
			\widehat\sigma_{\nu(v_1)}.
			\label{eq:successive-node-transition}
		\end{align}
	\end{lem}
	
	\begin{proof}
		For $1\le k<j$,
		\[
		\frac{w_{\nu(v_1),k}}{w_{j,k}}=1+\frac{v_1k}{(j+1)(j-k)}
		\le1+\frac{v_1(j-1)}{j+1}.
		\]
		The contribution of $k=j$ to the energy in
		\eqref{eq:fractional-minimum-energy} is
		$v_1|e^{ij\theta}t_j-1|^2/[j(j+1)]$.
		Choose a rotation minimizing $\sigma_j$ and use
		$|t_j|\le\sqrt{j(H_j+0.312)}$, which follows from
		\eqref{eq:fractional-milin-bound}. Minimizing at $\nu(v_1)$ proves
		\eqref{eq:initial-node-transition}.
		
		For $1\le k\le j$, $w_{\nu(v),k}$ is affine in $v$ and has a
		nonnegative value at $v=0$. Hence
		$w_{\nu(v_2),k}\le(v_2/v_1)w_{\nu(v_1),k}$.
		Evaluate $\sigma_{\nu(v_2)}$ at a rotation minimizing
		$\sigma_{\nu(v_1)}$ and then minimize at $\nu(v_2)$.
		This proves \eqref{eq:successive-node-transition}.
	\end{proof}
	
	\begin{lem}\label{lem:general-node-barrier}
		Suppose that $j+1\le n$, $L_n\le\ell$, and
		$\widehat\sigma_j\le s_0$. Let $0<v_1<\cdots<v_r=1$ and $0<a<b$.
		Assume that the right-hand side of \eqref{eq:initial-node-transition}
		is strictly less than $b$ and that $(v_{h+1}/v_h)a<b$ for
		$1\le h<r$. At every node $\nu(v_h)$, suppose that each minimizing
		rotation with $a\le\sigma_\nu\le b$ satisfies
		\begin{equation}\label{eq:node-energy-exclusion}
			\sigma_\nu-\log H>\ell.
		\end{equation}
		Then $\widehat\sigma_{j+1}<a$.
	\end{lem}
	
	\begin{proof}
		By \eqref{eq:initial-node-transition},
		$\widehat\sigma_{\nu(v_1)}<b$. If $\widehat\sigma_{\nu(v_1)}\ge a$,
		then \eqref{eq:fractional-energy-identity} and
		\eqref{eq:node-energy-exclusion} give $L_{\nu(v_1)}>\ell$, contradicting
		$L_{\nu(v_1)}\le L_n\le\ell$ from \eqref{eq:fractional-monotonicity}.
		Thus $\widehat\sigma_{\nu(v_1)}<a$.
		Suppose inductively that $\widehat\sigma_{\nu(v_h)}<a$ for some $h<r$.
		By \eqref{eq:successive-node-transition},
		$\widehat\sigma_{\nu(v_{h+1})}<(v_{h+1}/v_h)a<b$.
		Applying \eqref{eq:node-energy-exclusion} at $\nu(v_{h+1})$ again gives
		$\widehat\sigma_{\nu(v_{h+1})}<a$. Induction yields
		$\widehat\sigma_{j+1}=\widehat\sigma_{\nu(v_r)}<a$.
	\end{proof}
	
	Lemma~\ref{lem:general-node-barrier} requires the exclusion
	\eqref{eq:node-energy-exclusion} only at finitely many nodes.
	The weight comparison \eqref{eq:successive-node-transition} supplies the
	bound needed at the next node, even if the minimizing rotation changes.
	
	\subsection{Exclusion of energy intervals}
	
	We reduce \eqref{eq:node-energy-exclusion} to scalar inequalities valid
	on closed intervals of energies. In the following two lemmas, write
	$\sigma=\sigma_\nu$ for a fixed fractional index.
	
	\begin{lem}\label{lem:general-cell-exclusion}
		Suppose that $H>0$ and $H\le1+q\sigma$ for $s\le\sigma\le t$, where
		$0<s\le t$ and $0\le q<1$. Then
		\begin{equation}\label{eq:cell-gap-lower}
			\sigma-\log H\ge s-\log(1+qs).
		\end{equation}
		Suppose instead that $[0,t]$ is covered by finitely many intervals
		$[s_h,t_h]$, with $H\le1+q_h\sigma$ on each interval and $q_h\ge0$.
		Set
		\begin{equation}\label{eq:cell-logarithmic-quotient}
			r=\max_h q_h\left(1-\frac{q_hs_h}{2}+\frac{(q_hs_h)^2}{3}\right).
		\end{equation}
		If $r<1$, then
		\begin{equation}\label{eq:cell-energy-upper}
			\sigma\le\frac{\sigma-\log H}{1-r}\qquad(0\le\sigma\le t).
		\end{equation}
	\end{lem}
	
	\begin{proof}
		The function $x\mapsto x-\log(1+qx)$ is increasing for $x\ge0$ and
		$0\le q<1$. Therefore $\sigma-\log H\ge\sigma-\log(1+q\sigma)$
		implies \eqref{eq:cell-gap-lower}.
		For the second assertion, $\log(1+qx)/x$ is nonincreasing for $x>0$
		and $q\ge0$. Since $\log(1+y)\le y-y^2/2+y^3/3$ for $y\ge0$, we have
		\[
		\frac{\log H}{\sigma}\le\frac{\log(1+q_h\sigma)}{\sigma}
		\le q_h\left(1-\frac{q_hs_h}{2}+\frac{(q_hs_h)^2}{3}\right)
		\le r
		\]
		on each interval with $\sigma>0$; when $s_h=0$, the middle bound
		follows by taking the limit at zero. Rearrangement gives
		\eqref{eq:cell-energy-upper}. At $\sigma=0$, the assumed bound gives
		$H\le1$, so \eqref{eq:cell-energy-upper} also holds.
	\end{proof}
	
	For the continuations at $n=9,10$, we also use the Milin sum $T_n$.
	The following lemma retains the dependence on that sum in the scalar
	exclusion test.
	
	\begin{lem}\label{lem:general-tilted-cell}
		Suppose that $H=e^{\sigma-L_\nu}$,
		$0\le u\le b$, $0\le\ell\le b$, and $L_\nu\le\min\{\ell,b-u\}$.
		Let $0<s\le t$ and $d>0$, and suppose that
		$H\le1+\sigma(q+du)$ for $s\le\sigma\le t$, where $q\in\mathbb R$.
		Define
		\begin{equation}\label{eq:tilted-minimizer}
			u_*=\max\{b-\ell,\min\{b,\log(sd)+b-s\}\}.
		\end{equation}
		If $1+s(q+du_*)\le0$, or if $1+s(q+du_*)>0$ and
		\begin{equation}\label{eq:tilted-exclusion}
			s-\log(1+s(q+du_*))+u_*-b>0,
		\end{equation}
		then no $\sigma\in[s,t]$ satisfies the hypotheses.
	\end{lem}
	
	\begin{proof}
		For any $a\ge0$, the function $x\mapsto(e^{x-a}-1)/x$ is increasing
		on $(0,\infty)$. Indeed, its derivative has the sign of
		$1+(x-1)e^{x-a}$, which is nonnegative: for $0<x<1$ this follows
		from $1+(x-1)e^{x-a}\ge1+(x-1)e^x\ge0$, and for $x\ge1$ it is
		immediate.
		Since $H=e^{\sigma-L_\nu}$ and $L_\nu\le\min\{\ell,b-u\}$, the bound
		$H\le1+\sigma(q+du)$ implies
		\[
		q+du\ge\frac{e^{\sigma-\min\{\ell,b-u\}}-1}{\sigma}
		\ge\frac{e^{s-\min\{\ell,b-u\}}-1}{s}.
		\]
		Consequently, a necessary condition is
		\begin{equation}\label{eq:tilted-necessary}
			e^{s-\min\{\ell,b-u\}}-1-s(q+du)\le0.
		\end{equation}
		The left-hand side of \eqref{eq:tilted-necessary} is decreasing in $u$
		on $[0,b-\ell]$. On $[b-\ell,b]$, its derivative is
		$e^{s-b+u}-sd$ and its second derivative is positive. Its minimum over
		$[0,b]$ is therefore attained at the point $u_*$ in
		\eqref{eq:tilted-minimizer}. Since $u_*\ge b-\ell$, the minimum is
		$e^{s-b+u_*}-1-s(q+du_*)$. If $1+s(q+du_*)\le0$, this minimum is
		positive. Otherwise, positivity is equivalent to
		\eqref{eq:tilted-exclusion}. In either case
		\eqref{eq:tilted-necessary} is impossible.
	\end{proof}
	
	The minimizer in \eqref{eq:tilted-minimizer} is taken before applying
	the logarithm in \eqref{eq:tilted-exclusion}. In the application, we
	set $u=T_n/n$. A same-parity bound $T_k/k\le M_kT_n/n$ and a verified
	upper bound $q$ for $(H-1)/\sigma-\gamma T_k/k$, with $\gamma\ge0$,
	give $H\le1+\sigma(q+du)$ with $d=\gamma M_k$. When $d>0$,
	Lemma~\ref{lem:general-tilted-cell} applies; when $d=0$ the additional
	Milin term is absent.
	
	The following bounds for $L_n$ and $L_n+T_n/n$ follow from the
	counterexample hypothesis alone.
	
	\begin{lem}\label{lem:general-global-gap}
		Suppose that $f\in\mathcal S$, $n\ge9$, and
		$|a_n^2-a_{2n-1}|\ge(n-1)^2$. Then
		\begin{equation}\label{eq:global-logarithmic-gap}
			L_n\le-2\log(1-1/n),\qquad
			L_n+\frac{T_n}{n}\le-\frac12\log(1-4/n+2/n^2).
		\end{equation}
	\end{lem}
	
	\begin{proof}
		By the definition of $L_j$ and $T_j\ge0$,
		$|a_j|\le A_j=j e^{-L_j-T_j/j}\le j e^{-L_j}$.
		Since $L_{2n-1}\ge L_n$ by Lemma~\ref{lem:fnd-lm-increments},
		the counterexample hypothesis yields
		\[
		(n-1)^2\le |a_n|^2+|a_{2n-1}|
		\le n^2e^{-2L_n}+(2n-1)e^{-L_n}.
		\]
		Equivalently,
		$(1+e^{-L_n})(n^2e^{-L_n}-(n-1)^2)\ge0$.
		Thus $e^{-L_n}\ge(1-1/n)^2$, which proves the first inequality in
		\eqref{eq:global-logarithmic-gap}.
		By \eqref{eq:bieberbach}, the counterexample hypothesis also implies
		$|a_n|^2\ge(n-1)^2-(2n-1)=n^2-4n+2>0$. Since $A_n\ge |a_n|$,
		\[
		L_n+\frac{T_n}{n}=\log\frac n{A_n}
		\le\log\frac n{\sqrt{n^2-4n+2}}.
		\]
		This is the second inequality in \eqref{eq:global-logarithmic-gap}.
	\end{proof}
	
	\subsection{Interpolation of matrix bounds}
	
	The estimates for the exponential expansion are obtained from matrix
	inequalities at finitely many parameter values. To use the estimates on
	an entire interval, we need an interpolation bound for the scalar
	polynomial represented by the matrix.
	
	\begin{lem}\label{lem:general-gram-interpolation}
		Let $M$ be a real symmetric $d\times d$ matrix and let $F$ and $A$ be
		real multilinear forms of degrees three and four, respectively, on
		$\mathbb R^d$. For a unit vector $z\in\mathbb R^d$, put
		$P_r(z)=z^{\mathsf T}Mz+rF(z,z,z)+r^2A(z,z,z,z)$.
		Suppose that $0\le a<b$, $P_a(z)\le B_a$, $P_b(z)\le B_b$, and
		$-A(z,z,z,z)\le q$ for every unit vector $z$, where $q\ge0$.
		Then, for $a\le r\le b$,
		\begin{equation}\label{eq:gram-interpolation-bound}
			P_r(z)\le\frac{b-r}{b-a}B_a+\frac{r-a}{b-a}B_b+q(r-a)(b-r).
		\end{equation}
	\end{lem}
	
	\begin{proof}
		The constant and linear terms of $P_r(z)$ coincide with their affine
		interpolants, while the affine interpolant of $r^2$ exceeds $r^2$ by
		$(r-a)(b-r)$. Thus
		\[
		P_r(z)=\frac{b-r}{b-a}P_a(z)+\frac{r-a}{b-a}P_b(z)
		-(r-a)(b-r)A(z,z,z,z).
		\]
		The hypotheses give \eqref{eq:gram-interpolation-bound}.
	\end{proof}
	
	If a real symmetric matrix $G_r$ represents $P_r$ in the variables
	$(z,z\otimes z)$, then $\|(z,z\otimes z)\|^2=2$ for every unit $z$, so
	\begin{equation}\label{eq:gram-lambda-bound}
		P_r(z)\le2\lambda_{\max}(G_r).
	\end{equation}
	We may add to $G_r$ a matrix whose quadratic form vanishes on every
	$(z,z\otimes z)$ with $\|z\|=1$. In rational arithmetic, the matrix
	used in \eqref{eq:gram-lambda-bound} must satisfy the vanishing
	identity exactly, or its error must be included in the bound.
	The interpolation correction $q(r-a)(b-r)$ in
	\eqref{eq:gram-interpolation-bound} needs no factor of two, since it
	bounds the scalar quartic term rather than the representing matrix.
	
	On an interval intersecting several mesh cells, take the maximum of
	the piecewise affine upper bound at the two endpoints and the enclosed
	mesh nodes, and add $q/4$ times the largest squared cell width.
	By \eqref{eq:gram-interpolation-bound} and
	$(r-a)(b-r)\le(b-a)^2/4$, the resulting bound is valid on the whole
	interval. Here the interpolation variable is $r=\sqrt\sigma$.
	For a uniform mesh in $\sigma$, the successive widths in $r$ decrease;
	for a nonuniform mesh we use the maximum of all subsequent widths.
	
	\begin{lem}\label{lem:general-block-majorant}
		Let $M,R$ be real symmetric $d\times d$ matrices, let $A$ be a real
		symmetric matrix on $\mathbb R^d\otimes\mathbb R^d$, and let $G$ be a
		real linear map from $\mathbb R^d\otimes\mathbb R^d$ to $\mathbb R^d$.
		Suppose that $h,\lambda\in\mathbb R$ satisfy
		\begin{equation}\label{eq:block-majorant-positivity}
			\begin{pmatrix}
				R&G/2\\ G^{\mathsf T}/2&
				\lambda I-A-\frac h2(M\otimes I+I\otimes M)
			\end{pmatrix}\ge0.
		\end{equation}
		Then, for every $p\ge0$ and every unit vector $z\in\mathbb R^d$,
		\begin{equation}\label{eq:block-majorant-bound}
			\begin{aligned}
				z^{\mathsf T}Mz+\sqrt p\,z^{\mathsf T}G(z\otimes z)
				+p(z\otimes z)^{\mathsf T}A(z\otimes z)
				\le\lambda_{\max}((1-hp)M+R)+\lambda p.
			\end{aligned}
		\end{equation}
	\end{lem}
	
	\begin{proof}
		Evaluate the positive semidefinite block matrix in
		\eqref{eq:block-majorant-positivity} on $(z,-\sqrt p\,z\otimes z)$.
		Since $\|z\otimes z\|=1$ and
		$(z\otimes z)^{\mathsf T}(M\otimes I)(z\otimes z)
		=(z\otimes z)^{\mathsf T}(I\otimes M)(z\otimes z)=z^{\mathsf T}Mz$,
		we obtain
		\[
		\sqrt p\,z^{\mathsf T}G(z\otimes z)+p(z\otimes z)^{\mathsf T}A(z\otimes z)
		\le z^{\mathsf T}Rz+\lambda p-hp\,z^{\mathsf T}Mz.
		\]
		Adding $z^{\mathsf T}Mz$ and applying the Rayleigh quotient bound gives
		\eqref{eq:block-majorant-bound}.
	\end{proof}
	
	The right-hand side of \eqref{eq:block-majorant-bound} is the maximum,
	over unit vectors $z$, of the affine functions
	$z^{\mathsf T}(M+R)z+p(\lambda-hz^{\mathsf T}Mz)$.
	It is therefore convex in $p$. If $h\ge0$ and
	$\lambda>h\lambda_{\max}(M)$, each affine function is increasing,
	so the right-hand side is increasing as well. A convex upper bound
	may be replaced by its chord on a closed interval. The minimum of
	several increasing upper bounds is increasing, so its value at the
	right endpoint bounds the entire interval. We do not interpolate
	the minimum of their values at two endpoints, since such an
	interpolation need not give an upper bound.

	\section{Radial constraints and initial estimates}\label{sec:terminal-details}
	
	Retain $\varepsilon_n=D/n$ and the coefficient quantities defined in
	Sections~\ref{sec:deficit-reduction} and~\ref{sec:fnd-positive}.
	Throughout this section, the logarithmic coefficients and the radial
	quantities refer to the same input rotation unless a minimization over
	all input rotations is explicitly indicated. We assume $D>0$ whenever
	we divide by $\varepsilon_n$.
	
	\subsection{The two real radii}
	\label{sec:fnd-two-radii}
	
	At $r=r_s=\mathrm e^{-s/n}$, write $P_\pm=f'(\pm r)/k'(\pm r)$ and retain
	$A,B,H$ from \eqref{eq:two-radius-deficit}. Thus $B=1-|P_+|$,
	$H=\tau^4(|P_-|-1)$ and $A=B-H$. The distortion theorem
	\cite[Section~2.3, pp.~32--35]{Dur83} gives $B,H\ge0$. By \eqref{eq:radial-convolution-decomposition},
	with $x=\operatorname{arctanh}r$,
	\[
	A=\mathrm e^{-4x}\int_0^x\frac{\sinh(4(x-t))}{4}
	\bigl(g(t)+g(-t)\bigr)\,dt\ge0.
	\]
	In particular, $0\le H\le B$.
	
	Use the radial sums $E_k,E,W,\widetilde W$ in
	\eqref{eq:radial-E}--\eqref{eq:radial-W}, evaluated at $r=r_s$, and put
	$Z=n^{-1}\sum_{k=1}^{\infty}kE_k$. In particular, $W+\widetilde W$ and $W-\widetilde W$ are twice the
	weighted Milin sums restricted to odd and even indices, respectively. In the following lemma, the bound on
	$K(r)\log n$ is needed for estimates involving the negative radius.
	
	\begin{lem}\label{lem:fnd-cone}
		Suppose $n\ge N\ge4$, $3/2<s<2N$, and $0<\varepsilon<1$. Assume
		\begin{equation}\label{eq:cone-hypotheses}
			K(r)\le\varepsilon,\qquad K(r)\log n\le\varepsilon\log N.
		\end{equation}
		Put $c_\varepsilon=1-\varepsilon/2$, $d=(1-\sqrt\varepsilon)^{-1}$,
		$L=\log N$, $b=s^2/(4N^2)$, and $p=2\sqrt{\varepsilon L}$.
		Define
		\[
		J=\frac{(2\sqrt L+d)(2b^2\sqrt L+b)}{2c_\varepsilon},\qquad
		\ell=b^2+J+\frac{2\mathrm e^pb\sqrt L}{c_\varepsilon},\qquad
		q=(1-b)(1-b/3)s/2,
		\]
		\begin{equation}\label{eq:cone-lower-constants}
			\alpha_o=1-\ell-\frac{2\mathrm e^pb^2L}{c_\varepsilon}
			-\frac{\mathrm e^p/c_\varepsilon-1}{2},\qquad
			\alpha_e=1-\ell,
		\end{equation}
		\begin{equation}\label{eq:cone-upper-constants}
			\begin{aligned}
				u_o&=1+b^2+2\mathrm e^pb\sqrt L+d/2,\\
				u_e&=1+b^2+2\mathrm e^pb\sqrt L+2\mathrm e^pb^2L+\max(\mathrm e^p,d)/2.
			\end{aligned}
		\end{equation}
		For $(C,W_*,\alpha,u_*)=(A,W+\widetilde W,\alpha_o,u_o)$ or
		$(B+H,W-\widetilde W,\alpha_e,u_e)$, one has
		\begin{equation}\label{eq:cone-paired}
			\begin{aligned}
				W_*+\alpha E&\le C/c_\varepsilon,\\
				W_*+(\alpha-1/2)E+qZ&\le C/c_\varepsilon,\\
				C&\le W_*+u_*E+(1+b)sZ/2.
			\end{aligned}
		\end{equation}
		For estimates at the positive radius alone, the condition
		$K(r)\log n\le\varepsilon\log N$ is not needed, and
		\begin{equation}\label{eq:cone-single}
			\begin{aligned}
				W+E&\le B/c_\varepsilon,\\
				W+E/2+(1-b/3)sZ/2&\le B/c_\varepsilon,\\
				B&\le W+(1+d/2)E+sZ/2.
			\end{aligned}
		\end{equation}
	\end{lem}
	
	\begin{proof}
		Put $\gamma_0=(1-\mathrm e^{-K})/K$, with value $1$ at $K=0$. Since
		$0\le K\le\varepsilon$, the inequalities $1-x\le \mathrm e^{-x}\le1-x+x^2/2$
		for $x\ge0$ give $B=\gamma_0 K$ and $c_\varepsilon\le\gamma_0\le1$.
		Let $p_-=2\operatorname{Re}G(-r)$. By $g_k=(t_k-1)/k$ and
		\eqref{eq:radial-E}--\eqref{eq:radial-X},
		\begin{align}
			-2\operatorname{Re}G(r)-\operatorname{Re}X_+
			&=W+\sum_{k=1}^{\infty}(1+\tau k)E_k,\label{eq:cone-positive-linear}\\
			\tau^4(-p_--\operatorname{Re}X_-)
			&=\widetilde W+\sum_{k=1}^{\infty}(-1)^k(\tau^4+\tau^3k)E_k.
			\label{eq:cone-negative-linear}
		\end{align}
		For example, the coefficient of $(1-|t_k|^2)/k$ in $W$ is
		$(1+\tau k)r^k$, by differentiating the generating function of $T_j$.
		For $\widetilde W$ the coefficient of $(1-|t_k|^2)/k$ is
		$(-1)^k(\tau^4+\tau^3k)r^k$. This follows by evaluating the same
		series at $-r$. The identity $1-|t_k|^2+k^2|g_k|^2=-2k\operatorname{Re}g_k$
		then gives \eqref{eq:cone-positive-linear} and \eqref{eq:cone-negative-linear}.
		
		By Cauchy--Schwarz,
		\begin{equation}\label{eq:cone-linear-cauchy}
			|X_+|,\ \tau^2|X_-|\le\sqrt E,\qquad
			|p_-|\le2\sqrt{E\log n}\le p.
		\end{equation}
		Indeed, $\log(1/(1-r))\le\log n$ for $s>3/2$ and $n\ge4$;
		use $E\le K$ from \eqref{eq:overview-radial-energy} and the hypothesis
		$K\log n\le\varepsilon\log N$ for the last bound. Separating the even and
		odd powers in $X_+$ and $\tau^2X_-$ gives
		\begin{equation}\label{eq:cone-parity-cauchy}
			\frac{|X_+|^2+\tau^4|X_-|^2}{2}
			\le\min\left\{\frac{1-\tau^4}{2}E,
			(1-\tau^2)\tau\sum_{k=1}^{\infty}kE_k\right\}.
		\end{equation}
		For the first bound, apply Cauchy--Schwarz separately to the two parity
		sums, using $\sum_{k\ {\rm odd}}kr^k=r(1+r^2)/(1-r^2)^2$, which is
		larger than the even sum. The second follows in the same manner from
		$\sum_{k\ {\rm odd}}r^k=r/(1-r^2)$. In each case,
		$|u+v|^2+|u-v|^2=2(|u|^2+|v|^2)$ gives the factor in
		\eqref{eq:cone-parity-cauchy}.
		
		Write $R_+=\operatorname{Re}X_+-\log|1+X_+|$ and
		$R_-=H-\tau^4(p_-+\operatorname{Re}X_-)$. The inequalities
		$\log|1+z|\le\operatorname{Re}z+|z|^2/2$ and
		$\log|1+z|\ge\operatorname{Re}z-|z|^2/[2(1-|z|)]$ for $|z|<1$
		give
		\begin{equation}\label{eq:cone-positive-remainder}
			-|X_+|^2/2\le R_+\le d|X_+|^2/2.
		\end{equation}
		At the negative radius, $H=\tau^4(\mathrm e^{p_-}|1+X_-|-1)$.
		Using $1+\operatorname{Re}z\le|1+z|\le1+\operatorname{Re}z+|z|^2/2$
		and Taylor's formula for $\mathrm e^{p_-}$, we obtain
		\begin{equation}\label{eq:cone-negative-remainder}
			-\tau^4\mathrm e^p|p_-X_-|\le R_-
			\le\tau^4\mathrm e^p\left(p_-^2/2+|p_-X_-|+|X_-|^2/2\right).
		\end{equation}
		In particular, by \eqref{eq:cone-linear-cauchy},
		\begin{equation}\label{eq:cone-negative-error}
			\tau^4\mathrm e^p|p_-X_-|\le2\mathrm e^p\tau^2\sqrt{\log n}\,E,\qquad
			\tau^4\mathrm e^pp_-^2/2\le2\mathrm e^p\tau^4\log n\,E.
		\end{equation}
		
		We next account for the difference between $B$ and $K$.
		Since $1/\gamma_0-1\le K/(2c_\varepsilon)$ and
		$K\le(2\sqrt{\log n}+d)\sqrt E$ by
		\eqref{eq:cone-linear-cauchy} and the logarithmic series,
		\begin{equation}\label{eq:cone-normalization-error}
			\left|\left(\frac1{\gamma_0}-1\right)\tau^4
			(p_-+\operatorname{Re}X_-)\right|
			\le\frac{(2\sqrt{\log n}+d)(2\tau^4\sqrt{\log n}+\tau^2)}
			{2c_\varepsilon}E\le JE.
		\end{equation}
		The bound by $JE$ follows from $\tau\le s/(2n)$ and the decrease of
		$n^{-2}\sqrt{\log n}$ and $n^{-4}\log n$ for $n\ge4$.
		
		To derive the lower bounds, use $A,B+H\ge0$ and
		$c_\varepsilon\le\gamma_0$, so that $C/c_\varepsilon\ge C/\gamma_0$.
		Substitute \eqref{eq:cone-positive-linear} and
		\eqref{eq:cone-negative-linear} into
		\begin{align*}
			\frac A{\gamma_0}&=K-H/\gamma_0,\\
			\frac{B+H}{\gamma_0}&=K+H/\gamma_0.
		\end{align*}
		In either parity, the combined linear terms are bounded below by
		$W_*+(1-\tau^4)E+(1-\tau^2)\tau\sum_{k=1}^{\infty}kE_k-JE$.
		For $A$, subtract the upper bound for $R_-/\gamma_0$ in
		\eqref{eq:cone-negative-remainder}; for $B+H$, use its lower bound.
		The term $\mathrm e^p\tau^4|X_-|^2/(2c_\varepsilon)$ in the odd case is split into
		$\tau^4|X_-|^2/2$ and a term bounded by $(\mathrm e^p/c_\varepsilon-1)E/2$.
		Together with the lower bound for $R_+$, apply the second bound in
		\eqref{eq:cone-parity-cauchy} to absorb the term containing
		$\sum_{k=1}^{\infty}kE_k$, or apply the first bound to retain that term at a cost
		of at most $E/2$. Inserting \eqref{eq:cone-negative-error},
		\eqref{eq:cone-normalization-error}, and
		$n\tau\ge(s/2)(1-s^2/(12n^2))$ gives
		$W_*+\alpha E\le C/c_\varepsilon$ and
		$W_*+(\alpha-1/2)E+qZ\le C/c_\varepsilon$.
		
		For the upper bounds, use $B\le K$. The linear part of $K\mp H$ is
		at most $W_*+(1+\tau^4)E+(1+\tau^2)\tau\sum_{k=1}^{\infty}kE_k$.
		For $A$, the upper bound for $R_+$ and the lower bound for $R_-$ give
		an additional contribution at most $dE/2+2\mathrm e^p\tau^2\sqrt{\log n}\,E$.
		For $B+H$, \eqref{eq:cone-parity-cauchy} bounds the sum of the two
		upper quadratic remainders by $\max(\mathrm e^p,d)E/2$; add the two terms in
		\eqref{eq:cone-negative-error}. Since $\tau^2\le b$ and $n\tau\le s/2$,
		the resulting upper bounds are given by \eqref{eq:cone-upper-constants}.
		
		For the single-radius inequalities, use only
		\eqref{eq:cone-positive-linear} and \eqref{eq:cone-positive-remainder}.
		Cauchy--Schwarz gives $|X_+|^2/2\le\min(E/2,\tau\sum_{k=1}^{\infty}kE_k)$.
		Substitution gives $W+E\le K$, $W+E/2+\tau\sum_{k=1}^{\infty}kE_k\le K$, and
		$B\le K\le W+(1+d/2)E+\tau\sum_{k=1}^{\infty}kE_k$.
		Using $K\le B/c_\varepsilon$ for the lower bounds and
		$(s/2)(1-b/3)\le n\tau\le s/2$ proves the single-radius assertions.
	\end{proof}
	
	The inequalities \eqref{eq:cone-paired} and \eqref{eq:cone-single}
	are linear constraints on the common nonnegative masses from
	Section~\ref{sec:fnd-kernel-envelopes}. A two-radius comparison is used
	only after both conditions in \eqref{eq:cone-hypotheses} have been
	verified on its entire deficit interval. For a single-radius comparison,
	only $K(r)\le\varepsilon$ is required. If $K(r_s)\le CD/n$ uniformly
	for $n\ge N\ge4$, then the logarithmic condition follows from the same
	bound at the lower index $N$, because $(\log n)/n$ decreases for $n\ge4$.
	
	We next derive matching-parity bounds using only $K(r)\le\varepsilon$,
	with the constants $b,c_\varepsilon,q$ in Lemma~\ref{lem:fnd-cone}.
	Assume $n^2D\ge a>0$. Indeed, \eqref{eq:cone-negative-linear} and the Cauchy--Schwarz bounds
	$|p_-|\le2\sqrt{E\log n}$ and $\tau^2|X_-|\le\sqrt E$ give
	\begin{equation}\label{eq:matching-parity-alternating}
		|\widetilde W|\le
		(\tau^2+2\tau^4\sqrt{\log n})\sqrt E
		+\tau^4E+\tau^3\sum_{k=1}^{\infty}kE_k.
	\end{equation}
	For any $\beta>0$, the square-root term is at most
	$\beta E+C_s{\varepsilon_n}$, where
	\begin{equation}\label{eq:matching-parity-error}
		C_s=\frac{s^4[1+2(s/(2N))^2\sqrt{\log N}]^2}{64aN\beta}.
	\end{equation}
	Indeed, Young's inequality bounds the square-root term in
	\eqref{eq:matching-parity-alternating} by
	$\beta E+(\tau^2+2\tau^4\sqrt{\log n})^2/(4\beta)$.
	Use $\varepsilon_n\ge a/n^3$ and $\tau\le s/(2n)$ to obtain
	\eqref{eq:matching-parity-error}. Hence
	\begin{equation}\label{eq:matching-parity-cost}
		|\widetilde W|\le (\beta+b^2)E+bsZ/2+C_s\varepsilon_n.
	\end{equation}
	For the lower bounds, it is useful to retain $\tau^3\sum_{k=1}^{\infty}kE_k$ in
	\eqref{eq:matching-parity-alternating} rather than replace it by $bsZ/2$.
	Since $|X_+|^2/2\le\min(E/2,\tau\sum_{k=1}^{\infty}kE_k)$, we have
	$(1-\tau^2)\tau\sum_{k=1}^{\infty}kE_k-|X_+|^2/2\ge-\tau^2E/2$.
	Combining \eqref{eq:cone-positive-linear},
	\eqref{eq:cone-positive-remainder}, and
	\eqref{eq:matching-parity-alternating}, for either $W_*=W\pm\widetilde W$,
	we obtain
	\begin{align}
		W_*+(1-\beta-b^2-b/2)E&\le B/c_\varepsilon+C_s\varepsilon_n,
		\label{eq:matching-parity-flat}\\
		W_*+(1/2-\beta-b^2)E+qZ&\le B/c_\varepsilon+C_s\varepsilon_n.
		\label{eq:matching-parity-sloped}
	\end{align}
	The estimates \eqref{eq:matching-parity-flat} and
	\eqref{eq:matching-parity-sloped} require no bound on the exponential
	remainder $R_-$.
	
	The Milin sums $T_j$, and hence $W$ and $\widetilde W$, are invariant
	under input rotation. At a direction minimizing the derivative deficit,
	$K$ is no larger than in the fitted direction, so the first inequality
	in \eqref{eq:cone-single} gives $W\le B_*/c_\varepsilon$.
	Applying \eqref{eq:matching-parity-cost} in the fitted direction yields
	\begin{equation}\label{eq:matching-parity-minimum}
		W_*\le B_*/c_\varepsilon+(\beta+b^2)E+bsZ/2+C_s\varepsilon_n.
	\end{equation}
	In \eqref{eq:matching-parity-minimum}, $E$ and $Z$ still refer to the
	fitted direction, not to the minimizing direction for $B_*$.
	
	The real part of the logarithmic derivative gives an additional
	improvement. Lemma~\ref{lem:fnd-grunsky-radial} implies
	$|1+X_+|=\mathrm e^{V-K}\le1$, hence $\operatorname{Re}X_+\le0$.
	Since $V\ge0$,
	$\mathrm e^{-V}(1+\operatorname{Re}X_+)\ge1-V+\operatorname{Re}X_+$.
	Consequently, by \eqref{eq:cone-positive-linear},
	\begin{equation}\label{eq:single-radius-sharper-upper}
		B\le V-\operatorname{Re}X_+=W+E+\tau\sum_{k=1}^{\infty}kE_k.
	\end{equation}
	Thus $1+d/2$ in \eqref{eq:cone-single} can be replaced by $1$.
	For the paired upper bounds in \eqref{eq:cone-paired}, use
	\eqref{eq:single-radius-sharper-upper} and
	\eqref{eq:cone-negative-remainder} to replace $u_o$ by
	$1+b^2+2\mathrm e^pb\sqrt L$ and $u_e$ by
	$1+b^2+2\mathrm e^pb\sqrt L+2\mathrm e^pb^2L+\mathrm e^p/2$.
	
	\begin{lem}\label{lem:fnd-odd-grunsky}
		Under the hypotheses of Lemma~\ref{lem:fnd-cone}, let
		$M_o=2(1-r)^2\sum_{j\text{ odd}}T_jr^{j-1}$, where
		$p=2\sqrt{\varepsilon\log N}$ as in Lemma~\ref{lem:fnd-cone}.
		Then
		\begin{equation}\label{eq:odd-grunsky-bound}
			A\le2(1+b^2)M_o+[2(1+b^2)(1+b)+16b^2\mathrm e^{2p}\log N]E.
		\end{equation}
	\end{lem}
	
	\begin{proof}
		Write $a=\tau^2$, $V=-2\operatorname{Re}G(r)$, and
		$p_-=2\operatorname{Re}G(-r)$.
		The power-series identities give
		$V-ap_-=M_o+E+a\sum_{k=1}^{\infty}(-1)^kE_k\ge0$ and
		$V-ap_-\le M_o+(1+a)E$.
		Let $\mathcal H$ denote the ordinary Grunsky kernel in the proof of
		Lemma~\ref{lem:fnd-grunsky-radial}.
		Its diagonal real parts are $2V-K$ at $r$ and
		$-2p_-+\log|P_-|$ at $-r$. Direct substitution gives
		\begin{equation}\label{eq:odd-grunsky-kernel}
			\mathcal H(r,-r)=\log\left(
			\frac{a\mathrm e^{-2G(r)}+\mathrm e^{-2G(-r)}}{1+a}\right).
		\end{equation}
		For $c=a/(1+a)$, the elementary bound
		\begin{equation}\label{eq:log-convex-combination}
			\log|c\mathrm e^z+(1-c)\mathrm e^w|
			\le c\operatorname{Re}z+(1-c)\operatorname{Re}w
			+\tfrac12c(1-c)\mathrm e^{|\operatorname{Re}(z-w)|}
			|\operatorname{Re}(z-w)|^2
		\end{equation}
		follows by the triangle inequality, Taylor's formula for the two real
		exponentials after subtracting their weighted mean, and $\log(1+x)\le x$.
		Since $|V+p_-|\le4\sqrt{E\log n}\le2p$, it yields
		$\operatorname{Re}\mathcal H(r,-r)
		\le cV-(1-c)p_-+8c(1-c)\mathrm e^{2p}E\log n$.
		
		Apply Grunsky positivity to the vector $(r^j+a(-r)^j)_{j\ge1}$,
		using finite truncations and then passing to the limit. In particular,
		$\operatorname{Re}\mathcal H(r,r)+2a\operatorname{Re}\mathcal H(r,-r)
		+a^2\operatorname{Re}\mathcal H(-r,-r)\ge0$.
		Substitution of \eqref{eq:odd-grunsky-kernel} and
		\eqref{eq:log-convex-combination} gives
		\[
		K-a^2\log|P_-|
		\le\frac{2(1+a+a^2)}{1+a}(V-ap_-)
		+\frac{16a^2}{(1+a)^2}e^{2p}E\log n.
		\]
		The left side is at least $A$, because $K\ge1-\mathrm e^{-K}=B$
		and $\log|P_-|\le|P_-|-1$.
		Since $V-ap_-\ge0$ and
		$(1+a+a^2)/(1+a)\le1+a^2$, it can be bounded above by
		$2(1+a^2)(V-ap_-)+16a^2\mathrm e^{2p}E\log n$.
		Finally, use $V-ap_-\le M_o+(1+a)E$, $a\le b$, and the decrease of
		$n^{-4}\log n$ for $n\ge4$ to obtain \eqref{eq:odd-grunsky-bound}.
	\end{proof}
	
	\subsection{Quadratic terms in the logarithmic derivative}
	\label{sec:fnd-derivative-squares}
	
	Use the notation of Section~\ref{sec:fnd-two-radii}.
	At each radius $r_s=\mathrm e^{-s/n}$ introduce the nonnegative quantities
	\[
	J_s^+=\frac{(\operatorname{Im}X_+)^2}{2{\varepsilon_n}},\qquad
	J_s^-=\frac{\tau_s^4|X_-|^2}{2{\varepsilon_n}}.
	\]
	In $J_s^-$ we retain the full squared modulus, as required by the negative-radius remainder \eqref{eq:cone-negative-remainder}.
	
	\begin{lem}\label{lem:fnd-derivative-remainders}
		Under the hypotheses of Lemma~\ref{lem:fnd-cone}, put
		$d_\varepsilon=[1-\min(\sqrt\varepsilon,3\varepsilon/2)]^{-2}$ and
		$i_\varepsilon=\mathrm e^{-\varepsilon}$.
		Then
		\begin{equation}\label{eq:single-derivative-squares}
			\begin{aligned}
				W+E+\tau\sum_{k=1}^{\infty}kE_k-d_\varepsilon {\varepsilon_n}J_s^+&\le B/c_\varepsilon,\\
				B+i_\varepsilon {\varepsilon_n}J_s^+&\le W+E+\tau\sum_{k=1}^{\infty}kE_k,\\
				J_s^++J_s^-&\le E/(2{\varepsilon_n}).
			\end{aligned}
		\end{equation}
		The corresponding two-radius bounds are
		\begin{equation}\label{eq:odd-derivative-lower}
			W+\widetilde W+\alpha_oE+qZ
			-d_\varepsilon {\varepsilon_n}J_s^+-{\varepsilon_n}J_s^-\le A/c_\varepsilon,
		\end{equation}
		\begin{equation}\label{eq:even-derivative-lower}
			W-\widetilde W+\alpha_eE+qZ
			-d_\varepsilon {\varepsilon_n}J_s^+\le(B+H)/c_\varepsilon,
		\end{equation}
		\begin{equation}\label{eq:odd-derivative-upper}
			A+i_\varepsilon {\varepsilon_n}J_s^+
			\le W+\widetilde W+(1+b^2+2\mathrm e^pb\sqrt L)E+(1+b)sZ/2,
		\end{equation}
		\begin{equation}\label{eq:even-derivative-upper}
			B+H+i_\varepsilon {\varepsilon_n}J_s^+-\mathrm e^p{\varepsilon_n}J_s^-
			\le W-\widetilde W+
			(1+b^2+2\mathrm e^pb\sqrt L+2\mathrm e^pb^2L)E+(1+b)sZ/2.
		\end{equation}
		The constants $c_\varepsilon,\alpha_o,\alpha_e,q,b,p,L$ are defined in Lemma~\ref{lem:fnd-cone}.
	\end{lem}
	
	\begin{proof}
		Write $X_+=x+iy$. By Lemma~\ref{lem:fnd-grunsky-radial},
		$|1+X_+|=\mathrm e^{V-K}\le1$, so $x\le0$.
		On the other hand, $|X_+|^2\le E\le K$ and
		$|1+X_+|\ge\mathrm e^{-K}$ imply
		$2x\ge\mathrm e^{-2K}-1-K\ge-3K$.
		Also $x\ge-\sqrt K$, hence
		$1+x\ge1-\min(\sqrt\varepsilon,3\varepsilon/2)>0$.
		It follows that
		$\log|1+X_+|\le x+y^2/[2(1+x)^2]$.
		Substitution in $K=V-\log|1+X_+|$ proves the first inequality in \eqref{eq:single-derivative-squares}.
		
		For the upper bound,
		$|1+X_+|-(1+x)=y^2/[|1+X_+|+1+x]\ge y^2/2$.
		Since $\mathrm e^{-V}(1+x)\ge1-V+x$ for $V\ge0,x\le0$, one obtains
		$B\le V-x-\mathrm e^{-V}y^2/2\le V-x-\mathrm e^{-\varepsilon}y^2/2$.
		By \eqref{eq:cone-positive-linear}, $V-x=W+E+\tau\sum_{k=1}^{\infty}kE_k$.
		The bound for $J_s^++J_s^-$ in \eqref{eq:single-derivative-squares}
		follows from \eqref{eq:cone-parity-cauchy}.
		
		For the paired lower bounds, let $\gamma_0=B/K$ for $K>0$ and
		$\gamma_0=1$ for $K=0$, as in the proof of Lemma~\ref{lem:fnd-cone}.
		Use the linear expressions and the normalization error in \eqref{eq:cone-positive-linear},
		\eqref{eq:cone-negative-linear}, and \eqref{eq:cone-normalization-error}.
		The new lower bound for $R_+$ is $-d_\varepsilon\varepsilon_nJ_s^+$.
		For $A/c_\varepsilon$, the upper bound for $R_-/\gamma_0$ in
		\eqref{eq:cone-negative-remainder} contains the term
		$(\mathrm e^p/c_\varepsilon)\varepsilon_nJ_s^-$. By
		\eqref{eq:single-derivative-squares},
		$(\mathrm e^p/c_\varepsilon-1)\varepsilon_nJ_s^-\le(\mathrm e^p/c_\varepsilon-1)E/2$;
		this term is included in $\alpha_o$ in \eqref{eq:cone-lower-constants}.
		The remaining square is $\varepsilon_nJ_s^-$, which gives
		\eqref{eq:odd-derivative-lower}. For $(B+H)/c_\varepsilon$, the lower
		bound for $R_-$ contains only the mixed term, giving
		\eqref{eq:even-derivative-lower}.
		
		For the paired upper bounds, combine \eqref{eq:single-derivative-squares}
		with \eqref{eq:cone-negative-remainder}. Retain $\mathrm e^p\varepsilon_nJ_s^-$
		in the upper bound for $R_-$ instead of replacing it by $\mathrm e^pE/2$.
		Using \eqref{eq:cone-negative-error}, $\tau^2\le b$, and $n\tau\le s/2$
		then proves \eqref{eq:odd-derivative-upper} and
		\eqref{eq:even-derivative-upper}.
	\end{proof}
	
	For $n^2D\ge a>0$, substitution of
	\eqref{eq:matching-parity-alternating} into
	\eqref{eq:single-derivative-squares} gives the refined matching-parity
	bounds, for either $W_*=W\pm\widetilde W$,
	\begin{align}
		W_*+(1-\beta-b^2)E+qZ-d_\varepsilon\varepsilon_nJ_s^+
		&\le B/c_\varepsilon+C_s\varepsilon_n,
		\label{eq:matching-parity-square-lower}\\
		B+i_\varepsilon\varepsilon_nJ_s^+
		&\le W_*+(1+\beta+b^2)E+(1+b)sZ/2+C_s\varepsilon_n.
		\label{eq:matching-parity-square-upper}
	\end{align}
	In both inequalities, the contribution of the alternating linear terms is bounded by
	$\beta E+C_s\varepsilon_n$ using \eqref{eq:matching-parity-error};
	the factors $1\pm b^2$ and $1\pm b$ bound the remaining energy weights.
	
	\subsubsection{A bound for the first spectral coordinate}
	
	In the fitted input direction, suppose $n\ge N$, $0<D\le D_0$, $E_f/D\le2$, and $\sigma_n/{\varepsilon_n}\le4$.
	Put $u_0=D_0/N$, $S_0=4u_0$, and let $\mathcal R_2(S_0),\mathcal R_3(S_0)$ be defined by \eqref{eq:finite-remainder-functions}.
	Define $l=S_0+\mathcal R_3(S_0)$ and $p_0=2u_0/(1-u_0)$, and suppose $l,p_0<1$.
	Then, for
	\[
	\vartheta_0=\frac12\left(\frac{p_0}{\sqrt{1-p_0^2}}
	+\frac l{\sqrt{1-l^2}}\right),\qquad
	C_{\rm mom}=\frac13\left[
	\sqrt{2\exp(S_0+u_0/(1-u_0))}\,\vartheta_0
	+\frac{4\mathcal R_2(S_0)}{S_0}\sqrt{u_0}\right]^2,
	\]
	one has
	\begin{equation}\label{eq:first-moment-bound}
		\left|\frac1n\operatorname{Im}
		\sum_{k=1}^{n-1}(1-k/n)(t_k-1)\right|^2\le C_{\rm mom}\varepsilon_n.
	\end{equation}
	Indeed, the expression before squaring equals
	$\sqrt{(1-n^{-2})/6}\,|\operatorname{Im}p|$, with $p$ from
	Lemma~\ref{lem:fnd-finite-spectrum}.
	Apply \eqref{eq:finite-imaginary-coordinate} and the definition of
	$\vartheta$ in \eqref{eq:finite-fitting-angle}.
	Here $\mathrm e^{-2\operatorname{Re}\mu_n}
	\le\exp(4{\varepsilon_n}+{\varepsilon_n}/(1-{\varepsilon_n}))$, and all remaining positive functions increase with
	${\varepsilon_n}\le u_0$. This proves \eqref{eq:first-moment-bound}.
	
	\subsubsection{Bounds for the squared linear functionals}
	
	For $1\le b\le s$, $\lambda\ge0$ and $a\in\mathbb R$, the Cauchy--Schwarz inequality gives
	\begin{equation}\label{eq:anchored-cauchy}
		\left|2\tau_s\operatorname{Im}\sum_{k=1}^{\infty}(t_k-1)r_s^k
		-\frac an\operatorname{Im}\sum_{k=1}^{n-1}(1-k/n)(t_k-1)\right|^2
		\le C(E(r_b)+\lambda\sigma_n).
	\end{equation}
	provided
	\begin{equation}\label{eq:anchored-cauchy-constant}
		C\ge\frac1n\sum_{k=1}^{\infty}
		\frac{(k/n)[2n\tau_s\mathrm e^{-sk/n}-a(1-k/n)_+]^2}
		{\mathrm e^{-bk/n}+\lambda(1-k/n)_+}.
	\end{equation}
	Indeed, expand the linear functional in the variables $t_k-1$ and apply
	Cauchy--Schwarz with weights $(r_b^k+\lambda w_{n,k})/k$;
	the resulting squared norm is the sum in \eqref{eq:anchored-cauchy-constant}.
	On $0\le x\le1$, divide into intervals of length $1/80$ and use the
	interval enclosures
	$x/[(\mathrm e^{-bx}+\lambda(1-x))]$ and
	$s\mathrm e^{-sx}[1-s^2/(12N^2),1]$.
	Each interval contains at most $n/80+1$ indices; hence its contribution
	to the sum in \eqref{eq:anchored-cauchy-constant} is at most $(1/80+1/N)$ times the interval upper bound.
	For $x\ge1$, the term with $a$ vanishes.
	With $c=2s-b\ge1$, the decreasing tail is bounded by
	$s^2(1+c)\mathrm e^{-c}/c^2+s^2\mathrm e^{-c}/N$.
	Adding the interval bounds and the tail gives a uniform admissible
	constant $C$ in \eqref{eq:anchored-cauchy-constant}, for any real $a$.
	
	Separating the even and odd indices in \eqref{eq:anchored-cauchy-constant}
	with $a=0$ gives a constant $C_0$ such that
	$J_s^++J_s^-\le C_0(E(r_b)+\lambda\sigma_n)/{\varepsilon_n}$.
	The interval count is now $n/160+1$, the integral tail is divided by two,
	and its endpoint term remains $s^2\mathrm e^{-c}/N$.
	For every $\delta>0$, Young's inequality, \eqref{eq:first-moment-bound}, and
	\eqref{eq:anchored-cauchy} give
	\begin{equation}\label{eq:anchored-square}
		J_s^+\le\frac{(1+\delta)C}{2{\varepsilon_n}}(E(r_b)+\lambda\sigma_n)
		+\frac{(1+1/\delta)a^2C_{\rm mom}}{2}.
	\end{equation}
	
	For two radii $s,t$ and $b\le\min(s,t)$, the exact Cauchy constant for the
	difference of their linear functionals is
	\[
	C_{s,t}(a)=
	\frac{\tau_s^2}{\sinh^2((2s-b)/(2n))}
	+\frac{a^2\tau_t^2}{\sinh^2((2t-b)/(2n))}
	-\frac{2a\tau_s\tau_t}{\sinh^2((s+t-b)/(2n))}.
	\]
	The formula follows by summing $\sum_{k=1}^{\infty}kr^k=r/(1-r)^2$
	after expanding the squared difference. It applies both to
	$\operatorname{Im}X_+$ and to the complex functional $\tau^2 X_-$
	at the respective radii. An upper bound is obtained by replacing the first
	two terms by $s^2/(2s-b)^2$ and $a^2t^2/(2t-b)^2$.
	For $a>0$ and $s,t<2N$, the subtracted mixed term is at least
	\begin{equation}\label{eq:two-radius-cauchy-mixed}
		\frac{2ast}{(s+t-b)^2}
		(1-s^2/(12N^2))(1-t^2/(12N^2))
		\exp(-(s+t-b)^2/(12N^2)).
	\end{equation}
	This follows from $\tanh z/z\ge1-z^2/3$ and
	$\sinh z/z\le\exp(z^2/6)$.
	The certificates use $a=s(2t-b)^2/[t(s+t-b)^2]$; the bound is valid for any $a>0$.
	For either sign and any $\delta>0$, Young's inequality now gives
	$J_s^\pm\le(1+\delta)a^2J_t^\pm
	+(1+1/\delta)C_{s,t}(a)E(r_b)/(2{\varepsilon_n})$.
	
	\subsubsection{Frequency-dependent Cauchy weights}
	
	Let $w(x)>0$ be constant on each interval of a fixed partition of
	$[0,\infty)$. Separation of the even and odd powers gives
	\begin{equation}\label{eq:frequency-cauchy}
		\frac{|X_+|^2+\tau_s^4|X_-|^2}{2}
		\le C_w\sum_{k=1}^{\infty}w(k/n)\frac{|t_k-1|^2r_s^k}{k},
	\end{equation}
	where
	$C_w=\max_{\epsilon\in\{0,1\}}
	4\tau_s^2\sum_{k\equiv\epsilon\ (2)}kr_s^k/w(k/n)$.
	On a partition interval $[a,b)$ the function
	$f(x)=s^2x\mathrm e^{-sx}$ is nonnegative and unimodal.
	A lattice of spacing $2/n$ contributes at most its integral plus twice
	that spacing times its maximum, including both possible partial endpoint
	cells. Therefore its contribution to $C_w$ is at most $1/w$ times
	\begin{equation}\label{eq:frequency-cell-integral}
		\frac{(1+sa)\mathrm e^{-sa}-(1+sb)\mathrm e^{-sb}}2
		+\frac{2s^2x_*\mathrm e^{-sx_*}}N,
		\qquad x_* =\max(a,\min(b,1/s)).
	\end{equation}
	On the last interval $[a,\infty)$, set $(1+sb)\mathrm e^{-sb}=0$ in
	\eqref{eq:frequency-cell-integral} and take $x_*=\max(a,1/s)$.
	Summing the bounds in \eqref{eq:frequency-cell-integral}, divided by
	the corresponding constant weights, gives an upper bound for $C_w$.
	Relative to the energy masses at radius $h$, the remaining density is
	$w(x)\mathrm e^{-(s-h)x}/(1+x)$.
	On the support of a mesh function, use the largest weight encountered
	there and the value of the decreasing smooth factor at its left endpoint.
	This is a pointwise upper envelope, including for the final unbounded
	mesh function. Using this upper envelope in \eqref{eq:frequency-cauchy} bounds the
	quadratic terms in \eqref{eq:cone-positive-remainder} and
	\eqref{eq:cone-negative-remainder} by linear functions of the energy masses.
	
	\subsection{The angular term in the forcing equation}
	\label{sec:fnd-angular-forcing}
	
	Let $a\le s\le b$, where the radial point is $r_s=\mathrm e^{-s/n}$
	and its hyperbolic coordinate is $x_s=\operatorname{arctanh}r_s$.
	Throughout this subsection assume $n\ge N$, $0<h\le a\le b<2N$, $0<\varepsilon<1$, and
	$K(r_h)\le\varepsilon$,
	$K(r_h)\log n\le\varepsilon\log N$.
	Write $E_s=E(r_s)$, using \eqref{eq:radial-E}.
	The monotonicity proved in Lemma~\ref{lem:fnd-radial-concavity} gives
	$K(r_s)\le K(r_h)$ throughout the interval.
	
	Retain $U(x)=|[f(\tanh x)]'|$ from Section~\ref{sec:fnd-propagation} and
	choose a continuous argument $\theta(x)$ of $[f(\tanh x)]'$. Define
	\begin{equation}\label{eq:angular-energy-definition}
		\Gamma(x)=\mathrm e^{-4x}
		[U(x)|\theta'(x)|^2+U(-x)|\theta'(-x)|^2],
		\qquad
		\Gamma_+(x)=\mathrm e^{-4x}U(x)|\theta'(x)|^2.
	\end{equation}
	A continuous argument exists along the real interval because $f'$ has
	no zeros. Any two continuous arguments differ by a constant multiple of $2\pi$,
	so \eqref{eq:angular-energy-definition} is independent of the choice.
	
	\begin{lem}\label{lem:fnd-angular-energy}
		Put $p=\sqrt{\varepsilon\log N}$,
		$v=\sqrt\varepsilon/(1-\sqrt\varepsilon)$, $z=b/(2N)$, and
		\begin{equation}\label{eq:angular-energy-constants}
			P_0=\max\{\cosh(b/N)+v,
			\mathrm e^{2p}+\mathrm e^p\sqrt{z^2+\sqrt\varepsilon}\sinh(b/N)\},
			\qquad
			L_0=b\frac{\sinh(b/N)}{b/N}\max\{1+v,\mathrm e^{2p}\}.
		\end{equation}
		Choose $h\le s'<2a$ and set $\eta=2a-s'$. Assume $\eta<2N$, and put
		$\eta_0=\eta(1-\eta/(2N))>0$. Then, on the entire interval,
		\begin{equation}\label{eq:angular-energy-bound}
			\Gamma\le4b^2(P_0A_1+L_0A_3)^2E_{s'},\qquad
			A_1^2=\eta_0^{-2}+(4N^2)^{-1},\quad A_3^2=6\eta_0^{-4}+6N^{-4}.
		\end{equation}
		The same assertion holds for $\Gamma_+$ with the smaller constants
		\[
		P_0=\cosh(b/N)+v,\qquad
		L_0=b\frac{\sinh(b/N)}{b/N}(1+v).
		\]
		For this one-endpoint assertion, the hypothesis involving $\log n$
		is unnecessary.
	\end{lem}
	
	\begin{proof}
		At $r=r_s$, put $S_j^\pm=\sum_{k=1}^{\infty}k^{j+1}g_k(\pm r)^k$
		for $j=0,1$. Thus $X_+=2\tau S_0^+$.
		For $p_+=\log(f'(r)/k'(r))$, differentiation in hyperbolic time gives
		\begin{equation}\label{eq:angular-log-derivatives}
			p_+'=4\tau[\cosh(s/n)S_0^++\sinh(s/n)S_1^+]
			-\frac{X_+X_+'}{1+X_+},
			\qquad
			X_+'=4\tau[-S_0^++\sinh(s/n)S_1^+].
		\end{equation}
		Since $|X_+|\le\sqrt\varepsilon$ and $|f'(r)/k'(r)|\le1$,
		\begin{equation}\label{eq:angular-positive-endpoint}
			\sqrt{|f'(r)/k'(r)|}\,|\theta'(x_s)|
			\le4\tau[(\cosh(s/n)+v)|S_0^+|
			+(1+v)\sinh(s/n)|S_1^+|].
		\end{equation}
		For the negative endpoint put $P_-=f'(-r)/k'(-r)$ and
		$X_-=2\tau^{-1}S_0^-$.
		Direct differentiation at $-x_s$ gives
		$p_-'=-4\sinh(s/n)S_0^-
		-4\tau^{-1}(S_0^-+\sinh(s/n)S_1^-)/(1+X_-)$.
		The lower distortion bound $|P_-|\ge1$ and
		$|G(-r)|\le p$ imply
		\begin{equation}\label{eq:angular-negative-amplitude}
			\frac{\sqrt{|P_-|}}{|1+X_-|}\le\mathrm e^{2p},\qquad
			\tau\sqrt{|P_-|}\le\mathrm e^p\sqrt{\tau^2+\sqrt\varepsilon}.
		\end{equation}
		Here the second inequality uses
		$|P_-|\le\mathrm e^{2p}(1+\sqrt\varepsilon/\tau^2)$.
		Consequently
		\begin{equation}\label{eq:angular-negative-endpoint}
			\tau^2\sqrt{|P_-|}\,|\theta'(-x_s)|
			\le4\tau[(\mathrm e^{2p}+\mathrm e^p\sqrt{\tau^2+\sqrt\varepsilon}
			\sinh(s/n))|S_0^-|
			+\mathrm e^{2p}\sinh(s/n)|S_1^-|].
		\end{equation}
		In \eqref{eq:angular-positive-endpoint} and
		\eqref{eq:angular-negative-endpoint}, use $4\tau\le2b/n$ and
		$n\sinh(s/n)\le N\sinh(b/N)$.
		
		For each of $j=0,1$, separation of even and odd indices gives
		$|S_j^+|^2+|S_j^-|^2
		=2(|\sum_{k\ {\rm even}}k^{j+1}g_kr^k|^2+
		|\sum_{k\ {\rm odd}}k^{j+1}g_kr^k|^2)$.
		For $j=0,1$, weighted Cauchy--Schwarz bounds the sum of squares by
		$E_{s'}$ times $2\max_{\epsilon\in\{0,1\}}\sum_{k\equiv\epsilon\ (2)}
		k^{2j+1}e^{-\eta k/n}$. This maximum is the full moment plus the
		absolute alternating moment.
		The full moments are at most $(n/\eta_0)^2$ and $6(n/\eta_0)^4$.
		The alternating corrections are at most $1/4$ and $6$, respectively:
		use the exact rational generating functions for
		$\sum(-1)^kkx^k$ and $\sum(-1)^kk^3x^k$, $0<x<1$.
		Applying Minkowski's inequality to the two endpoint vectors in
		\eqref{eq:angular-positive-endpoint} and \eqref{eq:angular-negative-endpoint}
		now gives \eqref{eq:angular-energy-bound}. If only $\Gamma_+$ is required,
		\eqref{eq:angular-positive-endpoint} suffices; the alternating allowance
		may be retained as a nonnegative upper error.
	\end{proof}
	
	\subsubsection{Weighted frequency estimates}
	
	The proof of Lemma~\ref{lem:fnd-angular-energy} also permits
	frequency-dependent weights without changing the input rotation.
	For any positive weight $w(x)$, weighted Cauchy--Schwarz replaces $E_{s'}$ by
	$\sum_{k=1}^{\infty}k|g_k|^2w(k/n)$ and the two moment bounds by upper bounds for
	\begin{equation}\label{eq:angular-weighted-moments}
		\max_{\epsilon\in\{0,1\}}
		\frac2n\sum_{k\equiv\epsilon\ (2)}
		\frac{(k/n)^j\mathrm e^{-2a k/n}}{w(k/n)},
		\qquad j=1,3.
	\end{equation}
	The resulting factor remains $4b^2(P_0\sqrt{S_1}+L_0\sqrt{S_3})^2$,
	where $S_j$ is the corresponding moment bound.
	
	For $w(x)=\mathrm e^{-s'x}+\lambda(1-x)_+$, one has
	$\sum_{k=1}^{\infty}k|g_k|^2w(k/n)=E_{s'}+\lambda\sigma_n$
	by \eqref{eq:prefix-logarithmic-quantities}.
	On a cell $[l,r]\subset[0,1]$, the summand is bounded by
	\begin{equation}\label{eq:angular-cell-bound}
		\frac{\max_{l\le x\le r}x^j\mathrm e^{-\eta x}}
		{1+\lambda(1-r)\mathrm e^{s'l}},
	\end{equation}
	and its lattice mass is at most $r-l+2/N$.
	The interval $[0,1]$ is divided into 24 equal cells.
	For the remaining tail, the nonnegative unimodal function
	$x^j\mathrm e^{-\eta x}$ has lattice excess at most four times its
	maximum divided by $N$. Its integral is exactly
	\begin{equation}\label{eq:angular-tail-integral}
		\int_1^\infty x^j\mathrm e^{-\eta x}\,dx
		=\mathrm e^{-\eta}\sum_{i=0}^j
		\frac{j!}{(j-i)!\eta^{i+1}}.
	\end{equation}
	The bounds \eqref{eq:angular-cell-bound} and
	\eqref{eq:angular-tail-integral} give a finite upper bound for the moments
	in \eqref{eq:angular-weighted-moments}. On an interval $[l,r]$, the maximum
	of $x^j \mathrm e^{-\eta x}$ is attained at $\max(l,\min(r,j/\eta))$.
	
	For the second refinement, divide $\mathrm e^{-s'x}$ by a fixed
	$L>1$ on a specified union of disjoint closed intervals.
	The reciprocal weight increases the $j$th moment by at most
	\begin{equation}\label{eq:angular-weight-reduction}
		(L-1)\sum_{[l,r]}(r-l+2/N)
		\max_{l\le x\le r}x^j\mathrm e^{-\eta x}.
	\end{equation}
	For the finite-dimensional energy masses, the weight is divided by $L$
	only if the support of the corresponding interpolation function is
	contained in one of the specified
	intervals. On every other support the original energy weight is used.
	Thus partially intersected supports use an upper, rather than a lower,
	envelope for the energy weight. No term involving $\sigma_n$ is needed.
	The unbounded final interpolation cell retains its original weight.
	
	\subsubsection{Positive integral formulas for the transfer bounds}
	
	For $C=A$ or $C=B$, retain $F_C=C''+8C'$ from
	\eqref{eq:radial-forcing-C}. Let $\Gamma_C=\Gamma$ if $C=A$ and
	$\Gamma_C=\Gamma_+$ if $C=B$. We use the fourth-coefficient inequality
	$|\mathfrak d|\le c(3-\operatorname{Re}a_3-(\operatorname{Im}a_2)^2)
	+q(\operatorname{Im}a_2)^2$ for $8\le c\le9$ and $q\ge57-6c$,
	where $\mathfrak d$ is the expression in brackets in
	\eqref{eq:radial-forcing-derivative}. The proof of the coefficient
	inequality is given in the appendix. Applying it to the Koebe transform
	in \eqref{eq:radial-forcing-value} and \eqref{eq:radial-forcing-derivative},
	and using $\theta'=2\operatorname{Im}a_2(x)$, gives
	\begin{equation}\label{eq:angular-forcing-differential}
		-(4+c)F_C-\mu\Gamma_C\le F_C'\le(c-4)F_C+\mu\Gamma_C,
		\qquad \mu=(3q-c)/2.
	\end{equation}
	Only pairs with $\mu\ge0$ are used.
	We use the pairs $(c,q)=(214/25,6)$ and $(889/100,4)$ in the finite verification.
	Both pairs satisfy $8\le c\le9$, $q\ge57-6c$, and $\mu\ge0$.
	
	Let $x_2=x_1+\Delta$ and let $Q_0$ be any of the uniform upper bounds
	for $\Gamma_C$ from Lemma~\ref{lem:fnd-angular-energy} or \eqref{eq:angular-weighted-moments}. For a real $k\ne0$ put
	$I_k(t)=(\mathrm e^{kt}-1)/k$, and set $I_0(t)=t$.
	There are four endpoint bounds:
	\begin{equation}\label{eq:angular-forcing-endpoints}
		\begin{array}{c|c|c}
			\text{endpoint}&k&\text{bound for }F_C(x_1+t)\\ \hline
			x_1&-4-c&\mathrm e^{kt}F_C(x_1)-\mu Q_0I_k(t)\\
			x_1&c-4&\mathrm e^{kt}F_C(x_1)+\mu Q_0I_k(t)\\
			x_2&4-c&\mathrm e^{k(\Delta-t)}F_C(x_2)-\mu Q_0I_k(\Delta-t)\\
			x_2&4+c&\mathrm e^{k(\Delta-t)}F_C(x_2)+\mu Q_0I_k(\Delta-t).
		\end{array}
	\end{equation}
	The first and third rows of \eqref{eq:angular-forcing-endpoints} are
	lower bounds, and the second and fourth are upper bounds. Integrating
	\eqref{eq:angular-forcing-differential} with the appropriate exponential
	integrating factor gives the four inequalities.
	
	Integrate the four endpoint bounds in \eqref{eq:angular-forcing-endpoints} against
	$K_V(t)=\mathrm e^{-8(\Delta-t)}$ and
	$K_C(t)=(1-\mathrm e^{-8(\Delta-t)})/8$.
	For a start-endpoint exponential the two integrals are
	\begin{equation}\label{eq:angular-transfer-integrals}
		m_V(k,\Delta)=\frac{\mathrm e^{k\Delta}-\mathrm e^{-8\Delta}}{8+k},
		\qquad
		m_C(k,\Delta)=\frac{I_k(\Delta)-m_V(k,\Delta)}8.
	\end{equation}
	For an end-endpoint exponential they are
	$m_V(k,\Delta)=I_{k-8}(\Delta)$ and the same formula for $m_C$.
	The denominators in \eqref{eq:angular-transfer-integrals} are nonzero
	for the two chosen pairs $(c,q)$.
	The additional energy error terms are exactly
	\begin{equation}\label{eq:angular-transfer-errors}
		e_V=\mu\frac{m_V(k,\Delta)-m_V(0,\Delta)}k,
		\qquad e_C=\mu\frac{m_C(k,\Delta)-m_C(0,\Delta)}k.
	\end{equation}
	The errors in \eqref{eq:angular-transfer-errors} are integrals of
	$\mu I_k$ against the nonnegative kernels $K_V$ and $K_C$.
	Since $I_k(t)$ is nonnegative and increasing for $t\ge0$ even when $k<0$,
	both errors are nondecreasing in $\Delta$. For the start-endpoint
	$K_V$ integral, change variables to $\Delta-t$ before applying this
	monotonicity. Hence the upper endpoint of
	\eqref{eq:hyperbolic-distance-enclosure} gives uniform upper bounds.
	The direct forcing-propagation error term is $\mu I_k(\Delta)$ and has the
	same monotonicity.
	
	Substitute \eqref{eq:angular-forcing-endpoints} into the variation-of-constants
	formulas \eqref{eq:radial-forcing-slope-transfer} and
	\eqref{eq:radial-forcing-value-transfer}. The resulting bounds for
	$C'(x_2)$ and $C(x_2)-C(x_1)$ have the coefficients in
	\eqref{eq:angular-transfer-integrals} and \eqref{eq:angular-transfer-errors}.
	Dividing by $\varepsilon_n$ gives the normalized linear inequalities.
	If the angular-energy estimate includes a term involving $\sigma_n$,
	its coefficient is multiplied by $e_V$, $e_C$, or $\mu I_k(\Delta)$,
	according to whether the inequality bounds the slope, value, or forcing.
	
	\subsection{Initial bounds for the radial inequalities}
	\label{sec:fnd-sources}
	
	Throughout this subsection, $n\ge N\ge300$, $0<D\le2.001$, and the input
	rotation and $\alpha\in\mathbb T$ are chosen by the prefix fit.
	Retain the fitted vector $v_i$ and its squared norm $E_f$ from
	Section~\ref{sec:fnd-prefix-fit}. Put $\gamma=\alpha^2$ and
	$\delta_j=j-\operatorname{Re}(\overline\gamma a_j)$.
	On each parameter region, let $e,t,\ell$ be verified constants satisfying
	$E_f\le eD$, $T_n\le tD$, and $nL_n\le\ell D$.
	For $s>0$, put $\mathcal W_s=\sum_{j=1}^{\infty}j\delta_jr_s^{j-1}$.
	For a chosen inner parameter $b$, write $Z_b=\mathcal W_b/(n^2D)$.
	A prime on a sum over $j$ indicates the restriction $j\equiv n\pmod2$.
	By \eqref{eq:bieberbach}, $\delta_j\ge0$.
	
	\subsubsection{The finite reflection sum}
	
	\begin{lem}\label{lem:fnd-reflection-source}
		If $0<b/N\le1$ and $r=\mathrm e^{-b/n}$, then
		\begin{equation}\label{eq:reflection-source-bound}
			\frac1{2n^2D}\sideset{}{'}\sum_{j=1}^{n}jr^{j-1}
			\sum_{i=0}^{j-1}|v_i-\overline{v_{j-1-i}}|^2
			\le \frac{e}{b^2}
			\left[\frac{727}{1000}+\left(\frac{39}{10}+\frac bN\right)\frac bN\right].
		\end{equation}
	\end{lem}
	
	\begin{proof}
		Set $d=b/n$, $a=5/12$, and $w_i=(1+adi)\mathrm e^{-di}$.
		After expanding the square, extend its nonnegative majorant to all
		$i,j\ge0$ of the required parity. The resulting form has diagonal
		row sum $\sum_j(i+j+1)\mathrm e^{-d(i+j)}$ and off-diagonal kernel
		$(i+j+1)\mathrm e^{-d(i+j)}$. For a symmetric nonnegative matrix
		$(K_{ij})$, the inequality
		$2|v_i v_j|\le |v_i|^2w_j/w_i+|v_j|^2w_i/w_j$ gives the weighted
		Schur bound $\|K\|\le\sup_i w_i^{-1}\sum_j K_{ij}w_j$,
		first on finitely supported vectors and then by density.
		After multiplication by $d^2$ the bound here is
		\begin{equation}\label{eq:reflection-schur-bound}
			\sup_{x\ge0}\left[
			\frac12(1+x)\mathrm e^{-x}
			+\frac{(1/4+a/8)x+(1/8+a/8)}{1+ax}\right]
			+(3/2+d+1/a)d.
		\end{equation}
		Here each parity has mesh $2d$. The error between its rectangular sum
		and one half of the integral is bounded by $d$ times total variation.
		The diagonal error, including the $+1$ in $i+j+1$, is at most
		$(3/2+d)d$, since $\mathrm e^{-x}(x+3/2+d)\le3/2+d$.
		For the off-diagonal sum, the functions
		$(1+ay)\mathrm e^{-2y}$ and $y(1+ay)\mathrm e^{-2y}$ have total
		variations at most one. Its remaining numerator is bounded by
		$x+d+1+1/4+a/8\le x+1/a$ when $d\le1$; division by $1+ax$
		gives the error $d/a$.
		
		We verify that the continuous supremum in \eqref{eq:reflection-schur-bound}
		is at most $727/1000$.
		Use $\mathrm e^x\ge\sum_{j=0}^4x^j/j!$ and clear the positive
		factor $1+5x/12$. The required polynomial is
		\begin{equation}\label{eq:reflection-polynomial}
			P(x)=\frac{x^5}{28800}+\frac{2213x^4}{96000}
			+\frac{6629x^3}{72000}+\frac{1619x^2}{24000}
			-\frac{1891x}{12000}+\frac{599}{12000}.
		\end{equation}
		From \eqref{eq:reflection-polynomial}, for $x\ge0$ we have
		$P''(x)\ge1619/12000>134/1000$,
		$P(1/2)=361/384000$, and $P'(1/2)=-21971/2304000$.
		Consequently
		$P(x)\ge P(1/2)+P'(1/2)(x-1/2)+(67/1000)(x-1/2)^2>0$;
		the minimum of this quadratic is
		$854719511/1422655488000$.
		Since $d\le b/N$ and $\sum_{i=0}^{n-1}|v_i|^2=E_f\le eD$,
		\eqref{eq:reflection-schur-bound} gives \eqref{eq:reflection-source-bound}.
	\end{proof}
	
	For $0<s<N$, summing the geometric series on each parity gives
	\begin{equation}\label{eq:reflection-parity-moment}
		\frac1{n^3}\sideset{}{'}\sum_{j=1}^{\infty}j^2r_s^{j-1}
		\le m_s:=\frac1{[s(1-s/(2N))]^3}+\frac1{2N^3}.
	\end{equation}
	Indeed, the larger of the two parity sums is at most one half of
	$(1+r_s)/(1-r_s)^3+1$, and
	$1-r_s\ge(s/n)(1-s/(2N))$.
	Put $p_s=p_s(N)$, with the notation of
	Lemma~\ref{lem:finite-prefix-weighted}. Its weighted estimate gives
	$\sideset{}{'}\sum_{j=1}^{n}jT_jr_s^{j-1}\le p_s n^2T_n$.
	Combining \eqref{eq:reflection-source-bound},
	\eqref{eq:reflection-parity-moment}, and \eqref{eq:weighted-prefix-bounds}
	gives
	\begin{equation}\label{eq:fixed-phase-prefix-bound}
		\frac1{n^2D}\sideset{}{'}\sum_{j=1}^{n}j\delta_jr_s^{j-1}
		\le p_st+m_s\ell+\frac{e}{s^2}
		\left[\frac{727}{1000}+\left(\frac{39}{10}+\frac sN\right)\frac sN\right].
	\end{equation}
	Indeed, for $j\le n$, expansion of the coefficient convolution gives
	\begin{equation}\label{eq:fixed-phase-reflection-identity}
		\delta_j=d_j+\frac12\sum_{i=0}^{j-1}|v_i-\overline{v_{j-1-i}}|^2.
	\end{equation}
	Since $d_j=j(1-\mathrm e^{-L_j-T_j/j})\le T_j+jL_n$ for $j\le n$,
	inserting \eqref{eq:fixed-phase-reflection-identity} proves
	\eqref{eq:fixed-phase-prefix-bound}. The identity \eqref{eq:fixed-phase-reflection-identity} is valid for
	$j>n$ if $v_i=\bar\alpha c_i-1$ is extended to all $i\ge0$.
	We use that extension only in the tail comparison; $E_f$ remains the
	sum of the first $n$ squared moduli.
	
	\subsubsection{Comparison of the two coefficient tails}
	
	\begin{lem}\label{lem:fnd-tail-source}
		Let $b>c>1$, $b-c\ge1$, $b<N$, and $y>1$. Put
		$\rho=\mathrm e^{c-b}$, $u_0=2.001/N$, and
		$\psi(x)=x\log x/(x-1)$, with $\psi(1)=1$.
		Define
		\begin{equation}\label{eq:tail-source-constants}
			I_s=\frac{\mathrm e^{-s}}2\left[
			\frac{1+1/N}{s(1-s/N)}+\frac1{s^2(1-s/N)^2}\right],\qquad
			m=\frac{c\,\mathrm e^{2b/N}}{b[1-\mathrm e^{-c(1-2/N)}]},
		\end{equation}
		\begin{equation}\label{eq:tail-source-multiplier}
			q=\rho\max\left\{
			\sqrt{(c/b)\mathrm e^{2b/N}}
			\psi\left(\frac{1+1/N+1/(2c)}{1-u_0}\right),\ ym,\ \rho\right\},
			\quad
			\varepsilon=\left(1+\frac1{y-1}\right)
			(\sqrt{I_b}+\sqrt{\rho mI_c})^2+2I_b.
		\end{equation}
		For either fixed parity,
		\begin{equation}\label{eq:tail-source-bound}
			\sideset{}{'}\sum_{j=n+1}^{\infty}j\delta_jr_b^{j-1}
			\le q\sideset{}{'}\sum_{j=n+1}^{\infty}j\delta_jr_c^{j-1}
			+\varepsilon n^2E_f.
		\end{equation}
	\end{lem}
	
	\begin{proof}
		Use the extension of \eqref{eq:fixed-phase-reflection-identity} to $j>n$.
		For $j>n$, since $A_j\ge A_n\ge n-D$, the definition of $L_j$ gives
		$d_j\le T_j+jL_j\le\psi(j/(n-D))d_j$.
		The function $\psi$ is increasing and concave, as is clear from
		$\psi(x)=\int_0^1x/[1+(x-1)t],dt$.
		
		For a Legendre mode in Lemma~\ref{lem:fnd-legendre}, let $j_0$ be its
		first nonzero index in this tail and parity. The successive weights
		$w_j=jB_{j-1,l}$ satisfy
		$w_{j_0+2v}/[4^{-v}\binom{2v}{v}]$ increasing in $v$.
		Indeed, the ratio of successive weights from the proof of Lemma~\ref{lem:fnd-legendre} is at least
		$(2v+1)/(2v+2)$. The same assertion holds for $w_j=j^2L_j$ because
		$L_j$ increases. To compare the linear tails, apply the covariance inequality for
		oppositely ordered sequences and Jensen's inequality for $1/x$.
		The ratio for a mode starting at $j_0$ is bounded above by
		\begin{equation}\label{eq:tail-linear-ratio}
			\mathrm e^{-(b-c)(j_0-1)/n}
			\sqrt{\frac{1-r_c^2}{1-r_b^2}}
			\psi\left(\frac{j_0+r_c^2/(1-r_c^2)}{n-D}\right).
		\end{equation}
		More explicitly, use reference weights proportional to
		$4^{-v}\binom{2v}{v}r_c^{2v}/\psi((j_0+2v)/(n-D))$.
		The ratio of the actual weights to the reference weights increases, whereas
		$\psi((j_0+2v)/(n-D))\mathrm e^{-2(b-c)v/n}$ decreases.
		The decrease of the additional factor follows from $\psi'/\psi\le1/2$ and
		$b-c\ge1$. The generating function $(1-z)^{-1/2}$ evaluates its
		mean index. In passing to \eqref{eq:tail-linear-ratio}, use
		$1/\mathbb E(1/\psi)\le\mathbb E\psi\le\psi(\mathbb E j/(n-D))$,
		where the expectation is with respect to the normalized central-binomial
		geometric weights.
		The right-hand side of \eqref{eq:tail-linear-ratio} decreases with $j_0\ge n+1$.
		Substitution of $j_0=n+1$ and
		$r_c^2/(1-r_c^2)\le n/(2c)$ gives the first term in $q$.
		
		For the reflection term in \eqref{eq:fixed-phase-reflection-identity},
		write the two indices as $i$ and $j-1-i$. Split the sum according to
		whether both indices are below $n$, both are at least $n$, or exactly
		one is below $n$.
		The first contribution is at most $2I_b n^2E_f$; for each fixed low
		index, its incident weight starts at total index at least $n$.
		The high--high ratio is at most $\rho^2$.
		For a fixed high index, the mixed-weight ratio is at most $\rho m$:
		removing the increasing factor $i+j+1$ can only increase this ratio,
		and the remaining finite geometric sum gives $m$ in \eqref{eq:tail-source-constants}.
		The incident weight at either radius is at most $n^2I_s$.
		Replace the low coefficient first by its fitted constant and then
		restore it at the other radius. Let $R_s$ denote the mixed contribution to the reflection sum at $r_s$.
		The triangle inequality in the weighted Euclidean norm gives
		\begin{equation}\label{eq:tail-mixed-reflection}
			\sqrt{R_b}\le\sqrt{\rho mR_c}
			+n\sqrt{E_f}(\sqrt{I_b}+\sqrt{\rho mI_c}).
		\end{equation}
		Squaring \eqref{eq:tail-mixed-reflection} by Young's inequality with
		coefficients $y$ and $1+1/(y-1)$, and adding the low--low and high--high
		bounds, gives \eqref{eq:tail-source-bound}.
	\end{proof}
	
	The parameters $(b,c)$ in \eqref{eq:tail-source-bound} are
	$(10,5.25)$, $(11,6)$, or $(10,6)$; each satisfies the hypotheses of
	Lemma~\ref{lem:fnd-tail-source} for $N\ge300$. For a sum over all indices rather than a fixed parity, the incident
	weights in the proof of \eqref{eq:tail-source-bound} are bounded by
	$2n^2I_s$; consequently the same bound holds with $I_s$ replaced by $2I_s$.
	
	\subsubsection{A bound that uses no logarithmic source estimate}
	
	\begin{lem}\label{lem:fnd-absolute-seed}
		If $r_s\ge1/2$, then
		\begin{equation}\label{eq:absolute-radial-seed}
			1-|f'(r_s)/k'(r_s)|
			\le2\sqrt{\frac{esD}{2n}}+\frac{esD}{2n}
			+2\mathrm e^{-s}\left[1+\frac{2s+s^2}{1+r_s}\right].
		\end{equation}
	\end{lem}
	
	\begin{proof}
		In the first $n$ coefficients of $f'$, expand
		$c_i=\alpha(1+v_i)$. After division by $k'(r)$, the norm squared of
		the full linear coefficient vector is
		\[
		\frac{(1-r)(1+2r+4r^2+2r^3+r^4)}{(1+r)^5}\le\frac{1-r}{2}
		\quad(r\ge1/2).
		\]
		The matrix of the absolute quadratic majorant is
		$((i+j+1)r^{i+j}/k'(r))_{i,j\ge0}$.
		Its positive eigenvalue is
		$(1-r)[1+r^2+\sqrt{1+6r^2+r^4}]/[2(1+r)^3]\le(1-r)/2$.
		The scalar bounds follow by clearing positive denominators (and squaring
		the square-root inequality) for $r\ge1/2$. Restricting to the first $n$
		coefficients does not increase either norm.
		Cauchy--Schwarz bounds the linear and quadratic terms by
		$2\sqrt{E_f(1-r)/2}$ and $E_f(1-r)/2$, respectively.
		By \eqref{eq:bieberbach}, the remaining coefficients satisfy $|a_j|\le j$.
		Summing the geometric tail gives
		\begin{equation}\label{eq:absolute-seed-tail}
			\frac1{k'(r)}\sum_{j=n+1}^{\infty}j^2r^{j-1}
			=r^n\left[1+\frac{2n(1-r)+n^2(1-r)^2}{1+r}\right].
		\end{equation}
		The omitted coefficients of $f'$ and of $\gamma k'$ together contribute
		at most twice \eqref{eq:absolute-seed-tail}. Since $r_s^n=\mathrm e^{-s}$,
		$1-r_s\le s/n$, and $E_f\le eD$, \eqref{eq:absolute-radial-seed} follows.
	\end{proof}
	
	Apply \eqref{eq:absolute-radial-seed} at each chosen starting radius
	and transport the derivative-deficit bound using
	\eqref{eq:radial-concavity-origin} or \eqref{eq:radial-concavity-secant}.
	If the smallest resulting upper bound for $B$ is $v<1$, then
	$K\le-\log(1-v)$.
	The finite set of radii satisfies $s\le18$ and $N\ge300$, so
	$r_s\ge\mathrm e^{-18/300}>1/2$.
	
	\subsubsection{The interval $n^{-2}\le D\le0.02$}
	
	Assume $e\le1.65$. Lemma~\ref{lem:fnd-prefix-basic} gives
	$j-A_j\le D+2\sqrt{jX}\le D+2\sqrt{jD}$.
	The reflection square in $\delta_j$ is at most $2E_f\le3.3D$.
	By \eqref{eq:fixed-phase-reflection-identity},
	$\delta_j\le2\sqrt{jD}+4.3D\le2\sqrt{jD}+5.4D$ for $j\le n$.
	We retain the larger constant $5.4$ used in the verification.
	For every $a>0$,
	$\sum_{j=1}^{\infty}j^a\mathrm e^{-dj}\le
	\mathrm e^d\Gamma(a+1)d^{-a-1}$, by integrating on $[j,j+1]$.
	Put $\rho=\mathrm e^{c-b}$ and take $\kappa_{\rm all}$ from
	\eqref{eq:fixed-phase-all-multiplier}. Since $\delta_j\ge0$,
	$\sum_{j=n+1}^{\infty}j\delta_jr_b^{j-1}\le\rho\mathcal W_c$.
	Using \eqref{eq:fixed-phase-all-transfer}, we obtain
	$(1-\rho\kappa_{\rm all})\mathcal W_b\le\sum_{j=1}^n j\delta_j r_b^{j-1}$.
	Whenever $1-\rho\kappa_{\rm all}>0$, the integral bound for the last sum,
	$2\Gamma(5/2)<2.68$, and the formula for $k'$ give
	\begin{equation}\label{eq:radial-source-rough}
		\frac{\mathcal W_b}{k'(r_b)}
		\le v_b:=\frac{\mathrm e^{2b/N}
			[2.68\sqrt{bD/n}+5.4bD/n]}
		{(1+r_b)(1-\rho \kappa_{\rm all})}.
	\end{equation}
	In the range $n^{-2}\le D\le0.02$ we use $(b,c)=(10,5.25)$.
	For the outer radius, \eqref{eq:fixed-phase-all-transfer} and
	$k'(r_b)/k'(r_c)\le(c/b)^3\mathrm e^{3b/N}$ give
	$\mathcal W_c/k'(r_c)\le v_c=\kappa_{\rm all}(c/b)^3\mathrm e^{3b/N}v_b$.
	In upper bounds evaluate $D/n$ at $0.02/N$ and $r_s$ at
	$\mathrm e^{-s/N}$. When $v_s<1$, set
	$K_s=-\log(1-v_s)$, $a_s=K_s/v_s$, and
	$Q_s=\exp(2\sqrt{K_s\log N})$.
	Inequality \eqref{eq:overview-radial-energy}, followed by
	$-\log(1-x)\le a_sx$ for $0\le x\le v_s$, gives
	$E(r_s)\le a_s\mathcal W_s/k'(r_s)$.
	Cauchy--Schwarz in $G(-r_s)$ and $G'(-r_s)$ gives
	\begin{equation}\label{eq:radial-source-negative}
		\frac{|k'(-r_s)-\operatorname{Re}(\overline\gamma f'(-r_s))|}{n^2D}
		\le S_s+J_s\sqrt{Z_b},
	\end{equation}
	where $\kappa_b=1$, $\kappa_c=\kappa_{\rm all}$ and
	$S_s=s(1+Q_s)/[N(1+\mathrm e^{-s/N})^3]$,
	$J_s=2Q_s\sqrt{a_s\kappa_s\,s/N}/(1+\mathrm e^{-s/N})^{5/2}$.
	To verify the uniformity of \eqref{eq:radial-source-negative}, note that
	$\mathcal W_s/k'(r_s)\le v_s(n)\le(N/n)^{1/2}v_s(N)$ by
	\eqref{eq:radial-source-rough} and the definition of $v_c$, using
	$D\le0.02$. Convexity of $-\log(1-z)$ and its value at zero give
	$K(r_s)\le(N/n)^{1/2}K_s$, where $K_s$ is computed at $N$.
	Since $\log n/\sqrt n$ decreases for $n\ge300$,
	$K(r_s)\log n\le K_s\log N$. Hence
	$|e^{2G(-r_s)}|\le Q_s$. In the bound for the negative-radius derivative,
	the denominators of the constant and square-root terms before using
	$D\ge n^{-2}$ are $n^3D$ and $n^{3/2}\sqrt D$, respectively.
	Replacing them by $N$ and $\sqrt N$ gives the stated $S_s$ and $J_s$.
	
	Let $p$ be the right-hand side of \eqref{eq:fixed-phase-prefix-bound}
	at $s=b$, and take $q,\varepsilon$ from \eqref{eq:tail-source-multiplier}
	for the chosen $(b,c,y)$. For the required parity, the sum equals
	one half of the sum or difference of the full sums at $r_s$ and $-r_s$.
	Combining \eqref{eq:tail-source-bound}, \eqref{eq:fixed-phase-all-transfer},
	and \eqref{eq:radial-source-negative} yields
	\begin{equation}\label{eq:radial-source-positive-deficit}
		(1-q\kappa_{\rm all})Z_b\le2[(1-q)p+\varepsilon e]
		+S_b+qS_c+(J_b+qJ_c)\sqrt{Z_b}.
	\end{equation}
	When $1-q\kappa_{\rm all}>0$, the larger root of the quadratic inequality
	\eqref{eq:radial-source-positive-deficit} bounds $\sqrt{Z_b}$.
	The finite calculation checks this positivity and the logarithm domains
	before using the bound.
	
	\subsubsection{The even branch with $0<D<n^{-2}$}
	
	Assume $n$ is even and $e\le1.65$. Use
	\eqref{eq:radial-source-rough} with $\varepsilon_n\le N^{-3}$
	and $(b,c)=(11,6)$. The resulting bound $v_b$ is checked to be less than $1$.
	Take $p$ from \eqref{eq:fixed-phase-prefix-bound} at $s=b$, and use
	$q,\varepsilon$ from \eqref{eq:tail-source-multiplier} for the chosen $y>1$.
	Set $a_b=-\log(1-v_b)/v_b$ and
	$Q_b=\exp(2\sqrt{-\log(1-v_b)\log N})$.
	For the uniform estimates, write $r_0=\mathrm e^{-b/N}$;
	the actual differentiation point remains $r_b=\mathrm e^{-b/n}$.
	For the alternating derivative sum, choose
	\begin{equation}\label{eq:even-source-cutoffs}
		\lceil 0.005n\rceil\le i\le\lfloor 0.105n\rfloor-1,
		\qquad K_0=\lceil 0.89n\rceil.
	\end{equation}
	There are at least $mn$ admissible indices in \eqref{eq:even-source-cutoffs},
	where $m=0.1-2/N$, and
	$i+K_0<n$ for $n\ge300$.
	For $1\le j<n$, define $\widetilde v_j=(j/A_j)\overline\alpha c_j-1$; the discrete Hardy inequality
	and $A_j/j\ge(1-\sqrt{E_f})^2$ give
	$\|\widetilde v\|_2\le C_{\rm H}\sqrt{E_f}$, where
	$C_{\rm H}=5/(1-\sqrt{1.65}/N)^2$.
	Indeed $d_j/j\le2j^{-1}\sum_{i=0}^{j-1}|v_i|$ and the Hardy operator has
	norm two, so the two contributions have norms at most
	$\sqrt{E_f}$ and $4\sqrt{E_f}$ before division by
	$(1-\sqrt{E_f})^2$.
	
	Put $u_0=N^{-3}$,
	$R=[1+u_0/(1-u_0)+\sqrt{2u_0/(1-u_0)+(u_0/(1-u_0))^2}]
	(1+1/(0.005N))$ and $w_b=[2b(1-b/N)]^{-1}$.
	Lemma~\ref{lem:fnd-lm-increments} gives
	$\sum_{j\ge0.005n}^{n-1}R_j/j^2
	\le(1+1/(0.005N))L_n\le R L_n$.
	
	For the indices in \eqref{eq:even-source-cutoffs}, the expression
	$t_k-(1+\widetilde v_{i+k})(1+\overline{v_i})$ is the $i$th residual in
	$R_{i+k}$. Average this expression multiplied by $(-r_b)^{k-1}$
	over the admissible $i$ and sum over $1\le k\le K_0$.
	Cauchy--Schwarz bounds the squared residual by the product of
	$\sum_{j\ge0.005n}^{n-1}R_j/j^2\le RL_n$ and the moment
	$Mn^3w_b(0.105^2+0.210w_b+2w_b^2)$, divided by $M^2$, where $M$ is the
	number of admissible $i$. Indeed, $1/(1-r_b^2)\le nw_b$ and
	$i\le0.105n$, so the three geometric moments
	$\sum_{k=1}^{\infty}r_b^{2(k-1)}$,
	$\sum_{k=1}^{\infty}kr_b^{2(k-1)}$, and
	$\sum_{k=1}^{\infty}k^2r_b^{2(k-1)}$ are at most $nw_b$, $n^2w_b^2$,
	and $2n^3w_b^3$, respectively. Expanding $(i+k)^2=i^2+2ik+k^2$ gives the bound for the moment. Since $M\ge mn$ and $L_n\le\ell D/n$,
	dividing the squared residual bound by $nD/b$ gives the contribution
	$Rbw_b(0.105^2+0.210w_b+2w_b^2)\ell/m$.
	The two linear terms are bounded by $C_{\rm H}\sqrt{nE_f}/(mn)$ and
	$\sqrt{E_f/(mn)}$, since every partial alternating geometric sum has
	modulus at most one. The quadratic term is at most
	$C_{\rm H}E_f/[mn(1-r_b)]$.
	Expanding $(1+\widetilde v_{i+k})(1+\overline{v_i})-1$ into its linear
	and quadratic terms and adding the tail $k>K_0$ gives
	\begin{equation}\label{eq:even-source-alternating}
		\frac{|G'(-r_b)|}{\sqrt{nD/b}}
		\le\sqrt{R_0\ell}+L_0+\sqrt{R_1 Z_b},
	\end{equation}
	where
	\[
	R_0=Rbw_b(0.105^2+0.210w_b+2w_b^2)/m,
	\quad
	L_0=\frac{\sqrt{be}}N(C_{\rm H}/m+1/\sqrt m)
	+\frac{C_{\rm H}e}{m(1-b/(2N))N\sqrt{bN}},
	\]
	\begin{equation}\label{eq:even-source-tail}
		R_1=\frac{a_bb^2\mathrm e^{-0.89b+b/N}(1+0.89b)}
		{r_0(1+r_0)}.
	\end{equation}
	For the tail, the exact sum is
	$\sum_{k>K_0}kr_b^{k-2}=r_b^{K_0-1}[1+K_0(1-r_b)]/(1-r_b)^2$.
	The product $r_b^{K_0-1}[1+K_0(1-r_b)]$ decreases with $K_0$. Since $K_0\ge0.89n$ and
	$1-r_b\ge(b/n)\sqrt{r_b}$, this gives \eqref{eq:even-source-tail}.
	The inequality $K_0\ge0.89n$ uses the ceiling in \eqref{eq:even-source-cutoffs}.
	
	The distortion theorem gives $|f'(-r_b)/k'(-r_b)|\ge1$. With
	$X_-=-2r_bG'(-r_b)/\tau_b$, expansion of a square gives
	\begin{equation}\label{eq:even-source-square}
		1-\operatorname{Re}(\overline\gamma f'(-r_b)/k'(-r_b))
		\le\tfrac12|1+X_- -\gamma\mathrm e^{2\overline{G(-r_b)}}|^2.
	\end{equation}
	Combining \eqref{eq:even-source-alternating} and
	\eqref{eq:even-source-square} with $|1-\gamma|\le2\sqrt{E_f}$ gives
	$[k'(-r_b)-\operatorname{Re}(\overline\gamma f'(-r_b))]/(n^2D)
	\le(a+k\sqrt{Z_b})^2$, with
	\begin{equation}\label{eq:even-source-square-constants}
		d^2=\frac2{b^2(1-b/(2N))(1+r_0)},\quad
		w^2=\frac b{2N^3(1+r_0)^3},\quad
		C_E=\frac{a_bb^3}{N(1+r_0)},
	\end{equation}
	\begin{equation}\label{eq:even-source-quadratic-constants}
		a=d(\sqrt{R_0\ell}+L_0)+2w\sqrt e,
		\qquad k=d\sqrt{R_1}+2wQ_b\sqrt{C_E\log N}.
	\end{equation}
	At the outer radius, the monotonicity of $H(x)/(1-\mathrm e^{-8x})$ in
	Lemma~\ref{lem:fnd-radial-concavity}, together with $H\le B$, gives
	$\operatorname{Re}(\overline\gamma f'(-r_c))-k'(-r_c)
	\le R_-\mathcal W_b$, where
	$R_-=(b/c)^3\mathrm e^{b/(2N)}/[1-(b/(2N))^4]$.
	Indeed, the left-hand side is at most $k'(r_c)H(x_c)$, and
	$H(x_b)\le B(x_b)\le\mathcal W_b/k'(r_b)$.
	Use $k'(r_c)/k'(r_b)\le(b/c)^3\mathrm e^{b/(2N)}$ and
	$\mathrm e^{-8x_b}\le(b/(2N))^4$. Substitution into
	\eqref{eq:tail-source-bound}, using \eqref{eq:fixed-phase-prefix-bound}
	and \eqref{eq:fixed-phase-all-transfer}, yields
	\begin{equation}\label{eq:even-source-final}
		[1-q(\kappa_{\rm all}+R_-)-k^2]Z_b
		\le2ak\sqrt{Z_b}+2[(1-q)p+\varepsilon e]+a^2.
	\end{equation}
	The larger root of \eqref{eq:even-source-final}, viewed as a quadratic
	inequality in $\sqrt{Z_b}$, bounds the initial energy. The finite
	calculation checks $1-q(\kappa_{\rm all}+R_-)-k^2>0$.
	
	\subsubsection{The odd branch with $0<D<n^{-2}$}
	
	Assume $n$ is odd and $e\le1.65$. At $(b,c)=(10,6)$, use $q,\varepsilon$ from
	\eqref{eq:tail-source-multiplier} for the chosen $y>1$, and take $p$ from
	\eqref{eq:fixed-phase-prefix-bound} with $t,\ell\le(1-2.001/N)^{-1}$.
	Combining \eqref{eq:tail-source-bound} with the odd-sum comparison
	\eqref{eq:fixed-phase-odd-transfer} yields
	\begin{equation}\label{eq:odd-source-prefix-tail}
		C_{\rm odd}=\frac{(1-q)p+\varepsilon e}{1-q\kappa_{\rm odd}},\qquad
		\sum_{\substack{j\ge1\\j\ {\rm odd}}}j\delta_jr_b^{j-1}\le C_{\rm odd}n^2D.
	\end{equation}
	The calculation checks $1-q\kappa_{\rm odd}>0$.
	Write $A_s=A(x_s)$. By \eqref{eq:fixed-phase-odd-deficit} and
	\eqref{eq:radial-concavity-origin}, $A_s$ satisfies
	$A_s\le C/n^3$ for every $h\le s\le s_{\max}$, where
	\begin{equation}\label{eq:odd-source-A-constant}
		C=\frac{2b^3C_{\rm odd}}{(1+\mathrm e^{-b/N})
			[1-(13/8)(b/(2N))^{5/2}]}(b/h)^{5/2}.
	\end{equation}
	In the finite verification, $h\ge1.75$ and $s_{\max}\le24$.
	We next convert the upper bound for $A_s$ into one for $K(r_s)$ in the
	fitted direction.
	
	Set $A_0=C/N^3$. The starting calculation verifies
	\begin{equation}\label{eq:odd-source-initial-check}
		-\log((1-A_0)/2)<0.71,
		\qquad 0.71<\mathrm e^{-s_{\max}/N}(2-2\sqrt{1.65}/N)^2.
	\end{equation}
	By \eqref{eq:two-radius-deficit}, the sum of the derivative moduli is at least
	$(1-A_0)k'(r_s)$, so one endpoint is at least half this amount.
	If that endpoint were negative, \eqref{eq:overview-radial-energy} applied
	to $-f(-z)$ would give
	$r_s|c_1+1|^2<0.71$. This contradicts
	$|c_1-1|\le2\sqrt{E_f}\le2\sqrt{1.65}/n$.
	Thus the positive endpoint is the larger one, and $K_s:=K(r_s)<0.71$.
	
	Put $a=s_{\max}/(2N)$ and choose
	$\beta=\max\{0.6,2\sqrt{0.71/\log N}\}<0.70$.
	Cauchy--Schwarz gives
	\begin{equation}\label{eq:odd-source-negative-amplitude}
		\tau_s^4|f'(-r_s)/k'(-r_s)|
		\le\mathrm e^{2\sqrt{K_s\log n}}\tau_s^2(\sqrt{K_s}+\tau_s^2).
	\end{equation}
	Consequently a first uniform bound is
	\begin{equation}\label{eq:odd-source-initial}
		K^{(0)}=-\log[1-A_0-N^\beta a^2(\sqrt{0.71}+a^2)].
	\end{equation}
	Starting with \eqref{eq:odd-source-initial}, iterate four times the increasing map
	\begin{equation}\label{eq:odd-source-update}
		K^{(j+1)}=-\log[1-A_0
		-\mathrm e^{2\sqrt{K^{(j)}\log N}}
		a^2(\sqrt{K^{(j)}}+a^2)].
	\end{equation}
	The positivity of the logarithm arguments is checked at each iteration.
	For clarity, the bound in \eqref{eq:odd-source-initial} is evaluated at
	$n=N$. Before taking the logarithm, the subtracted quantity at an
	arbitrary $n\ge N$ is bounded by $(N/n)^{2-\beta}$ times its value at
	$N$. The function $-\log(1-z)$ is convex and vanishes at zero, so the
	same factor bounds $K_s$ relative to $K^{(0)}$. Because
	$(N/n)^{2-\beta}\log n\le\log N$ for the stated range of $\beta,N$,
	$K_s\log n\le K^{(0)}\log N$. Each application of
	\eqref{eq:odd-source-update} then has the factor $(N/n)^2$ in place of
	$(N/n)^{2-\beta}$: use $A_s\le C/n^3$ and $\tau_s\le aN/n$ in
	\eqref{eq:odd-source-negative-amplitude}. This proves inductively
	$K_s\le K^{(j)}$ and $K_s\log n\le K^{(j)}\log N$ for $0\le j\le4$.
	
	Write $\varepsilon=K^{(4)}$, $c_\varepsilon=1-\varepsilon/2$, and
	$Q=\mathrm e^{2\sqrt{\varepsilon\log N}}$. The bound in \eqref{eq:odd-source-update}
	also gives $\varepsilon\le1/4$.
	Indeed, \eqref{eq:odd-source-initial-check} implies $A_0<0.017$; with $N\ge300$,
	$s_{\max}\le24$, and $\beta<0.70$, it gives $K^{(0)}<0.1$.
	The update maps $[0,0.1]$ into $[0,0.02]$, using the maximum at $N=300$
	of $N^{-2}\exp(2\sqrt{0.1\log N})$.
	The odd case of \eqref{eq:cone-paired} then gives
	\begin{equation}\label{eq:odd-source-energy}
		E(r_s)+2c(r_s)\sum_{\substack{j\ge1\\j\ {\rm odd}}}jT_jr_s^{j-1}
		\le\frac{A_s}{(1-\delta)c_\varepsilon},
	\end{equation}
	where
	\begin{equation}\label{eq:odd-source-energy-error}
		\delta=a^4+\frac12(Q/c_\varepsilon-1)
		+\frac Q{c_\varepsilon}(2a^4\log N+2a^2\sqrt{\log N})
		+(2\sqrt{\log N}+2)(2a^4\sqrt{\log N}+a^2).
	\end{equation}
	Indeed $(1-\sqrt\varepsilon)^{-1}\le2$ and $(2c_\varepsilon)^{-1}\le1$, so $\delta$ in \eqref{eq:odd-source-energy-error} is at least
	$1-\alpha_o$ in \eqref{eq:cone-lower-constants}. The finite calculation
	verifies $\delta<1$. In addition,
	\begin{equation}\label{eq:odd-source-phase}
		\operatorname{Re}(\overline\gamma f'(r_s)/k'(r_s))
		\ge1-2\sqrt{1.65}/N-(Q-1)-Q\sqrt\varepsilon.
	\end{equation}
	This follows by writing $f'(r_s)/k'(r_s)=\mathrm e^{2G(r_s)}(1+X_+)$
	and using $|1-\gamma|\le2\sqrt{E_f}$.
	The bounds \eqref{eq:odd-source-update}, \eqref{eq:odd-source-energy},
	and \eqref{eq:odd-source-phase} provide the initial logarithmic,
	energy, and fixed-phase estimates for odd $n$.
	
	\subsubsection{An initial bound from function values}
	
	The unweighted estimate in Lemma~\ref{lem:finite-prefix-weighted},
	with $p_s^{(0)}=p_s^{(0)}(N)$, gives
	$\sideset{}{'}\sum_{j=1}^{n}T_jr_s^{j-1}\le p_s^{(0)}nT_n$.
	Put $\tau=(1-r_s)/(1+r_s)$,
	$\tau_0=s/(2N)$, and $q=\mathrm e^{-s}$.
	The geometric coefficients $\pi_i=(1-r_s)r_s^i$ have total mass one.
	With $S_\pm=\overline\alpha\mathrm e^{G(\pm r_s)}$, put $L_+=1-\operatorname{Re}S_+$. We derive two upper bounds for $L_+$.
	
	First, the prefix has uniform mean
	$\operatorname{Re}(n^{-1}\sum_{i<n}v_i)=-(n-A_n+E_f)/(2n)$.
	The norm of the difference between its normalized geometric weights and
	uniform weights is at most $v_s/\sqrt n$, where
	\begin{equation}\label{eq:value-source-weight-variance}
		v_s^2=\frac{s(1+q)}{(1+\mathrm e^{-s/N})(1-q)}-1.
	\end{equation}
	Abel summation with $A_j\le j$ and $A_n\ge n-D$ gives
	$\sum_{i\ge n}\pi_i|c_i|^2\le q(1+s {\varepsilon_n})$.
	It follows that
	\begin{equation}\label{eq:value-source-first}
		L_+\le(1-q)[(1+e){\varepsilon_n}/2+v_s\sqrt{e{\varepsilon_n}}]
		+q(1+\sqrt{1+s{\varepsilon_n}}).
	\end{equation}
	
	Second, let $\epsilon=(-1)^{n-1}$ and
	$E_\pm=\sum_{i\ge0}(1-r_s)(\pm r_s)^i|\overline\alpha c_i-1|^2$.
	The sums defining $E_\pm$ converge by \eqref{eq:overview-classical}.
	To obtain the second bound for $L_+$, expand the squares in $E_\pm$
	and sum the geometric series separately on the two parities. This gives
	\begin{equation}\label{eq:value-source-identity}
		2L_+=2(1-r_s)^2\sideset{}{'}\sum_{j=1}^{\infty}(j-A_j)r_s^{j-1}
		+E_++\epsilon\tau E_-
		-2\epsilon\tau^2(1-\operatorname{Re}S_-).
	\end{equation}
	For $j\le n$ use $j-A_j\le T_j+jL_n$. For $j>n$ use
	$j-A_j\le j-n+D$. The tail square satisfies
	$\sum_{i\ge n}\pi_i|\overline\alpha c_i-1|^2
	\le q(1+\sqrt{1+s{\varepsilon_n}})^2$.
	The exact parity sum of $j$ and the geometric tail then give
	$L_+\le V_0/2+\tau^2(1+|\mathrm e^{G(-r_s)}|)$, where
	\begin{equation}\label{eq:value-source-second-constant}
		\begin{aligned}
			V_0&={\varepsilon_n}[2s^2p_s^{(0)}t+(1+\tau_0^2)\ell+s(1+\tau_0)e]
			\\ &\quad+q\left[\frac4{(1+\mathrm e^{-s/N})^2}
			+2D\tau_0+(1+\tau_0)(1+\sqrt{1+s{\varepsilon_n}})^2\right].
		\end{aligned}
	\end{equation}
	The tail contribution to the first sum in \eqref{eq:value-source-identity} is bounded by $q[4r_s/(1+r_s)^2+2D\tau r_s]$.
	Replacing $r_s$ by its lower bound $\mathrm e^{-s/N}$ in the denominator
	and using $\tau\le\tau_0$ gives the tail contribution in
	\eqref{eq:value-source-second-constant}.
	
	Initially the growth theorem gives
	$\tau^2(1+|\mathrm e^{G(-r_s)}|)\le\tau_0+\tau_0^2$.
	If the minimum of \eqref{eq:value-source-first} and the bound
	$V_0/2+\tau_0+\tau_0^2$ is $l<1$, then $|\mathrm e^{G(r_s)}|\ge1-l$, so
	$V(r_s)\le-2\log(1-l)=:L$ and
	$1-|f'(r_s)/k'(r_s)|\le1-\mathrm e^{-2L}$ by
	Lemma~\ref{lem:fnd-grunsky-radial}.
	The error $\tau^2(1+|\mathrm e^{G(-r_s)}|)$ can be reduced to
	$\tau_0^2[1+\exp(\sqrt{L\log N})]$, since
	$E(r_s)\le V(r_s)\le L$.
	This remains uniform in $n\ge N$ provided $L<16\log N$:
	the logarithmic derivative of $n^{-2}\exp(\sqrt{L\log n})$ is
	$-2+\tfrac12\sqrt{L/\log n}<0$.
	The finite calculation performs three updates, taking the smaller of
	successive valid bounds and checking $L<16\log N$ before each update.
	Finally, \eqref{eq:radial-concavity-origin} and
	\eqref{eq:radial-concavity-secant} transport the resulting derivative
	bound to the desired radius.
	
	\section{Coefficient constraints and terminal comparisons}\label{sec:terminal-group}

	\subsection{Joint constraints on the logarithmic coefficients}
	
	The radial inequalities of Sections~\ref{sec:positive-radial-group}
	and~\ref{sec:terminal-details} constrain the Milin sums and the energy
	$E(r)$ through their common positive representations. In particular,
	the estimates at $r$ and $-r$ distinguish the even and odd Milin sums.
	The coefficient estimates of Section~\ref{sec:coefficient-group}
	control $E_f$, $\sigma_n$, and the phase of $a_n$.
	We supplement the radial constraints with the Grunsky inequalities
	and Baernstein's integral means theorem.
	
	The dependence of $a_{2n-1}$ on the logarithmic coefficients of
	index at least $n$ is particularly simple. Modulo $z^{2n-1}$,
	\begin{equation}\label{eq:high-coefficient-core}
		e^{2G(z)}\equiv
		\exp\left(2\sum_{j=1}^{n-1}g_jz^j\right)
		\left(1+2\sum_{j=n}^{2n-2}g_jz^j\right).
	\end{equation}
	Indeed, the product of two monomials of degree at least $n$ has
	degree at least $2n$. By \eqref{eq:overview-exponential} and
	\eqref{eq:high-coefficient-core}, once $g_1,\ldots,g_{n-1}$ are fixed,
	$a_{2n-1}$ is an affine function of $g_n,\ldots,g_{2n-2}$.
	The Milin and Grunsky inequalities yield quadratic and linear
	constraints on the latter coefficients. Completing the square
	then bounds the complex affine function in a disc, without discarding
	its phase.
	
	\subsection{Positive kernels from the Grunsky inequality}
	\label{sec:positive-grunsky-kernels}

	For a power series $P$, write $P^\#(z)=\overline{P(\bar z)}$;
	for a bivariate series, conjugate the coefficients in the same way.
	Put $R=(G+G^\#)/2$ and $I=(G-G^\#)/(2\mathrm i)$.
	Thus $R$ and $I$ have real coefficients. For a real symmetric
	bivariate series $K$, we write $K\ge0$ if its coefficient
	matrix, restricted to indices $i,j\ge1$, is positive semidefinite
	on every finite principal submatrix. When $K$ vanishes on the
	coordinate axes, this is the usual positivity condition for the
	kernel $K(z,\bar w)$.
	
	\begin{lem}\label{lem:grunsky-exponential-kernel}
		Let $p=1/f$ and $p_0=1/k$, and put
		\[
		B(z,w)=\frac{p(z)-p(w)}{p_0(z)-p_0(w)},\qquad
		H(z,w)=\log B(z,w).
		\]
		The quotient extends analytically near $(0,0)$ and is equal to one
		on both coordinate axes. With $H(0,0)=0$, write
		$H(z,w)=\sum_{i,j=1}^{\infty}h_{ij}z^iw^j$. Then
		\begin{equation}\label{eq:relative-grunsky-core}
			(2\operatorname{Re}h_{ij})_{i,j\ge1}
			\ge\left(\sum_{k=1}^{J}k\overline{h_{ki}}h_{kj}\right)_{i,j\ge1}
			\qquad(J\ge1).
		\end{equation}
		In particular,
		\begin{equation}\label{eq:relative-grunsky-exponential-positive}
			\frac{BB^\#-1}{2}\ge0.
		\end{equation}
	\end{lem}
	
	\begin{proof}
		The Grunsky coefficients of the exterior Koebe function
		$p_0(1/\zeta)=\zeta-2+\zeta^{-1}$ are $\delta_{ij}/i$, since
		\[
		\frac{p_0(z)-p_0(w)}{1/z-1/w}=1-zw.
		\]
		The quotient defining $B$ has removable singularities along the
		axes and the diagonal near $(0,0)$, as follows by expanding
		$p(z)=z^{-1}+O(1)$. It equals one on the axes.
		The Grunsky inequality (Lemma~\ref{lem:finite-grunsky}) applied to
		$p(1/\zeta)$ says that the matrix with entries
		$\delta_{ij}-\sqrt{ij}\,h_{ij}$ is a contraction on $\ell^2$.
		Apply the contraction to $(u_j/\sqrt j)_{j\ge1}$, where $u$ is finitely
		supported, and expand the squared norm. We obtain
		\[
		2\sum_{i,j=1}^{\infty}\operatorname{Re}h_{ij}\,u_j\overline{u_i}
		\ge\sum_{k=1}^{\infty}k
		\left|\sum_{j=1}^{\infty}h_{kj}u_j\right|^2.
		\]
		Here the symmetry $h_{ij}=h_{ji}$ identifies the Hermitian part
		with the coefficientwise real part. Restricting the sum on the
		right to $1\le k\le J$ proves \eqref{eq:relative-grunsky-core}.
		
		In particular, $H+H^\#\ge0$. The product of two positive
		coefficient kernels vanishing on the axes is positive: form the
		tensor product of their coefficient matrices and collect indices
		with the same total degree. This is the same congruence used in
		the proof of Lemma~\ref{lem:finite-exponential}.
		Since $H$ has positive degree in both variables, only finitely many
		powers contribute to each coefficient of $e^{H+H^\#}-1$.
		Thus \eqref{eq:relative-grunsky-exponential-positive} follows
		from $BB^\#=e^{H+H^\#}$.
	\end{proof}

	Fix a finite family of real vectors $v$ supported in
	$\{1,\ldots,n-1\}$. For a bivariate series $K$, write
	$[K]=\sum_v\sum_{i,j=1}^{n-1}v_iv_j[z^iw^j]K$.
	With $p_0=1/k$, define the linear functional $\mathcal L$ and
	symmetric bilinear form $\mathcal Q$ by
	\begin{align}
		\mathcal L(g)&=\left[-2\frac{p_0(z)g(z)-p_0(w)g(w)}{p_0(z)-p_0(w)}\right],
		\label{eq:reciprocal-linear-form}\\
		\mathcal Q(g,h)&=\left[
		\frac{p_0(z)p_0(w)(g(z)-g(w))(h(z)-h(w))}
		{(p_0(z)-p_0(w))^2}\right].\label{eq:reciprocal-quadratic-form}
	\end{align}
	The singularities at $z=w$ are removable because each difference
	in the numerator of \eqref{eq:reciprocal-quadratic-form} is divisible
	by $z-w$; the same reasoning applies to
	\eqref{eq:reciprocal-linear-form} after clearing the factors $1/z$ and $1/w$.
	The functional $\mathcal L$ vanishes on constants because the contraction
	uses only positive powers of both variables, and $\mathcal Q$ vanishes
	if either input is constant.
	
	\begin{lem}\label{lem:reciprocal-exact}
		Put $S_-=(1-e^{-2G})/2$ and $S_+=(e^{2G}-1)/2$. Then
		\begin{equation}\label{eq:reciprocal-one-sided}
			0\le\mathcal L((1-e^{-4R})/4)
			+2\mathcal Q(\operatorname{Re} S_-,\operatorname{Re} S_-)
			+2\mathcal Q(\operatorname{Im} S_-,\operatorname{Im} S_-),
		\end{equation}
		where the real and imaginary parts are taken coefficientwise. Moreover,
		\begin{equation}\label{eq:reciprocal-two-sided}
			0\le\mathcal L(\sinh(4R)/4)
			+\mathcal Q(S_+,S_+^\#)+\mathcal Q(S_-,S_-^\#).
		\end{equation}
	\end{lem}
	
	\begin{proof}
		Denote the kernels inside the brackets in
		\eqref{eq:reciprocal-linear-form} and \eqref{eq:reciprocal-quadratic-form}
		by $\mathcal L_0(g)$ and $\mathcal Q_0(g,h)$, respectively.
		Since $p=p_0e^{-2G}$, we have $B=1+\mathcal L_0(S_-)$.
		Expanding the product of two divided differences gives
		\[
		\mathcal L_0(gh)+\tfrac12\mathcal L_0(g)\mathcal L_0(h)
		=2\mathcal Q_0(g,h).
		\]
		Consequently,
		\begin{equation}\label{eq:reciprocal-kernel-expansion}
			\frac{BB^\#-1}{2}
			=\mathcal L_0((1-e^{-4R})/4)+2\mathcal Q_0(S_-,S_-^\#),
		\end{equation}
		where we used
		$\operatorname{Re} S_--S_-S_-^\#=(1-e^{-4R})/4$.
		Applying the contraction $[\,\cdot\,]$ to
		\eqref{eq:relative-grunsky-exponential-positive} and using
		\eqref{eq:reciprocal-kernel-expansion} proves
		\eqref{eq:reciprocal-one-sided}, since $\mathcal Q$ is symmetric.
		
		Multiplication of \eqref{eq:relative-grunsky-exponential-positive}
		by $e^{4R(z)}e^{4R(w)}$ preserves positivity. Indeed, multiplication
		by the same real power series in both variables is a congruence by
		a lower triangular coefficient matrix; the original kernel vanishes
		on the coordinate axes. A direct expansion gives
		\begin{align*}
			BB^\#={}&\frac{p_0(z)e^{-4R(z)}-p_0(w)e^{-4R(w)}}{p_0(z)-p_0(w)}\\
			&+\frac{p_0(z)p_0(w)(e^{-2G(z)}-e^{-2G(w)})
				(e^{-2G^\#(z)}-e^{-2G^\#(w)})}{(p_0(z)-p_0(w))^2}.
		\end{align*}
		Multiplying by $e^{4R(z)+4R(w)}$ and subtracting the
		corresponding product from the numerator, the contracted inequality
		becomes
		\begin{equation}\label{eq:reciprocal-congruence}
			0\le\mathcal L((e^{4R}-1)/4)+2\mathcal Q(S_+,S_+^\#)
			-\frac12\sum_v\left(\sum_{i=1}^{n-1}v_i[z^i](e^{4R}-1)\right)^2.
		\end{equation}
		Average \eqref{eq:reciprocal-one-sided} and
		\eqref{eq:reciprocal-congruence} and discard the nonpositive square term.
		The resulting inequality is \eqref{eq:reciprocal-two-sided}.
	\end{proof}
	
	A different congruence gives a constraint whose terms of order at least
	three depend only on $g_1,\ldots,g_{n-1}$.
	
	\begin{lem}\label{lem:reciprocal-midpoint}
		Put $\Delta R=R(z)-R(w)$, $\Delta I=I(z)-I(w)$,
		$T=(p_0(z)+p_0(w))/(p_0(z)-p_0(w))$, and
		$Q_0=p_0(z)p_0(w)/(p_0(z)-p_0(w))^2$. The kernel
		\begin{equation}\label{eq:reciprocal-midpoint-kernel}
			\frac{\cosh(2\Delta R)-e^{2R(z)+2R(w)}}2
			-\frac T2\sinh(2\Delta R)
			+Q_0(\cosh(2\Delta R)-\cos(2\Delta I))
		\end{equation}
		is positive. The contraction of its first term is at most
		\begin{equation}\label{eq:reciprocal-midpoint-square}
			\frac14\sum_v\left(\sum_{i=1}^{n-1}v_i[z^i](\cosh(2R)-1)\right)^2.
		\end{equation}
		After separating the linear term $\mathcal L(R)$ and the quadratic terms
		$2\mathcal Q(R,R)+2\mathcal Q(I,I)$, the remaining terms depend only
		on $g_1,\ldots,g_{n-1}$.
	\end{lem}
	
	\begin{proof}
		Multiply the kernel in \eqref{eq:relative-grunsky-exponential-positive}
		by $e^{2R(z)+2R(w)}$. The resulting kernel is positive by the same
		congruence argument as in the proof of Lemma~\ref{lem:reciprocal-exact}.
		Expanding its numerator gives \eqref{eq:reciprocal-midpoint-kernel}.
		For each test vector $v$, let
		$c=\sum_{i=1}^{n-1}v_i[z^i](\cosh(2R)-1)$ and
		$s=\sum_{i=1}^{n-1}v_i[z^i]\sinh(2R)$.
		The contraction of the first term of \eqref{eq:reciprocal-midpoint-kernel}
		for this vector equals $-s^2-cs\le c^2/4$, giving
		\eqref{eq:reciprocal-midpoint-square} after summation over $v$.
		
		The term $-T\Delta R$ contracts to $\mathcal L(R)$: its difference
		from the kernel of \eqref{eq:reciprocal-linear-form} is a sum of
		one-variable functions, which have zero contraction. The second-order
		part of the last term of \eqref{eq:reciprocal-midpoint-kernel} gives
		$2\mathcal Q(R,R)+2\mathcal Q(I,I)$.
		To check the dependence of the remaining terms on the coefficient
		indices, use $p_0(z)-p_0(w)=(w-z)(1-zw)/(zw)$.
		The factor $T$ has one factor $z-w$ in its denominator, and $Q_0$
		has two; the remaining denominator factors are powers of $1-zw$.
		A term of order at least three multiplying $T$ contains at least
		three differences $z^j-w^j$, and a term of order at least four
		multiplying $Q_0$ contains at least four such differences.
		If one index is at least $n$, cancel the factors $z-w$ using other
		differences. The uncancelled factor $z^j-w^j$, $j\ge n$, then makes
		every monomial have degree at least $n$ in one variable. Its contraction
		vanishes. If two or more indices are at least $n$, the total degree
		already exceeds $2n-2$ even after cancellation, because the numerators
		of $T$ and $Q_0$ have degree at least one and two, respectively.
		The contraction of the first term, $-\sum_v(s^2+cs)$, and its upper
		bound \eqref{eq:reciprocal-midpoint-square} only use coefficients of degree below $n$. This proves the claimed dependence.
	\end{proof}
	
	\subsubsection{Conjugate-point estimates}

	The next inequality controls the bivariate logarithm at conjugate
	points without a smallness restriction on the logarithmic coefficients.
	
	\begin{lem}\label{lem:half-plane-logarithm}
		If $a,v\in\mathbb C$ and $\operatorname{Re}a=1/2$, then
		\begin{equation}\label{eq:half-plane-logarithm}
			\log|1+a(e^v-1)|-\operatorname{Re}(av)\le\frac{|a|^2|v|^2}{2}.
		\end{equation}
		The logarithm at a zero of $1+a(e^v-1)$ is interpreted as $-\infty$.
	\end{lem}
	
	\begin{proof}
		Choose $0<\theta<\pi$ such that $2a=1+\mathrm i\cot\theta$.
		The entire function $[1+a(e^v-1)]e^{-av}$ is equal to
		$\sin(\theta+\mathrm i v/2)e^{-\mathrm i v\cot\theta/2}/\sin\theta$.
		It has order one, value one and derivative zero at the origin,
		and simple zeros $v_k=2\mathrm i(\theta-\pi k)$, $k\in\mathbb Z$.
		By Hadamard's factorization theorem \cite[Chapter~5, Theorem~5.1]{SS03}, it equals
		\[
		\prod_{k\in\mathbb Z}(1-v/v_k)e^{v/v_k}.
		\]
		Indeed, $\sum_{k\in\mathbb Z}|v_k|^{-2}<\infty$ ensures local uniform
		convergence of the genus-one product; the value and logarithmic
		derivative at zero determine the additional exponential factor.
		Taking logarithms of moduli and using
		$\log|1+w|\le\operatorname{Re}w+|w|^2/2$ gives the upper bound
		$|v|^2\sum_{k\in\mathbb Z}|v_k|^{-2}/2$. The partial fraction
		expansion of $\csc^2\theta$ gives
		$\sum_{k\in\mathbb Z}|v_k|^{-2}=1/(4\sin^2\theta)=|a|^2$,
		which proves \eqref{eq:half-plane-logarithm}. At a zero the claimed
		inequality is immediate.
	\end{proof}
	
	\begin{lem}\label{lem:conjugate-energy}
		Let $z=e^{-(s+\mathrm i t)/n}$, where $s>0$ and $t\ge0$.
		For $0<s'<2s$, put $\beta=2s-s'$. Then
		\begin{equation}\label{eq:conjugate-energy-log}
			|G(z)-G(\bar z)|^2\le\log(1+4t^2/\beta^2)E(r_{s'}).
		\end{equation}
		Moreover,
		\begin{equation}\label{eq:conjugate-energy-sine}
			|G(z)-G(\bar z)|^2\le\frac{4t}{\beta}
			\sum_{k=1}^{\infty}E_k(r_{s'})|\sin(tk/n)|.
		\end{equation}
	\end{lem}
	
	\begin{proof}
		Since $G(z)-G(\bar z)=-2\mathrm i\sum_{k=1}^{\infty}
		g_ke^{-sk/n}\sin(tk/n)$, Cauchy--Schwarz gives
		\[
		|G(z)-G(\bar z)|^2\le4E(r_{s'})\sum_{k=1}^{\infty}
		\frac{e^{-\beta k/n}\sin^2(tk/n)}{k}.
		\]
		By the logarithmic series, the sum on the right is
		$\tfrac14\log(1+\sin^2(t/n)/\sinh^2(\beta/(2n)))$.
		Using $|\sin x|\le|x|$ and $\sinh x\ge x$ for $x\ge0$
		proves \eqref{eq:conjugate-energy-log}.
		For \eqref{eq:conjugate-energy-sine}, distribute one factor
		$|\sin(tk/n)|$ to each of the two squared Cauchy--Schwarz weights.
		The second sum is bounded by
		$\sum_{k=1}^{\infty}e^{-\beta k/n}|\sin(tk/n)|/k
		\le (t/n)/(e^{\beta/n}-1)\le t/\beta$.
	\end{proof}
	
	\subsubsection{Elimination of the higher logarithmic coefficients}

	We now use \eqref{eq:high-coefficient-core} to eliminate the
	logarithmic coefficients of index at least $n$.
	
	\begin{lem}\label{lem:high-coefficient-elimination}
		Let $L(z)=\sum_{k=1}^{n-1}g_kz^k-\mu_n$ and define the linear
		functional $\Psi$ on monomials by
		$\Psi(z^i)=w_{2n-1,i}-2\sum_{k=n}^{2n-2}w_{2n-1,i+k}/k$.
		Then
		\begin{equation}\label{eq:high-coefficient-affine}
			\frac{a_{2n-1}}{2n-1}=e^{2\mu_n}\Psi(e^{2L})
			+\frac{2}{2n-1}\sum_{k=n}^{2n-2}\frac{t_k}{k}a_{2n-1-k}.
		\end{equation}
		Furthermore,
		\begin{equation}\label{eq:high-coefficient-budget}
			\sum_{k=n}^{2n-2}\frac{w_{2n-1,k}}{k}|t_k|^2
			\le\sum_{k=n}^{2n-2}\frac{w_{2n-1,k}}{k}
			+\frac{T_n+(n-1)(T_n-T_{n-1})}{2n-1},
		\end{equation}
		and, for every integer $1\le q<n$,
		\begin{equation}\label{eq:milin-last-increment}
			T_n-T_{n-1}\le\frac{T_n}{q}
			+\sum_{j=n-q+1}^{n-1}\frac{j-n+q}{jq}.
		\end{equation}
		The last two inequalities hold for any sequence $(t_k)$ for which
		$T_j\ge0$ for every $j$.
	\end{lem}
	
	\begin{proof}
		Apply $\Phi_{2n-1}$ to \eqref{eq:high-coefficient-core}, using
		$g_k=(t_k-1)/k$ for $k\ge n$. The terms arising from $-1/k$
		are incorporated into $\Psi$. For the terms containing $t_k/k$,
		the shift formula
		$e^{2\mu_n}\Phi_{2n-1}(z^ke^{2L})=a_{2n-1-k}/(2n-1)$
		follows from \eqref{eq:overview-exponential}, since $2n-1-k\le n-1$.
		This proves \eqref{eq:high-coefficient-affine}.
		
		By the definition of $T_j$,
		$T_j-T_{j-1}=\sum_{k=1}^{j-1}(1-|t_k|^2)/k$ for $j\ge2$.
		Splitting the sum for $T_{2n-1}$ at $n$ gives
		\[
		T_{2n-1}=T_n+(n-1)(T_n-T_{n-1})
		+\sum_{k=n}^{2n-2}(2n-1-k)(1-|t_k|^2)/k.
		\]
		Since $T_{2n-1}\ge0$, division by $2n-1$ and rearrangement give
		\eqref{eq:high-coefficient-budget}.
		For $n-q+1\le j\le n$, we also have
		$T_n-T_{n-1}\le T_j-T_{j-1}+\sum_{k=j}^{n-1}1/k$.
		Summing over $j$, using $T_{n-q}\ge0$, and dividing by $q$
		proves \eqref{eq:milin-last-increment}.
	\end{proof}
	
	The next elementary lemma combines the quadratic constraint
	\eqref{eq:high-coefficient-budget} with a linear constraint supplied
	by Grunsky positivity. It gives a disc containing the affine expression
	in \eqref{eq:high-coefficient-affine}.
	
	\begin{lem}\label{lem:translated-disc}
		Let $(b_k)$ and $(t_k)$ be finite complex sequences, let $W_k>0$,
		and suppose $\sum_k W_k|t_k|^2\le H$ and
		$U+2\operatorname{Re}\sum_k b_k(t_k-1)\ge0$.
		For every $r\ge0$,
		\begin{equation}\label{eq:translated-disc-budget}
			\sum_k W_k\left|t_k-r\frac{\overline{b_k}}{W_k}\right|^2
			\le H+r\left(U-2\operatorname{Re}\sum_k b_k\right)
			+r^2\sum_k\frac{|b_k|^2}{W_k}.
		\end{equation}
		In particular, for any complex numbers $c_k$, the value of
		$\sum_kc_kt_k$ lies in the closed disc with centre
		$r\sum_kc_k\overline{b_k}/W_k$ and radius equal to
		$(\sum_k|c_k|^2/W_k)^{1/2}$ times the square root of the
		right-hand side of \eqref{eq:translated-disc-budget}.
	\end{lem}
	
	\begin{proof}
		Expand the left-hand side of \eqref{eq:translated-disc-budget}
		and use $-2\operatorname{Re}\sum_k b_kt_k\le
		U-2\operatorname{Re}\sum_k b_k$.
		The disc estimate follows from Cauchy--Schwarz with weights $W_k$.
	\end{proof}
	
	\subsection{Positive arc measures and finite positivity certificates}
	\label{sec:positive-arc-certificates}

	We use the integral means theorem of Baernstein in the following form.
	
	\begin{lem}[{\cite[Theorem~1, p.~139]{Bae74}}]
		\label{lem:baernstein-integral-means}
		For $f\in\mathcal S$, $0<r<1$, and every convex nondecreasing
		function $\varphi:\mathbb R\to\mathbb R$,
		\begin{equation}\label{eq:baernstein-integral-means}
			\int_{-\pi}^{\pi}\varphi(\log|f(re^{\mathrm i t})|)\,dt
			\le\int_{-\pi}^{\pi}\varphi(\log|k(re^{\mathrm i t})|)\,dt.
		\end{equation}
	\end{lem}
	
	\begin{lem}\label{lem:baernstein-arcs}
		For $f\in\mathcal S$, $0<r<1$, $0\le\theta\le\pi$, and every
		measurable $E\subset[-\pi,\pi]$ of length $2\theta$,
		\begin{equation}\label{eq:baernstein-arc-comparison}
			\int_E\log|f(re^{\mathrm i t})|\,dt
			\le\int_{-\theta}^{\theta}\log|k(re^{\mathrm i t})|\,dt.
		\end{equation}
	\end{lem}
	
	\begin{proof}
		Set $c=\log|k(re^{\mathrm i\theta})|$. The left-hand side of
		\eqref{eq:baernstein-arc-comparison} is at most
		$2\theta c+\int_{-\pi}^{\pi}(\log|f(re^{\mathrm i t})|-c)_+\,dt$.
		By \eqref{eq:baernstein-integral-means} with
		$\varphi(x)=(x-c)_+$, the integral is bounded by the corresponding
		integral for $k$. Since $\log|k(re^{\mathrm i t})|$ is decreasing in
		$|t|$ on $[-\pi,\pi]$, its superlevel set above $c$ is the centred arc
		$(-\theta,\theta)$, apart from endpoints. The resulting bound is the
		right-hand side of \eqref{eq:baernstein-arc-comparison}.
		The cases $\theta=0,\pi$ follow by continuity. The inequality
		applies to any input rotation, since the rotated function belongs to
		$\mathcal S$.
	\end{proof}
	
	\begin{lem}\label{lem:positive-arc-moments}
		There exists a finite positive measure $\nu$ on $[-1,1]$ such that
		\begin{equation}\label{eq:arc-moment-core}
			\int_{-1}^{1}U_{j-1}(x)\,d\nu(x)
			=\frac{1-\operatorname{Re}t_j}{j^2}\qquad(j\ge1).
		\end{equation}
		Here $U_j$ is the Chebyshev polynomial of the second kind.
	\end{lem}
	
	\begin{proof}
		Taking $E=[-\theta,\theta]$ in \eqref{eq:baernstein-arc-comparison}
		and integrating the logarithmic series term by term gives
		\[
		\sum_{j=1}^{\infty}\frac{1-\operatorname{Re}t_j}{j^2}
		r^j\sin(j\theta)\ge0\qquad(0\le\theta\le\pi).
		\]
		In fact the integral of $\log|k| - \log|f|$ on the centred arc
		is four times this sum. Thus the function
		$B(z)=\sum_{j=1}^{\infty}(1-\operatorname{Re}t_j)z^j/j^2$
		has nonnegative imaginary part in the upper half-disc.
		For each $0<r<1$, push the positive measure
		$(2/\pi)\sin\theta\operatorname{Im}B(re^{\mathrm i\theta})\,d\theta$
		on $[0,\pi]$ forward under $x=\cos\theta$.
		By $U_{j-1}(\cos\theta)\sin\theta=\sin(j\theta)$ and sine
		orthogonality, its $U_{j-1}$ moment is
		$r^j(1-\operatorname{Re}t_j)/j^2$.
		Taking $j=1$ gives the mass $r(1-\operatorname{Re}t_1)$, which
		is uniformly bounded. Compactness of $[-1,1]$ gives a weakly
		convergent subsequence of the measures as $r\uparrow1$.
		The limit is a finite positive measure, and its polynomial moments
		satisfy \eqref{eq:arc-moment-core}.
	\end{proof}
	
	By \eqref{eq:arc-moment-core} and $g_j=(t_j-1)/j$,
	\begin{equation}\label{eq:arc-integral-constraints}
		-2\operatorname{Re}\mu_j=2\int_{-1}^{1}K_j(x)\,d\nu(x),\qquad
		-2\operatorname{Re}G(r)=2\int_{-1}^{1}P_r(x)\,d\nu(x),
	\end{equation}
	where $K_j(x)=\sum_{k=1}^{j-1}k w_{j,k}U_{k-1}(x)$ and
	$P_r(x)=r(1-r^2)/(1-2rx+r^2)^2$. The formula for $P_r$
	follows by differentiating the generating function of $U_j$:
	$\sum_{k=1}^{\infty}kr^kU_{k-1}(x)=P_r(x)$.
	The series is uniformly convergent on $[-1,1]$ for fixed $r<1$,
	which justifies termwise integration in \eqref{eq:arc-integral-constraints}.
	
	\begin{lem}\label{lem:finite-trigonometric-certificate}
		Let $L,q$ be positive integers, and let
		$J(\theta)=\sum_{|k|\le q(L-1)}\gamma_ke^{\mathrm ik\theta}$ be
		$|1+e^{\mathrm i\theta}+\cdots+e^{\mathrm i(L-1)\theta}|^{2q}$
		normalized to have constant coefficient one.
		For a real trigonometric polynomial
		$P(\theta)=\sum_{|k|\le d}a_ke^{\mathrm ik\theta}$ with $d\le q(L-1)$,
		put $R(\theta)=\sum_{|k|\le d}(a_k/\gamma_k)e^{\mathrm ik\theta}$.
		If $m>d+q(L-1)$ is an integer and $R(2\pi v/m)\ge0$ for
		$0\le v<m$, then $P(\theta)\ge0$ for every real $\theta$.
	\end{lem}
	
	\begin{proof}
		Expanding the product defining $J$ shows that $\gamma_k>0$ for
		$|k|\le q(L-1)$. Discrete Fourier orthogonality and the strict
		bound on $m$ yield the identity
		\begin{equation}\label{eq:trigonometric-positive-interpolation}
			P(\theta)=\frac1m\sum_{v=0}^{m-1}R(2\pi v/m)J(\theta-2\pi v/m).
		\end{equation}
		Indeed, the coefficient of $e^{\mathrm ik\theta}$ on the right
		contains the average of $e^{2\pi\mathrm i(j-k)v/m}$ over $v$,
		which vanishes unless $j=k$, since $|j-k|<m$.
		Every summand in \eqref{eq:trigonometric-positive-interpolation}
		is nonnegative. Hence $P\ge0$ on $\mathbb R$.
	\end{proof}
	
	For approximate evaluations, the hypothesis of
	Lemma~\ref{lem:finite-trigonometric-certificate} must be established
	by nonnegative certified lower endpoints for all $m$ samples.
	Nonnegativity on the grid alone, without
	\eqref{eq:trigonometric-positive-interpolation}, is insufficient.
	
	\subsection{A common rule for the matrix certificates}
	\label{sec:matrix-certificate-rule}

	We give a sufficient condition for bounding the polynomial forms
	arising from the finite expansions of Section~\ref{sec:coefficient-group}.
	
	\begin{lem}\label{lem:sphere-matrix-certificate}
		Let $z\in\mathbb R^d$ with $\|z\|=1$, and put $z_2=z\otimes z$.
		For real matrices $M,F,A$ of the indicated sizes, with $M,A$ symmetric,
		define $P_p(z)=z^{\mathsf T}Mz+pz^{\mathsf T}Fz_2+p^2z_2^{\mathsf T}Az_2$.
		Suppose that a symmetric matrix $N_p$ satisfies
		$(z,z_2)^{\mathsf T}N_p(z,z_2)=0$ for every unit vector $z$ and
		\begin{equation}\label{eq:sphere-matrix-upper}
			\begin{pmatrix}M&pF/2\\pF^{\mathsf T}/2&p^2A\end{pmatrix}+N_p
			\le\lambda I.
		\end{equation}
		Then $P_p(z)\le2\lambda$. More generally, if $q_i(z)\ge0$ on the
		admissible set and $c_i\ge0$, an upper bound for
		$P_p(z)+\sum_i c_iq_i(z)$ on the sphere is an upper bound for
		$P_p(z)$ on the admissible set.
	\end{lem}
	
	\begin{proof}
		Evaluate \eqref{eq:sphere-matrix-upper} on $(z,z_2)$.
		The term containing $N_p$ vanishes by hypothesis, and
		$\|z\|^2+\|z_2\|^2=2$. This gives $P_p(z)\le2\lambda$.
		For the constrained assertion, use
		$P_p(z)\le P_p(z)+\sum_i c_iq_i(z)$ on the admissible set.
		If a constraint is instead written $q_i(z)\le0$, it must be
		subtracted with a nonnegative multiplier.
	\end{proof}
	
	The polynomial identities needed to construct $N_p$ follow from full
	symmetrization of tensors. For any third-order tensor $U$ and
	fourth-order tensor $V$, the contractions of
	$U-\operatorname{Sym}U$ and $V-\operatorname{Sym}V$ with
	$z^{\otimes3}$ and $z^{\otimes4}$ vanish, respectively.
	A quadratic term $-z^{\mathsf T}Jz$ is cancelled on the unit sphere
	by the quartic term $\langle\operatorname{Sym}(J\otimes I),z^{\otimes4}\rangle$,
	since the latter equals $(z^{\mathsf T}Jz)\|z\|^2$.
	All cancellations must hold for the rational matrices used in the
	verification, not merely for their floating-point approximations.
	
	\begin{lem}\label{lem:residual-matrix-test}
		Let $A$ be a real symmetric matrix and let $M$ be a real matrix
		with the same number of rows. If $\delta>0$ and
		\begin{equation}\label{eq:matrix-residual-test}
			\max_i\sum_j|(A-\delta I-MM^{\mathsf T})_{ij}|<\delta,
		\end{equation}
		then $A$ is positive definite. The conclusion remains valid for
		symmetric matrices whose entries lie in prescribed intervals, provided
		\eqref{eq:matrix-residual-test} holds with interval upper bounds for
		the absolute residuals.
	\end{lem}
	
	\begin{proof}
		The operator norm of a real symmetric matrix is bounded by its largest
		absolute row sum. Thus \eqref{eq:matrix-residual-test} gives
		$\|A-\delta I-MM^{\mathsf T}\|<\delta$. For every nonzero real vector $x$,
		\[
		x^{\mathsf T}Ax\ge\delta\|x\|^2+\|M^{\mathsf T}x\|^2
		-\|A-\delta I-MM^{\mathsf T}\|\|x\|^2>0.
		\]
		The row-sum estimate applies to every symmetric matrix in the entry
		intervals.
	\end{proof}
	
	The matrix $M$ in Lemma~\ref{lem:residual-matrix-test}, the multipliers
	in Lemma~\ref{lem:sphere-matrix-certificate}, and the test directions
	may be found numerically. For the proof, only their rational values
	and the verified inequalities matter. The verification reconstructs
	the coefficients of the polynomial forms, encloses the arithmetic,
	and checks \eqref{eq:matrix-residual-test}.
	For a matrix polynomial of degree two on $[a,b]$ with quadratic term
	$p^2A$, its affine interpolation at the endpoints differs from it by
	$(p-a)(b-p)A$. Hence the interpolation plus
	$(b-a)^2(\lambda_{\max}(-A))_+I/4$ is a matrix upper bound on the
	whole interval. This is the matrix counterpart of
	Lemma~\ref{lem:general-gram-interpolation}.
	
	\subsection{Radial secants with a phase error}
	\label{sec:radial-secants}

	We use the positive real radius in the following lemma, since the
	corresponding derivative deficit need not be nonnegative on the
	negative real radius.
	
	\begin{lem}\label{lem:phase-secant}
		For $x\ge0$, put $r=\tanh x$ and let
		$p(x)=\log(f'(r)/k'(r))$, where $p(0)=0$.
		Write $B(x)=1-e^{\operatorname{Re}p(x)}$ and
		$\theta(x)=\operatorname{Im}p(x)$. Then $0\le B<1$, $B'\ge0$, and
		\begin{equation}\label{eq:phase-secant-basic}
			B''-4B'\le\frac12|\theta'|^2.
		\end{equation}
		For every $0<\lambda\le1$, the stronger estimate
		\begin{equation}\label{eq:phase-secant-weighted}
			B''\le\left(4+\frac{12}{e^{3/\lambda}-1}\right)B'
			+\frac{1-\lambda}{2}|\theta'|^2
		\end{equation}
		holds.
	\end{lem}
	
	\begin{proof}
		The normalized Koebe transform at $r$ has second coefficient
		$a_2(r)=((1-r^2)f''(r)/f'(r)-2r)/2$.
		Consequently $p'=2a_2(r)-4$, and \eqref{eq:bieberbach} implies
		$\operatorname{Re}p'\le0$. Since $B(0)=0$, it follows that
		$B'\ge0$ and $0\le B<1$.
		The logarithm defining $p$ exists along the real half-line because
		$f'$ does not vanish in $\mathbb D$.
		
		Let $S_f=f^{(3)}/f'-\tfrac32(f''/f')^2$ be the Schwarzian derivative.
		The area theorem for the Koebe transform gives
		$1+(1-r^2)^2\operatorname{Re}S_f(r)/6\ge0$:
		indeed its Schwarzian derivative at zero is six times the difference
		between its third coefficient and the square of its second coefficient.
		The Schwarzian chain rule and $k(\tanh x)=(e^{4x}-1)/4$ give
		\begin{equation}\label{eq:phase-schwarzian-identity}
			\operatorname{Re}(p''-4p'-\tfrac12(p')^2)
			=6+(1-r^2)^2\operatorname{Re}S_f(r)\ge0.
		\end{equation}
		Differentiating $B=1-e^{\operatorname{Re}p}$ yields
		\begin{align}
			B''-4B'=(1-B)\bigl(&-6-(1-r^2)^2\operatorname{Re}S_f(r)\notag\\
			&-\tfrac32(\operatorname{Re}p')^2+\tfrac12|\theta'|^2\bigr).
			\label{eq:phase-secant-identity}
		\end{align}
		The inequality \eqref{eq:phase-secant-basic} follows from
		\eqref{eq:phase-schwarzian-identity} and $1-B\le1$.
		
		For \eqref{eq:phase-secant-weighted}, use the L\"owner representation
		of the instantaneous Koebe transform, as in the proof of
		Lemma~\ref{lem:fnd-radial-concavity}. Write the unit driving function
		as $b(t)+\mathrm i v(t)$, $0<t<1$. The second and third coefficient
		identities give
		\begin{align}
			6+(1-r^2)^2\operatorname{Re}S_f(r)&=24\int_0^1tv(t)^2\,dt,\notag\\
			B'/(1-B)&=4\int_0^1(1-b(t))\,dt,\label{eq:phase-secant-control}\\
			\theta'&=4\int_0^1v(t)\,dt.\notag
		\end{align}
		The inequalities obtained from the coefficient identities extend from
		slit maps to $\mathcal S$ by coefficientwise approximation of the Koebe
		transform. Put $\beta_\lambda=(e^{3/\lambda}-1)^{-1}$. Since
		$\int_0^1(t+\beta_\lambda)^{-1}\,dt=3/\lambda$ and
		$v(t)^2\le2(1-b(t))$, weighted Cauchy--Schwarz gives
		\[
		\frac{\lambda}{2}|\theta'|^2
		\le24\int_0^1tv(t)^2\,dt+12\beta_\lambda B'/(1-B).
		\]
		Substitution of \eqref{eq:phase-secant-control} into
		\eqref{eq:phase-secant-identity} proves \eqref{eq:phase-secant-weighted}.
	\end{proof}
	
	\begin{lem}\label{lem:secant-green}
		Suppose $B$ is twice continuously differentiable on $[a,d]$ and
		$B''-cB'\le q$ there, where $c>0$ and $q\ge0$ is integrable.
		For $a<b<d$, put $R=(e^{c(d-b)}-1)/(1-e^{-c(b-a)})$. Then
		\begin{align}
			B(d)-B(b)-R(B(b)-B(a))
			\le{}&\frac Rc\int_a^b(1-e^{-c(x-a)})q(x)\,dx\notag\\
			&+\frac1c\int_b^d(e^{c(d-x)}-1)q(x)\,dx.
			\label{eq:secant-green-bound}
		\end{align}
	\end{lem}
	
	\begin{proof}
		Integrate $(e^{-cx}B')'\le e^{-cx}q(x)$ from $b$ to a point on
		its right, and from a point on its left to $b$. Integrating once
		more, and changing the order of integration, gives
		\begin{align*}
			B(d)-B(b)&\le\frac{e^{c(d-b)}-1}{c}B'(b)
			+\frac1c\int_b^d(e^{c(d-x)}-1)q(x)\,dx,\\
			B(b)-B(a)&\ge\frac{1-e^{-c(b-a)}}{c}B'(b)
			-\frac1c\int_a^b(1-e^{-c(x-a)})q(x)\,dx.
		\end{align*}
		Multiply the second inequality by $R$ and subtract it from the first;
		the terms containing $B'(b)$ cancel, giving \eqref{eq:secant-green-bound}.
	\end{proof}
	
	\subsection{Further bounds for the initial logarithmic energy}
	\label{sec:source-refinements}
	
	\subsubsection{The common prefix Gram bound}
	
	For $0\le x<1$, put $\chi(x)=-\log(1-x)-x$. The Gram error $\Gamma_n$ defined in
	Section~\ref{sec:fnd-prefix-fit} satisfies
	\begin{equation}\label{eq:common-gram-mass}
		\Gamma_n\le n(n-1)L_n+
		2\sum_{j=1}^{n-1}j\chi(d_j/j)+\frac{d_n^2}{2n}.
	\end{equation}
	To prove \eqref{eq:common-gram-mass}, expand the defining squares of
	$\Gamma_n$ and use $jc_j=\sum_{i=0}^{j-1}t_{j-i}c_i$. With
	$p_j=|c_j|^2$ within this calculation, we obtain
	\[
	\Gamma_n=\sum_{k=1}^{n-1}(n-k)|t_k|^2-2\sum_{j=0}^{n-1}jp_j
	+\frac12\left(A_n^2-\sum_{j=0}^{n-1}p_j^2\right).
	\]
	With $d_0=0$, the relation $p_j=1+d_j-d_{j+1}$ gives
	$\sum_{j=0}^{n-1}jp_j=n(n-1)/2+\sum_{j=1}^{n-1}d_j-(n-1)d_n$ and
	$\sum_{j=0}^{n-1}p_j^2=n-2d_n+\sum_{j=1}^{n-1}(d_{j+1}-d_j)^2$.
	Moreover, $(1-|t_k|^2)/k=T_{k+1}-2T_k+T_{k-1}$, with $T_0=0$,
	so summation by parts gives
	$\sum_{k=1}^{n-1}(n-k)(1-|t_k|^2)=(n-1)T_n-2\sum_{j=1}^{n-1}T_j$.
	Substitute the three identities and use
	$T_j=d_j+j\chi(d_j/j)-jL_j$ to obtain
	\[
	\Gamma_n=\sum_{j=1}^{n-1}j(j+1)(L_{j+1}-L_j)
	+2\sum_{j=1}^{n-1}j\chi(d_j/j)-n(n-1)\chi(d_n/n)
	+\frac12\left(d_n^2-\sum_{j=1}^{n-1}(d_{j+1}-d_j)^2\right).
	\]
	Since $L_{j+1}\ge L_j$, $L_1=0$, and $\chi(x)\ge x^2/2$,
	\eqref{eq:common-gram-mass} follows.
	
	When transferring a Milin sum to the matching parity, we need the
	positive increments $b_j^+=(T_j/j-T_{j+1}/(j+1))_+$. Write
	$b_j=T_j/j-T_{j+1}/(j+1)$ and choose
	$I\ge1+L_n+\sqrt{2L_n+L_n^2}$.
	By Lemma~\ref{lem:fnd-lm-increments} and
	$b-\log(1+b)\ge b^2/[2(1+b)]$ for $b\ge0$, we have
	\begin{equation}\label{eq:gram-positive-milin-increments}
		(b_j^+)^2\le2I(L_{j+1}-L_j),\qquad
		\sum_{j=1}^{n-1}(b_j^+)^2\le2IL_n.
	\end{equation}
	Indeed, $(b_j^+)^2\le2L_n(1+b_j^+)$ first gives
	$1+b_j^+\le I$. Substitute this bound in the increment inequality and
	sum over $j$, using $L_1=0$.
	Thus $T_j/j\le T_{j'}/j'+b_j^+$ for
	$j'=j+((n-j)\bmod2)$, with no error when $j'=j$.
	
	We next split the sum in \eqref{eq:common-gram-mass} at a prefix cutoff.
	Suppose $0<D\le d$, $X\le zD$, $nL_n\le\ell D$, and
	$T_n\le tD$, and let $c_*>0$ be a lower bound for $A_j/j$, $1\le j<n$.
	Choose $b>0$ with $J=b\sqrt n$ and $J+1<n$, and write
	$u=d/n$ and $h=b+1/\sqrt n$. Set
	\begin{align*}
		\mathcal H=\min\bigg\{&
		\left(\frac{\ell\sqrt u\,h}{\sqrt{2n}}
		+\sqrt{\frac{2\ell h^3}{3\sqrt n}}\right)^2,
		\left(\sqrt{u(\log n+0.58)}
		+2\sqrt{zh/\sqrt n}\right)^2\bigg\},\\
		\mathcal T={}&\ell\left[u+2\sqrt{zu}
		\left(\frac{\sqrt2}{3}+\frac{\sqrt2}{n}\right)\right]
		+t(1+1/J)\left(2d/J+6\sqrt{zd/J}\right)\\
		&+\frac{\sqrt{I\ell d}\sqrt{1+1/n}}{n}
		+\sqrt{\frac{I\ell z}{n}}\sqrt{1+4/n},\\
		c_H={}&\max\{c_*,e^{-\ell u-\sqrt{2h\ell d/\sqrt n}}\},\qquad
		c_T=\max\{c_*,1-d/J-2\sqrt{zd/J}\}.
	\end{align*}
	Here $I\ge1+L_n+\sqrt{2L_n+L_n^2}$ as in
	\eqref{eq:gram-positive-milin-increments}.
	Then
	\begin{equation}\label{eq:gram-head-tail-cut}
		\frac1{nD}\sum_{1\le j<J}\frac{d_j^2}{j}\le\mathcal H,\qquad
		\frac1{nD}\sum_{J\le j<n}\frac{d_j^2}{j}\le\mathcal T.
	\end{equation}
	Consequently,
	\begin{equation}\label{eq:gram-cut-bound}
		\frac{\Gamma_n}{nD}\le
		\min\left\{I\ell+1.367(\mathcal H/c_H+\mathcal T/c_T),
		\ell+\frac{u}{2n}+r(c_H)\mathcal H+r(c_T)\mathcal T\right\}.
	\end{equation}
	Here $r(c)=\sum_{k=0}^{\infty}2(1-c)^k/(k+2)$. For $0<c\le1$, the sum of the terms with $k\ge10$ in $r(c)$ is
	at most $2(1-c)^{10}/(12c)$.
	
	For the first inequality in \eqref{eq:gram-head-tail-cut}, apply
	Minkowski's inequality to
	$d_j/\sqrt j\le\sqrt jL_n+j\sqrt{2L_n}$ and
	$d_j/\sqrt j\le D/\sqrt j+2\sqrt X$, using
	$\sum_{j<J}j\le(J+1)^2/2$, $\sum_{j<J}j^2\le(J+1)^3/3$, and
	$H_{n-1}<\log n+0.58$.
	For the second inequality in \eqref{eq:gram-head-tail-cut}, use
	$d_j/j\le L_n+T_j/j$. The contribution from $L_n$ is bounded by
	the first line of $\mathcal T$, by the deficit estimate in
	Lemma~\ref{lem:fnd-prefix-basic} and
	$\sum_{j=1}^{n-1}\sqrt{\min(j,n-j)}\le\sqrt2\,n^{3/2}/3+\sqrt{2n}$.
	Pair each index of the other parity with $j+1$. The Abel bounds
	\eqref{eq:fit-abel-bound}, with exponents $1$ and $1/2$, give the term
	containing $t$.
	For the error from the parity shift, use
	\eqref{eq:gram-positive-milin-increments}, at most $(n+1)/2$ indices, and
	$\sum_{j\not\equiv n\ (2)}\min(j,n-j)\le n^2/8+n/2$.
	Cauchy and Minkowski give exactly the final two terms of $\mathcal T$.
	Lemma~\ref{lem:fnd-prefix-basic} gives $A_j/j\ge c_H$ for $j<J$
	and $A_j/j\ge c_T$ for $j\ge J$. Apply \eqref{eq:fit-gram-decomposition}
	and $|c_j|^2<1.367$ to obtain the first bound in \eqref{eq:gram-cut-bound}.
	For the second, combine \eqref{eq:common-gram-mass} with
	$2j\chi(d_j/j)=r(A_j/j)d_j^2/j$ and use the monotonic decrease
	of $r(c)$ on $(0,1]$.
	With $d,z,\ell,t,I,c_*$ and $b$ fixed, the upper bounds in
	\eqref{eq:gram-head-tail-cut} are nonincreasing in $n$, while $c_H,c_T$
	are nondecreasing. To see the monotonicity of the logarithmic term,
	use that $(\log n+0.58)/n$ decreases for $n\ge2$; the other terms
	are products or sums of nonnegative decreasing factors. Thus the
	right-hand side of \eqref{eq:gram-cut-bound} can be evaluated at the
	lower endpoint $N$ of the index range.
	For the harmonic bound used in $\mathcal H$, integral comparison gives
	\[
	H_{n-1}-\log n<H_{256}-\log256
	<H_{256}-16\sum_{k=0}^{3}\frac1{(2k+1)3^{2k+1}}<0.58.
	\]
	
	\subsubsection{A common prefix bound and curvature update}
	
	The finite node tests for the continuation of Section~\ref{sec:general-fractional}
	use the numerical bound $\log H/\sigma_n\le0.672489<17/25$ at a minimizing
	rotation for $4\le n\le144$ and $L_n\le0.072$, when $\sigma_n>0$.
	The verification of this numerical input is given in
	Appendix~\ref{sec:general-bootstrap-scalar}. Consequently, the identity
	$L_n=\sigma_n-\log H$ in Lemma~\ref{lem:general-fractional-identity} gives
	\begin{equation}\label{eq:basic-prefix-energy}
		\widehat\sigma_n\le\frac{25}{8}L_n
		\qquad(4\le n\le144,\ L_n\le0.072).
	\end{equation}
	The case $\widehat\sigma_n=0$ is immediate. In the remainder of this
	subsection we choose an input rotation minimizing $\sigma_n$.
	Suppose $0<\varepsilon_n\le u<1$ and $T_n/D\ge t_0$, and put
	$\beta=1+u/2+u^2/(3(1-u))$. Since $A_n\ge n-D$, the definition of $L_n$
	and the series for $-\log(1-\varepsilon_n)$ give
	\begin{equation}\label{eq:prefix-L-budget}
		L_n\le-\log(1-\varepsilon_n)-T_n/n\le\varepsilon_n(\beta-t_0).
	\end{equation}
	For all 33 comparisons with $45\le n\le144$ and $D\le2.024$,
	we have $L_n\le-\log(1-2.024/45)<0.046022<0.072$.
	Combining \eqref{eq:basic-prefix-energy} and \eqref{eq:prefix-L-budget}, the initial bound
	$\sigma_n/{\varepsilon_n}\le(25/8)(\beta-t_0)_+$ applies on every cell.
	
	We next refine the curvature bound in Lemma~\ref{lem:stationary-hahn}.
	Suppose $\sigma_n\le s{\varepsilon_n}$, $\rho\le c{\varepsilon_n}$, and
	$|F-1-F_2|\le R{\varepsilon_n}$, where $F,\rho,F_2$ are as in
	Lemma~\ref{lem:stationary-hahn}. Set
	\[
	A=\min(s,c/2)+R,\qquad
	B=\min(s/3,c/\sqrt8)+R.
	\]
	If $uA<1$, then
	\begin{equation}\label{eq:scalar-curvature-update}
		\frac\rho {\varepsilon_n}\le (\beta-t_0)_++R+
		\frac{uB^2}{2(1-uA)^2}.
	\end{equation}
	Indeed, $\operatorname{Re}F\ge1-uA>0$ and
	$|\tan\arg F|\le {\varepsilon_n}B/(1-uA)$, so
	$-\log\cos\arg F\le {\varepsilon_n}^2B^2/[2(1-uA)^2]$.
	Using $|F|=(1-\varepsilon_n)e^{\sigma_n+T_n/n}$ and
	$\log\operatorname{Re}F\le\operatorname{Re}F-1
	\le\sigma_n-\rho+R\varepsilon_n$, we obtain
	\eqref{eq:scalar-curvature-update} after cancellation of $\sigma_n$
	and application of the upper bound for
	$-\log(1-\varepsilon_n)-T_n/n$ in \eqref{eq:prefix-L-budget}.
	By Lemma~\ref{lem:stationary-hahn}, each decrease of $c$ also permits
	replacing $s$ by $\min(s,3c/2)$.
	
	The remainder in \eqref{eq:scalar-curvature-update} is estimated in the
	orthogonal coordinates of Lemma~\ref{lem:stationary-hahn}.  With $q_0=2$ and
	$q_r=1-2/((r+1)(r+2))$ for $r\ge1$, stationarity gives
	$\sum_rq_r|z_r|^2\le\rho$.
	Lemma~\ref{lem:tensor-gram}, applied to the coordinates
	$\sqrt{q_r}z_r$, bounds each homogeneous term through degree ten
	by the operator norm of the matrix with one tensor index as its row
	and all other indices as its column.
	Lemma~\ref{lem:centered-exponential} bounds the remaining tail.
	After division by $\varepsilon_n$, each homogeneous bound is a
	nonnegative multiple of a nonnegative power of $\varepsilon_n$.
	The tail estimate has the same monotonicity on its domain. Hence their
	values at $u$ apply throughout the closed cell.
	All scalar operations in this update are outward interval operations;
	its matrix input and residual checks are included in
	Appendix~\ref{sec:matrix-input-arithmetic}.
	
	\subsubsection{Matched means and scalar refinements}

	We use linear combinations of the means $\mu_j$ to bound real linear
	functionals of the logarithmic coefficients. Retain $w_i=1-i/n$ and
	$D_i=iw_i$ from Section~\ref{sec:finite-coefficient-estimates}.
	Given real numbers $q_i$, $1\le i<n$, choose real coefficients $\xi_j$
	for $2\le j\le n$, $j\equiv n\pmod2$, and put
	$Q_i=\sum_{\substack{2\le j\le n\\j\equiv n\pmod2}}\xi_jw_{j,i}$.
	The identity \eqref{eq:prefix-logarithmic-identities} gives
	\begin{equation}\label{eq:matched-mean-identity}
		\sum_{i=1}^{n-1}q_i\operatorname{Re}g_i
		=-\frac12\sum_{i=1}^{n-1}\frac{Q_i}{w_i}D_i|g_i|^2
		-\frac12\sum_{\substack{2\le j\le n\\j\equiv n\pmod2}}\xi_jT_j/j
		+\varepsilon,
	\end{equation}
	where $|\varepsilon|\le\sqrt{\sigma_n\sum_{i=1}^{n-1}(q_i-Q_i)^2/D_i}$.
	Indeed, multiply $-2\operatorname{Re}\mu_j=\sigma_j+T_j/j$ by $\xi_j$,
	sum over the matching parity, and apply weighted Cauchy--Schwarz to
	$\sum_{i=1}^{n-1}(q_i-Q_i)\operatorname{Re}g_i$.
	
	The first sum on the right of \eqref{eq:matched-mean-identity}, without
	the factor $-1/2$, lies between $\sigma_n\min_{1\le i<n}(Q_i/w_i)$ and
	$\sigma_n\max_{1\le i<n}(Q_i/w_i)$. For the second sum,
	Lemma~\ref{lem:fnd-legendre} gives, when $T_n>0$,
	\[
	\sum_{\substack{2\le j\le n\\j\equiv n\pmod2}}\xi_jT_j/j
	=\frac{T_n}{n}\sum_{\ell}\pi_\ell
	\sum_{\substack{2\le j\le n\\j\equiv n\pmod2}}\xi_j
	\frac{nB_{j-1,\ell}}{jB_{n-1,\ell}},
	\]
	where $\pi_\ell=B_{n-1,\ell}\mathcal L_\ell(f)/T_n$ and only
	$\ell<n$ with $B_{n-1,\ell}>0$ occur. The weights $\pi_\ell$ are
	nonnegative and sum to one. Hence the minimum and maximum of the
	inner sum give lower and upper bounds after multiplication by $T_n/n$.
	If $T_n=0$, the nonnegativity in Lemma~\ref{lem:fnd-legendre} gives
	$T_j=0$ for every $j\le n$ of the same parity.
	The coefficients $\xi_j$ can be chosen by piecewise linear interpolation
	on $n,n-2,\ldots$: the function $(1-i/j)_+$ has a slope jump of $1/j$
	at $i=j$, so the coefficients follow from successive slope differences.
	
	The complex-linear extension of the corresponding real functional can
	also be used for a specified input of the tensor in
	Lemma~\ref{lem:tensor-gram}. For odd degree $r$, the real part of a
	real-coefficient $r$-linear form vanishes when all inputs are purely
	imaginary. Subtract its value on $(\mathrm i\operatorname{Im}z)^{\otimes r}$
	and telescope the $r$ inputs. Each of the $r$ resulting terms contains
	one real input $\operatorname{Re}z$. This explains the factor at most
	$r$ when \eqref{eq:matched-mean-identity} is used for one real tensor input.
	
	We next derive two scalar bounds for the centred exponential. Write
	$\sigma=\sigma_n$ within this calculation. Let $F=1+F_2+R$, with $|R|\le a\sigma$ and
	$\operatorname{Re}R\le b\sigma$.  The stationary ground coordinate
	in Lemma~\ref{lem:stationary-hahn} gives, for some $x\in[0,1]$,
	$|F_2+x\sigma|\le(1-x)\sigma/3$.
	For $0<\sigma\le H\le3$, we have
	\begin{equation}\label{eq:scalar-mean-modulus}
		\frac{|F|-1}{\sigma}\le\frac13+a,\qquad
		\frac{|F|^2-1}{2\sigma}
		\le b+\max\left\{\frac13+\frac H2(\tfrac13+a)^2,
		-1+\frac H2(1+a)^2\right\}.
	\end{equation}
	For the first inequality in \eqref{eq:scalar-mean-modulus}, use the
	convexity of $|1-x\sigma|+(1-x)\sigma/3$ in $x$. Its values at $x=0,1$
	are bounded by $1+\sigma/3$, since $\sigma\le3$. For the second inequality,
	expand $|F|^2$ using $\operatorname{Re}(F_2+R)\le\sigma((1-x)/3-x+b)$
	and $|F_2+R|\le\sigma(x+(1-x)/3+a)$. The resulting quadratic upper bound
	is convex in $x$, so its maximum is attained at one of the endpoints.
	If $\varepsilon_n\le u<1$, $t=T_n/D\ge t_0$, and $\sigma/{\varepsilon_n}\ge s_*>0$,
	then $|F|\ge e^{\eta\sigma}$ with
	$\eta=1-((1-u)^{-1}-t_0)_+/s_*$.
	For $\eta>0$, monotonicity of the exponential difference quotients gives
	lower bounds $(e^{\eta l}-1)/l$ and $(e^{2\eta l}-1)/(2l)$ for the two
	left-hand sides of \eqref{eq:scalar-mean-modulus} on every closed energy
	interval $l\le\sigma\le H$. At $l=0$ both expressions are $\eta$ by
	continuity. If either lower bound exceeds its corresponding upper bound
	in \eqref{eq:scalar-mean-modulus}, the entire cell is excluded.
	
	\subsection{Refining a curvature bound on a closed parameter cell}
	\label{sec:curvature-cell-refinement}
	
	We now give sufficient conditions for improving an established upper
	bound for $\rho/\varepsilon_n$ on a closed parameter cell.
	Retain the stationary rotation of Lemma~\ref{lem:stationary-hahn}.
	Write $t=T_n/D$, $\sigma=\sigma_n$, and
	$F=\Phi_n(e^{2(G-\mu_n)})=1+\sum_{h\ge2}F_h$, where $F_h$ is the
	homogeneous term of degree $h$ in the coefficients of $G$.
	Thus $\rho=\sigma-\operatorname{Re}F_2$ and
	$|F|=(1-{\varepsilon_n})e^{\sigma+t{\varepsilon_n}}$.
	In this subsection $0<{\varepsilon_n}\le U<1$, $t\ge t_-$, and
	$a\rho\le\sigma\le b\rho$, where $0<a\le b$ and $t_-\ge0$.
	Put $c=\rho/{\varepsilon_n}$ and suppose that $c\le R$ has already been established.
	All bounds below hold throughout the chosen closed cell.
	
	Suppose the tensor estimates give nonnegative numbers $p,K_3,K'_3,K_4,K_4^r$
	such that, with $\tau=\sqrt{\varepsilon_n/U}$,
	\begin{gather}
		|\operatorname{Im}F_2|\le p\rho,\qquad
		\operatorname{Re}F_3\le\varepsilon_n\tau K_3,\qquad
		|F_3|\le\varepsilon_n\tau K'_3,\notag\\
		\left|\sum_{h=4}^{\infty}F_h\right|\le\varepsilon_n\tau^2K_4,\qquad
		\operatorname{Re}\sum_{h=4}^{\infty}F_h\le\varepsilon_n\tau^2K_4^r.
		\label{eq:curvature-tensor-bounds}
	\end{gather}
	The separate real-part bound permits $K_4^r\le K_4$.
	Let $P(r)$ be the available upper bound for
	$|\operatorname{Im}F|/{\varepsilon_n}$ at curvature $\rho=r{\varepsilon_n}$.
	For the unrefined estimate, take the norms of the homogeneous
	tensors over all input directions allowed by the quadratic curvature
	bound. If the bound for the tail is obtained by summing bounds on its
	homogeneous terms, then
	\begin{equation}\label{eq:curvature-imaginary-bound}
		P(r)=pr+(r/R)^{3/2}K'_3+(r/R)^2K_4.
	\end{equation}
	Indeed, for $0\le r\le R$ and $R>0$, rescaling an input by
	$\sqrt{r/R}$ multiplies its degree-$h$ term by $(r/R)^{h/2}$.
	For $h\ge4$ this is at most $(r/R)^2$.
	At zero curvature the nonlinear terms vanish.
	In the curvature calculation, \eqref{eq:tensor-gram-identity} gives
	nonnegative constants $k_h$ for the individual degrees $3\le h\le10$.
	After division by $\varepsilon_n$, their bounds have the form
	$k_h U^{h/2-1}r^{h/2}$. For the remaining degrees, apply
	\eqref{eq:hilbert-exponential-tail} with $p=11$ and
	$2\sigma_n\le 2br\varepsilon_n$. The resulting bound after division
	by $\varepsilon_n$ is at most
	\[
	\frac{\sqrt{e^{11}-1}}{U}\,
	\frac{(2brU/11)^{11/2}}{\sqrt{1-2brU/11}} .
	\]
	Here $brU<1$ in the application below. This expression divided by
	$r^2$ is nondecreasing, so the same scaling applies to the infinite tail.
	
	For the fitted estimate, let $x,y$ bound the real and imaginary shares
	of the curvature on the cell. Put $s(r)=\min\{s_0,br\}$, where $s_0$
	bounds $\sigma_n/\varepsilon_n$, and let $t_+$ bound $T_n/D$.
	Write $u_x=\sqrt{xr}$ and $u_y=\sqrt{yr}$. The residual norm and
	the two terms on the right of \eqref{eq:matched-mean-identity} give
	each fitted real slot a bound, after division by $\sqrt{\varepsilon_n}$, of the form
	\[
	m_j(r)=\min_\nu\left\{A_{j\nu}u_x+
	\tfrac12\sqrt U\bigl(B_{j\nu}s(r)+C_{j\nu}t_+\bigr)\right\},
	\qquad j=2,3 .
	\]
	The three coefficients are nonnegative norm bounds. Multiplication by
	the remaining slot bounds gives $u_y m_2(r)$ in degree two and
	$\sqrt U\,(J_3 u_y^3+u_xu_y m_3(r))$ in degree three, where $J_3\ge0$
	bounds the purely imaginary cubic tensor. In each degree one may take
	the smaller of this estimate and the unfitted one. The fitted quartic
	estimate changes only the coefficient of $Ur^2$.
	Each $m_j$ is nondecreasing. Thus each displayed contribution divided
	by $\sqrt r$ is nondecreasing for $r>0$, as is their sum, including
	the higher-degree tail. The unfitted $P(r)$ in
	\eqref{eq:curvature-imaginary-bound} has the same property after
	division by $r$.
	
	Set $\beta=1+U/2+U^2/(3(1-U))$ and
	\[
	Q=P(R)\max\{1,e^{-aRU}/(1-U)\},\qquad
	J=\frac{UQ^2}{2(1-U^2Q^2)}.
	\]
	For $s\ge0$ and $z\in\mathbb R$, write
	$M(s,z)=\max_{0\le r\le1}(sr+zr^2)$.
	This maximum is $s+z$ when $z\ge-s/2$, and
	$-s^2/(4z)$ when $z<-s/2$.
	
	\begin{lem}\label{lem:curvature-cell-update}
		Suppose that $bRU<1$, $U(R/2+K'_3+K_4)<1$, and $UQ<1$.
		For the fitted choice of $P$, suppose also that $aRU<1/2$.
		If $d\ge0$ satisfies
		\begin{equation}\label{eq:curvature-real-test}
			1-t_-+
			M\left(K_3,\,\beta-1+K_4^r+J
			-\frac U2(ad+t_--\beta-J)_+^2\right)\le d,
		\end{equation}
		then $c\le d$.
	\end{lem}
	
	\begin{proof}
		By Lemma~\ref{lem:stationary-hahn} and \eqref{eq:curvature-tensor-bounds}, $|F-1|\le U(R/2+K'_3+K_4)<1$.
		Thus $\operatorname{Re}F>0$ and $\theta=\arg F$ lies in
		$(-\pi/2,\pi/2)$.
		For $0<r\le R$, the function $P(r)e^{-ar\varepsilon_n}$ is nondecreasing.
		For \eqref{eq:curvature-imaginary-bound}, write it as the product of
		$P(r)/r$ and $re^{-ar\varepsilon_n}$; both factors are nondecreasing
		because $aRU\le bRU<1$. For the refined bound, use $P(r)/\sqrt r$
		and $\sqrt r e^{-ar\varepsilon_n}$, with $aRU<1/2$.
		Since $|F|\ge(1-\varepsilon_n)e^{ac\varepsilon_n}$, we obtain
		\begin{equation}\label{eq:curvature-argument-bound}
			|\sin\theta|\le\frac{\varepsilon_n P(R)e^{-aR\varepsilon_n}}{1-\varepsilon_n}
			\le\varepsilon_n Q.
		\end{equation}
		The last inequality follows because
		$-aR{\varepsilon_n}-\log(1-{\varepsilon_n})$ is convex on $[0,U]$.
		
		The series for $-\log(1-{\varepsilon_n})$ gives
		$-\log(1-{\varepsilon_n})\le {\varepsilon_n}+({\varepsilon_n}^2/U)(\beta-1)$.
		By \eqref{eq:curvature-argument-bound},
		$-\log\cos\theta=-\tfrac12\log(1-\sin^2\theta)
		\le\varepsilon_n^2Q^2/(2(1-U^2Q^2))$. Consequently,
		\begin{equation}\label{eq:curvature-real-log}
			\log\operatorname{Re}F\ge\sigma+t\varepsilon_n-\varepsilon_n
			-\varepsilon_n\tau^2(\beta-1+J).
		\end{equation}
		Suppose that $c>d$. By $\sigma\ge a\rho$, \eqref{eq:curvature-real-log}
		also gives $\log\operatorname{Re}F\ge\varepsilon_n(ad+t_--\beta-J)$.
		Apply $e^x\ge1+x+(x_+)^2/2$ using the lower bound
		\eqref{eq:curvature-real-log} for the linear term and the last bound
		for the quadratic correction.
		On the other hand, \eqref{eq:curvature-tensor-bounds} gives
		$\operatorname{Re}F\le1+\sigma-\rho+\varepsilon_n\tau K_3
		+\varepsilon_n\tau^2K_4^r$.
		Comparing the upper and lower bounds, cancelling $1+\sigma$, and dividing
		by $\varepsilon_n$, yields
		\[
		c\le1-t_-+\tau K_3+
		\tau^2\left(\beta-1+K_4^r+J
		-\frac U2(ad+t_--\beta-J)_+^2\right).
		\]
		Since $0\le\tau\le1$, the right-hand side is at most $d$ by
		\eqref{eq:curvature-real-test}. This contradicts $c>d$.
	\end{proof}
	
	There is a second comparison in which part of the cubic term is
	retained before taking the modulus.
	For $0\le\zeta\le1$, put
	$A=\zeta K_3+(1-\zeta)K'_3$,
	$d_0=1+U(\min\{0,a-1\}R-\zeta K'_3)$, and
	$J_0=U(pR+\zeta K'_3)^2/(2d_0)$ when $d_0>0$.
	
	\begin{lem}\label{lem:curvature-modulus-update}
		If $d_0>0$ and $d\ge0$ satisfies
		\begin{equation}\label{eq:curvature-modulus-test}
			1-t_-+
			M\left(A,\,\beta-1+K_4+J_0
			-\frac U2(ad+t_--\beta)_+^2\right)\le d,
		\end{equation}
		then $c\le d$.
	\end{lem}
	
	\begin{proof}
		Set $Z=1+F_2+\zeta F_3$.
		Since $\operatorname{Re}F_2=\sigma-\rho$, $\sigma\ge a\rho$, and
		$\rho\le R\varepsilon_n$, the estimates \eqref{eq:curvature-tensor-bounds}
		give $\operatorname{Re}Z\ge d_0$ and
		$|\operatorname{Im}Z|\le\varepsilon_n(pR+\zeta K'_3)$.
		As $d_0>0$, we have
		$|Z|-\operatorname{Re}Z\le(\operatorname{Im}Z)^2/(2d_0)$.
		Adding the bounds for $(1-\zeta)F_3$ and the terms of degree at least four
		gives
		\begin{equation}\label{eq:curvature-modulus-upper}
			|F|\le1+\sigma-\rho+\varepsilon_n\tau A
			+\varepsilon_n\tau^2(K_4+J_0).
		\end{equation}
		The identity for $|F|$ gives
		$\log|F|\ge\sigma+t{\varepsilon_n}-{\varepsilon_n}-{\varepsilon_n}\tau^2(\beta-1)$.
		If $c>d$, it also gives
		$\log|F|\ge {\varepsilon_n}(ad+t_--\beta)$.
		Apply $e^x\ge1+x+(x_+)^2/2$ to the lower bounds for $\log|F|$.
		Comparing with \eqref{eq:curvature-modulus-upper}, cancelling $1+\sigma$,
		and dividing by $\varepsilon_n$ gives $c\le d$ by
		\eqref{eq:curvature-modulus-test}, contradicting $c>d$.
	\end{proof}

	In the finite verification, bisection proposes an upper bound $d$.
	The proposed bound is accepted only after the full inequality
	\eqref{eq:curvature-real-test} or \eqref{eq:curvature-modulus-test}
	has been verified by outward interval arithmetic, with the required
	reserve. The function $M(s,z)$ is nondecreasing in each argument,
	so upper endpoints may be used for both coefficients. No sign
	conclusion from the numerical search is used in the proof.
	
	\subsection{Curvature and phase at a fixed deficit endpoint}
	\label{sec:phase-scalar}
	
	We refine the phase estimate at the fixed upper endpoint of a deficit cell.
	Let $U<1$ be the upper bound for $\varepsilon_n$ on the cell, so that $0<\varepsilon_n\le U$.
	Choose the input rotation minimizing $\sigma_n$ as in
	Lemma~\ref{lem:stationary-hahn}; every coefficient and energy in this
	subsection refers to that same rotation.
	Retain $\mu_n$, $\sigma_n$, and $Q_n$ from
	Section~\ref{sec:fnd-finite-energy}, and put
	$\rho=\sigma_n+2\operatorname{Re}Q_n$ and
	$F=e^{-2\mu_n}a_n/n$.
	Then $|F|=(1-{\varepsilon_n})e^{\sigma_n+T_n/n}$.
	We assume the bound $|F-1|<1$, established by the curvature and
	remainder estimates on the parameter cells under consideration;
	we use the argument of $F$ in $(-\pi/2,\pi/2)$.
	Conjugating the normalized function if necessary, we assume
	$\arg F\ge0$. The energies and curvature bounds are unchanged.
	By Lemma~\ref{lem:stationary-hahn}, in the stationary input direction,
	$\rho\ge0$ and $1/2\le\sigma_n/\rho\le3/2$ when $\rho>0$.
	If $\rho=0$, then $\sigma_n=0$ by Lemma~\ref{lem:stationary-hahn}. In particular $t_1=1$, and equality in the second Bieberbach inequality implies $f=k$, contrary to $D>0$. We may therefore assume $\rho>0$.
	
	Suppose that the current bounds are
	$\rho\le CU$, $\sigma_n\le SU$, and $2|\arg F|\le E_\phi U$,
	and that $a\rho\le\sigma_n\le b\rho$ and
	$t_-\le T_n/D\le t_+$.
	The bounds $CU,SU,E_\phi U$ are absolute throughout the cell; they are not
	bounds at the variable scale $\varepsilon_n$. The same convention is
	used after each refinement.
	
	For a unit direction $(\cos\theta,\sin\theta)$, the verified
	quadratic, cubic, and quartic forms give a support of the following
	kind on a closed curvature interval $p_0\le\rho\le p_1$:
	\begin{equation}\label{eq:phase-affine-support}
		\operatorname{Re}(e^{-i\theta}F)-\lambda(T_n/n)^2
		\le K+(1+\kappa)\sigma_n.
	\end{equation}
	Here $\lambda\ge0$, $1+\kappa>0$, and the constant $K$ includes
	the complete terms of degree at least five.
	Retain the homogeneous terms $F_h$ from
	Section~\ref{sec:curvature-cell-refinement}.
	Lemma~\ref{lem:sphere-matrix-certificate} gives a common upper
	bound $y$ on the curvature cell for
	\[
	\frac{\operatorname{Re}(e^{-i\theta}(F_2+F_3+F_4))
		-\operatorname{Re}F_2-\kappa\sigma_n-\lambda(T_n/n)^2}{\rho}.
	\]
	Since $\operatorname{Re}F_2=\sigma_n-\rho$, the support constant is
	$K=\cos\theta+\max\{p_0(y-1),p_1(y-1)\}+R_5$,
	where $R_5$ is the verified remainder bound on the cell.
	Choose real coordinates orthonormal for the positive quadratic form
	$\rho$ in Lemma~\ref{lem:stationary-hahn}. In the chosen coordinates the
	coefficient vector is $\sqrt\rho\,z$, with $\|z\|=1$.
	Let $J$ be the matrix representing $\sigma_n$, so that
	$\sigma_n=\rho z^{\mathsf T}Jz$, and let the real row $d$ represent
	the functional $2\operatorname{Re}\mu_n$.
	The correction in \eqref{eq:phase-affine-support} comes from the square
	$\lambda(dz+\sqrt\rho\,z^{\mathsf T}Jz)^2$ in the sphere
	polynomial: multiplication by $\rho$ gives exactly $\lambda(T_n/n)^2$.
	Indeed, $\sqrt\rho\,dz+\rho z^{\mathsf T}Jz=-T_n/n$ by
	$-2\operatorname{Re}\mu_n=\sigma_n+T_n/n$.
	
	Let $I=[\alpha,\beta]$ be a closed interval containing all admissible
	values of $\sigma_n$ on the curvature cell.  For example one may take
	$\alpha=ap_0$ and $\beta=\min\{bp_1,\sigma_{\max}\}$, where
	$\sigma_{\max}$ is the initial absolute energy bound.
	If $\alpha>\beta$, the cell has no admissible input; otherwise
	let $x_*$ be the projection of $1-K/(1+\kappa)$ onto $I$.
	Direct differentiation shows that
	$e^{-x}(K+(1+\kappa)x)$ is maximized at $x_*$.
	For any fixed $\varepsilon>0$, put
	\begin{equation}\label{eq:phase-support-parameter}
		q=x_*-\log\max\{\varepsilon,K+(1+\kappa)x_*\}.
	\end{equation}
	Then $e^{-q}\ge e^{-x}(K+(1+\kappa)x)$ for every $x\in I$.
	Taking $x=\sigma_n$ gives the hypothesis of the following lemma.
	The positive cutoff also covers the case of a nonpositive affine bound.
	The finite verification uses $\varepsilon=0.001$.
	
	\begin{lem}\label{lem:phase-support-exclusion}
		Suppose that a real number $q$ satisfies
		$\operatorname{Re}(e^{-i\theta}F)-\lambda(T_n/n)^2
		\le e^{\sigma_n-q}$ throughout a specified curvature interval.
		Set $\ell=\max\{0,-\log(1-U)-Ut_-\}$.
		Put $\phi=\arg F$.
		Then
		\begin{equation}\label{eq:phase-support-cosine}
			\cos(\phi-\theta)
			\le e^{\ell-q}+\frac{\lambda(Ut_+)^2}{1-U}.
		\end{equation}
	\end{lem}
	
	\begin{proof}
		Divide the assumed support inequality by
		$|F|=(1-{\varepsilon_n})e^{\sigma_n+T_n/n}$.
		The first quotient is at most $e^{\ell-q}$, because
		$-\log(1-{\varepsilon_n})-{\varepsilon_n}t_-$ is convex on $[0,U]$ and hence is at most
		the larger of its two endpoint values.
		The second quotient is at most $\lambda(Ut_+)^2/(1-U)$,
		since $0\le T_n/n\le Ut_+$ and $\sigma_n\ge0$.
	\end{proof}
	
	For each curvature cell, \eqref{eq:phase-support-parameter} gives an
	admissible value of $q$. Taking the maximum over different values of
	$\kappa$ preserves the support inequality. To obtain a bound valid
	on an entire interval of larger curvatures, take the minimum of the
	admissible values of $q$ over all cells covering that interval.
	The phase comparison may increase $\lambda$ on its right-hand side.
	The routine \href{https://github.com/zhangteng2000/zalcman-verification/blob/cd956ec90597b37034a7f7c0fbf17b8cedae2c42/runtime/round2_joint_phase.py}{\texttt{round2\_joint\_phase}} uses $0.72$, and
	\href{https://github.com/zhangteng2000/zalcman-verification/blob/cd956ec90597b37034a7f7c0fbf17b8cedae2c42/runtime/round2_nine_phase.py}{\texttt{round2\_nine\_phase}} uses $0.175$. Both support polynomials use $\lambda=0.175$ for the squared term.
	In the refinement at $n=9$, the right end is the first stored
	endpoint above $\min\{CU,2\sigma_{\max}\}$; no larger curvature
	is admissible. Thus the truncated successive minimum has the same
	meaning.
	
	Let $R$ be the right-hand side of \eqref{eq:phase-support-cosine}. If $R<1$, every angle in
	the open interval
	$(\theta-\arccos R,\theta+\arccos R)$ is excluded.
	The interval of admissible phases is initially $[0,E_\phi U/2]$.
	A left or right endpoint is moved only when an excluded interval
	covers that endpoint. Endpoints of the excluded interval remain
	admissible. An empty remaining phase interval excludes the queried
	curvature range.
	
	Starting with $0\le\rho/(CU)\le1$, nine bisection steps improve
	only the upper endpoint: a trial value replaces that endpoint only
	after the entire larger-curvature range has been excluded.
	No monotonicity of a numerical feasibility test is assumed.
	If the resulting upper bound for $\rho/(CU)$ is $\xi\le1$, then
	$\rho\le \xi CU$ and $\sigma_n\le\min\{S,b\xi C\}U$.
	
	The phase bound may be decreased at the same time.
	In the imaginary-part estimate each term is a nonnegative bound
	which decreases by a factor at most $\sqrt\xi$ when
	the curvature cap is replaced by  $\xi$ times that cap and other
	absolute bounds are held fixed. The attenuation factor increases
	by at most $e^{(1-\xi)aCU}$.
	Indeed, the bound for the imaginary part, divided by $\sqrt\rho$,
	is nondecreasing in $\rho$. The bound itself, multiplied by
	$e^{-a\rho}$, is therefore nondecreasing up to $CU$ when $aCU<1/2$.
	One may consequently use $\rho=\xi CU$ in this product and
	$1-{\varepsilon_n}\ge1-U$ in the modulus denominator. 
	The identity for $|F|$ still uses $\varepsilon_n$; only the
	inequalities for the absolute curvature and the modulus denominator
	use $U$.
	If $0<\xi\le1$ and $aCU<1/2$, the product
	$\sqrt\xi\,e^{(1-\xi)aCU}$ is at most one, since
	$\log\xi\le\xi-1$.
	For the initial phase bound, the calculation uses
	$E_\phi U\ge2H/\sqrt{1-H^2}$, where $H<1$ is its bound for
	$|\sin\arg F|$. If $H$ is reduced by a factor at most one,
	then $2H/\sqrt{1-H^2}$ decreases by at least that factor.
	Thus the updated phase bound is
	\begin{equation}\label{eq:fixed-endpoint-phase-update}
		E_\phi\min\{1,\sqrt\xi\,e^{(1-\xi)aCU}\}.
	\end{equation}
	
	Formula \eqref{eq:fixed-endpoint-phase-update} requires a phase
	estimate established at the same curvature bound.
	To account for the positive numerical padding, let $C_0U$ and
	$E_{\phi,0}U$ be the bounds before padding, and let $C\ge C_0$ be the
	cap used in the query. If  $\xi C\le C_0$, the argument for \eqref{eq:fixed-endpoint-phase-update} gives
	the factor
	$\sqrt{\xi C/C_0}\,e^{a(C_0-\xi C)U}$ relative to $E_{\phi,0}$.
	If  $\xi C\ge C_0$, the old bound $E_{\phi,0}$ remains valid.
	Thus, in the branch $aCU<1/2$, a valid common upper bound is
	\begin{equation}\label{eq:padded-phase-update}
		E_{\phi,0}\min\left\{1,
		\sqrt\xi\,e^{(1-\xi)aCU}\sqrt{\frac C{C_0}}\right\}.
	\end{equation}
	Here we have dropped the additional factor
	$e^{-a(C-C_0)U}\le1$.
	The outward verification checks the phase bound against
	\eqref{eq:padded-phase-update} and verifies the first phase interval
	separately. This accounts for the reserves in both bounds.
	
	The five subsequent curvature intervals have endpoints
	$0,0.74,0.84,0.91,0.955,1$, relative to the new cap $CU$.
	On the first interval we use the full phase bound. On every other
	interval, its left endpoint determines the bound in
	\eqref{eq:phase-support-cosine}, and its right endpoint bounds the
	curvature contribution to the terminal expression.
	
	\subsection{Modulus bounds without a phase restriction}
	
	For the modulus comparison, first put $P=1+F_2+F_3+F_4$ and
	use $|F-P|\le R_5$. Let $(c_j,a_j)$ be the vertices in the closed upper half-plane of a polygon
	symmetric about the real axis and containing the unit disk. Then
	$|P|\le\max_j(c_j\operatorname{Re}P+a_j|\operatorname{Im}P|)$.
	Conjugation preserves $\rho$, $\sigma_n$, and $T_n$. Applying the
	support bound also to the conjugated coefficient vector therefore
	covers both signs of $\operatorname{Im}P$.
	Consequently,
	\begin{equation}\label{eq:polygon-modulus-bound}
		|F|-\lambda(T_n/n)^2
		\le\max_j\{c_j\operatorname{Re}P+a_j|\operatorname{Im}P|
		-\lambda(T_n/n)^2\}+R_5.
	\end{equation}
	In \eqref{eq:polygon-modulus-bound}, the remainder $R_5$ has
	coefficient one because the polygon comparison is applied before
	adding the remainder. The minimum of the admissible exponential
	support parameters over the vertices gives a modulus bound. The vertices used here are intersections of the
	tangents at successive half-angle parameters $s,t$ and have
	coordinates $((1-st)/(1+st),(s+t)/(1+st))$.
	
	There is an equivalent comparison using an exponential difference.
	Suppose that $|F|\ge e^{\sigma_n-\ell}$ and use the uncorrected
	support, with $\lambda=0$. A curvature cell is excluded if, for
	every polygon vertex $(c,a)$, the quantity
	\begin{equation}\label{eq:polygon-cell-exclusion}
		1-c+\min\{p_0(1-y),p_1(1-y)\}
		+\min_{x\in I}\{e^{x-\ell}-1-(1+\kappa)x\}-R_5
	\end{equation}
	is positive. Indeed, \eqref{eq:polygon-cell-exclusion} bounds from below
	the difference between the lower bound $e^{\sigma_n-\ell}$ and the
	support at the vertex $(c,a)$. Positivity for every vertex contradicts
	\eqref{eq:polygon-modulus-bound}. The second minimum is attained at
	$\ell+\log(1+\kappa)$ projected onto $I$.
	This is the comparison in \href{https://github.com/zhangteng2000/zalcman-verification/blob/cd956ec90597b37034a7f7c0fbf17b8cedae2c42/runtime/round2_envelope.py}{\texttt{round2\_envelope}}.
	Its retained use has $n=12$, $\ell=0.18$, and ${\varepsilon_n}<1.9701/12$.
	The bound
	$-\log(1-{\varepsilon_n})\le {\varepsilon_n}+{\varepsilon_n}^2/2+{\varepsilon_n}^3/[3(1-{\varepsilon_n})]<0.18$
	then follows by rational arithmetic, so $T_n\ge0$ supplies the
	required modulus lower bound.
	
	The mean-square improvement subtracts $\lambda(T_n/n)^2$ from the
	support polynomial. It may be absorbed by replacing $T_n/n$ with
	$rT_n/n$ in the modulus lower bound whenever
	$(1-r)(1-{\varepsilon_n})\ge\lambda T_n/n$.
	Indeed, $e^x-e^{rx}\ge(1-r)x$ for $x\ge0$ and $0\le r\le1$, so that
	$(1-{\varepsilon_n})e^{\sigma_n+T_n/n}\ge(1-{\varepsilon_n})e^{\sigma_n+rT_n/n}+\lambda(T_n/n)^2$.
	The retained parameters are $r=0.94$ at index ten and $r=0.93$
	at index nine, with $\lambda=0.175$.
	Every retained deficit cell at $n=9,10$ has $nU<11/5$.
	Moreover, \eqref{eq:overview-classical} gives
	$T_n/n\le-\log(1-\varepsilon_n)\le U+U^2/[2(1-U)]$.
	Substitution of $U=11/50$ for index ten and $U=11/45$ for index
	nine proves
	$\lambda[U+U^2/(2(1-U))]<(1-r)(1-U)$ by rational arithmetic.
	The left side increases and the right side decreases with $U$,
	so the required strict inequality holds on each retained cell.
	
	\subsection{The quantities compared at the terminal step}
	\label{sec:general-terminal-contracts}
	
	Retain $D,\omega,Y$ from Section~\ref{sec:introduction}. Use the comparison threshold $\Theta(n)$ from Section~\ref{sec:deficit-reduction}.
	
	In addition to $Y/(nD)$ and $Y_*/(nD)$ from Lemma~\ref{lem:target-deficit},
	we use the following corrected quantity:
	\begin{equation}\label{eq:corrected-radial-ratio}
		B_{\rm r}=\frac{Y}{nD}
		-\left(1-\frac{3(2n-1)}{n^2}\right){\varepsilon_n}
		-2\left(1-\frac{2(2n-1)}{n^2}\right)\varepsilon_n^2.
	\end{equation}
	Both subtracted terms in $B_{\rm r}$ are nonnegative for $n\ge9$.
	
	\begin{lem}\label{lem:general-radial-threshold}
		Under the hypotheses of Lemma~\ref{lem:overview-reduction},
		$B_{\rm r}\ge \Theta(n)$ and $Y_*/(nD)\ge \Theta(n)$.
	\end{lem}
	
	\begin{proof}
		The assertion for $Y_*/(nD)$ is Lemma~\ref{lem:target-deficit}.
		For the bound on $B_{\rm r}$, put $c=1-2(2n-1)/n^2$.
		By \eqref{eq:overview-exact} and $|a_{2n-1}|\le2n-1$, we have
		$Y/(nD)\ge(2-{\varepsilon_n})(1+c/(1-{\varepsilon_n})^2)/2$.
		The power series of $(2-{\varepsilon_n})/(2(1-{\varepsilon_n})^2)$ is
		$1+\sum_{k=1}^{\infty}(k+2){\varepsilon_n}^k/2$.
		Since $c>0$ and $0<{\varepsilon_n}<1$, discard its terms of degree at least three.
		The constant, linear, and quadratic terms are respectively
		$\Theta(n)$, $1-3(2n-1)/n^2$, and $2(1-2(2n-1)/n^2)$.
		The definition \eqref{eq:corrected-radial-ratio} now gives $B_{\rm r}\ge\Theta(n)$.
	\end{proof}
	
	The radial constraints of Section~\ref{sec:terminal-details}, together
	with \eqref{eq:relative-grunsky-core}, \eqref{eq:arc-integral-constraints},
	and the finite coefficient estimates of Section~\ref{sec:coefficient-group},
	bound nonnegative linear combinations of $T_{2n-1}/(2n-1)$ and
	$\sigma_{2n-1}$ after division by $\varepsilon_n$. The finite exponential
	expansion then gives upper bounds for $Y/(nD)$ or the corrected quantities
	in Lemma~\ref{lem:general-radial-threshold}.
	For a few small indices we bound the residual of
	\eqref{eq:zalcman-conjecture} directly by using
	\eqref{eq:high-coefficient-core}.
	
	\subsection{The four terminal comparisons}\label{sec:terminal-comparisons}
	
	We use $\Theta(n)$ and the corrected ratios in
	Lemma~\ref{lem:general-radial-threshold}.
	
	\subsubsection{Bounds from linear supports}
	
	In a fixed parameter cell, define
	$Q=T_{2n-1}/((2n-1){\varepsilon_n})$ and $S=\sigma_{2n-1}/{\varepsilon_n}$.
	A support table lists upper bounds $P(\lambda)$ for
	$Q+\lambda S$ at explicitly listed $\lambda\ge0$, together with an
	upper bound for $S$.  For $\lambda$ between two listed values, take the corresponding convex
	combination of the two support inequalities. Beyond the last listed
	value, bound the additional multiple of $S$ by its separate upper bound.
	Every row used to construct the table is valid on the entire cell.
	
	Suppose $n\le N_1<\infty$, ${\varepsilon_n}\le u$, and $Q\le Q_0$.
	Put $\tau=(1-Q_0u)_+$ and
	$\eta=1-(2N_1-1)\tau/N_1^2$.
	Then a support for $\eta Q+\lambda S$ is
	$\eta P(\lambda/\eta)$.
	Indeed, multiply $Q+(\lambda/\eta)S\le P(\lambda/\eta)$ by
	$\eta>0$, where positivity follows from $N_1\ge9$.
	
	The corrected ratio $Y_*/(nD)$ benefits from the bound
	$1-e^{-2x}\ge2x(1-x)$ for $x\ge0$.
	With $x=T_{2n-1}/(2n-1)=Q{\varepsilon_n}$, the improvement in
	Lemma~\ref{lem:target-deficit}, after division by $nD$, is at least
	$((2n-1)^2/n^4)\tau Q$.
	Thus a terminal expression whose unmodified coefficient is
	$((2n-1)/n^2)Q$ can replace $Q$ by
	$(1-(2n-1)\tau/n^2)Q\le\eta Q$.
	The function $(2n-1)/n^2$ decreases with $n$, which justifies using
	$N_1$ in $\eta$.
	Finally, on $N\le n\le N_1$,
	$(2n-1)/n^2\le(2/N)(1-1/(2N_1))$.
	The last inequality gives a uniform factor for the modified support
	calculation at small deficits.
	
	\subsubsection{Four verification implications}
	
	Write $N$ for the lower endpoint of an index range and $N_1$ for its
	upper endpoint, allowing $N_1=\infty$. If a source estimate was
	constructed at an earlier lower endpoint $N_0$, evaluate its uniform
	constants at $N$ before applying the terminal comparison.
	
	\begin{enumerate}
		\item For an ordinary fitted region, $N\le n\le N_1$ with the prescribed
		parity and $d_0\le D\le d_1$, the verified source rows enclose
		$T_n/D$, $\sigma_n/{\varepsilon_n}$, the relevant prefix phase, the square-root
		coefficient fitting error, and the support table for $(Q,S)$.
		Every retained terminal choice is an upper bound for $Y/(nD)$.
		The upper bounds are obtained from the exponential expansion, the coefficient mean,
		the expansion centred at the prefix mean, and the tapered logarithmic
		expansion.  A finite-window refinement is used only when $N_1<\infty$.
		Taking the minimum of the valid upper bounds on each cell and the
		maximum over the covering cells gives a region-wide bound $Y/(nD)\le B$.
		If $B<\Theta(N)$, then \eqref{eq:overview-necessary} contradicts
		$\Theta(N)\le\Theta(n)\le Y/(nD)\le B$.
		For the two finite regions using the linear-deficit correction, put
		\[
		\Delta=d_0\frac{N_1^2-6N_1+3}{N_1^3},\qquad
		B_{\rm lin}=\frac{Y}{nD}-\Delta.
		\]
		Both regions have $N\ge12$. Since
		$[(n^2-6n+3)/n^3]'=(-n^2+12n-9)/n^4<0$ for $n\ge12$,
		the linear term subtracted in \eqref{eq:corrected-radial-ratio} is at least $\Delta$.
		Lemma~\ref{lem:general-radial-threshold} therefore gives
		$\Theta(n)\le B_{\rm lin}\le B-\Delta$. The verified upper bound must be smaller than $\Theta(N)$ for each
		of the two corrected regions.
		
		\item For a reflected Grunsky region, every integer $n$ in its finite
		index window is tested.  The fractional-prefix argument supplies an
		initial stationary energy bound; every subsequent refinement replaces
		an established bound by a smaller bound obtained from it.
		The unmodified terminal estimate bounds $Y/(nD)$.
		The radial refinements subtract the linear term in
		Lemma~\ref{lem:general-radial-threshold}, and the fourth-degree
		refinement also subtracts its quadratic term.
		Each of the three upper bounds is therefore an upper bound for
		$B_{\rm r}$. By Lemma~\ref{lem:general-radial-threshold}, a cell with
		$B_{\rm r}\le B<\Theta(n)$ cannot contain a counterexample.
		
		\item A logarithmic strip has $d_0>0$.
		The ordinary, stationary, and fitted-taper versions give upper bounds
		for $Y/(nD)$, either uniformly on the stated index range or by testing
		each integer in a finite range.
		The fixed-index comparison using free higher logarithmic coefficients
		bounds a different quantity.
		For $9\le n\le14$, the quantity is
		\begin{equation}\label{eq:small-index-residual}
			\frac{|a_n^2-a_{2n-1}|-(n-1)^2}{2n-1}.
		\end{equation}
		The bound uses a disc for the eliminated high logarithmic coefficients,
		or its support in the direction of $a_n^2-a_{2n-1}$.
		Under the counterexample assumption, \eqref{eq:small-index-residual} is nonnegative.
		For $n=15$, the comparison used in the verification instead bounds
		\begin{equation}\label{eq:fifteenth-index-residual}
			Y/(2n-1)-F_n(\varepsilon_n),\qquad
			F_n(x)=\frac{n^2x(2-x)}{2(2n-1)}
			\left(1+\frac{1-2(2n-1)/n^2}{(1-x)^2}\right).
		\end{equation}
		The expression in \eqref{eq:fifteenth-index-residual} is nonnegative
		under the counterexample assumption by \eqref{eq:overview-exact}.
		If $c=1-2(2n-1)/n^2$, then
		$F_n'(x)=n^2((1-x)+c/(1-x)^3)/(2n-1)>0$ for $0<x<1$.
		Thus subtracting $F_n$ at the lower deficit endpoint gives a uniform
		upper bound for \eqref{eq:fifteenth-index-residual} on the cell.
		In either case, a strictly negative verified residual excludes the cell.
		The comparison score is $\Theta(n)+\widehat R+10^{-6}$,
		where $\widehat R$ is the certified upper bound for the residual.
		A score below $\Theta(n)$ therefore certifies a negative residual.
		Each of the residual comparisons applies to a single fixed integer $n$.
		
		\item For a small-deficit target region, the calibrated support table
		and prefix bounds give $Y/(nD)\le B$.
		If the target-modulus improvement is enabled, the support for $\eta Q+\lambda S$ instead gives $Y_*/(nD)\le B$.
		Any unmodified upper bound for $Y/(nD)$ remains an upper bound for
		$Y_*/(nD)$, so the minimum over the available choices is valid.
		If $B<\Theta(N)$, Lemma~\ref{lem:target-deficit} excludes the region,
		since $\Theta(N)\le\Theta(n)\le Y_*/(nD)\le B$.
	\end{enumerate}
	
	In all four cases, the closed cells must cover the prescribed region.
	A cell may be discarded only when its constraints prove that it
	contains no admissible input. Numerical searches may propose
	multipliers, angles, or matrix factorizations, but the terminal bound
	uses only proposals verified by the corresponding full inequalities.

	\section{Finite verification}\label{sec:verification-group}
	
	\subsection{Finite certificates and coverage of the index range}
	\label{sec:coverage}
	
	To prove Lemma~\ref{lem:overview-terminal}, we establish a strict
	comparison on each of finitely many parameter regions and then show
	that their union contains every pair $(n,D)$ satisfying
	\eqref{eq:overview-deficit-range}. The verification of a regional bound
	requires analytic estimates and rigorous arithmetic, whereas the
	coverage of the admissible parameter range requires only rational
	arithmetic and monotonicity.
	
	\subsubsection{Nonnegative combinations of inequalities}
	
	\begin{lem}\label{lem:integer-dual}
		Let $x\in[0,\infty)^d$ be a column vector, let $Q>0$, and let
		$\mathsf A_j,c$ be real row vectors of length $d$ and $b_j$ real numbers,
		where $1\le j\le m$ for $\mathsf A_j$ and $b_j$.
		Suppose that $\mathsf A_jx\le Qb_j$ for $1\le j\le m$.
		For nonnegative multipliers $k_1,\ldots,k_m$, define the residual row
		$\mathsf r=Qc-\sum_{j=1}^m k_j\mathsf A_j$.
		If $\mathsf rx\le Q^2(\varepsilon B+C)$, then
		\begin{equation}\label{eq:integer-dual-bound}
			\frac{cx}{Q}\le\frac1Q\sum_{j=1}^m k_jb_j+\varepsilon B+C.
		\end{equation}
		If, in addition, $B\le cx/Q$ and $0\le\varepsilon<1$, then
		\begin{equation}\label{eq:integer-dual-absorbed}
			B\le\frac{Q^{-1}\sum_{j=1}^m k_jb_j+C}{1-\varepsilon}.
		\end{equation}
	\end{lem}
	
	\begin{proof}
		Since $k_j\ge0$, we have
		\[
		Qcx=\sum_{j=1}^m k_j\mathsf A_jx+\mathsf rx
		\le Q\sum_{j=1}^m k_jb_j+Q^2(\varepsilon B+C).
		\]
		Dividing by $Q^2$ gives \eqref{eq:integer-dual-bound}.
		Substituting $B\le cx/Q$ into the left-hand side of
		\eqref{eq:integer-dual-bound} and using $1-\varepsilon>0$ proves
		\eqref{eq:integer-dual-absorbed}.
	\end{proof}
	
	For the integer certificates we take $Q=10^{10}$, with integer entries
	in $\mathsf A_j,c$ and integer multipliers $k_j$. Each $b_j$ is enclosed
	in a rational interval. The residual row $\mathsf r$ is computed exactly,
	and the upper endpoints of the intervals for $b_j$ can be used in
	\eqref{eq:integer-dual-bound} and \eqref{eq:integer-dual-absorbed},
	since all multipliers are nonnegative. It is not necessary to find
	optimal multipliers: any choice satisfying the hypotheses of
	Lemma~\ref{lem:integer-dual} yields a valid bound.
	
	\subsubsection{Coverage by finitely many regions}
	
	As in Section~\ref{sec:terminal-comparisons}, a region consists of an
	index range $9\le N\le n\le N_1$, with $N_1\in\mathbb N\cup\{\infty\}$,
	a prescribed parity or both parities, and a closed rational interval
	$[d_0,d_1]$ for $D$. When $d_0=0$, only $0<D\le d_1$ is considered.
	We call a region verified if there is a rational number $U<\Theta(N)$
	and a real comparison quantity $B$ such that, under the hypotheses of
	Lemma~\ref{lem:overview-reduction},
	\begin{equation}\label{eq:region-contradiction}
		\Theta(n)\le B\le U
	\end{equation}
	throughout the region. Depending on the comparison used, $B$ is
	$Y/(nD)$, $Y_*/(nD)$, $B_{\rm r}$, the corrected linear ratio
	$B_{\rm lin}$, or $\Theta(n)$ plus the nonnegative residual in the
	fixed-index logarithmic comparison of
	Section~\ref{sec:terminal-comparisons}. Since $\Theta$ is increasing,
	\eqref{eq:region-contradiction} excludes a counterexample in any verified
	region. It remains to ensure that the regions cover the admissible range.
	
	\begin{lem}\label{lem:finite-coverage}
		Let a finite collection of verified regions be given. Partition the
		integers $n\ge9$ into consecutive intervals by the lower endpoints $N$
		and the finite upper endpoints $N_1$ plus one. In each interval,
		including the final unbounded interval, choose the least integer of
		each parity that occurs. Suppose that, at each chosen integer $n_0$,
		the deficit intervals of the regions containing that index cover
		$[0,R]$ for some $R>D_{\max}(n_0)$, with the convention that $D=0$ is
		excluded. Then no $f\in\mathcal S$ and no integer $n\ge9$ with $D>0$
		satisfy $|a_n^2-a_{2n-1}|\ge(n-1)^2$.
	\end{lem}
	
	\begin{proof}
		The index intervals are taken to be half-open on the right, with the
		last interval unbounded. Within each interval, the collection of
		regions containing an index is constant for each fixed parity.
		For real $x\ge9$, the definitions of $D_{\max}$ and $\Theta$ give
		\begin{equation}\label{eq:coverage-monotonicity}
			D_{\max}'(x)=1-\frac{x-2}{\sqrt{(x-2)^2-2}}<0,
			\qquad \Theta'(x)=\frac{4(x-1)}{x^3}>0.
		\end{equation}
		
		Fix $n\ge9$ and let $n_0\le n$ be the chosen integer of the same parity
		in its index interval. By \eqref{eq:coverage-monotonicity},
		$D_{\max}(n)\le D_{\max}(n_0)<R$. 
		
		If $D>0$ and $|a_n^2-a_{2n-1}|\ge(n-1)^2$, then
		\eqref{eq:overview-deficit-range} places $(n,D)$ in one of the regions
		containing $n_0$. Since the region also contains $n$, its lower index
		$N$ satisfies $N\le n$. Consequently, \eqref{eq:region-contradiction}
		and \eqref{eq:coverage-monotonicity} give
		$\Theta(n)\le B\le U<\Theta(N)\le\Theta(n)$, a contradiction.
		The argument does not require the index interval to have a finite
		upper endpoint.
	\end{proof}
	
	\begin{lem}\label{lem:coverage-rational-test}
		Let $n_0\ge9$ be an integer and let $R\ge0$ be rational. If $R<n_0$,
		then $R>D_{\max}(n_0)$ if and only if
		\begin{equation}\label{eq:coverage-rational-test}
			(n_0-R)^2<n_0^2-4n_0+2.
		\end{equation}
		If $R\ge n_0$, the condition $R>D_{\max}(n_0)$ is automatic.
	\end{lem}
	
	\begin{proof}
		For $R<n_0$, the inequality $R>D_{\max}(n_0)$ is equivalent to
		$n_0-R<\sqrt{n_0^2-4n_0+2}$. Both sides are positive, so squaring
		preserves the strict inequality and gives \eqref{eq:coverage-rational-test}.
		For $R\ge n_0$, use $D_{\max}(n_0)<n_0$.
	\end{proof}
	
	By Lemma~\ref{lem:coverage-rational-test}, the endpoint comparisons
	in the finite verification can be performed in rational arithmetic.
	
	\subsection{The initial indices}
	\label{sec:initial-indices}
	
	For $3\le n\le6$, we use the results of Krushkal
	\cite{Kru95,Kru10}, including the correction~\cite{Kru12}.
	
	\begin{lem}[{\cite{Kru95}, \cite[Theorem~1.1]{Kru10}, \cite{Kru12}}]
		\label{lem:published-initial}
		For $f\in\mathcal S$ and $n\in\{3,4,5,6\}$, inequality
		\eqref{eq:zalcman-conjecture} holds, with equality only if $f$ is a
		rotation of the Koebe function.
	\end{lem}
	
	For $n=7,8$, we express the difference between the conjectured bound
	and the real part of the Zalcman functional as a positive linear
	combination of polynomial expressions whose nonnegativity follows
	from Section~\ref{sec:finite-positive}.
	
	\begin{lem}\label{lem:seventh-eighth}
		For $f\in\mathcal S$ and $n\in\{7,8\}$, inequality
		\eqref{eq:zalcman-conjecture} holds, with equality if and only if $f$
		is a rotation of the Koebe function.
	\end{lem}
	
	\begin{proof}
		The files \href{https://github.com/zhangteng2000/zalcman-verification/blob/cd956ec90597b37034a7f7c0fbf17b8cedae2c42/polynomial/diagonal-7-squares.json}{\texttt{diagonal-7-squares.json}} and
		\href{https://github.com/zhangteng2000/zalcman-verification/blob/cd956ec90597b37034a7f7c0fbf17b8cedae2c42/polynomial/diagonal-8-squares.json}{\texttt{diagonal-8-squares.json}} specify
		positive integers $q_{n,0},q_{n,\nu}$ and polynomial expressions
		$P_{n,\nu}$ satisfying
		\begin{equation}\label{eq:finite-certificate-identity}
			q_{n,0}\bigl((n-1)^2-\operatorname{Re}(a_n^2-a_{2n-1})\bigr)
			=\sum_{\nu=1}^{N_n}q_{n,\nu}P_{n,\nu},
			\qquad N_7=195,\quad N_8=374.
		\end{equation}
		The integer identities are verified coefficient by coefficient; the
		polynomial encoding and the arithmetic verification are given in
		Appendix~\ref{sec:polynomial-verification}.
		
		Each $P_{n,\nu}$ is a product of nonnegative scalar factors and one
		of the following expressions: the bilinear expression in
		\eqref{eq:finite-bilinear}, the expression in \eqref{eq:finite-area},
		the expression in \eqref{eq:finite-disk}, or the square of a real
		part, the square of an imaginary part, or an absolute square.
		The kernels in \eqref{eq:finite-bilinear} and \eqref{eq:finite-area}
		are the Grunsky kernel or its exponential for $B_0$ or $B_1$.
		Nonnegativity of the scalar factors follows from
		Lemmas~\ref{lem:finite-classical-coefficients},
		\ref{lem:finite-legendre}, and \ref{lem:finite-exterior-support}, and
		from \eqref{eq:finite-exterior-polynomial}. Thus the right-hand side
		of \eqref{eq:finite-certificate-identity} is nonnegative, giving
		\[
		\operatorname{Re}(a_n^2-a_{2n-1})\le(n-1)^2.
		\]
		Under the input rotation $f(z)\mapsto e^{-it}f(e^{it}z)$, the coefficient
		$a_j$ is multiplied by $e^{i(j-1)t}$, so $a_n^2-a_{2n-1}$ is multiplied
		by $e^{2i(n-1)t}$. Choose $t\in\mathbb R$ so that the rotated functional
		is real and nonnegative. Applying the real-part bound to the rotated
		function proves \eqref{eq:zalcman-conjecture}.
		
		Suppose that equality holds. In the rotated identity
		\eqref{eq:finite-certificate-identity}, every summand must vanish.
		The term with $\nu=66$ for $n=7$ is a positive constant multiple of
		$\mathcal L_6(f)$, and the term with $\nu=54$ for $n=8$ is a positive
		constant multiple of $\mathcal L_7(f)$. After division by $q_{n,0}$,
		the respective coefficients of $\mathcal L_6(f)$ and $\mathcal L_7(f)$
		in the two identities are greater than $19$ and $8$, as verified by
		integer cross-multiplication. Since $\mathcal L_k(f)$ depends only on
		the moduli of the logarithmic coefficients, it is invariant under
		input rotation. Equality therefore implies $\mathcal L_{n-1}(f)=0$.
		Lemma~\ref{lem:finite-legendre} shows that $f$ is a rotation of the
		Koebe function. Conversely, if $f=k_\lambda$ and $|\lambda|=1$, then
		$a_n^2-a_{2n-1}=(n-1)^2\lambda^{2n-2}$, so equality holds.
	\end{proof}
	
	\subsection{Verification of the regional bounds and their coverage}
	\label{sec:region-verification}
	
	The \href{https://github.com/zhangteng2000/zalcman-verification/tree/cd956ec90597b37034a7f7c0fbf17b8cedae2c42}{verification
		code and certificates} include the \href{https://github.com/zhangteng2000/zalcman-verification/blob/cd956ec90597b37034a7f7c0fbf17b8cedae2c42/regions/manifest.json}{manifest} specifying the 442 regions.
	For each region it gives the index endpoints, parity, deficit interval,
	parameters of the analytic inequalities, and a rational ceiling $U$.
	
	\begin{prop}\label{prop:verified-regions}
		The 442 regions specified in the \href{https://github.com/zhangteng2000/zalcman-verification/blob/cd956ec90597b37034a7f7c0fbf17b8cedae2c42/regions/manifest.json}{manifest} are verified regions in the
		sense of \eqref{eq:region-contradiction}, and their union contains every
		pair $(n,D)$ with $n\ge9$ and $0<D\le D_{\max}(n)$.
	\end{prop}
	
	\begin{proof}
		\emph{Analytic inequalities on each region.}
		The four comparisons of Section~\ref{sec:terminal-comparisons} specify
		which quantity $B$ occurs in \eqref{eq:region-contradiction}. Its lower
		bound follows from \eqref{eq:overview-necessary},
		\eqref{eq:corrected-target-threshold}, or
		Lemma~\ref{lem:general-radial-threshold}, according to the comparison.
		For the fixed-index logarithmic comparison, the nonnegativity of the
		residual is a necessary condition for a counterexample. Adding
		$\Theta(n)$ to the residual gives the lower bound in
		\eqref{eq:region-contradiction}; the upper bound includes the
		additional positive allowance $10^{-6}$ specified in
		Section~\ref{sec:terminal-comparisons}.
		
		The Weinstein representation \eqref{eq:overview-positive-representation}
		and the Legendre representation in Lemma~\ref{lem:fnd-legendre} are
		obtained from the same functions $b_k$. Positivity of the Weinstein
		kernels follows from Lemma~\ref{lem:fnd-jacobi-probability}. Applying
		Lemma~\ref{lem:fnd-positive-discretization} to the kernel enclosures
		in Appendix~\ref{sec:finite-phase-windows} gives simultaneous linear
		inequalities on a common vector of nonnegative masses. The radial
		constraints follow from Lemmas~\ref{lem:fnd-grunsky-radial},
		\ref{lem:fnd-cone}, \ref{lem:fnd-odd-grunsky},
		\ref{lem:fnd-derivative-remainders}, and \ref{lem:fnd-angular-energy}.
		The source bounds of Section~\ref{sec:fnd-sources} are transferred
		between radii by the inequalities in Section~\ref{sec:fnd-propagation}.
		The additional constraints at conjugate points follow from
		Lemmas~\ref{lem:half-plane-logarithm} and \ref{lem:conjugate-energy}.
		For the arc constraints, apply \eqref{eq:arc-moment-core} to the
		nonnegative trigonometric polynomials furnished by
		Lemma~\ref{lem:finite-trigonometric-certificate}. The secant constraints
		follow by applying Lemma~\ref{lem:secant-green} to the differential
		inequalities of Lemma~\ref{lem:phase-secant}.
		
		The finite coefficient estimates used in the four comparisons are
		proved in Lemmas~\ref{lem:fnd-prefix-basic}, \ref{lem:fnd-fitting-spectrum},
		\ref{lem:noncyclic-fit}, \ref{lem:fnd-correlation},
		\ref{lem:fnd-finite-exponential}, \ref{lem:fnd-finite-spectrum}, and
		\ref{lem:fnd-poisson}. In the reflected Grunsky comparison, we use the
		reciprocal identities of Lemmas~\ref{lem:reciprocal-exact} and
		\ref{lem:reciprocal-midpoint}, the mixed-block estimate of
		Lemma~\ref{lem:terminal-mixed-block}, and the rank-two test of
		Lemma~\ref{lem:rank-two-test}. In the logarithmic comparison, we eliminate
		the higher coefficients by Lemma~\ref{lem:high-coefficient-elimination},
		apply the disc bound of Lemma~\ref{lem:translated-disc}, and control the
		exponential remainder by Lemma~\ref{lem:one-high-index}. Both arguments
		retain the complex phase of the coefficients.
		
		For the small indices, the initial minimizing energies are bounded by
		the fractional continuation of Section~\ref{sec:general-fractional}.
		The numerical bounds at $9\le n\le14$, including the verification of
		the initial energies and the fractional nodes, are given in
		Appendix~\ref{sec:scalar-arithmetic}. Each subsequent curvature or phase
		bound is obtained from an established bound by applying one of
		Lemmas~\ref{lem:curvature-cell-update},
		\ref{lem:curvature-modulus-update}, and \ref{lem:phase-support-exclusion}.
		In particular, none of the refinements assumes the improved bound
		that it is intended to establish.
		
		\emph{Arithmetic verification.}
		The \href{https://github.com/zhangteng2000/zalcman-verification/tree/cd956ec90597b37034a7f7c0fbf17b8cedae2c42/integer}{197 integer certificate files} contain 4,238 retained lists
		of nonnegative multipliers. For every retained list the \href{https://github.com/zhangteng2000/zalcman-verification/blob/cd956ec90597b37034a7f7c0fbf17b8cedae2c42/verify.py#L191}{verifier}
		reconstructs the integer rows, checks the signs of the multipliers,
		computes the residual exactly, and applies Lemma~\ref{lem:integer-dual}.
		A stored cost is used only after its residual bound has been checked.
		At a fixed support parameter, a cost vector can be discarded if another
		valid cost vector is no larger in any coordinate, since the quantities
		multiplying the costs are nonnegative. The \href{https://github.com/zhangteng2000/zalcman-verification/blob/cd956ec90597b37034a7f7c0fbf17b8cedae2c42/integer/supports.json}{catalogue of support parameters} contains 223 such
		componentwise comparisons, performed with exact decimal arithmetic.
		A further 1,536 lists correspond to support parameters not used by the
		relevant source comparison. The \href{https://github.com/zhangteng2000/zalcman-verification/blob/cd956ec90597b37034a7f7c0fbf17b8cedae2c42/integer/supports.json}{catalogue} specifies the omitted lists.
		The angular forcing inequalities used in the certificates have parameter
		pairs $(214/25,6)$ and $(889/100,4)$; their admissibility is established
		in Section~\ref{sec:fnd-angular-forcing}.
		
		For the matrix inequalities, Lemma~\ref{lem:residual-matrix-test} is
		applied with the entrywise arithmetic error bounds of
		Appendix~\ref{sec:matrix-input-arithmetic}. The enclosures of elementary
		functions and scalar expressions are described in
		Appendix~\ref{sec:scalar-arithmetic}. In a curvature refinement, the
		proposed bound must satisfy the full inequality in
		Lemma~\ref{lem:curvature-cell-update} or
		Lemma~\ref{lem:curvature-modulus-update}. The phase exclusion is
		verified using a direct cosine inequality, as described in
		Appendix~\ref{sec:scalar-arithmetic}, rather than relying on a floating
		point approximation to the inverse cosine near its endpoints.
		
		At $9\le n\le14$, the 49 terminal comparisons use \href{https://github.com/zhangteng2000/zalcman-verification/blob/cd956ec90597b37034a7f7c0fbf17b8cedae2c42/small_indices/interval_certificates.json}{exact binary rational
			witnesses}, with each required inequality checked independently of the
		numerical search used to find the witness. The \href{https://github.com/zhangteng2000/zalcman-verification/blob/cd956ec90597b37034a7f7c0fbf17b8cedae2c42/regions/terminal_bounds.json}{other 393 comparisons}
		use the analytic bounds of Sections~\ref{sec:terminal-details} and
		\ref{sec:terminal-comparisons}, together with the verified integer
		source certificates. Table~\ref{tab:verified-region-counts} gives the number of regions
		for each comparison.
		\begin{table}[htbp]
			\centering
			\caption{Number of verified regions by type of comparison.}
			\label{tab:verified-region-counts}
			\begin{tabular}{@{}lr@{}}
				\toprule
				Comparison & Number of regions\\
				\midrule
				Fitted coefficient comparison & 214\\
				Reflected Grunsky comparison & 50\\
				Positive-deficit logarithmic comparison & 153\\
				Small-deficit comparison & 25\\
				\midrule
				Total & 442\\
				\bottomrule
			\end{tabular}
		\end{table}
		For each region the verified upper endpoint is at most its rational
		ceiling $U$, and $U<\Theta(N)$. The minimum of the rational differences
		$\Theta(N)-U$ over all 442 regions is
		\begin{equation}\label{eq:minimum-ceiling-margin}
			\frac{54007}{19530062500}>0,
		\end{equation}
		attained on the odd-index range $559\le n\le579$.
		Figure~\ref{fig:verification-regions}(b) shows the minimum ceiling margin
		for each index group.
		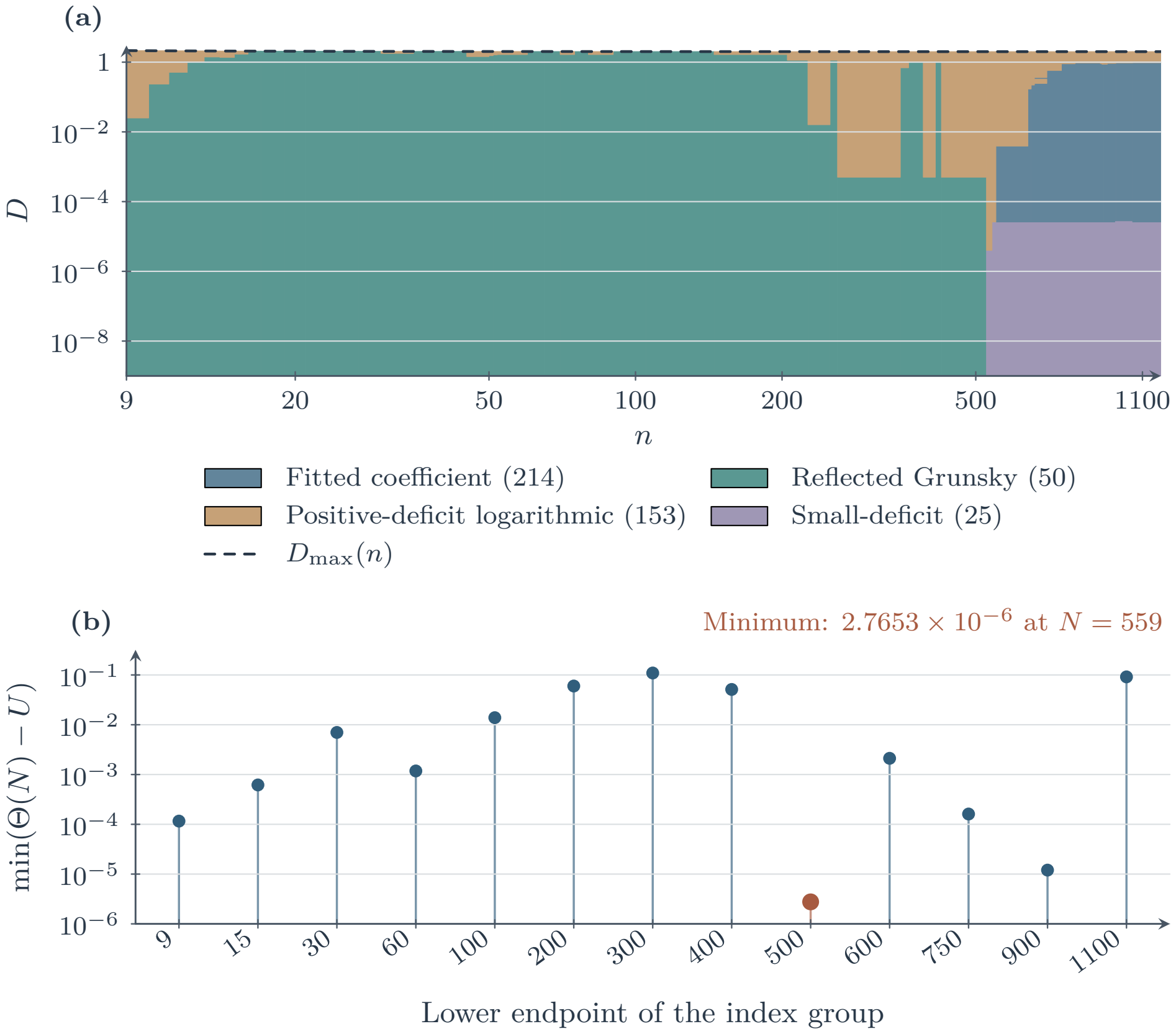
\begin{figure}[htbp]
			\centering
			\begin{tikzpicture}[zfig]
				\begin{axis}[zfigplot,name=regions,width=12.6cm,height=5.1cm,
					xmode=log,ymode=log,xmin=9,xmax=1200,ymin=1e-9,ymax=3,
					xtick={9,20,50,100,200,500,1100},
					xticklabels={$9$,$20$,$50$,$100$,$200$,$500$,$1100$},
					ytick={1,1e-2,1e-4,1e-6,1e-8},
					yticklabels={$1$,$10^{-2}$,$10^{-4}$,$10^{-6}$,$10^{-8}$},
					xlabel={$n$},ylabel={$D$},ymajorgrids=true,xmajorgrids=false,
					legend style={at={(.5,-.23)},anchor=north,legend columns=2},
					axis on top,clip=true]
					\path[fill=zfigteal!76,draw=zfigteal!76,line width=.13pt] (axis cs:9,1e-9) rectangle (axis cs:10,0.025);
					\path[fill=zfigteal!76,draw=zfigteal!76,line width=.13pt] (axis cs:10,1e-9) rectangle (axis cs:11,0.235);
					\path[fill=zfigteal!76,draw=zfigteal!76,line width=.13pt] (axis cs:11,1e-9) rectangle (axis cs:12,0.51);
					\path[fill=zfigteal!76,draw=zfigteal!76,line width=.13pt] (axis cs:12,1e-9) rectangle (axis cs:13,1);
					\path[fill=zfigteal!76,draw=zfigteal!76,line width=.13pt] (axis cs:13,1e-9) rectangle (axis cs:14,1.405);
					\path[fill=zfigteal!76,draw=zfigteal!76,line width=.13pt] (axis cs:14,1e-9) rectangle (axis cs:15,1.37);
					\path[fill=zfigteal!76,draw=zfigteal!76,line width=.13pt] (axis cs:15,1e-9) rectangle (axis cs:16,1.7);
					\path[fill=zfigteal!76,draw=zfigteal!76,line width=.13pt] (axis cs:16,1e-9) rectangle (axis cs:17,2.072);
					\path[fill=zfigteal!76,draw=zfigteal!76,line width=.13pt] (axis cs:17,1e-9) rectangle (axis cs:18,2.067);
					\path[fill=zfigteal!76,draw=zfigteal!76,line width=.13pt] (axis cs:18,1e-9) rectangle (axis cs:19,2.063);
					\path[fill=zfigteal!76,draw=zfigteal!76,line width=.13pt] (axis cs:19,1e-9) rectangle (axis cs:20,2.059);
					\path[fill=zfigteal!76,draw=zfigteal!76,line width=.13pt] (axis cs:20,1e-9) rectangle (axis cs:21,2.056);
					\path[fill=zfigteal!76,draw=zfigteal!76,line width=.13pt] (axis cs:21,1e-9) rectangle (axis cs:22,2.054);
					\path[fill=zfigteal!76,draw=zfigteal!76,line width=.13pt] (axis cs:22,1e-9) rectangle (axis cs:24,2.051);
					\path[fill=zfigteal!76,draw=zfigteal!76,line width=.13pt] (axis cs:24,1e-9) rectangle (axis cs:27,2.046);
					\path[fill=zfigteal!76,draw=zfigteal!76,line width=.13pt] (axis cs:27,1e-9) rectangle (axis cs:30,2.041);
					\path[fill=zfigteal!76,draw=zfigteal!76,line width=.13pt] (axis cs:30,1e-9) rectangle (axis cs:35,1.78);
					\path[fill=zfigteal!76,draw=zfigteal!76,line width=.13pt] (axis cs:35,1e-9) rectangle (axis cs:45,2.031);
					\path[fill=zfigteal!76,draw=zfigteal!76,line width=.13pt] (axis cs:45,1e-9) rectangle (axis cs:50,1.445);
					\path[fill=zfigteal!76,draw=zfigteal!76,line width=.13pt] (axis cs:50,1e-9) rectangle (axis cs:51,1.53);
					\path[fill=zfigteal!76,draw=zfigteal!76,line width=.13pt] (axis cs:51,1e-9) rectangle (axis cs:52,1.62);
					\path[fill=zfigteal!76,draw=zfigteal!76,line width=.13pt] (axis cs:52,1e-9) rectangle (axis cs:60,1.65);
					\path[fill=zfigteal!76,draw=zfigteal!76,line width=.13pt] (axis cs:60,1e-9) rectangle (axis cs:65,2.019);
					\path[fill=zfigteal!76,draw=zfigteal!76,line width=.13pt] (axis cs:65,1e-9) rectangle (axis cs:70,2.017);
					\path[fill=zfigteal!76,draw=zfigteal!76,line width=.13pt] (axis cs:70,1e-9) rectangle (axis cs:75,1.65);
					\path[fill=zfigteal!76,draw=zfigteal!76,line width=.13pt] (axis cs:75,1e-9) rectangle (axis cs:80,2.015);
					\path[fill=zfigteal!76,draw=zfigteal!76,line width=.13pt] (axis cs:80,1e-9) rectangle (axis cs:90,1.65);
					\path[fill=zfigteal!76,draw=zfigteal!76,line width=.13pt] (axis cs:90,1e-9) rectangle (axis cs:95,2.012);
					\path[fill=zfigteal!76,draw=zfigteal!76,line width=.13pt] (axis cs:95,1e-9) rectangle (axis cs:105,2.013);
					\path[fill=zfigteal!76,draw=zfigteal!76,line width=.13pt] (axis cs:105,1e-9) rectangle (axis cs:135,2.012);
					\path[fill=zfigteal!76,draw=zfigteal!76,line width=.13pt] (axis cs:135,1e-9) rectangle (axis cs:145,2.01);
					\path[fill=zfigteal!76,draw=zfigteal!76,line width=.13pt] (axis cs:145,1e-9) rectangle (axis cs:205,1.65);
					\path[fill=zfigteal!76,draw=zfigteal!76,line width=.13pt] (axis cs:205,1e-9) rectangle (axis cs:226,1.13);
					\path[fill=zfigteal!76,draw=zfigteal!76,line width=.13pt] (axis cs:226,1e-9) rectangle (axis cs:251,0.016);
					\path[fill=zfigteal!76,draw=zfigteal!76,line width=.13pt] (axis cs:251,1e-9) rectangle (axis cs:260,1.13);
					\path[fill=zfigteal!76,draw=zfigteal!76,line width=.13pt] (axis cs:260,1e-9) rectangle (axis cs:350,0.0005);
					\path[fill=zfigteal!76,draw=zfigteal!76,line width=.13pt] (axis cs:350,1e-9) rectangle (axis cs:364,0.69);
					\path[fill=zfigteal!76,draw=zfigteal!76,line width=.13pt] (axis cs:364,1e-9) rectangle (axis cs:390,1.05);
					\path[fill=zfigteal!76,draw=zfigteal!76,line width=.13pt] (axis cs:390,1e-9) rectangle (axis cs:413,0.0005);
					\path[fill=zfigteal!76,draw=zfigteal!76,line width=.13pt] (axis cs:413,1e-9) rectangle (axis cs:425,1);
					\path[fill=zfigteal!76,draw=zfigteal!76,line width=.13pt] (axis cs:425,1e-9) rectangle (axis cs:526,0.0005);
					\path[fill=zfigviolet!76,draw=zfigviolet!76,line width=.13pt] (axis cs:526,1e-9) rectangle (axis cs:540,0.000004);
					\path[fill=zfigviolet!76,draw=zfigviolet!76,line width=.13pt] (axis cs:540,1e-9) rectangle (axis cs:965,0.000026);
					\path[fill=zfigviolet!76,draw=zfigviolet!76,line width=.13pt] (axis cs:965,1e-9) rectangle (axis cs:1050,0.000028);
					\path[fill=zfigviolet!76,draw=zfigviolet!76,line width=.13pt] (axis cs:1050,1e-9) rectangle (axis cs:1200,0.000026);
					\path[fill=zfigblue!76,draw=zfigblue!76,line width=.13pt] (axis cs:550,0.000026) rectangle (axis cs:640,0.00391);
					\path[fill=zfigblue!76,draw=zfigblue!76,line width=.13pt] (axis cs:640,0.000026) rectangle (axis cs:650,0.17);
					\path[fill=zfigblue!76,draw=zfigblue!76,line width=.13pt] (axis cs:650,0.000026) rectangle (axis cs:660,0.22);
					\path[fill=zfigblue!76,draw=zfigblue!76,line width=.13pt] (axis cs:660,0.000026) rectangle (axis cs:700,0.245);
					\path[fill=zfigblue!76,draw=zfigblue!76,line width=.13pt] (axis cs:660,0.323) rectangle (axis cs:700,0.36);
					\path[fill=zfigblue!76,draw=zfigblue!76,line width=.13pt] (axis cs:700,0.000026) rectangle (axis cs:750,0.575);
					\path[fill=zfigblue!76,draw=zfigblue!76,line width=.13pt] (axis cs:750,0.000026) rectangle (axis cs:800,0.896);
					\path[fill=zfigblue!76,draw=zfigblue!76,line width=.13pt] (axis cs:800,0.000026) rectangle (axis cs:901,0.95);
					\path[fill=zfigblue!76,draw=zfigblue!76,line width=.13pt] (axis cs:901,0.000026) rectangle (axis cs:908,0.905);
					\path[fill=zfigblue!76,draw=zfigblue!76,line width=.13pt] (axis cs:901,0.929) rectangle (axis cs:910,0.95);
					\path[fill=zfigblue!76,draw=zfigblue!76,line width=.13pt] (axis cs:908,0.000026) rectangle (axis cs:909,0.865);
					\path[fill=zfigblue!76,draw=zfigblue!76,line width=.13pt] (axis cs:908,0.873) rectangle (axis cs:909,0.902);
					\path[fill=zfigblue!76,draw=zfigblue!76,line width=.13pt] (axis cs:909,0.000026) rectangle (axis cs:910,0.902);
					\path[fill=zfigblue!76,draw=zfigblue!76,line width=.13pt] (axis cs:910,0.000026) rectangle (axis cs:915,0.875);
					\path[fill=zfigblue!76,draw=zfigblue!76,line width=.13pt] (axis cs:910,0.885) rectangle (axis cs:915,0.907);
					\path[fill=zfigblue!76,draw=zfigblue!76,line width=.13pt] (axis cs:915,0.000026) rectangle (axis cs:932,0.878);
					\path[fill=zfigblue!76,draw=zfigblue!76,line width=.13pt] (axis cs:915,0.885) rectangle (axis cs:925,0.922);
					\path[fill=zfigblue!76,draw=zfigblue!76,line width=.13pt] (axis cs:925,0.887) rectangle (axis cs:932,0.922);
					\path[fill=zfigblue!76,draw=zfigblue!76,line width=.13pt] (axis cs:932,0.000026) rectangle (axis cs:965,0.922);
					\path[fill=zfigblue!76,draw=zfigblue!76,line width=.13pt] (axis cs:965,0.000028) rectangle (axis cs:970,0.922);
					\path[fill=zfigblue!76,draw=zfigblue!76,line width=.13pt] (axis cs:970,0.000028) rectangle (axis cs:1050,0.953);
					\path[fill=zfigblue!76,draw=zfigblue!76,line width=.13pt] (axis cs:1050,0.000026) rectangle (axis cs:1200,0.962);
					\path[fill=zfigochre!76,draw=zfigochre!76,line width=.13pt] (axis cs:9,0.025) rectangle (axis cs:10,2.15);
					\path[fill=zfigochre!76,draw=zfigochre!76,line width=.13pt] (axis cs:10,0.235) rectangle (axis cs:11,2.127);
					\path[fill=zfigochre!76,draw=zfigochre!76,line width=.13pt] (axis cs:11,0.51) rectangle (axis cs:12,2.115);
					\path[fill=zfigochre!76,draw=zfigochre!76,line width=.13pt] (axis cs:12,1) rectangle (axis cs:13,2.105);
					\path[fill=zfigochre!76,draw=zfigochre!76,line width=.13pt] (axis cs:13,1.405) rectangle (axis cs:14,2.093);
					\path[fill=zfigochre!76,draw=zfigochre!76,line width=.13pt] (axis cs:14,1.37) rectangle (axis cs:15,2.085);
					\path[fill=zfigochre!76,draw=zfigochre!76,line width=.13pt] (axis cs:15,1.7) rectangle (axis cs:16,2.079);
					\path[fill=zfigochre!76,draw=zfigochre!76,line width=.13pt] (axis cs:30,1.78) rectangle (axis cs:35,2.036);
					\path[fill=zfigochre!76,draw=zfigochre!76,line width=.13pt] (axis cs:45,1.445) rectangle (axis cs:50,2.024);
					\path[fill=zfigochre!76,draw=zfigochre!76,line width=.13pt] (axis cs:50,1.53) rectangle (axis cs:51,2.022);
					\path[fill=zfigochre!76,draw=zfigochre!76,line width=.13pt] (axis cs:51,1.62) rectangle (axis cs:52,2.022);
					\path[fill=zfigochre!76,draw=zfigochre!76,line width=.13pt] (axis cs:52,1.65) rectangle (axis cs:55,2.022);
					\path[fill=zfigochre!76,draw=zfigochre!76,line width=.13pt] (axis cs:55,1.65) rectangle (axis cs:60,2.021);
					\path[fill=zfigochre!76,draw=zfigochre!76,line width=.13pt] (axis cs:70,1.65) rectangle (axis cs:75,2.016);
					\path[fill=zfigochre!76,draw=zfigochre!76,line width=.13pt] (axis cs:80,1.65) rectangle (axis cs:90,2.014);
					\path[fill=zfigochre!76,draw=zfigochre!76,line width=.13pt] (axis cs:145,1.65) rectangle (axis cs:185,2.008);
					\path[fill=zfigochre!76,draw=zfigochre!76,line width=.13pt] (axis cs:185,1.65) rectangle (axis cs:205,2.006);
					\path[fill=zfigochre!76,draw=zfigochre!76,line width=.13pt] (axis cs:205,1.13) rectangle (axis cs:226,2.006);
					\path[fill=zfigochre!76,draw=zfigochre!76,line width=.13pt] (axis cs:226,0.016) rectangle (axis cs:251,2.006);
					\path[fill=zfigochre!76,draw=zfigochre!76,line width=.13pt] (axis cs:251,1.13) rectangle (axis cs:260,2.006);
					\path[fill=zfigochre!76,draw=zfigochre!76,line width=.13pt] (axis cs:260,0.0005) rectangle (axis cs:350,2.006);
					\path[fill=zfigochre!76,draw=zfigochre!76,line width=.13pt] (axis cs:350,0.69) rectangle (axis cs:364,2.006);
					\path[fill=zfigochre!76,draw=zfigochre!76,line width=.13pt] (axis cs:364,1.05) rectangle (axis cs:390,2.006);
					\path[fill=zfigochre!76,draw=zfigochre!76,line width=.13pt] (axis cs:390,0.0005) rectangle (axis cs:413,2.006);
					\path[fill=zfigochre!76,draw=zfigochre!76,line width=.13pt] (axis cs:413,1) rectangle (axis cs:425,2.006);
					\path[fill=zfigochre!76,draw=zfigochre!76,line width=.13pt] (axis cs:425,0.0005) rectangle (axis cs:526,2.006);
					\path[fill=zfigochre!76,draw=zfigochre!76,line width=.13pt] (axis cs:526,0.000004) rectangle (axis cs:540,2.006);
					\path[fill=zfigochre!76,draw=zfigochre!76,line width=.13pt] (axis cs:540,0.000026) rectangle (axis cs:550,2.006);
					\path[fill=zfigochre!76,draw=zfigochre!76,line width=.13pt] (axis cs:550,0.00391) rectangle (axis cs:640,2.006);
					\path[fill=zfigochre!76,draw=zfigochre!76,line width=.13pt] (axis cs:640,0.17) rectangle (axis cs:650,2.006);
					\path[fill=zfigochre!76,draw=zfigochre!76,line width=.13pt] (axis cs:650,0.22) rectangle (axis cs:660,2.006);
					\path[fill=zfigochre!76,draw=zfigochre!76,line width=.13pt] (axis cs:660,0.245) rectangle (axis cs:700,0.323);
					\path[fill=zfigochre!76,draw=zfigochre!76,line width=.13pt] (axis cs:660,0.36) rectangle (axis cs:700,2.006);
					\path[fill=zfigochre!76,draw=zfigochre!76,line width=.13pt] (axis cs:700,0.575) rectangle (axis cs:750,2.006);
					\path[fill=zfigochre!76,draw=zfigochre!76,line width=.13pt] (axis cs:750,0.896) rectangle (axis cs:800,2.003);
					\path[fill=zfigochre!76,draw=zfigochre!76,line width=.13pt] (axis cs:800,0.95) rectangle (axis cs:910,2.01);
					\path[fill=zfigochre!76,draw=zfigochre!76,line width=.13pt] (axis cs:901,0.905) rectangle (axis cs:908,0.929);
					\path[fill=zfigochre!76,draw=zfigochre!76,line width=.13pt] (axis cs:908,0.865) rectangle (axis cs:909,0.873);
					\path[fill=zfigochre!76,draw=zfigochre!76,line width=.13pt] (axis cs:908,0.902) rectangle (axis cs:910,0.929);
					\path[fill=zfigochre!76,draw=zfigochre!76,line width=.13pt] (axis cs:910,0.875) rectangle (axis cs:915,0.885);
					\path[fill=zfigochre!76,draw=zfigochre!76,line width=.13pt] (axis cs:910,0.907) rectangle (axis cs:915,2.01);
					\path[fill=zfigochre!76,draw=zfigochre!76,line width=.13pt] (axis cs:915,0.878) rectangle (axis cs:925,0.885);
					\path[fill=zfigochre!76,draw=zfigochre!76,line width=.13pt] (axis cs:915,0.922) rectangle (axis cs:970,2.01);
					\path[fill=zfigochre!76,draw=zfigochre!76,line width=.13pt] (axis cs:925,0.878) rectangle (axis cs:932,0.887);
					\path[fill=zfigochre!76,draw=zfigochre!76,line width=.13pt] (axis cs:970,0.953) rectangle (axis cs:1050,2.01);
					\path[fill=zfigochre!76,draw=zfigochre!76,line width=.13pt] (axis cs:1050,0.962) rectangle (axis cs:1200,2.01);
					\addplot[forget plot,draw=zfigink,dashed,line width=.85pt,mark=none] coordinates {(9,2.1443454) (9.451308,2.135435475) (9.925246,2.127199822) (10.42295,2.119571964) (10.94561,2.112493971) (11.49448,2.105915087) (12.07088,2.09979062) (12.67617,2.094081039) (13.31183,2.088751229) (13.97935,2.083769875) (14.68035,2.079108951) (15.4165,2.074743288) (16.18956,2.070650213) (17.00139,2.066809238) (17.85393,2.063201803) (18.74922,2.059811047) (19.68941,2.056621617) (20.67674,2.0536195) (21.71358,2.05079188) (22.80242,2.04812701) (23.94585,2.045614106) (25.14662,2.043243244) (26.40761,2.04100528) (27.73182,2.038891776) (29.12244,2.036894929) (30.5828,2.035007518) (32.11638,2.033222847) (33.72686,2.031534702) (35.41811,2.029937306) (37.19416,2.028425285) (39.05927,2.026993632) (41.01791,2.025637679) (43.07476,2.024353068) (45.23476,2.023135728) (47.50307,2.021981849) (49.88513,2.020887867) (52.38663,2.019850445) (55.01357,2.018866451) (57.77224,2.017932949) (60.66925,2.017047181) (63.71153,2.016206557) (66.90636,2.01540864) (70.2614,2.014651141) (73.78467,2.013931902) (77.48463,2.013248893) (81.37012,2.0126002) (85.45044,2.01198402) (89.73538,2.011398651) (94.23519,2.010842486) (98.96064,2.010314012) (103.923,2.009811796) (109.1343,2.009334486) (114.6069,2.008880803) (120.3539,2.00844954) (126.389,2.008039553) (132.7269,2.007649761) (139.3825,2.007279141) (146.3719,2.006926724) (153.7117,2.006591592) (161.4196,2.006272876) (169.5141,2.005969754) (178.0144,2.005681445) (186.941,2.005407209) (196.3152,2.005146346) (206.1595,2.00489819) (216.4974,2.004662112) (227.3537,2.004437512) (238.7544,2.004223823) (250.7269,2.004020507) (263.2996,2.003827052) (276.5029,2.003642973) (290.3682,2.00346781) (304.9288,2.003301124) (320.2195,2.0031425) (336.277,2.002991544) (353.1397,2.002847881) (370.848,2.002711154) (389.4443,2.002581025) (408.9731,2.002457172) (429.4812,2.002339291) (451.0176,2.00222709) (473.634,2.002120293) (497.3845,2.002018638) (522.326,2.001921876) (548.5182,2.001829768) (576.0238,2.001742091) (604.9087,2.001658628) (635.242,2.001579177) (667.0964,2.001503543) (700.5481,2.001431542) (735.6773,2.001362998) (772.5681,2.001297745) (811.3087,2.001235623) (851.992,2.001176482) (894.7154,2.001120179) (939.5812,2.001066575) (986.6967,2.001015542) (1036.175,2.000966955) (1088.134,2.000920697) (1142.699,2.000876656) (1200,2.000834725)};
					\addlegendimage{area legend,draw=none,fill=zfigblue!76}
					\addlegendentry{Fitted coefficient (214)}
					\addlegendimage{area legend,draw=none,fill=zfigteal!76}
					\addlegendentry{Reflected Grunsky (50)}
					\addlegendimage{area legend,draw=none,fill=zfigochre!76}
					\addlegendentry{Positive-deficit logarithmic (153)}
					\addlegendimage{area legend,draw=none,fill=zfigviolet!76}
					\addlegendentry{Small-deficit (25)}
					\addlegendimage{zfigink,dashed,line width=.85pt}
					\addlegendentry{$D_{\max}(n)$}
				\end{axis}
				\node[zfigpanel,anchor=south east] at ([xshift=-2mm,yshift=1mm]regions.north west) {(a)};
			\end{tikzpicture}\par\vspace{2mm}
			\begin{tikzpicture}[zfig]
				\begin{axis}[zfigplot,name=margins,width=12.6cm,height=4.5cm,
					ymode=log,xmin=-.55,xmax=12.55,ymin=1e-6,ymax=.32,
					xtick={0,...,12},
					xticklabels={$9$,$15$,$30$,$60$,$100$,$200$,$300$,$400$,$500$,$600$,$750$,$900$,$1100$},
					xticklabel style={rotate=36,anchor=east},
					ytick={1e-1,1e-2,1e-3,1e-4,1e-5,1e-6},
					yticklabels={$10^{-1}$,$10^{-2}$,$10^{-3}$,$10^{-4}$,$10^{-5}$,$10^{-6}$},
					xlabel={Lower endpoint of the index group},
					ylabel={$\min(\Theta(N)-U)$},ymajorgrids=true,xmajorgrids=false,
					axis on top,clip=true]
					\draw[zfigblue!65,line width=.65pt] (axis cs:0,1e-6)--(axis cs:0,0.000115913580247);
					\draw[zfigblue!65,line width=.65pt] (axis cs:1,1e-6)--(axis cs:1,0.000617222222222);
					\draw[zfigblue!65,line width=.65pt] (axis cs:2,1e-6)--(axis cs:2,0.006998);
					\draw[zfigblue!65,line width=.65pt] (axis cs:3,1e-6)--(axis cs:3,0.00117899307958);
					\draw[zfigblue!65,line width=.65pt] (axis cs:4,1e-6)--(axis cs:4,0.0138647764629);
					\draw[zfigblue!65,line width=.65pt] (axis cs:5,1e-6)--(axis cs:5,0.0599133955979);
					\draw[zfigblue!65,line width=.65pt] (axis cs:6,1e-6)--(axis cs:6,0.109406153352);
					\draw[zfigblue!65,line width=.65pt] (axis cs:7,1e-6)--(axis cs:7,0.0511215);
					\draw[zfigrust!65,line width=.65pt] (axis cs:8,1e-6)--(axis cs:8,2.76532653185e-06);
					\draw[zfigblue!65,line width=.65pt] (axis cs:9,1e-6)--(axis cs:9,0.00211498530762);
					\draw[zfigblue!65,line width=.65pt] (axis cs:10,1e-6)--(axis cs:10,0.000160885813149);
					\draw[zfigblue!65,line width=.65pt] (axis cs:11,1e-6)--(axis cs:11,1.20131482834e-05);
					\draw[zfigblue!65,line width=.65pt] (axis cs:12,1e-6)--(axis cs:12,0.0914502892562);
					\addplot[only marks,mark=*,mark size=1.75pt,draw=zfigblue,fill=zfigblue] coordinates {(0,0.000115913580247) (1,0.000617222222222) (2,0.006998) (3,0.00117899307958) (4,0.0138647764629) (5,0.0599133955979) (6,0.109406153352) (7,0.0511215) (9,0.00211498530762) (10,0.000160885813149) (11,1.20131482834e-05) (12,0.0914502892562)};
					\addplot[only marks,mark=*,mark size=2.35pt,draw=zfigrust,fill=zfigrust] coordinates {(8,2.76532653185e-06)};
				\end{axis}
				\node[zfigpanel,anchor=south east] at ([xshift=-2mm,yshift=1mm]margins.north west) {(b)};
				\node[zfiglabel,anchor=south east,text=zfigrust] at ([yshift=1mm]margins.north east)
				{Minimum: $2.7653\times10^{-6}$ at $N=559$};
			\end{tikzpicture}
			\caption{Coverage and ceiling margins for the $442$ regions of Proposition~\ref{prop:verified-regions}. (a) The $(n,D)$-projection, with parity suppressed, on $9\le n\le1200$ and $D\ge10^{-9}$. Overlaps are coloured in the order reflected Grunsky, small-deficit, fitted coefficient, and positive-deficit logarithmic. A finite index interval $[N,N_1]$ is drawn up to $N_1+1$; the dashed curve is $D_{\max}(n)$. (b) Minimum of $\Theta(N)-U$ in each index group; the last group is unbounded. The exact minimum is given in \eqref{eq:minimum-ceiling-margin}.}
			\label{fig:verification-regions}
		\end{figure}
		The strict positivity in \eqref{eq:minimum-ceiling-margin} is checked
		by exact rational comparison. For example, the region with $N=660$
		and $0.0039\le D\le0.013$ has comparison bound less than
		$1.643920703$. Its ceiling $1.643921$ is strictly less than
		$2(659/660)^2=\Theta(660)$. The argument below extends this
		comparison to every $n\ge660$.
		
		\emph{Uniformity of the bounds on unbounded index ranges.}
		Six ordinary positive-deficit regions, with lower index $N=660$ or
		$750$, use fitting and terminal estimates initially calibrated at $N$
		and extended to every $n\ge N$. Fix the deficit interval
		$[d_0,d_1]$ of such a region. The source bounds in
		Sections~\ref{sec:coefficient-details} and \ref{sec:terminal-details}
		are uniform under $\varepsilon_n\le d_1/N$ and $n^2D\ge N^2d_0$.
		In replacing $2/3-2/n$ by $2/3-2/N$ in
		Lemma~\ref{lem:fnd-fitting-spectrum}, the factor multiplied by the
		spectral gap is nonnegative: at the minimizing input rotation,
		\[
		E_f-\frac{(d_n+E_f)^2}{4n}
		=A_n-\frac1n\left|\sum_{j=0}^{n-1}c_j\right|^2\ge0.
		\]
		The last inequality is Cauchy--Schwarz. Thus the replacement weakens
		the spectral estimate before it is solved for $E_f$.
		
		Let $\phi_n\sqrt{\varepsilon_n}$ denote the prefix phase bound,
		$P_n(\lambda)$ the upper bound for $Q+\lambda S$, and $\widehat S_n$
		the separate upper bound for $S=\sigma_{2n-1}/\varepsilon_n$ in
		Section~\ref{sec:terminal-comparisons}. The phase estimate yields
		$\phi_n/\sqrt n\le\phi_N/\sqrt N$, using the decrease of
		$(\log n-0.42+1/n)/n$ for $n\ge N$. The ordinary support constraints
		are uniform in $n$, whereas the averaged support bounds scale by $n/N$.
		Consequently,
		\begin{equation}\label{eq:uniform-terminal-supports}
			\frac{P_n(\lambda)}n\le\frac{P_N(\lambda)}N,
			\qquad \frac{\widehat S_n}n\le\frac{\widehat S_N}N.
		\end{equation}
		For a fixed $D\in[d_0,d_1]$, it follows that
		$\phi_n^2/n$, $\phi_n\sqrt{\varepsilon_n}$, $P_n(\lambda)/n$,
		$\widehat S_n\varepsilon_n$, and $\phi_n\sqrt{\widehat S_n}/n$
		are bounded above by the corresponding bounds at $N$.
		The target-energy intervals at $N$ are multiplied by $n/N$ before
		applying the terminal support inequality. This common scaling of
		both $S$ and $P_N(\lambda)$ preserves the affine expression
		$P_N(\lambda)+(1-\lambda)S$ up to the factor $n/N$, even when
		$1-\lambda<0$.
		
		The exponential, coefficient-mean, and unsigned bridge comparisons
		use the normalized bounds in \eqref{eq:uniform-terminal-supports}.
		For the coefficient mean, the additional factor
		$(\sqrt{n-1+d_1}+\sqrt{n-1})/n$ decreases here: each summand
		$\sqrt{n-1+c}/n$ has logarithmic derivative
		$(2-2c-n)/(2n(n-1+c))<0$ for $n\ge660$ and $c\ge0$.
		In the exponential correction, write $b$ for the nonnegative
		remainder and $s$ for the nonnegative rate. For $Db\le1$ the
		correction is $(1-e^{-Ds})/D+e^{-Ds}b$; its derivatives in
		$b$ and $s$ are $e^{-Ds}$ and $e^{-Ds}(1-Db)$.
		For $Db\ge1$ it equals $b$, and the two formulas agree at $Db=1$.
		Thus the upper bounds for $b$ and $s$ may be taken at $N$.
		The mesh allowance in the unsigned bridge is proportional to
		$1/[n(2-1/n)^2]$, which also decreases. The split
		bridge correction at a cut $0<c<1$ is
		\[
		\xi^2\log\frac{\xi-c}{\xi-1}-\xi(1-c)
		=\int_c^1\frac{\xi t}{\xi-t}\,dt,
		\qquad \xi=2-1/n.
		\]
		For $t\in[c,1]$, the integrand decreases with $\xi$ because its
		derivative is $-t^2/(\xi-t)^2$. Since $\xi$ increases with $n$, the
		split bridge correction decreases with $n$. The six regions do not
		use any finite-window refinement. Their terminal bounds therefore
		remain valid for all $n\ge N$, and \eqref{eq:coverage-monotonicity}
		ensures that the strict threshold comparison persists.
		
		\emph{Coverage of all admissible parameters.}
		The lower index endpoints and the finite upper index endpoints plus one
		produce 206 representative integers when each parity is considered
		separately, as in Lemma~\ref{lem:finite-coverage}. At a representative
		integer $n_0$, sort the deficit intervals of the applicable regions
		by their lower endpoints. Starting with right endpoint zero, replace
		the current right endpoint by the larger of that endpoint and the upper
		endpoint of the next interval, provided its lower endpoint is no larger
		than the current right endpoint. The resulting union contains $[0,R]$,
		where $R$ is the final right endpoint obtained before any gap. The regions entering the coverage test are shown in
		Figure~\ref{fig:verification-regions}(a).
		The \href{https://github.com/zhangteng2000/zalcman-verification/blob/cd956ec90597b37034a7f7c0fbf17b8cedae2c42/regions/round2_tail_cover_exact.py}{coverage program} checks the rational inequality in Lemma~\ref{lem:coverage-rational-test}, namely \eqref{eq:coverage-rational-test} at each of the
		206 representative integers.
		
		The final index interval starts at 1100. Its first even and odd
		indices are 1100 and 1101, respectively. At both representative
		integers the deficit intervals cover $[0,201/100]$. In particular,
		\eqref{eq:coverage-rational-test} holds at $n_0=1100$ and $1101$
		with $R=201/100$. All regions applicable in the final interval have
		no finite upper index. Hence, by \eqref{eq:coverage-monotonicity},
		the same deficit intervals cover every admissible $D$ at every later
		index of the corresponding parity. Lemma~\ref{lem:finite-coverage}
		therefore applies to the complete collection of regions.
	\end{proof}

	\Needspace{5\baselineskip}
	\subsection{Proof of the strict comparison}
	
	\begin{proof}[Proof of Lemma~\ref{lem:overview-terminal}]
		Let $n\ge9$ and $0<D\le D_{\max}(n)$. Then
		$|a_n|=n-D\ge\sqrt{n^2-4n+2}>0$, so $\omega$ and $Y$ are well defined.
		By Proposition~\ref{prop:verified-regions}, the hypotheses of
		Lemma~\ref{lem:finite-coverage} hold. Therefore
		$|a_n^2-a_{2n-1}|<(n-1)^2$. Using
		$\operatorname{Re}(\overline\omega^{\,2}a_{2n-1})=2n-1-Y$, we obtain
		\begin{align*}
			&2|a_n|^2Y-(n^2-|a_n|^2)(n^2+|a_n|^2-4n+2)
			-(2n-1)^2+|a_{2n-1}|^2\\
			&\qquad=|a_n^2-a_{2n-1}|^2-(n-1)^4<0.
		\end{align*}
		The last inequality is exactly \eqref{eq:overview-terminal-comparison}.
	\end{proof}
	
	For $n\ge9$, Lemma~\ref{lem:overview-reduction} excludes a violation
	of the strict inequality when $D>D_{\max}(n)$, and
	\eqref{eq:overview-terminal-comparison} excludes a violation when
	$0<D\le D_{\max}(n)$. If $D=0$, the equality characterization in
	Conjecture~\ref{conj:bieberbach}, proved by de Branges~\cite{deB85}, gives $f=k_\lambda$ for some $|\lambda|=1$.
	Together with Lemmas~\ref{lem:published-initial} and
	\ref{lem:seventh-eighth}, this completes the proof of
	Conjecture~\ref{conj:zalcman}.

	\appendix
	
	\section{Two fourth-coefficient estimates}\label{sec:phase-appendix}
	
	We establish the fourth-coefficient inequalities used in
	Section~\ref{sec:fnd-propagation}. For $f\in\mathcal S$, put
	\begin{align}
		\mathfrak s&=3-\operatorname{Re}a_3-(\operatorname{Im}a_2)^2,
		\label{eq:phase-coefficient-deficit}\\
		\mathfrak d&=8\operatorname{Re}a_2-4\operatorname{Re}a_4
		-6\operatorname{Im}a_2\operatorname{Im}a_3
		+4\operatorname{Re}a_2(\operatorname{Im}a_2)^2.
		\label{eq:phase-coefficient-derivative}
	\end{align}
	
	\begin{lem}\label{lem:phase-uniform}
		For every $f\in\mathcal S$ and $0\le\delta\le1$, one has
		$\mathfrak s\ge0$ and
		\begin{equation}\label{eq:phase-uniform-bound}
			|\mathfrak d|\le(9-\delta)\mathfrak s
			+(3+6\delta)(\operatorname{Im}a_2)^2.
		\end{equation}
	\end{lem}
	
	The right-hand side of \eqref{eq:phase-uniform-bound} is affine in
	$\delta$. It therefore suffices to prove $\mathfrak s\ge0$ and
	\begin{equation}\label{eq:phase-endpoints}
		|\mathfrak d|\le9\mathfrak s+3(\operatorname{Im}a_2)^2,
		\qquad
		|\mathfrak d|\le8\mathfrak s+9(\operatorname{Im}a_2)^2.
	\end{equation}
	We first derive the integral identities needed for the two inequalities.
	
	\subsection{Integral identities}
	
	We use the radial slit parametrization of normalized univalent
	functions and the coefficientwise density of slit mappings in $\mathcal S$;
	see Duren~\cite[Sections~3.1--3.3, pp.~76--86]{Dur83}.
	
	\begin{lem}\label{lem:phase-control}
		There is a coefficientwise dense subclass of $\mathcal S$ such that, for
		each member, there exists a measurable function $\eta:[0,1]\to\mathbb T$
		with
		\begin{align}
			a_2&=2B(1),\qquad
			a_3=4B(1)^2-2\int_0^1t\eta(t)^2\,dt,
			\label{eq:phase-first-coefficients}\\
			a_4&=8B(1)^3-12B(1)\int_0^1t\eta(t)^2\,dt\notag\\
			&\quad+4\int_0^1t\eta(t)^2B(t)\,dt
			+2\int_0^1t^2\eta(t)^3\,dt,
			\label{eq:phase-fourth-coefficient}
		\end{align}
		where $B(t)=\int_0^t\eta(r)\,dr$.
	\end{lem}
	
	\begin{proof}
		For a slit mapping, choose a radial L\"owner chain $e^sf_s$ with $f_0=f$
		and Herglotz function $(1+\xi(s)z)/(1-\xi(s)z)$, where $|\xi(s)|=1$.
		Write $f_s(z)=z+\sum_{j=2}^{\infty}a_j(s)z^j$. With $t=e^{-s}$,
		put $\eta(t)=-\xi(-\log t)$ and $b_j(t)=t^{j-1}a_j(-\log t)$.
		Comparison of coefficients in the normalized L\"owner equation of
		Lemma~\ref{lem:finite-loewner} gives
		\begin{equation}\label{eq:phase-control-ode}
			b_2'=2\eta,\qquad b_3'=4\eta b_2-2t\eta^2,\qquad
			b_4'=6\eta b_3-4t\eta^2b_2+2t^2\eta^3.
		\end{equation}
		By \eqref{eq:bieberbach}, $|a_j(s)|\le j$, so $b_j(0)=0$ for $j\ge2$,
		where the value at zero is defined by continuity. Also $b_j(1)=a_j$.
		Integrating the first two equations in \eqref{eq:phase-control-ode}
		gives $b_2(t)=2B(t)$ and
		$b_3(t)=4B(t)^2-2\int_0^t r\eta(r)^2\,dr$.
		Inserting the formulas into the last equation of
		\eqref{eq:phase-control-ode} and integrating, we obtain
		\begin{align*}
			a_4={}&8B(1)^3-12\int_0^1\eta(t)\int_0^t r\eta(r)^2\,dr\,dt\\
			&-8\int_0^1t\eta(t)^2B(t)\,dt+2\int_0^1t^2\eta(t)^3\,dt.
		\end{align*}
		Integration by parts in the double integral gives
		\eqref{eq:phase-fourth-coefficient}. The required density follows from
		slit approximation~\cite[Sections~3.1--3.3, pp.~76--86]{Dur83}.
	\end{proof}
	
	The transformation $f(z)\mapsto-f(-z)$ preserves $\mathfrak s$ and
	$(\operatorname{Im}a_2)^2$ and reverses the sign of $\mathfrak d$.
	Thus, in proving the first inequality in \eqref{eq:phase-endpoints},
	we may assume $\operatorname{Re}a_2\ge0$ and initially work with a slit
	mapping. All integrals without limits in this appendix are over $[0,1]$.
	For the function $\eta$ in Lemma~\ref{lem:phase-control}, write
	\[
	y=\frac{1-\operatorname{Re}\eta}{2},\qquad v=\operatorname{Im}\eta,
	\qquad y_0=\int y,\qquad u=1-2y_0,\qquad \nu=\int v.
	\]
	Then $0\le y\le1$, $0\le y_0\le1/2$, $v^2=4y(1-y)$, and
	$a_2=2u+2i\nu$ by \eqref{eq:phase-first-coefficients}. Put
	\begin{equation}\label{eq:phase-control-quantities}
		w=y-y_0,\quad m(t)=\int_0^tw,\quad I(t)=\int_0^tv,\quad
		S=\int w^2+\frac14\int(1-t)v^2.
	\end{equation}
	In particular, $m(0)=m(1)=0$, $I(1)=\nu$, and
	$B(t)=ut-2m(t)+iI(t)$. Define the integrals
	\[
	L=\int(1-t)v,\quad H=\int I^2,\quad T=\int twv,\quad
	Z=\int twv(\nu-I),\quad J=\int tv^2(tw+m).
	\]
	It follows from $v^2=4y(1-y)$ that
	\begin{equation}\label{eq:phase-S-alternative}
		S=y_0(1-y_0)-\frac14\int tv^2.
	\end{equation}
	Define $R$ by
	\begin{equation}\label{eq:phase-r}
		R=-32uS+16u\int t(1-t)v^2+16J.
	\end{equation}
	The coefficient calculation gives
	\begin{align}
		\mathfrak s&=16S,\qquad (\operatorname{Im}a_2)^2=4\nu^2,
		\label{eq:phase-deficit}\\
		\mathfrak d&=-4R+48u\nu L-16uH+32\nu T+64Z,
		\label{eq:phase-d}\\
		J&=2y_0(1-y_0)\int t^2w+4\int t^2w^2(u-w)
		-2u\int m^2-4\int tw^2m.
		\label{eq:phase-j}
	\end{align}
	
	We give the coefficient calculation explicitly. Taking real and
	imaginary parts in \eqref{eq:phase-first-coefficients}, using
	$\operatorname{Re}\eta=u-2w$, $\operatorname{Re}\eta^2=1-2v^2$, and
	$\int tv=\nu-L$, gives
	\begin{equation}\label{eq:phase-third-real-imag}
		3-\operatorname{Re}a_3=16S+4\nu^2,\qquad
		\operatorname{Im}a_3=4u\nu+4uL+8T.
	\end{equation}
	The first equality uses \eqref{eq:phase-S-alternative}. Together with
	\eqref{eq:phase-coefficient-deficit}, it proves \eqref{eq:phase-deficit}
	and hence $\mathfrak s\ge0$.
	
	To expand \eqref{eq:phase-fourth-coefficient}, note that integration
	by parts gives $\int tvI=(\nu^2-H)/2$, whereas the definition of $Z$
	gives $\int twvI=\nu T-Z$. Since $|\eta|=1$,
	$\operatorname{Re}\eta^3=(u-2w)(1-4v^2)$. Thus
	\begin{align*}
		\operatorname{Re}(a_4-2a_2)
		={}&8u^3-8u+24u\int tv^2-16u\int t^2v^2+16J\\
		&-4u\nu^2-24u\nu L+4uH-16Z-32\nu T.
	\end{align*}
	In collecting the terms independent of $\nu$ and $I$, we used
	$2\int tm=-\int t^2w$, which follows from $m'=w$ and $m(0)=m(1)=0$.
	Since $u^2=1-4y_0(1-y_0)$, \eqref{eq:phase-S-alternative} gives
	\begin{equation}\label{eq:phase-fourth-real}
		\operatorname{Re}(a_4-2a_2)=R-4u\nu^2-24u\nu L
		+4uH-16Z-32\nu T.
	\end{equation}
	Substituting \eqref{eq:phase-third-real-imag} and
	\eqref{eq:phase-fourth-real} into \eqref{eq:phase-coefficient-derivative}
	proves \eqref{eq:phase-d}.
	
	Finally, substitute $v^2=4\{y_0(1-y_0)+uw-w^2\}$ into $J$. Integrating
	by parts with $2\int tm=-\int t^2w$ and
	$2\int twm=-\int m^2$ gives \eqref{eq:phase-j}.
	
	For one of the bounds on $R$, we shall also use the equivalent formula
	\begin{equation}\label{eq:phase-R-alternative}
		\begin{split}
			R={}&32(1+6y_0)S-32y_0^2(1-4y_0)\\
			&-64\int y\chi^2-64\int y\chi(ty_0+m),\qquad
			\chi(t)=1-t(1-y(t)).
		\end{split}
	\end{equation}
	Indeed, $t y(1-y)=y(1-\chi)$,
	$u(1-t)+tw+m=\chi-2y_0+ty_0+m$, and
	$\int y\chi=S+y_0^2$ by \eqref{eq:phase-S-alternative}.
	Inserting the identities into \eqref{eq:phase-r} and using
	$\int y(ty_0+m)=y_0^2/2$ proves \eqref{eq:phase-R-alternative}.
	
	If $S=0$, \eqref{eq:phase-control-quantities} gives $w=0$ and $v=0$
	almost everywhere. Since $y_0\le1/2$ and $v^2=4y(1-y)$, we have $y=0$
	almost everywhere, and \eqref{eq:phase-deficit}, \eqref{eq:phase-d},
	and \eqref{eq:phase-r} give $\mathfrak s=\nu=\mathfrak d=0$.
	Both inequalities in \eqref{eq:phase-endpoints} then hold.
	
	Suppose $S>0$, so $y_0>0$. Put
	\[
	\begin{gathered}
		\tau=\frac{S}{y_0},\qquad X^2=\frac{\int w^2}{S},\qquad Q=1-X^2,\\
		P^2=\frac{\int t^2(1-y)w^2}{S},\qquad
		\ell=\frac{L}{\sqrt S},\qquad b=\frac{\nu}{2\sqrt S},
	\end{gathered}
	\]
	where $X,P\ge0$. By \eqref{eq:phase-S-alternative},
	$0<\tau\le1-y_0$; also $0\le P\le X\le1$. Since
	$\int(1-t)v^2=4SQ$, there exists $h\in[0,1]$ such that
	\begin{equation}\label{eq:phase-weight-split}
		\int t(1-t)v^2=4SQh,\qquad
		\int(1-t)^2v^2=4SQ(1-h).
	\end{equation}
	When $Q=0$, any $h\in[0,1]$ satisfies \eqref{eq:phase-weight-split}.
	By \eqref{eq:phase-deficit}, the first inequality in
	\eqref{eq:phase-endpoints} is equivalent to the two inequalities
	\begin{equation}\label{eq:phase-normalized-target}
		\pm\frac{\mathfrak d}{16S}-3b^2\le9.
	\end{equation}
	
	\subsection{Scalar and mixed estimates}
	
	We derive bounds for the integrals appearing in \eqref{eq:phase-d}.
	In terms of $y_0,\tau,X,Q,h,P$, they take the form
	\begin{align}
		\frac{R}{4S}
		&\le R_*:=8-\frac{82}{3}\sqrt{y_0}+\frac{133}{4}y_0\quad(y_0\le16/81),
		\label{eq:phase-rstar}\\
		\frac{R}{4S}
		&\le R_J:=8u+A_1X+16y_0X^2-16uQ(1-h),
		\qquad A_1=\frac{12}{5}(1-y_0)\sqrt{y_0/\tau},
		\label{eq:phase-rj}\\
		8u-4J/S+16P^2
		&\le8-\frac{A(y_0)y_0}{\tau},
		\qquad A(y_0)=\frac{8(1+2y_0-6y_0^2)}{3(1-y_0)},
		\label{eq:phase-aj}\\
		|T|/\sqrt S&\le2\sqrt{y_0}P\le2\sqrt{y_0}X,
		\label{eq:phase-t}\\
		4|Z|/S&\le16X\sqrt{y_0Qh}\sqrt{1-y_0-\tau X^2}.
		\label{eq:phase-z}
	\end{align}
	For \eqref{eq:phase-rj}, the inequalities
	$m\ge-(1-y_0)(1-t)$ and $y\ge0$ imply
	$t^2(u-w)-tm\le t(1-y_0)-t^2y\le1-y_0$.
	Since $\int w=0$, Cauchy--Schwarz gives
	$|\int t^2w|\le\|t^2-1/3\|_2\sqrt S X=2\sqrt S X/\sqrt{45}$.
	Using $u\ge0$ in \eqref{eq:phase-j}, we obtain
	\[
	\frac{4J}{S}\le\frac{16}{\sqrt{45}}(1-y_0)\sqrt{y_0/\tau}\,X
	+16(1-y_0)X^2\le A_1X+16(1-y_0)X^2.
	\]
	Substitute this bound and \eqref{eq:phase-weight-split} into
	\eqref{eq:phase-r}. Since $X^2+Q=1$ and $u=1-2y_0$,
	\eqref{eq:phase-rj} follows.
	
	To prove \eqref{eq:phase-aj}, note that $m\le y_0(1-t)$ and
	$\int m^2\le y_0^2/3$.  Indeed, $m(t)/y_0=\int_0^1(\mathbf1_{r\le t}-t)y(r)\,dr/y_0$.
	By Jensen's inequality for the probability measure $y(r)\,dr/y_0$,
	\[
	\frac{1}{y_0^2}\int m^2\le\frac1{y_0}\int_0^1
	\frac{r^3+(1-r)^3}{3}y(r)\,dr\le\frac13.
	\]
	Substituting \eqref{eq:phase-j} into the left-hand side of
	\eqref{eq:phase-aj}, we obtain
	\begin{align*}
		8u-4J/S+16P^2
		={}&8u+S^{-1}\bigl[-8y_0(1-y_0)\int t^2w
		+8u\int m^2+16\int tw^2(ty_0+m)\bigr]\\
		\le{}&8u+S^{-1}\bigl[-8y_0(1-y_0)\int t^2w
		+8uy_0^2/3+16y_0\int tw^2\bigr].
	\end{align*}
	Here $ty_0+m\le y_0$. Put $\mu=y_0^{-1}\int ty$. Since
	$\int tw^2=S+3y_0^2/2-y_0+u\int ty$ by
	\eqref{eq:phase-S-alternative}, and $\int t^2y\ge y_0\mu^2$,
	\[
	8u-4J/S+16P^2\le8+\frac{8y_0^2}{S}
	\left(2u\mu-(1-y_0)\mu^2-\frac43+2y_0\right).
	\]
	The expression in parentheses is at most
	$u^2/(1-y_0)-4/3+2y_0=-(1+2y_0-6y_0^2)/(3(1-y_0))$.
	Since $S=y_0\tau$, this proves \eqref{eq:phase-aj}.
	
	For \eqref{eq:phase-t}, use $v^2=4y(1-y)$ to obtain
	$|T|\le2(\int t^2(1-y)w^2)^{1/2}(\int y)^{1/2}$.
	For \eqref{eq:phase-z}, use $|\nu-I(t)|\le\sqrt{1-t}\|v\|_2$ and
	$0\le t^2\le t$ in Cauchy--Schwarz:
	\[
	|Z|\le\|w\|_2\|v\|_2\left(\int t(1-t)v^2\right)^{1/2}.
	\]
	The identity $\int v^2=4y_0(1-y_0-\tau X^2)$ and
	\eqref{eq:phase-weight-split} now give \eqref{eq:phase-z}.
	
	A lower bound for $\tau$ follows by completing the square pointwise in
	$y(t)\ge0$: for $0<\lambda<1$,
	\begin{equation}\label{eq:phase-tau}
		S\ge\lambda y_0-y_0^2-\frac14 \mathcal I(\lambda),\qquad
		\mathcal I(\lambda)=-\lambda+\frac32\lambda^2
		-(1-\lambda)^2\log(1-\lambda).
	\end{equation}
	Indeed, by \eqref{eq:phase-S-alternative},
	$S+y_0^2=\int((1-t)y+ty^2)$. Completing the square for $t>0$
	and using $y\ge0$ gives
	\[
	ty^2+(1-t-\lambda)y\ge-\frac{(\lambda-1+t)_+^2}{4t}.
	\]
	Integration gives \eqref{eq:phase-tau}, since
	$\mathcal I(\lambda)=\int_0^\lambda(\lambda-z)^2/(1-z)\,dz$.
	Throughout $0<y_0\le1/4$, this gives the useful common bounds
	\begin{equation}\label{eq:phase-tau-uniform}
		\tau\ge\frac43\sqrt{y_0}-\frac32y_0,
		\qquad A_1\le\frac{12}{5}y_0^{1/4}\left(1+\frac{\sqrt{y_0}}{2}\right),
		\qquad \frac{1-y_0}{\tau}\le\frac{1+\sqrt{y_0}}{\sqrt{y_0}}.
	\end{equation}
	To see this, put $r=\sqrt{y_0}$ and choose $\lambda=2r-r^2$.
	Use $1-\lambda=(1-r)^2$ and
	$\log(1-r)\ge-r-r^2/2-r^3/(3(1-r))$ in \eqref{eq:phase-tau}.
	Substitution gives
	$S\ge\frac43r^3-\frac32r^4+r^4(3-2r^2)/24$.
	For $r\le1/2$, the first bound in \eqref{eq:phase-tau-uniform}
	implies both $\tau\ge r(1-r)$ and $\tau\ge r(1-r/2)^2$.
	The bound $\tau\ge r(1-r)$ gives $(1-y_0)/\tau\le(1+r)/r$.
	The bound $\tau\ge r(1-r/2)^2$, together with
	$(1-r^2)/(1-r/2)\le1+r/2$, proves the bound for $A_1$.
	
	To prove \eqref{eq:phase-rstar}, use \eqref{eq:phase-R-alternative}.
	Since $\int y\chi=S+y_0^2$, Cauchy--Schwarz gives
	$\int y\chi^2\ge(S+y_0^2)^2/y_0$. Also $\chi\ge y$ and $ty_0+m\ge0$,
	so
	\[
	\int y\chi(ty_0+m)\ge\int y^2(ty_0+m)
	\ge\left(\int y\sqrt{ty_0+m}\right)^2=\frac{4y_0^3}{9}.
	\]
	For the last equality, integrate the derivative of $(ty_0+m)^{3/2}$.
	Substituting into \eqref{eq:phase-R-alternative} and dividing by $4S$ gives
	\begin{equation}\label{eq:phase-R-tau}
		\frac R{4S}\le8+16y_0-16\tau-\frac{8y_0(1-10y_0/9)}{\tau}.
	\end{equation}
	For $r=\sqrt{y_0}\le4/9$, put $a_0=4/3-3r/2$.
	The polynomial $101r^2-144r+46$ is positive on $[0,4/9]$, so
	$a_0^2>1/2-5r^2/9$. Differentiating the right-hand side of
	\eqref{eq:phase-R-tau} with respect to $\tau$ shows that it decreases
	for $\tau\ge a_0r$. Substituting \eqref{eq:phase-tau-uniform} and using
	\[
	16a_0^2+8-\frac{80}{9}r^2
	-a_0\left(\frac{82}{3}-\frac{69}{4}r\right)
	=\frac{89}{72}r^2\ge0
	\]
	gives \eqref{eq:phase-rstar}.
	
	Put $M=\int t(1-t)v$. By Fubini, $\int I=L$ and
	$\int(2t-1)I=M$. Since $1$ and $2t-1$ are orthogonal with squared norms
	$1$ and $1/3$, respectively, orthogonal projection in $L^2(0,1)$ yields
	\begin{equation}\label{eq:phase-projection}
		H\ge L^2+3M^2.
	\end{equation}
	We also need the inequality
	\begin{equation}\label{eq:phase-rank-two}
		2L^2-3M^2\le\int(1-t)(23/100+4t)v^2.
	\end{equation}
	To prove \eqref{eq:phase-rank-two}, set $d=23/100$ and
	$\chi_j=\int t^j(1-t)/(d+4t)$ for $j=0,1,2$.
	For every real $\lambda$, Cauchy--Schwarz gives
	\[
	L^2\le\left(\int(1-t)(d+4t)v^2+3M^2\right)
	\left(\chi_0-2\lambda\chi_1+\lambda^2(\chi_2+1/3)\right).
	\]
	Minimizing over $\lambda$ yields the factor
	$\chi_0-3\chi_1^2/(1+3\chi_2)$. Direct integration gives
	$\chi_0=((1+d/4)\log((d+4)/d)-1)/4$,
	$\chi_1=(1/2-d\chi_0)/4$, and $\chi_2=(1/6-d\chi_1)/4$.
	The upper bound $\log(423/23)<73/25$ implies
	\[
	2\left(\chi_0-\frac{3\chi_1^2}{1+3\chi_2}\right)
	<\frac{2353501700}{2365044991}<1.
	\]
	In substituting the logarithmic upper bound, the factor increases with
	$\chi_0$, since $\chi_1$ stays positive and decreases while $\chi_2$
	increases. This proves \eqref{eq:phase-rank-two}.
	The logarithmic bound follows from $423/23<37/2$ and
	$\log(37/2)<4(1123/1620)+5/32-(5/32)^2/2+(5/32)^3/3<73/25$.
	Here $\log2<1123/1620$ follows from the power series
	$\log2=2\sum_{j=0}^{\infty}3^{-2j-1}/(2j+1)$.
	
	Weighted Cauchy--Schwarz gives one more useful estimate:
	\begin{equation}\label{eq:phase-l}
		\ell^2\le\frac{57}{50}(1+3h)Q.
	\end{equation}
	In fact, by Cauchy--Schwarz and \eqref{eq:phase-weight-split},
	\[
	\ell^2\le\frac{\int(1-t)(1+3t)v^2}{S}
	\int_0^1\frac{1-t}{1+3t}\,dt
	=\frac{4(8\log2-3)}9(1+3h)Q.
	\]
	Since $4(8\log2-3)/9<57/50$, \eqref{eq:phase-l} follows.
	
	\subsection{The upper bound in the small-parameter range}
	
	Assume $0<y_0\le7/40$.
	
	By \eqref{eq:phase-d}, \eqref{eq:phase-r}, and \eqref{eq:phase-weight-split},
	\begin{align*}
		\frac{\mathfrak d}{16S}-3b^2
		={}&8u-4J/S-16uQh+6ub\ell-uH/S\\
		&+4bT/\sqrt S+4Z/S-3b^2.
	\end{align*}
	Combining \eqref{eq:phase-aj} and \eqref{eq:phase-t} with
	$-16P^2+8|b|\sqrt{y_0}P\le y_0b^2$ gives a quadratic expression in $b$.
	Its maximum is bounded using
	$6ub\ell-(3-y_0)b^2\le9u^2\ell^2/(3-y_0)$.
	With $\kappa=9u/(3-y_0)$, \eqref{eq:phase-z} therefore gives
	\begin{equation}\label{eq:phase-positive-reduction}
		\frac{\mathfrak d}{16S}-3b^2
		\le8-\frac{A(y_0)y_0}{\tau}
		+16X\sqrt{y_0Qh}\sqrt{1-y_0-\tau X^2}+pQ,
	\end{equation}
	where
	\[
	p=u\min\left\{23/25,
	-16h+\frac{57}{50}(\kappa-1)(1+3h)\right\}.
	\]
	Indeed, the remaining terms involving $H$ and $L$ are bounded by
	$u(\kappa L^2-H)/S-16uQh$. By \eqref{eq:phase-projection} and
	\eqref{eq:phase-l}, this is at most
	$u[(57/50)(\kappa-1)(1+3h)-16h]Q$, since $\kappa>1$.
	Alternatively, $\kappa\le3$, so \eqref{eq:phase-projection} and
	\eqref{eq:phase-rank-two} bound it by $(23/25)uQ$.
	Taking the smaller bound proves \eqref{eq:phase-positive-reduction}.
	
	Put $\bar a=(8/3)y_0(1+4y_0)$ and
	$\beta=64y_0(1-y_0)/(1+\bar a)$. The inequality
	$A(y_0)y_0/(1-y_0)\ge\bar a$ follows by clearing the positive
	factor $(1-y_0)^2$. Since $\tau\le1-y_0$, the right-hand side of
	\eqref{eq:phase-positive-reduction} is at most
	\begin{align*}
		8-\bar a+16\sqrt{y_0(1-y_0)h}\,X\sqrt Q+pQ
		&\le8-\bar a+(1+\bar a)X^2+(p+\beta h)Q\\
		&=9+(p+\beta h-1-\bar a)Q.
	\end{align*}
	The inequality is Young's inequality, and the equality uses $X^2+Q=1$.
	We remove $h$ by taking a convex combination of the two bounds for $p$.
	Set
	\[
	p_0=\frac{23}{25}u,\quad
	p_1=\frac{57}{50}u(\kappa-1),\quad
	d=\frac{u(1374+2107y_0)}{50(3-y_0)},\quad
	H_0=\frac3{20}-\frac7{10}y_0.
	\]
	Then $p=\min\{p_0,p_1-dh\}$, $0<\beta<8\le d$, and
	$p_1-p_0\le dH_0$.
	Indeed, $8(1+\bar a)-64y_0(1-y_0)\ge8-128y_0/3\ge8/15>0$.
	Clearing the positive denominators in $d\ge8$ and
	$p_1-p_0\le dH_0$ gives, respectively,
	\[
	174-241y_0-4214y_0^2\ge\frac{2217}{800}>0,
	\qquad42+5545y_0-29498y_0^2\ge42>0.
	\]
	Thus
	\[
	p+\beta h\le(1-\beta/d)p_0+(\beta/d)(p_1-dh)+\beta h
	\le p_0+\beta H_0.
	\]
	To conclude that $p+\beta h<1+\bar a$, it remains to show
	$p_0+\beta H_0<1+\bar a$. Multiplication by $1+\bar a$ reduces the
	claim to the following polynomial identity:
	\begin{equation}\label{eq:phase-positive-determinant}
		\begin{aligned}
			(1+\bar a)(1-p_0+\bar a)-64y_0(1-y_0)H_0
			={}&(y_0-1/32)^2
			\left(\frac{1024}{9}y_0^2+\frac{2912}{75}y_0+\frac{6019}{75}\right)\\
			&+\frac{47}{480}y_0+\frac5{3072}>0.
		\end{aligned}
	\end{equation}
	Equation~\eqref{eq:phase-positive-determinant} proves the required strict
	bound for $p+\beta h$. Hence the positive sign in
	\eqref{eq:phase-normalized-target} holds, including $Q=0$.
	
	\subsection{The lower bound near zero}
	
	Assume $0<y_0\le12^{-4}$.
	
	We need one weighted integral inequality:
	\begin{equation}\label{eq:phase-schur-pair}
		H+3L^2\le\int_0^1(1-t)(6/25+4(1-t))v(t)^2\,dt.
	\end{equation}
	For the proof of \eqref{eq:phase-schur-pair}, put
	$\widetilde v(s)=v(1-s)$ and $\widetilde I(s)=I(1-s)$, so
	$\widetilde I'(s)=-\widetilde v(s)$ and $\widetilde I(1)=0$.
	Integration by parts gives
	\begin{equation}\label{eq:phase-schur-square}
		\int_0^1(2s\widetilde v-\widetilde I)^2\,ds
		=4\int_0^1s^2\widetilde v^2\,ds-H.
	\end{equation}
	Choose
	\[
	p(s)=\frac{-4+40s-96s^2+104s^3-41s^4}{5},\qquad
	q(s)=\frac{s(45-300s+800s^2-910s^3+369s^4)}{25}.
	\]
	Since $q(s)=s-2sp(s)+\int_0^sp(r)\,dr$, Fubini gives
	$L=\int_0^1[p(2s\widetilde v-\widetilde I)+q\widetilde v]$.
	Exact polynomial integration yields
	\[
	\int_0^1p^2+\frac{25}{6}\int_0^1\frac{q^2}{s}
	=\frac{10489}{31500}<\frac13.
	\]
	Cauchy--Schwarz therefore gives
	$3L^2\le\int(2s\widetilde v-\widetilde I)^2+(6/25)\int s\widetilde v^2$.
	Apply \eqref{eq:phase-schur-square} and change variables to obtain
	\eqref{eq:phase-schur-pair}.
	
	Complete the square in $b$ in \eqref{eq:phase-d}, using
	\[
	-6ub\ell-4bT/\sqrt S-3b^2
	\le3u^2\ell^2+4u\ell T/\sqrt S+4T^2/(3S).
	\]
	Since $u\le1$, \eqref{eq:phase-schur-pair} and
	\eqref{eq:phase-weight-split} give
	$uH/S+3u^2\ell^2\le u[(24/25)Q+16Q(1-h)]$.
	By Cauchy--Schwarz, $\ell^2\le2Q$. Thus
	\eqref{eq:phase-t} gives $4u|\ell T|/\sqrt S\le8\sqrt{2y_0}\,X$
	and $4T^2/(3S)\le(16/3)y_0X^2$. By \eqref{eq:phase-z},
	$4|Z|/S\le16\sqrt{y_0}\,X$.
	Combining the bounds with \eqref{eq:phase-rj} and using $X^2+Q=1$, we find
	\begin{equation}\label{eq:phase-negative-small}
		-\frac{\mathfrak d}{16S}-3b^2
		\le\frac{224}{25}+\{A_1+(16+8\sqrt2)\sqrt{y_0}\}X
		-\left(\frac{24}{25}u-\frac{64}{3}y_0\right)X^2.
	\end{equation}
	For $y_0^{1/4}\le1/12$, \eqref{eq:phase-tau-uniform} and
	$\sqrt2<17/12$ bound the linear coefficient in
	\eqref{eq:phase-negative-small} by $1687/4320<391/1000$.
	The coefficient of $-X^2$ is at least $93203/97200>479/500$.
	Maximizing the resulting quadratic over $X\in\mathbb R$ gives
	$-\mathfrak d/(16S)-3b^2\le224/25+(391/1000)^2/(4\cdot479/500)<9$.
	This proves the negative sign in \eqref{eq:phase-normalized-target}
	for $0<y_0\le12^{-4}$.
	
	\subsection{The lower bound in the intermediate range}
	
	For $12^{-4}\le y_0\le7/40$, we use a sharper bound for the combination
	$H-3\nu L$:
	\begin{equation}\label{eq:phase-sturm}
		H-3\nu L\le3\int_0^1(1-t+e)^2v(t)^2\,dt+\frac7{12}\nu^2,
		\qquad e=\frac1{63}.
	\end{equation}
	To prove \eqref{eq:phase-sturm}, set $\ell_0=6\log2<104/25$ and
	\[
	\mathcal P(z)=1+\frac{6094z-145z^2-1475z^3+38z^4+88z^5}{200}.
	\]
	We have $\mathcal P(0)=1$, $\mathcal P(1)=24$, and $\mathcal P(z)>0$ on $[0,1]$, since
	$6094-145z-1475z^2\ge4474$. The degree-five Bernstein coefficients of
	$-\mathcal P''-(2704/1875)\mathcal P$ are
	\[
	\frac1{937500}(7375,65162,7219,5646,181167,8250),
	\]
	all positive. The Bernstein representation on $[0,1]$ thus gives
	$-\mathcal P''\ge(2704/1875)\mathcal P$ there.
	With $e=1/63$ as in \eqref{eq:phase-sturm}, put
	$\phi(s)=\sqrt{e/s}\,\mathcal P(\log(s/e)/\ell_0)$ for $e\le s\le1+e$.
	Since $\ell_0=\log((1+e)/e)$, $\phi(e)=1$ and $\phi(1+e)=3$.
	Differentiation gives
	\[
	-(3s^2\phi')'=\sqrt{e/s}\left(\frac34\mathcal P
	-\frac{3}{\ell_0^2}\mathcal P''\right)\ge\phi,
	\]
	where the last inequality uses $\ell_0^2/12<2704/1875$.
	For $V(s)=I(1+e-s)-3\nu/2$, the endpoint values satisfy
	$V(e)^2/\phi(e)^2=V(1+e)^2/\phi(1+e)^2=\nu^2/4$.
	The weighted Picone identity follows by expanding
	$3s^2\phi^2((V/\phi)')^2$ and differentiating
	$3s^2(\phi'/\phi)V^2$. Integration gives
	\[
	\int_e^{1+e}(3s^2V'^2-V^2)\,ds
	\ge\frac{\nu^2}{4}[3s^2\phi\phi']_e^{1+e},
	\]
	because the omitted integrals are
	$\int3s^2\phi^2((V/\phi)')^2$ and
	$\int[-(3s^2\phi')'/\phi-1]V^2$, both nonnegative.
	Using $24\mathcal P'(1)-\mathcal P'(0)=4121/20$ and
	$\int V^2=H-3\nu L+9\nu^2/4$, we obtain
	\[
	H-3\nu L\le3\int_0^1(1-t+e)^2v(t)^2\,dt+
	\left[\frac1{84}\left(\frac{575}{2}-\frac{4121}{20\ell_0}\right)
	-\frac94\right]\nu^2.
	\]
	The coefficient in brackets is at most
	$1567/2688=7/12-1/2688$, proving \eqref{eq:phase-sturm}.
	
	Let $x=y_0^{1/4}\in[1/12,2/3]$, so $y_0=x^4<1/5$ and
	$u=1-2x^4>0$. Set
	\[
	a=\frac34-\frac{17}{10}x^3,\quad
	\widehat A=\frac{12a}{5}x(1+x^2/2),\quad
	\widehat B=8au+(1-a)R_*+\frac{4u(1+x^2)}{1323x^2}+\frac{\widehat A}{2},
	\]
	\[
	p=16ax^4-\frac{4u}{1323}+\frac{24x^4}{1+7x^4}+\frac{\widehat A}{2},
	\qquad q=\frac{8u}{21}.
	\]
	Here $0<a<1$, and $3/4-(7/12)u=(1+7x^4)/6>0$.
	By \eqref{eq:phase-d} and \eqref{eq:phase-sturm},
	\begin{align*}
		-\frac{\mathfrak d}{16S}-3b^2
		\le{}&\frac R{4S}+\frac{3u}{S}\int(1-t+e)^2v^2
		-\frac{(3/4-7u/12)\nu^2+2\nu T}{S}+\frac{4|Z|}{S}\\
		\le{}&\frac R{4S}+12uQ(1-h)+\frac{8u}{21}Q
		+\frac{4u}{1323}\left(\frac{1-y_0}{\tau}-X^2\right)
		+\frac{24y_0}{1+7y_0}X^2+\frac{4|Z|}{S}.
	\end{align*}
	The last line uses \eqref{eq:phase-weight-split}, $e=1/63$,
	$\int v^2=4y_0(1-y_0-\tau X^2)$, and the maximum of the quadratic
	in $\nu$, bounded by \eqref{eq:phase-t}.
	Now use $R/(4S)\le aR_J+(1-a)R_*$ from
	\eqref{eq:phase-rj} and \eqref{eq:phase-rstar}. By
	\eqref{eq:phase-tau-uniform}, $aA_1X\le\widehat A(1+X^2)/2$ and
	$(1-y_0)/\tau\le(1+x^2)/x^2$. Finally, \eqref{eq:phase-z}
	bounds $4|Z|/S$ by $16x^2X\sqrt{Qh}$.
	We conclude that $-\mathfrak d/(16S)-3b^2$ is at most
	\begin{equation}\label{eq:phase-negative-reduction}
		\widehat B+pX^2+qQh+\left(q+\frac{136}{5}ux^3\right)Q(1-h)
		+16x^2X\sqrt{Qh}.
	\end{equation}
	The choice of $a$ gives $u(12-16a)=136ux^3/5$.
	By Young's inequality,
	\[
	16x^2X\sqrt{Qh}
	\le\frac{40x}{17u}X^2+\frac{136}{5}ux^3Qh.
	\]
	Applying Young's inequality to \eqref{eq:phase-negative-reduction} and
	using $X^2+Q=1$, it suffices to prove
	\begin{equation}\label{eq:phase-two-scalar}
		F_1:=9-\widehat B-p-\frac{40x}{17u}>0,
		\qquad F_2:=9-\widehat B-q-\frac{136}{5}ux^3>0.
	\end{equation}
	
	For $0\le y_0\le1/5$, the following elementary majorants hold:
	\[
	\frac{24y_0}{1+7y_0}\le\frac1{20}+20y_0-50y_0^2,
	\qquad \frac1{1-2y_0}\le1+2y_0+\frac{20}{3}y_0^2.
	\]
	The second follows by summing a geometric series. After clearing its
	positive denominator, the first is equivalent to
	\[
	1-73y_0+1800y_0^2-7000y_0^3
	=(y_0-1/40)^2(1450-7000y_0)+\frac{31}{8}y_0+\frac3{32}>0.
	\]
	Define the polynomials
	\[
	\bar p=16ax^4-\frac{4u}{1323}+\frac1{20}
	+20x^4-50x^8+\frac{\widehat A}{2},
	\quad
	P_1=x^2\left\{9-\widehat B-\bar p-
	\frac{40x}{17}(1+2x^4+20x^8/3)\right\},
	\quad P_2=x^2F_2.
	\]
	Then $F_1\ge P_1/x^2$ and $F_2=P_2/x^2$.
	Divide $P_1$ by $(x-17/32)^2$ and $P_2$ by $(x-49/100)^2$,
	writing $P_j=(x-\xi_j)^2Q_j+E_j$. Put $z=(12x-1)/7\in[0,1]$.
	The following bounds follow by expanding the quotient polynomials
	in powers of $z$ and bounding their rational coefficients individually:
	\begin{align*}
		Q_1&\ge\frac1{250}+\frac9{10}z^2+z^4-\frac65z^6
		+\frac15z^8-\frac{13}{100}z^9
		\ge\frac1{250}+\frac7{10}z^4+\frac7{100}z^8>0,\\
		Q_2+\frac19&\ge\frac1{500}+5z^4-2z^6-z^7
		\ge\frac1{500}+2z^4>0,\\
		E_1&>\frac1{1800}-\frac{x}{1200}\ge0,
		\qquad E_2>\frac1{50}-\frac{3x}{200}.
	\end{align*}
	For the first quotient, use $z^2\ge z^4\ge z^6$ and $z^8\ge z^9$.
	For the second, use $z^4\ge z^6,z^7$.
	Consequently $P_1>0$, and
	\[
	P_2> -\frac{(x-49/100)^2}{9}+\frac1{50}-\frac{3x}{200}>0.
	\]
	The last quadratic is concave, with endpoint values
	$607/1620000$ and $5291/810000$ at $1/12$ and $2/3$.
	Thus \eqref{eq:phase-two-scalar} holds for $1/12\le x\le2/3$,
	and \eqref{eq:phase-negative-reduction} is strictly less than $9$.
	Since $(2/3)^4>7/40$, the negative sign in
	\eqref{eq:phase-normalized-target} holds for $12^{-4}\le y_0\le7/40$.
	
	\subsection{The remaining coefficient range}
	
	Suppose $y_0\ge7/40$ and put $x=\operatorname{Re} a_2=2-4y_0\in[0,13/10]$,
	$\Delta_2=4-x^2$ and $v_0=(\operatorname{Im} a_2)^2$.
	For the exterior expansion
	$1/f(1/\zeta)=\zeta-a_2+b_1\zeta^{-1}+b_2\zeta^{-2}+\cdots$,
	put $z=1-\operatorname{Re} b_1$.  By \eqref{eq:bieberbach} and the area theorem~\cite{Gro14},
	$0\le v_0\le\Delta_2$, $0\le z\le2$, and $\mathfrak s=\Delta_2-z$.
	Equation~\eqref{eq:phase-tau}, with $\lambda=3/4$, gives
	$S\ge3y_0/4-y_0^2-3/128-\log4/64
	>3y_0/4-y_0^2-3/64$, since $\log4<3/2$.
	Since $\mathfrak s=16S$ by \eqref{eq:phase-deficit} and
	$x=2-4y_0$, we obtain $z=4-x^2-16S<11/4-x$.
	The reciprocal coefficients are $b_1=a_2^2-a_3$ and
	$b_2=-a_2^3+2a_2a_3-a_4$. Substitution into
	\eqref{eq:phase-coefficient-derivative} gives
	\begin{equation}\label{eq:phase-exterior-bound}
		|\mathfrak d-(8x\mathfrak s+4xv_0-4x\Delta_2)|
		\le2\sqrt{(2+v_0)z(2-z)}.
	\end{equation}
	Indeed, the difference on the left before taking absolute values is
	$-2(\operatorname{Im} a_2)\operatorname{Im} b_1+4\operatorname{Re} b_2$;
	use $(\operatorname{Im} b_1)^2+2|b_2|^2\le z(2-z)$ and Cauchy--Schwarz.
	
	Since $\mathfrak s=\Delta_2-z$, \eqref{eq:phase-exterior-bound}
	reduces the first inequality in \eqref{eq:phase-endpoints} to the
	positivity of the two expressions
	\[
	F_\pm=(9\mp4x)\Delta_2+(-9\pm8x)z
	+(3\mp4x)v_0-2\sqrt{(2+v_0)z(2-z)}.
	\]
	For $F_-$, use $2\sqrt{(2+v_0)z(2-z)}\le v_0+3$ and
	$z\le11/4-x$. On the whole interval $0\le x\le13/10$ this gives
	\[
	F_-\ge\frac{33}{4}+3x-x^2-4x^3\ge\frac{209}{125}>0,
	\]
	since the cubic is concave and its minimum is attained at an endpoint.
	
	For $F_+$, write $z=1+t$. Cauchy--Schwarz and $v_0\le\Delta_2$ give
	\[
	F_+\ge A_0+(3-4x)v_0-\sqrt{(8x-9)^2+4(2+\Delta_2)},\qquad
	A_0=(9-4x)\Delta_2-9+8x.
	\]
	The nonradical part is a convex combination of $A_0$ and
	$C=A_0+(3-4x)\Delta_2$. Put $u_0=13/10-x\in[0,13/10]$. Then
	\begin{align*}
		A_0&=\frac{5089}{500}+\frac{278}{25}u_0
		+\left(\frac{33}{5}-4u_0\right)u_0^2\ge10+11u_0,\\
		C&=\frac{637}{125}+\frac{366}{25}u_0
		+\left(\frac{96}{5}-8u_0\right)u_0^2\ge5+11u_0.
	\end{align*}
	Consequently
	\[
	F_+\ge5+11u_0-\sqrt{96/5-12u_0+60u_0^2}>0,
	\]
	since the difference of the squares is $29/5+122u_0+61u_0^2>0$.
	
	We have proved the first inequality in \eqref{eq:phase-endpoints}
	for $y_0\ge7/40$. Together with the estimates for
	$0<y_0\le7/40$ and the case $S=0$, this covers every slit mapping
	with $\operatorname{Re}a_2\ge0$. The rotation $f(z)\mapsto-f(-z)$
	removes that restriction. Coefficientwise density and continuity of
	\eqref{eq:phase-coefficient-deficit} and
	\eqref{eq:phase-coefficient-derivative} extend the inequality to all
	$f\in\mathcal S$.
	
	\subsection{A Grunsky inequality for the second endpoint}
	
	We prove the second inequality in \eqref{eq:phase-endpoints}
	by combining the Grunsky inequality with the integral bounds already
	established in \eqref{eq:phase-aj}--\eqref{eq:phase-z}.  Write $\alpha=a_2/2=p+iq$,
	$\beta=a_3/2-3\alpha^2/2$ and
	$\gamma=a_4/2-2\alpha a_3+13\alpha^3/3$.
	Expanding the odd exterior function $B_1$ of
	Section~\ref{sec:finite-positive}, we obtain
	$B_1(\zeta)=\zeta-\alpha\zeta^{-1}-\beta\zeta^{-3}
	+(-a_4/2+3\alpha a_3/2-5\alpha^3/2)\zeta^{-5}+O(\zeta^{-7})$.
	For an odd exterior function with coefficients $b_1,b_3,b_5$, the
	Grunsky coefficients in positions $(1,1),(1,3),(3,3)$ are
	$b_1,b_3,b_5+b_1b_3+b_1^3/3$.
	Consequently, for the function $B_1$, the coefficients in the three
	positions are $-\alpha,-\beta,-\gamma$.
	Taking the same test vector in both arguments of the bilinear
	inequality in Lemma~\ref{lem:finite-grunsky}, we obtain
	\begin{equation}\label{eq:phase-grunsky-quadratic}
		\mathcal Q=|X_0|^2+|Y_0|^2/3
		-\operatorname{Re}(\alpha X_0^2+2\beta X_0Y_0+\gamma Y_0^2)\ge0.
	\end{equation}
	Choose $Y_0=\sqrt8$ and $X_0=\sqrt8(1+2p+iq/2)$.
	Substituting $\alpha,\beta,\gamma$ into
	\eqref{eq:phase-grunsky-quadratic} and collecting terms gives
	\begin{equation}\label{eq:phase-grunsky-endpoint}
		8\mathfrak s+9(\operatorname{Im}a_2)^2+\mathfrak d
		=\mathcal Q+\frac83(1-p)^2(7p+5)+18(1-p)q^2.
	\end{equation}
	Since $|p|\le1$ by \eqref{eq:bieberbach},
	\eqref{eq:phase-grunsky-endpoint} proves the lower bound for
	$\mathfrak d$ whenever $p\ge-5/7$.
	The transformation $f(z)\mapsto-f(-z)$ gives the upper bound when
	$p\le5/7$.  It remains to prove the upper bound for $p>5/7$.
	
	Use the control notation from the proof of the first endpoint.
	Then $u=p>5/7$ and $0\le y_0<1/7$.
	If $S=0$, then $\mathfrak d=\mathfrak s=\nu=0$ by
	\eqref{eq:phase-deficit}--\eqref{eq:phase-d}. Suppose $S>0$. Combining \eqref{eq:phase-d}, \eqref{eq:phase-r},
	\eqref{eq:phase-aj}, and \eqref{eq:phase-t}, we use
	$-16P^2+8|b|\sqrt{y_0}P\le y_0b^2$ and
	$6ub\ell-(9-y_0)b^2\le9u^2\ell^2/(9-y_0)$.
	By \eqref{eq:phase-projection}, the remaining coefficient of $\ell^2$
	is at most $u(9u/(9-y_0)-1)\le0$. Hence \eqref{eq:phase-z} gives
	\begin{equation}\label{eq:phase-upper-second-endpoint}
		\frac{\mathfrak d}{16S}-9b^2
		\le8-\frac{A(y_0)y_0}{\tau}
		+16X\sqrt{y_0Qh}\sqrt{1-y_0-\tau X^2}-16uQh.
	\end{equation}
	Completing the square in $\sqrt{Qh}$ bounds the last two terms by
	$4X^2y_0(1-y_0-\tau X^2)/u\le y_0(1-y_0)^2/(u\tau)$.
	Since $A(y_0)\ge8/3$ and $(1-y_0)^2/u\le36/35$ for $0<y_0<1/7$,
	the right-hand side of \eqref{eq:phase-upper-second-endpoint} is
	strictly less than $8$. The second inequality in
	\eqref{eq:phase-endpoints} follows for slit mappings and, by
	coefficientwise density, for every $f\in\mathcal S$. Finally, multiply
	the first inequality in \eqref{eq:phase-endpoints} by $1-\delta$ and
	the second by $\delta$, and add. This proves
	Lemma~\ref{lem:phase-uniform}.
	
	\subsection{Passage to the radial differential inequalities}
	
	Retain the notation $F(x)=f(\tanh x)$, $U(x)=|F'(x)|$, and
	$g(x)=16U(x)-U''(x)$ from Section~\ref{sec:fnd-propagation}.
	Write $\theta(x)=\arg F'(x)$ with a continuous choice of argument, and
	let $a_j(x)$ be the coefficients of the normalized Koebe transform
	at $\tanh x$. All quantities in \eqref{eq:phase-coefficient-deficit}
	and \eqref{eq:phase-coefficient-derivative} are now evaluated at the
	Koebe transform. The identities \eqref{eq:radial-koebe-derivatives},
	\eqref{eq:radial-forcing-value}, and \eqref{eq:radial-forcing-derivative} yield
	\begin{equation}\label{eq:phase-radial-identities}
		g=6U\left(\mathfrak s+\frac{(\operatorname{Im}a_2(x))^2}{3}\right),
		\qquad g'=6U\mathfrak d,\qquad \theta'=2\operatorname{Im}a_2(x).
	\end{equation}
	Applying \eqref{eq:phase-uniform-bound} to the Koebe transform, with
	$\delta=0$ and $\delta=1$, respectively, gives
	\begin{equation}\label{eq:phase-radial-endpoints}
		|g'|\le9g,\qquad |g'|\le8g+\frac{19}{2}U|\theta'|^2,
		\qquad g-\frac12U|\theta'|^2\ge0.
	\end{equation}
	The last inequality in \eqref{eq:phase-radial-endpoints} follows from
	$\mathfrak s\ge0$ and \eqref{eq:phase-radial-identities}. More generally,
	for $8\le c\le9$ and $q\ge57-6c$, the choice $\delta=9-c$ in
	\eqref{eq:phase-uniform-bound} gives
	\begin{equation}\label{eq:phase-radial-weighted}
		|g'|\le cg+\frac{3q-c}{2}U|\theta'|^2.
	\end{equation}
	Indeed, $3+6(9-c)=57-6c\le q$, and substituting
	\eqref{eq:phase-radial-identities} yields \eqref{eq:phase-radial-weighted}.
	In particular, the pairs $(c,q)=(214/25,6)$ and $(889/100,4)$ satisfy
	the hypotheses of \eqref{eq:phase-radial-weighted}.
	
	\section{Uniform enclosures for the Weinstein kernels}
	\label{sec:finite-phase-windows}
	
	We establish uniform bounds for the kernels in
	\eqref{eq:overview-positive-representation} before integrating against
	the common positive measure. Throughout this appendix, $j,k$ are
	integers with $1\le k<j$. As in Section~\ref{sec:finite-prefix}, write
	$\mathcal J_j(q)=\sqrt q\,\Lambda_{j-1,k}(q)$ for fixed $k$.
	Lemma~\ref{lem:fnd-jacobi-probability} gives $0\le\mathcal J_j(q)\le1$
	for $0\le q\le1$. For $j\le k$, set $\mathcal J_j=0$.
	The notation $J_\nu$ is reserved for the Bessel function of the first kind.
	
	\subsection{The differential equation and the endpoint estimates}
	
	For the Jacobi calculation, retain the notation of
	Section~\ref{sec:finite-prefix}:
	\[
	\Delta(q)=1-2\mathcal J_j(q),\qquad
	A=j^2-k^2,\qquad a=j^2-\frac14,\qquad b=\frac{k^2-1/4}{a}.
	\]
	
	\begin{lem}\label{lem:window-ode}
		The function $U(q)=q(1-q)\Delta'(q)$ satisfies
		\begin{equation}\label{eq:window-jacobi-ode}
			U''+QU=0,\qquad Q(q)=\frac{a(q-b)}{q^2(1-q)},\qquad 0<q<1,
		\end{equation}
		with $\Delta(1)=(-1)^{j-k}$ and $U'(1)=-A\Delta(1)$.
		Under the change of variable $T=A(1-q)$, the function
		$v(T)=U(1-T/A)/\Delta(1)$ satisfies
		\begin{equation}\label{eq:window-scaled-ode}
			v''+\left(\frac1{Tq}-\frac{k^2-1/4}{A^2q^2}\right)v=0,
			\qquad q=1-T/A,
		\end{equation}
		with $v(0)=0$ and $v'(0)=1$.
	\end{lem}
	
	\begin{proof}
		The Jacobi derivative formula in the proof of
		Lemma~\ref{lem:fnd-jacobi-probability} gives
		\begin{equation}\label{eq:window-jacobi-derivative}
			\Delta'(q)=-(j+k)q^{k-1/2}P_{j-k-1}^{(2k,1)}(1-2q).
		\end{equation}
		The polynomial $p(q)=P_{j-k-1}^{(2k,1)}(1-2q)$ satisfies
		\[
		q(1-q)p''+[2k+1-(2k+3)q]p'+(j-k-1)(j+k+1)p=0.
		\]
		By \eqref{eq:window-jacobi-derivative}, $U$ is a constant multiple of
		$q^{k+1/2}(1-q)p(q)$. The logarithmic derivative of the factor
		$q^{k+1/2}(1-q)$ is $(k+1/2)/q-1/(1-q)$, so multiplication by
		this factor eliminates the first derivative in the differential equation.
		The coefficient of $U$ in the resulting equation is
		$(j^2-1/4)/(q(1-q))-(k^2-1/4)/(q^2(1-q))$, which is $Q(q)$.
		Thus \eqref{eq:window-jacobi-ode} holds.
		
		Since $U_{j-1}(\cos\theta)=\sum_{\ell=0}^{j-1}e^{i(j-1-2\ell)\theta}$,
		the definition of $\mathcal J_j$ gives $\Delta(1)=(-1)^{j-k}$.
		Using $P_{j-k-1}^{(2k,1)}(-1)=(-1)^{j-k-1}(j-k)$ in
		\eqref{eq:window-jacobi-derivative}, we obtain
		$\Delta'(1)=A\Delta(1)$ and hence $U'(1)=-A\Delta(1)$.
		Finally, substituting $q=1-T/A$ in \eqref{eq:window-jacobi-ode}
		and using $a(1-b)=A$ proves \eqref{eq:window-scaled-ode}.
		The initial conditions follow from $U(1)=0$ and the value of $U'(1)$.
	\end{proof}
	
	\begin{lem}\label{lem:window-bessel}
		Let $T_0>0$, $q_0=1-T_0/A\ge1/2$ and
		$\gamma=(k^2-1/4)/A^2$. If $\gamma T_0/q_0<1$, then
		\begin{equation}\label{eq:window-bessel-bound}
			\left|\frac{\Delta(1-T/A)}{\Delta(1)}-J_0(2\sqrt T)\right|
			\le \frac{2T^{3/2}(A^{-1}+2\gamma)}
			{3q_0^2\sqrt{1-\gamma T_0/q_0}},\qquad 0\le T\le T_0.
		\end{equation}
	\end{lem}
	
	\begin{proof}
		The potential in \eqref{eq:window-scaled-ode} is
		$1/(Tq)-\gamma/q^2>0$. Its derivative is
		$-(1-2T/A)/(T^2q^2)-2\gamma/(Aq^3)\le0$ on $0<T\le T_0$.
		Consequently,
		\[
		\frac{d}{dT}\left(v'^2+\left(\frac1{Tq}-\frac\gamma{q^2}\right)v^2\right)
		=\left(\frac1{Tq}-\frac\gamma{q^2}\right)'v^2\le0.
		\]
		The energy tends to $1$ at $T=0$, since $v(0)=0$ and $v'(0)=1$.
		In particular,
		\begin{equation}\label{eq:window-v-bound}
			|v(T)|\le\sqrt{\frac{T}{1-\gamma T_0/q_0}}.
		\end{equation}
		
		The comparison solution $v_0(T)=\sqrt T J_1(2\sqrt T)$ satisfies
		$v_0''+v_0/T=0$, $v_0(0)=0$, $v_0'(0)=1$ and
		$v_0'(T)=J_0(2\sqrt T)$. For $s>0$, let $u(T,s)$ be the solution of
		$u_{TT}+u/T=0$ with $u(s,s)=0$ and $u_T(s,s)=1$.
		The energy inequality for this equation gives $|u_T(T,s)|\le1$,
		so $|u(T,s)|\le T-s$ for $T\ge s$.
		By variation of constants,
		\begin{equation}\label{eq:window-bessel-integral}
			v(T)-v_0(T)=\int_0^T u(T,s)
			\left(\frac1s-\frac1{s(1-s/A)}+\frac{\gamma}{(1-s/A)^2}\right)v(s)\,ds.
		\end{equation}
		The integral converges at zero by \eqref{eq:window-v-bound}. To justify
		\eqref{eq:window-bessel-integral}, start at $s_0>0$ and let $s_0\downarrow0$.
		The homogeneous term tends to zero by the energy inequality: its
		initial energy is $|(v-v_0)'(s_0)|^2+|(v-v_0)(s_0)|^2/s_0$,
		which tends to zero because both regular solutions have the same
		initial data. The absolute value of the factor
		in parentheses is at most $1/(Aq_0)+\gamma/q_0^2$. Thus
		\eqref{eq:window-v-bound} and \eqref{eq:window-bessel-integral} yield
		\begin{equation}\label{eq:window-energy-comparison}
			\begin{aligned}
				|v'-v_0'|&\le\frac23 BT^{3/2},&
				|v-v_0|&\le\frac4{15}BT^{5/2},&
				B&=\frac{1/(Aq_0)+\gamma/q_0^2}{\sqrt{1-\gamma T_0/q_0}}.
			\end{aligned}
		\end{equation}
		Here the constants $2/3$ and $4/15$ come from integrating
		$\sqrt{s}$ and $(T-s)\sqrt{s}$, respectively.
		
		From the definition of $U$ and \eqref{eq:window-scaled-ode}, we have
		\[
		\frac{d}{dT}\frac{\Delta(1-T/A)}{\Delta(1)}=-\frac{v(T)}{Tq},
		\qquad v''(T)=-\frac{v(T)}{Tq}+\frac{\gamma v(T)}{q^2}.
		\]
		Both $\Delta(1-T/A)/\Delta(1)$ and $v'(T)$ equal $1$ at $T=0$.
		Integrating their derivative difference and applying
		\eqref{eq:window-v-bound}, we obtain
		\[
		\left|\frac{\Delta(1-T/A)}{\Delta(1)}-v'(T)\right|
		\le\frac{2\gamma T^{3/2}}{3q_0^2\sqrt{1-\gamma T_0/q_0}}.
		\]
		Combining this inequality with \eqref{eq:window-energy-comparison}
		and $q_0\le1$ proves \eqref{eq:window-bessel-bound}.
	\end{proof}
	
	For each cell of the driving parameters, we apply
	Lemma~\ref{lem:window-bessel} with $j=n$ and $j=2n-1$, taking $T_0$
	to be an upper bound for $(j^2-k^2)(1-q)$ on the cell.
	When its hypotheses hold, we intersect the bound derived from
	\eqref{eq:window-bessel-bound} with $0\le\mathcal J_j\le1$.
	Otherwise we use only $0\le\mathcal J_j\le1$.
	
	At $q=0$, a finite power series is more convenient.
	
	\begin{lem}\label{lem:window-left-series}
		For $0\le y\le1$,
		\begin{equation}\label{eq:window-left-series}
			\mathcal J_j(y^2)=\sum_{\ell=k}^{j-1}
			\frac{(-1)^{\ell-k}(jy)^{2\ell+1}}
			{(2\ell+1)(\ell+k)!(\ell-k)!}
			\prod_{r=1}^{\ell}\left(1-\frac{r^2}{j^2}\right).
		\end{equation}
		For $y>0$, the ratio of the absolute values of the terms with indices
		$\ell$ and $\ell-1$ is
		\begin{equation}\label{eq:window-left-ratio}
			(jy)^2\frac{2\ell-1}{(2\ell+1)(\ell-k)(\ell+k)}
			\left(1-\frac{\ell^2}{j^2}\right),\qquad k<\ell<j.
		\end{equation}
		If $(jy)^2\le5(2k+1)$, the remainder after the term $\ell=k+32$
		lies between zero and the next signed term. If $j-1\le k+32$,
		the full sum is exact.
	\end{lem}
	
	\begin{proof}
		Expand the Jacobi polynomial in \eqref{eq:window-jacobi-derivative}
		and integrate using $\mathcal J_j(0)=0$. Equivalently, the coefficient
		of $y^{2\ell}$ in $\Lambda_{j-1,k}(y^2)$ is
		$(-1)^{\ell-k}\binom{j+\ell}{2\ell+1}\binom{2\ell}{\ell-k}$.
		Since
		\[
		\frac{(j+\ell)!}{(j-\ell-1)!}
		=j\prod_{r=1}^{\ell}(j^2-r^2),
		\]
		multiplication by $y$ gives \eqref{eq:window-left-series}.
		Cancellation of successive factors gives \eqref{eq:window-left-ratio}.
		For $\ell-k\ge33$, the ratio in \eqref{eq:window-left-ratio} is at most
		$5(2k+1)/[33(2k+33)]<1$. The alternating-series estimate therefore
		bounds the remainder by the first omitted signed term, as asserted.
	\end{proof}
	
	For the quotient $\mathcal J_j(y^2)/(jy d_+(r_h))$, the common zero
	at $y=0$ must be cancelled before interval division. By the definition
	of $q_+$ in Section~\ref{sec:fnd-kernel-envelopes},
	\begin{equation}\label{eq:window-left-density-parameter}
		q_+(r_h)=\frac{\sinh(h/(2n))}{\sqrt{y^2+\sinh^2(h/(2n))}}.
	\end{equation}
	In the density $d_+(r_h)$ of Section~\ref{sec:fnd-kernel-envelopes},
	only the exponential factor vanishes as $y\downarrow0$. Its reciprocal
	combines with the leading power in \eqref{eq:window-left-series} by the identity
	\[
	(jy)^{2k}\exp(2k\operatorname{arctanh}q_+(r_h))
	=[j\sinh(h/(2n))(1+1/q_+(r_h))]^{2k}.
	\]
	The resulting product has a finite limit as $q_+(r_h)\uparrow1$.
	After factoring $(jy)^{2k+1}$ from \eqref{eq:window-left-series},
	all other factors in the normalized quotient are continuous at that
	endpoint. The routine \href{https://github.com/zhangteng2000/zalcman-verification/blob/cd956ec90597b37034a7f7c0fbf17b8cedae2c42/runtime/left_power.py}{\texttt{left\_power.py}} uses this cancellation
	before bounding the quotient.
	
	\subsection{The initial Bessel comparison}
	
	Retain the normalized endpoint function $F_{j,k}$ from
	Section~\ref{sec:finite-prefix}, and recall that
	\begin{equation}\label{eq:window-endpoint-function}
		F_{j,k}(T)=\frac{\Delta'(1-T/A)}{A\Delta(1)},\qquad
		f_0(T)=\frac{J_1(2\sqrt T)}{\sqrt T},\qquad f_0(0)=1.
	\end{equation}
	We prove the bound stated in \eqref{eq:prefix-initial-bessel-bounds}.
	Let $k/A\le\alpha\le1/16$, $1/A\le\beta\le1/5000$, and
	$4\le T_0\le10$. Then
	\begin{equation}\label{eq:window-initial-errors}
		|F_{j,k}-f_0|\le T_0(2\beta+\alpha^2),\qquad
		|F_{j,k}'-f_0'|\le(5+T_0)\beta+4\alpha^2,
		\quad 0\le T\le T_0.
	\end{equation}
	All derivatives in \eqref{eq:window-initial-errors} are with respect to $T$.
	
	It suffices to prove \eqref{eq:window-initial-errors} for
	$\alpha=k/A$ and $\beta=1/A$, since both right-hand sides increase
	with the parameters. With $v,v_0$ as in Lemma~\ref{lem:window-bessel},
	we have $v=T(1-\beta T)F_{j,k}$ and $v_0=Tf_0$.
	Put $q_0=1-\beta T_0$ and $\gamma=\alpha^2-\beta^2/4$.
	The hypotheses give $q_0>99/100$ and
	$\sqrt{1-\gamma T_0/q_0}>49/50$. In \eqref{eq:window-energy-comparison},
	we may use $B\le(\beta+\alpha^2)/(q_0^2\sqrt{1-\gamma T_0/q_0})$.
	
	The disk integral
	$f_0(T)=\pi^{-1}\int_{|z|\le1}\cos(2\sqrt T\,\operatorname{Re}z)\,dA(z)$
	gives $|f_0|\le1$ and $|f_0'|\le1/2$. Indeed, differentiation
	and $|\sin x|\le|x|$ bound $|f_0'|$ by
	$2\pi^{-1}\int_{|z|\le1}(\operatorname{Re}z)^2\,dA(z)=1/2$.
	Dividing the second inequality in \eqref{eq:window-energy-comparison}
	by $Tq$ and using $q\ge q_0$ gives
	\begin{equation}\label{eq:window-initial-function-bound}
		\begin{aligned}
			|F_{j,k}-f_0|
			&\le\frac{\beta T}{q_0}
			+\frac{4T^{3/2}(\beta+\alpha^2)}{15q_0^3\sqrt{1-\gamma T_0/q_0}}\\
			&\le T(2\beta+\alpha^2).
		\end{aligned}
	\end{equation}
	For the second inequality, use $\sqrt{10}<16/5$ and
	$[(99/100)^3(49/50)]^{-1}<135/128$.
	
	Differentiating $v=T(1-\beta T)F_{j,k}$ and $v_0=Tf_0$ yields
	\[
	Tq(F_{j,k}'-f_0')=v'-v_0'-(1-2\beta T)(F_{j,k}-f_0)
	+2\beta T f_0+\beta T^2 f_0'.
	\]
	By \eqref{eq:window-energy-comparison},
	\eqref{eq:window-initial-function-bound} and $|f_0'|\le1/2$,
	\[
	|F_{j,k}'-f_0'|\le
	\frac{(4+T_0/2)\beta+\alpha^2}{q_0}
	+\frac{2\sqrt{T_0}(\beta+\alpha^2)}{3q_0^3\sqrt{1-\gamma T_0/q_0}}.
	\]
	The coefficient of $\alpha^2$ is less than $4$. For the coefficient of
	$\beta$, use $\sqrt{T_0}\le T_0/2$ and $135/128<27/25$.
	The inequalities $400/99<5$ and $50/99+9/25<1$ then give the second
	bound in \eqref{eq:window-initial-errors}. Continuity gives the
	bounds at $T=0$.
	
	The rational error allowances in \href{https://github.com/zhangteng2000/zalcman-verification/blob/cd956ec90597b37034a7f7c0fbf17b8cedae2c42/runtime/jacobi_edge.py}{\texttt{jacobi\_edge.py}} are at least
	\begin{equation}\label{eq:window-stored-initial-errors}
		\begin{aligned}
			&\beta(T_0+5T_0^2/12)+\alpha^2(T_0+2T_0^2),\\
			&\beta(1+13T_0/12+7T_0^2/24)+\alpha^2(1+4T_0+7T_0^2/4),
		\end{aligned}
	\end{equation}
	respectively, by retaining their nonnegative terms through degrees two
	and three. For $T_0\ge4$, the two expressions in
	\eqref{eq:window-stored-initial-errors} dominate the corresponding
	right-hand sides of \eqref{eq:window-initial-errors} (compare the
	coefficients of $\beta$ and $\alpha^2$). Thus the stored allowances
	are sufficient without estimating the truncation of the Jacobi series.
	
	\subsection{Bounded gaps at the right endpoint}
	
	To treat small differences between the degree and order, write
	$d=j-k$; throughout this subsection assume $j\ge j_0\ge400$ and
	$0\le T\le4$. Instead of $f_0$, use the comparison function
	\begin{equation}\label{eq:window-gap-model}
		f_d(T)=e^{-T/(2d)}\sum_{i=0}^{d-1}
		\frac{(-T)^i}{i!(i+1)!}\prod_{r=1}^i\left(1-\frac rd\right).
	\end{equation}
	For $v_d(T)=Tf_d(T)$, the coefficient recurrence of the polynomial in
	\eqref{eq:window-gap-model} gives
	\begin{equation}\label{eq:window-gap-ode}
		v_d''+\left(\frac1T-\frac1{4d^2}\right)v_d=0,
		\qquad v_d(0)=0,\quad v_d'(0)=1.
	\end{equation}
	Indeed, the polynomial factor satisfies $Tp''+(2-T/d)p'+(1-1/d)p=0$,
	which gives \eqref{eq:window-gap-ode} upon multiplying by $Te^{-T/(2d)}$.
	The potential in \eqref{eq:window-gap-ode} is nonnegative and
	nonincreasing for $0<T\le4$, including $d=1$.
	The corresponding energy inequality gives $|v_d'|\le1$ and $|v_d(T)|\le T$.
	For the solution with initial data $(0,1)$ at any $s>0$, the same
	energy inequality bounds its derivative by one in modulus and its
	value by $T-s$ in modulus for $s\le T\le4$.
	
	Recall that $A=d(2j-d)$ and $v=TqF_{j,k}$, where $q=1-T/A$.
	Since $(k^2-1/4)/A^2=1/(4d^2)-1/(2A)+(d^2-1)/(4A^2)$,
	the difference of the potentials in \eqref{eq:window-scaled-ode}
	and \eqref{eq:window-gap-ode} is
	\begin{equation}\label{eq:window-gap-potential-difference}
		\frac1{Aq^2}\left\{\frac32-\frac{T}{2d^2}
		+\frac1A\left(\frac{T^2}{4d^2}-T-\frac{d^2-1}{4}\right)\right\}.
	\end{equation}
	For $j\ge400$, we have $A\ge799$ and $q>99/100$.
	On $0\le T\le4$, the absolute value of $3/2-T/(2d^2)$ is at most $3/2$.
	The absolute value of the expression multiplied by $1/A$ in braces
	is at most $(d^2+15)/(4A)\le1/4$, since
	$A-d^2-15=2d(j-d)-15\ge2(j-1)-15>0$.
	It follows that the absolute value of
	\eqref{eq:window-gap-potential-difference} is at most $9/(5A)$.
	
	For $T>0$, put $\mathcal M(T)=\max_{0\le s\le T}|v(s)|/s$, using the
	continuous value $1$ at $s=0$. Variation of constants for
	\eqref{eq:window-gap-ode}, together with its solution bounds, gives
	\[
	|v(T)-v_d(T)|\le\frac9{5A}\int_0^T(T-s)|v(s)|\,ds
	\le\frac{3T^3}{10A}\mathcal M(T).
	\]
	Taking the maximum after division by $T$ yields
	$\mathcal M(T)\le1+3T^2\mathcal M(T)/(10A)$. Because $24/(5\cdot799)<1/100$,
	we have $\mathcal M(T)\le100/99$. Substitution in the integral inequality
	and its differentiated version gives
	\begin{equation}\label{eq:window-gap-solution-error}
		|v-v_d|\le\frac{10T^3}{33A},\qquad
		|v'-v_d'|\le\frac{10T^2}{11A}.
	\end{equation}
	The integrals are convergent at zero and the common regular initial
	conditions determine the solutions there, including the case $d=1$.
	
	Since $F_{j,k}=v/(Tq)$ and $f_d=v_d/T$, we have
	$F_{j,k}-f_d=(v-v_d)/(Tq)+v_d/(Aq)$. Differentiation gives
	\[
	F_{j,k}'-f_d'=
	\frac{v'-v_d'}{Tq}-\frac{(1-2T/A)(v-v_d)}{T^2q^2}
	+\frac{v_d'}{Aq}+\frac{v_d}{A^2q^2}.
	\]
	Using \eqref{eq:window-gap-solution-error}, $|v_d|\le T$ and
	$|v_d'|\le1$, we obtain
	\begin{equation}\label{eq:window-gap-errors}
		|F_{j,k}-f_d|\le\frac9A,\qquad
		|F_{j,k}'-f_d'|\le\frac6A,\qquad 0\le T\le4.
	\end{equation}
	In fact, the two constants after multiplication by $A$ are at most
	$(4+160/33)100/99<9$ and
	$(40/11+1)100/99+(40/33+4/799)(100/99)^2<6$, respectively.
	The estimates extend continuously to $T=0$.
	
	For $d<40$, the allowances in \href{https://github.com/zhangteng2000/zalcman-verification/blob/cd956ec90597b37034a7f7c0fbf17b8cedae2c42/runtime/right_height.py}{\texttt{right\_height.py}} are at least
	$12(1+d^{-2})/j_0$ and $(3+4d^{-2})/j_0$, respectively, by retaining
	their nonnegative terms of degrees zero and one. Since $A\ge dj_0$,
	the allowances dominate $9/A$ and $6/A$ in \eqref{eq:window-gap-errors}.
	The Taylor coefficient of degree $i$ in \eqref{eq:window-gap-model}
	has absolute value at most $(3/2)^i/i!$: use the coefficient bounds
	$1/i!$ for the polynomial and $(1/2)^i/i!$ for the exponential, and
	apply the binomial formula to their convolution. Thus truncating
	$f_d$ after degree $40$ gives function, derivative and integrated
	errors less than $10^{-14}$ on $[0,4]$. The first omitted term and
	geometric estimates for the three tails give the common upper bound
	$20\cdot6^{41}/41!<10^{-14}$.
	
	For $d\ge40$, use $f_0$ and the allowances in
	\eqref{eq:window-stored-initial-errors} with
	$\alpha=1/80$, $\beta=1/(40j_0)$ and $T_0=4$.
	The parameter bounds follow from $k/(j^2-k^2)\le1/(2d)$ and
	$1/(j^2-k^2)\le1/(dj_0)$. Both the function and derivative allowances
	are increased by $10^{-14}$ to include truncation. Denote the resulting
	function allowance by $\varepsilon$, and put $d_*=\min\{d,40\}$.
	In all denominator estimates we may replace $A$ by its lower bound
	$d_*j_0$. The parity used in $\Delta(1)=(-1)^d$ always refers to the
	actual integer $d$, not to $d_*$.
	
	By \eqref{eq:window-endpoint-function},
	\begin{equation}\label{eq:window-integrated-endpoint}
		\frac{\Delta(1-T/A)}{\Delta(1)}=1-\int_0^T F_{j,k}(s)\,ds.
	\end{equation}
	The integrated polynomial approximation is evaluated on a grid of
	spacing $1/24$; its pointwise error in
	\eqref{eq:window-integrated-endpoint} is at most $T\varepsilon$,
	with an additional allowance of $10^{-14}$ for integration.
	By Lemma~\ref{lem:finite-prefix-disk},
	$|F_{j,k}(T)|\le(1-4/(d_*j_0))^{-1/2}$ on $[0,4]$.
	Consequently the error between the exact integral at a point of the
	cell and at its closest grid point is at most
	$(1-4/(d_*j_0))^{-1/2}/48$.
	
	At $T=4$, let $F_0,F_1,F_2$ be the resulting upper bounds for
	$|F_{j,k}(4)|$, $|F_{j,k}'(4)|$ and
	$|F_{j,k}(4)+4F_{j,k}'(4)|$, respectively. Set $q_*=1-4/A$.
	By $U/\Delta(1)=T(1-T/A)F_{j,k}(T)$, we have
	\begin{equation}\label{eq:window-gap-energy-bound}
		\frac{\sqrt{U'(q_*)^2+Q(q_*)U(q_*)^2}}A
		\le\left\{\left(F_2+\frac{8F_0+16F_1}{d_*j_0}\right)^2
		+4F_0^2\right\}^{1/2}
	\end{equation}
	whenever $Q(q_*)\ge0$. Indeed,
	$|U'(q_*)|/A\le F_2+(8F_0+16F_1)/A$ by differentiation, and
	$Q(q_*)U(q_*)^2/A^2\le4F_0^2$ by \eqref{eq:window-jacobi-ode}.
	
	For $T\ge4$, the monotone energy argument used in the proof of
	\eqref{eq:prefix-right-interior} applies with the initial energy
	\eqref{eq:window-gap-energy-bound} at $q_*$. In the notation of
	\eqref{eq:prefix-integrated-energy},
	$B(q)=A-(k^2-1/4)(1-q)/q$. In particular,
	\[
	\frac{B(q)}A\ge1-\frac{T}{4d_*^2q},\qquad
	\frac{B(q_*)}A\ge1-\frac1{d_*^2(1-4/(d_*j_0))}.
	\]
	Both inequalities follow from $(k^2-1/4)/A^2\le1/(4d^2)$.
	If either is nonpositive, or if $q<1/2$, we use only
	$0\le\mathcal J_j(q)\le1$. Otherwise $Q>0$ and its monotonicity on
	$[q,q_*]$ gives the energy bound throughout that interval.
	For the two relevant indices $j=n,2n-1$, the driving cell determines
	an interval for $T$; for $d<40$, the additional bound $A\le2dj$
	may also be used. This gives the uniform enclosures in
	\href{https://github.com/zhangteng2000/zalcman-verification/blob/cd956ec90597b37034a7f7c0fbf17b8cedae2c42/runtime/right_height.py}{\texttt{right\_height.py}}.
	
	\subsection{Integer evaluation and interpolation}
	
	The tables use either $y$ or $\sqrt{1-y^2}$ as the coordinate.
	The following lemma bounds the rounding and interpolation errors.
	
	\begin{lem}\label{lem:window-integer-table}
		For a fixed $y\in[0,1]$, compute the Fourier coefficients of
		$U_{j-1}(1-y^2+y^2\cos\theta)$ by the Chebyshev recurrence,
		rounding each coefficient after each step to the nearest multiple of
		$B^{-1}$. If the recurrence multipliers are exact, the error in each
		coefficient is at most $j(j+1)/(4B)$.
		
		For $g(\theta)=\cos\theta\,\Lambda_{j-1,k}(\cos^2\theta)$, one has
		\begin{equation}\label{eq:window-bernstein-bound}
			\|g^{(r)}\|_\infty\le(2j-1)^r,\qquad r\ge0.
		\end{equation}
		On the chart $p=\sin\theta$, $|\theta|<\pi/2$, between two consecutive
		nodes of a grid of spacing $1/M$ in $p$, with $|p|\le p_{\max}<1$,
		the function is bounded by the smaller and larger endpoint values
		minus and plus, respectively,
		\begin{equation}\label{eq:window-linear-error}
			\frac{(2j-1)^2}{8M^2(1-p_{\max}^2)}.
		\end{equation}
		For a cubic interpolant at four consecutive nodes, the error on the
		middle interval is at most
		\begin{equation}\label{eq:window-cubic-error}
			\frac{9}{384M^4}\left\|\frac{d^4}{dp^4}g(\arcsin p)\right\|_\infty,
		\end{equation}
		where the norm is taken over the four-node interval.
	\end{lem}
	
	\begin{proof}
		By Lemma~\ref{lem:fnd-jacobi-probability}, the Fourier coefficients of
		$U_{t-1}(1-y^2+y^2\cos\theta)$ are nonnegative, and their sum is $t$,
		the value at $\theta=0$. The Chebyshev recurrence propagates a single
		rounding error through $t-1$ subsequent steps by convolution with
		precisely this coefficient sequence. Its $\ell^1$ norm is $t$, so the
		$\ell^\infty$ error from one step is at most $t/(2B)$.
		Summing over the steps yields the bound $j(j+1)/(4B)$.
		
		The function $g$ is a trigonometric polynomial of degree at most
		$2j-1$. Since $|g(\theta)|=\mathcal J_j(\cos^2\theta)\le1$,
		Bernstein's inequality for trigonometric polynomials
		\cite[p.~1181]{QZ19}, iterated for successive derivatives, gives
		\eqref{eq:window-bernstein-bound}.
		For two nodes in the $p$ coordinate, the distance between their angles
		is at most $1/(M\sqrt{1-p_{\max}^2})$. The linear interpolation error
		in the angle is at most the squared angular distance multiplied by
		$\|g''\|_\infty/8$, and the linear interpolant lies between its endpoint
		values. This proves \eqref{eq:window-linear-error}, without assuming
		that the angular interpolant is linear in $p$.
		
		For four equally spaced nodes, the absolute value of the product of
		the four nodal distances on their middle interval is at most $9/(16M^4)$.
		The cubic interpolation remainder formula therefore gives
		\eqref{eq:window-cubic-error}.
	\end{proof}
	
	The chain rule and \eqref{eq:window-bernstein-bound} give
	\begin{equation}\label{eq:window-chart-derivative}
		\begin{aligned}
			\left\|\frac{d^4}{dp^4}g(\arcsin p)\right\|_\infty
			\le{}&\kappa_1^4(2j-1)^4+6\kappa_1^2\kappa_2(2j-1)^3\\
			&+(3\kappa_2^2+4\kappa_1\kappa_3)(2j-1)^2+\kappa_4(2j-1),
		\end{aligned}
	\end{equation}
	where $\kappa_i$ bounds the absolute value of the $i$th derivative of
	$\arcsin p$ on the coordinate interval. The turning tables use
	$(\kappa_1,\kappa_2,\kappa_3,\kappa_4)=(8/5,3,18,190)$ on $|p|<3/4$, or
	$(5/4,2,6,33)$ on $|p|<3/5$.
	The four derivatives have absolute values bounded, respectively, by
	\[
	(1-p^2)^{-1/2},\quad |p|(1-p^2)^{-3/2},\quad
	(1+2p^2)(1-p^2)^{-5/2},\quad
	3|p|(3+2p^2)(1-p^2)^{-7/2}.
	\]
	They increase with $|p|$, so the chart constants can be checked at
	its endpoint by squaring positive rational inequalities.
	
	For four successive tabulated values $a,b,c,d$, the cubic interpolant
	on the middle interval has Bernstein coefficients
	\begin{equation}\label{eq:window-cubic-bernstein}
		b,\quad\frac{-2a+15b+6c-d}{18},\quad
		\frac{-a+6b+15c-2d}{18},\quad c.
	\end{equation}
	The Bernstein basis is nonnegative and sums to one, so the minimum
	and maximum of \eqref{eq:window-cubic-bernstein} bound the interpolant.
	In the middle interval, the two exterior Lagrange weights are
	nonpositive and the sum of their absolute values is at most $1/8$.
	The sum of the absolute values of all four weights is therefore at
	most $5/4<4/3$. The tables use the conservative factor $4/3$ to
	bound the effect of errors in the four tabulated values.
	
	For a cyclic Fourier recurrence, each exact coefficient is the sum
	of the ordinary Fourier coefficients in the corresponding residue
	class. For a positive integer $H$, positivity of the Laurent
	coefficients gives
	\begin{equation}\label{eq:window-fourier-tail}
		\sum_{|r|\ge H}\Lambda_{j-1,r}(y^2)
		\le2j\exp\{2j\operatorname{arsinh}(|y|\sinh(1/2))-H\},
	\end{equation}
	where $\Lambda_{j-1,-r}=\Lambda_{j-1,r}$. Indeed, the positive-index
	sum is bounded by evaluating the Laurent polynomial at $e$ and
	multiplying by $e^{-H}$. Its value is
	$U_{j-1}(\cosh(2\operatorname{arsinh}(|y|\sinh(1/2))))$.
	For $t\ge0$, $U_{j-1}(\cosh t)\le je^{(j-1)t}$ by the formula for
	the sum of its exponentials. Evaluation at $e^{-1}$ gives the analogous
	bound on the negative-index sum, proving \eqref{eq:window-fourier-tail}.
	Since $2\operatorname{arsinh}(|y|\sinh(1/2))\le21|y|/20$,
	the periods used in the \href{https://github.com/zhangteng2000/zalcman-verification/blob/cd956ec90597b37034a7f7c0fbf17b8cedae2c42/runtime/turn_ordinate_table.py#L70}{ordinate table} and the \href{https://github.com/zhangteng2000/zalcman-verification/blob/cd956ec90597b37034a7f7c0fbf17b8cedae2c42/runtime/full_turn_table.py#L64}{full turning table} bound the total aliasing
	error by $10^{-12}$. The rounding bound in
	Lemma~\ref{lem:window-integer-table} holds on a cyclic group as well,
	because the propagated coefficients remain nonnegative with the
	same sum. The integer recurrence is performed only after checking
	that its products and sums fit in the signed 64-bit range.
	
	The near-end linear table uses $M=32768$, $B=2^{34}$, and the turning
	cubic tables use $M=8192$, $B=2^{31}$ in
	Lemma~\ref{lem:window-integer-table}. The tables distinguish the parity
	of $n$ and, where required, of $k$. In a bin containing $k\ge j$,
	the lower bound is zero, since the kernel vanishes for those indices.
	The coordinate intervals for a query are enlarged to contain the
	interpolation nodes. A bin without tabulated coefficients may be
	assigned upper bound zero only when the kernel vanishes identically.
	
	For the far table, with $193\le k<j\le2097$, we improve the derivative
	bound as follows. Let $P$ be the degree-$575$ Fej\'er mean of
	$\tfrac12\operatorname{sgn}(\cos\theta)$. For $|\cos\theta|\le1/16$,
	evaluation at $e$ or $e^{-1}$, as in the proof of
	\eqref{eq:window-fourier-tail}, gives the individual coefficient bound
	\[
	|g(\theta)|\le2097\exp\{(11/10)2097/16-193\}<10^{-12}.
	\]
	Outside $|\cos\theta|\le1/16$, the angular distance to a sign change
	is at least $\arcsin(1/16)$. The normalized Fej\'er-kernel mass outside
	this distance is at most $64/[3(575+1)]$ (integrate the bound
	$[576\sin^2(t/2)]^{-1}$ with measure $dt/(2\pi)$).
	As $g$ has the same sign as $\cos\theta$ and $|g|\le1$, this proves
	$\|g-P\|_\infty\le1/2+64/[3(575+1)]$. Applying Bernstein's inequality
	to $g-P$ and $P$ separately yields
	\begin{equation}\label{eq:window-far-derivatives}
		\|g^{(r)}\|_\infty\le
		\left(\frac12+\frac{64}{3(575+1)}\right)(2j-1)^r+\frac{575^r}{2}.
	\end{equation}
	In the better of the two coordinate charts we have
	$|p|\le1/\sqrt2+2/8192<0.708$. The corresponding chart constants are
	$(10/7,11/5,13,120)$. In the chain rule leading to
	\eqref{eq:window-chart-derivative}, use
	\eqref{eq:window-far-derivatives} in place of
	\eqref{eq:window-bernstein-bound}, and apply
	\eqref{eq:window-cubic-error}. This gives the error allowance in
	\href{https://github.com/zhangteng2000/zalcman-verification/blob/cd956ec90597b37034a7f7c0fbf17b8cedae2c42/runtime/angular_interpolation.py}{\texttt{angular\_interpolation.py}}.
	
	The far tables also use a lower bound for $n\sqrt{1-y^2}$ and,
	for $240\le n\le575$, a bin containing $n$. An interpolation interval
	is assigned to a bin according to an upper bound for this distance.
	A query with a known lower bound on the distance must therefore
	include every bin whose upper endpoint is at least that lower bound.
	If every tabulated upper bound is the raw interpolant bound plus
	the same rounding and interpolation allowance $E_*$, one may replace
	$E_*$ by a smaller valid allowance for degrees at most $2N_1-1$ when
	$n\le N_1$. Explicitly, subtract $E_*$ from the maximum over the
	queried bins and add the valid allowance for degrees at most $2N_1-1$.
	The operation remains valid if the maximum includes larger degrees
	or another coordinate chart, provided that the replacement allowance
	is valid in the chart used for the actual point. The routines
	\href{https://github.com/zhangteng2000/zalcman-verification/blob/cd956ec90597b37034a7f7c0fbf17b8cedae2c42/runtime/far_transition_table.py}{\texttt{far\_transition\_table.py}} and \href{https://github.com/zhangteng2000/zalcman-verification/blob/cd956ec90597b37034a7f7c0fbf17b8cedae2c42/runtime/round2_far_table.py}{\texttt{round2\_far\_table.py}}
	use this rule.
	
	For $k\le256$, the auxiliary tables \href{https://github.com/zhangteng2000/zalcman-verification/blob/cd956ec90597b37034a7f7c0fbf17b8cedae2c42/runtime/physical_left.py}{\texttt{physical\_left.py}} and
	\href{https://github.com/zhangteng2000/zalcman-verification/blob/cd956ec90597b37034a7f7c0fbf17b8cedae2c42/runtime/extended_left.py}{\texttt{extended\_left.py}} use the exact Fourier integral in the
	parameters $s=jy$ and $d=y^2$. For this integral only, write
	$H_d(v)=\int_0^1(1-dv^2t^2)^{-1/2}\,dt$, or equivalently
	$H_d(v)=\arcsin(\sqrt d\,v)/(\sqrt d\,v)$, with the value one at zero.
	Then
	\begin{equation}\label{eq:window-left-fourier-integral}
		\mathcal J_j(y^2)=\frac1{2\pi}\int_0^\pi
		\frac{\sin(2s\sin(\theta/2)H_d(\sin(\theta/2)))\cos(k\theta)}
		{\sin(\theta/2)\sqrt{1-d\sin^2(\theta/2)}}\,d\theta.
	\end{equation}
	Indeed, $1-y^2+y^2\cos\theta=\cos(2\arcsin(y\sin(\theta/2)))$.
	Substitute $U_{j-1}(\cos\phi)=\sin(j\phi)/\sin\phi$ in its Fourier
	integral and multiply by $y$.
	On $0\le d\le d_*<1$, differentiating the integral in
	\eqref{eq:window-left-fourier-integral} with respect to $s$ and $d$
	gives the bounds
	\begin{equation}\label{eq:window-left-integral-derivatives}
		|\partial_s\mathcal J_j|\le\frac1{1-d_*},\qquad
		|\partial_d\mathcal J_j|\le\frac{s/6+1/4}{(1-d_*)^2}.
	\end{equation}
	Here the notation means derivatives of the integral as a function of
	its two independent parameters. For $0\le v\le1$, use
	$H_d(v)\le(1-d_*)^{-1/2}$ and
	$\partial_d H_d(v)\le v^2/[6(1-d_*)^{3/2}]$; both follow directly
	from its defining integral. For the derivative of the denominator,
	use $v\le1$. Integration over $[0,\pi]$ gives
	\eqref{eq:window-left-integral-derivatives}.
	
	The left-end tables use the midpoint Fourier rule with $512$ and
	$1024$ nodes, respectively. For a $2\pi$-periodic analytic function bounded by $M_0$ on
	$|\operatorname{Im}\theta|\le1$, its Fourier coefficients have modulus
	at most $M_0e^{-|k|}$, by shifting the contour in their defining integrals.
	The error of the normalized $m$-node periodic midpoint rule is therefore
	at most $2M_0/(e^m-1)$ by discrete Fourier orthogonality.
	The integrand in \eqref{eq:window-left-fourier-integral} is even and
	$2\pi$-periodic, with a removable singularity at $\theta=0$. For the
	left-end parameters in use, its analytic extension to the strip follows
	from $d\cosh^2(1/2)<1$ and the power series for $H_d$.
	The corresponding rule on $[0,\pi]$ follows by reflection and the
	factor in front of the integral. To the quadrature error we add the
	parameter-grid errors from \eqref{eq:window-left-integral-derivatives},
	the error of the finite sine rotations, and the error of the integer
	weights. The matrix products are evaluated in binary64 only when the
	operands are exactly representable integers and the sum of the absolute
	integer products is less than $2^{53}$; under this condition every
	product and partial sum is exact. The Bessel table is obtained from
	the Fourier integral for $J_k$ and uses $|J_k''|\le1$, which follows
	by twice differentiating the integral, to bound linear interpolation.
	
	\paragraph{Precision of the trigonometric evaluations.}
	The routines for the two left-end tables and the Bessel table use
	$64$ significant decimal digits. The error of the stored value of $\pi$
	is less than $10^{-58}$, by the alternating arctangent series applied
	to $\pi=16\arctan(1/5)-4\arctan(1/239)$. After argument reduction,
	the sine and cosine series are truncated after degrees $89$ and $88$,
	respectively. Their absolute remainders are bounded by
	$(22/7)^{90}/90!<10^{-90}$. The arguments before reduction have
	absolute value less than $1000$. On the reduced interval $[-\pi,\pi]$,
	each Taylor term has absolute value less than $6$ and the sum of the
	absolute values is less than $24$. After the first step, the absolute
	multipliers in the term recurrences are less than one. Propagating the
	rounding and argument-reduction errors in the recurrences gives the
	error bound $10^{-52}$ for the computed sine or cosine.
	
	In the left-end tables every quadrature divisor $v=\sin(\theta/2)$
	exceeds $10^{-3}$, and $1-dv^2\ge17/25$. The cosine recurrences
	have at most $256$ steps, with rotation matrices of operator norm
	at most $1+2\cdot10^{-52}$. Propagating the trigonometric errors
	through the recurrences and the denominators gives an error less
	than $10^{-44}$ in each weight. The tail of the $64$-term arcsine
	series is at most $(8/25)^{65}/(1-8/25)<10^{-31}$, since its
	coefficient recurrence is contractive. The error in the angle
	computed from the series is less than $3\cdot10^{-32}$ apart from
	its explicit integer quantization. There are fewer than $11000$
	rotation steps, and the sum of the absolute values of the weights
	is less than $6$. Thus the total contribution from the errors of
	weight and angle evaluation is less than $10^{-25}$; the additional
	allowance $10^{-20}$ in the two generators dominates this contribution.
	For the Bessel table, no arcsine truncation is needed, and the
	corresponding error is less than $10^{-40}$, below its allowance
	$10^{-30}$.
	
	For the analytic-strip quadrature error, the bounds
	$\sinh(1/2)<261/500$, $\cosh(1/2)<141/125$ and $\sinh1<147/125$
	follow from their positive Taylor series with bounded remainders.
	The strip exponents for the two left-end tables and the Bessel table
	are bounded by $330$, $700$ and $220$, respectively; the corresponding
	quadrature sizes are $512$, $1024$ and $512$. The supplementary
	program \href{https://github.com/zhangteng2000/zalcman-verification/blob/cd956ec90597b37034a7f7c0fbf17b8cedae2c42/checks/finite_phase_check_kernel_constants.py}{\texttt{finite\_\allowbreak phase\_\allowbreak check\_\allowbreak kernel\_\allowbreak constants.py}}
	checks the rational inequalities for the three strip exponents and the
	three derivative-chart bounds used in \eqref{eq:window-chart-derivative}.
	
	\subsection{Using the same measure in several tables}
	
	The next lemma provides simultaneous constraints for two partitions of
	one measure, rather than independent estimates for each partition.
	
	\begin{lem}\label{lem:window-common-measure}
		Let $\nu$ be a finite positive measure and let $(F_i)$ and $(E_j)$ be
		two finite measurable partitions of its support. Let $H$ be measurable,
		and put $x_i=\nu(F_i)$, $y_i=\nu(F_i\setminus H)$ and
		$z_j=\nu(E_j\cap H)$. For each $i$, let $I_i$ contain every index $j$
		such that $F_i\cap E_j\cap H\ne\varnothing$. Then
		\begin{equation}\label{eq:window-common-masses}
			y_i\le x_i\le y_i+\sum_{j\in I_i}z_j,\qquad
			\sum_i x_i=\sum_i y_i+\sum_j z_j.
		\end{equation}
		If $I$ contains every index $i$ for which $F_i\cap E_j\cap H\ne\varnothing$
		for some $j\in J$, then
		\begin{equation}\label{eq:window-common-incidence}
			\sum_{j\in J}z_j\le\sum_{i\in I}(x_i-y_i).
		\end{equation}
	\end{lem}
	
	\begin{proof}
		Since $(E_j)$ is a partition,
		$x_i-y_i=\sum_{j\in I_i}\nu(F_i\cap E_j\cap H)\le\sum_{j\in I_i}z_j$.
		Summation over $i$ gives the equality in \eqref{eq:window-common-masses}.
		Also $\bigcup_{j\in J}(E_j\cap H)\subset\bigcup_{i\in I}(F_i\cap H)$.
		Taking measures proves \eqref{eq:window-common-incidence}.
	\end{proof}
	
	In \href{https://github.com/zhangteng2000/zalcman-verification/blob/cd956ec90597b37034a7f7c0fbf17b8cedae2c42/runtime/physical_glue.py}{\texttt{physical\_glue.py}}, the measure in
	Lemma~\ref{lem:window-common-measure} is the common positive measure
	weighted by the radial density $d_+(r_h)$, with the normalization
	specified in Section~\ref{sec:fnd-kernel-envelopes}. Its finiteness
	follows from \eqref{eq:overview-radial-energy}. The measurable set is
	$H=\{(k,y):(1-y^2)/\sinh^2(h/(2n))\le360\}$.
	The cells $F_i$ use the coordinates $(k,kq_+(r_h))$, while $E_j$
	use the near-end coordinate and the parity of $k$.
	Writing $J=(1-y^2)/\sinh^2(h/(2n))$ as in
	Lemma~\ref{lem:fnd-physical-density}, \eqref{eq:window-left-density-parameter}
	gives $q_+(r_h)=\tau_h/\sqrt{1-J\tau_h^2}$. For $N\le n\le N_1$,
	we therefore have
	\begin{equation}\label{eq:window-common-parameter-bounds}
		\frac h{2N_1}\left(1-\frac{h^2}{12N_1^2}\right)
		\le q_+(r_h)\le\frac{h/(2N)}{\sqrt{1-Jh^2/(4N^2)}},
	\end{equation}
	when the radicand on the right is positive. For the lower bound use
	$q_+(r_h)\ge\tau_h\ge\tanh(h/(2N_1))$ and
	$\tanh z\ge z-z^3/3$. For the upper bound use $\tau_h\le h/(2N)$
	and the monotonicity of $t/\sqrt{1-Jt^2}$.
	If $N_1=\infty$, the lower bound is zero; if the radicand in
	\eqref{eq:window-common-parameter-bounds} is nonpositive, only the
	upper bound $q_+(r_h)\le1$ is used. The order and parity restrictions,
	together with \eqref{eq:window-common-parameter-bounds}, determine
	which pairs of cells can intersect. Boundary points are assigned to a
	single cell, and every estimate is valid on its closure.
	Equations \eqref{eq:window-common-masses} and
	\eqref{eq:window-common-incidence} give the four
	\href{https://github.com/zhangteng2000/zalcman-verification/blob/cd956ec90597b37034a7f7c0fbf17b8cedae2c42/runtime/physical_glue.py#L33}{\texttt{same-physical}} families of constraints.
	
	Finally, let $F$ be a cell, let $d\nu$ denote the common positive
	measure before weighting by $d_+(r_h)$, and suppose $F$ has weighted
	mass $m=\int_F d_+(r_h)\,d\nu$. If two kernels $p,q$ satisfy
	$\ell\le p/d_+(r_h)$ and $q/d_+(r_h)\le r$ throughout $F$ where $d_+(r_h)>0$, with the corresponding
	pointwise inequalities at its zeros, then
	$\int_F p\,d\nu\ge\ell m$ and $\int_F q\,d\nu\le rm$.
	More precisely, if $F$ is partitioned into subcells $F_i$ on which
	the two bounds are $\ell_i$ and $r_i$, respectively, then for every
	$c>0$,
	\begin{equation}\label{eq:window-common-dual}
		\int_F(q/c-p)\,d\nu\le
		m\max_i\{r_i/c-\ell_i\}.
	\end{equation}
	Indeed, integrate the pointwise upper bound $r_i/c-\ell_i$ against
	the weighted measure on each subcell, and sum over the partition.
	In \href{https://github.com/zhangteng2000/zalcman-verification/blob/cd956ec90597b37034a7f7c0fbf17b8cedae2c42/runtime/turn_ordinates.py#L124}{\texttt{turning-grid-dual}}, the coefficient of $m$ in
	\eqref{eq:window-common-dual} is computed from bounds for the two
	kernels on the same subcells. Taking intersections of the valid
	Bessel, power-series, differential-equation and interpolation bounds
	at each point preserves the inequalities before integration.

	\section{Arithmetic of the matrix inputs}
	\label{sec:matrix-input-arithmetic}
	
	Lemma~\ref{lem:residual-matrix-test} gives a spectral comparison for
	an exact matrix. To apply the lemma to a computed matrix, we must bound
	both the error in constructing its entries and the error in evaluating
	the factorization residual. We treat the two errors separately.
	
	A floating-point multiplier or factorization entry chosen by a numerical
	search is interpreted as the exact dyadic rational represented by that
	entry. Throughout this appendix, a hat denotes a computed binary value.
	Unless otherwise specified, the interval calculations use binary64
	arithmetic rounded to nearest, followed by rounding each endpoint to
	the next representable number in the required direction. Integer
	coefficients are computed without a bound on their word length. All
	sums are finite, and division is allowed only if the denominator
	interval excludes zero.
	
	\subsection{Outward reconstruction}
	
	The independent reconstruction starts from the defining formulas for the
	rational weights, discrete orthogonal polynomials, stationary
	projections, and coefficient tensors. Each rational constant is enclosed
	by comparing its binary approximation with the exact rational value;
	square roots are enclosed by squaring their interval endpoints. A
	contraction is evaluated as a finite sum of interval products. An
	ordinary floating-point matrix product provides only the approximation
	whose error is to be bounded. The input interval for a decimal mesh node
	contains both its exact rational value and its binary representation.
	
	Table~\ref{tab:matrix-reconstruction} gives the checked parameter ranges.
	The error bounds refer to individual entries in the first four rows and
	to the maximum absolute row sum in the last row.
	\begin{table}[H]
		\centering
		\caption{Input errors in the independent matrix reconstruction.}
		\label{tab:matrix-reconstruction}
		\begin{tabular}{@{}p{0.38\textwidth}p{0.38\textwidth}r@{}}
			\toprule
			Input & Checked domain & Error bound\\
			\midrule
			Quadratic and cubic fractional-prefix tensors
			& $3\le j\le50$ at 54 nodes; 40 additional nodes at $3\le j\le13$;
			$51\le j\le143$ at the seven basic nodes
			& $10^{-12}$\\
			Fourth-degree fractional-prefix tensors
			& $3\le j\le29$ at 54 nodes; the same additional nodes
			& $10^{-12}$\\
			Stationary coefficient tensors of degrees two, three and four
			& $7\le n\le17$
			& $10^{-12}$\\
			Additional cubic and quartic forms for the tilted prefix
			& $4\le j\le9$, $k\in\{j-1,j,j+1\}$, at all 94 nodes
			& $10^{-12}$\\
			Translated support forms
			& 4,758 forms at the 148 parameter choices used in the certificates
			& $10^{-9}$\\
			\bottomrule
		\end{tabular}
	\end{table}
	The largest entry error in the first four rows is less than
	$1.87\cdot10^{-13}$, and the largest row-sum error in the last row is less
	than $3.36\cdot10^{-12}$. We use the larger bounds in
	Table~\ref{tab:matrix-reconstruction} in subsequent error estimates.
	
	\subsection{Rounding errors and spectral comparisons}
	\label{sec:matrix-residual-arithmetic}
	
	Put $u=2^{-53}$ and $\gamma_h=hu/(1-hu)$ for integers $h\ge0$ with
	$hu<1$. In the absence of overflow and underflow, a rounded elementary
	operation differs from its exact value by a relative factor $1+\delta$,
	where $|\delta|\le u$ \cite[Chapter~2]{Hig02}. The product estimate
	$|(1+\delta_1)\cdots(1+\delta_h)-1|\le\gamma_h$
	\cite[Lemma~3.1]{Hig02} implies that a dot product of length
	$d$ satisfies
	\begin{equation}\label{eq:arith-dot-product}
		\left|\widehat{\sum_{i=1}^{d}x_iy_i}-\sum_{i=1}^{d}x_iy_i\right|
		\le\gamma_{2d}\sum_{i=1}^{d}|x_iy_i|.
	\end{equation}
	Indeed, each summand is affected by at most $2d$ rounding factors.
	The absolute sum on the right of \eqref{eq:arith-dot-product} bounds
	the error independently of the order of summation. For complex products,
	we apply \eqref{eq:arith-dot-product} to the real and imaginary parts.
	When a sequence of operations involves subnormal numbers, we also
	include an absolute rounding allowance.
	
	In the convolution calculations, the positive kernel masses are below
	$100$, the largest power is $32$, and the matrix summations have length
	less than $1200$. The dyadic witnesses have modulus less than $10^9$
	and occur at most quadratically. The absolute-product envelopes for the
	convolutions and the shorter signed-kernel expansions are bounded by
	$10^{100}$. The absolute allowances assigned to the calculations
	include the propagated subnormal rounding errors.
	
	The spectral comparisons do not require an error estimate for an
	eigensolver. Let $A$ be a real symmetric matrix of order $d$. For any
	real $v$ and any real matrix $L$ of suitable size, we have
	\begin{equation}\label{eq:arith-residual-principle}
		\lambda_{\max}(A)\le v+\|vI-A-LL^{\mathsf T}\|
		\le v+d\max_{i,j}|(vI-A-LL^{\mathsf T})_{ij}|.
	\end{equation}
	The first inequality follows from $LL^{\mathsf T}\ge0$; the second
	uses the bound by the largest absolute row sum. The numerical search
	supplies $v$ and $L$ as exact dyadic witnesses. We verify
	\eqref{eq:arith-residual-principle} with an upper bound for the residual
	that includes every relevant rounding error. For a test with a prescribed
	positive margin we use Lemma~\ref{lem:residual-matrix-test} instead.
	
	We first consider the normalized spectral comparison. The input matrix
	is symmetrized and divided by
	$w=\max\{\max_{i,j}|A_{ij}|,10^{-240}\}$. Let $v$ be the proposed
	upper eigenvalue of the normalized matrix, $S$ the computed value of
	$vI-A/w$, and $L$ the proposed factor. Write
	$P=\widehat{LL^{\mathsf T}}$ and let $R$ be the computed maximum entry
	modulus of $S-P$. The routine returns the rounded value of
	\begin{equation}\label{eq:arith-normalized-residual}
		w\bigl(v+d(R+32du(2+v))\bigr).
	\end{equation}
	All retained orders satisfy $2\le d\le2000$. The normalized entries
	have modulus at most one, and successful factorization of the first
	diagonal entry gives $v\ge-1$. If $v\ge2d$ or $R\ge4$, the returned
	value is larger than the Gershgorin upper bound $dw$, even after rounding.
	We may therefore assume that $-1\le v<2d$ and $0\le R<4$.
	
	For a diagonal dot product, \eqref{eq:arith-dot-product} gives
	$\sum_kL_{ik}^2\le P_{ii}/(1-\gamma_{2d})$.
	The definitions of $S,P,R$ give
	$P_{ii}\le4.000001(2+v)$ in this remaining case.
	Cauchy's inequality therefore bounds the absolute product sum in
	every entry by $4.000001(2+v)/(1-\gamma_{2d})$.
	Applying \eqref{eq:arith-dot-product} to $LL^{\mathsf T}$ and allowing
	for both subtractions in the residual bounds the corresponding
	entry errors by $(8.001d+6.002)u(2+v)$.
	Symmetrization and normalization contribute at most
	$2.001u(2+v)$ per entry after division by $w$.
	The rounding in the positive residual addition, its multiplication
	by $d$, the addition of $v$, and the final scaling is also included
	in the following weaker bound for the total possible shortfall:
	\begin{equation}\label{eq:arith-normalized-shortfall}
		(9d^2+32d+4)u(2+v)w<32d^2u(2+v)w.
	\end{equation}
	The strict inequality in \eqref{eq:arith-normalized-shortfall} holds for
	every $d\ge2$. The remaining margin covers the evaluation of the
	allowance itself and the subnormal terms, since $w\ge10^{-240}$.
	Consequently \eqref{eq:arith-normalized-residual} bounds
	$\lambda_{\max}(A)$ by \eqref{eq:arith-residual-principle}, regardless
	of the accuracy of the proposed eigenvalue.
	
	The unnormalized comparison for the sphere and fractional-prefix forms
	checks $|A_{ij}|<50$ and $|P_{ij}|<50$ and returns the rounded value of
	\begin{equation}\label{eq:arith-unnormalized-residual}
		v+d(R+2\cdot10^{-12}).
	\end{equation}
	Its first diagonal factorization implies $v>-50$.
	If $v\ge50d$ or $R\ge100$, the returned value already exceeds the
	Gershgorin bound $50d$ for $d\ge2$.
	Otherwise $|v|<50d$ and $R<100$.
	The absolute product sum is at most $50/(1-\gamma_{2d})$.
	Using \eqref{eq:arith-dot-product} and allowing for the final scalar
	operations gives the following bound for the possible shortfall per
	entry:
	\begin{equation}\label{eq:arith-unnormalized-error}
		(152d+600)u.
	\end{equation}
	For $d\le51$ this is below $10^{-12}$, so the routine's
	$2\cdot10^{-12}$ term suffices. The extended basic continuation uses
	$4\cdot10^{-12}$ instead: for $d\le144$,
	$(152d+600)u<2.5\cdot10^{-12}<4\cdot10^{-12}$.
	For $d\le527$, multiplying \eqref{eq:arith-unnormalized-error} by $d$
	gives a total shortfall below $5\cdot10^{-9}$. We use the larger
	allowance $3\cdot10^{-8}$ for the residual comparison of the sphere
	matrices.
	
	The remaining norm comparisons use the largest computed diagonal
	entry of $P$ to add a positive multiple of
	$du(1+\max_iP_{ii}+|v|)$ per entry.
	By \eqref{eq:arith-dot-product} and Cauchy--Schwarz,
	$\sum_k|L_{ik}L_{jk}|\le\max_iP_{ii}/(1-\gamma_{2d})$.
	If $R\le2(1+\max_iP_{ii}+|v|)$, the coefficients in the allowance,
	which are at least sixteen, cover
	the product, symmetrization, diagonal subtraction, residual
	subtraction and final scalar rounding.
	If $R>2(1+\max_iP_{ii}+|v|)$, the proposed positive bound is at least
	$(d-1/2)R$ before rounding; the final inflation by at least
	$1.000001$ covers the additional terms proportional to $uR$.
	The comparisons which instead test positivity with a fixed margin
	require the entire residual radius to be smaller than the prescribed margin.
	In such tests $R<1$, so the bound for
	$R\le2(1+\max_iP_{ii}+|v|)$ applies. We bound the errors in constructing the input matrices separately. Thus every spectral comparison
	uses either \eqref{eq:arith-residual-principle} or the positive-margin
	test of Lemma~\ref{lem:residual-matrix-test}.
	
	\subsection{Products and polynomial corrections}
	
	We now apply the entrywise bounds of Table~\ref{tab:matrix-reconstruction}
	to the coefficient tensors. For any two real matrices $M,\widehat M$,
	\begin{equation}\label{eq:arith-gram-perturbation}
		\|MM^{\mathsf T}-\widehat M\widehat M^{\mathsf T}\|
		\le 2\|\widehat M\|_F\|M-\widehat M\|_F+\|M-\widehat M\|_F^2.
	\end{equation}
	To obtain \eqref{eq:arith-gram-perturbation}, expand $M=\widehat M+
	(M-\widehat M)$ and use $\|M\|\le\|M\|_F$. For a cubic tensor of side
	length $j\le143$, an entry error at most $\delta=10^{-12}$ gives
	Frobenius error at most $j^{3/2}\delta$. The squared-norm calculation has
	at most $143^3$ nonnegative summands. By \eqref{eq:arith-dot-product},
	a returned norm below $2$ certifies a norm below $2.001$.
	Applying \eqref{eq:arith-gram-perturbation} to a matricization of the
	cubic tensor and using \eqref{eq:arith-dot-product} for its Gram
	product bounds the total operator error by
	\begin{equation}\label{eq:arith-cubic-gram-error}
		4.002j^{3/2}\delta+j^3\delta^2
		+j\gamma_{2j^2}(2.001)^2<10^{-8}.
	\end{equation}
	The cubic comparison includes the larger allowance $2\cdot10^{-6}$.
	For a quadratic matrix, the input operator error is at most
	$j\delta\le1.43\cdot10^{-10}$, smaller than the allowance
	$2\cdot10^{-7}$.
	
	The redistributed cubic tensor is obtained by adding
	$(2W-W_{231}-W_{312})/3$ to the original tensor, where $W$ is a fixed
	dyadic tensor with $|W_{ijk}|<5$ and the subscripts denote permutations
	of the tensor indices. Its contraction on $x^{\otimes3}$ is zero for
	every $x$. The dyadic additions are exact, and the last division and
	addition increase the entry error by less than $2\cdot10^{-15}$. The
	positive squared-norm comparison gives a norm below $3.001$.
	Replacing $2.001$ by $3.001$ and $\delta$ by
	$10^{-12}+2\cdot10^{-15}$ in \eqref{eq:arith-cubic-gram-error} shows that
	the larger allowance $4\cdot10^{-6}$ suffices.
	
	A fourth-degree tensor of side length $j\le29$ has Frobenius input
	error at most $j^2\delta<9\cdot10^{-10}$.
	Every matricization has the same Frobenius norm. The additional $2\cdot10^{-5}$ in its norm bound covers the input
	error and the rounding errors after the squared-norm comparison.
	
	In the two-degree block comparison, the block size is at most
	$j^2+j\le506$. Its lower-right block is
	$\lambda I-A-h(M\otimes I+I\otimes M)/2$, with $0\le h\le3/2$.
	The input error is below $3\cdot10^{-12}$ per entry, including the
	off-diagonal cubic block. Its operator norm is therefore below
	$2\cdot10^{-9}$. The proposed upper-left block is treated as a free
	rational witness. The residual check is performed after subtracting $10^{-5}I$ from
	the computed block. Its error is below $2\cdot10^{-7}$. Since
	$2\cdot10^{-7}+2\cdot10^{-9}<10^{-5}$,
	Lemma~\ref{lem:residual-matrix-test} guarantees positivity of the exact
	block. The later scalar upper bound includes its own
	$2\cdot10^{-6}$ allowance.
	
	For the sphere certificates of Lemma~\ref{lem:sphere-matrix-certificate},
	the symmetrization and tensor corrections vanish as polynomial
	identities. The entries of the free witness are dyadic and have
	modulus below eight. At a node $s$, the routine
	\href{https://github.com/zhangteng2000/zalcman-verification/blob/cd956ec90597b37034a7f7c0fbf17b8cedae2c42/runtime/round2_prefix_gram.py#L54}{\texttt{round2\_prefix\_gram.solve}} forms the symmetric compression of
	\begin{equation}\label{eq:arith-sphere-assembly}
		\begin{pmatrix}M&\sqrt{s}F/2\\\sqrt{s}F^{\mathsf T}/2&sA\end{pmatrix}
		+\delta(W),
	\end{equation}
	where $W$ is the fixed dyadic witness and $\delta(W)$ is the exact
	polynomial correction. The quadratic form of $\delta(W)$ vanishes on
	$(z,z\otimes z)$ for every unit vector $z$. Its rounded evaluation need
	not have zero quadratic form, so we include its assembly error.
	
	Unpacking and repacking an entry introduce at most two factors
	$1/\sqrt2$ and two factors $\sqrt2$, respectively. The cyclic correction
	is a sum of three signed terms, and the quadratic correction is averaged
	over four permutations. Each summand in \eqref{eq:arith-sphere-assembly}
	has fewer than $10^3$ rounding factors, including the factors
	$1/\sqrt d$. The absolute-product envelope is at most $64$; allowing
	$10^4$ rounding factors also covers construction of the envelope.
	There are at most $31$ real variables, so the compressed matrix has
	order at most $527$. The operator error is less than $4\cdot10^{-8}$.
	
	For the curvature coordinates, the outward reconstruction gives
	$|X_i|,|Y_i|<1$, $|J_{ij}|<2$, and entry moduli below one for the
	coefficient tensors of degrees two, three, and four. The $28$ support
	directions are compared with their exact rational formulas or with
	$c=(1+t^2)^{-1/2}$ and $s=tc$; their entry errors are below
	$2\cdot10^{-15}$. The scalar parameters satisfy $|c|\le1$, $|s|\le2$,
	$|\eta|\le1$, and $0\le\rho\le0.175000000000001$.
	For the mean penalty in the support polynomial of
	Section~\ref{sec:phase-scalar}, the vector $d=-2X_0$ has entry error
	at most $2\cdot10^{-12}$. The products $dd^{\mathsf T}$, $d\otimes J$,
	and $J\otimes J$ have entry errors bounded, respectively, by
	$9\cdot10^{-12}$, $7\cdot10^{-12}$, and $5\cdot10^{-12}$, as follows
	by expanding the difference of each pair of products. Including their
	scalar coefficients gives an error below $8\cdot10^{-12}$ in each input
	tensor. After symmetric compression and multiplication by the nodes in
	$[0,1.1]$, the operator error is below $1.1\cdot10^{-8}$.
	
	For the tilted prefix, the additional tensors have entry moduli at
	most 13 and entry errors below $10^{-12}$. The small discrepancy
	between a declared decimal multiplier and its binary encoding is
	below $10^{-15}$, so a further $10^{-12}$ per entry covers the error in multiplying
	either tensor by this coefficient. In the folded construction,
	the 752 checked choices satisfy $\sum_h\max_{ij}|B_{h,ij}|<1$.
	Since every selected multiplier exceeds $0.002$, division by twice
	the selected multipliers and summation of the four terms gives an absolute
	envelope below 250. Its rounding contributes less than $10^{-9}$
	in operator norm after compression. The scalar labelled \texttt{loss} in the certificate bounds the
	contribution of the errors in the matrices $B_h$.
	
	For the sphere matrices we include the full $3\cdot10^{-8}$ allowance
	from Section~\ref{sec:matrix-residual-arithmetic}, since the nominal
	per-entry term in \eqref{eq:arith-unnormalized-residual} need not suffice
	at the largest orders. Combining the input, assembly, and residual
	errors for \eqref{eq:arith-sphere-assembly}, and allowing for the
	factor two in Lemma~\ref{lem:sphere-matrix-certificate}, gives an error
	below $2\cdot10^{-7}$. The final addition $10^{-5}$ therefore covers
	the errors in the nodal sphere bounds and in the quartic interpolation
	coefficient.
	
	\subsection{The coefficient powers in the fractional prefix}
	
	For a fractional prefix of length $j+1$, put $m=j+1$. Each multiplication
	by the bivariate kernel consists of a diagonal convolution, two axis
	convolutions, and multiplication by its constant coefficient. In the
	truncated coefficient array, first omit the last diagonal monomial
	$\xi_j(zw)^j$. A product containing that monomial and another
	nonconstant monomial has degree greater than $j$ in at least one
	variable. Consequently its contribution to the $h$th power consists
	only of the corner coefficient $hc^{h-1}\xi_j$, where $c$ is the constant
	coefficient. Taking the absolute values of its coefficients gives a nonnegative
	coefficient array with sum at most $M$.
	The upper bound $M$ is checked in rational arithmetic at all $3032$
	original parameter choices and all $987$ basic nodes, with a relative
	margin greater than $10^{-7}$. The powers $M^h$, $c^h$, and the corner
	coefficient are compared with their exact rational values for
	$0\le h\le6$ in the basic family and $0\le h\le25$ in the other
	families (the corner contribution is zero for $h=0$).
	Their relative errors are below $2u$, $2u$ and $6u$, respectively.
	
	Each convolution coefficient is a sum of at most $m$ products.
	The positive coefficient envelope is symmetric. When the code copies
	the upper triangle in the diagonal convolution, the same envelope
	bounds the error in the copied lower triangle; no factor two is
	incurred at each iteration. The input coefficients have relative
	error at most $\gamma_{m+12}$, and the two nonnegative prefix
	summations add at most $4m$ rounding factors. Induction on the
	convolution power, followed by the two prefix summations and the
	factorial division, is therefore covered by
	$20m(h+1)+40$ rounding factors.
	Every column of the prefix summation matrix has Euclidean norm at
	most one. A coefficient error in position $(i,j)$ contributes a
	rank-one matrix whose operator norm is at most the modulus of that
	error. Summing over the positions bounds the operator error by the
	entrywise one-norm of the coefficient error. Hence the construction
	error is at most
	\begin{equation}\label{eq:arith-fractional-power-error}
		\frac{2\gamma_C}{\widehat{(h!)^2}}
		\bigl(\widehat{M^h}+\widehat{h c^{h-1}\xi_j}+1\bigr)+10^{-26},
		\qquad C=20m(h+1)+40.
	\end{equation}
	For $m\le51$, $h\le25$, and also for the basic family with
	$m\le144$, $h\le6$, the bound in \eqref{eq:arith-fractional-power-error} is smaller than the assigned radius
	whose coefficient is $(100+60m(h+1))2^{-52}$, with its additional
	$10^{-25}$ term.
	
	To verify an upper Gram factor for the order-$r$ matrix, add the
	construction radius from the coefficient-power calculation and
	$2\cdot10^{-10}I$ to the computed matrix before factorization. The test $\max|LL^{\mathsf T}|<5$
	gives product error at most $5\gamma_{288}/(1-\gamma_{288})<10^{-12}$
	per entry. Its checked residual is below
	$1.9\cdot10^{-10}$ in operator norm, including product rounding.
	Since $1.9\cdot10^{-10}<2\cdot10^{-10}$, $LL^{\mathsf T}$ dominates
	the exact order-$r$ matrix in the positive-semidefinite order.
	For the order-$s$ matrix $A$, the arithmetic of $L^{\mathsf T}AL$
	is controlled by the nonnegative product
	$|L|^{\mathsf T}|A||L|$. Its assigned entry allowance is
	$10^{-12}$ times the largest entry of this product, plus the stated
	tiny absolute term. Two dot products of length at most 144 have
	relative envelope error below $\gamma_{576}<6.4\cdot10^{-14}$;
	the assigned allowance covers them and its own evaluation.
	The trace comparison and the residual spectral comparison
	\eqref{eq:arith-residual-principle} therefore bound the corresponding
	trace and largest eigenvalue of the exact positive matrix. The final factor $1.000001$
	and the additional $10^{-11}$ cover rounding in the square roots,
	the short sums and the factorial scaling.
	
	\subsection{Signed kernels and translated forms}
	
	The folded and signed coefficient kernels are expanded as finite sums
	of ordinary products and congruences. Replacing every input by its
	entrywise absolute value gives a nonnegative envelope for every
	summand, including terms that cancel in the signed kernel.
	On the domains used here, $j\le16$ and the power is at most six.
	Fewer than $5\cdot10^4$ rounding factors include construction of the
	signed matrix and of its positive envelope. Since
	$\gamma_{50000}/(1-\gamma_{50000})<5.56\cdot10^{-12}$, the respective
	$2\cdot10^{-11}$ and $10^{-10}$ row-sum allowances dominate the error.
	The order-two factorization is a proposed rational Gram factor; its
	residual is checked separately.
	
	For the translated forms, the rational Laurent coefficients and the
	normalized discrete polynomial basis are reconstructed independently.
	The full Schur correction, all rank-one penalties, and the partial
	prefix quadratic form are included. The initial arrays have entry
	error below $10^{-12}$ and the final support matrix has row-sum input
	error below $10^{-9}$.
	The bounds on the free multipliers and on the auxiliary matrices give
	a total input error below $2\cdot10^{-8}$, within the $10^{-6}$
	allowance for the spectrum. The scalar constant has its separate $10^{-5}$ addition.
	An uninflated reported transfer coefficient may have error below
	$10^{-9}$. The same scalar addition bounds its
	contribution on the parameter strip. Thus the certified object is the full
	affine inequality, including its constant.
	
	For higher coefficient powers, we use the entrywise one-norm, i.e.,
	the sum of the moduli of the coefficients. It is submultiplicative
	under truncated convolution. If $\|K-\widehat K\|_1\le\epsilon$ and
	$S\ge\max\{\|K\|_1,\|\widehat K\|_1\}$, then
	\begin{equation}\label{eq:arith-convolution-perturbation}
		\|K^{*p}-\widehat K^{*p}\|_1\le p\epsilon S^{p-1}.
	\end{equation}
	Indeed, expand the difference of the convolution powers as
	$\sum_{i=0}^{p-1}K^{*i}*(K-\widehat K)*\widehat K^{*(p-1-i)}$
	and apply submultiplicativity to each summand.
	The rounding errors in the subsequent convolutions are bounded by
	\eqref{eq:arith-dot-product}. In the translated forms the resulting total is less than
	$2\cdot10^{-9}h(1+\|M\|_F^2)S^{h-1}$ for $3\le h\le22$;
	the assigned allowance is
	$2\cdot10^{-8}nh(1+\|M\|_F^2)S^{h-1}$.
	For the partial-prefix tail it is less than
	$5\cdot10^{-12}hS^{h-1}$ for $3\le h\le12$, below the assigned
	$10^{-10}hS^{h-1}$.
	The convolution allowances bound only the input construction error;
	the spectral comparison still requires
	\eqref{eq:arith-residual-principle} or Lemma~\ref{lem:residual-matrix-test}.
	
	\subsection{Incoming scalar intervals}
	
	When an interval produced by a scalar calculation is passed to a
	matrix routine, it must be contained in the domain on which the
	returned matrix bound has been proved. A small distance between
	binary inputs does not by itself establish such a bound. For the translated support forms, the independent
	reconstruction has also been carried out with the radius, the positive weight (\texttt{charge} in the certificate),
	the interpolation height, and the Schur parameter each in the
	closed interval of radius $10^{-12}$ about its original binary
	value. The exact tangent intersections are retained in this check.
	All 4,758 forms at the 148 retained choices satisfy a row-sum error
	less than $3.47\cdot10^{-11}$ and a scalar-constant error less than
	$3.14\cdot10^{-12}$. The mean penalties and partial-prefix
	discount are included in both errors. The bounds hold uniformly on
	the entire input boxes, so the existing $10^{-9}$ matrix allowance
	remains sufficient. The dyadic witness is fixed throughout each box;
	no continuity or stability of the optimization procedure is required.
	
	For the translated high-coefficient norms, let $M=R+hrG$ be the
	matrix used before its congruence, where $3\le h\le22$.
	Reconstructing $M$ with the radius in its closed $10^{-12}$ neighborhood
	gives Frobenius error below $6.38\cdot10^{-12}$ in $M$.
	If $S$ bounds the positive kernel mass, this changes its congruence
	by less than $8\cdot10^{-12}(1+\|\widehat M\|_F^2)S^{h-1}$
	in operator norm. Adding the error from
	\eqref{eq:arith-convolution-perturbation} and the convolution rounding
	error for the translated form gives a total below the assigned
	$2\cdot10^{-8}nh(1+\|\widehat M\|_F^2)S^{h-1}$.
	The translated-form input boxes also give modulus below $1.756$ for every coefficient
	weight in the translated linear functional, so its returned bound
	ten remains valid. The other scalar component of the returned
	triple is independent of the translation radius.
	
	The other nonzero incoming matrix intervals occur in the norm estimates
	for $2X^{\mathsf T}WX$ and $2Y^{\mathsf T}WY$ with $9\le n\le14$.
	In the real and imaginary coordinates orthonormal for the curvature
	form of Lemma~\ref{lem:stationary-hahn}, $Xx+iYy$ is the coefficient
	vector of $\sum_{i=1}^{n-1}g_i(z^i-w_{n,i})$. The matrix $W$ has entries
	$W_{ij}=\Psi(z^{i+j})$, $0\le i,j<n$, where $\Psi$ is the coefficient
	functional of Lemma~\ref{lem:high-coefficient-elimination}. Explicitly,
	\begin{equation}\label{eq:arith-translated-W}
		W_{ij}=1-\frac{i+j}{2n-1}
		-2\sum_{k=n}^{2n-2}\frac{(2n-1-i-j-k)_+}{(2n-1)k}.
	\end{equation}
	The twelve matrices obtained from \eqref{eq:arith-translated-W} are
	reconstructed independently. The binary matrix product and the
	explicit scalar sums may yield different rounded matrices. The input
	box is the interval hull of the two entrywise $10^{-12}$ neighborhoods,
	the incoming intervals, and the reconstructed mathematical matrix.
	Let $q$ be the smaller of the two returned norm bounds, and denote
	an arbitrary matrix in the input box by $M$. The interval elimination
	verifies
	\begin{equation}\label{eq:arith-incoming-norm}
		q^2 I-MM^{\mathsf T}\succ0
	\end{equation}
	throughout the box. In fact, each step of the $LDL^{\mathsf T}$
	factorization uses sums, products, and division by previously computed
	diagonal pivots. Every pivot interval has lower endpoint greater than
	$3.97\cdot10^{-4}$. Induction therefore proves positivity of the exact
	matrix at every input and justifies \eqref{eq:arith-incoming-norm}.
	Since $q$ is a nonnegative norm bound, \eqref{eq:arith-incoming-norm}
	gives $\|M\|<q$. The interval check certifies the complete returned
	norm, including the Gram product, spectral comparison, square root,
	and final scalar addition.
	
	\subsection{The remaining coefficient convolutions}
	
	The terminal tensors require separate convolution error estimates
	because of their larger sizes. Let $m$ denote the number of retained
	coefficients in one variable. We use the entrywise one-norm from
	\eqref{eq:arith-convolution-perturbation}. Truncating a product to
	the required degrees does not increase this norm. A convolution in
	one direction has at most $m$ products per coefficient, and a full
	two-variable convolution has at most $m^2$.
	Replacing all signed coefficients by their moduli gives the
	computational envelope. Induction over the products gives a rounding error factor of at most
	$\gamma_{2mp}$ in one direction, or
	$\gamma_{2m^2p}$ for $p$ full convolutions. When signed axis and
	diagonal convolutions occur together, $12mp$ rounding factors also
	cover the short sums and the rational coefficient inputs.
	For a symmetric diagonal convolution, copying the upper triangle to
	the lower triangle does not increase the entrywise error envelope.
	
	For the centered reflected tensors, $m\le1199$ and $p\le6$.
	Including the two final contractions and the fixed-point error of
	the initial quadratic form gives the assigned relative envelope
	$2^{-30}$. More explicitly, if $a,b$ are the two coefficient masses,
	$q$ bounds the quadratic coefficients, and $e$ is their input radius,
	the error in the squared contraction is at most
	\begin{equation}\label{eq:arith-reflected-contraction}
		ab\{2^{-30}q^2+(2q+e)e\}.
	\end{equation}
	The first term in \eqref{eq:arith-reflected-contraction} accounts for rounding;
	the second follows from $|(q+e)^2-q^2|=(2q+e)e$.
	For a linear contraction the corresponding bound is
	$2^{-30}a\ell^2$, where $\ell$ bounds its coefficients.
	The raw reflected tensors use only positive products. At most 32
	convolutions of length 1,199, two matrix products and 100 scalar
	additions affect a summand; their relative error is below $10^{-8}$.
	The final factor $1.000001$ and upward rounding by one integer unit
	cover the rounding errors of the positive reflected-tensor sums.
	
	The tapered kernel has $m\le799$ and $p\le6$.
	Its input coefficients are nonnegative before the two signed axis
	terms are inserted. Their relative errors are bounded by $20u$.
	The two final tent contractions have entries in $[0,1]$.
	Thus the coefficient of $M^p$ in the total error is less than
	$(25pm+200)2^{-52}$, the radius used in that comparison.
	The ordinary centered Fej\'er matrix has at most 450 rows and order
	at most seven. If $w$ bounds the entries of its test matrix, the
	entry error is at most
	\[
	M^{p-1}\bigl\{(32pn+100)2^{-52}w^2
	+50\cdot2^{-52}(w+1)\bigr\}.
	\]
	The first term bounds the rounding errors in the convolutions and the
	two contractions. The second accounts for cancellation in the rational test matrix.
	Its row-sum allowance is the matrix size times this entry bound.
	
	For the terminal kernel with a removed ground direction, the
	additional polynomial is
	$g(z)=(-(n-1)/2+z+\cdots+z^{n-1})/
	\sqrt{(n^2-1)/6}$.
	Its squared coefficient mass is
	$\|g\|_1^2=(3(n-1)/2)^2\,6/(n^2-1)$.
	The squared coefficient mass is included in $M$.
	Two cumulative sums implement multiplication by $g$ in each
	variable. Charging the two sums separately, including the terms
	that cancel outside their sliding window, gives fewer than
	$40m$ factors per power. With $p\le22$ and $m\le239$, the
	coefficient error and both final contractions are below
	$(100pm+400)2^{-52}M^p$.
	For the contraction with a high coefficient, every column of its
	test matrix has squared norm at most
	$\sum_{j=1}^{n-1}j/((2n-1)(2n-1-j))$.
	Multiplication by this positive bound gives exactly the assigned
	high-coefficient radius. The resulting error bound applies to both the trace and spectral
	comparisons.
	
	The integer powers in the coefficient-convolution error radii are
	also compared with their exact rational values. The 1,964 positive bases include
	both summation lengths, the three ground-direction parameters, and
	the two kernel normalizations. The 129,624 checked evaluations have
	relative error below $2u$ through exponent 32. The factorial
	conversions have relative error at most $u$. The stated
	coefficient-convolution allowances include both errors.
	
	\subsection{Curvature kernels and two distinguished inputs}
	
	The independent reconstruction of the real orthogonal polynomial
	basis gives, for $7\le n\le51$,
	$\|K-\widehat K\|_1<2\cdot10^{-12}$ for its coefficient kernel and
	$\|T-\widehat T\|_F<2\cdot10^{-13}$ for its Fej\'er test matrix.
	It also proves $\|T\|_F^2<2$.
	For $p\le12$, apply \eqref{eq:arith-convolution-perturbation} to the
	kernel, use $\gamma_{2n^2p}$ for the full convolutions, and expand the
	error in the two factors $T$. The resulting bound is
	\begin{equation}\label{eq:arith-curvature-kernel-error}
		\|TK^{*p}T^{\mathsf T}-\widehat{TK^{*p}T^{\mathsf T}}\|
		\le10^{-11}(p+1)M^p,
	\end{equation}
	where $M$ bounds the exact and reconstructed kernel masses.
	The assigned allowance $n\,10^{-10}(p+1)M^p$ is larger.
	The terminal and free-logarithm versions have test matrices of
	squared Frobenius norm below 100; their assigned coefficient
	$10^{-9}$ covers the larger norm of the test matrices in the
	calculation leading to \eqref{eq:arith-curvature-kernel-error}.
	For the mixed high-coefficient version, the stacked test matrices
	have squared Frobenius norm below 1,000 and reconstruction error
	below $10^{-11}$. The additional factor $n^2$ bounds the error after summing the
	stacked contributions. The mixed and curvature
	input bounds are checked on every degree through $30$;
	the free-logarithm input arrays are checked through degree 16.
	
	For two distinguished inputs, first factor the order-two matrix.
	Its kernel error is below $2\cdot10^{-11}M^2$.
	The factor is computed after adding this radius and $10^{-8}I$,
	and its residual, including rounding, is strictly below $10^{-8}$.
	The resulting rational Gram factor therefore dominates the exact
	order-two matrix. In the later congruences the coefficient-power
	error is at most $10^{-11}pM^p$.
	Multiplication by the squared Frobenius norm of the proposed factor
	and by the nonnegative absolute-product envelope gives the stated
	radius. The separate $10^{-10}$ relative term bounds rounding in the final
	matrix products. The real unary variant uses $10^{-10}pM^p$
	and the corresponding congruence estimate.
	
	The complete anti-diagonal difference has four translated terms
	per input. After $p$ inputs, its positive mass is the one-variable
	convolution of the weights $4/d_j$.
	At most $4(n-1)$ signed additions enter one coefficient at each
	step. The final quadratic contraction has at most $m^2$ terms.
	The normalized Laurent coefficients are rounded once from exact
	rationals; all 7,012,200 entries used here have been checked with
	error below $10^{-14}$, including all 116 additional profiles.
	Thus the radius
	$(30np+3m^2+100)2^{-52}$ times the positive quadratic envelope,
	with its stated $10^{-22}$ term, covers this contraction.
	After projecting two of its inputs, the independent input
	reconstruction and the convolution error estimate fit inside the larger
	$2\cdot10^{-9}$ envelope used for it.
	
	\subsection{Finite fitted tensors}
	
	The independent reconstruction of the normalized Laurent coefficients
	in the anti-diagonal calculation also bounds the unscaled coefficients
	by one. The independent signed-cubic reconstruction gives entry
	error below $10^{-12}$ on all degrees through 120 and all additional
	profiles. For the curvature contractions through degree 30, the
	basis has Frobenius error below $10^{-13}$ and each tensor has
	Frobenius error below $10^{-10}$.
	The exact basis matrices $R,J$ satisfy $\|R\|,\|J\|\le2$ and
	$\|R\|_F,\|J\|_F\le5$: their weighted Gram matrices are diagonal,
	and $d_j=j(n-j)/n\ge(n-1)/n$.
	
	Every fitted coefficient is a dyadic witness. For the largest
	curvature fits, there are at most 15 matching rows, the witness
	entries have modulus below 1,000, and the output has at most
	$29^2$ columns. Before the last multiplication by $R^{\mathsf T}$,
	the absolute Frobenius envelope is below $2.4\cdot10^6$.
	The basis input error contributes less than $2.4\cdot10^{-7}$;
	the two matrix products and the tensor input contribute less than
	$10^{-7}$ more. Hence the fitted remainder changes by less than
	$10^{-6}$ in Frobenius norm.
	The matching-measure entries are below 1,024. Their signed products
	have entry error below $6\cdot10^{-8}$ and operator error below
	$2\cdot10^{-6}$. The additional $3\cdot10^{-5}$ in the returned
	triple covers both errors. The witnesses used after cyclic redistribution satisfy the stated
	bounds on row counts, entries, and output dimensions. The corresponding
	imaginary and high-coefficient fits use the larger addition
	$4\cdot10^{-5}$.
	
	For the quartic midpoint form, taking 16 signed Laurent entries
	gives input Frobenius error below $2\cdot10^{-10}$.
	There are four contractions with $R$ or $J$.
	Their operator norms are at most two, and each computed
	intermediate tensor has Frobenius norm below 100. Applying \eqref{eq:arith-dot-product}
	at every contraction gives error below $10^{-7}$
	after symmetric compression. Its addition $6\cdot10^{-5}$
	therefore remains strict. The scalar coefficient tensors of orders
	two, three, and four use the reconstruction errors in
	Table~\ref{tab:matrix-reconstruction}, with the binomial multiplicities
	of the selected real and imaginary slots. The additions $10^{-5}$ and
	$5\cdot10^{-5}$ cover the input and matricization errors.
	
	For the elementary rational Grunsky matrices, the fixed-point
	quadratic coefficient radius is retained throughout.
	All integer numerators have modulus below $2^{53}$.
	At most 48 rounded operations per entry, with absolute envelope
	below $40(n+1)^2$, are covered by
	$4000\cdot2^{-52}(n+1)^2$.
	The sine--cosine block doubles this allowance; the two radial
	rank-one additions double it again. The proposed matrix is first
	reduced by $0.002I$, and the sum of the input radius and the
	Cholesky residual must be strictly smaller than 0.002.
	The phase-square auxiliary variable is a free proposed scalar;
	its magnitude is checked to be below 1,000 before this test.
	No accuracy assertion about its preliminary linear solve is used.
	
	The signed third-cumulant matrices have
	the entry allowance $4\cdot10^{-10}(n+1)$.
	Their rational heads, rank-one projection and final contraction
	all fit within that allowance.
	
	For the low-degree supporting planes, the extended input check
	covers every array through degree 16, with entry error below
	$10^{-12}$. The free coefficients have modulus below 50.
	The resulting matrix input error is below $2\cdot10^{-8}$, within the
	$10^{-6}$ allowance for the spectrum. The remaining scalar and transfer
	coefficients have a separate allowance of $10^{-5}$.
	The computed tail eigenvalues in the auxiliary constants routine
	are discarded. The subsequent calculations use the rational and
	square-root input arrays and take their tail bounds from the
	kernel comparisons with the independent convolution and residual
	allowances.
	
	\subsection{Rational tent fits}
	
	Two fitting families use more rows or larger dyadic witnesses than
	the curvature fits. They have separate error radii.
	For \href{https://github.com/zhangteng2000/zalcman-verification/blob/cd956ec90597b37034a7f7c0fbf17b8cedae2c42/runtime/round2_projected_pair.py#L27}{\texttt{round2\_projected\_pair.constants}}, $n\le400$,
	$r\in\{3,5,7,9\}$, and the number $L$ of matching tent rows is at
	most 201. The dyadic coefficient matrix $C$ has entries of modulus
	below $10^5$. Write $W$ for the tent matrix, $R$ for its entrywise
	division by the positive energy weights, and $B$ for the Legendre
	transfer matrix. All three matrices are rational, and their binary
	constructions have relative error at most $10u$.
	The rational target has entry modulus below $20/(2n-1)<3$:
	each second difference in its integer construction contributes at
	most four times its coefficient modulus, and the sum of the
	coefficient moduli is at most $5n$ after normalization.
	
	For a row $C_i$, use the radius
	\begin{equation}\label{eq:arith-tent-row-radius}
		\epsilon_i=(50+12L)2^{-52}(1+1.000001\sum_j|C_{ij}|).
	\end{equation}
	By \eqref{eq:arith-dot-product}, \eqref{eq:arith-tent-row-radius} covers
	the construction of the target and of $C_iW$, including the final
	subtraction and the evaluation of $\epsilon_i$.
	For $C_iR$ and $C_iB$ the corresponding radii are
	$\epsilon_i(1+\max|R|)$ and
	$\epsilon_i(1+\max|B|)$.
	The residual norm is evaluated with nonnegative weights after
	adding $\epsilon_i$ entrywise.
	The subsequent weights are positive convolutions of length at
	most 799 and order at most eight.
	The relative error in the positive convolutions, including the
	norms and the final weighted sums, is below $10^{-8}$.
	Their common final inflation by $1.000001$ and upward integer unit
	therefore give valid upper bounds for all three quantities in each fitted row.
	No accuracy property of the least-squares proposal is used.
	
	For \href{https://github.com/zhangteng2000/zalcman-verification/blob/cd956ec90597b37034a7f7c0fbf17b8cedae2c42/runtime/round2_signed_midpoint.py#L13}{\texttt{round2\_signed\_midpoint.project}}, $n\le120$,
	there are at most 60 tent rows, and the dyadic witness entries have
	modulus below $10^4$. With $C$ denoting this witness, the two fitted
	arrays are $W^{\mathsf T}C$ and $B^{\mathsf T}C$.
	For column $j$, the radius
	\begin{equation}\label{eq:arith-tent-column-radius}
		\epsilon_j=(64n+100)2^{-52}(1+\sum_i|C_{ij}|)
	\end{equation}
	covers the signed dot products and the rational tent inputs.
	The tensor reconstruction error is below $10^{-12}$ per entry;
	the additional $10^{-11}$ in the residual covers the entry error
	and its normalization.
	The residual norm uses the positive array
	$(|X-W^{\mathsf T}C|+\epsilon+10^{-11})/\sqrt D$.
	For a single matrix row, the operator error is at
	most its Frobenius error. It is therefore bounded by
	$\|\epsilon\|_2\max\{n,\max|B|\}$, with the entries of $\epsilon$
	from \eqref{eq:arith-tent-column-radius}, for both fitted arrays;
	there is no extra factor from the number of distinct rows, since
	we take the maximum of the individual row bounds.
	The supplied upward rounding of this quantity, with its additional
	$10^{-9}$, bounds the errors in both constructions.
	The remaining positive norms and sums have relative error below
	$10^{-8}$, so multiplication by $1.000002$ gives upper bounds.
	
	\subsection{Positive scalar combinations of fitted bounds}
	
	The routines which combine a fitted triple with the three upper
	bounds for its inputs use nonnegative scalar products of length
	three. Their parameters are the upper endpoints of decimal
	intervals, occasionally followed by a square root.
	Conversion to binary, the square roots, the products and the sum
	have fewer than 64 rounding factors on each summand, including the
	independently checked square-root error.
	The minimum of individually valid upper bounds is again an upper
	bound. The factor $1.000002$ and upward rounding by one integer unit
	cover the rounding of the three-term sums, including a zero sum.
	This applies to the \href{https://github.com/zhangteng2000/zalcman-verification/blob/cd956ec90597b37034a7f7c0fbf17b8cedae2c42/runtime/round2_curved_contraction.py#L100}{\texttt{adjusted}} and \href{https://github.com/zhangteng2000/zalcman-verification/blob/cd956ec90597b37034a7f7c0fbf17b8cedae2c42/runtime/round2_curved_contraction.py#L120}{\texttt{budget}} routines
	in \href{https://github.com/zhangteng2000/zalcman-verification/blob/cd956ec90597b37034a7f7c0fbf17b8cedae2c42/runtime/round2_curved_contraction.py}{\texttt{round2\_curved\_contraction}}.
	It also applies to \href{https://github.com/zhangteng2000/zalcman-verification/blob/cd956ec90597b37034a7f7c0fbf17b8cedae2c42/runtime/round2_high_projection.py#L28}{\texttt{bound}} in
	\href{https://github.com/zhangteng2000/zalcman-verification/blob/cd956ec90597b37034a7f7c0fbf17b8cedae2c42/runtime/round2_high_projection.py}{\texttt{round2\_high\_projection}} and to \href{https://github.com/zhangteng2000/zalcman-verification/blob/cd956ec90597b37034a7f7c0fbf17b8cedae2c42/runtime/round2_two_differences.py#L83}{\texttt{savings}} in
	\href{https://github.com/zhangteng2000/zalcman-verification/blob/cd956ec90597b37034a7f7c0fbf17b8cedae2c42/runtime/round2_two_differences.py}{\texttt{round2\_two\_differences}}.
	Their remaining operations are outward decimal interval operations.
	
	\section{Validation of the scalar calculations}\label{sec:scalar-arithmetic}

	\subsection{Independent enclosures for elementary functions}
	\label{sec:general-scalar-validation}
	
	A matrix residual does not bound the error in an elementary function
	used in a scalar expression. We therefore enclose each elementary
	value independently. The input of an endpoint check is the exact
	dyadic rational represented by the stored binary64 number. If the
	check succeeds, the original proposed value is retained.
	
	For addition, subtraction, multiplication, and division, we compute
	both interval endpoints using binary64 arithmetic and enlarge the
	result outwards by the adjacent representable numbers. For a product
	we consider all four endpoint products. When an interval contains zero,
	its square has lower endpoint zero. Division is permitted only when
	the denominator interval excludes zero. The endpoints of a proposed
	square-root enclosure are checked by outward squaring, and rational
	constants are enclosed by comparison with their exact rational values.
	The elementary enclosures follow from the following Taylor bounds.
	
	\begin{lem}\label{lem:general-elementary-intervals}
		The following Taylor remainders hold on the indicated intervals.
		\begin{enumerate}
			\item If $|r|\le1/2$, the degree-$26$ Taylor polynomial for $e^r$
			has absolute error less than $10^{-34}$.
			\item If $|y|\le0.335$, then
			\[
			\left|2\operatorname{arctanh}y
			-2\sum_{k=0}^{31}\frac{y^{2k+1}}{2k+1}\right|<10^{-30}.
			\]
			\item On $|x|\le4$, the Taylor polynomials of degrees $40$ and $41$
			for $\cos x$ and $\sin x$, respectively, have absolute errors less
			than $10^{-24}$.
			\item If $|y|\le0.416$, the degree-$81$ alternating Taylor polynomial
			for $\arctan y$ has absolute error less than $10^{-32}$.
		\end{enumerate}
	\end{lem}
	
	\begin{proof}
		For the exponential, Taylor's theorem and $e^{1/2}<2$ give the
		remainder bound $2(1/2)^{27}/27!<10^{-34}$. For the hyperbolic
		arctangent, the sum of the omitted terms in absolute value is at most
		$2(0.335)^{65}/(65(1-(0.335)^2))<10^{-30}$, by comparison with a geometric
		series. The tails of the sine and cosine series alternate with
		decreasing moduli beyond the retained terms, so their errors are at
		most $4^{43}/43!$ and $4^{42}/42!$, respectively, both less than
		$10^{-24}$. The first omitted term of the arctangent series has modulus
		at most $(0.416)^{83}/83<10^{-32}$. All four remainder comparisons
		reduce to rational inequalities. Evaluate each Taylor polynomial by
		outward interval arithmetic and enlarge both endpoints by its stated
		remainder to obtain an enclosure of the elementary value.
	\end{proof}
	
	For a real number $x$, choose a nonnegative integer $s$ such that
	$|x|2^{-s}\le1/2$. Successive interval squaring then encloses
	$e^x=(e^{x2^{-s}})^{2^s}$.
	For $-1/2\le x\le1$, the substitution $y=x/(2+x)$ satisfies
	$|y|\le1/3$ and gives $\log(1+x)=2\operatorname{arctanh}y$.
	
	For a general positive logarithm input, exact binary decomposition
	writes $x=2^em$ with $1\le m<2$.
	Apply the second part of Lemma~\ref{lem:general-elementary-intervals}
	to $(m-1)/(m+1)$ and add $e\log2$; the same series encloses $\log2$
	using $y=1/3$.
	For the arctangent, first use oddness and, for $x>1$, the identity
	$\arctan x=\pi/2-\arctan(1/x)$.
	For $0\le x\le1$, use
	$\arctan x=2\arctan(x/(1+\sqrt{1+x^2}))$; the new argument is
	at most $\sqrt2-1<0.416$.
	The constant $\pi$ is enclosed by the alternating rational series in
	Machin's identity $\pi=16\arctan(1/5)-4\arctan(1/239)$.
	Trigonometric arguments outside $[-4,4]$ are reduced by an integer
	multiple of this interval for $2\pi$, and the resulting interval is
	checked to lie inside $[-4,4]$ before evaluation.
	
	Real powers in the calculation have integer or half-integer exponents.
	The independent check evaluates an integer power by interval products
	and a half-integer power by a checked square root followed by interval
	products.  Negative integer powers use interval reciprocals.
	Complex integer powers are checked by interval real and imaginary
	products; their reciprocals use the squared modulus.
	Thus the validation does not assume a general error bound for a
	floating-point power routine.
	
	For the phase exclusion, it suffices to check a cosine inequality;
	no error estimate for an inverse cosine near one is required.
	
	\begin{lem}\label{lem:general-acos-check}
		Let $0\le x\le\overline x\le1$ and $0\le\tau\le2$.
		If an outward lower bound for $\cos\tau$ is at least $\overline x$,
		then $\tau\le\arccos x$.
	\end{lem}
	
	\begin{proof}
		The cosine is decreasing on $[0,\pi]$, and $2<\pi$.
		Thus $\cos\tau\ge\overline x\ge x$ implies the conclusion.
	\end{proof}
	
	In applying Lemma~\ref{lem:general-acos-check} to
	Lemma~\ref{lem:phase-support-exclusion}, the upper bound $\overline x$
	must enclose the entire right-hand side of the phase inequality,
	including its input errors. The lower bound for $\cos\tau$ must also
	include the error in the angle. Only certified one-sided comparisons
	are used to exclude phases.
	
	\subsection{Validation of complete scalar expressions}
	\label{sec:terminal-scalar-validation}
	
	To verify a complete scalar inequality, we evaluate its entire
	expression by outward interval arithmetic, not merely its elementary
	functions. Each scalar is represented by its proposed binary value and
	an interval for the exact value; arrays and tuples retain both pieces
	of information in every component. A finite decimal denotes the exact
	rational number, and conversion of a decimal interval endpoint retains
	that exact endpoint. All denominator intervals exclude zero.
	
	Finite sums and contractions are evaluated by outward additions and
	products. For $x\in I$ and $y\in J$, the interval
	$[\min\{\inf I,\inf J\},\min\{\sup I,\sup J\}]$ encloses
	$\min\{x,y\}$; replacing both minima by maxima encloses $\max\{x,y\}$.
	If the condition governing an elementwise formula cannot be decided
	by interval arithmetic, the interval hull of both branches is retained.
	In contrast, an operation discarding a parameter cell requires a
	certified sign.
	
	The choice of a candidate multiplier, factorization, or improved bound
	may be numerical, provided that the full inequality is subsequently
	verified. In particular, Lemmas~\ref{lem:curvature-cell-update}
	and~\ref{lem:curvature-modulus-update} justify the scalar refinements
	only after the proposed bound has passed its defining inequality.
	When several individually valid upper bounds are available, any one
	may be used. Thus the finite witnesses can be reused without
	reproducing the numerical search that produced them.
	
	For a maximum over an array, take the largest lower endpoint and
	the largest upper endpoint over the entire array. In particular,
	the interval used for a maximum is not selected by the index of the
	largest rounded value. This remains
	valid if rounding changes the maximizing index. The same rule is
	used when several batches return a maximum. The other entries identify the parameter cell.
	
	A bound transferred between two separately checked expressions must
	be valid on their common parameter cell. The coordinate routines
	return a covering cell and upper bounds on it, not approximate
	identities.  For the 43 low-index strips,
	the actual binary share, time, and curvature-ratio nodes are interpreted
	as exact dyadic partition points.  A separate check using rational
	arithmetic verifies their order and endpoint coverage.  It also verifies
	that the intervals formed by the returned dyadic endpoints and by
	the ideal endpoints of the outward evaluation contain the same
	closed cells.  The deficits
	are enlarged by $10^{-9}$, the share and time endpoints by $10^{-10}$,
	and the curvature-ratio endpoints by $10^{-9}$.  The check covers all
	560 deficit cells and 33,973 time cells, including every distinct share
	and ratio grid.  The additional free-logarithm strip at index 15 uses
	an outward decimal upper endpoint as its partition length; its binary
	endpoint conversions are checked against that exact decimal partition.
	
	More explicitly, let $h$ be the dyadic upper deficit endpoint in a
	coordinate routine and let $h_0$ be the corresponding original rational
	cell endpoint.  Let $\widehat u=\operatorname{fl}(h/n)$, where $\operatorname{fl}$ denotes
	rounding to binary64. The rational check gives
	\begin{equation}\label{eq:arith-deficit-transfer}
		h_0\le n\widehat u,\qquad h_0\le h.
	\end{equation}
	Hence both $\widehat u$ and $h/n$ are admissible upper bounds for
	$\varepsilon_n$ on the same cell.
	In Section~\ref{sec:curvature-cell-refinement}, the energy, curvature,
	and phase bounds are divided by the normalized deficit $\varepsilon_n$; the
	parameter $U$ is only an upper bound for $\varepsilon_n$.
	By \eqref{eq:arith-deficit-transfer}, the normalized inequalities
	remain valid with either cap. The phase refinement uses absolute
	bounds at the chosen cap and requires a separate input-box check.
	
	The normalized energy, curvature, and phase bounds are increased by
	$10^{-5}$ before leaving the coordinate routine.  Its complete outward
	evaluation, including the additions of $10^{-5}$, has error below
	$10^{-8}$. The returned dyadic numbers therefore remain upper bounds
	on the common closed cells.
	The absolute remainder bound is increased by $10^{-7}$ after a factor
	$1.00001$; the same $10^{-8}$ complete-expression error leaves this
	bound valid as well.  A later expression may therefore use the returned dyadic upper
	bounds as exact parameters.  Taking a subset of cells
	for an additional comparison preserves coverage because the first
	comparison remains available on every cell.
	
	The reflected comparisons use a related transfer: they take the
	componentwise maximum over each group of curvature cells and then add
	$10^{-5}$ before conversion to an outward decimal bound.  The maximum
	encloses every cell in the group, and its error is bounded by the
	largest component error.  The added reserve therefore also exceeds
	the $10^{-8}$ complete-expression error.  The same external addition
	is used after the band calculation in the index-15 strip.  The verified outputs of the reflected and index-$15$ comparisons
	have absolute value at most $1000$, so rounding an external
	$10^{-5}$ addition introduces an error below $1.2\cdot10^{-13}$, within the
	same allowance.  Initial upper bounds
	obtained directly from decimal intervals are converted with their
	explicit $10^{-10}$ or $10^{-8}$ additions.  On the bounded domains
	used here the conversion allowances exceed the binary conversion
	error.
	
	A call to a separately checked matrix or phase calculation is
	permitted only on the input domain for which its returned bound
	has been verified. The \href{https://github.com/zhangteng2000/zalcman-verification/blob/cd956ec90597b37034a7f7c0fbf17b8cedae2c42/checks/root_band_posterior.py#L229}{verifier} checks every input interval, including those in arrays
	or tuples, against this domain. For the phase calculations,
	the original returned value has been verified on the independent
	$10^{-9}$ neighborhood of every real input, with discrete parameters
	held exact. The scalar evaluation reuses that
	same returned value only after checking that its complete input box
	lies in this neighborhood. It therefore introduces no new,
	unverified phase calculation. The corresponding matrix input
	allowances are given in Appendix~\ref{sec:matrix-input-arithmetic}.
	There is no general inference from a small argument discrepancy to a
	valid matrix bound.  Each nonzero discrepancy in the final call
	inventory is matched to its stated construction or sensitivity bound.
	A free multiplier may instead be fixed at its exact dyadic value,
	provided that the same value is used throughout the resulting scalar
	inequality.  The final check compares these values for equality.
	
	For efficiency, elementary endpoint checks may be collected into
	batches. At an exact binary input $x$, a proposed enclosure of an
	elementary value is accepted only if it contains the independent
	Taylor enclosure from Lemma~\ref{lem:general-elementary-intervals}.
	Monotonicity then encloses an exponential, logarithm, or arctangent
	on an interval. For sine and cosine, an enclosure at its midpoint
	is enlarged by the distance to the farther endpoint, using the
	global Lipschitz constant one. Every endpoint check in a batch must succeed before the associated
	parameter region is accepted. Batching therefore changes only the
	order in which the interval inequalities are checked.
	
	The complete scalar error, including the maximum over the covering
	cells, must be smaller than the positive allowance in the returned
	bound. Failure of an inner interval check invalidates the proposed
	comparison, even if an exception is caught during numerical search.
	The \href{https://github.com/zhangteng2000/zalcman-verification/tree/cd956ec90597b37034a7f7c0fbf17b8cedae2c42/prefix/audit}{scalar verification data} specify the checked expressions,
	parameter ranges, numbers of values, enclosure errors, and source hashes.
	The \href{https://github.com/zhangteng2000/zalcman-verification/blob/cd956ec90597b37034a7f7c0fbf17b8cedae2c42/verify.py#L52}{terminal-bound checks} and the \href{https://github.com/zhangteng2000/zalcman-verification/blob/cd956ec90597b37034a7f7c0fbf17b8cedae2c42/regions/round2_tail_cover_exact.py}{rational coverage check} are given separately.
	
	The remaining scalar calculations use the \href{https://github.com/zhangteng2000/zalcman-verification/blob/cd956ec90597b37034a7f7c0fbf17b8cedae2c42/runtime/base/z2_ma_interval.py#L7}{decimal interval type}. Its endpoints have 64 significant decimal digits;
	each rounded operation is enlarged by the adjacent decimal numbers.
	The exponential, logarithm, and square root use the correctly rounded
	decimal operations before this enlargement. Trigonometric values in
	the common radial calculations use finite Taylor polynomials with
	explicit remainders. The positivity of the denominators and every
	strict comparison are checked by decimal interval arithmetic.
	The rounding guarantees for the decimal elementary operations are
	specified in the Python Library Reference
	(\url{https://docs.python.org/3/library/decimal.html}). The \href{https://github.com/zhangteng2000/zalcman-verification/blob/cd956ec90597b37034a7f7c0fbf17b8cedae2c42/verify.py#L9}{verification program} lists the numerical libraries used for the replays.
	
	\subsection{Verification of the fractional prefix calculations}
	\label{sec:general-bootstrap-scalar}
	
	The scalar formulas used in the fractional prefix calculations are
	evaluated independently by interval arithmetic.  This evaluation includes
	the arithmetic between elementary functions, the construction of the
	parameter meshes, and every comparison used to discard a coefficient box.
	The elementary enclosures are those of
	Lemma~\ref{lem:general-elementary-intervals}.
	The matrix entries and matrix bounds are checked separately in
	Appendix~\ref{sec:matrix-input-arithmetic}; their allowances also include the difference between a
	printed rational parameter and its binary representation.
	
	Every finite decimal in a formula denotes the corresponding rational
	number.  Integer quotients are evaluated as rational numbers before being
	enclosed, including quotients such as $8/9$ in the area inequalities.
	The global fractional nodes $0.1,0.15,0.225,1/3,0.5,0.75,1$ are treated in the
	same way.  In particular, their successive ratios are at most $3/2$.
	Each initial coefficient box has dyadic endpoints and is subdivided into
	closed boxes with the same union.  Thus the initial subdivision and every
	subsequent subdivision cover their stated domains exactly.
	An evenly spaced mesh between rational endpoints is enclosed using its
	exact affine formula at each point, including both endpoints.
	
	In the fractional continuation, a comparison that
	discards a box or terminates a continuation step must have the required
	sign throughout its computed interval.  An unresolved comparison stops
	the verification.  For an elementwise choice between two numerical
	bounds, both possible values are enclosed if the comparison is
	unresolved.  Taking the interval hull is valid whether or not the two
	arguments depend on the same variables.  No sign assumption is made at
	a mesh boundary.
	
	Two further details concern the use of matrix mesh points.  First, for the
	imaginary block in Lemma~\ref{lem:general-block-majorant}, the multiplier
	$h$ is zero and the remaining multipliers satisfy $1\le\lambda\le2$.
	If a stored table entry $b_k$ bounds the minimum of the affine block bounds
	at $p=k/24$, then
	\begin{equation}\label{eq:arith-block-interpolation}
		b_k+2\max\{0,p-k/24\}
	\end{equation}
	is an upper bound at every $p\ge0$.
	Indeed, choose a row whose affine bound at $k/24$ is at most $b_k$.
	Its slope lies in $[0,2]$, which proves \eqref{eq:arith-block-interpolation}
	both to the right and to the left of $k/24$.
	The constant table entry used for the longer prefixes has slope zero.
	This verifies any selected table index directly, even when a rounded
	product lies on an integer.  The largest additional term required in
	the retained calculations is less than $1.3\cdot10^{-15}$.
	
	Second, the interpolation correction in
	Lemma~\ref{lem:general-gram-interpolation} is verified on every mesh
	segment intersected by the parameter interval.  On a segment $[a,b]$,
	the maximum of $(r-a)(b-r)$ over a closed subinterval occurs at the
	midpoint $(a+b)/2$ clipped to that subinterval.  Evaluating this point
	and the resulting product by interval arithmetic gives an upper bound
	for the required correction.  We compare that bound with the proposed
	correction and include any excess in its error interval.  Thus the
	selection of a first mesh cell by a floating-point index is not itself
	used as a mathematical assertion.
	
	The \href{https://github.com/zhangteng2000/zalcman-verification/tree/cd956ec90597b37034a7f7c0fbf17b8cedae2c42/prefix}{continuation data} include source hashes, exact parameters,
	output intervals, and \href{https://github.com/zhangteng2000/zalcman-verification/blob/cd956ec90597b37034a7f7c0fbf17b8cedae2c42/prefix/reconstructed_inputs.json}{error bounds for reconstructed matrix inputs}. Table~\ref{tab:arith-continuation} summarizes the
	outward bounds. The fourth column is a lower bound for the whole-cell
	expression in Lemma~\ref{lem:general-cell-exclusion}. The last column
	is an upper bound for $\log H/\sigma$ on the energy interval left after
	continuation, where $H$ and $\sigma$ are defined in
	Lemma~\ref{lem:general-fractional-identity}.
	
	\begin{table}[H]
		\centering
		\caption{Outward scalar bounds in the fractional continuation.}
		\label{tab:arith-continuation}
		\begin{tabular}{lcccc}
			\toprule
			Calculation & Prefix indices $j$ & Upper bound for $L_n$
			& Lower bound & Upper quotient \\
			\midrule
			Basic continuation & $3$--$143$ & $0.072$ & $0.07263$ & $0.672489$ \\
			Symmetric forms & $3$--$29$ & $0.099$ & $0.099532$ & $0.636161$ \\
			Block forms & $3$--$22$ & $0.11$ & $0.112196$ & $0.592115$ \\
			Length-four start & $4$ & $0.1225$ & $0.122821$ & $0.586247$ \\
			Signed forms & $4$--$16$ & $0.131$ & $0.131915$ & $0.557585$ \\
			Signed forms & $4$--$15$ & $0.139$ & $0.139310$ & $0.592707$ \\
			\bottomrule
		\end{tabular}
	\end{table}
	
	The basic row uses the degree-six expansion and the tail bound
	\eqref{eq:fractional-basic-tail}. All bounds in the last two columns
	of Table~\ref{tab:arith-continuation} are strict. For the symmetric
	forms the upper quotient is less than $0.628123$ when $j\ge6$, which is
	the range needed for their final integer prefixes.
	The six length-four initial covers use the following componentwise upper
	bounds for $(L_n,\widehat\sigma_4)$: $(0.125,0.29)$, $(0.131,0.307)$,
	$(0.139,0.334)$, $(0.149,0.367)$, $(0.161,0.425)$, and $(0.1741,0.47)$.
	Their closed coefficient boxes and the bounds used to discard each box
	are those obtained from Lemma~\ref{lem:general-short-start}.
	The length-five cover for $n=9$ and the five-coordinate cover for $n=10$
	use Lemma~\ref{lem:general-projected-start}.
	
	We describe the additional remainder bounds in the initial coefficient
	boxes. Retain the notation $a=t_1\in[0,1]$ of
	Section~\ref{sec:general-fractional}. For length four, the exact
	increment formula \eqref{eq:overview-increment} shows that the
	difference between $L_3$ and the lower bound
	\eqref{eq:initial-length-three} is $q_2-1-\log q_2$, where
	$q_2=2A_3/(3A_2)$. For every $v>0$,
	\begin{equation}\label{eq:arith-log-gap}
		v-1-\log v\ge\frac{(1-v)^2}{2(1+|1-v|)}.
	\end{equation}
	For $v\ge1$, integrate $t/(1+t)$ from $0$ to $v-1$ and bound its
	denominator by $v$. For $v\le1$, use the series for
	$-\log(1-(1-v))$. Substituting $v=q_2$ in \eqref{eq:arith-log-gap}
	gives an additional nonnegative term in the lower bound for $L_3$;
	an interval lower bound for $|1-q_2|$ gives a lower bound for that term
	because $x^2/(2(1+x))$ increases for $x\ge0$.
	
	For the five-coordinate boxes, the coordinates are $a$, the real and
	imaginary parts of $t_2$, and the real and imaginary parts of $t_3$.
	We use $c_2,c_3,A_4$ from \eqref{eq:initial-square-root-coefficients}
	and $L_4$ from \eqref{eq:initial-L4}.
	Let $h$ be the half-width of a box in the five real coordinates, and
	let $a,t_2,t_3,c_2,c_3,A_4$ in the following formulas denote their
	values at the center. Put
	\begin{align}
		w&=1.414214h, & r_2&=\frac{2ah+h^2+w}{2},\notag\\
		q_3&=h^2\left(\frac{3a+h}{6}+0.707107\right), &
		r_3&=q_3+h|c_2|+w\left(\frac a2+\frac13\right).
		\label{eq:arith-box-radii}
	\end{align}
	Since $w\ge\sqrt2h$, the changes in $t_2,t_3$ have modulus at most $w$.
	Expanding the two polynomials in \eqref{eq:initial-square-root-coefficients}
	gives the bounds $r_2$ and $r_3$ in \eqref{eq:arith-box-radii} for the
	moduli of the changes in $c_2$ and $c_3$, respectively. The part of the change in $c_3$ beyond its
	first differential is bounded by $q_3$: the terms are
	$a(\Delta a)^2/2+(\Delta a)^3/6+\Delta a\Delta t_2/2$.
	The part of the change in $c_2$ beyond its first differential is
	$(\Delta a)^2/2$. Consequently, the part of the change in
	$A_4=1+a^2+|c_2|^2+|c_3|^2$ beyond its first differential is at most
	$h^2(1+|c_2|)+r_2^2+2|c_3|q_3+r_3^2$.
	
	By convexity of $-\log$, the supporting tangent at $A_4$ bounds its
	change from below. Retaining the nonnegative quadratic remainders
	of the three squared terms in \eqref{eq:initial-L4}, we obtain the
	following lower bound for $L_4$ on the whole box:
	\begin{equation}\label{eq:arith-box-L4}
		L_4-h\|\nabla L_4\|_1
		-\frac{h^2(1+|c_2|)+r_2^2+2|c_3|q_3+r_3^2}{A_4}.
	\end{equation}
	The gradient in \eqref{eq:arith-box-L4} is evaluated at the center
	with respect to the five real coordinates. An alternative lower bound
	is obtained by replacing $A_4$ in \eqref{eq:initial-L4} by
	$1+(a+h)^2+(|c_2|+r_2)^2+(|c_3|+r_3)^2$ and using lower bounds for
	the moduli in the positive terms. We take the maximum of this bound
	and \eqref{eq:arith-box-L4}. The remaining polynomial radii are
	obtained by expanding the polynomials under the bounds
	$|\Delta a|\le h$ and $|\Delta t_2|,|\Delta t_3|\le w$.
	
	When the computed lower bound of a denominator in the length-five
	calculation is smaller than $10^{-4}$, the numerical denominator is
	replaced by $10^{-4}$ and the affected disc is assigned radius $10^6$.
	The box is not discarded on the basis of the replacement. To check
	that a disc with this large radius is sufficient, consider the center
	in \eqref{eq:initial-fourth-disc}. By
	\eqref{eq:initial-square-root-coefficients},
	\[
	ac_3+t_2c_2+at_3=4ac_3+2c_2^2-4a^2c_2+a^4.
	\]
	Since $0\le a\le1$, the triangle inequality and $2uv\le u^2+v^2$
	give $|ac_3+t_2c_2+at_3|\le5(A_4-1)$. Thus the exact center has
	modulus at most $5$ whenever $A_4>1$. To bound the center after the
	denominator replacement, note that the initial coefficient box in
	\eqref{eq:initial-coefficient-box} gives $|t_2|<4$, $|t_3|<6$,
	$|c_2|\le5/2$, and $|c_3|<5$. Hence the numerator of the center
	has modulus less than $21$. Dividing by a denominator at least
	$10^{-4}$ gives a bound of $2.1\cdot10^5$, even without using the
	sharper bound for the exact center. By \eqref{eq:initial-fourth-milin},
	$|t_4|<6$ for every admissible coefficient vector. Thus the enlarged
	radius $10^6$ covers all admissible values. If the denominator vanishes,
	no restriction from the disc is required. The area and Milin bounds
	remain in force on the entire box.
	
	For clarity, we state the resulting bounds for the smallest indices in
	the form used by the terminal certificates.
	
	\begin{lem}\label{lem:general-verified-small-energy}
		Suppose $9\le n\le14$ and
		$|a_n^2-a_{2n-1}|\ge(n-1)^2$.
		With the constants in Table~\ref{tab:arith-small-energy},
		\begin{equation}\label{eq:arith-small-energy}
			\widehat\sigma_n\le\min\{\kappa_n L_n,\beta_n-5\cdot10^{-13}\}.
		\end{equation}
		\begin{table}[H]
			\centering
			\caption{The constants in the low-index energy bound.}
			\label{tab:arith-small-energy}
			\begin{tabular}{c*{6}{c}}
				\toprule
				$n$ & $9$ & $10$ & $11$ & $12$ & $13$ & $14$ \\
				\midrule
				$\beta_n$ & $0.462$ & $0.434$ & $0.421$ & $0.42$ & $0.36$ & $0.37$ \\
				$\kappa_n$ & $2.337$ & $2.253$ & $2.218$ & $2.43$ & $2.343$ & $2.5$ \\
				\bottomrule
			\end{tabular}
		\end{table}
	\end{lem}
	
	\begin{proof}
		By Lemma~\ref{lem:general-global-gap}, for $n=9,\ldots,14$, respectively,
		the upper bounds for $L_n$ are
		\begin{equation}\label{eq:arith-small-gap-caps}
			0.2356,\quad 0.21075,\quad 0.1907,\quad 0.1741,\quad 0.161,\quad 0.149.
		\end{equation}
		For $n=9,10$, the same lemma gives the joint bounds
		$L_n+T_n/n\le0.273$ and $L_n+T_n/n\le0.2391$, respectively. The
		logarithmic evaluations are enclosed using
		Lemma~\ref{lem:general-elementary-intervals}. The coefficient box
		calculations using \eqref{eq:arith-log-gap}--\eqref{eq:arith-box-L4}
		and Lemmas~\ref{lem:general-short-start}
		and~\ref{lem:general-projected-start} give the initial minimizing
		energies at length five for $n=9$ and length four for $10\le n\le14$.
		
		Apply Lemma~\ref{lem:general-node-transition} successively at the
		fractional nodes for \href{https://github.com/zhangteng2000/zalcman-verification/blob/cd956ec90597b37034a7f7c0fbf17b8cedae2c42/runtime/round2_length_five.py#L118}{$n=9$}, \href{https://github.com/zhangteng2000/zalcman-verification/blob/cd956ec90597b37034a7f7c0fbf17b8cedae2c42/runtime/round2_tilted_gram.py#L37}{$n=10$},
		\href{https://github.com/zhangteng2000/zalcman-verification/blob/cd956ec90597b37034a7f7c0fbf17b8cedae2c42/runtime/round2_fold_gram.py#L115}{$n=11$}, and \href{https://github.com/zhangteng2000/zalcman-verification/blob/cd956ec90597b37034a7f7c0fbf17b8cedae2c42/runtime/round2_launch_gram.py#L30}{$12\le n\le14$}. For $11\le n\le14$,
		Lemma~\ref{lem:general-cell-exclusion} excludes each energy interval;
		for $n=9,10$, use Lemma~\ref{lem:general-tilted-cell} with the joint
		bound on $L_n+T_n/n$. The first transition and every subsequent node
		ratio are checked to keep the energy below the upper endpoint of
		the interval to be excluded. Therefore
		Lemma~\ref{lem:general-node-barrier} gives $\widehat\sigma_n<\beta_n$.
		On the remaining interval the upper bounds for $\log H/\sigma$,
		in increasing order of $n$, are
		\begin{equation}\label{eq:arith-small-quotients}
			0.572,\quad 0.556,\quad 0.549,\quad 0.588,\quad 0.573,\quad 0.599999.
		\end{equation}
		By Lemma~\ref{lem:general-fractional-identity}, at a minimizing
		rotation $L_n=\widehat\sigma_n-\log H$. For positive
		$\widehat\sigma_n$, dividing by $\widehat\sigma_n$ and using
		\eqref{eq:arith-small-quotients} yields
		$\widehat\sigma_n\le\kappa_n L_n$: each $\kappa_n$ in
		Table~\ref{tab:arith-small-energy} is larger than the reciprocal of
		one minus the corresponding quotient bound. When
		$\widehat\sigma_n=0$, the conclusion follows from $L_n\ge0$.
		
		We also need the strict separation from the stored binary endpoint.
		Let $b_n$ be the exact dyadic value stored for $\beta_n$, let $\ell_n$
		be the next representable number below the rounded value of
		$b_n-10^{-12}$, and let $u_n$ be the stored value of $b_n+0.001$.
		The exact rational check gives
		\begin{equation}\label{eq:arith-small-cap-overlap}
			\ell_n<\beta_n-5\cdot10^{-13}<\beta_n<u_n.
		\end{equation}
		On the closed interval $[\ell_n,u_n]$, the outward lower bounds for
		the exclusion difference in Lemma~\ref{lem:general-tilted-cell} are
		$0.0021532$ and $0.0139239$ for $n=9,10$, respectively. Both are positive,
		which is the exclusion criterion in that lemma. For $n=11,12,13,14$,
		the outward lower bounds for the whole-cell expression in
		Lemma~\ref{lem:general-cell-exclusion} are $0.191131$, $0.174552$,
		$0.162468$, and $0.154514$, respectively. Each of the latter four
		bounds exceeds the corresponding cap in \eqref{eq:arith-small-gap-caps}.
		Hence $\widehat\sigma_n\notin[\ell_n,u_n]$ for all six indices.
		Since $\widehat\sigma_n<\beta_n<u_n$, we conclude that
		$\widehat\sigma_n<\ell_n<\beta_n-5\cdot10^{-13}$ by
		\eqref{eq:arith-small-cap-overlap}. This completes the proof of
		\eqref{eq:arith-small-energy}.
	\end{proof}
	
	The definition of $\ell_n$ also gives $\ell_n<b_n-5\cdot10^{-13}$.
	Thus the closed parameter cells ending at the stored binary endpoints
	contain every admissible minimizing energy. The separation follows
	from the explicit closed-interval exclusion, not from continuity of
	a numerical feasibility test.
	
	\subsection{Outward evaluation of the phase calculations}
	\label{sec:phase-arithmetic}
	
	The program \href{https://github.com/zhangteng2000/zalcman-verification/blob/cd956ec90597b37034a7f7c0fbf17b8cedae2c42/checks/phase_scalar_gate.py}{\texttt{phase\_scalar\_gate.py}} reconstructs the full
	lower support bound before its final subtraction of $10^{-5}$.
	The arithmetic uses the outward elementary enclosures of
	Lemma~\ref{lem:general-elementary-intervals}. The decimal interval
	endpoints are enclosed as exact rational numbers. The linear
	interpolants are evaluated at enclosed square-root abscissae, including
	both adjacent segments when an interval meets a mesh node. The
	original returned lower bound is accepted only if it does not exceed
	the reconstructed lower endpoint.
	
	The direction coordinates have independent error bounds
	$2\cdot10^{-15}$. Their contributions to the matrices are included
	in Table~\ref{tab:matrix-reconstruction} and the sphere assembly
	allowances. For the scalar support bound, the minimization with the
	logarithmic cutoff $0.001$ in Section~\ref{sec:phase-scalar} is
	Lipschitz in the affine constant with constant $1000$. On an endpoint
	branch the derivative bound follows from the cutoff; on the interior
	branch the derivative is $-1/(1+\kappa)$, where $\kappa>0$.
	Consequently a further $3\cdot10^{-12}$ of the floor allowance
	covers the direction conversion. The remaining margin is checked
	to be positive.
	
	The direction of every table query is checked independently.
	The energy-ratio query is moved upward by $10^{-8}$, the curvature
	lower query downward by $10^{-6}$, and the truncated table's right
	endpoint upward by $10^{-5}$. The stored meshes are interpreted as
	their exact binary rational values; their order and common
	endpoints are checked, so their closed cells cover the interval
	without gaps.
	The energy continuation excludes the closed interval in
	\eqref{eq:arith-small-cap-overlap}, beginning approximately $10^{-12}$
	below each stored cap. Therefore the exact dyadic endpoints contain
	the admissible energies, including at the downward conversions of
	printed decimal endpoints.
	An outward check of the four finite square-root meshes proves that
	their widths strictly decrease. Hence the first mesh width met by
	a curvature cell is the largest width used in its interpolation error term.
	Every such width exceeds $0.01$, whereas the square-root enclosures
	of all queried endpoints have width below $10^{-12}$. The selected
	interpolation segment and its two neighbors therefore cover every
	segment that an uncertain endpoint can meet.
	For the narrower ratio cells at $n=9$, $b-a<0.053$ and the ratio
	mesh has width $0.025$. Hence the lower ratio
	$\max\{0.5,R-0.079\}$ is valid, including the outward query shift.
	The slack in this comparison exceeds $0.0009999$, so it also
	covers the independent $10^{-9}$ uncertainties in its endpoints.
	The bound $0.5$ itself follows exactly from
	Lemma~\ref{lem:stationary-hahn}.
	
	The inverse cosine is checked through the inequality it is used
	to prove. Each real caller input is widened by $10^{-9}$; the
	integer $n$ and the discrete bisection or band fraction are held exact.
	The terminal calculations reuse only the complete refinement and
	curvature-cap outputs, whose real input arguments are all widened.
	The whole right side of Lemma~\ref{lem:phase-support-exclusion} is
	recomputed outward, before the program's extra $3\cdot10^{-6}$
	loss is added. If $\tau$ is the proposed angle after subtracting
	$2\cdot10^{-6}$, the \href{https://github.com/zhangteng2000/zalcman-verification/blob/cd956ec90597b37034a7f7c0fbf17b8cedae2c42/checks/phase_scalar_gate.py#L188}{phase verifier} checks
	\begin{equation}\label{eq:arith-phase-cosine}
		\cos(\tau+2\cdot10^{-7})\ge R_{\mathrm{upper}}
	\end{equation}
	whenever an exclusion is used. The argument of this cosine is also checked
	to lie in $[0,2]$. Lemma~\ref{lem:general-acos-check} applied to
	\eqref{eq:arith-phase-cosine} establishes the required one-sided
	angle bound even when $R$ is close to one.
	The additional $2\cdot10^{-7}$ in \eqref{eq:arith-phase-cosine}
	covers the angle, endpoint, and comparison errors. Put
	$\varepsilon=1.1\cdot10^{-7}$. Initially the true upper endpoint is
	at most the stored upper endpoint plus $\varepsilon$. Whenever the
	upper endpoint is strictly decreased, its new stored value minus
	$\varepsilon$ is still a valid upper bound. Whenever the lower
	endpoint is strictly increased, its new stored value plus
	$\varepsilon$ is still a valid lower bound. Indeed, the actual
	excluded interval extends by $2\cdot10^{-7}$ in the required
	direction, up to errors less than $10^{-12}$ in the direction angle
	and less than $10^{-12}$ in the endpoint arithmetic.
	If the stored lower endpoint is positive, it has been increased;
	if the stored upper endpoint is negative, it has been decreased.
	It follows that a reversed pair of stored endpoints excludes
	every true phase, even when their reversal is smaller than
	$2\varepsilon$. The final phase padding is $10^{-5}$.
	The $10^{-9}$ input neighborhoods also suffice to verify the bisection updates and
	all five curvature bands, with every returned value unchanged.
	
	The padding comparison uses the lower cap endpoint
	$C-10^{-5}-1.1\cdot10^{-8}$ and the upper phase-coefficient endpoint
	$E-10^{-5}+1.1\cdot10^{-8}$.
	The allowance $1.1\cdot10^{-8}$ is the sum of the $10^{-8}$
	complete-expression error and the $10^{-9}$ caller uncertainty.
	At the original bisection fraction, the \href{https://github.com/zhangteng2000/zalcman-verification/blob/cd956ec90597b37034a7f7c0fbf17b8cedae2c42/checks/phase_scalar_gate.py#L239}{phase verifier} checks both the
	returned phase coefficient and its product with the first-band
	cell endpoint.
	
	\section{Verification of the polynomial identities}
	\label{sec:verification-details}
	
	\label{sec:polynomial-verification}
	
	We describe the exact polynomial calculation of
	\eqref{eq:finite-certificate-identity} in Lemma~\ref{lem:seventh-eighth}.
	The data for $n=7,8$ are given in the files
	\href{https://github.com/zhangteng2000/zalcman-verification/blob/cd956ec90597b37034a7f7c0fbf17b8cedae2c42/polynomial/diagonal-7-squares.json}{\texttt{diagonal-7-squares.json}} and \href{https://github.com/zhangteng2000/zalcman-verification/blob/cd956ec90597b37034a7f7c0fbf17b8cedae2c42/polynomial/diagonal-8-squares.json}{\texttt{diagonal-8-squares.json}},
	respectively.
	
	Regard $c_1,\ldots,c_{2n-2}$ and their conjugates as independent
	indeterminates over $\mathbb Q(i)$. Conjugation interchanges the two
	sets of variables and conjugates scalar coefficients. For
	$r\in\{0,1\}$, let $V_{r,j}=[z^j]C(z)^{-(2-r)}$, with $V_{r,0}=1$.
	The identities $C^2=f/z$ and $C^{2-r}C^{-(2-r)}=1$ give the
	recurrences
	\begin{equation}\label{eq:arith-reciprocal-coefficients}
		V_{0,j}=-\sum_{\ell=1}^{j}a_{\ell+1}V_{0,j-\ell},\qquad
		V_{1,j}=-\sum_{\ell=1}^{j}c_\ell V_{1,j-\ell}.
	\end{equation}
	The logarithmic recurrence
	$t_j=jc_j-\sum_{\ell=1}^{j-1}t_\ell c_{j-\ell}$ follows by comparing
	coefficients of $z^j$ in $zC'=C\sum_{\ell=1}^{\infty}t_\ell z^\ell$.
	The coefficients $a_j$ are evaluated using
	$a_j=\sum_{i=0}^{j-1}c_ic_{j-1-i}$.
	
	For either exterior function $B_r$, put
	\[
	H(z,w)=1-\frac{B_r(1/z)-B_r(1/w)}{1/z-1/w}
	=\sum_{i,j=1}^{\infty}H_{ij}z^iw^j.
	\]
	By the Laurent expansions of $B_0$ and $B_1$,
	\begin{equation}\label{eq:arith-reciprocal-kernel}
		H_{ij}=\begin{cases}
			V_{0,i+j},&r=0,\\
			V_{1,(i+j)/2},&r=1,\ i+j\ \text{even},\\
			0,&r=1,\ i+j\ \text{odd}.
		\end{cases}
	\end{equation}
	Indeed, the divided difference of $z^m$ and $w^m$ supplies the
	monomials of total degree $m+1$ after division by $1/z-1/w$.
	The Grunsky kernel and its exponential satisfy
	$\mathcal G=-\log(1-H)$ and $\mathcal E=(1-H)^{-1}-1$.
	Consequently $\mathcal E=H+H\mathcal E$ and
	$\partial_z\mathcal G=(\partial_zH)(1+\mathcal E)$. Comparing
	coefficients gives
	\begin{align}
		\mathcal E_{ij}&=H_{ij}+\sum_{u=1}^{i-1}\sum_{v=1}^{j-1}
		H_{uv}\mathcal E_{i-u,j-v},\notag\\
		\mathcal G_{ij}&=H_{ij}+\sum_{u=1}^{i-1}\sum_{v=1}^{j-1}
		\frac ui H_{uv}\mathcal E_{i-u,j-v}.
		\label{eq:arith-grunsky-recurrences}
	\end{align}
	The recurrences \eqref{eq:arith-reciprocal-coefficients},
	\eqref{eq:arith-reciprocal-kernel}, and
	\eqref{eq:arith-grunsky-recurrences} use only rational polynomial
	arithmetic. They determine every coefficient required on the two
	sides of \eqref{eq:finite-certificate-identity}. For any polynomial
	$X$, the real-part and squared-part operations in the certificate are
	implemented by $\operatorname{Re}X=(X+\overline X)/2$,
	$(\operatorname{Re}X)^2=(|X|^2+\operatorname{Re}X^2)/2$, and
	$(\operatorname{Im}X)^2=(|X|^2-\operatorname{Re}X^2)/2$.
	
	To clear denominators, multiply both sides of
	\eqref{eq:finite-certificate-identity} by
	$\operatorname{lcm}(1,\ldots,64)^6\,2^{48}3^8$ and check that all
	resulting coefficients are integers. The \href{https://github.com/zhangteng2000/zalcman-verification/blob/cd956ec90597b37034a7f7c0fbf17b8cedae2c42/polynomial/verify_squares.py#L146}{verifier} then subtracts the
	two sides in the polynomial ring. Table~\ref{tab:arith-polynomial-check}
	reports the identity checks; the last column counts the nonzero
	coefficients of the difference.
	\begin{table}[H]
		\centering
		\caption{Exact polynomial identity checks for $n=7,8$.}
		\label{tab:arith-polynomial-check}
		\begin{tabular}{@{}rrrrr@{}}
			\toprule
			$n$ & $N_n$ & Digits of $q_{n,0}$ & Monomials & Nonzero residuals\\
			\midrule
			7 & 195 & 7137 & 364 & 0\\
			8 & 374 & 14223 & 705 & 0\\
			\bottomrule
		\end{tabular}
	\end{table}
	
	\subsubsection*{Specification of the two algebraic certificates}
	
	The array \href{https://github.com/zhangteng2000/zalcman-verification/blob/cd956ec90597b37034a7f7c0fbf17b8cedae2c42/polynomial/verify_squares.py#L146}{\texttt{tests}} encodes the summands in
	\eqref{eq:finite-certificate-identity}. Each entry consists of the
	positive integer $q_{n,\nu}$, a type, a parameter list, and a list
	of polynomial components, in that order. Each component is specified
	by a position and a polynomial. A monomial is encoded as
	\texttt{[a,i1,...,ih]}, representing $a\prod_{\ell=1}^{h}u_{i_\ell}$,
	where $u_j=c_j$ and $u_{-j}=\overline{c_j}$ for $j>0$. The list
	\texttt{[a]} represents a constant, and unlisted components are zero.
	
	The \href{https://github.com/zhangteng2000/zalcman-verification/blob/cd956ec90597b37034a7f7c0fbf17b8cedae2c42/polynomial/verify_squares.py#L110}{types} \texttt{pair}, \texttt{single}, and \texttt{strong} mean,
	respectively, $\mathcal B_K(X,Y)$, $\mathcal B_K(X,X)$, and
	$\mathcal A_{K,h}(X)$.
	Their first parameter is $r\in\{0,1\}$ and chooses $B_r$.
	Their second parameter is $0$ for $\mathcal E$ and $1$ for
	$\mathcal G$; the last type has the additional parameter $h$.
	Positive positions supply $X_j$ and negative positions supply $Y_j$.
	The type \texttt{disk} uses \eqref{eq:finite-disk}, with positions
	$1,-1$ supplying $X,Y$. Its parameters \texttt{[bieber,j]} specify
	$W=a_{j+1}/(j+1)$, and \texttt{[zalc,2]} specifies $W=a_2^2-a_3$.
	
	The types \texttt{real}, \texttt{imag}, and \texttt{norm} take,
	respectively, $(\operatorname{Re}X)^2$, $(\operatorname{Im}X)^2$,
	or $|X|^2$ from the component at position zero, and multiply it by
	the listed scalar factors.
	The \href{https://github.com/zhangteng2000/zalcman-verification/blob/cd956ec90597b37034a7f7c0fbf17b8cedae2c42/polynomial/verify_squares.py#L73}{multiplier tags} \texttt{R}, \texttt{A}, \texttt{T}, \texttt{L} with index $k$
	denote $k+1-A_{k+1}$, $(k+1)^2-|a_{k+1}|^2$, $T_{k+1}$,
	and $\mathcal L_k(f)$, respectively.
	For the remaining tags, \texttt{False} chooses
	$(b_1,b_3)=([z^2]C^{-2},[z^4]C^{-2})$, and \texttt{True} chooses
	$(b_1,b_3)=(c_1,[z^2]C^{-1})$.
	The tag \texttt{bs3-r-j-p} denotes the corresponding expression in
	Lemma~\ref{lem:finite-exterior-support}, with the coefficient $p=2$ or
	$3$ and with $g=b_1,c_1^2,a_3/3$ when $j=0,1,2$, respectively.
	The tag \texttt{phase-bs3-r-p-e} denotes
	\eqref{eq:finite-exterior-polynomial}; its final parameter is
	\texttt{False} for $\epsilon=0$ and \texttt{True} for $\epsilon=1$.
	The exterior-support tags also carry an auxiliary integer index
	that does not affect the value of the polynomial. The \href{https://github.com/zhangteng2000/zalcman-verification/blob/cd956ec90597b37034a7f7c0fbf17b8cedae2c42/polynomial/verify_squares.py#L73}{verifier} checks
	that this index belongs to $\{1,\ldots,12\}$. It expands each tag into
	the polynomial specified by its type and parameters, using
	\eqref{eq:arith-grunsky-recurrences} for the Grunsky coefficients,
	and performs the resulting rational polynomial calculation.
	
	To check \eqref{eq:finite-certificate-identity}, run these commands from the \href{https://github.com/zhangteng2000/zalcman-verification/tree/cd956ec90597b37034a7f7c0fbf17b8cedae2c42/polynomial}{\texttt{polynomial/}} directory
	with Python assertions enabled.
	\par\nobreak\noindent{\ttfamily
		python \href{https://github.com/zhangteng2000/zalcman-verification/blob/cd956ec90597b37034a7f7c0fbf17b8cedae2c42/polynomial/verify_squares.py}{verify\_squares.py} \href{https://github.com/zhangteng2000/zalcman-verification/blob/cd956ec90597b37034a7f7c0fbf17b8cedae2c42/polynomial/diagonal-7-squares.json}{diagonal-7-squares.json}\\*
		python \href{https://github.com/zhangteng2000/zalcman-verification/blob/cd956ec90597b37034a7f7c0fbf17b8cedae2c42/polynomial/verify_squares.py}{verify\_squares.py} \href{https://github.com/zhangteng2000/zalcman-verification/blob/cd956ec90597b37034a7f7c0fbf17b8cedae2c42/polynomial/diagonal-8-squares.json}{diagonal-8-squares.json}\par}

\end{document}